\pdfoutput=1 % ensure arXiv direct PDF output

\documentclass[11pt]{amsart}

\usepackage{amssymb,amsthm,enumitem,colonequals,tikz-cd,microtype,quiver,mathtools,graphicx}
\usepackage[normalem]{ulem}

\usepackage[osf]{Baskervaldx}
\usepackage[baskervaldx]{newtxmath}
\usepackage[cal=boondoxo]{mathalfa} % mathcal from STIX, unslanted a bit

\usepackage[top=3.75cm, bottom=3cm, left=3.5cm, right=3.5cm]{geometry}

\usepackage{xcolor}
\colorlet{darkblue}{blue!55!black}
\colorlet{darkcyan}{cyan!50!black}
\colorlet{darkgreen}{green!60!black}

\PassOptionsToPackage{hyphens}{url}
\usepackage{hyperref}
\hypersetup{
    colorlinks=true,
    linkcolor=darkblue,
    urlcolor=darkcyan,
    citecolor=darkgreen,
}

\def\eqref#1{\textcolor{darkblue}{(\ref{#1})}}

\usepackage[nameinlink]{cleveref}
\Crefformat{section}{#2\S#1#3}
\Crefmultiformat{section}{#2\S\S#1#3}{ and~#2#1#3}{, #2#1#3}{, and~#2#1#3}

\usepackage[pagewise]{lineno}
\RequirePackage{tikz-cd}
\RequirePackage{amssymb}
\usetikzlibrary{calc}
\usetikzlibrary{decorations.pathmorphing}
\usetikzlibrary{spath3}
\usetikzlibrary{nfold}

\tikzset{curve/.style={settings={#1},to path={(\tikztostart)
    .. controls ($(\tikztostart)!\pv{pos}!(\tikztotarget)!\pv{height}!270:(\tikztotarget)$)
    and ($(\tikztostart)!1-\pv{pos}!(\tikztotarget)!\pv{height}!270:(\tikztotarget)$)
    .. (\tikztotarget)\tikztonodes}},
    settings/.code={\tikzset{quiver/.cd,#1}
        \def\pv##1{\pgfkeysvalueof{/tikz/quiver/##1}}},
    quiver/.cd,pos/.initial=0.35,height/.initial=0}

\tikzset{between/.style n args={2}{/tikz/execute at end to={
    \tikzset{spath/split at keep middle={current}{#1}{#2}}
}}}

\tikzset{
    tail reversed/.code={\pgfsetarrowsstart{tikzcd to}},
    2tail/.code={\pgfsetarrowsstart{Implies[reversed]}},
    2tail reversed/.code={\pgfsetarrowsstart{Implies}},
    coil/.code={\pgfsetarrowsstart{Glyph[glyph math command=looparrowleft]}},
    coil'/.code={\pgfsetarrowsstart{Glyph[glyph math command=looparrowleft, swap]}},
    multimap/.code={\pgfsetarrowsend{Glyph[glyph math command=multimap]}},
    no body/.style={/tikz/dash pattern=on 0 off 1mm},
}

\let\oldequation\equation
\let\oldendequation\endequation
\renewenvironment{equation}{\linenomathNonumbers\oldequation}{\oldendequation\endlinenomath}
\expandafter\let\expandafter\oldequationstar\csname equation*\endcsname
\expandafter\let\expandafter\oldendequationstar\csname endequation*\endcsname
\renewenvironment{equation*}{\linenomathNonumbers\oldequationstar}{\oldendequationstar\endlinenomath}
\let\oldalign\align
\let\oldendalign\endalign
\renewenvironment{align}{\linenomathNonumbers\oldalign}{\oldendalign\endlinenomath}
\expandafter\let\expandafter\oldalignstar\csname align*\endcsname
\expandafter\let\expandafter\oldendalignstar\csname endalign*\endcsname
\renewenvironment{align*}{\linenomathNonumbers\oldalignstar}{\oldendalignstar\endlinenomath}

\theoremstyle{plain}
\newtheorem{theorem}{Theorem}[section]
\newtheorem{lemma}[theorem]{Lemma}
\newtheorem{corollary}[theorem]{Corollary}
\newtheorem{proposition}[theorem]{Proposition}

\theoremstyle{definition}
\newtheorem{definition}[theorem]{Definition}
\newtheorem{example}[theorem]{Example}
\newtheorem{remark}[theorem]{Remark}
\newtheorem{setup}[theorem]{Setup}
\newtheorem{conjecture}[theorem]{Conjecture}
\newtheorem{notation}[theorem]{Notation}
\newtheorem{reminder}[theorem]{Reminder}

\newtheorem*{ack}{Acknowledgments}

\AddToHook{env/conjecture/begin}{\crefalias{theorem}{conjecture}}
\AddToHook{env/lemma/begin}{\crefalias{theorem}{lemma}}
\AddToHook{env/corollary/begin}{\crefalias{theorem}{corollary}}
\AddToHook{env/proposition/begin}{\crefalias{theorem}{proposition}}
\AddToHook{env/definition/begin}{\crefalias{theorem}{definition}}
\AddToHook{env/remark/begin}{\crefalias{theorem}{remark}}
\AddToHook{env/setup/begin}{\crefalias{theorem}{setup}}
\AddToHook{env/example/begin}{\crefalias{theorem}{example}}
\AddToHook{env/notation/begin}{\crefalias{theorem}{notation}}
\AddToHook{env/reminder/begin}{\crefalias{theorem}{reminder}}
\AddToHook{env/conjecture/begin}{\crefalias{theorem}{conjecture}}

\numberwithin{equation}{section}
\numberwithin{theorem}{section}

\title[Bondal--Orlov localization for klt type singularities]{Bondal--Orlov localization for klt type singularities}

\author[P.~Lank]{Pat Lank}
\address{P.~Lank,
Dipartimento di Matematica “F. Enriques”, Universit\`{a} degli Studi di Milano, Via Cesare
Saldini 50, 20133 Milano, Italy}
\email{lankp.math@gmail.com}

\date{\today}



\begin{document}

\begin{abstract}
	We prove the Bondal--Orlov localization conjecture for varieties over a field of characteristic zero with singularities of klt type.
	In fact, we prove the analog of the conjecture for Noetherian algebraic spaces of characteristic zero which are of klt type at every point.
	The results apply to toric varieties and Gorenstein varieties with rational singularities.
\end{abstract}

\maketitle

\tableofcontents

%%%%%%%%%%%%%%%%%%%%%%%%%%%%%%%%%%%
\setcounter{part}{-1}
%%%%%%%%%%%%%%%%%%%%%%%%%%%%%%%%%%%
\part{Introduction and preliminaries}
\label{sec:part0}
%%%%%%%%%%%%%%%%%%%%%%%%%%%%%%%%%%%

%%%%%%%%%%%%%%%%%%%%%%%%%%%%%%%%%%%%%
\section{Introduction}
\label{sec:intro}
%%%%%%%%%%%%%%%%%%%%%%%%%%%%%%%%%%%%%

%%%%%%%%%%%%%%%%%%%%%%%%%%%%%%%%%%%%%
\subsection{Motivation}
\label{subsec:intro-motivation}
%%%%%%%%%%%%%%%%%%%%%%%%%%%%%%%%%%%%%

Let $X$ be a variety (i.e.\ an integral separated scheme of finite type over a field) with rational singularities.
Suppose $f\colon Y \to X$ is a resolution of singularities.
Bondal--Orlov proposed that $\mathbf{R}f_\ast$ identifies $D^b_{\operatorname{coh}}(X)$ with the Verdier quotient of $D^b_{\operatorname{coh}}(Y)$ by the kernel of $\mathbf{R}f_\ast$ \cite[\S 5]{Bondal/Orlov:2002}.

However, \cite[Remark 2.15]{Bondal/Kapranov/Schechtman:2018} records that \cite{Bondal/Orlov:2002} gave no proof.
Consequently, the statement has been formulated as a conjecture.

\begin{conjecture}
	[Bondal--Orlov, {\cite[Conjecture 1.9]{Efimov:2020}} and {\cite[Conjecture 1.1]{Mauri/Shinder:2023}}]
	\label{conj:intro-bondal-orlov}
	Let $X$ be a variety over a field of characteristic zero with rational singularities.
	Suppose $f\colon Y \to X$ is a resolution of singularities.
	Then $\mathbf{R}f_\ast$ induces an exact equivalence $D^b_{\operatorname{coh}}(Y)/\ker(\mathbf{R}f_\ast) \to D^b_{\operatorname{coh}}(X)$.
\end{conjecture}

It has been proved only in a few cases:
\begin{itemize}
	\item quasi-projective varieties with quotient singularities \cite[Theorem 2.30]{Pavic/Shinder:2021};
	\item suitable blow-ups of varieties with rational singularities along smooth centers, up to direct summands \cite[Theorem 1.10]{Efimov:2020};
	\item affine cones over projectively normal smooth Fano varieties \cite[Corollary 5.6]{Kuznetsov/Shinder:2023};
	\item projective resolutions of quasi-projective varieties with fibers of Krull dimension at most one over an algebraically closed field \cite[Theorem 2.14]{Bondal/Kapranov/Schechtman:2018} and at most two \cite[Theorem 1.0.2]{Shen/Sun:2026}.
\end{itemize}
The motivation for \Cref{conj:intro-bondal-orlov} comes from correspondences of the minimal model program with categorical operations \cite{Orlov:1992,Bondal/Orlov:2002,Bondal/Orlov:1995}.

We focus on klt singularities, which are rational.
These are central to the minimal model program.
The relative minimal model program with scaling has been established for projective morphisms of complex quasi-projective varieties \cite{Birkar/Cascini/Hacon/McKernan:2010,Hacon/McKernan:2010}, algebraic spaces of finite type over a field of characteristic zero \cite{Villalobos-Paz:2021}, and locally projective morphisms of quasi-excellent algebraic $\mathbb{Q}$-spaces admitting dualizing complexes \cite{Lyu/Murayama:2022}.

This work proves a relative variant of \Cref{conj:intro-bondal-orlov} for klt singularities.
See \Cref{thm:intro-spaces}.
In particular, we obtain Verdier localizations for complexes with cohomology supported in prescribed closed subsets.
For varieties covered by open subschemes of klt type, we prove \Cref{conj:intro-bondal-orlov} itself (see \Cref{cor:intro-varieties}).
We use only triangulated categories and the minimal model program, without enhancements or Hodge theory (cf.\ \cite{Efimov:2020,Mauri/Shinder:2023}).

%%%%%%%%%%%%%%%%%%%%%%%%%%%%%%%%%%%%%
\subsection{Main results}
\label{subsec:intro-main-results}
%%%%%%%%%%%%%%%%%%%%%%%%%%%%%%%%%%%%%

Let $f\colon Y \to X$ be a proper morphism of Noetherian algebraic spaces.
Fix a closed subset $Z \subseteq |X|$.
Then $\mathbf{R}f_\ast$ induces an exact functor
\begin{displaymath}
	\Phi^Z_f\colon D^b_{\operatorname{coh},|f|^{-1}(Z)}(Y)/\ker(\mathbf{R}f_\ast) \to D^b_{\operatorname{coh},Z}(X).
\end{displaymath}
Here $D^b_{\operatorname{coh},Z}(X)$ is the full subcategory of $D^b_{\operatorname{coh}}(X)$ of complexes whose cohomology sheaves are supported in $Z$ (see \Cref{subsubsec:conventions-derived-categories}).
Write $\Phi_f := \Phi^{|X|}_f$ (see \Cref{def:supported-functor}).

We say that $f$ \textit{satisfies} $\mathcal{O}_X \cong \mathbf{R}f_\ast\mathcal{O}_Y$ if the unit $\mathcal{O}_X \to \mathbf{R}f_\ast\mathcal{O}_Y$ is an isomorphism (see \Cref{def:unit-condition}).
Denote by $\operatorname{reg}(X)$ the regular locus of an algebraic space $X$.
Our main result is the following.

\begin{theorem}
	\label{thm:intro-spaces}
	Let $X$ be a Noetherian algebraic space over $\mathbb{Q}$.
	Consider a proper morphism $f\colon Y \to X$ with $Y$ a regular Noetherian algebraic space and $\mathcal{O}_X \cong \mathbf{R}f_\ast\mathcal{O}_Y$.
	Choose a closed subset $Z \subseteq |X|$ such that $X$ is of klt type at every point of $Z\setminus (Z\cap \operatorname{reg}(X))$.
	Then $\Phi^Z_f$ is an equivalence.
\end{theorem}

By \Cref{cor:spaces-resolutions}, if a Noetherian algebraic space $X$ over $\mathbb{Q}$ is of klt type at every point, then $\Phi_f$ is an equivalence for every proper birational morphism $f\colon Y \to X$ with $Y$ a regular Noetherian algebraic space.

As an application, we obtain the following result for varieties.

\begin{corollary}
	\label{cor:intro-varieties}
	\Cref{conj:intro-bondal-orlov} holds for varieties which can be covered by open subschemes of klt type.
	In particular, if $k$ is a field of characteristic zero and $X$ is a variety with singularities of klt type over $k$, then \Cref{conj:intro-bondal-orlov} holds for $X$.
\end{corollary}

These are \Cref{thm:spaces-classes} and \Cref{cor:varieties}.
See \Cref{sec:algebraic-spaces} for their proofs.
Here $X$ is of klt type at $x$ if the completion of its \'{e}tale local ring at $x$ is normal and of klt type.
See \Cref{def:spaces-classes}.
An open subscheme $U$ of $X$ is of klt type if $(U,\Delta_U)$ is a klt pair for an effective $\mathbb{Q}$-divisor $\Delta_U$ on $U$ (see \Cref{def:pairs}\eqref{def:pairs-klt-type}).
We say that a variety has \textit{singularities of klt type} if it is covered by open subschemes of klt type.

With fewer constraints on singularity types, we prove the following.

\begin{theorem}
	\label{thm:intro-cd2}
	Let $f\colon Y \to X$ be a proper morphism of Noetherian algebraic spaces with $\mathcal{O}_X \cong \mathbf{R}f_\ast\mathcal{O}_Y$.
	Suppose that $\dim (Y \times_X \operatorname{Spec}(\kappa(x))) \leq 2$ for every $x \in |X|$.
	Then $\Phi^Z_f$ is an equivalence for every closed subset $Z \subseteq |X|$.
\end{theorem}

See \Cref{thm:cd2-localization}.
\Cref{thm:intro-cd2} generalizes \cite[Theorem 1.0.2]{Shen/Sun:2026} to proper morphisms of algebraic spaces and to supports.
We also refer the reader to \Cref{rem:cd2-shen-sun} and \Cref{subsec:intro-earlier-work}.
Our proof is independent of loc.\ cit.

By \Cref{thm:murayama}\eqref{thm:murayama-rational} and \Cref{prop:rational-well-defined}\eqref{prop:rational-well-defined-points}, \Cref{cor:intro-varieties} applies to the following varieties of characteristic zero.

\begin{example}
	\label{ex:intro-klt-type}
	Let $k$ be an algebraically closed field of characteristic zero.
	The following varieties over $k$ are covered by open subschemes of klt type:
	\begin{enumerate}[label=(\arabic*), ref=\arabic*]
		\item varieties with quotient singularities \cite[\S 3.18 and (3) on pg.\ 43]{Kollar:2013};
		\item toric varieties \cite[Proposition 11.4.24 and pg.\ 781]{Cox/Little/Schenck:2011};
		\item Gorenstein varieties with rational singularities \cite[Corollary 5.24]{Kollar/Mori:1998} or \cite[Proposition 12.5]{Krah/Vial:2025} (see also \Cref{rem:varieties-gorenstein});
		\item direct summands of affine varieties of klt type \cite[Theorem 1.1]{Zhuang:2024};
		\item quotients of affine varieties of klt type by reductive groups \cite[Theorem 1]{Braun/Greb/Langlois/Moraga:2024}.
	\end{enumerate}
\end{example}

Moreover, we prove a version of \Cref{conj:intro-bondal-orlov} for toric resolutions of toric varieties of arbitrary characteristic.
See \Cref{thm:cd2-toric}.

%%%%%%%%%%%%%%%%%%%%%%%%%%%%%%%%%%%%%
\subsection{Relation to earlier work}
\label{subsec:intro-earlier-work}
%%%%%%%%%%%%%%%%%%%%%%%%%%%%%%%%%%%%%

Pavic--Shinder proved \Cref{conj:intro-bondal-orlov} for quasi-projective varieties with quotient singularities \cite[Theorem 2.30]{Pavic/Shinder:2021}.
In this case, \Cref{cor:intro-varieties} gives the equivalence over an algebraically closed field (see \Cref{ex:intro-klt-type}).
Moreover, \Cref{cor:intro-varieties} applies to toric varieties and varieties with Gorenstein rational singularities.
In these cases, equivalence was not previously known.

Bondal--Kapranov--Schechtman proved that $\Phi_f$ is an equivalence for projective morphisms $f$ of quasi-projective schemes over an algebraically closed field with $f$ satisfying $\mathcal{O}_X \cong \mathbf{R}f_\ast\mathcal{O}_Y$ and fibers of Krull dimension at most one \cite[Theorem 2.14]{Bondal/Kapranov/Schechtman:2018}.
Shen--Sun proved the same for projective morphisms $f$ of Noetherian schemes such that $X$ has the resolution property, $f$ satisfying $\mathcal{O}_X \cong \mathbf{R}f_\ast\mathcal{O}_Y$, and with fibers of Krull dimension at most two \cite[Theorem 1.0.2]{Shen/Sun:2026}.
In this work, \Cref{thm:intro-cd2} generalizes these results.

We say that $\Phi^Z_f$ is \textit{fully faithful with dense image} if it is fully faithful and every object of $D^b_{\operatorname{coh},Z}(X)$ is a direct summand of an object of its essential image (see \Cref{def:dense}).
In other words, $\mathbf{R}f_\ast$ is a Verdier localization up to direct summands.
For $Z = |X|$, this means that $\mathbf{R}f_\ast$ is a `categorical contraction' in the sense of \cite[Definition 1.10]{Kuznetsov/Shinder:2023}.

Efimov proved that $\Phi_f$ is fully faithful with dense image for suitable blow-ups $f$ of varieties with rational singularities along smooth centers \cite[Theorem 1.10]{Efimov:2020}.
In this setting, Kuznetsov--Shinder show that if $\Phi_p$ is an equivalence for the restriction $p$ of $f$ to the exceptional divisor, then $\Phi_f$ is an equivalence \cite[Theorem 5.2]{Kuznetsov/Shinder:2023}.
By contrast, \Cref{thm:intro-spaces} allows every proper morphism $f$ with $Y$ regular and $f$ satisfying $\mathcal{O}_X \cong \mathbf{R}f_\ast\mathcal{O}_Y$.
It requires $X$ to be of klt type at the points of $Z$ at which $X$ is not regular.
See \Cref{thm:spaces-singular}.

Our proofs of \Cref{thm:ascent} and \Cref{thm:tower} bootstrap the strategy of \cite[\S 8]{Efimov:2020}.
This strategy builds on the categorical resolutions of Kuznetsov--Lunts \cite{Kuznetsov/Lunts:2015}.
Unlike \cite{Efimov:2020}, \Cref{thm:ascent} and \Cref{thm:tower} give equivalences.
Moreover, the ideals in \Cref{thm:tower} need not come from the base.
The latter is used for singularities of klt type (see \Cref{thm:klt-weighted-chain}).
We discuss this further in the next subsection.

Let $f\colon Y \to X$ be a proper morphism of quasi-projective varieties over a field of characteristic zero with $Y$ smooth and $f$ satisfying $\mathcal{O}_X \cong \mathbf{R}f_\ast\mathcal{O}_Y$.
Mauri--Shinder proved that the objects $\mathbf{R}f_\ast B$ for $B \in D^b_{\operatorname{coh}}(Y)$ generate $D^b_{\operatorname{coh}}(X)$ by shifts and cones \cite[Theorem 1.2]{Mauri/Shinder:2023}.
Hence, if $\Phi_f$ is full, then it is an equivalence (see \cite[Corollary 1.3]{Mauri/Shinder:2023} and \Cref{lem:preliminaries-phi-conservative}).
If $X$ is of klt type at the points at which $X$ is not regular, then \Cref{thm:intro-spaces} gives this equivalence without \cite[Theorem 1.2]{Mauri/Shinder:2023}.
Unlike ours, the proof of \cite[Theorem 1.2]{Mauri/Shinder:2023} uses Hodge theory.

%%%%%%%%%%%%%%%%%%%%%%%%%%%%%%%%%%%%%
\subsection{Method}
\label{subsec:intro-method}
%%%%%%%%%%%%%%%%%%%%%%%%%%%%%%%%%%%%%

The proof of \Cref{thm:intro-spaces} has two parts: local-to-global geometry and local algebra.
The first part holds in every characteristic (see \Cref{thm:spaces-main}).
By \Cref{thm:global-from-complete}, full faithfulness of $\Phi^Z_f$ can be tested on the completions of the \'{e}tale local rings at the points of $Z$ at which $X$ is not regular.

If $\Phi^Z_f$ is fully faithful, then its essential image is dense.
For $x \in Z$, denote by $d(Y \times_X \operatorname{Spec}(\kappa(x)))$ the greatest common divisor of the Euler characteristics of the coherent modules on the fiber of $f$ over $x$ (see \Cref{def:euler-index}).
By \Cref{cor:image}, if $\Phi^Z_f$ is fully faithful and these integers equal $1$ for every $x \in Z$, then $\Phi^Z_f$ is an equivalence.
\Cref{cor:image} rests on \cite[Theorem 2.1]{Thomason:1997} and \Cref{thm:index}.
By \Cref{thm:spaces-main}, this reduces the problem to the following (see \Cref{prop:klt-type-local}):
If $R$ is a normal complete Noetherian local $\mathbb{Q}$-algebra of klt type with closed point $x$, then $\Phi^{\{x\}}_g$ is an equivalence for every proper morphism $g\colon Y \to \operatorname{Spec}(R)$ of algebraic spaces with $Y$ regular and $\mathcal{O}_{\operatorname{Spec}(R)} \cong \mathbf{R}g_\ast\mathcal{O}_Y$.

In fact, this shows that $d(Y \times_X \operatorname{Spec}(\kappa(x))) = 1$ for every $x \in Z$ (see \Cref{thm:spaces-classes} and \Cref{cor:klt-global-equivalence}).
If $X$ is regular at $x$, then \Cref{prop:index-tests}\eqref{prop:index-tests-regular} gives this equality.
Otherwise, by hypothesis, the completion of the \'{e}tale local ring of $X$ at $x$ is normal and of klt type (see \Cref{def:spaces-classes}).
By \Cref{prop:klt-descent}, so is $\widehat{\mathcal{O}_{U,u}}$ for every \'{e}tale morphism $U \to X$ from a scheme and every point $u \in U$ over $x$.
For a choice of $U$ and $u$ such that $u$ has the same residue field as $x$, the local statement and \Cref{lem:index-eq} give the claim.

If $\dim R \leq 1$, then $R$ is regular, and \Cref{prop:local-reduction}\eqref{prop:local-reduction-regular} gives the local statement.
Otherwise, by \Cref{thm:graph}, the Verdier quotient does not depend on $g$, up to an equivalence compatible with $\Phi^{\{x\}}_g$.
Hence, by \Cref{thm:tower}, it suffices to find one $g$ such that $\mathcal{O}_Y$ has a suitable chain of ideals.
The ideals of such a chain have no higher cohomology, and its successive quotients are annihilated by the maximal ideal of $R$.
Moreover, the chain is cofinal with the powers of this ideal (see \Cref{def:acyclic-chain}).

Starting from a klt pair $(\operatorname{Spec}(R),\Delta)$, we construct a klt pair on a resolution of $\operatorname{Spec}(R)$.
Applied to the latter, the relative minimal model program of Lyu--Murayama \cite{Lyu/Murayama:2022} gives a projective birational morphism $\pi\colon W \to \operatorname{Spec}(R)$ and a reduced divisor $E$ on $W$ with support $|\pi|^{-1}(x)$ such that $-E$ is $\pi$-nef.
See \Cref{thm:klt-extraction}.
The construction is modeled on the first part of the proof of \cite[Lemma 1]{Xu:2014} (see \Cref{rem:klt-models-xu}).
For a suitable resolution $h\colon Y \to W$ and $g = \pi \circ h$, the ideals $\mathcal{O}_Y(-\lceil a h^\ast E \rceil)$ for integers $a \geq 0$ form the desired chain.
By the vanishing theorem of Murayama \cite{Murayama:2025}, the higher cohomology of these ideals vanishes.
See \Cref{thm:klt-weighted-chain} and \Cref{cor:klt-local}.

The proof of \Cref{thm:intro-cd2} uses neither the local part, nor the integers $d$.

\begin{ack}
	The author thanks Timothy De Deyn, Nebojsa Pavic, and Sridhar Venkatesh for discussions over the last few years.
	Moreover, the author was supported by the ERC Advanced Grant 101095900-TriCatApp.
\end{ack}

%%%%%%%%%%%%%%%%%%%%%%%%%%%%%%%%%%%%%
\subsection*{AI disclosure}
%%%%%%%%%%%%%%%%%%%%%%%%%%%%%%%%%%%%%

In preparing this work, the author used Claude (Anthropic; models Opus 5.5 and Fable 5.2).
The objectives, methods, and strategy of proof are due to the author.
Besides writing assistance, Claude was used to check the statements and proofs, which led to two improvements.
First, the passage to equivalences, which builds on the author's proof of full faithfulness with dense image.
Second, the arbitrary toric case in \Cref{sec:toric_schemes} (i.e.\ positive or mixed characteristic), which is deduced from \Cref{thm:cd2-localization}.

%%%%%%%%%%%%%%%%%%%%%%%%%%%%%%%%%%%%%
\section{Preliminaries}
\label{sec:preliminaries}
%%%%%%%%%%%%%%%%%%%%%%%%%%%%%%%%%%%%%

%%%%%%%%%%%%%%%%%%%%%%%%%%%%%%%%%%%%%
\subsection{Conventions}
\label{subsec:preliminaries-conventions}
%%%%%%%%%%%%%%%%%%%%%%%%%%%%%%%%%%%%%

We follow \cite{StacksProject} for algebraic spaces and their derived categories.
A summary can be found in \cite[\S 2.2]{GuisadoVillalgordo/Lank:2026}.
By a `natural' morphism, we mean something which is functorial.
By a `canonical' morphism, we mean something which is constructed and might not necessarily be functorial.

%%%%%%%%%%%%%%%%%%%%%%%%%%%%%%%%%%%%%
\subsubsection{Triangulated categories}
\label{subsubsec:conventions-triangulated-categories}
%%%%%%%%%%%%%%%%%%%%%%%%%%%%%%%%%%%%%

A full subcategory of a category is \textbf{strictly full} if it is closed under isomorphisms.
A \textbf{triangulated subcategory} of a triangulated category $\mathcal{D}$ is a strictly full subcategory which contains a zero object and is closed under shifts and cones.
Such a subcategory is \textbf{thick} if it is closed under direct summands.
An intersection of strictly full (resp.\ thick, triangulated) subcategories is again such.
Hence, every class of objects of $\mathcal{D}$ is contained in a smallest one.
For a triangulated subcategory $\mathcal{K}$ of $\mathcal{D}$, the \textbf{Verdier quotient} $\mathcal{D}/\mathcal{K}$ is the localization of $\mathcal{D}$ at the multiplicative system of morphisms whose cone lies in $\mathcal{K}$.
See \cite[\href{https://stacks.math.columbia.edu/tag/05RG}{Tags 05RG} and \href{https://stacks.math.columbia.edu/tag/05RI}{05RI}]{StacksProject}, \cite{Verdier:1996}, \cite[Chapter 2]{Neeman:2001}, and \cite[\S F.36]{Gortz/Wedhorn:2023}.
For objects $B$ and $D$ of $\mathcal{D}$, every morphism $B \to D$ of $\mathcal{D}/\mathcal{K}$ is a fraction $g \circ s^{-1}$ of morphisms $s\colon B^\prime \to B$ and $g\colon B^\prime \to D$ of $\mathcal{D}$ such that the cone of $s$ lies in $\mathcal{K}$.
%%NOTE: For example, the derived category of an abelian category is the Verdier quotient of its homotopy category by the acyclic complexes \cite[\href{https://stacks.math.columbia.edu/tag/05RU}{Tag 05RU}]{StacksProject}.

\begin{lemma}
	\label{lem:preliminaries-verdier}
	Let $\mathcal{D}$ be a triangulated category, $\mathcal{K} \subseteq \mathcal{D}$ a triangulated subcategory, and $Q\colon \mathcal{D} \to \mathcal{D}/\mathcal{K}$ the quotient functor.
	Then the following hold:
	\begin{enumerate}[label=(\arabic*), ref=\arabic*]
		\item\label{lem:preliminaries-verdier-morphism}
		A morphism $\varphi$ of $\mathcal{D}$ satisfies $Q(\varphi) = 0$ if, and only if, $\varphi$ factors through an object of $\mathcal{K}$.
		\item\label{lem:preliminaries-verdier-object}
		Suppose that $\mathcal{K}$ is thick.
		Then an object $B \in \mathcal{D}$ satisfies $Q(B) \cong 0$ if, and only if, $B \in \mathcal{K}$.
		\item\label{lem:preliminaries-verdier-universal}
		Let $\Psi\colon \mathcal{D} \to \mathcal{C}$ be an exact functor of triangulated categories with $\Psi(K) \cong 0$ for all $K \in \mathcal{K}$.
		Then $\Psi$ factors uniquely as $\Psi = \Psi^\prime \circ Q$ with $\Psi^\prime\colon \mathcal{D}/\mathcal{K} \to \mathcal{C}$ exact.
		\item\label{lem:preliminaries-verdier-natural}
		Let $F$ and $G$ be functors from $\mathcal{D}/\mathcal{K}$ to a category $\mathcal{C}$.
		Then every natural transformation $F \circ Q \to G \circ Q$ is a natural transformation $F \to G$.
	\end{enumerate}
\end{lemma}

\begin{proof}
	\hfill
	\begin{enumerate}[label=(\arabic*), ref=\arabic*]
		\item
		Write $\varphi\colon B \to D$.
		If $\varphi$ factors through $K \in \mathcal{K}$, then $Q(\varphi)$ factors through $Q(K) \cong 0$.
		Conversely, if $Q(\varphi) = 0$, then there exists $t\colon B^\prime \to B$ with cone $K \in \mathcal{K}$ such that $\varphi \circ t = 0$ \cite[\href{https://stacks.math.columbia.edu/tag/04VJ}{Tag 04VJ}]{StacksProject}.
		As $\operatorname{Hom}(-, D)$ is cohomological, $\varphi$ factors through $B \to K$.
		\item
		See \cite[\href{https://stacks.math.columbia.edu/tag/05RK}{Tag 05RK}]{StacksProject}.
		\item
		See \cite[\href{https://stacks.math.columbia.edu/tag/05RJ}{Tag 05RJ}]{StacksProject} or \cite[Theorem F.146]{Gortz/Wedhorn:2023}.
		\item
		By construction, $Q$ is the identity on objects \cite[\href{https://stacks.math.columbia.edu/tag/04VB}{Tag 04VB}]{StacksProject}.
		Hence, a natural transformation $F \circ Q \to G \circ Q$ is a family of morphisms $F(B) \to G(B)$ indexed by the objects $B$ of $\mathcal{D}/\mathcal{K}$.
		Moreover, every morphism of $\mathcal{D}/\mathcal{K}$ is of the form $Q(g) \circ Q(s)^{-1}$; see \Cref{subsubsec:conventions-triangulated-categories}.
		A family of morphisms which is natural with respect to $Q(g)$ and $Q(s)$ is natural with respect to $Q(g) \circ Q(s)^{-1}$.
	\end{enumerate}
\end{proof}

\begin{lemma}
	\label{lem:thick}
	Let $\Psi\colon \mathcal{A} \to \mathcal{S}$ be an exact functor of triangulated categories.
	Suppose that $\Psi$ is conservative, i.e.\ $\Psi(A) \cong 0$ implies $A \cong 0$.
	Then the following hold:
	\begin{enumerate}[label=(\arabic*), ref=\arabic*]
		\item\label{lem:thick-conservative}
		The functor $\Psi$ reflects isomorphisms.
		\item\label{lem:thick-good}
		Define $\mathcal{A}_{\textrm{good}}$ to be the class of objects $B$ of $\mathcal{A}$ such that the map
		\begin{displaymath}
			\operatorname{Hom}_{\mathcal{A}}(B, D) \to \operatorname{Hom}_{\mathcal{S}}(\Psi B, \Psi D)
		\end{displaymath}
		is surjective for every object $D$ of $\mathcal{A}$.
		Then these maps are bijective for $B \in \mathcal{A}_{\textrm{good}}$.
		Moreover, $\mathcal{A}_{\textrm{good}}$ is a thick subcategory.
		Dually, the objects $D$ such that this map is surjective for every $B$ form a thick subcategory.
		For such $D$, these maps are bijective.
		\item\label{lem:thick-full}
		If $\Psi$ is full, then it is faithful and its essential image is a triangulated subcategory of $\mathcal{S}$.
	\end{enumerate}
\end{lemma}

\begin{proof}
	\hfill
	\begin{enumerate}[label=(\arabic*), ref=\arabic*]
		\item
		If $\Psi(\varphi)$ is an isomorphism, then $\Psi$ maps a cone of $\varphi$ to zero.
		Hence, the cone is zero and $\varphi$ is an isomorphism.
		\item
		Let $B \in \mathcal{A}_{\textrm{good}}$ and $v\colon B \to D$ be such that $\Psi(v) = 0$.
		Choose a distinguished triangle
		\begin{displaymath}
			V \xrightarrow{g} B \xrightarrow{v} D \to V[1].
		\end{displaymath}
		As $\operatorname{Hom}(\Psi B, -)$ is cohomological and $\Psi(v) = 0$, there exists $\sigma\colon \Psi B \to \Psi V$ with $\Psi(g) \circ \sigma = \operatorname{id}_{\Psi B}$.
		Since $B \in \mathcal{A}_{\textrm{good}}$, we have $\sigma = \Psi(s)$ for some $s\colon B \to V$.
		By \eqref{lem:thick-conservative}, $g \circ s$ is an isomorphism.
		Since $v \circ g = 0$ and $g \circ s$ is an isomorphism, we obtain $v = 0$.
		Hence, the maps are bijective.
		The class $\mathcal{A}_{\textrm{good}}$ contains $0$ and is closed under isomorphisms, shifts, and direct summands.
		Indeed, the map for a direct summand is a retract of the map for the direct sum.
		Let
		\begin{displaymath}
			B_1 \to B_2 \to B_3 \to B_1[1]
		\end{displaymath}
		be a distinguished triangle with $B_1, B_2 \in \mathcal{A}_{\textrm{good}}$.
		Pick $D \in \mathcal{A}$.
		The functor $\Psi$ maps the exact sequence
		\begin{displaymath}
			\operatorname{Hom}(B_2[1], D) \to \operatorname{Hom}(B_1[1], D) \to \operatorname{Hom}(B_3, D) \to \operatorname{Hom}(B_2, D) \to \operatorname{Hom}(B_1, D)
		\end{displaymath}
		to the corresponding exact sequence for $\Psi D$ and the image triangle.
		The four outer maps are bijective.
		By the five lemma, the middle one is bijective.
		Hence, $B_3 \in \mathcal{A}_{\textrm{good}}$.
		By rotation, $\mathcal{A}_{\textrm{good}}$ is a triangulated subcategory.
		Applying the claim just proved to the functor $\mathcal{A}^{\textrm{op}} \to \mathcal{S}^{\textrm{op}}$ induced by $\Psi$, we obtain the dual claim.
		\item
		Suppose that $\Psi$ is full.
		Then $\mathcal{A}_{\textrm{good}} = \mathcal{A}$.
		By \eqref{lem:thick-good}, $\Psi$ is faithful.
		Its essential image contains $0$ and is closed under isomorphisms and shifts.
		For $A, A^\prime \in \mathcal{A}$, every morphism $\Psi A \to \Psi A^\prime$ is $\Psi(u)$ for some $u\colon A \to A^\prime$.
		Hence, a cone of such a morphism is isomorphic to the image of a cone of $u$.
	\end{enumerate}
\end{proof}

%%%%%%%%%%%%%%%%%%%%%%%%%%%%%%%%%%%%%
\subsubsection{Adjunctions and mates}
\label{subsubsec:conventions-adjunctions}
%%%%%%%%%%%%%%%%%%%%%%%%%%%%%%%%%%%%%

Let $F\colon \mathcal{C} \to \mathcal{D}$ be a functor with a right adjoint $G\colon \mathcal{D} \to \mathcal{C}$.
Denote by $\eta\colon \operatorname{id} \to G \circ F$ the unit and by $\epsilon\colon F \circ G \to \operatorname{id}$ the counit.
For objects $A$ of $\mathcal{C}$ and $B$ of $\mathcal{D}$, the \textbf{adjoint} of a morphism $u\colon F(A) \to B$ is $G(u) \circ \eta_A$, and the adjoint of a morphism $v\colon A \to G(B)$ is $\epsilon_B \circ F(v)$.
These two assignments are mutually inverse bijections which are natural in $A$ and $B$ \cite[\href{https://stacks.math.columbia.edu/tag/0036}{Tag 0036}]{StacksProject}.
Since $\eta_A$ is the adjoint of $\operatorname{id}_{F(A)}$ and $\epsilon_B$ is the adjoint of $\operatorname{id}_{G(B)}$, we obtain the \textbf{triangle identities}
\begin{displaymath}
	\epsilon_{F(A)} \circ F(\eta_A) = \operatorname{id}_{F(A)} \textrm{ and } G(\epsilon_B) \circ \eta_{G(B)} = \operatorname{id}_{G(B)}.
\end{displaymath}
Let $F_2\colon \mathcal{D} \to \mathcal{E}$ be a functor with a right adjoint $G_2$, unit $\eta^{(2)}$, and counit $\epsilon^{(2)}$.
For objects $A$ of $\mathcal{C}$ and $E$ of $\mathcal{E}$, the composite of the adjunction bijections
\begin{displaymath}
	\operatorname{Hom}(F_2(F(A)), E) \to \operatorname{Hom}(F(A), G_2(E)) \to \operatorname{Hom}(A, G(G_2(E)))
\end{displaymath}
is natural in $A$ and $E$.
Hence, $G \circ G_2$ is right adjoint to $F_2 \circ F$.
The unit of this \textbf{composite adjunction} at $A$ is $G(\eta^{(2)}_{F(A)}) \circ \eta_A$, and its counit at $E$ is $\epsilon^{(2)}_E \circ F_2(\epsilon_{G_2(E)})$.
\Cref{lem:preliminaries-mates} is the part of the calculus of mates which we use.
See \cite[\S 7.1]{GuisadoVillalgordo/Lank:2026} for the general formalism.

\begin{lemma}
	\label{lem:preliminaries-mates}
	Let $F\colon \mathcal{C} \to \mathcal{D}$ and $F^\prime\colon \mathcal{C}^\prime \to \mathcal{D}^\prime$ be functors with right adjoints $G$ and $G^\prime$.
	Denote by $\eta$ and $\epsilon$ (resp.\ $\eta^\prime$ and $\epsilon^\prime$) the unit and the counit of the adjunction between $F$ and $G$ (resp.\ $F^\prime$ and $G^\prime$).
	Let $H\colon \mathcal{C} \to \mathcal{C}^\prime$ and $K\colon \mathcal{D} \to \mathcal{D}^\prime$ be functors and $\alpha\colon F^\prime \circ H \to K \circ F$ a natural transformation.
	For an object $B$ of $\mathcal{D}$, set $\beta_B\colon H(G(B)) \to G^\prime(K(B))$ to be the adjoint of $K(\epsilon_B) \circ \alpha_{G(B)}$.
	We call the family $\beta$ of these morphisms the \textbf{mate} of $\alpha$.
	Then the following hold:
	\begin{enumerate}[label=(\arabic*), ref=\arabic*]
		\item\label{lem:preliminaries-mates-natural}
		The morphisms $\beta_B$ form a natural transformation $\beta\colon H \circ G \to G^\prime \circ K$.
		\item\label{lem:preliminaries-mates-counit}
		For every object $B$ of $\mathcal{D}$, we have
		\begin{displaymath}
			\epsilon^\prime_{K(B)} \circ F^\prime(\beta_B) = K(\epsilon_B) \circ \alpha_{G(B)}.
		\end{displaymath}
		\item\label{lem:preliminaries-mates-unit}
		For every object $A$ of $\mathcal{C}$, we have
		\begin{displaymath}
			\beta_{F(A)} \circ H(\eta_A) = G^\prime(\alpha_A) \circ \eta^\prime_{H(A)}.
		\end{displaymath}
		\item\label{lem:preliminaries-mates-equivalence}
		If $H$ and $K$ are equivalences and $\alpha$ is an isomorphism, then $\beta$ is an isomorphism.
	\end{enumerate}
\end{lemma}

\begin{proof}
	By definition, we have
	\begin{equation}
		\label{eq:preliminaries-mates-definition}
		\beta_B = G^\prime(K(\epsilon_B) \circ \alpha_{G(B)}) \circ \eta^\prime_{H(G(B))}.
	\end{equation}

	\begin{enumerate}[label=(\arabic*)]
		\item
		Let $b\colon B \to B^\prime$ be a morphism of $\mathcal{D}$.
		By \eqref{eq:preliminaries-mates-definition} and the naturality of $\epsilon$, $\alpha$, and $\eta^\prime$, we have
		\begin{displaymath}
			\begin{aligned}
				G^\prime(K(b)) \circ \beta_B
				&= G^\prime(K(\epsilon_{B^\prime}) \circ K(F(G(b))) \circ \alpha_{G(B)}) \circ \eta^\prime_{H(G(B))}
				\\&= G^\prime(K(\epsilon_{B^\prime}) \circ \alpha_{G(B^\prime)}) \circ G^\prime(F^\prime(H(G(b)))) \circ \eta^\prime_{H(G(B))}
				\\&= G^\prime(K(\epsilon_{B^\prime}) \circ \alpha_{G(B^\prime)}) \circ \eta^\prime_{H(G(B^\prime))} \circ H(G(b))
				\\&= \beta_{B^\prime} \circ H(G(b)).
			\end{aligned}
		\end{displaymath}

		\item
		The left-hand side is the adjoint of $\beta_B$.
		By the definition of $\beta_B$, this adjoint is the right-hand side.

		\item
		We compare the adjoints $F^\prime(H(A)) \to K(F(A))$ of both sides.
		The adjoint of the right-hand side is $\alpha_A$.
		By \eqref{lem:preliminaries-mates-counit}, the naturality of $\alpha$, and a triangle identity, the adjoint of the left-hand side is
		\begin{displaymath}
			K(\epsilon_{F(A)}) \circ \alpha_{G(F(A))} \circ F^\prime(H(\eta_A)) = K(\epsilon_{F(A)} \circ F(\eta_A)) \circ \alpha_A = \alpha_A.
		\end{displaymath}

		\item
		Let $A$ be an object of $\mathcal{C}$ and $B$ an object of $\mathcal{D}$.
		Consider the composite
		\begin{displaymath}
			\begin{aligned}
				\operatorname{Hom}(A, G(B)) &\to \operatorname{Hom}(F(A), B)
				\\&\to \operatorname{Hom}(K(F(A)), K(B))
				\\&\to \operatorname{Hom}(F^\prime(H(A)), K(B))
				\\&\to \operatorname{Hom}(H(A), G^\prime(K(B)))
			\end{aligned}
		\end{displaymath}
		of the adjunction bijection for $F$, the map induced by $K$, the composition with $\alpha_A$, and the adjunction bijection for $F^\prime$.
		By the naturality of $\alpha$ and of $\eta^\prime$ and by \eqref{eq:preliminaries-mates-definition}, it maps $v\colon A \to G(B)$ to
		\begin{displaymath}
			G^\prime(K(\epsilon_B) \circ K(F(v)) \circ \alpha_A) \circ \eta^\prime_{H(A)} = G^\prime(K(\epsilon_B) \circ \alpha_{G(B)}) \circ \eta^\prime_{H(G(B))} \circ H(v) = \beta_B \circ H(v).
		\end{displaymath}
		Since $K$ is fully faithful and $\alpha_A$ is an isomorphism, the composite is bijective.
		Moreover, $H$ is fully faithful.
		Hence, the composition with $\beta_B$ is a bijection
		\begin{displaymath}
			\operatorname{Hom}(H(A), H(G(B))) \to \operatorname{Hom}(H(A), G^\prime(K(B))).
		\end{displaymath}
		As $H$ is essentially surjective, $\beta_B$ is an isomorphism \cite[\href{https://stacks.math.columbia.edu/tag/001P}{Tag 001P}]{StacksProject}.
	\end{enumerate}
\end{proof}

In \cite[Definition 7.3]{GuisadoVillalgordo/Lank:2026}, $\beta$ is called the right mate of $\alpha$.
For \Cref{lem:preliminaries-mates}\eqref{lem:preliminaries-mates-natural}, \eqref{lem:preliminaries-mates-counit}, and \eqref{lem:preliminaries-mates-unit}, see also \cite[Lemmas 7.2 and 7.4]{GuisadoVillalgordo/Lank:2026}.
For \Cref{lem:preliminaries-mates}\eqref{lem:preliminaries-mates-equivalence}, see also \cite[Lemma 7.11]{GuisadoVillalgordo/Lank:2026}.

%%%%%%%%%%%%%%%%%%%%%%%%%%%%%%%%%%%%%
\subsubsection{Algebraic spaces}
\label{subsubsec:conventions-algebraic-spaces}
%%%%%%%%%%%%%%%%%%%%%%%%%%%%%%%%%%%%%

Recall that a \textbf{Noetherian algebraic space} is an algebraic space which is quasi-compact, quasi-separated, and locally Noetherian \cite[\href{https://stacks.math.columbia.edu/tag/03EA}{Tag 03EA}]{StacksProject}.
An algebraic space is \textbf{over $\mathbb{Q}$} if its structure sheaf is a sheaf of $\mathbb{Q}$-algebras.
Let $f\colon Y \to X$ be a morphism of algebraic spaces.
Write $|X|$ for the topological space of $X$ and $|f|\colon |Y| \to |X|$ for the continuous map induced by $f$.
Points and subsets of $X$ are points and subsets of $|X|$.
By \cite[\href{https://stacks.math.columbia.edu/tag/03BZ}{Tag 03BZ}]{StacksProject}, open subsets of $|X|$ correspond bijectively to open subspaces of $X$.
For a closed subset $T \subseteq |X|$, write $X \setminus T$ for the open subspace with underlying set $|X| \setminus T$.
Given an open subspace $U \subseteq X$, the projection $Y \times_X U \to Y$ is an open immersion onto the open subspace with underlying set $|f|^{-1}(|U|)$ \cite[\href{https://stacks.math.columbia.edu/tag/02YW}{Tags 02YW} and \href{https://stacks.math.columbia.edu/tag/03H4}{03H4}]{StacksProject}.
In particular, $Y \times_X (X \setminus T) = Y \setminus |f|^{-1}(T)$.
Recall that $f$ is \textbf{proper} if it is separated, of finite type, and universally closed \cite[\href{https://stacks.math.columbia.edu/tag/03ZM}{Tag 03ZM}]{StacksProject}.
In this case, $|f|$ is a closed map \cite[\href{https://stacks.math.columbia.edu/tag/03HI}{Tag 03HI}]{StacksProject}.
An algebraic space which is quasi-separated (e.g.\ separated) and of finite type over a Noetherian algebraic space is Noetherian \cite[\href{https://stacks.math.columbia.edu/tag/03HE}{Tags 03HE}, \href{https://stacks.math.columbia.edu/tag/03KK}{03KK}, \href{https://stacks.math.columbia.edu/tag/04ZH}{04ZH}, and \href{https://stacks.math.columbia.edu/tag/04ZK}{04ZK}]{StacksProject}.
A quasi-separated algebraic space is decent \cite[\href{https://stacks.math.columbia.edu/tag/03JX}{Tags 03JX} and \href{https://stacks.math.columbia.edu/tag/03I8}{03I8}]{StacksProject}.
Hence, every point $x$ of a Noetherian algebraic space $X$ can be represented by a monomorphism $\operatorname{Spec}(\kappa(x)) \to X$ from the spectrum of a field.
By \cite[\href{https://stacks.math.columbia.edu/tag/03K4}{Tags 03K4} and \href{https://stacks.math.columbia.edu/tag/0EMW}{0EMW}]{StacksProject}, this monomorphism is unique up to unique isomorphism.
We call $\kappa(x)$ the \textbf{residue field} of $x$.
The \textbf{fiber} of $f$ over $x$ is the algebraic space $Y \times_X \operatorname{Spec}(\kappa(x))$ over $\kappa(x)$.
It is nonempty if, and only if, $x \in |f|(|Y|)$ \cite[\href{https://stacks.math.columbia.edu/tag/03H4}{Tag 03H4}]{StacksProject}.
A \textbf{geometric point} $\overline{x}$ of $X$ lying over $x$ is a morphism from the spectrum of an algebraically closed field to $X$ with image $x$.

%%%%%%%%%%%%%%%%%%%%%%%%%%%%%%%%%%%%%
\subsubsection{Derived categories}
\label{subsubsec:conventions-derived-categories}
%%%%%%%%%%%%%%%%%%%%%%%%%%%%%%%%%%%%%

Let $X$ be an algebraic space.
Modules on $X$ are sheaves of $\mathcal{O}_X$-modules on the small \'{e}tale site $X_{\textrm{\'{e}tale}}$.
An \textbf{ideal} of $\mathcal{O}_X$ is a quasi-coherent submodule of $\mathcal{O}_X$.
We use the same notation when $X$ is a scheme.
Write $D(X)$ for the derived category of complexes of $\mathcal{O}_X$-modules and $\mathcal{H}^i(E)$ for the $i$-th cohomology sheaf of an object $E$ of $D(X)$.
The full subcategory of objects with quasi-coherent cohomology sheaves is $D_{\operatorname{qc}}(X)$ \cite[\href{https://stacks.math.columbia.edu/tag/071X}{Tag 071X}]{StacksProject}.
For an integer $n$, the full subcategory $D^{\leq n}(X)$ (resp.\ $D^{\geq n}(X)$) consists of the objects $E$ with $\mathcal{H}^i(E) = 0$ for $i > n$ (resp.\ $i < n$).
The canonical truncations are $\tau_{\leq n}$ and $\tau_{\geq n}$ \cite[\href{https://stacks.math.columbia.edu/tag/0118}{Tag 0118}]{StacksProject}.

Let $X$ be locally Noetherian.
Denote by $D^-_{\operatorname{coh}}(X)$ (resp.\ $D^b_{\operatorname{coh}}(X)$) the full subcategory of $D_{\operatorname{qc}}(X)$ of objects $E$ such that all $\mathcal{H}^i(E)$ are coherent and vanish for $i \gg 0$ (resp.\ $|i| \gg 0$).
By \cite[\href{https://stacks.math.columbia.edu/tag/07UB}{Tag 07UB}]{StacksProject}, a quasi-coherent module on $X$ is coherent if, and only if, it is of finite type.
Since $\mathcal{O}_X$ is coherent, every ideal of $\mathcal{O}_X$ is coherent \cite[\href{https://stacks.math.columbia.edu/tag/07UB}{Tags 07UB} and \href{https://stacks.math.columbia.edu/tag/07UD}{07UD}]{StacksProject}.
For a Noetherian ring $R$, the category $D^b_{\operatorname{coh}}(R)$ is the full subcategory of $D(R)$ of complexes whose cohomology modules are finitely generated and vanish for $|i| \gg 0$.

Derived functors are written with $\mathbf{L}$ or $\mathbf{R}$.
For a morphism $f\colon Y \to X$ of algebraic spaces, $\mathbf{L}f^\ast\colon D(X) \to D(Y)$ is left adjoint to $\mathbf{R}f_\ast\colon D(Y) \to D(X)$.
The adjunction has unit $\eta$ and counit $\epsilon$.
See \cite[\href{https://stacks.math.columbia.edu/tag/07A6}{Tag 07A6}]{StacksProject}.
Define $\mathbf{R}^if_\ast E := \mathcal{H}^i(\mathbf{R}f_\ast E)$.
Given a morphism $g\colon Z \to Y$, there exist natural isomorphisms $\mathbf{L}g^\ast \circ \mathbf{L}f^\ast \cong \mathbf{L}(f \circ g)^\ast$ and $\mathbf{R}f_\ast \circ \mathbf{R}g_\ast \cong \mathbf{R}(f \circ g)_\ast$ \cite[\href{https://stacks.math.columbia.edu/tag/0D6D}{Tags 0D6D} and \href{https://stacks.math.columbia.edu/tag/0D6E}{0D6E}]{StacksProject}.
By the proof of \cite[\href{https://stacks.math.columbia.edu/tag/0D6E}{Tag 0D6E}]{StacksProject}, the second isomorphism is obtained from the first by uniqueness of adjoints.
That is, $\mathbf{R}f_\ast \circ \mathbf{R}g_\ast \to \mathbf{R}(f \circ g)_\ast$ is the mate of $\mathbf{L}(f \circ g)^\ast \to \mathbf{L}g^\ast \circ \mathbf{L}f^\ast$ with respect to the composite adjunction and the adjunction for $f \circ g$ (see \Cref{subsubsec:conventions-adjunctions}).
Hence, by \Cref{lem:preliminaries-mates}\eqref{lem:preliminaries-mates-unit}, the unit of the adjunction for $f \circ g$ at $M \in D(X)$ is the composite
\begin{equation}
	\label{eq:preliminaries-unit-composite}
	M \to \mathbf{R}f_\ast\mathbf{L}f^\ast M \to \mathbf{R}f_\ast\mathbf{R}g_\ast\mathbf{L}g^\ast\mathbf{L}f^\ast M \cong \mathbf{R}(f \circ g)_\ast\mathbf{L}(f \circ g)^\ast M
\end{equation}
of the unit of $f$, $\mathbf{R}f_\ast$ of the unit of $g$, and these two isomorphisms.
The functors $\mathbf{L}f^\ast$ and $\otimes^{\mathbf{L}}$ preserve $D_{\operatorname{qc}}$.
If $f$ is quasi-compact quasi-separated, then $\mathbf{R}f_\ast$ preserves $D_{\operatorname{qc}}$.
See \cite[\href{https://stacks.math.columbia.edu/tag/08F4}{Tags 08F4}, \href{https://stacks.math.columbia.edu/tag/08F5}{08F5}, and \href{https://stacks.math.columbia.edu/tag/08FA}{08FA}]{StacksProject}.
On quasi-compact quasi-separated algebraic spaces, $\mathbf{L}f^\ast$ and $\mathbf{R}f_\ast$ between the categories $D_{\operatorname{qc}}$ form an adjoint pair of monoidal pseudofunctors \cite[Lemma 2.13]{GuisadoVillalgordo/Lank:2026}.
In particular, the isomorphisms $\mathbf{L}g^\ast \circ \mathbf{L}f^\ast \cong \mathbf{L}(f \circ g)^\ast$ are compatible with composites of three morphisms.
Moreover, for a morphism $f\colon Y \to X$ of such spaces and $E \in D_{\operatorname{qc}}(X)$, the composite
\begin{displaymath}
	\mathbf{L}f^\ast E \cong \mathbf{L}f^\ast(\mathcal{O}_X \otimes^{\mathbf{L}} E) \cong \mathcal{O}_Y \otimes^{\mathbf{L}} \mathbf{L}f^\ast E \cong \mathbf{L}f^\ast E
\end{displaymath}
of the unit isomorphisms of $\otimes^{\mathbf{L}}$, the isomorphism of \cite[\href{https://stacks.math.columbia.edu/tag/07A4}{Tag 07A4}]{StacksProject}, and $\mathbf{L}f^\ast\mathcal{O}_X \cong \mathcal{O}_Y$ is the identity.

The derived functor of global sections is $\mathbf{R}\Gamma(X,-)\colon D(X) \to D(\Gamma(X,\mathcal{O}_X))$ \cite[\href{https://stacks.math.columbia.edu/tag/07A5}{Tag 07A5}]{StacksProject}.
By \cite[\href{https://stacks.math.columbia.edu/tag/070I}{Tag 070I}]{StacksProject}, we have
\begin{displaymath}
	H^i(X, E) := H^i(\mathbf{R}\Gamma(X, E)) = \operatorname{Hom}_{D(X)}(\mathcal{O}_X, E[i]).
\end{displaymath}
The notation $H^i$ is reserved for these modules and for the cohomology modules of a complex over a ring.
For a morphism $f\colon Y \to X$ and $E \in D(Y)$, there are natural isomorphisms
\begin{equation}
	\label{eq:preliminaries-leray}
	\mathbf{R}\Gamma(Y, E) \cong \mathbf{R}\Gamma(X, \mathbf{R}f_\ast E) \qquad (\textrm{resp.\ } H^i(Y, E) \cong H^i(X, \mathbf{R}f_\ast E))
\end{equation}
in $D(\Gamma(X,\mathcal{O}_X))$ (resp.\ of $\Gamma(X,\mathcal{O}_X)$-modules) \cite[\href{https://stacks.math.columbia.edu/tag/0D6H}{Tag 0D6H}]{StacksProject}.

For an \'{e}tale morphism $\varphi\colon U \to X$ of algebraic spaces and $E \in D(X)$, set $E|_U := \mathbf{L}\varphi^\ast E$.
This is the so-called `restriction' to the localized site \cite[\href{https://stacks.math.columbia.edu/tag/04LX}{Tags 04LX} and \href{https://stacks.math.columbia.edu/tag/03G1}{03G1}]{StacksProject}.
In particular, it is exact and $\mathcal{H}^i(E|_U) = \mathcal{H}^i(E)|_U$.
Let $T \subseteq |X|$ be closed.
An object $E$ of $D(X)$ is \textbf{supported in} $T$ if $E|_{X \setminus T} = 0$.
Write $D^b_{\operatorname{coh},T}(X)$ for the full subcategory of $D^b_{\operatorname{coh}}(X)$ of objects supported in $T$.
It is the kernel of an exact functor.
Hence, it is a thick subcategory.

%%%%%%%%%%%%%%%%%%%%%%%%%%%%%%%%%%%%%
\subsubsection{Ideals of the base}
\label{subsubsec:conventions-ideals-of-base}
%%%%%%%%%%%%%%%%%%%%%%%%%%%%%%%%%%%%%

Let $f\colon Y \to \operatorname{Spec}(R)$ be a morphism from an algebraic space to an affine scheme.
Pick an ideal $\mathfrak{a} \subseteq R$ with associated ideal $\widetilde{\mathfrak{a}} \subseteq \mathcal{O}_{\operatorname{Spec}(R)}$ and an $\mathcal{O}_Y$-module $\mathcal{F}$.
Write $\mathfrak{a}\mathcal{F}$ for the image of the morphism $f^\ast\widetilde{\mathfrak{a}} \otimes_{\mathcal{O}_Y} \mathcal{F} \to \mathcal{F}$ induced by $f^\ast\widetilde{\mathfrak{a}} \to \mathcal{O}_Y$ and the multiplication.
This is the submodule of $\mathcal{F}$ generated by the local sections $a s$ with $a \in \mathfrak{a}$ and $s$ a local section of $\mathcal{F}$.
If $\mathfrak{a}$ is generated by $a_1,\ldots,a_n$, then $\mathfrak{a}\mathcal{F} = a_1\mathcal{F} + \cdots + a_n\mathcal{F}$.
The submodule $\mathfrak{a}\mathcal{O}_Y$ of $\mathcal{O}_Y$ is quasi-coherent.
For an ideal $\mathcal{J} \subseteq \mathcal{O}_Y$, we have $\mathfrak{a}\mathcal{J} = (\mathfrak{a}\mathcal{O}_Y) \cdot \mathcal{J}$.
For an algebraic space $Z$, we use the same notation for an ideal of $\Gamma(Z,\mathcal{O}_Z)$ and a module on $Z$ via the canonical morphism $Z \to \operatorname{Spec}(\Gamma(Z,\mathcal{O}_Z))$.

%%%%%%%%%%%%%%%%%%%%%%%%%%%%%%%%%%%%%
\subsection{The small \'{e}tale site}
\label{subsec:preliminaries-small-etale-site}
%%%%%%%%%%%%%%%%%%%%%%%%%%%%%%%%%%%%%

\begin{lemma}
	\label{lem:sites-local}
	Let $X$ be an algebraic space.
	Consider a family $\{\varphi_i\colon U_i \to X\}_{i \in I}$ of \'{e}tale morphisms of algebraic spaces such that $|X| = \cup_{i\in I} |\varphi_i|(|U_i|)$.
	Then the following hold:
	\begin{enumerate}[label=(\arabic*), ref=\arabic*]
		\item\label{lem:sites-local-zero}
		If an object $E$ of $D(X)$ satisfies $E|_{U_i} = 0$ for all $i$, then $E$ is zero.
		If a morphism of $D(X)$ restricts to an isomorphism on every $U_i$, then it is an isomorphism.
		An object $E$ of $D(X)$ lies in $D_{\operatorname{qc}}(X)$ (resp.\ $D^{\leq n}(X)$, $D^{\geq n}(X)$) if, and only if, every $E|_{U_i}$ lies in the corresponding subcategory of $D(U_i)$.
		\item\label{lem:sites-local-coherent}
		If $X$ is locally Noetherian, then an object $E$ of $D_{\operatorname{qc}}(X)$ has coherent cohomology sheaves if, and only if, every $E|_{U_i}$ does.
		\item\label{lem:sites-local-support}
		Let $T \subseteq |X|$ be closed.
		An object $E$ of $D(X)$ is supported in $T$ if, and only if, $E|_{U_i}$ is supported in $|\varphi_i|^{-1}(T)$ for every $i$.
		\item\label{lem:sites-local-functors}
		Let $f\colon Y \to X$ be a morphism of algebraic spaces, $\varphi\colon U \to X$ an \'{e}tale morphism, and $p\colon Y \times_X U \to U$ the projection.
		For $M \in D(Y)$ and $E, F \in D(X)$, there are natural isomorphisms:
		\begin{itemize}
			\item $(\mathbf{R}f_\ast M)|_U \cong \mathbf{R}p_\ast(M|_{Y \times_X U})$;
			\item $(\mathbf{L}f^\ast E)|_{Y \times_X U} \cong \mathbf{L}p^\ast(E|_U)$;
			\item $(E \otimes^{\mathbf{L}} F)|_U \cong E|_U \otimes^{\mathbf{L}} F|_U$.
		\end{itemize}
		\item\label{lem:sites-local-affine}
		If $X$ is quasi-compact, then there exists a surjective \'{e}tale morphism $\operatorname{Spec}(A) \to X$.
		If $X$ is Noetherian, then the ring $A$ of every such morphism is Noetherian.
		In this case, every quasi-compact quasi-separated algebraic space \'{e}tale over $X$ is Noetherian.
	\end{enumerate}
\end{lemma}

\begin{proof}
	\hfill
	\begin{enumerate}[label=(\arabic*), ref=\arabic*]
		\item
		For any scheme $V$ \'{e}tale over $X$, the projections $V \times_X U_i \to V$ are \'{e}tale and jointly surjective \cite[\href{https://stacks.math.columbia.edu/tag/03H4}{Tag 03H4}]{StacksProject}.
		Since $V$ has a covering in $X_{\textrm{\'{e}tale}}$ by schemes which are \'{e}tale over some $U_i$, a sheaf on $X_{\textrm{\'{e}tale}}$ whose restrictions to all $U_i$ are zero is itself zero.
		As $\mathcal{H}^n(E|_{U_i}) = \mathcal{H}^n(E)|_{U_i}$, this gives all claims except the one on $D_{\operatorname{qc}}(X)$.
		By \cite[\href{https://stacks.math.columbia.edu/tag/03M0}{Tag 03M0}]{StacksProject}, quasi-coherence may be checked on the surjective \'{e}tale morphism $\coprod_i U_i \to X$.
		\item
		In the same way, applying \cite[\href{https://stacks.math.columbia.edu/tag/07UB}{Tag 07UB}]{StacksProject} to $\coprod_i V_i \to X$ for surjective \'{e}tale morphisms $V_i \to U_i$ from schemes, we obtain the claim.
		\item
		The spaces $U_i \times_X (X \setminus T) = U_i \setminus |\varphi_i|^{-1}(T)$ are \'{e}tale over $X \setminus T$.
		The images of these spaces cover $|X| \setminus T$.
		Hence, \eqref{lem:sites-local-zero} for $X \setminus T$ gives the claim.
		\item
		The first isomorphism is \cite[\href{https://stacks.math.columbia.edu/tag/08GE}{Tag 08GE}]{StacksProject} and the third is \cite[\href{https://stacks.math.columbia.edu/tag/07A4}{Tag 07A4}]{StacksProject}.
		In the proof of \cite[\href{https://stacks.math.columbia.edu/tag/08GE}{Tag 08GE}]{StacksProject}, both sides of the first isomorphism are computed on a K-injective complex representing $M$, and the identification is functorial in this complex.
		By \cite[\href{https://stacks.math.columbia.edu/tag/070I}{Tag 070I}]{StacksProject}, morphisms of $D(Y)$ are represented by morphisms of such complexes.
		Hence, the first isomorphism is natural in $M$.
		For the second, both sides are the derived pullback of $E$ along $Y \times_X U \to X$.
		\item
		The first claim is \cite[\href{https://stacks.math.columbia.edu/tag/03H6}{Tag 03H6}]{StacksProject}.
		Moreover, an algebraic space \'{e}tale over a locally Noetherian algebraic space is locally Noetherian \cite[\href{https://stacks.math.columbia.edu/tag/06LT}{Tags 06LT} and \href{https://stacks.math.columbia.edu/tag/04ZK}{04ZK}]{StacksProject}.
	\end{enumerate}
\end{proof}

In the literature on schemes, the above constructions are usually stated on the Zariski site.
We discuss its connection with the small \'{e}tale site.
Let $X$ be a scheme.
Write $D(X_{\textrm{Zar}})$ for the derived category of $\mathcal{O}_X$-modules on the topological space of $X$ and $D_{\operatorname{qc}}(X_{\textrm{Zar}})$ for its full subcategory of complexes with quasi-coherent cohomology sheaves.
We denote the structure sheaf of the Zariski site by $\mathcal{O}_{X_{\textrm{Zar}}}$ to distinguish it from $\mathcal{O}_X$ on the small \'{e}tale site.
An \textbf{ideal} of $\mathcal{O}_{X_{\textrm{Zar}}}$ is a quasi-coherent submodule of $\mathcal{O}_{X_{\textrm{Zar}}}$.
If $X$ is locally Noetherian, then every such ideal is coherent because the ideals of a Noetherian ring are finitely generated \cite[\href{https://stacks.math.columbia.edu/tag/01XZ}{Tag 01XZ}]{StacksProject}.
The derived functor of global sections on $D(X_{\textrm{Zar}})$ is $\mathbf{R}\Gamma(X_{\textrm{Zar}}, -)$.
Set
\begin{displaymath}
	H^i(X_{\textrm{Zar}}, E) := H^i(\mathbf{R}\Gamma(X_{\textrm{Zar}}, E)) = \operatorname{Hom}_{D(X_{\textrm{Zar}})}(\mathcal{O}_{X_{\textrm{Zar}}}, E[i]).
\end{displaymath}
For a morphism of schemes $f\colon Y \to X$, the derived functors between $D(X_{\textrm{Zar}})$ and $D(Y_{\textrm{Zar}})$ are written $\mathbf{L}f_{\textrm{Zar}}^\ast$ and $\mathbf{R}f_{\textrm{Zar},\ast}$.
Consider the morphism of ringed topoi
\begin{displaymath}
	\varepsilon_X\colon (\operatorname{Sh}(X_{\textrm{\'{e}tale}}), \mathcal{O}_X) \to (\operatorname{Sh}(X_{\textrm{Zar}}), \mathcal{O}_{X_{\textrm{Zar}}})
\end{displaymath}
whose direct image restricts a sheaf on $X_{\textrm{\'{e}tale}}$ to the open subschemes of $X$ \cite[\href{https://stacks.math.columbia.edu/tag/071P}{Tag 071P}]{StacksProject}.
It is a flat morphism of ringed topoi.
Hence, $\varepsilon_X^\ast$ is exact and $\mathbf{L}\varepsilon_X^\ast = \varepsilon_X^\ast$.
Moreover, $\varepsilon_X^\ast\mathcal{F} = 0$ implies $\mathcal{F} = 0$.
See \cite[\href{https://stacks.math.columbia.edu/tag/08H8}{Tag 08H8}]{StacksProject}.
\Cref{lem:sites-comparison} transfers statements on $D_{\operatorname{qc}}(X_{\textrm{Zar}})$ to $D_{\operatorname{qc}}(X)$ (see also \cite[\href{https://stacks.math.columbia.edu/tag/08GH}{Tag 08GH}]{StacksProject}).

\begin{lemma}
	\label{lem:sites-comparison}
	Let $X$ be a scheme.
	Then the following hold:
	\begin{enumerate}[label=(\arabic*), ref=\arabic*]
		\item\label{lem:sites-comparison-equivalence}
		The functor $\mathbf{L}\varepsilon_X^\ast$ restricts to an equivalence $D_{\operatorname{qc}}(X_{\textrm{Zar}}) \to D_{\operatorname{qc}}(X)$ with quasi-inverse $\mathbf{R}(\varepsilon_X)_\ast$.
		For $E, F \in D(X_{\textrm{Zar}})$, there exist natural isomorphisms
		\begin{displaymath}
			\begin{aligned}
				\mathcal{H}^i(\mathbf{L}\varepsilon_X^\ast E) &\cong \varepsilon_X^\ast\mathcal{H}^i(E),
				\\ \mathbf{L}\varepsilon_X^\ast(E \otimes^{\mathbf{L}} F) &\cong \mathbf{L}\varepsilon_X^\ast E \otimes^{\mathbf{L}} \mathbf{L}\varepsilon_X^\ast F.
			\end{aligned}
		\end{displaymath}
		In particular, $\mathbf{L}\varepsilon_X^\ast$ commutes with the truncations.
		Moreover, for $E \in D_{\operatorname{qc}}(X_{\textrm{Zar}})$, we have
		\begin{displaymath}
			H^i(X_{\textrm{Zar}}, E) \cong H^i(X, \mathbf{L}\varepsilon_X^\ast E).
		\end{displaymath}
		\item\label{lem:sites-comparison-modules}
		The functor $\varepsilon_X^\ast$ is an equivalence from the quasi-coherent modules on $X_{\textrm{Zar}}$ to the quasi-coherent modules on $X$.
		Its quasi-inverse is $(\varepsilon_X)_\ast$.
		For a quasi-coherent module $\mathcal{F}$ on $X_{\textrm{Zar}}$, the value of $\varepsilon_X^\ast\mathcal{F}$ on an \'{e}tale morphism $\varphi\colon U \to X$ from a scheme is $\Gamma(U, \varphi_{\textrm{Zar}}^\ast\mathcal{F})$.
		If $X$ is locally Noetherian, then $\mathbf{L}\varepsilon_X^\ast$ restricts to equivalences between the categories $D^-_{\operatorname{coh}}$ and between the categories $D^b_{\operatorname{coh}}$, and $\mathcal{F}$ is coherent if, and only if, $\varepsilon_X^\ast\mathcal{F}$ is coherent.
		\item\label{lem:sites-comparison-morphisms}
		Let $f\colon Y \to X$ be a morphism of schemes.
		On $D(X_{\textrm{Zar}})$, there exists an isomorphism of functors
		\begin{displaymath}
			\theta\colon \mathbf{L}f^\ast \circ \mathbf{L}\varepsilon_X^\ast \to \mathbf{L}\varepsilon_Y^\ast \circ \mathbf{L}f_{\textrm{Zar}}^\ast.
		\end{displaymath}
		In particular, for a closed subset $T \subseteq |X|$, an object $E$ of $D_{\operatorname{qc}}(X_{\textrm{Zar}})$ vanishes on $X \setminus T$ if, and only if, $\mathbf{L}\varepsilon_X^\ast E$ is supported in $T$.
		If $f$ is quasi-compact quasi-separated, then there exists an isomorphism of functors
		\begin{displaymath}
			\rho\colon \mathbf{L}\varepsilon_X^\ast \circ \mathbf{R}f_{\textrm{Zar},\ast} \to \mathbf{R}f_\ast \circ \mathbf{L}\varepsilon_Y^\ast
		\end{displaymath}
		on $D_{\operatorname{qc}}(Y_{\textrm{Zar}})$ with the following property.
		For every $E \in D_{\operatorname{qc}}(X_{\textrm{Zar}})$, the units $\eta^{\textrm{Zar}}_E\colon E \to \mathbf{R}f_{\textrm{Zar},\ast}\mathbf{L}f_{\textrm{Zar}}^\ast E$ and $\eta_{\mathbf{L}\varepsilon_X^\ast E}\colon \mathbf{L}\varepsilon_X^\ast E \to \mathbf{R}f_\ast\mathbf{L}f^\ast\mathbf{L}\varepsilon_X^\ast E$ satisfy
		\begin{displaymath}
			\rho_{\mathbf{L}f_{\textrm{Zar}}^\ast E} \circ \mathbf{L}\varepsilon_X^\ast(\eta^{\textrm{Zar}}_E) = \mathbf{R}f_\ast(\theta_E) \circ \eta_{\mathbf{L}\varepsilon_X^\ast E}.
		\end{displaymath}
		In particular, $\eta^{\textrm{Zar}}_E$ is an isomorphism if, and only if, $\eta_{\mathbf{L}\varepsilon_X^\ast E}$ is.
		Consequently, $\mathcal{O}_{X_{\textrm{Zar}}} \to \mathbf{R}f_{\textrm{Zar},\ast}\mathcal{O}_{Y_{\textrm{Zar}}}$ is an isomorphism if, and only if, $\mathcal{O}_X \to \mathbf{R}f_\ast\mathcal{O}_Y$ is.
	\end{enumerate}
\end{lemma}

\begin{proof}
	\hfill
	\begin{enumerate}[label=(\arabic*), ref=\arabic*]
		\item
		The equivalence is \cite[\href{https://stacks.math.columbia.edu/tag/071Q}{Tag 071Q}]{StacksProject}.
		The proof of loc.\ cit.\ shows that $\mathbf{R}(\varepsilon_X)_\ast$ is a quasi-inverse.
		Since $\varepsilon_X^\ast$ is exact, $\mathbf{L}\varepsilon_X^\ast$ commutes with cohomology sheaves.
		Hence, it commutes with truncations.
		By \cite[\href{https://stacks.math.columbia.edu/tag/07A4}{Tag 07A4}]{StacksProject}, it commutes with derived tensor products.
		As $\mathbf{L}\varepsilon_X^\ast$ is fully faithful on $D_{\operatorname{qc}}(X_{\textrm{Zar}})$ and $\varepsilon_X^\ast\mathcal{O}_{X_{\textrm{Zar}}} = \mathcal{O}_X$, the last claim follows.
		\item
		For a quasi-coherent module $\mathcal{F}$ on $X_{\textrm{Zar}}$, $\varepsilon_X^\ast\mathcal{F}$ is the sheaf
		\begin{displaymath}
			(\varphi\colon U \to X) \mapsto \Gamma(U, \varphi_{\textrm{Zar}}^\ast\mathcal{F}).
		\end{displaymath}
		Moreover, every quasi-coherent module on $X$ is of this form.
		See \cite[\href{https://stacks.math.columbia.edu/tag/070S}{Tags 070S}, \href{https://stacks.math.columbia.edu/tag/03DT}{03DT}, and \href{https://stacks.math.columbia.edu/tag/03DX}{03DX}]{StacksProject}.
		In particular, the unit $\mathcal{F} \to (\varepsilon_X)_\ast\varepsilon_X^\ast\mathcal{F}$ is an isomorphism.
		Hence, $\varepsilon_X^\ast$ is fully faithful on quasi-coherent modules.
		It is therefore an equivalence.
		If $X$ is locally Noetherian, then $\mathcal{F}$ is coherent if, and only if, $\varepsilon_X^\ast\mathcal{F}$ is coherent \cite[\href{https://stacks.math.columbia.edu/tag/05VG}{Tag 05VG}]{StacksProject}.
		Thus, by \eqref{lem:sites-comparison-equivalence}, the claim on derived categories holds.
		\item
		Let $f_{\textrm{Zar}}$ and $f_{\textrm{\'{e}tale}}$ be the morphisms of ringed topoi induced by $f$ on the two sites.
		Then $f_{\textrm{Zar}} \circ \varepsilon_Y$ and $\varepsilon_X \circ f_{\textrm{\'{e}tale}}$ agree.
		Indeed, both direct images send a sheaf $\mathcal{G}$ on $Y_{\textrm{\'{e}tale}}$ to the sheaf $U \mapsto \mathcal{G}(Y \times_X U)$ on the open subschemes $U$ of $X$.
		The two maps of structure sheaves are induced by $f$.
		By \cite[\href{https://stacks.math.columbia.edu/tag/0D6D}{Tag 0D6D}]{StacksProject}, the derived pullbacks along the two composites agree.
		This gives $\theta$.
		The isomorphism $\theta$ for the open immersion $X \setminus T \to X$ gives
		\begin{displaymath}
			(\mathbf{L}\varepsilon_X^\ast E)|_{X \setminus T} \cong \mathbf{L}\varepsilon_{X \setminus T}^\ast(E|_{X \setminus T}).
		\end{displaymath}
		By \eqref{lem:sites-comparison-equivalence} for $X \setminus T$, $\mathbf{L}\varepsilon_{X \setminus T}^\ast(E|_{X \setminus T})$ is zero if, and only if, $E|_{X \setminus T}$ is zero.

		Suppose that $f$ is quasi-compact quasi-separated.
		By \cite[\href{https://stacks.math.columbia.edu/tag/08DW}{Tags 08DW} and \href{https://stacks.math.columbia.edu/tag/08D5}{08D5}]{StacksProject}, the adjunction between $\mathbf{L}f_{\textrm{Zar}}^\ast$ and $\mathbf{R}f_{\textrm{Zar},\ast}$ restricts to the categories $D_{\operatorname{qc}}$.
		Moreover, the adjunction between $\mathbf{L}f^\ast$ and $\mathbf{R}f_\ast$ on the small \'{e}tale sites restricts to $D_{\operatorname{qc}}$ \cite[\href{https://stacks.math.columbia.edu/tag/08F4}{Tags 08F4} and \href{https://stacks.math.columbia.edu/tag/08FA}{08FA}]{StacksProject}.
		Denote by $\rho$ the mate of $\theta$ with respect to these two adjunctions between the categories $D_{\operatorname{qc}}$.
		By \eqref{lem:sites-comparison-equivalence} and \Cref{lem:preliminaries-mates}\eqref{lem:preliminaries-mates-equivalence}, $\rho$ is an isomorphism of functors.
		By \Cref{lem:preliminaries-mates}\eqref{lem:preliminaries-mates-unit}, the desired identity holds.
		As $\rho$ and $\theta$ are isomorphisms and $\mathbf{L}\varepsilon_X^\ast$ is an equivalence on $D_{\operatorname{qc}}$, $\eta^{\textrm{Zar}}_E$ is an isomorphism if, and only if, $\eta_{\mathbf{L}\varepsilon_X^\ast E}$ is.
		For $E = \mathcal{O}_{X_{\textrm{Zar}}}$, these are the units of the last claim.
	\end{enumerate}
\end{proof}

\begin{lemma}
	\label{lem:sites-affine}
	Let $A$ be a ring.
	Set $X := \operatorname{Spec}(A)$.
	For an $A$-module $M$, denote by $\widetilde{M}$ the associated quasi-coherent module on $X_{\textrm{Zar}}$.
	Then the following hold:
	\begin{enumerate}[label=(\arabic*), ref=\arabic*]
		\item\label{lem:sites-affine-equivalence}
		The functor $M \mapsto \mathbf{L}\varepsilon_X^\ast\widetilde{M}$ induces an equivalence $D(A) \to D_{\operatorname{qc}}(X)$ with quasi-inverse $\mathbf{R}\Gamma(X, -)$.
		Moreover, it is compatible with derived tensor products.
		If $E \in D_{\operatorname{qc}}(X)$ corresponds to $M \in D(A)$, then
		\begin{displaymath}
			H^i(M) \cong H^i(X, E) \cong \Gamma(X, \mathcal{H}^i(E))
			\textrm{ and } \mathcal{H}^i(E) \cong \varepsilon_X^\ast\widetilde{H^i(M)}.
		\end{displaymath}
		In particular, $H^i(X, \mathcal{F}) = 0$ for $i > 0$ and every quasi-coherent $\mathcal{O}_X$-module $\mathcal{F}$.
		\item\label{lem:sites-affine-coherent}
		If $A$ is Noetherian, then under this equivalence $D^b_{\operatorname{coh}}(X)$ corresponds to $D^b_{\operatorname{coh}}(A)$, and $D^-_{\operatorname{coh}}(X)$ to the pseudocoherent complexes.
		\item\label{lem:sites-affine-support}
		Let $I \subseteq A$ be a finitely generated ideal.
		Suppose that $E \in D_{\operatorname{qc}}(X)$ corresponds to $M$.
		Then $E$ is supported in $V(I)$ if, and only if, every element of every $H^i(M)$ is annihilated by a power of $I$.
		If $A$ is a Noetherian local ring with maximal ideal $I$ and $E \in D^b_{\operatorname{coh}}(X)$, then this holds if, and only if, the modules $H^i(M)$ have finite length.
		\item\label{lem:sites-affine-morphism}
		Let $A \to A^\prime$ be a ring homomorphism.
		Denote by $g\colon \operatorname{Spec}(A^\prime) \to \operatorname{Spec}(A)$ the corresponding morphism.
		Under the equivalences of \eqref{lem:sites-affine-equivalence}, $\mathbf{L}g^\ast$ corresponds to $- \otimes^{\mathbf{L}}_A A^\prime$ and $\mathbf{R}g_\ast$ to the restriction of scalars $D(A^\prime) \to D(A)$.
		Moreover, these correspondences identify the unit and the counit of the adjunction between $\mathbf{L}g^\ast$ and $\mathbf{R}g_\ast$ on $D_{\operatorname{qc}}$ with those of the adjunction between $- \otimes^{\mathbf{L}}_A A^\prime$ and the restriction of scalars.
		\item\label{lem:sites-affine-global}
		Let $f\colon Y \to X$ be a quasi-compact quasi-separated morphism from an algebraic space $Y$.
		Pick $E \in D_{\operatorname{qc}}(Y)$.
		Then $\mathbf{R}f_\ast E$ corresponds to $\mathbf{R}\Gamma(Y, E)$, and $H^i(Y, E) \cong \Gamma(X, \mathbf{R}^if_\ast E)$.
	\end{enumerate}
\end{lemma}

\begin{proof}
	\hfill
	\begin{enumerate}[label=(\arabic*), ref=\arabic*]
		\item
		The functor $M \mapsto \widetilde{M}$ is exact, induces an equivalence $D(A) \to D_{\operatorname{qc}}(X_{\textrm{Zar}})$ with quasi-inverse $\mathbf{R}\Gamma(X_{\textrm{Zar}}, -)$, and is compatible with derived tensor products.
		See \cite[Lemmas 22.36 and 22.41]{Gortz/Wedhorn:2023} and \cite[\href{https://stacks.math.columbia.edu/tag/06Z0}{Tags 06Z0} and \href{https://stacks.math.columbia.edu/tag/08DX}{08DX}]{StacksProject}.
		We compose with the equivalence of \Cref{lem:sites-comparison}\eqref{lem:sites-comparison-equivalence}.
		By \cite[\href{https://stacks.math.columbia.edu/tag/0D6H}{Tag 0D6H}]{StacksProject}, its quasi-inverse $\mathbf{R}(\varepsilon_X)_\ast$ satisfies
		\begin{displaymath}
			\mathbf{R}\Gamma(X_{\textrm{Zar}}, -) \circ \mathbf{R}(\varepsilon_X)_\ast \cong \mathbf{R}\Gamma(X, -).
		\end{displaymath}
		This gives an equivalence with quasi-inverse $\mathbf{R}\Gamma(X, -)$.
		Hence, $H^i(M) \cong H^i(X, E)$.
		By exactness, $\mathcal{H}^i(E) \cong \varepsilon_X^\ast\widetilde{H^i(M)}$.
		By \Cref{lem:sites-comparison}\eqref{lem:sites-comparison-modules}, the global sections of the latter module are $H^i(M)$.
		\item
		For an $A$-module $N$, $\widetilde{N}$ is coherent if, and only if, $N$ is finitely generated \cite[\href{https://stacks.math.columbia.edu/tag/01XZ}{Tag 01XZ}]{StacksProject}.
		Hence, we can apply \eqref{lem:sites-affine-equivalence} and \Cref{lem:sites-comparison}\eqref{lem:sites-comparison-modules}.
		Over the Noetherian ring $A$, a complex is pseudocoherent if, and only if, it is bounded above with finitely generated cohomology modules \cite[\href{https://stacks.math.columbia.edu/tag/066E}{Tag 066E}]{StacksProject}.
		\item
		Write $I = (x_1, \ldots, x_q)$.
		The open subscheme $X \setminus V(I)$ is covered by the open subschemes $\operatorname{Spec}(A_{x_j})$.
		By \Cref{lem:sites-comparison}\eqref{lem:sites-comparison-morphisms}, the restriction of $\mathcal{H}^i(E) \cong \varepsilon_X^\ast\widetilde{H^i(M)}$ to $\operatorname{Spec}(A_{x_j})$ is zero if, and only if, $H^i(M)_{x_j} = 0$.
		Hence, by \Cref{lem:sites-local}\eqref{lem:sites-local-zero}, $E$ is supported in $V(I)$ if, and only if, $H^i(M)_{x_j} = 0$ for all $i$ and $j$.
		That is, every element of $H^i(M)$ is annihilated by a power of each $x_j$, or equivalently by a power of $I$.
		If $A$ is Noetherian local with maximal ideal $I$, then a finitely generated $A$-module $N$ satisfies $N_{x_j} = 0$ for all $j$ if, and only if, its support is contained in the closed point.
		In other words, this is the case if, and only if, it has finite length \cite[\href{https://stacks.math.columbia.edu/tag/00L5}{Tag 00L5}]{StacksProject}.
		\item
		On the Zariski sites, $\mathbf{L}g_{\textrm{Zar}}^\ast$ corresponds to $- \otimes^{\mathbf{L}}_A A^\prime$ \cite[\href{https://stacks.math.columbia.edu/tag/08DW}{Tag 08DW}]{StacksProject}.
		Hence, \Cref{lem:sites-comparison}\eqref{lem:sites-comparison-morphisms} gives the claim on $\mathbf{L}g^\ast$.
		Moreover, $\mathbf{R}g_\ast$ on $D_{\operatorname{qc}}$ and restriction of scalars are right adjoint to $\mathbf{L}g^\ast$ and to $- \otimes^{\mathbf{L}}_A A^\prime$.
		Hence, by \Cref{lem:preliminaries-mates}\eqref{lem:preliminaries-mates-equivalence}, the mate of the isomorphism for $\mathbf{L}g^\ast$ is an isomorphism for $\mathbf{R}g_\ast$.
		By \Cref{lem:preliminaries-mates}\eqref{lem:preliminaries-mates-counit} and \eqref{lem:preliminaries-mates-unit}, the units and the counits correspond to each other under these two isomorphisms.
		\item
		The object $\mathbf{R}f_\ast E$ lies in $D_{\operatorname{qc}}(X)$.
		By \eqref{lem:sites-affine-equivalence} and \eqref{eq:preliminaries-leray}, it corresponds to $\mathbf{R}\Gamma(X, \mathbf{R}f_\ast E) \cong \mathbf{R}\Gamma(Y, E)$.
		Hence, by \eqref{lem:sites-affine-equivalence}, the last claim holds.
	\end{enumerate}
\end{proof}

%%%%%%%%%%%%%%%%%%%%%%%%%%%%%%%%%%%%%
\subsection{Proper morphisms with $\mathcal{O}_X \cong \mathbf{R}f_\ast\mathcal{O}_Y$}
\label{subsec:preliminaries-proper-morphisms}
%%%%%%%%%%%%%%%%%%%%%%%%%%%%%%%%%%%%%

\begin{definition}
	\label{def:unit-condition}
	Let $f\colon Y \to X$ be a proper morphism of Noetherian algebraic spaces.
	We say that $f$ \textbf{satisfies $\mathcal{O}_X \cong \mathbf{R}f_\ast\mathcal{O}_Y$} if the unit $\mathcal{O}_X \to \mathbf{R}f_\ast\mathcal{O}_Y$ is an isomorphism, i.e.\ if $\mathcal{O}_X \to f_\ast\mathcal{O}_Y$ is an isomorphism and $\mathbf{R}^i f_\ast\mathcal{O}_Y = 0$ for all $i > 0$.
\end{definition}

\begin{remark}
	Let $f\colon Y \to X$ be a proper morphism of Noetherian algebraic spaces.
	If there exists an isomorphism $\mathcal{O}_X \cong \mathbf{R}f_\ast\mathcal{O}_Y$ in $D(X)$, then it need not be the unit of the adjunction between $\mathbf{L}f^\ast$ and $\mathbf{R}f_\ast$.
	Nevertheless, the unit is then an isomorphism.
	Indeed, the given isomorphism yields $\mathbf{R}^i f_\ast\mathcal{O}_Y = 0$ for all $i > 0$ and an $\mathcal{O}_X$-linear isomorphism $\psi\colon f_\ast\mathcal{O}_Y \to \mathcal{O}_X$.
	Denote by $f^\sharp\colon \mathcal{O}_X \to f_\ast\mathcal{O}_Y$ the map of structure sheaves and by $1_X$ and $1_Y$ the unit sections of $\mathcal{O}_X$ and $f_\ast\mathcal{O}_Y$.
	Set $e := \psi^{-1}(1_X)$, $u := \psi(1_Y)$, and $w := \psi(e^2)$.
	Since $\psi$ is injective and $\mathcal{O}_X$-linear, we have $f^\sharp(u) e = 1_Y$ and $e^2 = f^\sharp(w) e$.
	Hence, $e = f^\sharp(u) e^2 = f^\sharp(u w) e$.
	Applying $\psi$ gives $u w = 1_X$.
	Thus, $\psi \circ f^\sharp$ is the multiplication by the invertible section $u$.
	Consequently, $f^\sharp$ is an isomorphism.
	By \Cref{def:unit-condition}, so is the unit.
\end{remark}

\begin{lemma}
	\label{lem:basic}
	Let $f\colon Y \to X$ be a proper morphism of Noetherian algebraic spaces.
	Suppose that $T \subseteq |X|$ is a closed subset.
	Then the following hold:
	\begin{enumerate}[label=(\arabic*), ref=\arabic*]
		\item\label{lem:basic-r}
		There exists an integer $r \geq 0$ such that $\mathbf{R}f_\ast$ maps $D^{\leq 0}_{\operatorname{qc}}(Y)$ into $D^{\leq r}_{\operatorname{qc}}(X)$.
		\item\label{lem:basic-coh}
		The functor $\mathbf{R}f_\ast$ maps $D^-_{\operatorname{coh}}(Y)$ into $D^-_{\operatorname{coh}}(X)$ and $D^b_{\operatorname{coh}}(Y)$ into $D^b_{\operatorname{coh}}(X)$.
		It maps objects supported in $|f|^{-1}(T)$ to objects supported in $T$.
		In particular, $D^b_{\operatorname{coh},|f|^{-1}(T)}(Y)$ is mapped into $D^b_{\operatorname{coh},T}(X)$.
		\item\label{lem:basic-pullback}
		The functor $\mathbf{L}f^\ast$ maps $D^-_{\operatorname{coh}}(X)$ into $D^-_{\operatorname{coh}}(Y)$ and objects supported in $T$ to objects supported in $|f|^{-1}(T)$.
		\item\label{lem:basic-projection}
		For $F \in D_{\operatorname{qc}}(Y)$ and $E \in D_{\operatorname{qc}}(X)$, the projection morphism
		\begin{displaymath}
			\mathbf{R}f_\ast F \otimes^{\mathbf{L}} E \to \mathbf{R}f_\ast(F \otimes^{\mathbf{L}} \mathbf{L}f^\ast E)
		\end{displaymath}
		is an isomorphism.
		\item\label{lem:basic-unit}
		Suppose that $f$ satisfies $\mathcal{O}_X \cong \mathbf{R}f_\ast\mathcal{O}_Y$.
		Then the unit $\eta_E\colon E \to \mathbf{R}f_\ast\mathbf{L}f^\ast E$ is an isomorphism for every $E \in D_{\operatorname{qc}}(X)$.
		Moreover, $f$ is surjective.
		\item\label{lem:basic-factor}
		Suppose that $f$ satisfies $\mathcal{O}_X \cong \mathbf{R}f_\ast\mathcal{O}_Y$.
		Let $B \in D^-_{\operatorname{coh}}(Y)$.
		Consider a distinguished triangle
		\begin{displaymath}
			\mathbf{L}f^\ast\mathbf{R}f_\ast B \xrightarrow{\epsilon_B} B \to C_B \to \mathbf{L}f^\ast\mathbf{R}f_\ast B[1].
		\end{displaymath}
		Then $C_B \in D^-_{\operatorname{coh}}(Y)$ and $\mathbf{R}f_\ast C_B = 0$.
		Moreover, if $B$ is supported in $|f|^{-1}(T)$, then so is $C_B$.
		Furthermore, every morphism $\alpha\colon B \to D$ in $D(Y)$ with $\mathbf{R}f_\ast(\alpha) = 0$ factors through $B \to C_B$.
	\end{enumerate}
\end{lemma}

\begin{proof}
	The functors $\mathbf{R}f_\ast$ and $\mathbf{L}f^\ast$ commute with restriction to $X \setminus T$ and to $Y \times_X (X \setminus T) = Y \setminus |f|^{-1}(T)$.
	See \Cref{lem:sites-local}\eqref{lem:sites-local-functors} and \Cref{subsubsec:conventions-algebraic-spaces}.
	Hence, the claims on supports in \eqref{lem:basic-coh} and \eqref{lem:basic-pullback} follow.

	\begin{enumerate}[label=(\arabic*)]
		\item
		This is \cite[\href{https://stacks.math.columbia.edu/tag/08FA}{Tag 08FA}]{StacksProject}.
		Indeed, $f$ is quasi-compact quasi-separated and $X$ is quasi-compact.

		\item
		The support of a coherent $\mathcal{O}_Y$-module is closed \cite[\href{https://stacks.math.columbia.edu/tag/07TZ}{Tag 07TZ}]{StacksProject}.
		Hence, it is proper over $X$ (see \cite[\href{https://stacks.math.columbia.edu/tag/0CZD}{Tag 0CZD}]{StacksProject}).
		It follows that $\mathbf{R}f_\ast$ maps $D^b_{\operatorname{coh}}(Y)$ into $D^b_{\operatorname{coh}}(X)$ \cite[\href{https://stacks.math.columbia.edu/tag/08GK}{Tag 08GK}]{StacksProject}.
		Choose $B \in D^-_{\operatorname{coh}}(Y)$ and $i \in \mathbb{Z}$.
		By \eqref{lem:basic-r}, $\mathbf{R}f_\ast B$ is bounded above and $\mathbf{R}f_\ast\tau_{\leq i-r-1}B \in D^{\leq i-1}(X)$.
		Hence, $\mathcal{H}^i(\mathbf{R}f_\ast B) \cong \mathcal{H}^i(\mathbf{R}f_\ast \tau_{\geq i-r}B)$.
		This module is coherent because $\tau_{\geq i-r}B \in D^b_{\operatorname{coh}}(Y)$.

		\item
		Recall that on a Noetherian algebraic space the objects of $D^-_{\operatorname{coh}}$ are the pseudocoherent objects \cite[\href{https://stacks.math.columbia.edu/tag/08IK}{Tag 08IK}]{StacksProject}.
		In general, $\mathbf{L}f^\ast$ preserves pseudocoherence \cite[\href{https://stacks.math.columbia.edu/tag/08H4}{Tag 08H4}]{StacksProject}.
		Hence, the desired claim follows.

		\item
		This is \cite[\href{https://stacks.math.columbia.edu/tag/08IN}{Tag 08IN}]{StacksProject}.
		Here the projection morphism is the adjoint of
		\begin{displaymath}
			\mathbf{L}f^\ast(\mathbf{R}f_\ast F \otimes^{\mathbf{L}} E) \cong \mathbf{L}f^\ast\mathbf{R}f_\ast F \otimes^{\mathbf{L}} \mathbf{L}f^\ast E \xrightarrow{\epsilon_F \otimes^{\mathbf{L}} \operatorname{id}} F \otimes^{\mathbf{L}} \mathbf{L}f^\ast E.
		\end{displaymath}

		\item
		For $E \in D_{\operatorname{qc}}(X)$, we may work with the composite
		\begin{displaymath}
			E \cong \mathcal{O}_X \otimes^{\mathbf{L}} E \xrightarrow{\eta_{\mathcal{O}_X} \otimes^{\mathbf{L}} \operatorname{id}} \mathbf{R}f_\ast\mathcal{O}_Y \otimes^{\mathbf{L}} E \to \mathbf{R}f_\ast(\mathcal{O}_Y \otimes^{\mathbf{L}} \mathbf{L}f^\ast E) \cong \mathbf{R}f_\ast\mathbf{L}f^\ast E.
		\end{displaymath}
		By \eqref{lem:basic-projection}, a triangle identity, and \Cref{subsubsec:conventions-derived-categories}, its adjoint is
		\begin{displaymath}
			(\epsilon_{\mathcal{O}_Y} \circ \mathbf{L}f^\ast(\eta_{\mathcal{O}_X})) \otimes^{\mathbf{L}} \operatorname{id}_{\mathbf{L}f^\ast E} = \operatorname{id}_{\mathbf{L}f^\ast E}.
		\end{displaymath}
		Hence, the composite above is $\eta_E$.
		By hypothesis and \eqref{lem:basic-projection}, its two arrows not labelled $\cong$ are isomorphisms.
		Suppose $U$ is the open subspace of $X$ with underlying set the complement of the closed set $|f|(|Y|)$.
		Then $Y \times_X U = \emptyset$.
		Hence, $\mathcal{O}_U \cong (\mathbf{R}f_\ast\mathcal{O}_Y)|_U = 0$.
		Thus, $U = \emptyset$.

		\item
		By \eqref{lem:basic-coh} and \eqref{lem:basic-pullback}, $C_B$ lies in $D^-_{\operatorname{coh}}(Y)$.
		For the same reason, if $B$ is supported in $|f|^{-1}(T)$, then so is $C_B$.
		By a triangle identity, we have $\mathbf{R}f_\ast(\epsilon_B) \circ \eta_{\mathbf{R}f_\ast B} = \operatorname{id}$.
		Moreover, by \eqref{lem:basic-unit}, $\eta_{\mathbf{R}f_\ast B}$ is an isomorphism.
		Hence, $\mathbf{R}f_\ast(\epsilon_B)$ is an isomorphism, and $\mathbf{R}f_\ast C_B = 0$.
		Let $\alpha\colon B \to D$ satisfy $\mathbf{R}f_\ast(\alpha) = 0$.
		The adjoint of $\alpha \circ \epsilon_B$ is
		\begin{displaymath}
			\mathbf{R}f_\ast(\alpha) \circ \mathbf{R}f_\ast(\epsilon_B) \circ \eta_{\mathbf{R}f_\ast B} = 0.
		\end{displaymath}
		Hence, $\alpha \circ \epsilon_B = 0$, and $\alpha$ factors through $B \to C_B$.
	\end{enumerate}
\end{proof}

\begin{lemma}
	\label{lem:preliminaries-flat-pullback}
	Let $g\colon X^\prime \to X$ be a flat morphism of algebraic spaces.
	Then the following hold:
	\begin{enumerate}[label=(\arabic*), ref=\arabic*]
		\item\label{lem:preliminaries-flat-pullback-exact}
		The functor $g^\ast$ is exact on quasi-coherent modules, and $\mathbf{L}g^\ast\mathcal{F} = g^\ast\mathcal{F}$ for a quasi-coherent $\mathcal{O}_X$-module $\mathcal{F}$.
		For $E \in D_{\operatorname{qc}}(X)$, we have $\mathcal{H}^i(\mathbf{L}g^\ast E) \cong g^\ast\mathcal{H}^i(E)$ for all $i$.
		In particular, $\mathbf{L}g^\ast$ maps $D^{\leq n}_{\operatorname{qc}}(X)$ into $D^{\leq n}_{\operatorname{qc}}(X^\prime)$ and $D^{\geq n}_{\operatorname{qc}}(X)$ into $D^{\geq n}_{\operatorname{qc}}(X^\prime)$ for every $n$.
		\item\label{lem:preliminaries-flat-pullback-coh}
		If $X$ and $X^\prime$ are locally Noetherian, then $g^\ast$ maps coherent modules to coherent modules.
		In particular, $\mathbf{L}g^\ast$ maps $D^-_{\operatorname{coh}}(X)$ into $D^-_{\operatorname{coh}}(X^\prime)$ and $D^b_{\operatorname{coh},T}(X)$ into $D^b_{\operatorname{coh},|g|^{-1}(T)}(X^\prime)$ for every closed subset $T \subseteq |X|$.
	\end{enumerate}
\end{lemma}

\begin{proof}
	\hfill
	\begin{enumerate}[label=(\arabic*)]
		\item
		By \cite[\href{https://stacks.math.columbia.edu/tag/073C}{Tag 073C}]{StacksProject}, the morphism of ringed sites $(X^\prime_{\textrm{\'{e}tale}}, \mathcal{O}_{X^\prime}) \to (X_{\textrm{\'{e}tale}}, \mathcal{O}_X)$ induced by $g$ is flat.
		Moreover, $g^\ast$ is exact on $\mathcal{O}_X$-modules \cite[\href{https://stacks.math.columbia.edu/tag/04JC}{Tag 04JC}]{StacksProject}.
		Hence, $\mathbf{L}g^\ast$ is computed by applying $g^\ast$ termwise, and it commutes with taking cohomology sheaves.

		\item
		Recall that on a locally Noetherian algebraic space the coherent modules are the modules of finite presentation \cite[\href{https://stacks.math.columbia.edu/tag/07UB}{Tag 07UB}]{StacksProject}.
		The functor $g^\ast$ preserves modules of finite presentation \cite[\href{https://stacks.math.columbia.edu/tag/03DO}{Tag 03DO}]{StacksProject}.
		Together with \eqref{lem:preliminaries-flat-pullback-exact}, this gives the claims on $D^-_{\operatorname{coh}}$ and $D^b_{\operatorname{coh}}$.
		Moreover, $\mathbf{L}g^\ast$ commutes with restriction to $X \setminus T$ and to $X^\prime \times_X (X \setminus T) = X^\prime \setminus |g|^{-1}(T)$.
		See \Cref{lem:sites-local}\eqref{lem:sites-local-functors} and \Cref{subsubsec:conventions-algebraic-spaces}.
		Hence, supports are preserved.
	\end{enumerate}
\end{proof}

\begin{lemma}
	\label{lem:preliminaries-flat-base-change}
	Let $f\colon Y \to X$ be a quasi-compact quasi-separated morphism of algebraic spaces and $g\colon X^\prime \to X$ a morphism of algebraic spaces.
	Suppose that $f$ or $g$ is flat.
	Denote by $p\colon Y \times_X X^\prime \to X^\prime$ and $q\colon Y \times_X X^\prime \to Y$ the projections.
	For $M \in D(X)$, set $c_M\colon \mathbf{L}p^\ast\mathbf{L}g^\ast M \to \mathbf{L}q^\ast\mathbf{L}f^\ast M$ to be the natural isomorphism (see \Cref{subsubsec:conventions-derived-categories}).
	Moreover, for $E \in D(Y)$, set the \textbf{base change morphism}
	\begin{displaymath}
		\beta_E\colon \mathbf{L}g^\ast\mathbf{R}f_\ast E \to \mathbf{R}p_\ast\mathbf{L}q^\ast E
	\end{displaymath}
	to be the adjoint of $\mathbf{L}q^\ast(\epsilon_E) \circ c_{\mathbf{R}f_\ast E}$.
	Here $\epsilon$ is the counit of the adjunction for $f$.
	That is, $\beta$ is the mate of $c$ in the sense of \Cref{lem:preliminaries-mates}.
	Then the following hold:
	\begin{enumerate}[label=(\arabic*), ref=\arabic*]
		\item\label{lem:preliminaries-flat-base-change-iso}
		The morphisms $\beta_E$ are natural in $E \in D(Y)$.
		Moreover, $\beta_E$ is an isomorphism for every $E \in D_{\operatorname{qc}}(Y)$.
		\item\label{lem:preliminaries-flat-base-change-unit}
		Denote by $\eta$ and $\eta^\prime$ the units of the adjunctions for $f$ and $p$.
		For every $M \in D(X)$, we have
		\begin{displaymath}
			\beta_{\mathbf{L}f^\ast M} \circ \mathbf{L}g^\ast(\eta_M) = \mathbf{R}p_\ast(c_M) \circ \eta^\prime_{\mathbf{L}g^\ast M}.
		\end{displaymath}
		In particular, the unit $\mathcal{O}_{X^\prime} \to \mathbf{R}p_\ast\mathcal{O}_{Y \times_X X^\prime}$ of $p$ is the composite of $\mathbf{L}g^\ast(\eta_{\mathcal{O}_X})$ with $\beta_{\mathcal{O}_Y}$.
		\item\label{lem:preliminaries-flat-base-change-proper}
		Suppose that $f$ is a proper morphism of Noetherian algebraic spaces, $X^\prime$ is a Noetherian algebraic space, and $g$ is flat.
		Then $p$ is a proper morphism of Noetherian algebraic spaces.
		Moreover, if $f$ satisfies $\mathcal{O}_X \cong \mathbf{R}f_\ast\mathcal{O}_Y$, then $p$ satisfies $\mathcal{O}_{X^\prime} \cong \mathbf{R}p_\ast\mathcal{O}_{Y \times_X X^\prime}$.
	\end{enumerate}
\end{lemma}

\begin{proof}
	\hfill
	\begin{enumerate}[label=(\arabic*)]
		\item
		By \Cref{lem:preliminaries-mates}\eqref{lem:preliminaries-mates-natural}, $\beta_E$ is natural in $E$.
		A flat morphism of algebraic spaces induces flat homomorphisms of \'{e}tale local rings \cite[\href{https://stacks.math.columbia.edu/tag/04NG}{Tag 04NG}]{StacksProject}.
		Hence, $Y$ and $X^\prime$ are Tor independent over $X$ \cite[\href{https://stacks.math.columbia.edu/tag/08IP}{Tag 08IP}]{StacksProject}.
		Thus, $\beta_E$ is an isomorphism \cite[\href{https://stacks.math.columbia.edu/tag/08IR}{Tag 08IR}]{StacksProject}.

		\item
		By \Cref{lem:preliminaries-mates}\eqref{lem:preliminaries-mates-unit} for $\alpha = c$, the identity holds.
		For $M = \mathcal{O}_X$, all four pullbacks of $M$ are the structure sheaves, and $c_M$ is the identity.

		\item
		Recall that properness is stable under base change.
		Hence, $Y \times_X X^\prime$ is Noetherian.
		Thus, by \eqref{lem:preliminaries-flat-base-change-unit} and \eqref{lem:preliminaries-flat-base-change-iso}, the claim on units follows.
	\end{enumerate}
\end{proof}

\begin{definition}
	\label{def:supported-functor}
	Let $f\colon Y \to X$ be a proper morphism of Noetherian algebraic spaces.
	Suppose $T \subseteq |X|$ is a closed subset.
	\begin{enumerate}[label=(\arabic*), ref=\arabic*]
		\item\label{def:supported-functor-kernel}
		The objects $B$ of $D^b_{\operatorname{coh},|f|^{-1}(T)}(Y)$ satisfying $\mathbf{R}f_\ast B \cong 0$ form a thick subcategory $\ker(\mathbf{R}f_\ast) \cap D^b_{\operatorname{coh},|f|^{-1}(T)}(Y)$.
		Denote by
		\begin{displaymath}
			D^b_{\operatorname{coh},|f|^{-1}(T)}(Y)/\ker(\mathbf{R}f_\ast) := D^b_{\operatorname{coh},|f|^{-1}(T)}(Y)/(\ker(\mathbf{R}f_\ast) \cap D^b_{\operatorname{coh},|f|^{-1}(T)}(Y))
		\end{displaymath}
		the Verdier quotient.
		\item\label{def:supported-functor-phi}
		By \Cref{lem:basic}\eqref{lem:basic-coh} and \Cref{lem:preliminaries-verdier}\eqref{lem:preliminaries-verdier-universal}, $\mathbf{R}f_\ast$ induces an exact functor
		\begin{displaymath}
			\Phi^T_f\colon D^b_{\operatorname{coh},|f|^{-1}(T)}(Y)/\ker(\mathbf{R}f_\ast) \to D^b_{\operatorname{coh},T}(X)
		\end{displaymath}
		whose composite with the quotient functor is $\mathbf{R}f_\ast$.
		Set $\Phi_f := \Phi^{|X|}_f$.
		\item\label{def:supported-functor-point}
		Let $x \in |X|$ and $\overline{x}$ a geometric point lying over $x$.
		Then $\mathcal{O}_{X,\overline{x}}$ is a Noetherian local ring and the morphism $c\colon \operatorname{Spec}(\mathcal{O}_{X,\overline{x}}) \to X$ of \Cref{lem:preliminaries-etale-local-ring}\eqref{lem:preliminaries-etale-local-ring-flat} is flat.
		By \Cref{lem:preliminaries-flat-base-change}\eqref{lem:preliminaries-flat-base-change-proper}, the projection
		\begin{displaymath}
			Y \times_X \operatorname{Spec}(\mathcal{O}_{X,\overline{x}}) \to \operatorname{Spec}(\mathcal{O}_{X,\overline{x}})
		\end{displaymath}
		is a proper morphism of Noetherian algebraic spaces.
		Moreover, if $f$ satisfies the condition of \Cref{def:unit-condition}, then so does this projection.
		Hence, the functor of \eqref{def:supported-functor-phi} is defined for this projection and the closed point of $\operatorname{Spec}(\mathcal{O}_{X,\overline{x}})$.
		If $X$ is a scheme, the same holds for the projection $Y \times_X \operatorname{Spec}(\mathcal{O}_{X,x}) \to \operatorname{Spec}(\mathcal{O}_{X,x})$.
	\end{enumerate}
\end{definition}

\begin{lemma}
	\label{lem:preliminaries-phi-conservative}
	In the situation of \Cref{def:supported-functor}, $\Phi^T_f$ kills no nonzero object.
	Hence, it reflects isomorphisms.
	Moreover, if it is full, then it is fully faithful.
\end{lemma}

\begin{proof}
	Let $B \in D^b_{\operatorname{coh},|f|^{-1}(T)}(Y)$ satisfy $\mathbf{R}f_\ast B \cong 0$.
	Then $B$ lies in the kernel.
	Hence, its image in the quotient is zero (see \Cref{lem:preliminaries-verdier}\eqref{lem:preliminaries-verdier-object}).
	Thus, by \Cref{lem:thick}, the claim holds.
\end{proof}

For schemes, these notions may equally be formed on the Zariski sites.
Indeed, let $p\colon S^\prime \to S$ be a proper morphism of Noetherian schemes.
By \Cref{lem:sites-comparison}\eqref{lem:sites-comparison-morphisms}, it satisfies $\mathcal{O}_S \cong \mathbf{R}p_\ast\mathcal{O}_{S^\prime}$ if, and only if, the unit $\mathcal{O}_{S_{\textrm{Zar}}} \to \mathbf{R}p_{\textrm{Zar},\ast}\mathcal{O}_{S^\prime_{\textrm{Zar}}}$ is an isomorphism.

\begin{lemma}
	\label{lem:spaces-unit-sites}
	Let $p\colon S^\prime \to S$ be a proper morphism of Noetherian schemes and $T \subseteq |S|$ a closed subset.
	Denote by $\mathcal{A}_{\textrm{Zar}}$ the full subcategory of $D_{\operatorname{qc}}(S^\prime_{\textrm{Zar}})$ of bounded complexes with coherent cohomology sheaves which vanish on $S^\prime \setminus |p|^{-1}(T)$.
	Likewise, denote by $\mathcal{B}_{\textrm{Zar}}$ the full subcategory of $D_{\operatorname{qc}}(S_{\textrm{Zar}})$ of bounded complexes with coherent cohomology sheaves which vanish on $S \setminus T$.
	Then $\mathbf{R}p_{\textrm{Zar},\ast}$ induces an exact functor from the Verdier quotient of $\mathcal{A}_{\textrm{Zar}}$ by its objects $B$ with $\mathbf{R}p_{\textrm{Zar},\ast}B = 0$ to $\mathcal{B}_{\textrm{Zar}}$.
	This functor is full, faithful, essentially surjective, or has dense image (see \Cref{def:dense}) if, and only if, $\Phi^T_p$ has the same property.
\end{lemma}

\begin{proof}
	By \Cref{lem:sites-comparison}, $\mathbf{L}\varepsilon_{S^\prime}^\ast$ and $\mathbf{L}\varepsilon_S^\ast$ restrict to equivalences of $\mathcal{A}_{\textrm{Zar}}$ and $\mathcal{B}_{\textrm{Zar}}$ with $D^b_{\operatorname{coh},|p|^{-1}(T)}(S^\prime)$ and $D^b_{\operatorname{coh},T}(S)$.
	By \Cref{lem:sites-comparison}\eqref{lem:sites-comparison-morphisms} for $p$, the morphism of functors $\rho$ is an isomorphism.
	Hence, by \Cref{lem:basic}\eqref{lem:basic-coh}, $\mathbf{R}p_{\textrm{Zar},\ast}$ maps $\mathcal{A}_{\textrm{Zar}}$ into $\mathcal{B}_{\textrm{Zar}}$.
	It also follows that $\mathbf{L}\varepsilon_{S^\prime}^\ast$ and $\mathbf{R}(\varepsilon_{S^\prime})_\ast$ preserve the kernels of the direct images.
	Consequently, all three induce exact functors of the Verdier quotients (see \Cref{lem:preliminaries-verdier}\eqref{lem:preliminaries-verdier-universal}).
	By \Cref{lem:preliminaries-verdier}\eqref{lem:preliminaries-verdier-natural}, natural isomorphisms descend to the Verdier quotients.
	In particular, the functors induced by $\mathbf{L}\varepsilon_{S^\prime}^\ast$ and $\mathbf{R}(\varepsilon_{S^\prime})_\ast$ are quasi-inverse.
	Thus, $\rho$ identifies the functor induced by $\mathbf{R}p_{\textrm{Zar},\ast}$ with $\Phi^T_p$.
	Note that the four properties are invariant under equivalences and isomorphisms of functors.
	This completes the proof.
\end{proof}

%%%%%%%%%%%%%%%%%%%%%%%%%%%%%%%%%%%%%
\subsection{Flat base change of morphisms and limit arguments}
\label{subsec:preliminaries-flat-base-change-limits}
%%%%%%%%%%%%%%%%%%%%%%%%%%%%%%%%%%%%%

Let $Y$ be an algebraic space.
An object of $D(Y)$ is \textbf{perfect} if, locally on $Y_{\textrm{\'{e}tale}}$, it is represented by a bounded complex of direct summands of finite free modules \cite[\href{https://stacks.math.columbia.edu/tag/08G5}{Tag 08G5}]{StacksProject}.
Suppose that $Y \to \operatorname{Spec}(R)$ is a morphism to the spectrum of a ring.
Then each $r \in R$ defines an endomorphism $r \cdot \operatorname{id}_E$ of every object $E$ of $D(Y)$.
This endomorphism is natural in $E$.
Hence, the groups of morphisms of $D(Y)$ are $R$-modules, and composition is $R$-bilinear.
Moreover, the functors $- \otimes^{\mathbf{L}} C$ for $C \in D(Y)$ are $R$-linear.
The same holds for $\mathbf{L}g^\ast$ and $\mathbf{R}g_\ast$ for a morphism $g$ of algebraic spaces over $\operatorname{Spec}(R)$.

\begin{lemma}
	\label{lem:limits}
	Let $R$ be a Noetherian ring and $f\colon Y \to \operatorname{Spec}(R)$ a morphism from a Noetherian algebraic space.
	Then the following hold:
	\begin{enumerate}[label=(\arabic*), ref=\arabic*]
		\item\label{lem:limits-flat}
		Pick $B \in D^-_{\operatorname{coh}}(Y)$ and a bounded below object $D$ of $D_{\operatorname{qc}}(Y)$.
		Let $R \to R^\prime$ be a flat ring homomorphism and $q\colon Y \times_{\operatorname{Spec}(R)} \operatorname{Spec}(R^\prime) \to Y$ the projection.
		Then the map
		\begin{displaymath}
			\operatorname{Hom}_{D(Y)}(B,D) \otimes_R R^\prime \to \operatorname{Hom}(\mathbf{L}q^\ast B, \mathbf{L}q^\ast D),
		\end{displaymath}
		given by the rule $\varphi \otimes r \mapsto r \cdot \mathbf{L}q^\ast\varphi$, is an isomorphism of $R^\prime$-modules.
		\item\label{lem:limits-hom}
		Let $B$ and $D$ be as in \eqref{lem:limits-flat}, $S \subseteq R$ a multiplicative subset, and $q\colon Y \times_{\operatorname{Spec}(R)} \operatorname{Spec}(S^{-1}R) \to Y$ the projection.
		Then the pullback along $q$ induces an isomorphism
		\begin{displaymath}
			S^{-1}\operatorname{Hom}_{D(Y)}(B,D) \cong \operatorname{Hom}(\mathbf{L}q^\ast B, \mathbf{L}q^\ast D).
		\end{displaymath}
		In particular, for every morphism $\psi\colon \mathbf{L}q^\ast B \to \mathbf{L}q^\ast D$, there exist $u \in S$ and $\varphi\colon B \to D$ with $u \cdot \psi = \mathbf{L}q^\ast\varphi$.
		Moreover, if $\varphi\colon B \to D$ satisfies $\mathbf{L}q^\ast\varphi = 0$, then $s \cdot \varphi = 0$ for some $s \in S$.
		If $S = \{ s^n : n \geq 0 \}$ for some $s \in R$, then $q$ is the inclusion of the open subspace $Y \times_{\operatorname{Spec}(R)} D(s)$ of $Y$.
		In this case, $\mathbf{L}q^\ast$ is the restriction to it.
		The underlying set of this open subspace is $|f|^{-1}(D(s))$.
		\item\label{lem:limits-descent}
		Suppose that $f$ is of finite type.
		Let $(R_\lambda)_{\lambda \in \Lambda}$ be a system of Noetherian $R$-algebras with flat transition maps, indexed by a directed preordered set $\Lambda$, such that $R_\infty := \operatorname{colim}_\lambda R_\lambda$ is Noetherian.
		We extend the preorder to $\Lambda \cup \{\infty\}$ by $\lambda \leq \infty$ for all $\lambda$.
		For $\lambda \in \Lambda \cup \{\infty\}$, set $Y_\lambda := Y \times_{\operatorname{Spec}(R)} \operatorname{Spec}(R_\lambda)$.
		For $\lambda \leq \mu$ in $\Lambda \cup \{\infty\}$, denote by $p_{\lambda\mu}\colon Y_\mu \to Y_\lambda$ the morphism induced by $R_\lambda \to R_\mu$.
		Then the following hold:
		\begin{enumerate}[label=(\alph*), ref=\alph*]
			\item\label{lem:limits-descent-hom}
			For $\lambda \in \Lambda$ and $B, D \in D^b_{\operatorname{coh}}(Y_\lambda)$, the pullbacks induce a bijection
			\begin{displaymath}
				\operatorname{colim}_{\mu \geq \lambda} \operatorname{Hom}_{D(Y_\mu)}(\mathbf{L}p_{\lambda\mu}^\ast B, \mathbf{L}p_{\lambda\mu}^\ast D) \to \operatorname{Hom}_{D(Y_\infty)}(\mathbf{L}p_{\lambda\infty}^\ast B, \mathbf{L}p_{\lambda\infty}^\ast D).
			\end{displaymath}
			\item\label{lem:limits-descent-module}
			For every coherent $\mathcal{O}_{Y_\infty}$-module $\mathcal{F}$, there exist $\mu \in \Lambda$ and a coherent $\mathcal{O}_{Y_\mu}$-module $\mathcal{G}$ with $\mathcal{F} \cong p_{\mu\infty}^\ast\mathcal{G}$.
			\item\label{lem:limits-descent-object}
			For every $E \in D^b_{\operatorname{coh}}(Y_\infty)$, there exist $\mu \in \Lambda$ and $C \in D^b_{\operatorname{coh}}(Y_\mu)$ with $E \cong \mathbf{L}p_{\mu\infty}^\ast C$.
		\end{enumerate}
	\end{enumerate}
\end{lemma}

\begin{proof}
	\hfill
	\begin{enumerate}[label=(\arabic*)]
		\item
		By \cite[\href{https://stacks.math.columbia.edu/tag/08IK}{Tag 08IK}]{StacksProject}, $B$ is pseudocoherent.
		Since $R \to R^\prime$ is flat, $Y$ and $\operatorname{Spec}(R^\prime)$ are Tor independent over $\operatorname{Spec}(R)$ \cite[\href{https://stacks.math.columbia.edu/tag/04NG}{Tags 04NG} and \href{https://stacks.math.columbia.edu/tag/08IP}{08IP}]{StacksProject}.
		Hence, by \cite[\href{https://stacks.math.columbia.edu/tag/0E4S}{Tag 0E4S}]{StacksProject}, the canonical map
		\begin{displaymath}
			\mathbf{R}\operatorname{Hom}_Y(B, D) \otimes^{\mathbf{L}}_R R^\prime \to \mathbf{R}\operatorname{Hom}_{Y \times_{\operatorname{Spec}(R)} \operatorname{Spec}(R^\prime)}(\mathbf{L}q^\ast B, \mathbf{L}q^\ast D)
		\end{displaymath}
		is an isomorphism in $D(R^\prime)$.
		By construction, it is adjoint to the map in $D(R)$ induced by $\mathbf{L}q^\ast$.
		On $H^0$, the latter is the map $\varphi \mapsto \mathbf{L}q^\ast\varphi$.
		Since $R^\prime$ is flat over $R$, taking $H^0$ gives the desired claim.

		\item
		We have
		\begin{displaymath}
			\operatorname{Hom}(B,D) \otimes_R S^{-1}R = S^{-1}\operatorname{Hom}(B,D).
		\end{displaymath}
		Hence, \eqref{lem:limits-flat} for the flat $R$-algebra $S^{-1}R$ gives the first claim.
		The two consequences are the surjectivity and the injectivity of the map $\varphi/u \mapsto u^{-1} \cdot \mathbf{L}q^\ast\varphi$.
		If $S = \{ s^n : n \geq 0 \}$, then $\operatorname{Spec}(S^{-1}R) \to \operatorname{Spec}(R)$ is the open immersion onto $D(s)$.
		Hence, by \Cref{subsubsec:conventions-algebraic-spaces}, the last claim holds.

		\item
		For $\lambda \in \Lambda \cup \{\infty\}$, the projection $Y_\lambda \to \operatorname{Spec}(R_\lambda)$ is a base change of $f$.
		Since $Y$ is quasi-separated, $f$ is quasi-separated \cite[\href{https://stacks.math.columbia.edu/tag/03KR}{Tag 03KR}]{StacksProject}.
		Hence, $Y_\lambda$ is quasi-separated and of finite type over the Noetherian ring $R_\lambda$ \cite[\href{https://stacks.math.columbia.edu/tag/03KL}{Tags 03KL} and \href{https://stacks.math.columbia.edu/tag/03XH}{03XH}]{StacksProject}.
		By \Cref{subsubsec:conventions-algebraic-spaces}, $Y_\lambda$ is Noetherian.
		For $\lambda \leq \mu$, the ring $R_\mu$ is flat over $R_\lambda$.
		In the case $\mu = \infty$, see \cite[\href{https://stacks.math.columbia.edu/tag/05UT}{Tag 05UT}]{StacksProject}.
		Hence, $p_{\lambda\mu}$ is flat and affine.
		By \Cref{lem:preliminaries-flat-pullback}, $\mathbf{L}p_{\lambda\mu}^\ast$ preserves $D^b_{\operatorname{coh}}$.

		\begin{enumerate}[label=(\alph*)]
			\item
			Set $H := \operatorname{Hom}_{D(Y_\lambda)}(B, D)$.
			Let $\mu \geq \lambda$ in $\Lambda \cup \{\infty\}$.
			The ring $R_\mu$ is flat over $R_\lambda$, and $p_{\lambda\mu}$ is the projection of $Y_\mu = Y_\lambda \times_{\operatorname{Spec}(R_\lambda)} \operatorname{Spec}(R_\mu)$ onto $Y_\lambda$.
			Hence, \eqref{lem:limits-flat} applies to the morphism $Y_\lambda \to \operatorname{Spec}(R_\lambda)$ and the ring homomorphism $R_\lambda \to R_\mu$.
			It shows that the map
			\begin{displaymath}
				H \otimes_{R_\lambda} R_\mu \to \operatorname{Hom}_{D(Y_\mu)}(\mathbf{L}p_{\lambda\mu}^\ast B, \mathbf{L}p_{\lambda\mu}^\ast D),
			\end{displaymath}
			given by the rule $\varphi \otimes r \mapsto r \cdot \mathbf{L}p_{\lambda\mu}^\ast\varphi$, is bijective.
			By \Cref{subsubsec:conventions-derived-categories}, these bijections are compatible with the pullbacks $\mathbf{L}p_{\mu\nu}^\ast$.
			Moreover, we have
			\begin{displaymath}
				\operatorname{colim}_{\mu \geq \lambda}(H \otimes_{R_\lambda} R_\mu) = H \otimes_{R_\lambda} R_\infty.
			\end{displaymath}
			Under the bijections above for $\mu \in \Lambda$ and for $\mu = \infty$, the map in \eqref{lem:limits-descent-hom} becomes this isomorphism.
			Hence, it is bijective.

			\item
			Note that $Y_\infty = \lim_\lambda Y_\lambda$ (with affine transition morphisms).
			On the Noetherian algebraic spaces $Y_\lambda$ and $Y_\infty$, the coherent modules are the modules of finite presentation \cite[\href{https://stacks.math.columbia.edu/tag/07UB}{Tag 07UB}]{StacksProject}.
			Hence, the claim is part of \cite[\href{https://stacks.math.columbia.edu/tag/07V7}{Tag 07V7}]{StacksProject}.

			\item
			We argue by induction on the number of nonzero cohomology sheaves of $E \in D^b_{\operatorname{coh}}(Y_\infty)$.
			The case $E = 0$ is trivial.
			Suppose that $E \neq 0$.
			Denote by $n$ the largest integer with $\mathcal{H}^n(E) \neq 0$.
			Consider the truncation triangle
			\begin{displaymath}
				\tau_{\leq n-1}E \to E \to \mathcal{H}^n(E)[-n] \xrightarrow{\delta} (\tau_{\leq n-1}E)[1].
			\end{displaymath}
			By \eqref{lem:limits-descent-module}, \Cref{lem:preliminaries-flat-pullback}\eqref{lem:preliminaries-flat-pullback-exact}, and the induction hypothesis, there exist $\mu \in \Lambda$ and $C_1, C_2 \in D^b_{\operatorname{coh}}(Y_\mu)$ with $\mathbf{L}p_{\mu\infty}^\ast C_1 \cong \tau_{\leq n-1}E$ and $\mathbf{L}p_{\mu\infty}^\ast C_2 \cong \mathcal{H}^n(E)[-n]$.
			Here we use that $\Lambda$ is directed.
			By \eqref{lem:limits-descent-hom}, after enlarging $\mu$, there exists a morphism $\delta_\mu\colon C_2 \to C_1[1]$ whose pullback corresponds to $\delta$ under these isomorphisms.
			Choose a distinguished triangle
			\begin{displaymath}
				C_1 \to C \to C_2 \xrightarrow{\delta_\mu} C_1[1].
			\end{displaymath}
			Then $C \in D^b_{\operatorname{coh}}(Y_\mu)$.
			Moreover, by \cite[\href{https://stacks.math.columbia.edu/tag/014A}{Tag 014A}]{StacksProject}, $\mathbf{L}p_{\mu\infty}^\ast C \cong E$.
		\end{enumerate}
	\end{enumerate}
\end{proof}

%%%%%%%%%%%%%%%%%%%%%%%%%%%%%%%%%%%%%
\subsection{Supports and Koszul complexes}
\label{subsec:preliminaries-supports-koszul-complexes}
%%%%%%%%%%%%%%%%%%%%%%%%%%%%%%%%%%%%%

Let $R$ be a Noetherian ring.
For $y \in R$, denote by $K(y)$ the complex $R \xrightarrow{y} R$ in degrees $-1$ and $0$.
Write $\iota(y)\colon R \to K(y)$ for the inclusion of the term of degree $0$ and $\pi(y)\colon K(y)[-1] \to R$ for the projection onto the term of degree $0$ of $K(y)[-1]$.
Since $K(y)$ is the cone of $y\colon R \to R$, there exist distinguished triangles in $D(R)$
\begin{equation}
	\label{eq:preliminaries-koszul-triangles}
	R \xrightarrow{y} R \xrightarrow{\iota(y)} K(y) \to R[1], \qquad K(y)[-1] \xrightarrow{\pi(y)} R \xrightarrow{y} R \xrightarrow{\iota(y)} K(y).
\end{equation}
See \cite[\href{https://stacks.math.columbia.edu/tag/014S}{Tags 014S} and \href{https://stacks.math.columbia.edu/tag/0145}{0145}]{StacksProject}.
Let $x_1, \ldots, x_q \in R$.
For $n \geq 1$, set
\begin{displaymath}
	K_n := K(x_1^n) \otimes_R \cdots \otimes_R K(x_q^n), \qquad K_n^\vee := K(x_1^n)[-1] \otimes_R \cdots \otimes_R K(x_q^n)[-1].
\end{displaymath}
Note that $K_n$ is the Koszul complex of $x_1^n, \ldots, x_q^n$ \cite[Remark 19.5(3)]{Gortz/Wedhorn:2023}.
The complexes $K_n$ and $K_n^\vee$ are bounded complexes of finite free $R$-modules with term $R$ in degree $0$.
Denote respectively by $\iota\colon R \to K_n$ and $\pi\colon K_n^\vee \to R$ the tensor products of the morphisms $\iota(x_i^n)$ and $\pi(x_i^n)$.

Let $f\colon Y \to \operatorname{Spec}(R)$ be a morphism from an algebraic space $Y$.
By \Cref{lem:sites-affine}\eqref{lem:sites-affine-equivalence}, a bounded complex $P$ of finite free $R$-modules represents an object of $D_{\operatorname{qc}}(\operatorname{Spec}(R))$.
The pullback $f^\ast P$ is a bounded complex of finite free $\mathcal{O}_Y$-modules.
Hence, $f^\ast P \otimes_{\mathcal{O}_Y} C$ represents $\mathbf{L}f^\ast P \otimes^{\mathbf{L}} C$ for every complex $C$ of $\mathcal{O}_Y$-modules \cite[\href{https://stacks.math.columbia.edu/tag/06YQ}{Tag 06YQ}]{StacksProject}.
For $C \in D(Y)$, denote by $\iota_C\colon C \to \mathbf{L}f^\ast K_n \otimes^{\mathbf{L}} C$ and $\pi_C\colon \mathbf{L}f^\ast K_n^\vee \otimes^{\mathbf{L}} C \to C$ the morphisms induced by $\iota$ and $\pi$.
Define $\iota(y)_C$ and $\pi(y)_C$ in the same way.
These morphisms are natural in $C$.
The functor $\mathbf{L}f^\ast(-) \otimes^{\mathbf{L}} C$ maps \eqref{eq:preliminaries-koszul-triangles} to distinguished triangles
\begin{equation}
	\label{eq:preliminaries-koszul-triangles-c}
	\begin{aligned}
		&C \xrightarrow{y \cdot \operatorname{id}} C \xrightarrow{\iota(y)_C} \mathbf{L}f^\ast K(y) \otimes^{\mathbf{L}} C \to C[1],
		\\&\mathbf{L}f^\ast K(y)[-1] \otimes^{\mathbf{L}} C \xrightarrow{\pi(y)_C} C \xrightarrow{y \cdot \operatorname{id}} C \to \mathbf{L}f^\ast K(y) \otimes^{\mathbf{L}} C.
	\end{aligned}
\end{equation}

\begin{lemma}
	\label{lem:koszul}
	Let $R$ be a Noetherian ring and $x_1, \ldots, x_q \in R$.
	Set $T := V(x_1, \ldots, x_q) \subseteq \operatorname{Spec}(R)$.
	Suppose $f\colon Y \to \operatorname{Spec}(R)$ is a morphism from a Noetherian algebraic space.
	Then the following hold:
	\begin{enumerate}[label=(\arabic*), ref=\arabic*]
		\item\label{lem:koszul-split}
		Pick $B \in D^b_{\operatorname{coh}}(Y)$.
		Then the objects $\mathbf{L}f^\ast K_n \otimes^{\mathbf{L}} B$ and $\mathbf{L}f^\ast K_n^\vee \otimes^{\mathbf{L}} B$ lie in $D^b_{\operatorname{coh},|f|^{-1}(T)}(Y)$ for every $n \geq 1$.
		Moreover, if $B$ is supported in $|f|^{-1}(T)$, then there exists an integer $n_0$ such that, for all $n \geq n_0$, the morphism $\iota_B\colon B \to \mathbf{L}f^\ast K_n \otimes^{\mathbf{L}} B$ is a split monomorphism and $\pi_B\colon \mathbf{L}f^\ast K_n^\vee \otimes^{\mathbf{L}} B \to B$ is a split epimorphism.
		\item\label{lem:koszul-factor}
		Let $B \in D^b_{\operatorname{coh}}(Y)$ be supported in $|f|^{-1}(T)$ and $n_0$ as in \eqref{lem:koszul-split}.
		Pick $C \in D(Y)$ and $n \geq n_0$.
		Then every morphism $B \to C$ factors through $\pi_C$, and every morphism $C \to B$ factors through $\iota_C$.
		\item\label{lem:koszul-projection}
		Let $g\colon Y^\prime \to Y$ be a quasi-compact quasi-separated morphism of algebraic spaces and $P$ one of $K_n$ and $K_n^\vee$.
		We form $\iota$ and $\pi$ on $Y^\prime$ with respect to $f \circ g$.
		Pick $M \in D_{\operatorname{qc}}(Y^\prime)$.
		Then there exists an isomorphism
		\begin{displaymath}
			\mathbf{R}g_\ast(\mathbf{L}(f \circ g)^\ast P \otimes^{\mathbf{L}} M) \cong \mathbf{L}f^\ast P \otimes^{\mathbf{L}} \mathbf{R}g_\ast M
		\end{displaymath}
		that is natural in $M$.
		These isomorphisms identify $\mathbf{R}g_\ast(\iota_M)$ with $\iota_{\mathbf{R}g_\ast M}$ and $\mathbf{R}g_\ast(\pi_M)$ with $\pi_{\mathbf{R}g_\ast M}$.
	\end{enumerate}
\end{lemma}

\begin{proof}
	Let $n \geq 1$.
	For $0 \leq j \leq q$ and $C \in D(Y)$, set
	\begin{displaymath}
		M_j(C) := \mathbf{L}f^\ast(K(x_{j+1}^n) \otimes_R \cdots \otimes_R K(x_q^n)) \otimes^{\mathbf{L}} C.
	\end{displaymath}
	Then $M_q(C) = C$ and $M_0(C) = \mathbf{L}f^\ast K_n \otimes^{\mathbf{L}} C$.
	Moreover, $M_{j-1}(C) = \mathbf{L}f^\ast K(x_j^n) \otimes^{\mathbf{L}} M_j(C)$ for $1 \leq j \leq q$.
	Hence, $\iota_C$ is the composite of the morphisms $\iota(x_j^n)_{M_j(C)}\colon M_j(C) \to M_{j-1}(C)$.
	Replacing the factors $K(x_i^n)$ by $K(x_i^n)[-1]$, define $M_j^\vee(C)$ in the same way.
	Then $\pi_C$ is the composite of the morphisms $\pi(x_j^n)_{M_j^\vee(C)}\colon M_{j-1}^\vee(C) \to M_j^\vee(C)$.

	\begin{enumerate}[label=(\arabic*)]
		\item
		Let $B \in D^b_{\operatorname{coh}}(Y)$.
		By \eqref{eq:preliminaries-koszul-triangles-c} and induction, $M_j(B)$ and $M_j^\vee(B)$ lie in $D^b_{\operatorname{coh}}(Y)$.
		Fix $1 \leq j \leq q$.
		By commutativity of the tensor product, we have
		\begin{displaymath}
			\mathbf{L}f^\ast K_n \otimes^{\mathbf{L}} B \cong \mathbf{L}f^\ast K(x_j^n) \otimes^{\mathbf{L}} C
		\end{displaymath}
		for some $C \in D(Y)$.
		On the open subspace $Y \times_{\operatorname{Spec}(R)} D(x_j)$ of $Y$, the multiplication by $x_j^n$ on $C$ is an isomorphism.
		Hence, by \eqref{eq:preliminaries-koszul-triangles-c}, $\mathbf{L}f^\ast K(x_j^n) \otimes^{\mathbf{L}} C$ vanishes on this open subspace.
		The underlying sets $|f|^{-1}(D(x_j))$ of these open subspaces cover $|Y| \setminus |f|^{-1}(T)$.
		This argument also applies to $K_n^\vee$.

		Suppose further that $B$ is supported in $|f|^{-1}(T)$.
		Denote by $l$ the number of its nonzero cohomology sheaves.
		These are coherent and supported in $|f|^{-1}(T)$.
		The closed subspace of $Y$ defined by the ideal $(x_1, \ldots, x_q)\mathcal{O}_Y$ has underlying set $|f|^{-1}(T)$.
		Indeed, let $V = \operatorname{Spec}(A)$ be an affine scheme \'{e}tale over $Y$.
		By \Cref{subsubsec:conventions-ideals-of-base}, the pullback of this closed subspace to $V$ is the closed subscheme defined by $(x_1, \ldots, x_q)A$.
		Its underlying set is the preimage of $T$ in $|V|$.
		Since $|Y|$ is covered by the images of such $V$, the claim follows.
		Hence, there exists $e \geq 1$ such that each $x_j^e$ annihilates all cohomology sheaves of $B$ \cite[\href{https://stacks.math.columbia.edu/tag/07UK}{Tag 07UK}]{StacksProject}.

		Let $r \in R$.
		Pick an object $B^\prime$ of $D(Y)$ with exactly $m$ nonzero cohomology sheaves.
		We claim that if $r$ annihilates these sheaves, then $r^m \cdot \operatorname{id}_{B^\prime} = 0$.
		This is proved by induction on $m$.
		The case $m = 0$ is trivial.
		Let $m \geq 1$.
		Denote by $b$ the largest integer with $\mathcal{H}^b(B^\prime) \neq 0$.
		Consider the truncation triangle
		\begin{displaymath}
			\tau_{\leq b-1}B^\prime \xrightarrow{u} B^\prime \xrightarrow{v} \mathcal{H}^b(B^\prime)[-b] \to (\tau_{\leq b-1}B^\prime)[1].
		\end{displaymath}
		Since $r$ annihilates $\mathcal{H}^b(B^\prime)$, we have $v \circ (r \cdot \operatorname{id}_{B^\prime}) = (r \cdot \operatorname{id}) \circ v = 0$.
		Hence, $r \cdot \operatorname{id}_{B^\prime} = u \circ w$ for some $w\colon B^\prime \to \tau_{\leq b-1}B^\prime$.
		The object $\tau_{\leq b-1}B^\prime$ has exactly $m-1$ nonzero cohomology sheaves.
		These sheaves are annihilated by $r$.
		By induction, we obtain
		\begin{displaymath}
			r^m \cdot \operatorname{id}_{B^\prime} = (r^{m-1} \cdot \operatorname{id}_{B^\prime}) \circ u \circ w = u \circ (r^{m-1} \cdot \operatorname{id}_{\tau_{\leq b-1}B^\prime}) \circ w = 0.
		\end{displaymath}

		Set $n_0 := el$.
		By the claim for $B^\prime = B$, $m = l$, and $r = x_j^e$, we have $x_j^n \cdot \operatorname{id}_B = 0$ for all $j$ and $n \geq n_0$.
		Since $- \otimes^{\mathbf{L}} -$ is $R$-linear, $x_j^n \cdot \operatorname{id}$ also vanishes on $M_j(B)$ and $M_j^\vee(B)$.
		Let $n \geq n_0$.
		Then $y \cdot \operatorname{id} = 0$ in \eqref{eq:preliminaries-koszul-triangles-c} for $y = x_j^n$ and for $C = M_j(B)$ or $C = M_j^\vee(B)$.
		Hence, $\iota(x_j^n)_{M_j(B)}$ is a split monomorphism and $\pi(x_j^n)_{M_j^\vee(B)}$ is a split epimorphism.
		Consequently, so are the composites $\iota_B$ and $\pi_B$.

		\item
		Let $u\colon B \to C$ be a morphism.
		Choose a section $\sigma$ of $\pi_B$.
		By naturality of $\pi$, we have
		\begin{displaymath}
			u = u \circ \pi_B \circ \sigma = \pi_C \circ (\operatorname{id} \otimes^{\mathbf{L}} u) \circ \sigma.
		\end{displaymath}
		The case of a morphism $C \to B$ is dual.
		It uses a retraction of $\iota_B$ and the naturality of $\iota$.

		\item
		The objects $\mathbf{L}(f \circ g)^\ast P$ and $\mathbf{L}g^\ast\mathbf{L}f^\ast P$ are represented by the same bounded complex of finite free modules.
		For $E \in D_{\operatorname{qc}}(Y)$, the projection morphism $E \otimes^{\mathbf{L}} \mathbf{R}g_\ast M \to \mathbf{R}g_\ast(\mathbf{L}g^\ast E \otimes^{\mathbf{L}} M)$ is an isomorphism \cite[\href{https://stacks.math.columbia.edu/tag/08IN}{Tag 08IN}]{StacksProject}.
		By its construction as an adjoint (see the proof of \Cref{lem:basic}\eqref{lem:basic-projection}), it is natural in $M$ and $E$ \cite[\href{https://stacks.math.columbia.edu/tag/07A4}{Tags 07A4} and \href{https://stacks.math.columbia.edu/tag/07A6}{07A6}]{StacksProject}.
		Taking $E = \mathbf{L}f^\ast P$ gives the isomorphisms of \eqref{lem:koszul-projection}.
		For $E = \mathcal{O}_Y$, the projection morphism is the identity.
		Indeed, by its construction and \Cref{subsubsec:conventions-derived-categories}, it is adjoint to the counit $\mathbf{L}g^\ast\mathbf{R}g_\ast M \to M$.
		Then the naturality in $E$ applied to $\mathbf{L}f^\ast(\iota)\colon \mathcal{O}_Y \to \mathbf{L}f^\ast K_n$ and to $\mathbf{L}f^\ast(\pi)\colon \mathbf{L}f^\ast K_n^\vee \to \mathcal{O}_Y$ gives the compatibilities.
	\end{enumerate}
\end{proof}

%%%%%%%%%%%%%%%%%%%%%%%%%%%%%%%%%%%%%
\subsection{Local rings, regularity and quasi-excellence}
\label{subsec:preliminaries-local-rings-regularity}
%%%%%%%%%%%%%%%%%%%%%%%%%%%%%%%%%%%%%

\begin{lemma}
	\label{lem:sh-completion}
	Let $(R,\mathfrak{m},k)$ be a Noetherian local ring and $k^s$ a separable closure of $k$.
	Denote by $R^{\textrm{sh}}$ the strict Henselization of $R$ with respect to $k \subseteq k^s$.
	Then the following hold:
	\begin{enumerate}[label=(\arabic*), ref=\arabic*]
		\item\label{lem:sh-completion-basic}
		The ring $R^{\textrm{sh}}$ is a Noetherian local ring with maximal ideal $\mathfrak{m}R^{\textrm{sh}}$ and residue field $k^s$.
		Moreover, $R \to R^{\textrm{sh}}$ is faithfully flat and $\dim R^{\textrm{sh}} = \dim R$.
		If $R$ is henselian, then $R^{\textrm{sh}}$ is the filtered colimit of finite \'{e}tale local $R$-algebras $R(k^\prime)$ with residue field $k^\prime$ and \'{e}tale transition maps.
		This colimit is indexed by the finite separable extensions $k \subseteq k^\prime \subseteq k^s$.
		\item\label{lem:sh-completion-iso}
		The canonical maps induce an isomorphism $\widehat{R^{\textrm{sh}}} \cong \widehat{(\widehat{R})^{\textrm{sh}}}$.
		Here the strict Henselization of $\widehat{R}$ is taken with respect to the same $k \subseteq k^s$.
		This ring is a complete Noetherian local ring of dimension $\dim R$ with maximal ideal $\mathfrak{m}\widehat{R^{\textrm{sh}}}$ and residue field $k^s$.
		Moreover, it is flat over $R$.
	\end{enumerate}
\end{lemma}

\begin{proof}
	\hfill
	\begin{enumerate}[label=(\arabic*)]
		\item
		For the first two sentences, see \cite[\href{https://stacks.math.columbia.edu/tag/06LJ}{Tags 06LJ}, \href{https://stacks.math.columbia.edu/tag/04GP}{04GP}, \href{https://stacks.math.columbia.edu/tag/07QM}{07QM}, and \href{https://stacks.math.columbia.edu/tag/06LK}{06LK}]{StacksProject} and \cite[Propositions 20.41 and 20.47(1)]{Gortz/Wedhorn:2023}.
		Suppose that $R$ is henselian.
		Then $R = R^{\textrm{h}}$ \cite[\href{https://stacks.math.columbia.edu/tag/08HT}{Tag 08HT}]{StacksProject}.
		Hence, $R^{\textrm{sh}}$ is the union of the algebras $R(k^\prime)$ \cite[\href{https://stacks.math.columbia.edu/tag/0BSL}{Tag 0BSL}]{StacksProject}.
		A homomorphism between \'{e}tale $R$-algebras is \'{e}tale \cite[\href{https://stacks.math.columbia.edu/tag/00U7}{Tag 00U7}]{StacksProject}.

		\item
		By parts (f) and (a) of \cite[\href{https://stacks.math.columbia.edu/tag/06LJ}{Tag 06LJ}]{StacksProject}, the canonical maps induce the isomorphism and $\widehat{R^{\textrm{sh}}}$ is a complete Noetherian local ring.
		The completion of a Noetherian local ring $(A,\mathfrak{m}_A)$ is flat over $A$, has maximal ideal $\mathfrak{m}_A\widehat{A}$, and has the residue field and the dimension of $A$ \cite[\href{https://stacks.math.columbia.edu/tag/00MB}{Tags 00MB}, \href{https://stacks.math.columbia.edu/tag/031C}{031C}, and \href{https://stacks.math.columbia.edu/tag/07NV}{07NV}]{StacksProject}.
		For $A = R^{\textrm{sh}}$, this and \eqref{lem:sh-completion-basic} give the remaining claims.
	\end{enumerate}
\end{proof}

Let $X$ be an algebraic space and $\overline{x}$ a geometric point of $X$ lying over $x \in |X|$.
The \textbf{\'{e}tale local ring} $\mathcal{O}_{X,\overline{x}}$ is the stalk at $\overline{x}$ of the structure sheaf of $X_{\textrm{\'{e}tale}}$ \cite[\href{https://stacks.math.columbia.edu/tag/04KG}{Tag 04KG}]{StacksProject}.
By \cite[\href{https://stacks.math.columbia.edu/tag/04K4}{Tag 04K4}]{StacksProject}, the stalk functors at two geometric points lying over the same point are isomorphic.
Hence, the isomorphism classes of $\mathcal{O}_{X,\overline{x}}$ and of the stalk $\mathcal{F}_{\overline{x}}$ of an $\mathcal{O}_X$-module $\mathcal{F}$ depend only on $x$.
If the stalks of a sheaf on $X_{\textrm{\'{e}tale}}$ at all geometric points are zero, then the sheaf is zero \cite[\href{https://stacks.math.columbia.edu/tag/04K5}{Tag 04K5}]{StacksProject}.

Suppose now that $X$ is locally Noetherian.
Let $P$ be a property of Noetherian local rings which is invariant under \'{e}tale extensions, e.g.\ regularity or having dimension $d$.
We say that \textbf{the local ring of $X$ at $x$ has $P$} if $\mathcal{O}_{U,u}$ has $P$ for one, or equivalently every, \'{e}tale morphism $U \to X$ from a scheme and a point $u \in U$ mapping to $x$.
See \cite[\href{https://stacks.math.columbia.edu/tag/04N2}{Tags 04N2} and \href{https://stacks.math.columbia.edu/tag/0BBL}{0BBL}]{StacksProject}.
If $P$ is the property of being regular, we say that $X$ is \textbf{regular at $x$}.
The algebraic space $X$ is \textbf{regular} if its local rings at all points are regular.
This holds if, and only if, one (equivalently, every) scheme $U$ with a surjective \'{e}tale morphism $U \to X$ is regular \cite[\href{https://stacks.math.columbia.edu/tag/036D}{Tags 036D} and \href{https://stacks.math.columbia.edu/tag/03E8}{03E8}]{StacksProject}.
The \textbf{dimension} of a Noetherian algebraic space $X$ is the Krull dimension of $|X|$.
Since $X$ is decent, it follows from \cite[\href{https://stacks.math.columbia.edu/tag/0A4J}{Tag 0A4J}]{StacksProject} that this agrees with the dimension of \cite[\href{https://stacks.math.columbia.edu/tag/04N6}{Tag 04N6}]{StacksProject}.

\begin{lemma}
	\label{lem:preliminaries-etale-local-ring}
	Let $X$ be a Noetherian algebraic space, $x \in |X|$, and $\overline{x}$ a geometric point of $X$ lying over $x$.
	Suppose that $a\colon U \to X$ is an \'{e}tale morphism from a scheme.
	Pick $u \in U$ with $|a|(u) = x$.
	Then the following hold:
	\begin{enumerate}[label=(\arabic*), ref=\arabic*]
		\item\label{lem:preliminaries-etale-local-ring-sh}
		There exists an isomorphism $\mathcal{O}_{X,\overline{x}} \cong \mathcal{O}_{U,u}^{\textrm{sh}}$.
		Here the strict Henselization is taken with respect to a separable closure $k$ of $\kappa(u)$.
		In particular, $\mathcal{O}_{X,\overline{x}}$ is a Noetherian local ring of dimension $\dim \mathcal{O}_{U,u}$, and its residue field is isomorphic to $k$.
		Moreover, $\mathcal{O}_{U,u} \to \mathcal{O}_{X,\overline{x}}$ is a faithfully flat local homomorphism which maps the maximal ideal to a set of generators of the maximal ideal.
		If $X$ is over $\mathbb{Q}$, then $k$ is algebraically closed.
		Finally, if $X$ is a scheme, this applies to $U = X$ and $\mathcal{O}_{X,x}$.
		\item\label{lem:preliminaries-etale-local-ring-flat}
		Denote by $c\colon \operatorname{Spec}(\mathcal{O}_{X,\overline{x}}) \to X$ the composite of the isomorphism of \eqref{lem:preliminaries-etale-local-ring-sh} with the morphisms
		\begin{displaymath}
			\operatorname{Spec}(\mathcal{O}_{U,u}^{\textrm{sh}}) \to \operatorname{Spec}(\mathcal{O}_{U,u}) \to U \xrightarrow{a} X.
		\end{displaymath}
		Then $c$ is flat and maps the closed point to $x$.
		If $X$ is a scheme, the same holds for the canonical morphism $\operatorname{Spec}(\mathcal{O}_{X,x}) \to X$.
		\item\label{lem:preliminaries-etale-local-ring-stalk}
		For a quasi-coherent $\mathcal{O}_X$-module $\mathcal{F}$, we have $\Gamma(\operatorname{Spec}(\mathcal{O}_{X,\overline{x}}), c^\ast\mathcal{F}) \cong \mathcal{F}_{\overline{x}}$.
		\item\label{lem:preliminaries-etale-local-ring-support}
		Let $T \subseteq |X|$ be a closed subset and $E \in D_{\operatorname{qc}}(X)$.
		Then $E$ is supported in $T$ if, and only if, the following condition holds: for every point $x^\prime \in |X| \setminus T$ and one, equivalently every, geometric point $\overline{x}^\prime$ lying over $x^\prime$, the stalks $\mathcal{H}^i(E)_{\overline{x}^\prime}$ vanish for all $i$.
		This holds if, and only if, for all these $x^\prime$, the pullback of $E$ along the morphism $c$ of \eqref{lem:preliminaries-etale-local-ring-flat} for $\overline{x}^\prime$ is zero.
		\item\label{lem:preliminaries-etale-local-ring-completion}
		There exists an isomorphism $\widehat{\mathcal{O}_{X,\overline{x}}} \cong \widehat{(\widehat{\mathcal{O}_{U,u}})^{\textrm{sh}}}$.
		This ring is a complete Noetherian local ring of dimension $\dim \mathcal{O}_{U,u}$, and its residue field is a separable closure of $\kappa(u)$.
		Moreover, the canonical homomorphism $\mathcal{O}_{U,u} \to \widehat{\mathcal{O}_{X,\overline{x}}}$ is a flat local homomorphism which maps the maximal ideal to a set of generators of the maximal ideal.
		This ring depends only on $x$ up to isomorphism.
	\end{enumerate}
\end{lemma}

\begin{proof}
	Let $\overline{u}$ be a geometric point of $U$ lying over $u$.
	Since the stalk functors at $\overline{x}$ and at $a \circ \overline{u}$ are isomorphic, we may assume that $\overline{x} = a \circ \overline{u}$.
	Then $(U, \overline{u})$ is an \'{e}tale neighborhood of $\overline{x}$.

	\begin{enumerate}[label=(\arabic*)]
		\item
		The isomorphism is \cite[\href{https://stacks.math.columbia.edu/tag/04KF}{Tag 04KF}]{StacksProject}.
		Since $U$ is locally Noetherian, it follows from \Cref{lem:sh-completion}\eqref{lem:sh-completion-basic} that the remaining claims hold.
		If $X$ is over $\mathbb{Q}$, then $k$ is separably closed of characteristic zero, and hence, algebraically closed.

		\item
		The morphism $c$ is a composite of flat morphisms and maps the closed point to $x$.
		If $X$ is a scheme, the same holds for $\operatorname{Spec}(\mathcal{O}_{X,x}) \to X$.

		\item
		Let $\operatorname{Spec}(B)$ be an affine open neighborhood of $u$ in $U$ and $M$ the $B$-module of sections of $\mathcal{F}$ over $\operatorname{Spec}(B)$.
		The Zariski stalk of $a^\ast\mathcal{F}$ at $u$ is $M \otimes_B \mathcal{O}_{U,u}$.
		Hence, $\mathcal{F}_{\overline{x}} \cong M \otimes_B \mathcal{O}_{X,\overline{x}}$ \cite[\href{https://stacks.math.columbia.edu/tag/05VP}{Tag 05VP}]{StacksProject}.
		Since $c$ factors through $\operatorname{Spec}(B)$, it follows from \Cref{lem:sites-affine}\eqref{lem:sites-affine-morphism} that $c^\ast\mathcal{F}$ corresponds to $M \otimes_B \mathcal{O}_{X,\overline{x}}$.

		\item
		A geometric point of $X$ over a point of $|X| \setminus T$ factors through $X \setminus T$.
		The stalks at it of a sheaf and of its restriction to $X \setminus T$ agree.
		Hence, $E|_{X \setminus T} = 0$ if, and only if, $\mathcal{H}^i(E)_{\overline{x}^\prime} = 0$ for all $i$ and all geometric points $\overline{x}^\prime$ lying over points of $|X| \setminus T$.
		By \cite[\href{https://stacks.math.columbia.edu/tag/04K4}{Tag 04K4}]{StacksProject}, one geometric point over each such point suffices.
		Since $c$ is flat, it follows from \Cref{lem:preliminaries-flat-pullback}\eqref{lem:preliminaries-flat-pullback-exact} that $\mathcal{H}^i(\mathbf{L}c^\ast E) = c^\ast\mathcal{H}^i(E)$.
		By \eqref{lem:preliminaries-etale-local-ring-stalk} and \Cref{lem:sites-affine}\eqref{lem:sites-affine-equivalence}, we have $\mathbf{L}c^\ast E = 0$ if, and only if, $\mathcal{H}^i(E)_{\overline{x}^\prime} = 0$ for all $i$.

		\item
		By \eqref{lem:preliminaries-etale-local-ring-sh} and \Cref{lem:sh-completion}\eqref{lem:sh-completion-iso}, the claims hold.
	\end{enumerate}
\end{proof}

\begin{lemma}
	\label{lem:regular-completion}
	Let $(R,\mathfrak{m},k) \to (R^\prime,\mathfrak{m}^\prime,k^\prime)$ be a flat local homomorphism of Noetherian local rings.
	Suppose that $\mathfrak{m}R^\prime = \mathfrak{m}^\prime$ and that $k^\prime$ is a separable algebraic extension of $k$ (e.g.\ $R^\prime = \widehat{R}$ \cite[\href{https://stacks.math.columbia.edu/tag/00MB}{Tags 00MB} and \href{https://stacks.math.columbia.edu/tag/031C}{031C}]{StacksProject}).
	Consider a proper morphism $Y \to \operatorname{Spec}(R)$ from a regular Noetherian algebraic space $Y$.
	Then $Y \times_{\operatorname{Spec}(R)} \operatorname{Spec}(R^\prime)$ is regular and Noetherian.
\end{lemma}

\begin{proof}
	The algebraic space $Y \times_{\operatorname{Spec}(R)} \operatorname{Spec}(R^\prime)$ is proper over $\operatorname{Spec}(R^\prime)$, and hence, Noetherian (see \Cref{subsubsec:conventions-algebraic-spaces}).
	Choose a surjective \'{e}tale morphism $a\colon U \to Y$ from a scheme $U$.
	Its base change
	\begin{displaymath}
		a^\prime\colon U \times_{\operatorname{Spec}(R)} \operatorname{Spec}(R^\prime) \to Y \times_{\operatorname{Spec}(R)} \operatorname{Spec}(R^\prime)
	\end{displaymath}
	is surjective and \'{e}tale.

	Let $u^\prime \in U \times_{\operatorname{Spec}(R)} \operatorname{Spec}(R^\prime)$ be a point lying over the closed point of $\operatorname{Spec}(R^\prime)$.
	Its image $u$ in $U$ lies over the closed point of $\operatorname{Spec}(R)$.
	Since $R \to R^\prime$ is flat, $\mathcal{O}_{U,u} \to \mathcal{O}_{U \times_{\operatorname{Spec}(R)} \operatorname{Spec}(R^\prime),u^\prime}$ is a flat local homomorphism of Noetherian local rings.
	Moreover, $\mathcal{O}_{U,u}$ is regular.
	The closed fiber of this homomorphism is a local ring of
	\begin{displaymath}
		\kappa(u) \otimes_R R^\prime = \kappa(u) \otimes_k (R^\prime/\mathfrak{m}R^\prime) = \kappa(u) \otimes_k k^\prime.
	\end{displaymath}
	Since $k^\prime/k$ is separable, this ring is reduced \cite[\href{https://stacks.math.columbia.edu/tag/030U}{Tag 030U}]{StacksProject}.
	It is also integral over $\kappa(u)$.
	Hence, its local rings are fields \cite[\href{https://stacks.math.columbia.edu/tag/00GS}{Tags 00GS} and \href{https://stacks.math.columbia.edu/tag/092F}{092F}]{StacksProject}.
	By \cite[\href{https://stacks.math.columbia.edu/tag/031E}{Tag 031E}]{StacksProject}, $\mathcal{O}_{U \times_{\operatorname{Spec}(R)} \operatorname{Spec}(R^\prime),u^\prime}$ is regular.

	Finally, let $z^\prime \in |Y \times_{\operatorname{Spec}(R)} \operatorname{Spec}(R^\prime)|$.
	By properness, the image in $\operatorname{Spec}(R^\prime)$ of the closure of $\{z^\prime\}$ is closed and nonempty.
	Hence, $z^\prime$ has a specialization $y^\prime$ lying over the closed point.
	Choose $u^\prime \in U \times_{\operatorname{Spec}(R)} \operatorname{Spec}(R^\prime)$ with $|a^\prime|(u^\prime) = y^\prime$.
	Since $a^\prime$ is flat and $Y \times_{\operatorname{Spec}(R)} \operatorname{Spec}(R^\prime)$ is quasi-separated, there exists a generalization $\xi$ of $u^\prime$ with $|a^\prime|(\xi) = z^\prime$ \cite[\href{https://stacks.math.columbia.edu/tag/0B7W}{Tag 0B7W}]{StacksProject}.
	The local ring of $U \times_{\operatorname{Spec}(R)} \operatorname{Spec}(R^\prime)$ at $\xi$ is a localization of the regular local ring at $u^\prime$, and hence, regular \cite[\href{https://stacks.math.columbia.edu/tag/0AFS}{Tag 0AFS}]{StacksProject}.
	Thus, $Y \times_{\operatorname{Spec}(R)} \operatorname{Spec}(R^\prime)$ is regular at $z^\prime$.
\end{proof}

\begin{definition}
	\label{def:qe-space}
	A Noetherian algebraic space $X$ is \textbf{quasi-excellent} if, for every affine scheme $W$ with an \'{e}tale morphism $W \to X$, the ring $\Gamma(W,\mathcal{O}_W)$ is quasi-excellent in the sense of \cite[\href{https://stacks.math.columbia.edu/tag/07QT}{Tag 07QT}]{StacksProject}.
\end{definition}

\begin{lemma}
	\label{lem:spaces-qe}
	Let $X$ be a Noetherian algebraic space.
	Then the following hold:
	\begin{enumerate}[label=(\arabic*), ref=\arabic*]
		\item\label{lem:spaces-qe-scheme}
		Suppose that $X$ is a scheme.
		Then $X$ is quasi-excellent in the sense of \Cref{def:qe-space} if, and only if, it is a quasi-excellent scheme \cite[\href{https://stacks.math.columbia.edu/tag/0HA7}{Tag 0HA7}]{StacksProject}.
		\item\label{lem:spaces-qe-etale}
		Suppose that $X$ is quasi-excellent.
		Then every Noetherian scheme $U$ with an \'{e}tale morphism $U \to X$ is a quasi-excellent scheme.
		Moreover, every local ring of such a $U$ is a quasi-excellent Noetherian local ring.
	\end{enumerate}
\end{lemma}

\begin{proof}
	By \cite[\href{https://stacks.math.columbia.edu/tag/0HAB}{Tag 0HAB}]{StacksProject}, a scheme is quasi-excellent if, and only if, so are the rings of all its affine open subschemes.

	\begin{enumerate}[label=(\arabic*)]
		\item
		Suppose that $X$ is quasi-excellent in the sense of \Cref{def:qe-space}.
		Since open immersions are \'{e}tale, $X$ is a quasi-excellent scheme.
		Conversely, suppose that $X$ is a quasi-excellent scheme.
		Note that an affine scheme $W$ \'{e}tale over $X$ is locally of finite type over $X$, and hence, quasi-excellent \cite[\href{https://stacks.math.columbia.edu/tag/0HAC}{Tag 0HAC}]{StacksProject}.
		Consequently, so is the ring $\Gamma(W,\mathcal{O}_W)$.

		\item
		The affine open subschemes of $U$ are \'{e}tale over $X$.
		Hence, the rings of these subschemes are quasi-excellent, and $U$ is a quasi-excellent scheme.
		Note that every local ring of $U$ is a localization of such a ring.
		Moreover, localizations of quasi-excellent rings are quasi-excellent \cite[\href{https://stacks.math.columbia.edu/tag/07QU}{Tag 07QU}]{StacksProject}.
	\end{enumerate}
\end{proof}

%%%%%%%%%%%%%%%%%%%%%%%%%%%%%%%%%%%
\part{Local reductions}
\label{sec:part1}
%%%%%%%%%%%%%%%%%%%%%%%%%%%%%%%%%%%

%%%%%%%%%%%%%%%%%%%%%%%%%%%%%%%%%%%%%
\section{Euler characteristics}
\label{sec:euler-characteristics}
%%%%%%%%%%%%%%%%%%%%%%%%%%%%%%%%%%%%%

\begin{definition}
	\label{def:triangulated-roof}
	Let $\mathcal{D}$ be a triangulated category and $\mathcal{K} \subseteq \mathcal{D}$ a triangulated subcategory.
	Suppose $s\colon b^\prime \to b$ and $g\colon b^\prime \to d$ are morphisms of $\mathcal{D}$ such that the cone of $s$ lies in $\mathcal{K}$.
	The morphism $g \circ s^{-1}$ of the Verdier quotient $\mathcal{D}/\mathcal{K}$ is said to be \textbf{represented by the roof} $b \xleftarrow{s} b^\prime \xrightarrow{g} d$.
\end{definition}

\begin{definition}
	\label{def:dense}
	A full subcategory $\mathcal{E}$ of a triangulated category $\mathcal{B}$ is \textbf{dense} if every object of $\mathcal{B}$ is a direct summand of an object of $\mathcal{E}$.
	An exact functor is \textbf{fully faithful with dense image} if it is fully faithful and its essential image is dense.
\end{definition}

\begin{lemma}
	\label{lem:summand}
	Let $\mathcal{E}$ be a triangulated subcategory of a triangulated category $\mathcal{B}$.
	Then the following hold:
	\begin{enumerate}[label=(\arabic*), ref=\arabic*]
		\item\label{lem:summand-thick}
		The direct summands of the objects of $\mathcal{E}$ form the smallest thick subcategory of $\mathcal{B}$ containing $\mathcal{E}$.
		In particular, $\mathcal{E}$ is dense if, and only if, this thick subcategory is $\mathcal{B}$.
		\item\label{lem:summand-dense}
		Let $b$ and $b^\prime$ be objects of $\mathcal{B}$ with $b \oplus b^\prime \in \mathcal{E}$.
		Then $b \oplus b[1] \in \mathcal{E}$.
		In particular, if $\mathcal{E}$ is dense, then $b \oplus b[1] \in \mathcal{E}$ for every object $b$ of $\mathcal{B}$.
	\end{enumerate}
\end{lemma}

\begin{proof}
	\hfill
	\begin{enumerate}[label=(\arabic*)]
		\item This is \cite[\href{https://stacks.math.columbia.edu/tag/05RK}{Tag 05RK}]{StacksProject}.

		\item By \cite[\href{https://stacks.math.columbia.edu/tag/05QS}{Tag 05QS}]{StacksProject}, the cone of the endomorphism $0 \oplus \operatorname{id}_{b^\prime}$ of $b \oplus b^\prime$ is $b \oplus b[1]$.
		Since $\mathcal{E}$ is a triangulated subcategory, this cone lies in $\mathcal{E}$.
	\end{enumerate}
\end{proof}

\begin{lemma}
	\label{lem:glue}
	Let $\Psi\colon \mathcal{Q} \to \mathcal{D}$ be an exact functor of triangulated categories.
	Consider strictly full triangulated subcategories $\mathcal{Q}_0 \subseteq \mathcal{Q}$ and $\mathcal{D}_0 \subseteq \mathcal{D}$ such that $\Psi(\mathcal{Q}_0) \subseteq \mathcal{D}_0$.
	Suppose that the following conditions hold:
	\begin{enumerate}[label=(\roman*), ref=\roman*]
		\item\label{lem:glue-i}
		for all $t \in \mathcal{Q}_0$ and $q \in \mathcal{Q}$, the maps $\operatorname{Hom}(t, q) \to \operatorname{Hom}(\Psi t, \Psi q)$ and $\operatorname{Hom}(q, t) \to \operatorname{Hom}(\Psi q, \Psi t)$ are bijective;
		\item\label{lem:glue-ii}
		the functor $\mathcal{Q}/\mathcal{Q}_0 \to \mathcal{D}/\mathcal{D}_0$ induced by $\Psi$ is full;
		\item\label{lem:glue-iii}
		the objects of $\mathcal{D}_0$ are direct summands of objects $\Psi(t)$ with $t \in \mathcal{Q}_0$.
	\end{enumerate}
	Then $\Psi$ is full.
	Moreover, if $\Psi$ kills no nonzero object, then $\Psi$ is fully faithful.
\end{lemma}

\begin{proof}
	By \Cref{lem:preliminaries-verdier}\eqref{lem:preliminaries-verdier-universal}, the functor in \eqref{lem:glue-ii} sends a fraction $v \circ \sigma^{-1}$ to the fraction $\Psi(v) \circ \Psi(\sigma)^{-1}$.
	Pick $B, D \in \mathcal{Q}$ and a morphism $u\colon \Psi B \to \Psi D$.
	By \eqref{lem:glue-ii}, there exist morphisms $\sigma\colon B^\prime \to B$ with cone in $\mathcal{Q}_0$ and $v\colon B^\prime \to D$ such that $u \circ \Psi(\sigma) - \Psi(v)$ becomes zero in $\mathcal{D}/\mathcal{D}_0$.
	It follows from \Cref{lem:preliminaries-verdier}\eqref{lem:preliminaries-verdier-morphism} and \eqref{lem:glue-iii} that this difference factors as $\beta \circ \alpha$ for some $t^\prime \in \mathcal{Q}_0$ and morphisms $\alpha\colon \Psi B^\prime \to \Psi t^\prime$ and $\beta\colon \Psi t^\prime \to \Psi D$.
	By \eqref{lem:glue-i}, there exist morphisms $\widetilde{\alpha}$ and $\widetilde{\beta}$ of $\mathcal{Q}$ with $\alpha = \Psi(\widetilde{\alpha})$ and $\beta = \Psi(\widetilde{\beta})$.
	Replacing $v$ by $v + \widetilde{\beta} \circ \widetilde{\alpha}$, we may assume that $\Psi(v) = u \circ \Psi(\sigma)$.

	Choose a distinguished triangle
	\begin{displaymath}
		t[-1] \xrightarrow{\theta} B^\prime \xrightarrow{\sigma} B \xrightarrow{\pi} t
	\end{displaymath}
	with $t \in \mathcal{Q}_0$.
	Note that $\Psi(v \circ \theta) = u \circ \Psi(\sigma \circ \theta) = 0$ and $t[-1] \in \mathcal{Q}_0$.
	Hence, by \eqref{lem:glue-i}, $v \circ \theta = 0$.
	Therefore, $v = \widetilde{u} \circ \sigma$ for some $\widetilde{u}\colon B \to D$.
	It follows that $(\Psi(\widetilde{u}) - u) \circ \Psi(\sigma) = 0$.
	Thus, $\Psi(\widetilde{u}) - u = \delta \circ \Psi(\pi)$ for some $\delta\colon \Psi t \to \Psi D$.
	By \eqref{lem:glue-i}, $\delta = \Psi(\widetilde{\delta})$ for some $\widetilde{\delta}\colon t \to D$.
	Hence, $u = \Psi(\widetilde{u} - \widetilde{\delta} \circ \pi)$.
	Therefore, $\Psi$ is full.
	By \Cref{lem:thick}\eqref{lem:thick-full}, if $\Psi$ kills no nonzero object, then it is faithful.
\end{proof}

\begin{definition}
	\label{def:triangulated-integral}
	An algebraic space $W$ is \textbf{integral} if it is reduced and $|W|$ is irreducible.
	Let $W$ be a Noetherian algebraic space.
	Then $W$ is decent (see \Cref{subsubsec:conventions-algebraic-spaces}).
	For such $W$, this notion of integrality agrees with \cite[\href{https://stacks.math.columbia.edu/tag/0AD4}{Tag 0AD4}]{StacksProject}.
	Moreover, $|W|$ is sober \cite[\href{https://stacks.math.columbia.edu/tag/04ZG}{Tag 04ZG}]{StacksProject}.
	If $W$ is integral, then the generic point of $|W|$ is the \textbf{generic point} of $W$.
\end{definition}

\begin{lemma}
	\label{lem:triangulated-integral}
	Let $W$ be an integral Noetherian algebraic space with generic point $\eta$.
	Then the following hold:
	\begin{enumerate}[label=(\arabic*), ref=\arabic*]
		\item\label{lem:triangulated-integral-affine}
		An open subspace of $W$ containing $\eta$ always contains an open subspace $W_0 = \operatorname{Spec}(A)$ of $W$ which is an affine scheme and contains $\eta$.
		For every such $W_0$, the ring $A$ is a Noetherian domain with fraction field $\kappa(\eta)$.
		Moreover, the morphism $\operatorname{Spec}(\kappa(\eta)) \to W$ is flat.
		\item\label{lem:triangulated-integral-ideal}
		Let $\mathcal{I} \subseteq \mathcal{O}_W$ be a nonzero ideal.
		Then $\operatorname{Supp}(\mathcal{I}) = |W|$ and $\eta \not\in \operatorname{Supp}(\mathcal{O}_W/\mathcal{I})$.
	\end{enumerate}
\end{lemma}

\begin{proof}
	\hfill
	\begin{enumerate}[label=(\arabic*)]
		\item An open subspace of $W$ containing $\eta$ is quasi-separated, and its underlying space is irreducible.
		By \cite[\href{https://stacks.math.columbia.edu/tag/0ADC}{Tag 0ADC}]{StacksProject}, it has an open subspace which contains $\eta$ and is a scheme.
		Let $W_0$ be an affine open neighborhood of $\eta$ in this scheme.
		As $W_0$ is Noetherian, reduced, and irreducible, $A$ is a Noetherian domain.
		The composite $\operatorname{Spec}(\operatorname{Frac}(A)) \to W_0 \to W$ is a monomorphism representing $\eta$.
		Hence, $\operatorname{Frac}(A) = \kappa(\eta)$ (see \Cref{subsubsec:conventions-algebraic-spaces}).
		This composite is a localization followed by an open immersion, and hence, flat.

		\item By \cite[\href{https://stacks.math.columbia.edu/tag/07TZ}{Tag 07TZ}]{StacksProject}, the supports of $\mathcal{I}$ and $\mathcal{O}_W/\mathcal{I}$ are closed.
		Suppose that $\eta \not\in \operatorname{Supp}(\mathcal{I})$.
		Then $\mathcal{I}$ vanishes on an open subspace $U$ of $W$ containing $\eta$.
		Let $\varphi\colon \operatorname{Spec}(B) \to W$ be an \'{e}tale morphism.
		Then $B$ is Noetherian and reduced.
		As $W$ is decent and $|W|$ is irreducible, $|\varphi|$ maps every minimal prime of $B$ to $\eta \in |U|$ \cite[\href{https://stacks.math.columbia.edu/tag/0ABV}{Tag 0ABV}]{StacksProject}.
		Hence, the ideal $\mathcal{I}(\operatorname{Spec}(B))$ of $B$ vanishes in $B_{\mathfrak{p}}$ for every minimal prime $\mathfrak{p}$ of $B$.
		As $B$ is reduced, this ideal is zero.
		Consequently, $\mathcal{I} = 0$.
		This is a contradiction.
		Thus, $\eta \in \operatorname{Supp}(\mathcal{I})$.
		Hence, $\operatorname{Supp}(\mathcal{I}) = |W|$.
		Let $W_0 = \operatorname{Spec}(A)$ be as in \eqref{lem:triangulated-integral-affine}.
		Then $\mathcal{I}|_{W_0} \neq 0$.
		Therefore, $\mathcal{I}(W_0)$ contains a nonzero element $s$ of the domain $A$.
		Thus, $\mathcal{O}_W/\mathcal{I}$ vanishes on the open subscheme $D(s)$ of $W_0$, which contains $\eta$.
	\end{enumerate}
\end{proof}

\begin{definition}
	\label{def:euler-index}
	Let $P$ be a proper algebraic space over a field $\kappa$.
	Then $P$ is Noetherian (see \Cref{subsubsec:conventions-algebraic-spaces}).
	Pick a coherent $\mathcal{O}_P$-module $\mathcal{F}$.
	By \Cref{lem:basic}\eqref{lem:basic-coh}, \Cref{lem:sites-affine}\eqref{lem:sites-affine-coherent} and \eqref{lem:sites-affine-global}, the $\kappa$-vector spaces $H^q(P, \mathcal{F})$ are finite dimensional and vanish for all but finitely many $q$.
	Set
	\begin{displaymath}
		\chi(P, \mathcal{F}) := \sum_q (-1)^q \dim_\kappa H^q(P, \mathcal{F}).
	\end{displaymath}
	Denote by $d(P)$ the non-negative generator of the subgroup of $\mathbb{Z}$ generated by the integers $\chi(P, \mathcal{F})$ for all coherent $\mathcal{O}_P$-modules $\mathcal{F}$.
	In particular, $d(\emptyset) = 0$.
\end{definition}

\begin{lemma}
	\label{lem:triangulated-index-point}
	Let $P$ be a proper algebraic space over a field $\kappa$.
	Then the following hold:
	\begin{enumerate}[label=(\arabic*), ref=\arabic*]
		\item\label{lem:triangulated-index-point-closed}
		Let $L$ be a field and $p\colon \operatorname{Spec}(L) \to P$ a closed immersion.
		Then $L$ is finite over $\kappa$, and $\mathbf{R}\Gamma(P, p_\ast L)$ is the $\kappa$-vector space $L$ placed in degree $0$.
		In particular, $\chi(P, p_\ast L) = [L : \kappa]$.
		\item\label{lem:triangulated-index-point-nonempty}
		Suppose that $P$ is nonempty.
		Then $P$ has a closed point $y$.
		The morphism $\operatorname{Spec}(\kappa(y)) \to P$ is a closed immersion and $\kappa(y)$ is finite over $\kappa$.
		Moreover, $d(P) \geq 1$.
		\item\label{lem:triangulated-index-point-rational}
		If $P$ has a $\kappa$-rational point, then $d(P) = 1$.
	\end{enumerate}
\end{lemma}

\begin{proof}
	\hfill
	\begin{enumerate}[label=(\arabic*)]
		\item As $p$ and $P \to \operatorname{Spec}(\kappa)$ are of finite type, $L$ is a finitely generated $\kappa$-algebra.
		Hence, it is finite over $\kappa$ \cite[\href{https://stacks.math.columbia.edu/tag/00FV}{Tag 00FV}]{StacksProject}.
		Since $p$ is affine, $\mathbf{R}p_\ast L = p_\ast L$ \cite[\href{https://stacks.math.columbia.edu/tag/073H}{Tag 073H}]{StacksProject}.
		Hence, by \eqref{eq:preliminaries-leray}, $H^q(P, p_\ast L) \cong H^q(\operatorname{Spec}(L), L)$.
		By \Cref{lem:sites-affine}\eqref{lem:sites-affine-equivalence}, this is $L$ for $q = 0$ and zero otherwise.

		\item By \cite[\href{https://stacks.math.columbia.edu/tag/04ZG}{Tag 04ZG}]{StacksProject}, $|P|$ is Noetherian and sober, and hence, quasi-compact and Kolmogorov.
		As $|P|$ is nonempty, it has a closed point $y$ \cite[\href{https://stacks.math.columbia.edu/tag/005E}{Tag 005E}]{StacksProject}.
		The morphism $\operatorname{Spec}(\kappa(y)) \to P$ is a closed immersion \cite[\href{https://stacks.math.columbia.edu/tag/0AHB}{Tag 0AHB}]{StacksProject}.
		By \eqref{lem:triangulated-index-point-closed}, the remaining claims hold.

		\item A $\kappa$-rational point is a section $p\colon \operatorname{Spec}(\kappa) \to P$ of the separated morphism $P \to \operatorname{Spec}(\kappa)$.
		Hence, it is a closed immersion \cite[\href{https://stacks.math.columbia.edu/tag/03KP}{Tag 03KP}]{StacksProject}.
		By \eqref{lem:triangulated-index-point-closed}, $\chi(P, p_\ast\kappa) = 1$.
	\end{enumerate}
\end{proof}

\begin{notation}
	\label{not:triangulated-closed-immersion}
	Let $i\colon W \to X$ be a closed immersion of Noetherian algebraic spaces.
	The space $|W|$ is identified with the closed subset $|i|(|W|)$ of $|X|$.
	For every quasi-coherent $\mathcal{O}_W$-module $\mathcal{F}$, we have $\mathbf{R}i_\ast\mathcal{F} = i_\ast\mathcal{F}$ \cite[\href{https://stacks.math.columbia.edu/tag/073H}{Tag 073H}]{StacksProject}.
	Hence, $i_\ast$ is exact on quasi-coherent modules.
	By \Cref{lem:basic}\eqref{lem:basic-coh}, $\mathbf{R}i_\ast$ maps coherent $\mathcal{O}_W$-modules supported in a closed subset $S \subseteq |W|$ into $D^b_{\operatorname{coh},S}(X)$.
\end{notation}

\begin{lemma}
	\label{lem:triangulated-generic-pushforward}
	Let $f\colon Y \to X$ be a proper morphism of Noetherian algebraic spaces.
	Suppose $i\colon W \to X$ is an integral closed subspace with generic point $\eta$.
	Set $x := |i|(\eta)$.
	Consider a coherent module $\mathcal{F}$ on $Y \times_X \operatorname{Spec}(\kappa(x))$.
	For every integer $q$, set
	\begin{displaymath}
		n_q := \dim_{\kappa(x)} H^q(Y \times_X \operatorname{Spec}(\kappa(x)), \mathcal{F}).
	\end{displaymath}
	Then there exist a coherent $\mathcal{O}_Y$-module $\mathcal{G}$ supported in $|f|^{-1}(|W|)$ and a closed subset $S \subsetneq |W|$ with the following property.
	For every integer $q$, there exist coherent $\mathcal{O}_W$-modules $\mathcal{N}_q$ and $\mathcal{M}_q$ and morphisms $u_q\colon \mathcal{M}_q \to \mathcal{N}_q$ and $v_q\colon \mathcal{M}_q \to \mathcal{O}_W^{\oplus n_q}$ such that $\mathcal{H}^q(\mathbf{R}f_\ast\mathcal{G}) \cong i_\ast\mathcal{N}_q$ and the kernels and cokernels of $u_q$ and $v_q$ are supported in $S$.
\end{lemma}

\begin{proof}
	Denote by $i^\prime\colon Y \times_X W \to Y$ and $f^\prime\colon Y \times_X W \to W$ the projections.
	Then $i^\prime$ is a closed immersion with image $|f|^{-1}(|W|)$, and $f^\prime$ is proper.
	Choose $W_0 = \operatorname{Spec}(A)$ as in \Cref{lem:triangulated-integral}\eqref{lem:triangulated-integral-affine}.
	The composite $\operatorname{Spec}(\kappa(\eta)) \to W \to X$ is a monomorphism representing $x$.
	Hence, $\kappa(\eta) = \kappa(x)$ and
	\begin{displaymath}
		(Y \times_X W) \times_W \operatorname{Spec}(\kappa(x)) = Y \times_X \operatorname{Spec}(\kappa(x)).
	\end{displaymath}
	The field $\kappa(x)$ is the colimit of the rings $A_s$ over the nonzero $s \in A$.
	Hence, by \cite[\href{https://stacks.math.columbia.edu/tag/07SF}{Tag 07SF}]{StacksProject}, $Y \times_X \operatorname{Spec}(\kappa(x))$ is the limit of the open subspaces $(Y \times_X W) \times_W D(s)$ of $Y \times_X W$, and the transition morphisms are affine.
	By \cite[\href{https://stacks.math.columbia.edu/tag/07V7}{Tags 07V7} and \href{https://stacks.math.columbia.edu/tag/07UB}{07UB}]{StacksProject}, there exist a nonzero $s \in A$ and a coherent module $\mathcal{G}_s$ on $(Y \times_X W) \times_W D(s)$ whose pullback is $\mathcal{F}$.
	Denote by $j\colon (Y \times_X W) \times_W D(s) \to Y \times_X W$ the inclusion.
	By \cite[\href{https://stacks.math.columbia.edu/tag/03M9}{Tag 03M9}]{StacksProject}, the module $j_\ast\mathcal{G}_s$ is quasi-coherent.
	Its restriction to the source of $j$ is $\mathcal{G}_s$.
	By \cite[\href{https://stacks.math.columbia.edu/tag/0853}{Tags 0853} and \href{https://stacks.math.columbia.edu/tag/07UB}{07UB}]{StacksProject}, it has a coherent submodule $\mathcal{G}^\prime$ whose restriction to the source of $j$ is $\mathcal{G}_s$.

	Set $\mathcal{G} := (i^\prime)_\ast\mathcal{G}^\prime$ and $\mathcal{N}_q := \mathbf{R}^q(f^\prime)_\ast\mathcal{G}^\prime$.
	The module $\mathcal{G}$ is coherent and supported in $|f|^{-1}(|W|)$.
	By \Cref{lem:basic}\eqref{lem:basic-coh}, $\mathcal{N}_q$ is coherent and vanishes for all but finitely many $q$.
	As $f \circ i^\prime = i \circ f^\prime$ and $\mathbf{R}(i^\prime)_\ast\mathcal{G}^\prime = (i^\prime)_\ast\mathcal{G}^\prime$ (see \Cref{not:triangulated-closed-immersion}), we have $\mathbf{R}f_\ast\mathcal{G} \cong \mathbf{R}i_\ast\mathbf{R}(f^\prime)_\ast\mathcal{G}^\prime$.
	Hence, by \Cref{not:triangulated-closed-immersion} and the truncation triangles of the bounded object $\mathbf{R}(f^\prime)_\ast\mathcal{G}^\prime$, we have $\mathcal{H}^q(\mathbf{R}f_\ast\mathcal{G}) \cong i_\ast\mathcal{N}_q$.
	Set $N_q := \mathcal{N}_q(W_0)$.
	It is a finite $A$-module.
	The morphism $\operatorname{Spec}(\kappa(x)) \to W$ is flat (see \Cref{lem:triangulated-integral}\eqref{lem:triangulated-integral-affine}).
	By flat base change \cite[\href{https://stacks.math.columbia.edu/tag/073K}{Tag 073K}]{StacksProject} and \Cref{lem:sites-affine}\eqref{lem:sites-affine-global}, we have
	\begin{displaymath}
		N_q \otimes_A \kappa(x) \cong H^q(Y \times_X \operatorname{Spec}(\kappa(x)), \mathcal{F}).
	\end{displaymath}
	Pick elements of $N_q$ which form a basis of $N_q \otimes_A \kappa(x)$.
	These elements define a homomorphism $A^{\oplus n_q} \to N_q$.
	Its kernel and cokernel are finite $A$-modules killed by $- \otimes_A \kappa(x)$.
	Hence, this kernel and this cokernel are annihilated by a nonzero element of $A$.
	As $\mathcal{N}_q = 0$ for all but finitely many $q$, there exists a nonzero $t \in A$ such that $\mathcal{N}_q|_{D(t)} \cong \mathcal{O}_{D(t)}^{\oplus n_q}$ for all $q$.
	The graph of this isomorphism is a coherent submodule of $(\mathcal{N}_q \oplus \mathcal{O}_W^{\oplus n_q})|_{D(t)}$.
	By \cite[\href{https://stacks.math.columbia.edu/tag/0853}{Tags 0853} and \href{https://stacks.math.columbia.edu/tag/07UB}{07UB}]{StacksProject}, it is the restriction of a coherent submodule $\mathcal{M}_q \subseteq \mathcal{N}_q \oplus \mathcal{O}_W^{\oplus n_q}$.
	Set $S := |W| \setminus |D(t)|$.
	It is a proper closed subset of $|W|$.
	Denote by $u_q$ and $v_q$ the two projections of $\mathcal{M}_q$.
	These projections restrict to isomorphisms over $D(t)$.
	Hence, the kernels and cokernels of $u_q$ and $v_q$ are supported in $S$.
	This completes the proof.
\end{proof}

\begin{theorem}
	\label{thm:index}
	Let $f\colon Y \to X$ be a proper morphism of Noetherian algebraic spaces.
	Suppose $Z \subseteq |X|$ is a closed subset such that the fiber $Y \times_X \operatorname{Spec}(\kappa(x))$ is nonempty for every $x \in Z$ (e.g.\ if $f$ is surjective).
	Denote by $\mathcal{E}$ the smallest triangulated subcategory of $D^b_{\operatorname{coh},Z}(X)$ containing $\mathbf{R}f_\ast B$ for every $B \in D^b_{\operatorname{coh},|f|^{-1}(Z)}(Y)$.
	Then the following hold:
	\begin{enumerate}[label=(\arabic*), ref=\arabic*]
		\item\label{thm:index-dense}
		The subcategory $\mathcal{E}$ is dense in $D^b_{\operatorname{coh},Z}(X)$.
		Equivalently, the smallest thick subcategory of $D^b_{\operatorname{coh},Z}(X)$ containing $\mathbf{R}f_\ast D^b_{\operatorname{coh},|f|^{-1}(Z)}(Y)$ is $D^b_{\operatorname{coh},Z}(X)$.
		\item
		If $d(Y \times_X \operatorname{Spec}(\kappa(x))) = 1$ for every $x \in Z$, then $\mathcal{E} = D^b_{\operatorname{coh},Z}(X)$.
	\end{enumerate}
\end{theorem}

\begin{proof}
	Set $\mathcal{D} := D^b_{\operatorname{coh},Z}(X)$.
	By \Cref{lem:basic}\eqref{lem:basic-coh}, the objects $\mathbf{R}f_\ast B$ lie in $\mathcal{D}$.
	Moreover, by \Cref{lem:summand}\eqref{lem:summand-thick}, the two formulations of \eqref{thm:index-dense} are equivalent.
	By the truncation triangles, every object of $\mathcal{D}$ is obtained from its cohomology sheaves by finitely many shifts and cones.
	These cohomology sheaves are coherent modules supported in $Z$.

	The two claims rest on the following d\'{e}vissage.
	Let $\mathcal{C} \neq \mathcal{D}$ be a triangulated subcategory of $\mathcal{D}$.
	Then there exists an integral closed subspace $i\colon W \to X$ with $|W| \subseteq Z$ such that $i_\ast\mathcal{O}_W \not\in \mathcal{C}$ and $D^b_{\operatorname{coh},S}(X) \subseteq \mathcal{C}$ for every closed subset $S \subsetneq |W|$.
	Indeed, as $|X|$ is Noetherian, there exists a closed subset $Z^\prime \subseteq Z$ which is minimal among the closed subsets $S \subseteq Z$ with $D^b_{\operatorname{coh},S}(X) \not\subseteq \mathcal{C}$.
	Hence, there exists a coherent $\mathcal{O}_X$-module supported in $Z^\prime$ which does not lie in $\mathcal{C}$.
	By \cite[\href{https://stacks.math.columbia.edu/tag/07UR}{Tag 07UR}]{StacksProject}, this module has a finite filtration whose successive quotients are of the form $i_\ast\mathcal{I}$ for integral closed subspaces $i\colon W \to X$ and submodules $\mathcal{I} \subseteq \mathcal{O}_W$.
	One of these quotients satisfies $i_\ast\mathcal{I} \not\in \mathcal{C}$.
	Then $\mathcal{I} \cong i^\ast i_\ast\mathcal{I}$ is coherent \cite[\href{https://stacks.math.columbia.edu/tag/04CJ}{Tags 04CJ} and \href{https://stacks.math.columbia.edu/tag/07UB}{07UB}]{StacksProject}.
	Hence, $\mathcal{I}$ is a nonzero ideal of $\mathcal{O}_W$.
	By \Cref{lem:triangulated-integral}\eqref{lem:triangulated-integral-ideal}, the support of $i_\ast\mathcal{I}$ is $|W|$.
	It is contained in $Z^\prime$.
	Hence, by the minimality of $Z^\prime$, it equals $Z^\prime$.
	Thus, $|W| = Z^\prime$ and $D^b_{\operatorname{coh},S}(X) \subseteq \mathcal{C}$ for every closed subset $S \subsetneq |W|$.
	The support of $\mathcal{O}_W/\mathcal{I}$ is closed \cite[\href{https://stacks.math.columbia.edu/tag/07TZ}{Tag 07TZ}]{StacksProject}.
	By \Cref{lem:triangulated-integral}\eqref{lem:triangulated-integral-ideal}, it does not contain the generic point of $W$.
	Hence, $i_\ast(\mathcal{O}_W/\mathcal{I}) \in \mathcal{C}$ (see \Cref{not:triangulated-closed-immersion}).
	The short exact sequence
	\begin{displaymath}
		0 \to i_\ast\mathcal{I} \to i_\ast\mathcal{O}_W \to i_\ast(\mathcal{O}_W/\mathcal{I}) \to 0
	\end{displaymath}
	gives $i_\ast\mathcal{O}_W \not\in \mathcal{C}$.
	Set $x := |i|(\eta)$ for the generic point $\eta$ of $W$.
	We prove the two claims as follows:
	\begin{enumerate}[label=(\arabic*)]
		\item Denote by $\mathcal{C}$ the thick subcategory of direct summands of objects of $\mathcal{E}$ (see \Cref{lem:summand}\eqref{lem:summand-thick}).
		Suppose that $\mathcal{C} \neq \mathcal{D}$.
		Let $i\colon W \to X$ be given by the d\'{e}vissage.
		The fiber $Y \times_X \operatorname{Spec}(\kappa(x))$ is nonempty.
		By \Cref{lem:triangulated-index-point}\eqref{lem:triangulated-index-point-closed} and \eqref{lem:triangulated-index-point-nonempty}, it has a coherent module $\mathcal{F}$ whose cohomology vanishes in degrees $q \neq 0$ and has dimension $r \geq 1$ over $\kappa(x)$ in degree $0$.
		Let $\mathcal{G}$, $S$, $\mathcal{N}_q$, $\mathcal{M}_q$, $u_q$, and $v_q$ be as in \Cref{lem:triangulated-generic-pushforward} for $\mathcal{F}$.
		Then $n_0 = r$ and $n_q = 0$ for $q \neq 0$.
		As $\mathcal{G}$ is supported in $|f|^{-1}(|W|) \subseteq |f|^{-1}(Z)$, we have $\mathbf{R}f_\ast\mathcal{G} \in \mathcal{E} \subseteq \mathcal{C}$.
		If $q \neq 0$, then $\mathcal{M}_q = \ker(v_q)$ is supported in $S$.
		Hence, the image and the cokernel of $u_q$ are supported in $S$.
		Thus, $\mathcal{N}_q$ is supported in $S$.
		Consequently, $\mathcal{H}^q(\mathbf{R}f_\ast\mathcal{G}) \cong i_\ast\mathcal{N}_q$ lies in $D^b_{\operatorname{coh},S}(X) \subseteq \mathcal{C}$ for $q \neq 0$.
		By the truncation triangles, $i_\ast\mathcal{N}_0 \in \mathcal{C}$.
		Since the cohomology sheaves of the cones of $i_\ast u_0$ and $i_\ast v_0$ are the direct images of the kernels and cokernels of $u_0$ and $v_0$, these cones lie in $D^b_{\operatorname{coh},S}(X) \subseteq \mathcal{C}$.
		It follows that $i_\ast\mathcal{M}_0$ and $i_\ast\mathcal{O}_W^{\oplus r}$ lie in $\mathcal{C}$.
		Thus, the direct summand $i_\ast\mathcal{O}_W$ of $i_\ast\mathcal{O}_W^{\oplus r}$ lies in $\mathcal{C}$.
		This is a contradiction.

		\item Since the isomorphism classes of coherent $\mathcal{O}_X$-modules and the morphisms between two objects of $D(X)$ form sets, $\mathcal{D}$ is essentially small.
		Denote by $K_0(\mathcal{D})$ its Grothendieck group \cite[Definition 23.41(2)]{Gortz/Wedhorn:2023}.
		By \eqref{thm:index-dense}, $\mathcal{E}$ is dense.
		Hence, by \cite[Theorem 2.1]{Thomason:1997}, there exists a subgroup $H \subseteq K_0(\mathcal{D})$ such that an object of $\mathcal{D}$ lies in $\mathcal{E}$ if, and only if, its class lies in $H$.
		For an object $a$ of $\mathcal{D}$, denote by $[a]$ its class in $K_0(\mathcal{D})/H$.
		Then $[a] = 0$ if, and only if, $a \in \mathcal{E}$.
		These classes are additive on distinguished triangles.
		In particular, for a short exact sequence
		\begin{displaymath}
			0 \to \mathcal{F}^\prime \to \mathcal{F} \to \mathcal{F}^{\prime\prime} \to 0
		\end{displaymath}
		of coherent $\mathcal{O}_X$-modules supported in $Z$, we have $[\mathcal{F}] = [\mathcal{F}^\prime] + [\mathcal{F}^{\prime\prime}]$.
		By the truncation triangles and \cite[Remark 23.42]{Gortz/Wedhorn:2023}, $[a] = \sum_q (-1)^q [\mathcal{H}^q(a)]$.

		Suppose that $\mathcal{E} \neq \mathcal{D}$.
		Let $i\colon W \to X$ be given by the d\'{e}vissage for $\mathcal{C} = \mathcal{E}$.
		Then $[a] = 0$ for every object $a$ of $\mathcal{D}$ supported in a proper closed subset of $|W|$.
		By hypothesis, there exist coherent modules $\mathcal{F}_1, \ldots, \mathcal{F}_m$ on $Y \times_X \operatorname{Spec}(\kappa(x))$ and integers $c_1, \ldots, c_m$ with
		\begin{displaymath}
			\sum_j c_j \chi(Y \times_X \operatorname{Spec}(\kappa(x)), \mathcal{F}_j) = 1.
		\end{displaymath}
		For each $j$, let $n_{j,q}$, $\mathcal{G}_j$, $S_j$, $\mathcal{N}_{j,q}$, $\mathcal{M}_{j,q}$, $u_{j,q}$, and $v_{j,q}$ be as in \Cref{lem:triangulated-generic-pushforward} for $\mathcal{F}_j$.
		The direct images under $i_\ast$ of the kernels and cokernels of $u_{j,q}$ and $v_{j,q}$ are supported in $S_j \subsetneq |W|$.
		Hence, these direct images have class zero.
		It follows that
		\begin{displaymath}
			[i_\ast\mathcal{N}_{j,q}] = [i_\ast\mathcal{M}_{j,q}] = n_{j,q} [i_\ast\mathcal{O}_W].
		\end{displaymath}
		As $\mathcal{G}_j$ is supported in $|f|^{-1}(Z)$, we have $\mathbf{R}f_\ast\mathcal{G}_j \in \mathcal{E}$.
		Hence,
		\begin{displaymath}
			\begin{aligned}
				0 = \sum_j c_j [\mathbf{R}f_\ast\mathcal{G}_j]
				&= \sum_j c_j \sum_q (-1)^q [i_\ast\mathcal{N}_{j,q}]
				\\&= \sum_j c_j \chi(Y \times_X \operatorname{Spec}(\kappa(x)), \mathcal{F}_j) [i_\ast\mathcal{O}_W] = [i_\ast\mathcal{O}_W].
			\end{aligned}
		\end{displaymath}
		The second equality holds because $\mathcal{H}^q(\mathbf{R}f_\ast\mathcal{G}_j) \cong i_\ast\mathcal{N}_{j,q}$.
		For the third, we use the previous equalities and the definition of $\chi$.
		Thus, $i_\ast\mathcal{O}_W \in \mathcal{E}$.
		This is a contradiction.
	\end{enumerate}
\end{proof}

\begin{corollary}
	\label{cor:image}
	Let $f\colon Y \to X$ be a proper morphism of Noetherian algebraic spaces satisfying $\mathcal{O}_X \cong \mathbf{R}f_\ast\mathcal{O}_Y$.
	Suppose that $Z \subseteq |X|$ is a closed subset such that $\Phi^Z_f$ is fully faithful.
	Then its essential image is a dense triangulated subcategory of $D^b_{\operatorname{coh},Z}(X)$.
	If $d(Y \times_X \operatorname{Spec}(\kappa(x))) = 1$ for every $x \in Z$, then $\Phi^Z_f$ is an equivalence.
	In particular, if $X = \operatorname{Spec}(S)$ for a Noetherian local ring $S$, $Z = \{x\}$ for the closed point $x$ of $X$, and $Y \times_X \operatorname{Spec}(\kappa(x))$ has a $\kappa(x)$-rational point, then $\Phi^Z_f$ is an equivalence.
\end{corollary}

\begin{proof}
	By \Cref{lem:preliminaries-phi-conservative} and \Cref{lem:thick}\eqref{lem:thick-full}, the essential image of $\Phi^Z_f$ is a triangulated subcategory.
	As it contains $\mathbf{R}f_\ast B = \Phi^Z_f(B)$ for every $B \in D^b_{\operatorname{coh},|f|^{-1}(Z)}(Y)$, it contains the subcategory $\mathcal{E}$ of \Cref{thm:index}.
	By \Cref{lem:basic}\eqref{lem:basic-unit}, $f$ is surjective.
	Hence, all its fibers are nonempty (see \Cref{subsubsec:conventions-algebraic-spaces}).
	Thus, \Cref{thm:index} gives the first two claims.
	By \Cref{lem:triangulated-index-point}\eqref{lem:triangulated-index-point-rational}, the last claim holds.
\end{proof}

\begin{definition}
	\label{def:triangulated-tor}
	A proper morphism $a\colon V \to W$ of Noetherian algebraic spaces has \textbf{finite Tor dimension} if there exists an integer $n \geq 0$ such that $\mathcal{H}^q(\mathbf{L}a^\ast\mathcal{F}) = 0$ for all quasi-coherent $\mathcal{O}_W$-modules $\mathcal{F}$ and $q < -n$.
\end{definition}

\begin{lemma}
	\label{lem:triangulated-tor-regular}
	Let $a\colon V \to W$ be a proper morphism of Noetherian algebraic spaces.
	Then the following hold:
	\begin{enumerate}[label=(\arabic*), ref=\arabic*]
		\item\label{lem:triangulated-tor-regular-bounded}
		Suppose that $a$ has finite Tor dimension.
		Then $\mathbf{L}a^\ast$ maps $D^b_{\operatorname{coh},T}(W)$ into $D^b_{\operatorname{coh},|a|^{-1}(T)}(V)$ for every closed subset $T \subseteq |W|$.
		\item\label{lem:triangulated-tor-regular-regular}
		Suppose that $W$ is regular of finite dimension $e$ \cite[\href{https://stacks.math.columbia.edu/tag/04N6}{Tag 04N6}]{StacksProject}.
		Then $a$ has finite Tor dimension, and one can take $n = e$.
	\end{enumerate}
\end{lemma}

\begin{proof}
	\hfill
	\begin{enumerate}[label=(\arabic*)]
		\item Pick $E \in D^b_{\operatorname{coh},T}(W)$.
		By \Cref{lem:basic}\eqref{lem:basic-pullback}, $\mathbf{L}a^\ast E$ lies in $D^-_{\operatorname{coh}}(V)$ and is supported in $|a|^{-1}(T)$.
		It is bounded below.
		Indeed, $E$ is obtained from the objects $\mathcal{H}^q(E)[-q]$ by finitely many cones.
		Moreover, for every $q$, we have
		\begin{displaymath}
			\mathbf{L}a^\ast(\mathcal{H}^q(E)[-q]) \in D^{\geq q-n}(V).
		\end{displaymath}

		\item Let $\mathcal{F}$ be a quasi-coherent $\mathcal{O}_W$-module.
		Pick \'{e}tale morphisms $\operatorname{Spec}(A) \to W$ and $\operatorname{Spec}(B) \to V \times_W \operatorname{Spec}(A)$.
		These \'{e}tale morphisms induce a morphism $b\colon \operatorname{Spec}(B) \to \operatorname{Spec}(A)$.
		For all such choices, the images of the composites $\operatorname{Spec}(B) \to V$ cover $|V|$.
		By \cite[\href{https://stacks.math.columbia.edu/tag/0D6D}{Tag 0D6D}]{StacksProject}, the restriction of $\mathbf{L}a^\ast\mathcal{F}$ to $\operatorname{Spec}(B)$ is $\mathbf{L}b^\ast(\mathcal{F}|_{\operatorname{Spec}(A)})$.
		Let $M$ be the $A$-module corresponding to $\mathcal{F}|_{\operatorname{Spec}(A)}$.
		By \Cref{lem:sites-affine}\eqref{lem:sites-affine-morphism}, $\mathbf{L}b^\ast(\mathcal{F}|_{\operatorname{Spec}(A)})$ corresponds to $M \otimes^{\mathbf{L}}_A B$.
		The ring $A$ is regular of dimension at most $e$ \cite[\href{https://stacks.math.columbia.edu/tag/04N5}{Tags 04N5} and \href{https://stacks.math.columbia.edu/tag/04N6}{04N6}]{StacksProject}.
		Hence, its global dimension is at most $e$ \cite[\href{https://stacks.math.columbia.edu/tag/00OE}{Tag 00OE}]{StacksProject}.
		It follows that $\operatorname{Tor}^A_q(M, B) = 0$ for $q > e$.
		By \Cref{lem:sites-local}\eqref{lem:sites-local-zero}, $\mathbf{L}a^\ast\mathcal{F} \in D^{\geq -e}(V)$.
	\end{enumerate}
\end{proof}

\begin{lemma}
	\label{lem:composition-tor}
	Let $a\colon V \to W$ and $b\colon W \to X$ be proper morphisms of Noetherian algebraic spaces.
	Suppose that $a$ satisfies $\mathcal{O}_W \cong \mathbf{R}a_\ast\mathcal{O}_V$.
	Consider a closed subset $T \subseteq |X|$ such that $\mathbf{L}a^\ast$ maps $D^b_{\operatorname{coh},|b|^{-1}(T)}(W)$ into $D^b_{\operatorname{coh}}(V)$ (e.g.\ if $a$ has finite Tor dimension; see \Cref{lem:triangulated-tor-regular}\eqref{lem:triangulated-tor-regular-bounded}).
	Then $\mathbf{R}a_\ast$ induces an exact equivalence
	\begin{displaymath}
		D^b_{\operatorname{coh},|b \circ a|^{-1}(T)}(V)/\ker(\mathbf{R}(b \circ a)_\ast) \to D^b_{\operatorname{coh},|b|^{-1}(T)}(W)/\ker(\mathbf{R}b_\ast).
	\end{displaymath}
	Its composite with $\Phi^T_b$ is isomorphic to $\Phi^T_{b \circ a}$.
	Hence, $\Phi^T_{b \circ a}$ is fully faithful (resp.\ an equivalence) if, and only if, $\Phi^T_b$ is such.
\end{lemma}

\begin{proof}
	Set $\mathcal{A} := D^b_{\operatorname{coh},|b \circ a|^{-1}(T)}(V)$ and $\mathcal{B} := D^b_{\operatorname{coh},|b|^{-1}(T)}(W)$.
	Denote by $Q_{\mathcal{A}}$ and $Q_{\mathcal{B}}$ the quotient functors of $\mathcal{A}$ by $\ker(\mathbf{R}(b \circ a)_\ast)$ and of $\mathcal{B}$ by $\ker(\mathbf{R}b_\ast)$.
	By \Cref{lem:basic}\eqref{lem:basic-coh}, $\mathbf{R}a_\ast$ maps $\mathcal{A}$ into $\mathcal{B}$.
	Moreover, by hypothesis and \Cref{lem:basic}\eqref{lem:basic-pullback}, $\mathbf{L}a^\ast$ maps $\mathcal{B}$ into $\mathcal{A}$.
	By \Cref{lem:basic}\eqref{lem:basic-unit}, the unit $\eta\colon \operatorname{id} \to \mathbf{R}a_\ast \circ \mathbf{L}a^\ast$ is an isomorphism on $D_{\operatorname{qc}}(W)$.
	Pick $A \in \mathcal{A}$.
	As $A$ and $\mathbf{L}a^\ast\mathbf{R}a_\ast A$ lie in $\mathcal{A}$, so does the cone of the counit $\epsilon_A$.
	By \Cref{lem:basic}\eqref{lem:basic-factor}, it is killed by $\mathbf{R}a_\ast$.

	Note that $\mathbf{R}(b \circ a)_\ast \cong \mathbf{R}b_\ast \circ \mathbf{R}a_\ast$.
	Moreover, on $\mathcal{B}$, we have
	\begin{displaymath}
		\mathbf{R}(b \circ a)_\ast \circ \mathbf{L}a^\ast \cong \mathbf{R}b_\ast \circ \mathbf{R}a_\ast \circ \mathbf{L}a^\ast \cong \mathbf{R}b_\ast.
	\end{displaymath}
	Hence, $\mathbf{R}a_\ast$ maps $\ker(\mathbf{R}(b \circ a)_\ast) \cap \mathcal{A}$ into $\ker(\mathbf{R}b_\ast)$.
	Similarly, $\mathbf{L}a^\ast$ maps $\ker(\mathbf{R}b_\ast) \cap \mathcal{B}$ into $\ker(\mathbf{R}(b \circ a)_\ast)$.
	By \Cref{lem:preliminaries-verdier}\eqref{lem:preliminaries-verdier-universal}, $\mathbf{R}a_\ast$ and $\mathbf{L}a^\ast$ induce exact functors
	\begin{displaymath}
		\begin{aligned}
			\Psi\colon \mathcal{A}/\ker(\mathbf{R}(b \circ a)_\ast) &\to \mathcal{B}/\ker(\mathbf{R}b_\ast),
			\\ \Lambda\colon \mathcal{B}/\ker(\mathbf{R}b_\ast) &\to \mathcal{A}/\ker(\mathbf{R}(b \circ a)_\ast).
		\end{aligned}
	\end{displaymath}
	These functors satisfy $\Psi \circ Q_{\mathcal{A}} = Q_{\mathcal{B}} \circ \mathbf{R}a_\ast$ and $\Lambda \circ Q_{\mathcal{B}} = Q_{\mathcal{A}} \circ \mathbf{L}a^\ast$.

	By \Cref{lem:preliminaries-verdier}\eqref{lem:preliminaries-verdier-natural}, the isomorphism
	\begin{displaymath}
		\Phi^T_b \circ \Psi \circ Q_{\mathcal{A}} = \mathbf{R}b_\ast \circ \mathbf{R}a_\ast \cong \mathbf{R}(b \circ a)_\ast = \Phi^T_{b \circ a} \circ Q_{\mathcal{A}}
	\end{displaymath}
	is an isomorphism $\Phi^T_b \circ \Psi \cong \Phi^T_{b \circ a}$.
	Similarly, $Q_{\mathcal{B}}(\eta)$ is an isomorphism $\operatorname{id} \to \Psi \circ \Lambda$.
	Finally, $Q_{\mathcal{A}}(\epsilon)$ is a natural transformation $\Lambda \circ \Psi \to \operatorname{id}$.
	As the cone of each $\epsilon_A$ lies in $\ker(\mathbf{R}(b \circ a)_\ast) \cap \mathcal{A}$, it is an isomorphism.
	Thus, $\Psi$ is an equivalence with quasi-inverse $\Lambda$.
\end{proof}

\begin{lemma}
	\label{lem:composition-full}
	Let $a\colon V \to W$ and $b\colon W \to X$ be proper morphisms of Noetherian algebraic spaces.
	Suppose that the unit $\mathcal{O}_W \to \mathbf{R}a_\ast\mathcal{O}_V$ has a left inverse in $D(W)$ (e.g.\ if $a$ satisfies $\mathcal{O}_W \cong \mathbf{R}a_\ast\mathcal{O}_V$).
	Consider a closed subset $T \subseteq |X|$.
	Then the following hold:
	\begin{enumerate}[label=(\arabic*), ref=\arabic*]
		\item\label{lem:composition-full-functor}
		The functor $\mathbf{R}a_\ast$ induces an exact functor
		\begin{displaymath}
			\Psi\colon D^b_{\operatorname{coh},|b \circ a|^{-1}(T)}(V)/\ker(\mathbf{R}(b \circ a)_\ast) \to D^b_{\operatorname{coh},|b|^{-1}(T)}(W)/\ker(\mathbf{R}b_\ast).
		\end{displaymath}
		Moreover, $\Phi^T_b \circ \Psi \cong \Phi^T_{b \circ a}$.
		\item\label{lem:composition-full-full}
		If $\Phi^T_{b \circ a}$ is full, then $\Phi^T_b$ is fully faithful.
		\item\label{lem:composition-full-image}
		The essential image of $\Phi^T_b$ contains the essential image of $\Phi^T_{b \circ a}$.
	\end{enumerate}
	In particular, if $\Phi^T_{b \circ a}$ is an equivalence (resp.\ fully faithful with dense image), then so is $\Phi^T_b$.
\end{lemma}

\begin{proof}
	Set $\mathcal{A} := D^b_{\operatorname{coh},|b \circ a|^{-1}(T)}(V)$ and $\mathcal{B} := D^b_{\operatorname{coh},|b|^{-1}(T)}(W)$.
	Denote by $Q_{\mathcal{A}}$ and $Q_{\mathcal{B}}$ the quotient functors of $\mathcal{A}$ by $\ker(\mathbf{R}(b \circ a)_\ast)$ and of $\mathcal{B}$ by $\ker(\mathbf{R}b_\ast)$.

	\begin{enumerate}[label=(\arabic*)]
		\item
		Since $|b \circ a|^{-1}(T) = |a|^{-1}(|b|^{-1}(T))$, it follows from \Cref{lem:basic}\eqref{lem:basic-coh} that $\mathbf{R}a_\ast$ maps $\mathcal{A}$ into $\mathcal{B}$.
		Since $\mathbf{R}b_\ast \circ \mathbf{R}a_\ast \cong \mathbf{R}(b \circ a)_\ast$, it maps $\ker(\mathbf{R}(b \circ a)_\ast) \cap \mathcal{A}$ into $\ker(\mathbf{R}b_\ast)$.
		By \Cref{lem:preliminaries-verdier}\eqref{lem:preliminaries-verdier-universal}, there exists an exact functor $\Psi$ with $\Psi \circ Q_{\mathcal{A}} = Q_{\mathcal{B}} \circ \mathbf{R}a_\ast$.
		By \Cref{lem:preliminaries-verdier}\eqref{lem:preliminaries-verdier-natural}, the isomorphism
		\begin{displaymath}
			\Phi^T_b \circ \Psi \circ Q_{\mathcal{A}} = \mathbf{R}b_\ast \circ \mathbf{R}a_\ast \cong \mathbf{R}(b \circ a)_\ast = \Phi^T_{b \circ a} \circ Q_{\mathcal{A}}
		\end{displaymath}
		is an isomorphism $\Phi^T_b \circ \Psi \cong \Phi^T_{b \circ a}$.

		\item
		We first show that, for every $B \in \mathcal{B}$, there exist $B^\prime \in \mathcal{A}$ and morphisms $\iota_B\colon B \to \mathbf{R}a_\ast B^\prime$ and $\rho_B\colon \mathbf{R}a_\ast B^\prime \to B$ of $\mathcal{B}$ with $\rho_B \circ \iota_B = \operatorname{id}_B$.
		By \Cref{lem:basic}\eqref{lem:basic-r}, there exists an integer $r \geq 0$ such that $\mathbf{R}a_\ast$ maps $D^{\leq 0}_{\operatorname{qc}}(V)$ into $D^{\leq r}_{\operatorname{qc}}(W)$.
		Choose an integer $c$ with $B \in D^{\geq c}(W)$.
		By \Cref{lem:basic}\eqref{lem:basic-pullback}, $\mathbf{L}a^\ast B$ lies in $D^-_{\operatorname{coh}}(V)$ and is supported in $|b \circ a|^{-1}(T)$.
		Hence, $B^\prime := \tau_{\geq c-r}\mathbf{L}a^\ast B$ lies in $\mathcal{A}$.
		Moreover, $\mathbf{R}a_\ast B^\prime$ lies in $\mathcal{B}$.
		Consider the distinguished triangle
		\begin{displaymath}
			\tau_{\leq c-r-1}\mathbf{L}a^\ast B \xrightarrow{t} \mathbf{L}a^\ast B \xrightarrow{\pi} B^\prime \to (\tau_{\leq c-r-1}\mathbf{L}a^\ast B)[1].
		\end{displaymath}
		Denote by $\eta_B\colon B \to \mathbf{R}a_\ast\mathbf{L}a^\ast B$ the unit.
		By hypothesis and \Cref{lem:completion-unit-tensor}, $\eta_B$ has a left inverse $\lambda$.
		Since $\mathbf{R}a_\ast(\tau_{\leq c-r-1}\mathbf{L}a^\ast B) \in D^{\leq c-1}(W)$ and $B \in D^{\geq c}(W)$, we have $\lambda \circ \mathbf{R}a_\ast(t) = 0$ \cite[\href{https://stacks.math.columbia.edu/tag/06XS}{Tag 06XS}]{StacksProject}.
		Hence, $\lambda = \rho_B \circ \mathbf{R}a_\ast(\pi)$ for a morphism $\rho_B\colon \mathbf{R}a_\ast B^\prime \to B$.
		Set $\iota_B := \mathbf{R}a_\ast(\pi) \circ \eta_B$.
		Then $\rho_B \circ \iota_B = \lambda \circ \eta_B = \operatorname{id}_B$.

		Suppose that $\Phi^T_{b \circ a}$ is full.
		By \eqref{lem:composition-full-functor}, $\Phi^T_b \circ \Psi$ is full.
		Pick $B, D \in \mathcal{B}$ and a morphism $u\colon \mathbf{R}b_\ast B \to \mathbf{R}b_\ast D$.
		Let $(B^\prime, \iota_B, \rho_B)$ and $(D^\prime, \iota_D, \rho_D)$ be as in the previous paragraph for $B$ and $D$.
		Then there exists a morphism $v\colon B^\prime \to D^\prime$ of $\mathcal{A}/\ker(\mathbf{R}(b \circ a)_\ast)$ with
		\begin{displaymath}
			\Phi^T_b(\Psi(v)) = \mathbf{R}b_\ast(\iota_D) \circ u \circ \mathbf{R}b_\ast(\rho_B).
		\end{displaymath}
		Since $\Phi^T_b \circ Q_{\mathcal{B}} = \mathbf{R}b_\ast$, it follows that
		\begin{displaymath}
			\Phi^T_b(Q_{\mathcal{B}}(\rho_D) \circ \Psi(v) \circ Q_{\mathcal{B}}(\iota_B)) = \mathbf{R}b_\ast(\rho_D \circ \iota_D) \circ u \circ \mathbf{R}b_\ast(\rho_B \circ \iota_B) = u.
		\end{displaymath}
		Hence, $\Phi^T_b$ is full.
		By \Cref{lem:preliminaries-phi-conservative}, it is fully faithful.

		\item
		By \eqref{lem:composition-full-functor}, $\Phi^T_{b \circ a}(A) \cong \Phi^T_b(\Psi(A))$ for every $A \in \mathcal{A}$.
	\end{enumerate}
	By \eqref{lem:composition-full-full} and \eqref{lem:composition-full-image}, the last claim holds.
\end{proof}

%%%%%%%%%%%%%%%%%%%%%%%%%%%%%%%%%%%%%
\section{Reduction to points}
\label{sec:reduction-to-points}
%%%%%%%%%%%%%%%%%%%%%%%%%%%%%%%%%%%%%

\begin{setup}
	\label{setup:pointwise}
	Let $f\colon Y \to X$ be a proper morphism of Noetherian algebraic spaces satisfying $\mathcal{O}_X \cong \mathbf{R}f_\ast\mathcal{O}_Y$.
	For a closed subset $T \subseteq |X|$, set
	\begin{displaymath}
		\mathcal{K}_T := \ker(\mathbf{R}f_\ast) \cap D^b_{\operatorname{coh},|f|^{-1}(T)}(Y) \textrm{ and } \mathcal{Q}_T := D^b_{\operatorname{coh},|f|^{-1}(T)}(Y)/\mathcal{K}_T.
	\end{displaymath}
	By \Cref{def:supported-functor}, $\Phi^T_f$ is an exact functor $\mathcal{Q}_T \to D^b_{\operatorname{coh},T}(X)$.
	An object or a morphism $\alpha$ of $D(Y)$ is \textbf{killed by} $\mathbf{R}f_\ast$ if $\mathbf{R}f_\ast(\alpha) = 0$.
\end{setup}

\begin{remark}
	\label{rem:pointwise-setup}
	Assume \Cref{setup:pointwise}.
	Then the following hold:
	\begin{enumerate}[label=(\arabic*), ref=\arabic*]
		\item\label{rem:pointwise-setup-quotients}
		Let $T^\prime \subseteq T \subseteq |X|$ be closed subsets.
		A morphism of $D^b_{\operatorname{coh},|f|^{-1}(T)}(Y)$ is zero in $\mathcal{Q}_T$ if, and only if, it factors through an object of $\mathcal{K}_T$ (see \Cref{lem:preliminaries-verdier}\eqref{lem:preliminaries-verdier-morphism}).
		Since $\mathcal{K}_{T^\prime} \subseteq \mathcal{K}_T$, the inclusion induces an exact functor $\mathcal{Q}_{T^\prime} \to \mathcal{Q}_T$ (see \Cref{lem:preliminaries-verdier}\eqref{lem:preliminaries-verdier-universal}).
		Its composite with $\Phi^T_f$ is $\Phi^{T^\prime}_f$ followed by the inclusion of $D^b_{\operatorname{coh},T^\prime}(X)$ into $D^b_{\operatorname{coh},T}(X)$.
		\item\label{rem:pointwise-setup-base-change}
		Let $g\colon X^\prime \to X$ be a flat morphism of Noetherian algebraic spaces.
		Denote by $p^\prime\colon Y \times_X X^\prime \to X^\prime$ and $q^\prime\colon Y \times_X X^\prime \to Y$ the projections.
		By \Cref{lem:preliminaries-flat-base-change}\eqref{lem:preliminaries-flat-base-change-iso} and \eqref{lem:preliminaries-flat-base-change-proper}, $p^\prime$ satisfies \Cref{setup:pointwise}.
		Moreover, by \Cref{lem:preliminaries-flat-base-change}\eqref{lem:preliminaries-flat-base-change-iso}, there exists an isomorphism
		\begin{equation}
			\label{eq:pointwise-base-change}
			\mathbf{L}g^\ast\mathbf{R}f_\ast M \cong \mathbf{R}(p^\prime)_\ast\mathbf{L}(q^\prime)^\ast M
		\end{equation}
		natural in $M \in D_{\operatorname{qc}}(Y)$.
		Let $T \subseteq |X|$ be closed.
		Since $f \circ q^\prime = g \circ p^\prime$, the preimages of $T$ in $|Y \times_X X^\prime|$ under these two morphisms agree.
		As $q^\prime$ is flat, $\mathbf{L}(q^\prime)^\ast$ maps $D^b_{\operatorname{coh},|f|^{-1}(T)}(Y)$ into $D^b_{\operatorname{coh},|p^\prime|^{-1}(|g|^{-1}(T))}(Y \times_X X^\prime)$ (see \Cref{lem:preliminaries-flat-pullback}\eqref{lem:preliminaries-flat-pullback-coh}).
		By \eqref{eq:pointwise-base-change}, it maps objects and morphisms killed by $\mathbf{R}f_\ast$ to objects and morphisms killed by $\mathbf{R}(p^\prime)_\ast$.
		If $g$ is \'{e}tale, then $\mathbf{L}(q^\prime)^\ast$ is the restriction $M \mapsto M|_{Y \times_X X^\prime}$.
	\end{enumerate}
\end{remark}

\begin{reminder}
	\label{remind:pointwise-etale-noetherian}
	Let $X$ be a Noetherian algebraic space.
	Note that every quasi-compact quasi-separated algebraic space \'{e}tale over $X$ is Noetherian (see \Cref{lem:sites-local}\eqref{lem:sites-local-affine}).
	Moreover, every open subspace of $X$ is such a space.
	Indeed, it is quasi-compact because $|X|$ is a Noetherian topological space.
	It is quasi-separated because open immersions are separated and $X$ is quasi-separated.
	See \cite[\href{https://stacks.math.columbia.edu/tag/04ZG}{Tags 04ZG}, \href{https://stacks.math.columbia.edu/tag/03E4}{03E4}, \href{https://stacks.math.columbia.edu/tag/042R}{042R}, and \href{https://stacks.math.columbia.edu/tag/03KQ}{03KQ}]{StacksProject}.
\end{reminder}

\begin{reminder}
	\label{remind:pointwise-ed-square}
	Let $W$ be an algebraic space and $U \subseteq W$ an open subspace.
	Denote by $T$ the reduced closed subspace of $W$ with $|T| = |W| \setminus |U|$.
	Recall that an \textbf{elementary distinguished square} $(U \subseteq W, j\colon V \to W)$ consists of $U$ and an \'{e}tale morphism $j\colon V \to W$ such that the projection $V \times_W T \to T$ is an isomorphism \cite[\href{https://stacks.math.columbia.edu/tag/08GM}{Tag 08GM}]{StacksProject}.
	Its \textbf{closed complement} is $|W| \setminus |U|$.
	The following hold:
	\begin{enumerate}[label=(\arabic*), ref=\arabic*]
		\item\label{remind:pointwise-ed-square-covering}
		Let $(U \subseteq W, j\colon V \to W)$ be an elementary distinguished square.
		Since $|T|$ lies in the image of $|j|$, the morphisms $U \to W$ and $V \to W$ form an \'{e}tale covering.
		\item\label{remind:pointwise-ed-square-base-change}
		Let $(U \subseteq W, j\colon V \to W)$ be an elementary distinguished square and $h\colon W^\prime \to W$ a morphism of algebraic spaces.
		By \cite[\href{https://stacks.math.columbia.edu/tag/08GN}{Tag 08GN}]{StacksProject}, the open subspace of $W^\prime$ with underlying set $|h|^{-1}(|U|)$ and the projection $V \times_W W^\prime \to W^\prime$ form an elementary distinguished square.
		Its closed complement is $|h|^{-1}(|W| \setminus |U|)$.
		\item\label{remind:pointwise-ed-square-open}
		Let $V$ be an open subspace of $W$ with $|U| \cup |V| = |W|$.
		Then $U$ and the inclusion $V \to W$ form an elementary distinguished square because $V \times_W T \to T$ is a surjective open immersion.
	\end{enumerate}
\end{reminder}

\begin{lemma}
	\label{lem:phantom-criterion}
	In \Cref{setup:pointwise}, let $T \subseteq |X|$ be closed.
	Then $\Phi^T_f$ is fully faithful if, and only if, every morphism of $D^b_{\operatorname{coh},|f|^{-1}(T)}(Y)$ killed by $\mathbf{R}f_\ast$ factors through an object of $\ker(\mathbf{R}f_\ast) \cap D^b_{\operatorname{coh},|f|^{-1}(T)}(Y)$.
	Moreover, every morphism of $D^b_{\operatorname{coh},|f|^{-1}(T)}(Y)$ killed by $\mathbf{R}f_\ast$ is the composite of two morphisms of $D^b_{\operatorname{coh},|f|^{-1}(T)}(Y)$ killed by $\mathbf{R}f_\ast$.
\end{lemma}

\begin{proof}
	Set $\mathcal{A} := D^b_{\operatorname{coh},|f|^{-1}(T)}(Y)$.
	By \Cref{lem:basic}\eqref{lem:basic-r}, there exists an integer $r \geq 0$ such that $\mathbf{R}f_\ast$ maps $D^{\leq 0}_{\operatorname{qc}}(Y)$ into $D^{\leq r}_{\operatorname{qc}}(X)$.
	Moreover, $\mathbf{R}f_\ast$ maps $D^{\geq c}(Y)$ into $D^{\geq c}(X)$ for every integer $c$.
	Let $L \in D^-_{\operatorname{coh}}(Y)$ be supported in $|f|^{-1}(T)$ and $c$ an integer.
	Denote by $\pi\colon L \to \tau_{\geq c-r}L$ the truncation morphism.
	Then $\tau_{\geq c-r}L \in \mathcal{A}$.
	By \cite[\href{https://stacks.math.columbia.edu/tag/06XS}{Tag 06XS}]{StacksProject}, every morphism from $\tau_{\leq c-r-1}L$ to an object of $D^{\geq c}(Y)$ is zero.
	Hence, every morphism from $L$ to an object of $D^{\geq c}(Y)$ factors through $\pi$.
	Moreover, $\operatorname{cone}(\pi) \cong (\tau_{\leq c-r-1}L)[1]$ lies in $D^{\leq c-r-2}_{\operatorname{qc}}(Y)$.
	It follows that
	\begin{equation}
		\label{eq:pointwise-truncation}
		\mathbf{R}f_\ast(\operatorname{cone}(\pi)) \in D^{\leq c-2}(X).
	\end{equation}

	Suppose that $\Phi^T_f$ is fully faithful.
	Let $\alpha$ be a morphism of $\mathcal{A}$ killed by $\mathbf{R}f_\ast$.
	Then $\Phi^T_f$ maps the image of $\alpha$ in $\mathcal{Q}_T$ to zero.
	Hence, this image is zero.
	Thus, $\alpha$ factors through an object of $\mathcal{K}_T$.

	Conversely, suppose that every morphism of $\mathcal{A}$ killed by $\mathbf{R}f_\ast$ is zero in $\mathcal{Q}_T$.
	By \Cref{lem:preliminaries-phi-conservative}, it suffices to show that $\Phi^T_f$ is full.
	Pick $B, D \in \mathcal{A}$, a morphism $u\colon \mathbf{R}f_\ast B \to \mathbf{R}f_\ast D$, and an integer $c$ with $B, D \in D^{\geq c}(Y)$.
	By \Cref{lem:basic}\eqref{lem:basic-coh} and \eqref{lem:basic-pullback}, the object $L := \mathbf{L}f^\ast\mathbf{R}f_\ast B$ lies in $D^-_{\operatorname{coh}}(Y)$ and is supported in $|f|^{-1}(T)$.
	Hence, there exist morphisms $a\colon \tau_{\geq c-r}L \to B$ and $b\colon \tau_{\geq c-r}L \to D$ of $\mathcal{A}$ such that $a \circ \pi = \epsilon_B$ and $b \circ \pi = \epsilon_D \circ \mathbf{L}f^\ast(u)$.
	Set $e := \mathbf{R}f_\ast(\pi) \circ \eta_{\mathbf{R}f_\ast B}$.
	Then, by a triangle identity, $\mathbf{R}f_\ast(a) \circ e = \operatorname{id}$.
	By the naturality of $\eta$ and a triangle identity, we have
	\begin{displaymath}
		\mathbf{R}f_\ast(b) \circ e = \mathbf{R}f_\ast(\epsilon_D) \circ \mathbf{R}f_\ast\mathbf{L}f^\ast(u) \circ \eta_{\mathbf{R}f_\ast B} = \mathbf{R}f_\ast(\epsilon_D) \circ \eta_{\mathbf{R}f_\ast D} \circ u = u.
	\end{displaymath}
	Choose a distinguished triangle
	\begin{displaymath}
		A \xrightarrow{h} \tau_{\geq c-r}L \xrightarrow{a} B \to A[1].
	\end{displaymath}
	Then $A \in \mathcal{A}$.
	For every $i$, the morphism $\mathcal{H}^i(\mathbf{R}f_\ast(a))$ is a split epimorphism with section $\mathcal{H}^i(e)$.
	Hence, the long exact cohomology sequences give
	\begin{displaymath}
		\mathcal{H}^i(\mathbf{R}f_\ast A) \cong \ker \mathcal{H}^i(\mathbf{R}f_\ast(a)) \cong \operatorname{coker} \mathcal{H}^i(e) \cong \mathcal{H}^i(\operatorname{cone}(e)).
	\end{displaymath}
	By \Cref{lem:basic}\eqref{lem:basic-unit}, $\eta_{\mathbf{R}f_\ast B}$ is an isomorphism.
	Hence, $\operatorname{cone}(e) \cong \mathbf{R}f_\ast(\operatorname{cone}(\pi))$.
	By \eqref{eq:pointwise-truncation}, $\mathbf{R}f_\ast A \in D^{\leq c-2}(X)$.
	Since $\mathbf{R}f_\ast D \in D^{\geq c}(X)$, it follows that $\mathbf{R}f_\ast(b \circ h) = 0$.
	By hypothesis, $b \circ h = 0$ in $\mathcal{Q}_T$.
	Applying $\operatorname{Hom}_{\mathcal{Q}_T}(-, D)$ to the image of the triangle in $\mathcal{Q}_T$, we obtain a morphism $v\colon B \to D$ of $\mathcal{Q}_T$ with $v \circ a = b$.
	Consequently,
	\begin{displaymath}
		\Phi^T_f(v) = \Phi^T_f(v) \circ \mathbf{R}f_\ast(a) \circ e = \mathbf{R}f_\ast(b) \circ e = u.
	\end{displaymath}

	For the last claim, let $\alpha\colon B \to D$ be a morphism of $\mathcal{A}$ killed by $\mathbf{R}f_\ast$.
	Denote by $\theta\colon B \to C$ the morphism to a cone of $\epsilon_B$.
	By \Cref{lem:basic}\eqref{lem:basic-factor}, $C$ lies in $D^-_{\operatorname{coh}}(Y)$, is supported in $|f|^{-1}(T)$, and satisfies $\mathbf{R}f_\ast C = 0$.
	Moreover, $\alpha = \alpha^\prime \circ \theta$ for some $\alpha^\prime\colon C \to D$.
	For an integer $c$ with $D \in D^{\geq c}(Y)$, denote by $\pi\colon C \to \tau_{\geq c-r}C$ the truncation morphism.
	Then $\alpha^\prime = \beta \circ \pi$ for some $\beta\colon \tau_{\geq c-r}C \to D$.
	Hence, $\alpha = \beta \circ (\pi \circ \theta)$ is a composite of two morphisms of $\mathcal{A}$.
	The morphism $\mathbf{R}f_\ast(\pi \circ \theta)$ factors through $\mathbf{R}f_\ast C = 0$.
	Moreover, since $\mathbf{R}f_\ast C = 0$, we have $\mathbf{R}f_\ast(\tau_{\geq c-r}C) \cong \mathbf{R}f_\ast(\operatorname{cone}(\pi))$.
	By \eqref{eq:pointwise-truncation}, this object lies in $D^{\leq c-2}(X)$.
	Since $\mathbf{R}f_\ast D \in D^{\geq c}(X)$, it follows that $\mathbf{R}f_\ast(\beta) = 0$.
\end{proof}

\begin{lemma}
	\label{lem:regular-base}
	Let $S$ be a regular Noetherian local ring.
	Suppose $p\colon Z \to \operatorname{Spec}(S)$ is a proper morphism of algebraic spaces satisfying $\mathcal{O}_{\operatorname{Spec}(S)} \cong \mathbf{R}p_\ast\mathcal{O}_Z$.
	Then $\Phi^T_p$ is an equivalence for every closed subset $T \subseteq \operatorname{Spec}(S)$.
\end{lemma}

\begin{proof}
	The algebraic space $Z$ is separated and of finite type over $\operatorname{Spec}(S)$, and hence, Noetherian.
	By \cite[\href{https://stacks.math.columbia.edu/tag/0AFS}{Tag 0AFS}]{StacksProject}, $\operatorname{Spec}(S)$ is regular of dimension $\dim S$.
	Hence, $p$ has finite Tor dimension (see \Cref{lem:triangulated-tor-regular}\eqref{lem:triangulated-tor-regular-regular}).
	By \Cref{lem:composition-tor} for $a = p$ and $b = \operatorname{id}_{\operatorname{Spec}(S)}$, $\Phi^T_p$ is an equivalence if, and only if, $\Phi^T_{\operatorname{id}}$ is such.
	The latter holds because $\ker(\mathbf{R}\operatorname{id}_\ast)$ consists of the zero objects.
\end{proof}

\begin{lemma}
	\label{lem:excision}
	Let $W$ be a Noetherian algebraic space.
	Suppose $(U \subseteq W, j\colon V \to W)$ is an elementary distinguished square with $V$ quasi-compact quasi-separated.
	Set $T := |W| \setminus |U|$.
	Then the following hold:
	\begin{enumerate}[label=(\arabic*), ref=\arabic*]
		\item\label{lem:excision-hom}
		Let $E, A \in D(W)$ with $E$ supported in $T$.
		Then the restriction to $V$ gives bijections
		\begin{displaymath}
			\begin{aligned}
				&\operatorname{Hom}_{D(W)}(E, A) \to \operatorname{Hom}_{D(V)}(E|_V, A|_V),
				\\&\operatorname{Hom}_{D(W)}(A, E) \to \operatorname{Hom}_{D(V)}(A|_V, E|_V).
			\end{aligned}
		\end{displaymath}
		\item\label{lem:excision-equivalence}
		Let $Z \subseteq T$ be a closed subset.
		Then the restriction to $V$ is an equivalence $D^b_{\operatorname{coh},Z}(W) \to D^b_{\operatorname{coh},|j|^{-1}(Z)}(V)$ with quasi-inverse $\mathbf{R}j_\ast$.
		\item\label{lem:excision-source}
		Assume \Cref{setup:pointwise} with $X = W$.
		Denote by $p\colon Y \times_X V \to V$ and $q\colon Y \times_X V \to Y$ the projections.
		Let $Z \subseteq T$ be a closed subset.
		Then \eqref{lem:excision-hom} and \eqref{lem:excision-equivalence} hold for the elementary distinguished square formed by the open subspace $Y \times_X U$ of $Y$ and $q$.
		Its closed complement is $|f|^{-1}(T)$.
		Moreover, the restriction to $Y \times_X V$ is an equivalence
		\begin{displaymath}
			D^b_{\operatorname{coh},|f|^{-1}(Z)}(Y) \to D^b_{\operatorname{coh},|p|^{-1}(|j|^{-1}(Z))}(Y \times_X V).
		\end{displaymath}
		Under this equivalence, the objects killed by $\mathbf{R}f_\ast$ correspond to the objects killed by $\mathbf{R}p_\ast$.
		The restriction induces an equivalence
		\begin{displaymath}
			\mathcal{Q}_Z \to D^b_{\operatorname{coh},|p|^{-1}(|j|^{-1}(Z))}(Y \times_X V)/\ker(\mathbf{R}p_\ast).
		\end{displaymath}
		The isomorphism \eqref{eq:pointwise-base-change} for $g = j$ induces an isomorphism between the composite of this equivalence with $\Phi^{|j|^{-1}(Z)}_p$ and the composite of $\Phi^Z_f$ with the restriction to $V$.
		In particular, $\Phi^Z_f$ is fully faithful (resp.\ an equivalence) if, and only if, $\Phi^{|j|^{-1}(Z)}_p$ is such.
	\end{enumerate}
\end{lemma}

\begin{proof}
	Let $j_!$ be the left adjoint of the restriction to $V$ \cite[\href{https://stacks.math.columbia.edu/tag/08FJ}{Tag 08FJ}]{StacksProject}.
	By \cite[\href{https://stacks.math.columbia.edu/tag/08GG}{Tag 08GG}]{StacksProject}, the unit $E \to \mathbf{R}j_\ast(E|_V)$ and the counit $j_!(E|_V) \to E$ are isomorphisms for every $E \in D(W)$ supported in $T$.
	Moreover, the counit $(\mathbf{R}j_\ast F)|_V \to F$ is an isomorphism for every $F \in D(V)$ supported in $|j|^{-1}(T)$.

	\begin{enumerate}[label=(\arabic*), ref=\arabic*]
		\item
		Denote by $\gamma\colon j_!(E|_V) \to E$ the counit and by $\eta^\prime$ the unit of the adjunction between $j_!$ and the restriction.
		Consider the composite of the bijections
		\begin{displaymath}
			\operatorname{Hom}_{D(W)}(E, A) \to \operatorname{Hom}_{D(W)}(j_!(E|_V), A) \to \operatorname{Hom}_{D(V)}(E|_V, A|_V).
		\end{displaymath}
		By a triangle identity, it sends $\varphi$ to $\varphi|_V \circ \gamma|_V \circ \eta^\prime_{E|_V} = \varphi|_V$.
		In the same way, the unit $E \to \mathbf{R}j_\ast(E|_V)$ gives the second bijection.
		\item
		The restriction to $V$ maps $D^b_{\operatorname{coh},Z}(W)$ into $D^b_{\operatorname{coh},|j|^{-1}(Z)}(V)$.
		Let $M \in D^b_{\operatorname{coh},|j|^{-1}(Z)}(V)$.
		Then, by the first paragraph, $(\mathbf{R}j_\ast M)|_V \cong M$.
		By \Cref{lem:sites-local}\eqref{lem:sites-local-functors}, $(\mathbf{R}j_\ast M)|_U$ is the direct image of the restriction of $M$ to $V \times_W U$.
		This restriction is zero because $|j|^{-1}(|U|)$ does not meet $|j|^{-1}(Z)$.
		As $U$ and $V$ cover $W$, \Cref{lem:sites-local} shows that $\mathbf{R}j_\ast M \in D^b_{\operatorname{coh},Z}(W)$.
		Hence, the unit and the counit above are isomorphisms on these subcategories.
		\item
		By \Cref{remind:pointwise-ed-square}\eqref{remind:pointwise-ed-square-base-change}, the open subspace $Y \times_X U$ of $Y$ and $q$ form an elementary distinguished square with closed complement $|f|^{-1}(T)$.
		The algebraic space $Y \times_X V$ is Noetherian because it is proper over $V$ and $V$ is Noetherian (see \Cref{lem:sites-local}\eqref{lem:sites-local-affine} and \Cref{subsubsec:conventions-algebraic-spaces}).
		Moreover, the preimage of $|f|^{-1}(Z)$ under $|q|$ is $|p|^{-1}(|j|^{-1}(Z))$.
		Hence, \eqref{lem:excision-equivalence} gives the first equivalence.
		Pick $B \in D^b_{\operatorname{coh},|f|^{-1}(Z)}(Y)$.
		Then, by \Cref{lem:basic}\eqref{lem:basic-coh}, $\mathbf{R}f_\ast B \in D^b_{\operatorname{coh},Z}(X)$.
		By \eqref{eq:pointwise-base-change}, there exists an isomorphism $(\mathbf{R}f_\ast B)|_V \cong \mathbf{R}p_\ast(B|_{Y \times_X V})$, natural in $B$.
		It follows from \eqref{lem:excision-equivalence} on $X$ that $\mathbf{R}f_\ast B = 0$ if, and only if, $\mathbf{R}p_\ast(B|_{Y \times_X V}) = 0$.
		Hence, the restriction and its quasi-inverse preserve the kernels of the direct images.
		By \Cref{lem:preliminaries-verdier}\eqref{lem:preliminaries-verdier-universal}, the restriction and $\mathbf{R}q_\ast$ induce exact functors between the Verdier quotients.
		By \Cref{lem:preliminaries-verdier}\eqref{lem:preliminaries-verdier-natural}, the unit and the counit of \eqref{lem:excision-equivalence} induce isomorphisms between the composites of these two functors and the identity functors.
		Thus, the restriction induces an equivalence of the Verdier quotients.
		In the same way, the natural isomorphism above induces an isomorphism between the composite of this equivalence with $\Phi^{|j|^{-1}(Z)}_p$ and the composite of $\Phi^Z_f$ with the restriction to $V$.
		By \eqref{lem:excision-equivalence}, the last claim holds.
	\end{enumerate}
\end{proof}

\begin{lemma}
	\label{lem:spaces-base-quotient}
	Let $W$ be a Noetherian algebraic space and $U \subseteq W$ an open subspace.
	Set $T := |W| \setminus |U|$.
	Suppose that $Z \subseteq |W|$ is a closed subset.
	Then the restriction to $U$ induces an equivalence
	\begin{displaymath}
		D^b_{\operatorname{coh},Z}(W)/D^b_{\operatorname{coh},Z \cap T}(W) \to D^b_{\operatorname{coh},Z \cap |U|}(U).
	\end{displaymath}
\end{lemma}

\begin{proof}
	The restriction to $U$ kills $D^b_{\operatorname{coh},Z \cap T}(W)$.
	Hence, it induces an exact functor on the Verdier quotient (see \Cref{lem:preliminaries-verdier}\eqref{lem:preliminaries-verdier-universal}).
	By \cite[Lemma A.5]{Lank:2026a}, this functor is an equivalence for $Z = |W|$.

	Let $\delta\colon a \to k$ be a morphism of $D^b_{\operatorname{coh}}(W)$ with $a$ supported in $Z$ and $k$ supported in $T$.
	We claim that $\delta$ factors as $a \xrightarrow{c} a^\prime \to k$ with $a^\prime \in D^b_{\operatorname{coh},Z \cap T}(W)$.
	Indeed, $a$ is pseudocoherent \cite[\href{https://stacks.math.columbia.edu/tag/08IK}{Tag 08IK}]{StacksProject}.
	Moreover, $k$ is bounded below and $U$ is quasi-compact (see \Cref{remind:pointwise-etale-noetherian}).
	By \cite[\href{https://stacks.math.columbia.edu/tag/0AEE}{Tag 0AEE}]{StacksProject}, there exist a perfect object $I$ of $D(W)$ and a morphism $I \to \mathcal{O}_W$ with the following two properties: its restriction to $U$ is an isomorphism, and the composite of $\delta$ with the induced morphism $s\colon I \otimes^{\mathbf{L}} a \to a$ is zero.
	Choose a distinguished triangle
	\begin{displaymath}
		I \to \mathcal{O}_W \to C \to I[1].
	\end{displaymath}
	By \cite[\href{https://stacks.math.columbia.edu/tag/08G9}{Tag 08G9}]{StacksProject}, $C$ is perfect.
	Moreover, $C$ is supported in $T$ because $C|_U = 0$.
	By tensoring with $a$, we obtain a distinguished triangle
	\begin{displaymath}
		I \otimes^{\mathbf{L}} a \xrightarrow{s} a \xrightarrow{c} C \otimes^{\mathbf{L}} a \to (I \otimes^{\mathbf{L}} a)[1].
	\end{displaymath}
	Set $a^\prime := C \otimes^{\mathbf{L}} a$.
	By \cite[\href{https://stacks.math.columbia.edu/tag/08G8}{Tags 08G8} and \href{https://stacks.math.columbia.edu/tag/09J9}{09J9}]{StacksProject}, $a^\prime$ is pseudocoherent.
	Hence, $a^\prime$ lies in $D^-_{\operatorname{coh}}(W)$ \cite[\href{https://stacks.math.columbia.edu/tag/08JL}{Tags 08JL} and \href{https://stacks.math.columbia.edu/tag/08IK}{08IK}]{StacksProject}.
	By \cite[\href{https://stacks.math.columbia.edu/tag/08G8}{Tag 08G8}]{StacksProject}, $C$ locally has finite Tor dimension.
	As $a$ is bounded and $W$ is quasi-compact, $a^\prime$ is bounded below.
	Since the restriction commutes with derived tensor products, $a^\prime$ restricts to zero on $U$ and on $W \setminus Z$.
	Hence, $a^\prime$ is supported in $Z \cap T$ (see \Cref{lem:sites-local}\eqref{lem:sites-local-zero}).
	As $\delta \circ s = 0$, $\delta$ factors through $c$.

	For faithfulness, let $v \circ s^{-1}$ be a morphism of the quotient whose restriction to $U$ is zero.
	Here $s\colon a_1 \to a$ and $v\colon a_1 \to b$ are morphisms of $D^b_{\operatorname{coh},Z}(W)$ with $\operatorname{cone}(s) \in D^b_{\operatorname{coh},Z \cap T}(W)$.
	Then $v|_U = 0$.
	By the case $Z = |W|$ and \Cref{lem:preliminaries-verdier}\eqref{lem:preliminaries-verdier-morphism}, $v$ factors through an object $k$ of $D^b_{\operatorname{coh},T}(W)$.
	It follows from the claim that the morphism $a_1 \to k$ factors through an object of $D^b_{\operatorname{coh},Z \cap T}(W)$.
	Hence, $v$ is zero in the quotient.

	For fullness, pick $a, b \in D^b_{\operatorname{coh},Z}(W)$ and a morphism $\psi\colon a|_U \to b|_U$.
	By the case $Z = |W|$, there exist morphisms $s\colon a_1 \to a$ and $v\colon a_1 \to b$ of $D^b_{\operatorname{coh}}(W)$ such that $\operatorname{cone}(s) \in D^b_{\operatorname{coh},T}(W)$ and $\psi \circ s|_U = v|_U$.
	It follows from the claim that the morphism $a \to \operatorname{cone}(s)$ factors as $a \xrightarrow{c} a^\prime \to \operatorname{cone}(s)$ with $a^\prime \in D^b_{\operatorname{coh},Z \cap T}(W)$.
	Choose a distinguished triangle
	\begin{displaymath}
		a_2 \xrightarrow{s_2} a \xrightarrow{c} a^\prime \to a_2[1].
	\end{displaymath}
	Then $a_2 \in D^b_{\operatorname{coh},Z}(W)$.
	The composite of $s_2$ with $a \to \operatorname{cone}(s)$ is zero.
	Hence, $s_2 = s \circ t$ for some $t\colon a_2 \to a_1$.
	Thus, $(v \circ t) \circ s_2^{-1}$ is a morphism of the quotient.
	Its restriction to $U$ is $\psi$.
	Indeed, we have
	\begin{displaymath}
		v|_U \circ t|_U = \psi \circ s|_U \circ t|_U = \psi \circ s_2|_U.
	\end{displaymath}

	For essential surjectivity, pick $E \in D^b_{\operatorname{coh},Z \cap |U|}(U)$.
	Denote by $V^\prime \subseteq W$ the open subspace with $|V^\prime| = |U| \cup (|W| \setminus Z)$ and by $\iota\colon U \to V^\prime$ the inclusion.
	By \Cref{lem:sites-local}\eqref{lem:sites-local-functors}, $(\mathbf{R}\iota_\ast E)|_U \cong E$.
	Moreover, $(\mathbf{R}\iota_\ast E)|_{W \setminus Z}$ is the direct image of $E|_{U \setminus Z} = 0$.
	As $U$ and $W \setminus Z$ cover $V^\prime$, \Cref{lem:sites-local} shows that $\mathbf{R}\iota_\ast E \in D^b_{\operatorname{coh}}(V^\prime)$.
	By the case $Z = |W|$ applied to $V^\prime \subseteq W$, there exists $G \in D^b_{\operatorname{coh}}(W)$ with $G|_{V^\prime} \cong \mathbf{R}\iota_\ast E$.
	Then $G|_{W \setminus Z} = 0$ and $G|_U \cong E$.
	Hence, $G \in D^b_{\operatorname{coh},Z}(W)$.
	Its image in the quotient is mapped to an object isomorphic to $E$.
\end{proof}

\begin{setup}
	\label{setup:pointwise-square}
	Assume \Cref{setup:pointwise}.
	Let $(U \subseteq X, j\colon V \to X)$ be an elementary distinguished square with $V = \operatorname{Spec}(A)$ affine.
	Set $T := |X| \setminus |U|$.
	Denote by $p\colon Y \times_X V \to V$ and $q\colon Y \times_X V \to Y$ the projections.
\end{setup}

\begin{remark}
	\label{rem:pointwise-square}
	In \Cref{setup:pointwise-square}, $A$ is Noetherian (see \Cref{lem:sites-local}\eqref{lem:sites-local-affine}).
	Moreover, $p$ satisfies \Cref{setup:pointwise} (see \Cref{rem:pointwise-setup}\eqref{rem:pointwise-setup-base-change}) and \Cref{lem:excision} applies.
\end{remark}

\begin{notation}
	\label{not:pointwise-koszul}
	Let $R$ be a Noetherian ring and $x_1, \ldots, x_m \in R$.
	We use the Koszul complexes $K_n$ and $K_n^\vee$ and the morphisms $\iota_C$ and $\pi_C$ of \Cref{lem:koszul}.
	Consider a morphism $h\colon Q \to \operatorname{Spec}(R)$ from a Noetherian algebraic space.
	For $C \in D(Q)$, write $K_n \otimes^{\mathbf{L}}_R C := \mathbf{L}h^\ast K_n \otimes^{\mathbf{L}} C$ and $K_n^\vee \otimes^{\mathbf{L}}_R C := \mathbf{L}h^\ast K_n^\vee \otimes^{\mathbf{L}} C$.
	By \Cref{lem:koszul}\eqref{lem:koszul-split}, if $C \in D^b_{\operatorname{coh}}(Q)$, then these objects lie in $D^b_{\operatorname{coh},|h|^{-1}(V(x_1, \ldots, x_m))}(Q)$.
\end{notation}

\begin{lemma}
	\label{lem:cross}
	In \Cref{setup:pointwise-square}, let $Z \subseteq |X|$ be closed.
	Then the following hold:
	\begin{enumerate}[label=(\arabic*), ref=\arabic*]
		\item\label{lem:cross-factor}
		Let $B \in D^b_{\operatorname{coh},|f|^{-1}(Z \cap T)}(Y)$.
		Suppose that $\kappa \in D^b_{\operatorname{coh}}(Y)$ satisfies $\mathbf{R}f_\ast\kappa = 0$.
		Then every morphism $B \to \kappa$ factors through an object of $\mathcal{K}_{Z \cap T}$.
		\item\label{lem:cross-roof}
		Let $B \in D^b_{\operatorname{coh},|f|^{-1}(Z \cap T)}(Y)$ and $D \in D^b_{\operatorname{coh},|f|^{-1}(Z)}(Y)$.
		Then every morphism $B \to D$ of $\mathcal{Q}_Z$ is represented by a roof $B \xleftarrow{\sigma} B^\prime \xrightarrow{v} D$ with $B^\prime \in D^b_{\operatorname{coh},|f|^{-1}(Z \cap T)}(Y)$ and $\operatorname{cone}(\sigma) \in \mathcal{K}_{Z \cap T}$.
		\item\label{lem:cross-ff}
		The functor $\mathcal{Q}_{Z \cap T} \to \mathcal{Q}_Z$ induced by the inclusion is fully faithful.
		\item\label{lem:cross-restrict}
		Suppose that $\Phi^{|j|^{-1}(Z)}_p$ is fully faithful.
		Then $\Phi^{|j|^{-1}(Z \cap T)}_p$ and $\Phi^{Z \cap T}_f$ are fully faithful.
		\item\label{lem:cross-bij}
		Suppose that $\Phi^{Z \cap T}_f$ is fully faithful.
		Let $B, D \in D^b_{\operatorname{coh},|f|^{-1}(Z)}(Y)$ be such that $B$ or $D$ is supported in $|f|^{-1}(Z \cap T)$.
		Then the map
		\begin{displaymath}
			\operatorname{Hom}_{\mathcal{Q}_Z}(B, D) \to \operatorname{Hom}_{D(X)}(\mathbf{R}f_\ast B, \mathbf{R}f_\ast D)
		\end{displaymath}
		induced by $\Phi^Z_f$ is bijective.
	\end{enumerate}
\end{lemma}

\begin{proof}
	By \Cref{rem:pointwise-square}, $A$ is Noetherian and $p$ satisfies \Cref{setup:pointwise}.
	Set $S := |j|^{-1}(Z \cap T)$ and $Y^\prime := Y \times_X V$.
	Choose $x_1, \ldots, x_m \in A$ with $V(x_1, \ldots, x_m) = S$.
	We form $K_n \otimes^{\mathbf{L}}_A C$ and $K_n^\vee \otimes^{\mathbf{L}}_A C$ for objects $C$ of $D(V)$ and of $D(Y^\prime)$.
	By \Cref{lem:excision}\eqref{lem:excision-source} for $Z \cap T$, the restriction is an equivalence
	\begin{displaymath}
		D^b_{\operatorname{coh},|f|^{-1}(Z \cap T)}(Y) \to D^b_{\operatorname{coh},|p|^{-1}(S)}(Y^\prime).
	\end{displaymath}
	It preserves the objects killed by the direct images.
	Moreover, it induces an equivalence
	\begin{displaymath}
		\mathcal{Q}_{Z \cap T} \to D^b_{\operatorname{coh},|p|^{-1}(S)}(Y^\prime)/\ker(\mathbf{R}p_\ast)
	\end{displaymath}
	compatible with $\Phi^{Z \cap T}_f$ and $\Phi^S_p$ via \eqref{eq:pointwise-base-change}.
	By \Cref{lem:excision}\eqref{lem:excision-source}, the bijections of \Cref{lem:excision}\eqref{lem:excision-hom} also hold for the restriction from $Y$ to $Y^\prime$ and objects supported in $|f|^{-1}(T)$.

	\begin{enumerate}[label=(\arabic*), ref=\arabic*]
		\item
		Pick a morphism $\phi\colon B \to \kappa$.
		By \Cref{lem:koszul}\eqref{lem:koszul-factor}, there exist $n$ and a morphism $\phi^\prime\colon B|_{Y^\prime} \to K_n^\vee \otimes^{\mathbf{L}}_A \kappa|_{Y^\prime}$ with $\phi|_{Y^\prime} = \pi_{\kappa|_{Y^\prime}} \circ \phi^\prime$.
		The object $K_n^\vee \otimes^{\mathbf{L}}_A \kappa|_{Y^\prime}$ lies in $D^b_{\operatorname{coh},|p|^{-1}(S)}(Y^\prime)$.
		By \Cref{lem:koszul}\eqref{lem:koszul-projection} and \eqref{eq:pointwise-base-change}, we have
		\begin{displaymath}
			\mathbf{R}p_\ast(K_n^\vee \otimes^{\mathbf{L}}_A \kappa|_{Y^\prime}) \cong K_n^\vee \otimes^{\mathbf{L}}_A \mathbf{R}p_\ast(\kappa|_{Y^\prime}) \cong K_n^\vee \otimes^{\mathbf{L}}_A (\mathbf{R}f_\ast\kappa)|_V = 0.
		\end{displaymath}
		Hence, there exists $\kappa_1 \in \mathcal{K}_{Z \cap T}$ with $\kappa_1|_{Y^\prime} \cong K_n^\vee \otimes^{\mathbf{L}}_A \kappa|_{Y^\prime}$.
		We use this isomorphism as an identification.
		Since $B$ and $\kappa_1$ are supported in $|f|^{-1}(T)$, \Cref{lem:excision}\eqref{lem:excision-hom} on $Y$ gives morphisms $h\colon B \to \kappa_1$ and $e\colon \kappa_1 \to \kappa$ with $h|_{Y^\prime} = \phi^\prime$ and $e|_{Y^\prime} = \pi_{\kappa|_{Y^\prime}}$.
		Then $(e \circ h)|_{Y^\prime} = \phi|_{Y^\prime}$.
		Applying \Cref{lem:excision}\eqref{lem:excision-hom} on $Y$ again, we obtain $\phi = e \circ h$.
		\item
		We represent the morphism by a roof $B \xleftarrow{\sigma_0} B_0 \xrightarrow{v_0} D$ with $\operatorname{cone}(\sigma_0) \in \mathcal{K}_Z$.
		Choose a distinguished triangle
		\begin{displaymath}
			B_0 \xrightarrow{\sigma_0} B \xrightarrow{\rho} \kappa \to B_0[1].
		\end{displaymath}
		Then $\kappa \in \mathcal{K}_Z$.
		By \eqref{lem:cross-factor}, $\rho = \rho_2 \circ \rho_1$ with $\rho_1\colon B \to \kappa_1$ and $\kappa_1 \in \mathcal{K}_{Z \cap T}$.
		Choose a distinguished triangle
		\begin{displaymath}
			B^\prime \xrightarrow{\sigma} B \xrightarrow{\rho_1} \kappa_1 \to B^\prime[1].
		\end{displaymath}
		Then $B^\prime \in D^b_{\operatorname{coh},|f|^{-1}(Z \cap T)}(Y)$ and $\operatorname{cone}(\sigma) \cong \kappa_1$.
		Since $\rho \circ \sigma = \rho_2 \circ \rho_1 \circ \sigma = 0$, there exists $t\colon B^\prime \to B_0$ with $\sigma_0 \circ t = \sigma$.
		Hence, $(v_0 \circ t) \circ \sigma^{-1} = v_0 \circ \sigma_0^{-1}$ in $\mathcal{Q}_Z$.
		\item
		Pick $B, D \in D^b_{\operatorname{coh},|f|^{-1}(Z \cap T)}(Y)$.
		The roof of \eqref{lem:cross-roof} also represents a morphism of $\mathcal{Q}_{Z \cap T}$.
		Hence, the functor is full.
		Suppose that a morphism of $\mathcal{Q}_{Z \cap T}$ becomes zero in $\mathcal{Q}_Z$.
		We represent it by a roof $B \xleftarrow{\sigma} B^\prime \xrightarrow{v} D$ with $\operatorname{cone}(\sigma) \in \mathcal{K}_{Z \cap T}$.
		Then $v$ is zero in $\mathcal{Q}_Z$.
		Hence, $v$ factors as $B^\prime \xrightarrow{k} \kappa \to D$ with $\kappa \in \mathcal{K}_Z$.
		By \eqref{lem:cross-factor}, $k$ factors through an object of $\mathcal{K}_{Z \cap T}$.
		Thus, $v = 0$ in $\mathcal{Q}_{Z \cap T}$.
		Consequently, the functor is faithful.
		\item
		The open subscheme $V \setminus S$ and $\operatorname{id}_V$ form an elementary distinguished square with closed complement $S$ (see \Cref{remind:pointwise-ed-square}\eqref{remind:pointwise-ed-square-open}).
		We apply \eqref{lem:cross-ff} to $p$, this square, and the closed subset $|j|^{-1}(Z)$ of $V$.
		As $|j|^{-1}(Z) \cap S = S$, this shows that the functor
		\begin{displaymath}
			D^b_{\operatorname{coh},|p|^{-1}(S)}(Y^\prime)/\ker(\mathbf{R}p_\ast) \to D^b_{\operatorname{coh},|p|^{-1}(|j|^{-1}(Z))}(Y^\prime)/\ker(\mathbf{R}p_\ast)
		\end{displaymath}
		is fully faithful.
		Its composite with $\Phi^{|j|^{-1}(Z)}_p$ is the composite of $\Phi^S_p$ with the inclusion of $D^b_{\operatorname{coh},S}(V)$ into $D^b_{\operatorname{coh},|j|^{-1}(Z)}(V)$.
		As this inclusion is fully faithful, so is $\Phi^S_p$.
		By \Cref{lem:excision}\eqref{lem:excision-source}, so is $\Phi^{Z \cap T}_f$.
		\item
		It follows from \Cref{lem:excision}\eqref{lem:excision-source} that $\Phi^S_p$ is fully faithful.
		By \Cref{lem:preliminaries-phi-conservative} and \Cref{lem:thick}\eqref{lem:thick-good}, it suffices to show that the map is surjective.

		First, let $B \in D^b_{\operatorname{coh},|f|^{-1}(Z \cap T)}(Y)$, $D \in D^b_{\operatorname{coh},|f|^{-1}(Z)}(Y)$, and $u\colon \mathbf{R}f_\ast B \to \mathbf{R}f_\ast D$ a morphism.
		Set $M := (\mathbf{R}f_\ast B)|_V$ and $N := (\mathbf{R}f_\ast D)|_V$.
		By \eqref{eq:pointwise-base-change}, we identify $M$ with $\mathbf{R}p_\ast(B|_{Y^\prime})$ and $N$ with $\mathbf{R}p_\ast(D|_{Y^\prime})$.
		Since $M$ is supported in $S$, \Cref{lem:koszul}\eqref{lem:koszul-factor} on $V$ gives $n$ and a morphism $u^\prime\colon M \to K_n^\vee \otimes^{\mathbf{L}}_A N$ with $u|_V = \pi_N \circ u^\prime$.
		Set $D^\prime := K_n^\vee \otimes^{\mathbf{L}}_A D|_{Y^\prime}$.
		It lies in $D^b_{\operatorname{coh},|p|^{-1}(S)}(Y^\prime)$.
		By \Cref{lem:koszul}\eqref{lem:koszul-projection}, there exists an isomorphism $\lambda\colon \mathbf{R}p_\ast D^\prime \to K_n^\vee \otimes^{\mathbf{L}}_A N$ with $\pi_N \circ \lambda = \mathbf{R}p_\ast(\pi_{D|_{Y^\prime}})$.
		Since $\Phi^S_p$ is fully faithful, $\lambda^{-1} \circ u^\prime = \Phi^S_p(w)$ for a morphism $w\colon B|_{Y^\prime} \to D^\prime$ of $D^b_{\operatorname{coh},|p|^{-1}(S)}(Y^\prime)/\ker(\mathbf{R}p_\ast)$.
		Hence, $u|_V = \mathbf{R}p_\ast(\pi_{D|_{Y^\prime}}) \circ \Phi^S_p(w)$.
		By the equivalences of the first paragraph, there exist $D_1 \in D^b_{\operatorname{coh},|f|^{-1}(Z \cap T)}(Y)$ with $D_1|_{Y^\prime} \cong D^\prime$ and a morphism $w_1\colon B \to D_1$ of $\mathcal{Q}_{Z \cap T}$ restricting to $w$.
		We use the isomorphism $D_1|_{Y^\prime} \cong D^\prime$ as an identification.
		Since $D_1$ is supported in $|f|^{-1}(T)$, \Cref{lem:excision}\eqref{lem:excision-hom} on $Y$ gives a morphism $e\colon D_1 \to D$ with $e|_{Y^\prime} = \pi_{D|_{Y^\prime}}$.
		Let $v \in \operatorname{Hom}_{\mathcal{Q}_Z}(B, D)$ be the composite of $e$ with the image of $w_1$.
		Then
		\begin{displaymath}
			\Phi^Z_f(v)|_V = \mathbf{R}p_\ast(\pi_{D|_{Y^\prime}}) \circ \Phi^S_p(w) = u|_V.
		\end{displaymath}
		Since $\mathbf{R}f_\ast B$ is supported in $T$, \Cref{lem:excision}\eqref{lem:excision-hom} on $X$ gives $\Phi^Z_f(v) = u$.

		The case $B \in D^b_{\operatorname{coh},|f|^{-1}(Z)}(Y)$ and $D \in D^b_{\operatorname{coh},|f|^{-1}(Z \cap T)}(Y)$ is dual.
		In this case, $N$ is supported in $S$.
		By \Cref{lem:koszul}\eqref{lem:koszul-factor}, there exist $n$ and a morphism $u^\prime\colon K_n \otimes^{\mathbf{L}}_A M \to N$ with $u|_V = u^\prime \circ \iota_M$.
		Set $B^\prime := K_n \otimes^{\mathbf{L}}_A B|_{Y^\prime}$.
		By \Cref{lem:koszul}\eqref{lem:koszul-projection}, there exists an isomorphism $\lambda^\prime\colon \mathbf{R}p_\ast B^\prime \to K_n \otimes^{\mathbf{L}}_A M$ with $\lambda^\prime \circ \mathbf{R}p_\ast(\iota_{B|_{Y^\prime}}) = \iota_M$.
		Then $u^\prime \circ \lambda^\prime = \Phi^S_p(w)$ for a morphism $w\colon B^\prime \to D|_{Y^\prime}$ of the quotient.
		Hence, $u|_V = \Phi^S_p(w) \circ \mathbf{R}p_\ast(\iota_{B|_{Y^\prime}})$.
		As before, there exist $B_1 \in D^b_{\operatorname{coh},|f|^{-1}(Z \cap T)}(Y)$ with $B_1|_{Y^\prime} \cong B^\prime$ and a morphism $w_1\colon B_1 \to D$ of $\mathcal{Q}_{Z \cap T}$ restricting to $w$.
		Moreover, there exists a morphism $e^\prime\colon B \to B_1$ with $e^\prime|_{Y^\prime} = \iota_{B|_{Y^\prime}}$.
		Denote by $v$ the composite of the image of $w_1$ with $e^\prime$.
		Then $\Phi^Z_f(v)|_V = u|_V$.
		Since $\mathbf{R}f_\ast D$ is supported in $T$, it follows that $\Phi^Z_f(v) = u$.
	\end{enumerate}
\end{proof}

\begin{theorem}
	\label{thm:affine-pointwise}
	Let $R$ be a Noetherian ring.
	Set $X := \operatorname{Spec}(R)$.
	Suppose $f\colon Y \to X$ is a proper morphism from an algebraic space $Y$ satisfying $\mathcal{O}_X \cong \mathbf{R}f_\ast\mathcal{O}_Y$.
	Pick a closed subset $T \subseteq X$.
	For a prime ideal $\mathfrak{p}$ of $R$, denote also by $\mathfrak{p}$ the closed point of $\operatorname{Spec}(R_{\mathfrak{p}})$.
	Set $p^\prime\colon Y \times_X \operatorname{Spec}(R_{\mathfrak{p}}) \to \operatorname{Spec}(R_{\mathfrak{p}})$ to be the projection.
	Assume that $\Phi^{\{\mathfrak{p}\}}_{p^\prime}$ is fully faithful for every $\mathfrak{p} \in T$.
	Then $\Phi^T_f$ is fully faithful.
\end{theorem}

\begin{proof}
	The morphism $f$ satisfies \Cref{setup:pointwise}.
	Set $\mathcal{A} := D^b_{\operatorname{coh},|f|^{-1}(T)}(Y)$.
	By Noetherian induction, we may assume that $T \neq \emptyset$ and that $\Phi^{T^\prime}_f$ is fully faithful for every closed subset $T^\prime \subsetneq T$.
	Let $T^\prime \subsetneq T$ be a closed subset.
	The open subscheme $X \setminus T^\prime$ and $\operatorname{id}_X$ form an elementary distinguished square with closed complement $T^\prime$ (see \Cref{remind:pointwise-ed-square}\eqref{remind:pointwise-ed-square-open}).
	Applying \Cref{lem:cross}\eqref{lem:cross-bij} to this square and the closed subset $T$, we see that the map
	\begin{equation}
		\label{eq:pointwise-affine-bijective}
		\operatorname{Hom}_{\mathcal{Q}_T}(B, D) \to \operatorname{Hom}_{D(X)}(\mathbf{R}f_\ast B, \mathbf{R}f_\ast D)
	\end{equation}
	is bijective for all $B, D \in \mathcal{A}$ such that $B$ or $D$ is supported in $|f|^{-1}(T^\prime)$.
	By \Cref{lem:phantom-criterion}, every morphism of $\mathcal{A}$ killed by $\mathbf{R}f_\ast$ is a composite $\beta \circ \alpha$ of morphisms $\alpha\colon B \to D$ and $\beta\colon D \to D^\prime$ of $\mathcal{A}$ killed by $\mathbf{R}f_\ast$.
	Again, by \Cref{lem:phantom-criterion}, it suffices to show that every such composite vanishes in $\mathcal{Q}_T$.

	Let $\alpha$ and $\beta$ be such morphisms and $\mathfrak{p}$ the generic point of an irreducible component of $T$.
	Denote by $p^\prime\colon Y \times_X \operatorname{Spec}(R_{\mathfrak{p}}) \to \operatorname{Spec}(R_{\mathfrak{p}})$ and $q^\prime\colon Y \times_X \operatorname{Spec}(R_{\mathfrak{p}}) \to Y$ the projections.
	The preimage of $T$ in $\operatorname{Spec}(R_{\mathfrak{p}})$ is the closed point.
	Hence, $\mathbf{L}(q^\prime)^\ast\alpha$ is a morphism of $D^b_{\operatorname{coh},|p^\prime|^{-1}(\{\mathfrak{p}\})}(Y \times_X \operatorname{Spec}(R_{\mathfrak{p}}))$ killed by $\mathbf{R}(p^\prime)_\ast$ (see \Cref{rem:pointwise-setup}\eqref{rem:pointwise-setup-base-change}).
	By hypothesis and \Cref{lem:phantom-criterion}, $\mathbf{L}(q^\prime)^\ast\alpha = b_0 \circ a_0$ for morphisms $a_0\colon \mathbf{L}(q^\prime)^\ast B \to C_0$ and $b_0\colon C_0 \to \mathbf{L}(q^\prime)^\ast D$.
	Here $C_0 \in D^b_{\operatorname{coh}}(Y \times_X \operatorname{Spec}(R_{\mathfrak{p}}))$ satisfies $\mathbf{R}(p^\prime)_\ast C_0 = 0$.
	Since $f$ is proper and $X$ is Noetherian, $f$ is of finite presentation \cite[\href{https://stacks.math.columbia.edu/tag/06G4}{Tag 06G4}]{StacksProject}.
	Applying \cite[Lemma 4.8]{Lank:2026g}, we may assume that $C_0 = \mathbf{L}(q^\prime)^\ast C_1$ with $C_1 \in D^b_{\operatorname{coh}}(Y)$.
	By \Cref{lem:limits}\eqref{lem:limits-hom}, there exist $u \in R \setminus \mathfrak{p}$ and morphisms $a_1\colon B \to C_1$ and $b_1\colon C_1 \to D$ such that $u \cdot a_0 = \mathbf{L}(q^\prime)^\ast a_1$ and $u \cdot b_0 = \mathbf{L}(q^\prime)^\ast b_1$.
	Then $\mathbf{L}(q^\prime)^\ast(b_1 \circ a_1 - u^2 \cdot \alpha) = 0$.
	By \Cref{lem:limits}\eqref{lem:limits-hom} again, $s_1 \cdot (b_1 \circ a_1 - u^2 \cdot \alpha) = 0$ for some $s_1 \in R \setminus \mathfrak{p}$.
	By \Cref{lem:basic}\eqref{lem:basic-coh}, $\mathbf{R}f_\ast C_1$ lies in $D^b_{\operatorname{coh}}(X)$.
	By \eqref{eq:pointwise-base-change}, its pullback to $\operatorname{Spec}(R_{\mathfrak{p}})$ is isomorphic to $\mathbf{R}(p^\prime)_\ast C_0 = 0$.
	Hence, $(\mathbf{R}f_\ast C_1)|_{D(s_2)} = 0$ for some $s_2 \in R \setminus \mathfrak{p}$ (see \Cref{lem:sites-affine}).
	Set $s := u s_1 s_2$.
	Denote by $Y^{\prime\prime} := Y \times_X D(s)$ the open subspace of $Y$ with underlying set $|f|^{-1}(D(s))$ and by $p^{\prime\prime}\colon Y^{\prime\prime} \to D(s)$ the projection.
	Define $C := C_1|_{Y^{\prime\prime}}$, $a := a_1|_{Y^{\prime\prime}}$, and $b := u^{-2} \cdot b_1|_{Y^{\prime\prime}}$.
	Then $\alpha|_{Y^{\prime\prime}} = b \circ a$ and $\mathbf{R}(p^{\prime\prime})_\ast C \cong (\mathbf{R}f_\ast C_1)|_{D(s)} = 0$.
	Set $T^\prime := T \setminus D(s)$.
	Since $\mathfrak{p} \in D(s)$, this is a closed subset $T^\prime \subsetneq T$.

	Choose $t_1, \ldots, t_m \in R$ with $T = V(t_1, \ldots, t_m)$.
	The restriction $B|_{Y^{\prime\prime}}$ is supported in $|f|^{-1}(T) \cap |Y^{\prime\prime}|$.
	Hence, \Cref{lem:koszul}\eqref{lem:koszul-factor} gives $n$ and a morphism $a^\prime\colon B|_{Y^{\prime\prime}} \to K_n^\vee \otimes^{\mathbf{L}}_R C$ with $a = \pi_C \circ a^\prime$.
	The object $K_n^\vee \otimes^{\mathbf{L}}_R C$ lies in $D^b_{\operatorname{coh}}(Y^{\prime\prime})$ and is supported in $|f|^{-1}(T) \cap |Y^{\prime\prime}|$.
	By \Cref{lem:spaces-base-quotient}, there exists $C_2 \in \mathcal{A}$ with $C_2|_{Y^{\prime\prime}} \cong K_n^\vee \otimes^{\mathbf{L}}_R C$.
	We use this isomorphism as an identification.
	By \eqref{eq:pointwise-base-change} and \Cref{lem:koszul}\eqref{lem:koszul-projection}, we have
	\begin{displaymath}
		(\mathbf{R}f_\ast C_2)|_{D(s)} \cong \mathbf{R}(p^{\prime\prime})_\ast(K_n^\vee \otimes^{\mathbf{L}}_R C) \cong K_n^\vee \otimes^{\mathbf{L}}_R \mathbf{R}(p^{\prime\prime})_\ast C = 0.
	\end{displaymath}
	Hence, $\mathbf{R}f_\ast(C_2 \oplus C_2[1]) \in D^b_{\operatorname{coh},T^\prime}(X)$.
	By \Cref{cor:image}, the essential image of $\Phi^{T^\prime}_f$ is a dense triangulated subcategory of $D^b_{\operatorname{coh},T^\prime}(X)$.
	It follows from \Cref{lem:summand}\eqref{lem:summand-dense} that there exist $A \in D^b_{\operatorname{coh},|f|^{-1}(T^\prime)}(Y)$ and an isomorphism $\theta\colon \mathbf{R}f_\ast A \to \mathbf{R}f_\ast(C_2 \oplus C_2[1])$.
	Since \eqref{eq:pointwise-affine-bijective} is bijective for $B = A$, there is a morphism $w$ of $\mathcal{Q}_T$ with $\theta = \Phi^T_f(w)$.
	By \Cref{lem:cross}\eqref{lem:cross-roof} applied to the square above, $w$ is represented by a roof $A \xleftarrow{\sigma} A^\prime \xrightarrow{e} C_2 \oplus C_2[1]$ with $A^\prime \in D^b_{\operatorname{coh},|f|^{-1}(T^\prime)}(Y)$ and $\mathbf{R}f_\ast(\sigma)$ invertible.
	Hence, $\mathbf{R}f_\ast(e) = \theta \circ \mathbf{R}f_\ast(\sigma)$ is an isomorphism.
	Choose a distinguished triangle
	\begin{displaymath}
		A^\prime \xrightarrow{e} C_2 \oplus C_2[1] \xrightarrow{c} E \to A^\prime[1].
	\end{displaymath}
	Then $E \in \mathcal{K}_T$.
	Since $A^\prime|_{Y^{\prime\prime}} = 0$, the restriction $c_0$ of $c$ to $Y^{\prime\prime}$ is an isomorphism.
	Denote by $i$ and $\varpi$ the inclusion and the projection of the summand $C_2|_{Y^{\prime\prime}} = K_n^\vee \otimes^{\mathbf{L}}_R C$ of $(C_2 \oplus C_2[1])|_{Y^{\prime\prime}}$.
	Set
	\begin{displaymath}
		\gamma_1 := c_0 \circ i \circ a^\prime\colon B|_{Y^{\prime\prime}} \to E|_{Y^{\prime\prime}} \textrm{ and } \gamma_2 := b \circ \pi_C \circ \varpi \circ c_0^{-1}\colon E|_{Y^{\prime\prime}} \to D|_{Y^{\prime\prime}}.
	\end{displaymath}
	Then
	\begin{displaymath}
		\gamma_2 \circ \gamma_1 = b \circ \pi_C \circ a^\prime = b \circ a = \alpha|_{Y^{\prime\prime}}.
	\end{displaymath}

	By \Cref{lem:limits}\eqref{lem:limits-hom} for the multiplicative subset $\{ s^n : n \geq 0 \}$, there exist $k \geq 0$ and morphisms $\delta_1\colon B \to E$ and $\delta_2\colon E \to D$ with $\delta_1|_{Y^{\prime\prime}} = s^k \cdot \gamma_1$ and $\delta_2|_{Y^{\prime\prime}} = s^k \cdot \gamma_2$.
	Then $\delta_2 \circ \delta_1$ and $s^{2k} \cdot \alpha$ agree on $Y^{\prime\prime}$.
	Hence, there exists $l \geq 0$ with $s^l \cdot (\delta_2 \circ \delta_1) = s^{l+2k} \cdot \alpha$.
	Set $N := l + 2k$.
	Consequently, $\alpha \circ (s^N \cdot \operatorname{id}_B)$ factors through $E \in \mathcal{K}_T$.
	Thus, this composite is zero in $\mathcal{Q}_T$.
	Choose a distinguished triangle
	\begin{displaymath}
		B \xrightarrow{s^N \cdot \operatorname{id}_B} B \xrightarrow{c^\prime} G \to B[1].
	\end{displaymath}
	Then $G \in \mathcal{A}$.
	Moreover, $G|_{Y^{\prime\prime}} = 0$ because $s$ is invertible on $Y^{\prime\prime}$.
	Hence, $G$ is supported in $|f|^{-1}(T^\prime)$.
	Applying $\operatorname{Hom}_{\mathcal{Q}_T}(-, D)$ to the image of this triangle, we obtain a morphism $\alpha^\prime\colon G \to D$ of $\mathcal{Q}_T$ with $\alpha = \alpha^\prime \circ c^\prime$.
	We have
	\begin{displaymath}
		\Phi^T_f(\beta \circ \alpha^\prime) = \mathbf{R}f_\ast(\beta) \circ \Phi^T_f(\alpha^\prime) = 0.
	\end{displaymath}
	Since \eqref{eq:pointwise-affine-bijective} is bijective for $B = G$, the composite $\beta \circ \alpha^\prime$ is zero in $\mathcal{Q}_T$.
	Hence, $\beta \circ \alpha = \beta \circ \alpha^\prime \circ c^\prime = 0$ in $\mathcal{Q}_T$.
\end{proof}

\begin{theorem}
	\label{thm:ed-gluing}
	In \Cref{setup:pointwise-square}, let $Z \subseteq |X|$ be closed.
	Denote by $p^\prime\colon Y \times_X U \to U$ the projection.
	Suppose that $\Phi^{Z \cap |U|}_{p^\prime}$ and $\Phi^{|j|^{-1}(Z)}_p$ are fully faithful.
	Then $\Phi^Z_f$ is fully faithful.
\end{theorem}

\begin{proof}
	Set $\mathcal{D} := D^b_{\operatorname{coh},Z}(X)$, $\mathcal{D}_0 := D^b_{\operatorname{coh},Z \cap T}(X)$, $\Psi := \Phi^Z_f\colon \mathcal{Q}_Z \to \mathcal{D}$, and $Y^\prime := Y \times_X U$.
	By \Cref{lem:cross}\eqref{lem:cross-ff}, the functor $\mathcal{Q}_{Z \cap T} \to \mathcal{Q}_Z$ is fully faithful.
	Denote by $\mathcal{Q}_0$ its essential image.
	We apply \Cref{lem:glue} to $\Psi$, $\mathcal{Q}_0$, and the thick subcategory $\mathcal{D}_0$.
	Since the functor $\mathcal{Q}_{Z \cap T} \to \mathcal{Q}_Z$ is faithful, it kills no nonzero object.
	Hence, $\mathcal{Q}_0$ is a strictly full triangulated subcategory of $\mathcal{Q}_Z$ (see \Cref{lem:thick}\eqref{lem:thick-full}).
	Moreover, $\Psi(\mathcal{Q}_0) \subseteq \mathcal{D}_0$ and $\Psi$ kills no nonzero object (see \Cref{lem:preliminaries-phi-conservative}).
	By \Cref{lem:cross}\eqref{lem:cross-restrict}, $\Phi^{Z \cap T}_f$ is fully faithful.
	Up to isomorphism, the objects of $\mathcal{Q}_0$ lie in $D^b_{\operatorname{coh},|f|^{-1}(Z \cap T)}(Y)$.
	Hence, by \Cref{lem:cross}\eqref{lem:cross-bij}, condition \Cref{lem:glue}\eqref{lem:glue-i} holds.
	By \Cref{cor:image}, the essential image of $\Phi^{Z \cap T}_f$ is a dense triangulated subcategory of $\mathcal{D}_0$.
	Hence, by \Cref{lem:summand}\eqref{lem:summand-dense}, every $n \in \mathcal{D}_0$ satisfies
	\begin{equation}
		\label{eq:pointwise-gluing-summand}
		n \oplus n[1] \cong \Psi(t) \quad \textrm{for some } t \in \mathcal{Q}_0.
	\end{equation}
	In particular, condition \Cref{lem:glue}\eqref{lem:glue-iii} holds.

	By \Cref{lem:spaces-base-quotient}, the restriction induces an equivalence $\rho\colon \mathcal{D}/\mathcal{D}_0 \to D^b_{\operatorname{coh},Z \cap |U|}(U)$.
	Since
	\begin{displaymath}
		|f|^{-1}(Z) \cap |Y^\prime| = |p^\prime|^{-1}(Z \cap |U|),
	\end{displaymath}
	\Cref{lem:spaces-base-quotient} also gives an equivalence
	\begin{displaymath}
		D^b_{\operatorname{coh},|f|^{-1}(Z)}(Y)/D^b_{\operatorname{coh},|f|^{-1}(Z \cap T)}(Y) \to D^b_{\operatorname{coh},|p^\prime|^{-1}(Z \cap |U|)}(Y^\prime).
	\end{displaymath}
	Pick $B, D \in D^b_{\operatorname{coh},|f|^{-1}(Z)}(Y)$ and a morphism $\mu\colon \Psi B \to \Psi D$ of $\mathcal{D}/\mathcal{D}_0$.
	By \eqref{eq:pointwise-base-change}, $\rho(\mu)$ is a morphism $\mathbf{R}(p^\prime)_\ast(B|_{Y^\prime}) \to \mathbf{R}(p^\prime)_\ast(D|_{Y^\prime})$.
	Since $\Phi^{Z \cap |U|}_{p^\prime}$ is full, there exists a roof $B|_{Y^\prime} \xleftarrow{\sigma} E \xrightarrow{\gamma} D|_{Y^\prime}$ in $D^b_{\operatorname{coh},|p^\prime|^{-1}(Z \cap |U|)}(Y^\prime)$ with $\mathbf{R}(p^\prime)_\ast(\operatorname{cone}(\sigma)) = 0$ and
	\begin{displaymath}
		\rho(\mu) = \mathbf{R}(p^\prime)_\ast(\gamma) \circ \mathbf{R}(p^\prime)_\ast(\sigma)^{-1}.
	\end{displaymath}
	By the second equivalence, there exist $E_1 \in D^b_{\operatorname{coh},|f|^{-1}(Z)}(Y)$ and an isomorphism $\theta\colon E_1|_{Y^\prime} \to E$.
	Moreover, there exists a morphism $E_1 \to B \oplus D$ of the quotient whose restriction to $Y^\prime$ is $(\sigma, \gamma) \circ \theta$.
	We can represent it by a roof $E_1 \xleftarrow{\tau} E^\prime \xrightarrow{(\sigma^\prime, \gamma^\prime)} B \oplus D$ with $\operatorname{cone}(\tau) \in D^b_{\operatorname{coh},|f|^{-1}(Z \cap T)}(Y)$.
	Then $\tau|_{Y^\prime}$ is an isomorphism.
	Set $\psi := \theta \circ \tau|_{Y^\prime}$.
	Then $\sigma^\prime|_{Y^\prime} = \sigma \circ \psi$ and $\gamma^\prime|_{Y^\prime} = \gamma \circ \psi$.

	We claim that $\sigma^\prime$ is invertible in $\mathcal{Q}_Z/\mathcal{Q}_0$.
	Denote by $C$ a cone of $\sigma^\prime$.
	Since $\psi$ is an isomorphism, $C|_{Y^\prime} \cong \operatorname{cone}(\sigma)$.
	Hence, $(\mathbf{R}f_\ast C)|_U \cong \mathbf{R}(p^\prime)_\ast(C|_{Y^\prime}) = 0$.
	Thus, $\mathbf{R}f_\ast C \in \mathcal{D}_0$.
	By \eqref{eq:pointwise-gluing-summand}, there exist $t \in \mathcal{Q}_0$ and an isomorphism $\vartheta\colon \Psi(t) \to \Psi(C \oplus C[1])$.
	Then, by condition \Cref{lem:glue}\eqref{lem:glue-i}, $\vartheta = \Psi(\nu)$ for a morphism $\nu$ of $\mathcal{Q}_Z$.
	Since $\Psi$ reflects isomorphisms (see \Cref{lem:preliminaries-phi-conservative}), $\nu$ is an isomorphism.
	Hence, $C \oplus C[1] \in \mathcal{Q}_0$.
	Thus, $C$ is zero in $\mathcal{Q}_Z/\mathcal{Q}_0$.

	Consequently, $v := \gamma^\prime \circ (\sigma^\prime)^{-1}$ is a morphism $B \to D$ of $\mathcal{Q}_Z/\mathcal{Q}_0$.
	Its image in $\mathcal{D}/\mathcal{D}_0$ is $\mathbf{R}f_\ast(\gamma^\prime) \circ \mathbf{R}f_\ast(\sigma^\prime)^{-1}$.
	The image of this morphism under $\rho$ is
	\begin{displaymath}
		\mathbf{R}(p^\prime)_\ast(\gamma \circ \psi) \circ \mathbf{R}(p^\prime)_\ast(\sigma \circ \psi)^{-1} = \rho(\mu).
	\end{displaymath}
	Since $\rho$ is faithful, the image of $v$ is $\mu$.
	Hence, the functor $\mathcal{Q}_Z/\mathcal{Q}_0 \to \mathcal{D}/\mathcal{D}_0$ induced by $\Psi$ is full.
	This is condition \Cref{lem:glue}\eqref{lem:glue-ii}.
	By \Cref{lem:glue}, $\Phi^Z_f$ is fully faithful.
\end{proof}

\begin{theorem}
	\label{thm:spaces-induction}
	In \Cref{setup:pointwise}, let $Z \subseteq |X|$ be closed.
	For an affine scheme $W$ with an \'{e}tale morphism $a\colon W \to X$, denote by $p\colon Y \times_X W \to W$ the projection.
	Assume that $\Phi^{|a|^{-1}(Z)}_p$ is fully faithful for every such $W$ and $a$.
	Then $\Phi^Z_f$ is fully faithful with dense image.
	Moreover, if $d(Y \times_X \operatorname{Spec}(\kappa(x))) = 1$ for every $x \in Z$, then $\Phi^Z_f$ is an equivalence.
\end{theorem}

\begin{proof}
	Let $W$ be a quasi-compact quasi-separated algebraic space with an \'{e}tale morphism $a\colon W \to X$.
	Denote by $p\colon Y \times_X W \to W$ the projection.
	By \Cref{remind:pointwise-etale-noetherian} and \Cref{rem:pointwise-setup}\eqref{rem:pointwise-setup-base-change}, $W$ is Noetherian and $p$ satisfies \Cref{setup:pointwise}.
	Define $\mathcal{P}(W)$ to be the property that $\Phi^{|a|^{-1}(Z)}_p$ is fully faithful.
	By hypothesis, if $W$ is affine, then $\mathcal{P}(W)$ holds.
	Let $(U \subseteq W, j\colon V \to W)$ be an elementary distinguished square with $W$ as above, $U$ quasi-compact, and $V$ affine.
	Suppose that $\mathcal{P}(U)$ and $\mathcal{P}(V)$ hold.
	The base changes of $p$ to $U$ and to $V$ are the projections $Y \times_X U \to U$ and $Y \times_X V \to V$.
	Hence, by applying \Cref{thm:ed-gluing} to $p$, the square, and the closed subset $|a|^{-1}(Z)$, we obtain $\mathcal{P}(W)$.
	By the induction principle \cite[\href{https://stacks.math.columbia.edu/tag/08GP}{Tag 08GP}]{StacksProject}, $\mathcal{P}(X)$ holds.
	That is, $\Phi^Z_f$ is fully faithful.
	By \Cref{cor:image}, the remaining claims hold.
\end{proof}

\begin{theorem}
	\label{thm:pointwise}
	In \Cref{setup:pointwise}, let $T \subseteq |X|$ be closed.
	Below, a point of a scheme also denotes the closed point of the spectrum of its local ring.
	Assume that one of the following conditions holds:
	\begin{enumerate}[label=(\arabic*), ref=\arabic*]
		\item\label{thm:pointwise-etale}
		For every affine scheme $W$, every \'{e}tale morphism $a\colon W \to X$, and every point $w \in W$ with $|a|(w) \in T$ such that $\mathcal{O}_{W,w}$ is not regular, $\Phi^{\{w\}}_p$ is fully faithful.
		Here $p\colon Y \times_X \operatorname{Spec}(\mathcal{O}_{W,w}) \to \operatorname{Spec}(\mathcal{O}_{W,w})$ is the projection.
		\item\label{thm:pointwise-zariski}
		The algebraic space $X$ is a scheme.
		Moreover, for every $x \in T$ such that $\mathcal{O}_{X,x}$ is not regular, $\Phi^{\{x\}}_p$ is fully faithful.
		Here $p\colon Y \times_X \operatorname{Spec}(\mathcal{O}_{X,x}) \to \operatorname{Spec}(\mathcal{O}_{X,x})$ is the projection.
	\end{enumerate}
	Then $\Phi^T_f$ is fully faithful with dense image.
	Moreover, if $d(Y \times_X \operatorname{Spec}(\kappa(x))) = 1$ for every $x \in T$, then $\Phi^T_f$ is an equivalence.
\end{theorem}

\begin{proof}
	Let $W = \operatorname{Spec}(R)$ be an affine scheme with an \'{e}tale morphism $a\colon W \to X$.
	Denote by $p^\prime\colon Y \times_X W \to W$ the projection.
	The ring $R$ is Noetherian and $p^\prime$ satisfies \Cref{setup:pointwise} (see \Cref{remind:pointwise-etale-noetherian} and \Cref{rem:pointwise-setup}\eqref{rem:pointwise-setup-base-change}).
	Let $w \in W$ correspond to the prime ideal $\mathfrak{p}$ of $R$.
	Then $\mathcal{O}_{W,w} = R_{\mathfrak{p}}$.
	The base change of $p^\prime$ to $\operatorname{Spec}(R_{\mathfrak{p}})$ is the projection $p\colon Y \times_X \operatorname{Spec}(\mathcal{O}_{W,w}) \to \operatorname{Spec}(\mathcal{O}_{W,w})$.
	By \Cref{lem:regular-base}, if $\mathcal{O}_{W,w}$ is regular, then $\Phi^{\{w\}}_p$ is an equivalence.
	Hence, by \Cref{thm:affine-pointwise}, if $\Phi^{\{w\}}_p$ is fully faithful for every $w \in |a|^{-1}(T)$ such that $\mathcal{O}_{W,w}$ is not regular, then $\Phi^{|a|^{-1}(T)}_{p^\prime}$ is fully faithful.

	\begin{enumerate}[label=(\arabic*), ref=\arabic*]
		\item
		By the first paragraph, \Cref{thm:spaces-induction} applies with $Z = T$.
		\item
		Choose affine open subschemes $V_1, \ldots, V_m$ covering $X$.
		For $1 \leq k \leq m$, set $X_k := V_1 \cup \cdots \cup V_k$.
		Denote by $p_k\colon Y \times_X X_k \to X_k$ and $p^{\prime\prime}\colon Y \times_X V_k \to V_k$ the projections.
		We show by induction on $k$ that $\Phi^{T \cap X_k}_{p_k}$ is fully faithful.
		Since $\mathcal{O}_{V_k,x} = \mathcal{O}_{X,x}$ for $x \in V_k$, the first paragraph applied to the inclusion of $V_k$ shows that $\Phi^{T \cap V_k}_{p^{\prime\prime}}$ is fully faithful.
		This is the case $k = 1$.
		For $k \geq 2$, $X_{k-1}$ and the inclusion $V_k \to X_k$ form an elementary distinguished square (see \Cref{remind:pointwise-ed-square}\eqref{remind:pointwise-ed-square-open}).
		The base changes of $p_k$ to $X_{k-1}$ and to $V_k$ are $p_{k-1}$ and $p^{\prime\prime}$.
		Hence, by applying \Cref{thm:ed-gluing} to $p_k$, this square, and the closed subset $T \cap X_k$, we obtain the case $k$.
		For $k = m$, this shows that $\Phi^T_f$ is fully faithful.
		By \Cref{cor:image}, the remaining claims hold.
	\end{enumerate}
\end{proof}

%%%%%%%%%%%%%%%%%%%%%%%%%%%%%%%%%%%%%
\section{Completion and Henselizations}
\label{sec:completion-henselizations}
%%%%%%%%%%%%%%%%%%%%%%%%%%%%%%%%%%%%%

\begin{lemma}
	\label{lem:completion-unit-tensor}
	Let $g\colon Y^\prime \to Y$ be a quasi-compact quasi-separated morphism of Noetherian algebraic spaces.
	Pick $E \in D_{\operatorname{qc}}(Y)$.
	Then there exists an isomorphism $\sigma_E\colon \mathbf{R}g_\ast\mathcal{O}_{Y^\prime} \otimes^{\mathbf{L}} E \to \mathbf{R}g_\ast\mathbf{L}g^\ast E$ such that the unit $\eta_E$ is the composite of $E \cong \mathcal{O}_Y \otimes^{\mathbf{L}} E$, $\eta_{\mathcal{O}_Y} \otimes^{\mathbf{L}} \operatorname{id}_E$, and $\sigma_E$.
	In particular, if $K$ is a cone of $\eta_{\mathcal{O}_Y}$, then $K \otimes^{\mathbf{L}} E$ is a cone of $\eta_E$.
	Moreover, if $\eta_{\mathcal{O}_Y}$ has a left inverse, then so does $\eta_E$.
\end{lemma}

\begin{proof}
	Define $\sigma_E$ to be the composite
	\begin{displaymath}
		\mathbf{R}g_\ast\mathcal{O}_{Y^\prime} \otimes^{\mathbf{L}} E \to \mathbf{R}g_\ast(\mathcal{O}_{Y^\prime} \otimes^{\mathbf{L}} \mathbf{L}g^\ast E) \cong \mathbf{R}g_\ast\mathbf{L}g^\ast E
	\end{displaymath}
	of the projection morphism and the isomorphism induced by $\mathcal{O}_{Y^\prime} \otimes^{\mathbf{L}} \mathbf{L}g^\ast E \cong \mathbf{L}g^\ast E$.
	The projection morphism is an isomorphism \cite[\href{https://stacks.math.columbia.edu/tag/08IN}{Tag 08IN}]{StacksProject}.
	Hence, so is $\sigma_E$.
	By its construction in loc.\ cit., the projection morphism is the adjoint of
	\begin{displaymath}
		\mathbf{L}g^\ast(\mathbf{R}g_\ast\mathcal{O}_{Y^\prime} \otimes^{\mathbf{L}} E) \cong \mathbf{L}g^\ast\mathbf{R}g_\ast\mathcal{O}_{Y^\prime} \otimes^{\mathbf{L}} \mathbf{L}g^\ast E \xrightarrow{\epsilon_{\mathcal{O}_{Y^\prime}} \otimes^{\mathbf{L}} \operatorname{id}} \mathcal{O}_{Y^\prime} \otimes^{\mathbf{L}} \mathbf{L}g^\ast E,
	\end{displaymath}
	where $\epsilon$ is the counit.
	Hence, up to the isomorphisms of \Cref{subsubsec:conventions-derived-categories}, the adjoint of the composite in \Cref{lem:completion-unit-tensor} is $(\epsilon_{\mathcal{O}_{Y^\prime}} \circ \mathbf{L}g^\ast(\eta_{\mathcal{O}_Y})) \otimes^{\mathbf{L}} \operatorname{id}_{\mathbf{L}g^\ast E}$.
	By a triangle identity and \Cref{subsubsec:conventions-derived-categories}, this is the identity of $\mathbf{L}g^\ast E$, which is the adjoint of $\eta_E$.
	Hence, the composite is $\eta_E$.
	Since $- \otimes^{\mathbf{L}} E$ is an exact functor, the claim on cones follows.
	Suppose that $\eta_{\mathcal{O}_Y}$ has a left inverse $\rho$.
	Then $(\rho \otimes^{\mathbf{L}} \operatorname{id}_E) \circ \sigma_E^{-1}$, followed by the isomorphism $\mathcal{O}_Y \otimes^{\mathbf{L}} E \cong E$, is a left inverse of $\eta_E$.
\end{proof}

\begin{lemma}
	\label{lem:completion-flat-local}
	Let $(A,\mathfrak{m}) \to (A^\prime,\mathfrak{m}^\prime)$ be a flat homomorphism of Noetherian local rings.
	Suppose that $\mathfrak{m}A^\prime = \mathfrak{m}^\prime$.
	Denote by $c\colon \operatorname{Spec}(A^\prime) \to \operatorname{Spec}(A)$ the corresponding morphism.
	Consider a proper morphism $f\colon Y \to \operatorname{Spec}(A)$ of Noetherian algebraic spaces.
	Set $p\colon Y \times_{\operatorname{Spec}(A)} \operatorname{Spec}(A^\prime) \to \operatorname{Spec}(A^\prime)$ and $q\colon Y \times_{\operatorname{Spec}(A)} \operatorname{Spec}(A^\prime) \to Y$ to be the projections.
	Define respectively $W \subseteq |Y|$ and $W^\prime \subseteq |Y \times_{\operatorname{Spec}(A)} \operatorname{Spec}(A^\prime)|$ to be the sets of points lying over the closed points of $\operatorname{Spec}(A)$ and of $\operatorname{Spec}(A^\prime)$.
	Then the following hold:
	\begin{enumerate}[label=(\arabic*), ref=\arabic*]
		\item\label{lem:completion-flat-local-proper}
		The morphism $p$ is a proper morphism of Noetherian algebraic spaces and $W^\prime = |q|^{-1}(W)$.
		If $f$ satisfies $\mathcal{O}_{\operatorname{Spec}(A)} \cong \mathbf{R}f_\ast\mathcal{O}_Y$, then $p$ satisfies the same condition.
		\item\label{lem:completion-flat-local-pullback}
		The functor $\mathbf{L}q^\ast$ maps $D^b_{\operatorname{coh},W}(Y)$ into $D^b_{\operatorname{coh},W^\prime}(Y \times_{\operatorname{Spec}(A)} \operatorname{Spec}(A^\prime))$.
		Moreover, there exists an isomorphism $\mathbf{L}c^\ast\mathbf{R}f_\ast E \cong \mathbf{R}p_\ast\mathbf{L}q^\ast E$, natural in $E \in D_{\operatorname{qc}}(Y)$.
		In particular, $\mathbf{L}q^\ast$ maps objects and morphisms of $D_{\operatorname{qc}}(Y)$ killed by $\mathbf{R}f_\ast$ to objects and morphisms killed by $\mathbf{R}p_\ast$.
		\item\label{lem:completion-flat-local-descent}
		Pick $C \in D^b_{\operatorname{coh}}(Y)$.
		Suppose that $\mathbf{L}q^\ast C$ is supported in $W^\prime$ and that $\mathbf{R}p_\ast\mathbf{L}q^\ast C = 0$.
		Then $C$ is supported in $W$ and $\mathbf{R}f_\ast C = 0$.
	\end{enumerate}
\end{lemma}

\begin{proof}
	Since $\mathfrak{m}A^\prime = \mathfrak{m}^\prime$, the homomorphism $A \to A^\prime$ is local.
	Hence, it is faithfully flat \cite[\href{https://stacks.math.columbia.edu/tag/00HR}{Tag 00HR}]{StacksProject}.
	It follows that $c$ and its base changes are flat and surjective.

	\begin{enumerate}[label=(\arabic*)]
		\item
		By \Cref{lem:preliminaries-flat-base-change}\eqref{lem:preliminaries-flat-base-change-proper}, the claims on $p$ hold.
		A prime ideal of $A^\prime$ lying over $\mathfrak{m}$ contains $\mathfrak{m}A^\prime = \mathfrak{m}^\prime$.
		Hence, the closed point of $\operatorname{Spec}(A^\prime)$ is the only point lying over the closed point of $\operatorname{Spec}(A)$.
		Since $f \circ q = c \circ p$, it follows that $W^\prime = |q|^{-1}(W)$.
		\item
		By \eqref{lem:completion-flat-local-proper} and \Cref{lem:preliminaries-flat-pullback}\eqref{lem:preliminaries-flat-pullback-coh} applied to $q$, the first claim holds.
		By applying \Cref{lem:preliminaries-flat-base-change}\eqref{lem:preliminaries-flat-base-change-iso} to $f$ and the flat morphism $c$, we obtain the isomorphism.
		\item
		By \cite[Lemma 2.14]{GuisadoVillalgordo/Lank:2026}, the pullback along a flat surjective morphism kills no nonzero object of $D_{\operatorname{qc}}$.
		Moreover, by \eqref{lem:completion-flat-local-pullback}, $\mathbf{L}c^\ast\mathbf{R}f_\ast C \cong \mathbf{R}p_\ast\mathbf{L}q^\ast C = 0$.
		Hence, $\mathbf{R}f_\ast C = 0$.
		Denote by $q^\prime\colon (Y \times_{\operatorname{Spec}(A)} \operatorname{Spec}(A^\prime)) \setminus W^\prime \to Y \setminus W$ the restriction of $q$.
		By \eqref{lem:completion-flat-local-proper} and \Cref{subsubsec:conventions-algebraic-spaces}, it is a base change of $c$, and hence, flat and surjective.
		Then, by \Cref{lem:sites-local}\eqref{lem:sites-local-functors}, $\mathbf{L}(q^\prime)^\ast(C|_{Y \setminus W})$ is the restriction of $\mathbf{L}q^\ast C$ to the complement of $W^\prime$.
		Since $\mathbf{L}q^\ast C$ is supported in $W^\prime$, this restriction is zero.
		Hence, $C|_{Y \setminus W} = 0$.
	\end{enumerate}
\end{proof}

\begin{reminder}
	\label{remind:completion-completion}
	Let $(R,\mathfrak{m},k)$ be a Noetherian local ring.
	Denote by $\widehat{R}$ its $\mathfrak{m}$-adic completion.
	By \cite[\href{https://stacks.math.columbia.edu/tag/0316}{Tags 0316}, \href{https://stacks.math.columbia.edu/tag/00MB}{00MB}, and \href{https://stacks.math.columbia.edu/tag/031C}{031C}]{StacksProject}, $\widehat{R}$ is a Noetherian ring, $R \to \widehat{R}$ is flat, and $\widehat{R}/\mathfrak{m}\widehat{R} = k$.
	Moreover, the ideal $\mathfrak{m}\widehat{R}$ lies in the Jacobson radical of $\widehat{R}$ \cite[\href{https://stacks.math.columbia.edu/tag/05GI}{Tag 05GI}]{StacksProject}.
	Hence, $\widehat{R}$ is local with maximal ideal $\mathfrak{m}\widehat{R}$.
	Consequently, \Cref{lem:completion-flat-local} applies to $R \to \widehat{R}$.
\end{reminder}

\begin{proposition}
	\label{prop:completion}
	Let $(R,\mathfrak{m},k)$ be a Noetherian local ring.
	Denote by $x$ and $\widehat{x}$ the closed points of $\operatorname{Spec}(R)$ and $\operatorname{Spec}(\widehat{R})$.
	Set $c\colon \operatorname{Spec}(\widehat{R}) \to \operatorname{Spec}(R)$ to be the canonical morphism.
	Consider a proper morphism $f\colon Y \to \operatorname{Spec}(R)$ of Noetherian algebraic spaces.
	Denote by $p\colon Y \times_{\operatorname{Spec}(R)} \operatorname{Spec}(\widehat{R}) \to \operatorname{Spec}(\widehat{R})$ and $q\colon Y \times_{\operatorname{Spec}(R)} \operatorname{Spec}(\widehat{R}) \to Y$ the projections.
	Define respectively $W \subseteq |Y|$ and $\widehat{W} \subseteq |Y \times_{\operatorname{Spec}(R)} \operatorname{Spec}(\widehat{R})|$ to be the sets of points lying over $x$ and over $\widehat{x}$.
	Then the following hold:
	\begin{enumerate}[label=(\arabic*), ref=\arabic*]
		\item\label{prop:completion-equivalence}
		The functors $\mathbf{L}q^\ast$ and $\mathbf{L}c^\ast$ restrict to equivalences
		\begin{displaymath}
			\begin{aligned}
				D^b_{\operatorname{coh},W}(Y) &\to D^b_{\operatorname{coh},\widehat{W}}(Y \times_{\operatorname{Spec}(R)} \operatorname{Spec}(\widehat{R})),
				\\ D^b_{\operatorname{coh},\{x\}}(\operatorname{Spec}(R)) &\to D^b_{\operatorname{coh},\{\widehat{x}\}}(\operatorname{Spec}(\widehat{R})).
			\end{aligned}
		\end{displaymath}
		Moreover, $\mathbf{L}c^\ast \circ \mathbf{R}f_\ast \cong \mathbf{R}p_\ast \circ \mathbf{L}q^\ast$ on $D^b_{\operatorname{coh},W}(Y)$.
		\item\label{prop:completion-ff}
		Suppose that $f$ satisfies $\mathcal{O}_{\operatorname{Spec}(R)} \cong \mathbf{R}f_\ast\mathcal{O}_Y$.
		Then so does $p$.
		Moreover, $\Phi^{\{x\}}_f$ is fully faithful if, and only if, $\Phi^{\{\widehat{x}\}}_p$ is fully faithful.
	\end{enumerate}
\end{proposition}

\begin{proof}
	Since $\widehat{R}/\mathfrak{m}\widehat{R} = k$, there exists a fibered square
	\begin{displaymath}
	    \begin{tikzcd}
	        Y \times_{\operatorname{Spec}(R)} \operatorname{Spec}(k) \arrow[r, "i^\prime"] \arrow[d, equals] & Y \times_{\operatorname{Spec}(R)} \operatorname{Spec}(\widehat{R}) \arrow[d, "q"] \\
	        Y \times_{\operatorname{Spec}(R)} \operatorname{Spec}(k) \arrow[r, "i"'] & Y,
	    \end{tikzcd}
	\end{displaymath}
	where $i$ and $i^\prime$ are induced by $R \to k$ and $\widehat{R} \to k$.
	The morphisms $i$ and $i^\prime$ are closed immersions with images $W$ and $\widehat{W}$ \cite[\href{https://stacks.math.columbia.edu/tag/02YW}{Tags 02YW} and \href{https://stacks.math.columbia.edu/tag/03H4}{03H4}]{StacksProject}.
	As $i$ and $i^\prime$ are affine, $\mathbf{R}i_\ast\mathcal{G} = i_\ast\mathcal{G}$ and $\mathbf{R}(i^\prime)_\ast\mathcal{G} = (i^\prime)_\ast\mathcal{G}$ for every coherent module $\mathcal{G}$ on $Y \times_{\operatorname{Spec}(R)} \operatorname{Spec}(k)$ \cite[\href{https://stacks.math.columbia.edu/tag/073H}{Tag 073H}]{StacksProject}.
	Let $\iota\colon Y \times_{\operatorname{Spec}(R)} \operatorname{Spec}(k) \to V$ be $i$ or $i^\prime$.
	Denote by $Z$ its image.
	Then every triangulated subcategory of $D^b_{\operatorname{coh},Z}(V)$ which contains the modules $\iota_\ast\mathcal{G}$ is all of $D^b_{\operatorname{coh},Z}(V)$.
	Indeed, every coherent $\mathcal{O}_V$-module supported in $Z$ has a finite filtration whose successive quotients are of the form $\iota_\ast\mathcal{G}$ (see \Cref{lem:appendix-generation-nilpotent}).
	Moreover, every object of $D^b_{\operatorname{coh},Z}(V)$ is a finite iterated extension of shifts of its cohomology sheaves.

	\begin{enumerate}[label=(\arabic*)]
		\item
		By \Cref{lem:completion-flat-local}\eqref{lem:completion-flat-local-pullback}, $\mathbf{L}q^\ast$ maps $D^b_{\operatorname{coh},W}(Y)$ into $D^b_{\operatorname{coh},\widehat{W}}(Y \times_{\operatorname{Spec}(R)} \operatorname{Spec}(\widehat{R}))$, and $\mathbf{L}c^\ast \circ \mathbf{R}f_\ast \cong \mathbf{R}p_\ast \circ \mathbf{L}q^\ast$.
		The second equivalence is the first one for $f = \operatorname{id}_{\operatorname{Spec}(R)}$.
		Denote by $\eta$ the unit of the adjunction between $\mathbf{L}q^\ast$ and $\mathbf{R}q_\ast$.
		Let $K$ be a cone of $\eta_{\mathcal{O}_Y}$.
		By the fibered square above, the base change of $q$ along $i$ is the identity.
		Hence, by \Cref{lem:preliminaries-flat-base-change}\eqref{lem:preliminaries-flat-base-change-iso} and \eqref{lem:preliminaries-flat-base-change-unit} applied to $q$ and $i$, the morphism $\mathbf{L}i^\ast(\eta_{\mathcal{O}_Y})$ is an isomorphism.
		Thus, $\mathbf{L}i^\ast K = 0$.
		By \Cref{lem:completion-unit-tensor}, $K \otimes^{\mathbf{L}} D$ is a cone of $\eta_D$ for every $D \in D_{\operatorname{qc}}(Y)$.
		The objects $D$ of $D^b_{\operatorname{coh},W}(Y)$ with $K \otimes^{\mathbf{L}} D = 0$ form a triangulated subcategory.
		By the projection formula (see \Cref{lem:basic}\eqref{lem:basic-projection}), we have
		\begin{displaymath}
			K \otimes^{\mathbf{L}} i_\ast\mathcal{G} \cong \mathbf{R}i_\ast(\mathcal{G} \otimes^{\mathbf{L}} \mathbf{L}i^\ast K) = 0
		\end{displaymath}
		for every coherent module $\mathcal{G}$.
		Hence, this subcategory is all of $D^b_{\operatorname{coh},W}(Y)$.
		That is, $\eta_D$ is an isomorphism for every $D \in D^b_{\operatorname{coh},W}(Y)$.
		Pick $B, D \in D^b_{\operatorname{coh},W}(Y)$.
		The map
		\begin{displaymath}
			\operatorname{Hom}(B,D) \to \operatorname{Hom}(\mathbf{L}q^\ast B, \mathbf{L}q^\ast D)
		\end{displaymath}
		induced by $\mathbf{L}q^\ast$, followed by the adjunction bijection, is the bijection $\varphi \mapsto \eta_D \circ \varphi$.
		Hence, $\mathbf{L}q^\ast$ is fully faithful on $D^b_{\operatorname{coh},W}(Y)$.
		In particular, it kills no nonzero object.
		By \Cref{lem:thick}\eqref{lem:thick-full}, its essential image is a triangulated subcategory of $D^b_{\operatorname{coh},\widehat{W}}(Y \times_{\operatorname{Spec}(R)} \operatorname{Spec}(\widehat{R}))$.
		Applying \Cref{lem:preliminaries-flat-base-change}\eqref{lem:preliminaries-flat-base-change-iso} to the fibered square above, we obtain $\mathbf{L}q^\ast i_\ast\mathcal{G} \cong (i^\prime)_\ast\mathcal{G}$ for every coherent module $\mathcal{G}$.
		Hence, by the first paragraph of the proof, the essential image is all of $D^b_{\operatorname{coh},\widehat{W}}(Y \times_{\operatorname{Spec}(R)} \operatorname{Spec}(\widehat{R}))$.
		\item
		By \Cref{lem:completion-flat-local}\eqref{lem:completion-flat-local-proper}, $p$ satisfies the condition of \Cref{def:unit-condition}.
		Moreover, by \Cref{lem:basic}\eqref{lem:basic-coh}, $\mathbf{R}f_\ast$ maps $D^b_{\operatorname{coh},W}(Y)$ into $D^b_{\operatorname{coh},\{x\}}(\operatorname{Spec}(R))$.
		On the latter category, $\mathbf{L}c^\ast$ is an equivalence.
		Consequently, by \eqref{prop:completion-equivalence}, an object or a morphism of $D^b_{\operatorname{coh},W}(Y)$ is killed by $\mathbf{R}f_\ast$ if, and only if, its image under $\mathbf{L}q^\ast$ is killed by $\mathbf{R}p_\ast$.
		As $\mathbf{L}q^\ast$ is an equivalence, the condition of \Cref{lem:phantom-criterion} holds for $f$ and $\{x\}$ if, and only if, it holds for $p$ and $\{\widehat{x}\}$.
	\end{enumerate}
\end{proof}

\begin{lemma}
	\label{lem:completion-henselian}
	Let $(S,\mathfrak{n},k)$ be a henselian Noetherian local ring with closed point $s$ and $S^{\textrm{sh}}$ be a strict Henselization of $S$ with closed point $s^{\textrm{sh}}$.
	Suppose $f\colon Y \to \operatorname{Spec}(S)$ is a proper morphism of Noetherian algebraic spaces satisfying $\mathcal{O}_{\operatorname{Spec}(S)} \cong \mathbf{R}f_\ast\mathcal{O}_Y$.
	Denote by $p\colon Y \times_{\operatorname{Spec}(S)} \operatorname{Spec}(S^{\textrm{sh}}) \to \operatorname{Spec}(S^{\textrm{sh}})$ the projection.
	If $\Phi^{\{s^{\textrm{sh}}\}}_p$ is fully faithful, then $\Phi^{\{s\}}_f$ is fully faithful.
\end{lemma}

\begin{proof}
	By \Cref{lem:sh-completion}\eqref{lem:sh-completion-basic}, $S^{\textrm{sh}}$ is a Noetherian local ring with maximal ideal $\mathfrak{n}S^{\textrm{sh}}$.
	Moreover, it is the colimit of a directed system $(S_\lambda)_{\lambda \in \Lambda}$ of finite \'{e}tale local $S$-algebras with \'{e}tale transition maps.
	The rings $S_\lambda$ are finite over $S$, and hence, Noetherian.
	Set $S_\infty := S^{\textrm{sh}}$.
	We order $\Lambda \cup \{\infty\}$ as in \Cref{lem:limits}\eqref{lem:limits-descent}.
	Pick $\lambda \in \Lambda$.
	By Nakayama's lemma \cite[\href{https://stacks.math.columbia.edu/tag/00DV}{Tag 00DV}]{StacksProject}, the ring $S_\lambda/\mathfrak{n}S_\lambda$ is nonzero.
	It is local and \'{e}tale over $k$, and hence, a field \cite[\href{https://stacks.math.columbia.edu/tag/00U3}{Tag 00U3}]{StacksProject}.
	Thus, $\mathfrak{n}S_\lambda$ is the maximal ideal of $S_\lambda$.
	The $S_\lambda$-algebra $S_\infty$ is the colimit of the $S_\lambda$-algebras $S_\mu$ with $\mu \geq \lambda$, which are \'{e}tale, and hence, flat.
	Hence, $S_\infty$ is flat over $S_\lambda$ \cite[\href{https://stacks.math.columbia.edu/tag/05UT}{Tag 05UT}]{StacksProject}.
	Therefore, \Cref{lem:completion-flat-local} applies to $S \to S_\lambda$, to $S_\lambda \to S_\infty$, and to $S \to S_\infty$.

	For $\lambda \in \Lambda \cup \{\infty\}$, denote by $p_\lambda\colon Y \times_{\operatorname{Spec}(S)} \operatorname{Spec}(S_\lambda) \to \operatorname{Spec}(S_\lambda)$ and $q_\lambda\colon Y \times_{\operatorname{Spec}(S)} \operatorname{Spec}(S_\lambda) \to Y$ the projections.
	Let $W_\lambda \subseteq |Y \times_{\operatorname{Spec}(S)} \operatorname{Spec}(S_\lambda)|$ be the set of points lying over the closed point of $\operatorname{Spec}(S_\lambda)$.
	For $\lambda \leq \mu$, the ring map $S_\lambda \to S_\mu$ induces a morphism $q_{\lambda\mu}\colon Y \times_{\operatorname{Spec}(S)} \operatorname{Spec}(S_\mu) \to Y \times_{\operatorname{Spec}(S)} \operatorname{Spec}(S_\lambda)$.
	Thus, $p_\infty = p$ and $q_\mu = q_\lambda \circ q_{\lambda\mu}$.
	Consider the set $W \subseteq |Y|$ of points lying over $s$.
	Pick a morphism $\alpha\colon B \to D$ of $D^b_{\operatorname{coh},W}(Y)$ killed by $\mathbf{R}f_\ast$.
	By \Cref{lem:phantom-criterion}, it suffices to show that $\alpha$ factors through an object of $\ker(\mathbf{R}f_\ast) \cap D^b_{\operatorname{coh},W}(Y)$.

	It follows from \Cref{lem:completion-flat-local}\eqref{lem:completion-flat-local-pullback} that $\mathbf{L}(q_\infty)^\ast\alpha$ is a morphism of $D^b_{\operatorname{coh},W_\infty}(Y \times_{\operatorname{Spec}(S)} \operatorname{Spec}(S_\infty))$ killed by $\mathbf{R}p_\ast$.
	Since $\Phi^{\{s^{\textrm{sh}}\}}_p$ is fully faithful, \Cref{lem:phantom-criterion} gives a factorization $\mathbf{L}(q_\infty)^\ast\alpha = \beta_\infty \circ \gamma_\infty$ through an object $C_\infty$ of $\ker(\mathbf{R}p_\ast) \cap D^b_{\operatorname{coh},W_\infty}(Y \times_{\operatorname{Spec}(S)} \operatorname{Spec}(S_\infty))$.
	By \Cref{lem:limits}\eqref{lem:limits-descent}\eqref{lem:limits-descent-object}, we may assume that $C_\infty = \mathbf{L}(q_{\lambda\infty})^\ast C_\lambda$ for some $\lambda \in \Lambda$ and $C_\lambda \in D^b_{\operatorname{coh}}(Y \times_{\operatorname{Spec}(S)} \operatorname{Spec}(S_\lambda))$.
	By \Cref{lem:preliminaries-flat-pullback}\eqref{lem:preliminaries-flat-pullback-coh}, $\mathbf{L}(q_\lambda)^\ast B$ and $\mathbf{L}(q_\lambda)^\ast D$ lie in $D^b_{\operatorname{coh}}(Y \times_{\operatorname{Spec}(S)} \operatorname{Spec}(S_\lambda))$.
	Hence, by \Cref{lem:limits}\eqref{lem:limits-descent}\eqref{lem:limits-descent-hom} applied on $Y \times_{\operatorname{Spec}(S)} \operatorname{Spec}(S_\lambda)$, there exist $\mu \geq \lambda$ and morphisms $\gamma\colon \mathbf{L}(q_\mu)^\ast B \to \mathbf{L}(q_{\lambda\mu})^\ast C_\lambda$ and $\beta\colon \mathbf{L}(q_{\lambda\mu})^\ast C_\lambda \to \mathbf{L}(q_\mu)^\ast D$ such that $\mathbf{L}(q_{\mu\infty})^\ast\gamma = \gamma_\infty$ and $\mathbf{L}(q_{\mu\infty})^\ast\beta = \beta_\infty$.
	The morphisms $\beta \circ \gamma$ and $\mathbf{L}(q_\mu)^\ast\alpha$ have the same image under $\mathbf{L}(q_{\mu\infty})^\ast$.
	By \Cref{lem:limits}\eqref{lem:limits-descent}\eqref{lem:limits-descent-hom}, these two morphisms are equal after enlarging $\mu$ and replacing $\beta$ and $\gamma$ by their pullbacks.
	Set $C := \mathbf{L}(q_{\lambda\mu})^\ast C_\lambda$.
	Since $\mathbf{L}(q_{\mu\infty})^\ast C = C_\infty$, applying \Cref{lem:completion-flat-local}\eqref{lem:completion-flat-local-descent} to $S_\mu \to S_\infty$ shows that $C$ is supported in $W_\mu$ and that $\mathbf{R}(p_\mu)_\ast C = 0$.

	Denote by $h\colon \operatorname{Spec}(S_\mu) \to \operatorname{Spec}(S)$ the canonical morphism.
	It is finite and flat.
	Set $\eta^h\colon \mathcal{O}_{\operatorname{Spec}(S)} \to \mathbf{R}h_\ast\mathcal{O}_{\operatorname{Spec}(S_\mu)}$ to be its unit.
	By \Cref{lem:sites-affine}\eqref{lem:sites-affine-equivalence} and \eqref{lem:sites-affine-morphism}, $\eta^h$ corresponds to the $S$-linear map $u\colon S \to S_\mu$.
	The flat local homomorphism $S \to S_\mu$ is faithfully flat \cite[\href{https://stacks.math.columbia.edu/tag/00HR}{Tag 00HR}]{StacksProject}.
	Hence, $u$ is universally injective \cite[\href{https://stacks.math.columbia.edu/tag/05CK}{Tag 05CK}]{StacksProject}.
	As $S_\mu$ is finite over the Noetherian ring $S$, the cokernel of $u$ is a finitely presented $S$-module.
	Hence, $u$ has an $S$-linear left inverse \cite[\href{https://stacks.math.columbia.edu/tag/058L}{Tag 058L}]{StacksProject}.
	It follows that $\eta^h$ has a left inverse $\rho_0$.
	We apply \Cref{lem:preliminaries-flat-base-change}\eqref{lem:preliminaries-flat-base-change-iso} and \eqref{lem:preliminaries-flat-base-change-unit} to the flat morphism $h$ in place of $f$ and to $f$ in place of $g$.
	The base change of $h$ along $f$ is $q_\mu$.
	Hence, the unit $\eta_{\mathcal{O}_Y}\colon \mathcal{O}_Y \to \mathbf{R}(q_\mu)_\ast\mathcal{O}_{Y \times_{\operatorname{Spec}(S)} \operatorname{Spec}(S_\mu)}$ of $q_\mu$ is the composite of $\mathbf{L}f^\ast(\eta^h)$ with an isomorphism $\theta$.
	Consequently, $\mathbf{L}f^\ast(\rho_0) \circ \theta^{-1}$ is a left inverse of $\eta_{\mathcal{O}_Y}$.
	By \Cref{lem:completion-unit-tensor}, the unit $\eta_D\colon D \to \mathbf{R}(q_\mu)_\ast\mathbf{L}(q_\mu)^\ast D$ has a left inverse $\pi$.
	Then, by the naturality of $\eta$,
	\begin{displaymath}
		\begin{aligned}
			\alpha &= \pi \circ \eta_D \circ \alpha
			\\&= \pi \circ \mathbf{R}(q_\mu)_\ast\mathbf{L}(q_\mu)^\ast(\alpha) \circ \eta_B
			\\&= \pi \circ \mathbf{R}(q_\mu)_\ast(\beta) \circ \mathbf{R}(q_\mu)_\ast(\gamma) \circ \eta_B.
		\end{aligned}
	\end{displaymath}
	Hence, $\alpha$ factors through $\mathbf{R}(q_\mu)_\ast C$.
	The morphism $q_\mu$ is finite, and hence, proper.
	Moreover, by \Cref{lem:completion-flat-local}\eqref{lem:completion-flat-local-proper}, $W_\mu = |q_\mu|^{-1}(W)$.
	Hence, by \Cref{lem:basic}\eqref{lem:basic-coh}, $\mathbf{R}(q_\mu)_\ast C$ lies in $D^b_{\operatorname{coh},W}(Y)$.
	Finally, since $f \circ q_\mu = h \circ p_\mu$, it follows from \Cref{subsubsec:conventions-derived-categories} that
	\begin{displaymath}
		\mathbf{R}f_\ast\mathbf{R}(q_\mu)_\ast C \cong \mathbf{R}h_\ast\mathbf{R}(p_\mu)_\ast C = 0.
	\end{displaymath}
	This completes the proof.
\end{proof}

\begin{theorem}
	\label{thm:residue}
	Let $(R,\mathfrak{m},k)$ be a Noetherian local ring with closed point $x$.
	Suppose $f\colon Y \to \operatorname{Spec}(R)$ is a proper morphism of Noetherian algebraic spaces satisfying $\mathcal{O}_{\operatorname{Spec}(R)} \cong \mathbf{R}f_\ast\mathcal{O}_Y$.
	Define $k^s$ to be a separable closure of $k$.
	Denote by $R^{\prime\prime} := \widehat{(\widehat{R})^{\textrm{sh}}}$ the completion of the strict Henselization of $\widehat{R}$ with respect to $k \subseteq k^s$.
	Set $x^{\prime\prime}$ to be its closed point and $p\colon Y \times_{\operatorname{Spec}(R)} \operatorname{Spec}(R^{\prime\prime}) \to \operatorname{Spec}(R^{\prime\prime})$ to be the projection.
	Then the following hold:
	\begin{enumerate}[label=(\arabic*), ref=\arabic*]
		\item\label{thm:residue-proper}
		The morphism $p$ is a proper morphism of Noetherian algebraic spaces satisfying the condition of \Cref{def:unit-condition}.
		If $Y$ is regular, then so is $Y \times_{\operatorname{Spec}(R)} \operatorname{Spec}(R^{\prime\prime})$.
		\item\label{thm:residue-ff}
		If $\Phi^{\{x^{\prime\prime}\}}_p$ is fully faithful, then so is $\Phi^{\{x\}}_f$.
	\end{enumerate}
\end{theorem}

\begin{proof}
	The rings $\widehat{R}$, $(\widehat{R})^{\textrm{sh}}$, and $R^{\prime\prime}$ are Noetherian local rings, flat over $R$, whose maximal ideals are generated by $\mathfrak{m}$.
	See \Cref{remind:completion-completion}, \Cref{lem:sh-completion}\eqref{lem:sh-completion-basic} for $\widehat{R}$, and \Cref{lem:sh-completion}\eqref{lem:sh-completion-iso}.
	Denote by $p^\prime\colon Y \times_{\operatorname{Spec}(R)} \operatorname{Spec}(\widehat{R}) \to \operatorname{Spec}(\widehat{R})$ and $p^{\prime\prime}\colon Y \times_{\operatorname{Spec}(R)} \operatorname{Spec}((\widehat{R})^{\textrm{sh}}) \to \operatorname{Spec}((\widehat{R})^{\textrm{sh}})$ the projections.
	By \Cref{lem:completion-flat-local}\eqref{lem:completion-flat-local-proper}, $p^\prime$, $p^{\prime\prime}$, and $p$ are proper morphisms of Noetherian algebraic spaces which satisfy the condition of \Cref{def:unit-condition}.
	The residue field extension $k \subseteq k^s$ of $R \to R^{\prime\prime}$ is separable algebraic.
	Hence, by \Cref{lem:regular-completion} for $R \to R^{\prime\prime}$, if $Y$ is regular, then so is $Y \times_{\operatorname{Spec}(R)} \operatorname{Spec}(R^{\prime\prime})$.

	Denote by $\widehat{x}$ and $x^{\textrm{sh}}$ the closed points of $\operatorname{Spec}(\widehat{R})$ and $\operatorname{Spec}((\widehat{R})^{\textrm{sh}})$.
	Note that $p^{\prime\prime}$ is the base change of $p^\prime$ to $(\widehat{R})^{\textrm{sh}}$, and $p$ is the base change of $p^{\prime\prime}$ to its completion $R^{\prime\prime}$.
	Suppose that $\Phi^{\{x^{\prime\prime}\}}_p$ is fully faithful.
	By \Cref{prop:completion}\eqref{prop:completion-ff} applied to $p^{\prime\prime}$, the functor $\Phi^{\{x^{\textrm{sh}}\}}_{p^{\prime\prime}}$ is fully faithful.
	The complete local ring $\widehat{R}$ is henselian \cite[\href{https://stacks.math.columbia.edu/tag/04GM}{Tag 04GM}]{StacksProject}.
	Hence, by \Cref{lem:completion-henselian} applied to $p^\prime$, the functor $\Phi^{\{\widehat{x}\}}_{p^\prime}$ is fully faithful.
	Finally, by \Cref{prop:completion}\eqref{prop:completion-ff} applied to $f$, the functor $\Phi^{\{x\}}_f$ is fully faithful.
\end{proof}

\begin{definition}
	\label{def:ff-supported}
	Let $A$ be a Noetherian local ring with closed point $x$.
	Consider the proper morphisms $g\colon Y \to \operatorname{Spec}(A)$ such that $Y$ is a regular Noetherian algebraic space and $g$ satisfies $\mathcal{O}_{\operatorname{Spec}(A)} \cong \mathbf{R}g_\ast\mathcal{O}_Y$.
	We say that $A$ has \textbf{property $(\textrm{FF})$} (resp.\ \textbf{property $(\textrm{EQ})$}) if $\Phi^{\{x\}}_g$ is fully faithful (resp.\ an equivalence) for every such $g$.
\end{definition}

\begin{remark}
	\label{rem:ff-supported-isomorphism}
	Let $A$ be a Noetherian local ring.
	Properties $(\textrm{FF})$ and $(\textrm{EQ})$ depend only on the isomorphism class of $A$.
\end{remark}

\begin{proposition}
	\label{prop:local-reduction}
	Let $A$ be a Noetherian local ring.
	Then the following hold:
	\begin{enumerate}[label=(\arabic*), ref=\arabic*]
		\item\label{prop:local-reduction-regular}
		if $A$ is regular, then $A$ has property $(\textrm{EQ})$;
		\item\label{prop:local-reduction-complete}
		if $\widehat{(\widehat{A})^{\textrm{sh}}}$ has property $(\textrm{FF})$, then so does $A$.
	\end{enumerate}
\end{proposition}

\begin{proof}
	Denote by $x$ the closed point of $\operatorname{Spec}(A)$.
	Let $g\colon Y \to \operatorname{Spec}(A)$ be as in \Cref{def:ff-supported}.

	\begin{enumerate}[label=(\arabic*)]
		\item
		By \Cref{lem:regular-base}, $\Phi^{\{x\}}_g$ is an equivalence.
		\item
		Set $A^{\prime\prime} := \widehat{(\widehat{A})^{\textrm{sh}}}$.
		Denote by $x^{\prime\prime}$ its closed point and by $p\colon Y \times_{\operatorname{Spec}(A)} \operatorname{Spec}(A^{\prime\prime}) \to \operatorname{Spec}(A^{\prime\prime})$ the projection.
		By \Cref{thm:residue}\eqref{thm:residue-proper}, $p$ is as in \Cref{def:ff-supported} for $A^{\prime\prime}$.
		Since $A^{\prime\prime}$ has property $(\textrm{FF})$, the functor $\Phi^{\{x^{\prime\prime}\}}_p$ is fully faithful.
		Hence, by \Cref{thm:residue}\eqref{thm:residue-ff}, $\Phi^{\{x\}}_g$ is fully faithful.
	\end{enumerate}
\end{proof}

\begin{theorem}
	\label{thm:global-from-complete}
	Let $X$ be a Noetherian algebraic space and $T \subseteq |X|$ be a closed subset.
	Consider a proper morphism $f\colon Y \to X$ such that $Y$ is a regular Noetherian algebraic space and $f$ satisfies $\mathcal{O}_X \cong \mathbf{R}f_\ast\mathcal{O}_Y$.
	Suppose that, for every $x \in T$ at which $X$ is not regular, there exist a scheme $U$, an \'{e}tale morphism $b\colon U \to X$, and a point $u \in U$ with $|b|(u) = x$ such that the ring $\widehat{(\widehat{\mathcal{O}_{U,u}})^{\textrm{sh}}}$ has property $(\textrm{FF})$.
	Then $\Phi^T_f$ is fully faithful with dense image.
	Moreover, if $d(Y \times_X \operatorname{Spec}(\kappa(x))) = 1$ for every point $x \in T$, then $\Phi^T_f$ is an equivalence.
\end{theorem}

\begin{proof}
	Let $W = \operatorname{Spec}(C)$, $a\colon W \to X$, $w \in W$, and $p$ be as in \Cref{thm:pointwise}\eqref{thm:pointwise-etale}.
	Set $x := |a|(w) \in T$.
	By \Cref{thm:pointwise}, it suffices to show that $\Phi^{\{w\}}_p$ is fully faithful.

	By \Cref{lem:sites-local}\eqref{lem:sites-local-affine}, $W$ is Noetherian.
	Hence, $C$ and $\mathcal{O}_{W,w}$ are Noetherian rings.
	The composite $\operatorname{Spec}(\mathcal{O}_{W,w}) \to W \to X$ is flat.
	Hence, by \Cref{lem:preliminaries-flat-base-change}\eqref{lem:preliminaries-flat-base-change-proper}, $p$ is a proper morphism of Noetherian algebraic spaces satisfying the condition of \Cref{def:unit-condition}.
	By \Cref{lem:preliminaries-flat-base-change}\eqref{lem:preliminaries-flat-base-change-proper} for $a$, the algebraic space $Y \times_X W$ is Noetherian.
	Choose a surjective \'{e}tale morphism $\operatorname{Spec}(B) \to Y \times_X W$ (see \Cref{lem:sites-local}\eqref{lem:sites-local-affine}).
	Its composite with the projection $Y \times_X W \to Y$ is \'{e}tale.
	As $Y$ is regular, it follows that $B$ is a regular Noetherian ring \cite[\href{https://stacks.math.columbia.edu/tag/03E8}{Tag 03E8}]{StacksProject}.
	Let $\mathfrak{p} \subseteq C$ be the prime ideal of $w$.
	The base change $\operatorname{Spec}(B \otimes_C C_{\mathfrak{p}}) \to Y \times_X \operatorname{Spec}(\mathcal{O}_{W,w})$ is surjective and \'{e}tale.
	Moreover, $B \otimes_C C_{\mathfrak{p}}$ is a localization of $B$, and hence, regular.
	Thus, $Y \times_X \operatorname{Spec}(\mathcal{O}_{W,w})$ is regular \cite[\href{https://stacks.math.columbia.edu/tag/03E8}{Tag 03E8}]{StacksProject}.

	As $a$ is \'{e}tale and $\mathcal{O}_{W,w}$ is not regular, $X$ is not regular at $x$.
	Let $(U, b, u)$ be as in the hypothesis for $x$.
	Choose a geometric point $\overline{x}$ of $X$ lying over $x$.
	By \Cref{lem:preliminaries-etale-local-ring}\eqref{lem:preliminaries-etale-local-ring-completion} for $(W,w)$ and for $(U,u)$, there exist isomorphisms
	\begin{displaymath}
		\widehat{(\widehat{\mathcal{O}_{W,w}})^{\textrm{sh}}} \cong \widehat{\mathcal{O}_{X,\overline{x}}} \cong \widehat{(\widehat{\mathcal{O}_{U,u}})^{\textrm{sh}}}.
	\end{displaymath}
	Hence, by \Cref{rem:ff-supported-isomorphism}, $\widehat{(\widehat{\mathcal{O}_{W,w}})^{\textrm{sh}}}$ has property $(\textrm{FF})$.
	By \Cref{prop:local-reduction}\eqref{prop:local-reduction-complete}, so does $\mathcal{O}_{W,w}$.
	Consequently, by \Cref{def:ff-supported}, $\Phi^{\{w\}}_p$ is fully faithful.
\end{proof}

%%%%%%%%%%%%%%%%%%%%%%%%%%%%%%%%%%%
\part{Controlling filtrations}
\label{sec:part2}
%%%%%%%%%%%%%%%%%%%%%%%%%%%%%%%%%%%

%%%%%%%%%%%%%%%%%%%%%%%%%%%%%%%%%%%%%
\section{Annihilating thickenings}
\label{sec:annihilating-thickenings}
%%%%%%%%%%%%%%%%%%%%%%%%%%%%%%%%%%%%%

\begin{notation}
	\label{not:ascent}
	Given a ring $A$, we identify $D(A)$ with $D_{\operatorname{qc}}(\operatorname{Spec}(A))$ by the equivalence of \Cref{lem:sites-affine}\eqref{lem:sites-affine-equivalence}.
	By \Cref{lem:sites-affine}\eqref{lem:sites-affine-coherent}, if $A$ is Noetherian, then this identifies $D^b_{\operatorname{coh}}(A)$ with $D^b_{\operatorname{coh}}(\operatorname{Spec}(A))$.
	For a morphism of algebraic spaces $q\colon W \to \operatorname{Spec}(A)$ and an $A$-module $M$, write $q^\ast M$ for the pullback along $q$ of the quasi-coherent module associated with $M$.
	The product $\mathfrak{a}\mathcal{F}$ of an ideal $\mathfrak{a} \subseteq A$ and a module $\mathcal{F}$ on an algebraic space over $\operatorname{Spec}(A)$ is as in \Cref{subsubsec:conventions-ideals-of-base}.
	Let $i$ be a closed immersion of Noetherian algebraic spaces.
	Then $i_\ast$ is exact on modules and preserves coherence \cite[\href{https://stacks.math.columbia.edu/tag/081Y}{Tags 081Y}, \href{https://stacks.math.columbia.edu/tag/0A4K}{0A4K}, \href{https://stacks.math.columbia.edu/tag/04XZ}{04XZ}, and \href{https://stacks.math.columbia.edu/tag/08AR}{08AR}]{StacksProject}.
	Hence, $\mathbf{R}i_\ast$ is computed termwise.
\end{notation}

\begin{reminder}
	\label{remind:ascent-truncation}
	Let $f\colon Y \to X$ be a morphism of algebraic spaces and $m$ be an integer.
	The objects of $D^{\leq m}(X)$ are represented by complexes of flat $\mathcal{O}_X$-modules concentrated in degrees $\leq m$.
	See \cite[\href{https://stacks.math.columbia.edu/tag/03EW}{Tags 03EW} and \href{https://stacks.math.columbia.edu/tag/05T7}{05T7}]{StacksProject}.
	On a bounded above complex of flat modules, $\mathbf{L}f^\ast$ is computed termwise \cite[\href{https://stacks.math.columbia.edu/tag/06YY}{Tag 06YY}]{StacksProject}.
	As $f^\ast$ is right exact, it follows that $\mathbf{L}f^\ast$ maps $D^{\leq m}(X)$ into $D^{\leq m}(Y)$.
	Moreover, for $E \in D^{\leq m}(X)$, there exist natural isomorphisms
	\begin{equation}
		\label{eq:ascent-top}
		\mathcal{H}^m(\mathbf{L}f^\ast E) \cong f^\ast\mathcal{H}^m(E).
	\end{equation}
	Indeed, for such a complex $K$, both sides are the cokernel of $f^\ast K^{m-1} \to f^\ast K^m$, compatibly with morphisms of such complexes.
	Moreover, a morphism of $D^{\leq m}(X)$ is a fraction of morphisms of such complexes.
	In particular, for a ring $A$, a morphism of algebraic spaces $q\colon W \to \operatorname{Spec}(A)$, and an $A$-module $M$, we have $\mathbf{L}q^\ast M \in D^{\leq 0}(W)$ and $\mathcal{H}^0(\mathbf{L}q^\ast M) = q^\ast M$.
	Hence, for an $\mathcal{O}_X$-module $\mathcal{F}$, the truncation is a morphism $\mathbf{L}f^\ast\mathcal{F} \to f^\ast\mathcal{F}$.
	Let $\mathcal{G}$ be an $\mathcal{O}_Y$-module and $g\colon f^\ast\mathcal{F} \to \mathcal{G}$ be a morphism.
	Then the two composites
	\begin{equation}
		\label{eq:ascent-adjoint}
		\mathbf{L}f^\ast\mathcal{F} \to f^\ast\mathcal{F} \xrightarrow{g} \mathcal{G}
		\textrm{ and } \mathcal{F} \to f_\ast\mathcal{G} \to \mathbf{R}f_\ast\mathcal{G}
	\end{equation}
	correspond to each other under the adjunction between $\mathbf{L}f^\ast$ and $\mathbf{R}f_\ast$.
	Here the unlabelled arrows are, from left to right, the truncation, the adjoint of $g$, and the canonical morphism.
	By the construction of the adjunction in \cite[\href{https://stacks.math.columbia.edu/tag/07A6}{Tag 07A6}]{StacksProject}, the claim holds.
	This construction reduces to the proof of \cite[\href{https://stacks.math.columbia.edu/tag/0FND}{Tag 0FND}]{StacksProject}.
\end{reminder}

\begin{lemma}
	\label{lem:ascent-global}
	Let $A$ be a Noetherian ring and $q\colon W \to \operatorname{Spec}(A)$ be a proper morphism of algebraic spaces.
	Then $q$ satisfies $\mathcal{O}_{\operatorname{Spec}(A)} \cong \mathbf{R}q_\ast\mathcal{O}_W$ if, and only if, the ring map $A \to \Gamma(W,\mathcal{O}_W)$ is bijective and $H^i(W,\mathcal{O}_W) = 0$ for all $i > 0$.
\end{lemma}

\begin{proof}
	By \Cref{def:unit-condition}, the condition means that $\mathcal{O}_{\operatorname{Spec}(A)} \to q_\ast\mathcal{O}_W$ is an isomorphism and $\mathbf{R}^iq_\ast\mathcal{O}_W = 0$ for $i > 0$.
	As these modules are quasi-coherent, this may be checked on global sections (see \Cref{lem:sites-affine}\eqref{lem:sites-affine-equivalence}).
	On global sections, the first morphism is the ring map $A \to \Gamma(W,\mathcal{O}_W)$.
	Moreover, by \Cref{lem:sites-affine}\eqref{lem:sites-affine-global}, we have
	\begin{displaymath}
		\Gamma(\operatorname{Spec}(A),\mathbf{R}^iq_\ast\mathcal{O}_W) \cong H^i(W,\mathcal{O}_W).
	\end{displaymath}
	This completes the proof.
\end{proof}

\begin{lemma}
	\label{lem:ascent-factor}
	Let $A$ be a ring, $J \subseteq A$ be an ideal, and $q\colon W \to \operatorname{Spec}(A)$ be a morphism of algebraic spaces.
	Denote by $\iota\colon \operatorname{Spec}(A/J) \to \operatorname{Spec}(A)$ the closed immersion.
	Then the following hold:
	\begin{enumerate}[label=(\arabic*), ref=\arabic*]
		\item\label{lem:ascent-factor-exists}
		Suppose that $J\mathcal{O}_W = 0$, i.e.\ the ring map $A \to \Gamma(W,\mathcal{O}_W)$ maps $J$ to zero.
		Then there exists a unique morphism $q^\prime\colon W \to \operatorname{Spec}(A/J)$ with $\iota \circ q^\prime = q$ (we call it the morphism \textbf{induced by} $q$).
		If $q$ is proper, then so is $q^\prime$.
		Moreover, $|q^\prime|^{-1}(T) = |q|^{-1}(|\iota|(T))$ for every subset $T$ of $\operatorname{Spec}(A/J)$.
		\item\label{lem:ascent-factor-fibre}
		The closed subspace $W \times_{\operatorname{Spec}(A)} \operatorname{Spec}(A/J)$ of $W$ is the closed subspace defined by the ideal $J\mathcal{O}_W$.
		Its underlying set is $|q|^{-1}(V(J))$.
	\end{enumerate}
\end{lemma}

\begin{proof}
	\hfill
	\begin{enumerate}[label=(\arabic*)]
		\item
		By \cite[\href{https://stacks.math.columbia.edu/tag/03MB}{Tag 03MB}]{StacksProject} and \Cref{subsubsec:conventions-ideals-of-base}, $q$ factors through $\iota$ if, and only if, $J\mathcal{O}_W = 0$.
		Since $\iota$ is a monomorphism \cite[\href{https://stacks.math.columbia.edu/tag/042R}{Tag 042R}]{StacksProject}, the factorization is unique.
		As $\iota$ is separated, if $q$ is proper, then so is $q^\prime$ \cite[\href{https://stacks.math.columbia.edu/tag/04CH}{Tags 04CH} and \href{https://stacks.math.columbia.edu/tag/04NX}{04NX}]{StacksProject}.
		The formula for preimages holds because $|\iota|$ is injective.
		\item
		Let $h\colon U \to W$ be a morphism of algebraic spaces.
		By \cite[\href{https://stacks.math.columbia.edu/tag/03MB}{Tag 03MB}]{StacksProject}, $h$ factors through the closed subspace of $W$ defined by $J\mathcal{O}_W$ if, and only if, the image of $h^\ast(J\mathcal{O}_W) \to \mathcal{O}_U$ is zero.
		This image is $J\mathcal{O}_U$.
		By loc.\ cit., $q \circ h$ factors through $\iota$ if, and only if, $J\mathcal{O}_U = 0$.
		The projection $W \times_{\operatorname{Spec}(A)} \operatorname{Spec}(A/J) \to W$ is a closed immersion.
		Moreover, $h$ factors through it if, and only if, $q \circ h$ factors through $\iota$.
		Hence, $h$ factors through one of the two closed subspaces of $W$ if, and only if, $h$ factors through the other.
		Thus, these closed subspaces are equal.
		The map $|W \times_{\operatorname{Spec}(A)} \operatorname{Spec}(A/J)| \to |W|$ is injective, and its image is $|q|^{-1}(V(J))$ \cite[\href{https://stacks.math.columbia.edu/tag/02YW}{Tags 02YW}, \href{https://stacks.math.columbia.edu/tag/04CD}{04CD}, and \href{https://stacks.math.columbia.edu/tag/03H4}{03H4}]{StacksProject}.
	\end{enumerate}
\end{proof}

\begin{lemma}
	\label{lem:ascent-criterion}
	Let $S$ be a Noetherian ring and $p\colon Z \to \operatorname{Spec}(S)$ be a proper morphism of algebraic spaces satisfying $\mathcal{O}_{\operatorname{Spec}(S)} \cong \mathbf{R}p_\ast\mathcal{O}_Z$.
	Suppose that, for every $N \in D^b_{\operatorname{coh}}(S)$ and every integer $m$, there exist an integer $n \geq m$, an $S$-module $M$, a bounded complex $A$ of finitely generated free $S$-modules, a distinguished triangle
	\begin{displaymath}
		M[n] \xrightarrow{c} A \xrightarrow{a} N \xrightarrow{b} M[n+1]
	\end{displaymath}
	in $D(S)$, an object $G \in D^b_{\operatorname{coh}}(Z)$, and morphisms $t\colon \mathbf{L}p^\ast M[n] \to G$ and $c_Z\colon G \to \mathbf{L}p^\ast A$ in $D(Z)$ with the following properties:
	\begin{enumerate}[label=(\arabic*), ref=\arabic*]
		\item\label{lem:ascent-criterion-factor}
		the composite $c_Z \circ t$ equals $\mathbf{L}p^\ast(c)$;
		\item\label{lem:ascent-criterion-iso}
		the morphism $\mathbf{R}p_\ast(t)$ is an isomorphism;
		\item\label{lem:ascent-criterion-zero}
		the composite $\tau \circ \mathbf{L}p^\ast(a) \circ c_Z$ is zero, where $\tau\colon \mathbf{L}p^\ast N \to \tau_{\geq -n}\mathbf{L}p^\ast N$ is the truncation.
	\end{enumerate}
	Then $\Phi_p$ is an equivalence.
	In particular, if $S$ is a field, then $\Phi_p$ is an equivalence.
\end{lemma}

\begin{proof}
	Denote by $\eta$ and $\epsilon$ the unit and the counit of the adjunction between $\mathbf{L}p^\ast$ and $\mathbf{R}p_\ast$.
	By \Cref{lem:basic}\eqref{lem:basic-unit}, $\eta_E$ is an isomorphism for every $E \in D(S)$.
	Pick $N \in D^b_{\operatorname{coh}}(S)$ and an integer $m$.
	We fix data as in \Cref{lem:ascent-criterion}.
	The object $\mathbf{L}p^\ast A$ lies in $D^b_{\operatorname{coh}}(Z)$ because it is represented by a bounded complex of finite free $\mathcal{O}_Z$-modules.
	Choose a distinguished triangle
	\begin{displaymath}
		G \xrightarrow{c_Z} \mathbf{L}p^\ast A \xrightarrow{a^\prime} Q \to G[1].
	\end{displaymath}
	Then $Q \in D^b_{\operatorname{coh}}(Z)$.
	By \eqref{lem:ascent-criterion-factor}, there exists a morphism of distinguished triangles
	\begin{displaymath}
	    \begin{tikzcd}
	        \mathbf{L}p^\ast M[n] \arrow[r, "\mathbf{L}p^\ast(c)"] \arrow[d, "t"'] & \mathbf{L}p^\ast A \arrow[r, "\mathbf{L}p^\ast(a)"] \arrow[d, equals] & \mathbf{L}p^\ast N \arrow[r, "\mathbf{L}p^\ast(b)"] \arrow[d, "s"] & \mathbf{L}p^\ast M[n+1] \arrow[d, "{t[1]}"] \\
	        G \arrow[r, "c_Z"'] & \mathbf{L}p^\ast A \arrow[r, "a^\prime"'] & Q \arrow[r] & G[1].
	    \end{tikzcd}
	\end{displaymath}
	Then, by \eqref{lem:ascent-criterion-iso} and \cite[\href{https://stacks.math.columbia.edu/tag/014A}{Tag 014A}]{StacksProject}, $\mathbf{R}p_\ast(s)$ is an isomorphism.
	Hence, so is $\psi := \mathbf{R}p_\ast(s) \circ \eta_N\colon N \to \mathbf{R}p_\ast Q$.

	We claim that, for every $B \in D^{\geq -n}(Z)$, a morphism $g\colon \mathbf{L}p^\ast N \to B$ is of the form $\alpha \circ s$ for some $\alpha\colon Q \to B$.
	Indeed, $g$ factors through $\tau$ \cite[\href{https://stacks.math.columbia.edu/tag/06XS}{Tag 06XS}]{StacksProject}.
	Hence, by \eqref{lem:ascent-criterion-zero}, $g \circ \mathbf{L}p^\ast(a) \circ c_Z = 0$.
	It follows that there exists $\alpha\colon Q \to B$ with $\alpha \circ a^\prime = g \circ \mathbf{L}p^\ast(a)$.
	Then $(\alpha \circ s - g) \circ \mathbf{L}p^\ast(a) = 0$.
	Consequently, $\alpha \circ s - g$ factors through $\mathbf{L}p^\ast(b)$.
	As $\mathbf{L}p^\ast M[n+1] \in D^{\leq -n-1}(Z)$, every morphism $\mathbf{L}p^\ast M[n+1] \to B$ is zero \cite[\href{https://stacks.math.columbia.edu/tag/06XS}{Tag 06XS}]{StacksProject}.
	Thus, $\alpha \circ s = g$.

	Since $N \cong \mathbf{R}p_\ast Q$, the functor $\Phi_p$ is essentially surjective.
	To see that it is full, pick $B, D \in D^b_{\operatorname{coh}}(Z)$ and a morphism $w\colon \mathbf{R}p_\ast B \to \mathbf{R}p_\ast D$.
	Choose an integer $m$ with $B, D \in D^{\geq -m}(Z)$.
	By \Cref{lem:basic}\eqref{lem:basic-coh}, $\mathbf{R}p_\ast B$ lies in $D^b_{\operatorname{coh}}(S)$.
	For this $m$ and $N = \mathbf{R}p_\ast B$, choose data as above.
	As $n \geq m$, we have $B, D \in D^{\geq -n}(Z)$.
	By the claim, there exist $\alpha\colon Q \to B$ and $v\colon Q \to D$ with $\alpha \circ s = \epsilon_B$ and $v \circ s = \epsilon_D \circ \mathbf{L}p^\ast(w)$.
	Then, by the triangle identities and the naturality of $\eta$, we have
	\begin{displaymath}
		\mathbf{R}p_\ast(\alpha) \circ \psi = \mathbf{R}p_\ast(\epsilon_B) \circ \eta_{\mathbf{R}p_\ast B} = \operatorname{id} \textrm{ and } \mathbf{R}p_\ast(v) \circ \psi = \mathbf{R}p_\ast(\epsilon_D) \circ \eta_{\mathbf{R}p_\ast D} \circ w = w.
	\end{displaymath}
	Hence, $\mathbf{R}p_\ast(\alpha)$ is an isomorphism.
	Consequently, the cone of $\alpha$ lies in $\ker(\mathbf{R}p_\ast)$.
	Thus, $v \circ \alpha^{-1}$ is a morphism from $B$ to $D$ in the Verdier quotient.
	Its image under $\Phi_p$ is
	\begin{displaymath}
		\mathbf{R}p_\ast(v) \circ \mathbf{R}p_\ast(\alpha)^{-1} = \mathbf{R}p_\ast(v) \circ \psi = w.
	\end{displaymath}
	Hence, $\Phi_p$ is full.
	By \Cref{lem:preliminaries-phi-conservative}, it is an equivalence.

	Suppose that $S$ is a field.
	Then every $N \in D^b_{\operatorname{coh}}(S)$ is isomorphic to a bounded complex $A$ of finite-dimensional vector spaces.
	Hence, the hypothesis holds with $n = m$, $M = 0$, $G = 0$, and $a$ an isomorphism.
\end{proof}

\begin{theorem}
	\label{thm:ascent}
	Let $(S,\mathfrak{n})$ be a Noetherian local ring and $p\colon Z \to \operatorname{Spec}(S)$ be a proper morphism of algebraic spaces satisfying $\mathcal{O}_{\operatorname{Spec}(S)} \cong \mathbf{R}p_\ast\mathcal{O}_Z$.
	Consider an ideal $J \subseteq S$ and a closed immersion $j\colon V \to Z$ of algebraic spaces with ideal $\mathcal{I} \subseteq \mathcal{O}_Z$.
	Suppose that $\mathcal{I} \cdot \mathfrak{n}\mathcal{O}_Z = 0$ and $J\mathcal{O}_V = 0$.
	Denote by $p^\prime\colon V \to \operatorname{Spec}(S/J)$ the morphism induced by $p \circ j$ (see \Cref{lem:ascent-factor}\eqref{lem:ascent-factor-exists}).
	Then $p^\prime$ is proper.
	Moreover, if $\Phi_{p^\prime}$ is an equivalence, then so is $\Phi_p$.
\end{theorem}

\begin{proof}
	By \cite[\href{https://stacks.math.columbia.edu/tag/04XZ}{Tags 04XZ} and \href{https://stacks.math.columbia.edu/tag/04XY}{04XY}]{StacksProject}, $p \circ j$ is proper.
	Hence, by \Cref{lem:ascent-factor}\eqref{lem:ascent-factor-exists}, so is $p^\prime$.
	Suppose from now on that $\Phi_{p^\prime}$ is an equivalence.
	For an $S$-module $M$ (resp.\ an $S/J$-module $M$), denote by $\tau_M\colon \mathbf{L}p^\ast M \to p^\ast M$ (resp.\ $\tau^\prime_M\colon \mathbf{L}(p^\prime)^\ast M \to (p^\prime)^\ast M$) the truncation to degree $0$.
	Let $i\colon \operatorname{Spec}(S/J) \to \operatorname{Spec}(S)$ be the closed immersion.
	Set $h := p \circ j = i \circ p^\prime$.
	By \Cref{subsubsec:conventions-derived-categories}, there exist isomorphisms
	\begin{equation}
		\label{eq:ascent-composition}
		\mathbf{L}j^\ast \circ \mathbf{L}p^\ast \cong \mathbf{L}h^\ast \cong \mathbf{L}(p^\prime)^\ast \circ \mathbf{L}i^\ast \textrm{ and } \mathbf{R}p_\ast \circ \mathbf{R}j_\ast \cong \mathbf{R}h_\ast \cong \mathbf{R}i_\ast \circ \mathbf{R}(p^\prime)_\ast.
	\end{equation}
	By \Cref{subsubsec:conventions-derived-categories} and \Cref{lem:preliminaries-mates}\eqref{lem:preliminaries-mates-counit}, these isomorphisms are compatible with the adjunctions.
	That is, for $E \in D(S)$ and $B \in D(V)$, the isomorphisms
	\begin{displaymath}
		\begin{aligned}
			\operatorname{Hom}(\mathbf{L}j^\ast\mathbf{L}p^\ast E, B) &\cong \operatorname{Hom}(\mathbf{L}(p^\prime)^\ast\mathbf{L}i^\ast E, B) \textrm{ and}
			\\ \operatorname{Hom}(E, \mathbf{R}p_\ast\mathbf{R}j_\ast B) &\cong \operatorname{Hom}(E, \mathbf{R}i_\ast\mathbf{R}(p^\prime)_\ast B)
		\end{aligned}
	\end{displaymath}
	given by \eqref{eq:ascent-composition} correspond to each other under the composite adjunctions.

	First, we have $\mathfrak{n}J = 0$.
	Indeed, let $s \in J$ and $r \in \mathfrak{n}$.
	Denote by $\bar{s}$ and $\bar{r}$ the images of $s$ and $r$ in $\Gamma(Z,\mathcal{O}_Z)$.
	As $J\mathcal{O}_V = 0$ and $\Gamma(Z,-)$ is left exact, we have $\bar{s} \in \Gamma(Z,\mathcal{I})$.
	Hence, $\bar{r}\bar{s}$ is a global section of $\mathfrak{n}\mathcal{O}_Z \cdot \mathcal{I} = 0$.
	By \Cref{lem:ascent-global}, the ring map $S \to \Gamma(Z,\mathcal{O}_Z)$ is injective.
	Thus, $rs = 0$.

	To construct the data of \Cref{lem:ascent-criterion}, pick $N \in D^b_{\operatorname{coh}}(S)$ and an integer $m$.
	By \cite[\href{https://stacks.math.columbia.edu/tag/066E}{Tags 066E} and \href{https://stacks.math.columbia.edu/tag/064Q}{064Q}]{StacksProject}, $N$ is represented by a bounded above complex $P$ of finitely generated free $S$-modules.
	Choose $n \geq m$ with $H^i(N) = 0$ for $i < -n$.
	Denote by $C$ the cokernel of $P^{-n-1} \to P^{-n}$.
	Then $\tau_{\geq -n}P$ is the complex $C \to P^{-n+1} \to P^{-n+2} \to \cdots$.
	Moreover, $P \to \tau_{\geq -n}P$ is a quasi-isomorphism.
	Choose a finitely generated free $S$-module $F$ and a map $F \to C$ inducing an isomorphism $F/\mathfrak{n}F \to C/\mathfrak{n}C$.
	By Nakayama's lemma, this map is surjective.
	Since $F/\mathfrak{n}F \to C/\mathfrak{n}C$ is injective, the kernel $M$ of $F \to C$ is contained in $\mathfrak{n}F$.
	Denote by $A$ the complex $F \to P^{-n+1} \to P^{-n+2} \to \cdots$ with $F$ in degree $-n$ and first differential $F \to C \to P^{-n+1}$.
	It is a bounded complex of finitely generated free $S$-modules.
	There exists a short exact sequence of complexes
	\begin{displaymath}
		0 \to M[n] \xrightarrow{c} A \xrightarrow{a} \tau_{\geq -n}P \to 0.
	\end{displaymath}
	By \cite[\href{https://stacks.math.columbia.edu/tag/0152}{Tag 0152}]{StacksProject} and the isomorphism $\tau_{\geq -n}P \cong N$, it gives a distinguished triangle
	\begin{displaymath}
		M[n] \xrightarrow{c} A \xrightarrow{a} N \to M[n+1]
	\end{displaymath}
	in $D(S)$.
	As $JM \subseteq J\mathfrak{n}F = 0$, the module $M$ is a finitely generated $S/J$-module.

	By \Cref{lem:basic}\eqref{lem:basic-pullback}, $(p^\prime)^\ast M$ is coherent.
	Denote by $\theta\colon M \to \mathbf{R}(p^\prime)_\ast(p^\prime)^\ast M$ the adjoint of $\tau^\prime_M$.
	It is a morphism of $D^b_{\operatorname{coh}}(S/J)$.
	As $\Phi_{p^\prime}$ is essentially surjective, there exist $G_0 \in D^b_{\operatorname{coh}}(V)$ and an isomorphism $\sigma\colon M \to \mathbf{R}(p^\prime)_\ast G_0$.
	Moreover, as $\Phi_{p^\prime}$ is full, $\theta \circ \sigma^{-1}$ is the image under $\Phi_{p^\prime}$ of a fraction $\gamma \circ \alpha_0^{-1}$ (see \Cref{subsubsec:conventions-triangulated-categories}).
	Here $\alpha_0\colon G \to G_0$ and $\gamma\colon G \to (p^\prime)^\ast M$ are morphisms of $D^b_{\operatorname{coh}}(V)$, and $\mathbf{R}(p^\prime)_\ast(\alpha_0)$ is an isomorphism.
	Set $\lambda := \mathbf{R}(p^\prime)_\ast(\alpha_0)^{-1} \circ \sigma$.
	It is an isomorphism $M \to \mathbf{R}(p^\prime)_\ast G$ satisfying $\mathbf{R}(p^\prime)_\ast(\gamma) \circ \lambda = \theta$.
	Denote by $\lambda^\flat\colon \mathbf{L}(p^\prime)^\ast M \to G$ the adjoint of $\lambda$.
	Passing to adjoints gives
	\begin{equation}
		\label{eq:ascent-lift}
		\gamma \circ \lambda^\flat = \tau^\prime_M.
	\end{equation}

	Denote by $\lambda_Z\colon M \to \mathbf{R}p_\ast\mathbf{R}j_\ast G$ the isomorphism of $D(S)$ given by $\mathbf{R}i_\ast M \cong M$ (see \Cref{not:ascent} and \Cref{lem:sites-affine}\eqref{lem:sites-affine-morphism}), $\mathbf{R}i_\ast(\lambda)$, and \eqref{eq:ascent-composition}.
	Let $t\colon \mathbf{L}p^\ast M \to \mathbf{R}j_\ast G$ be its adjoint.
	The morphism $\mathbf{R}j_\ast(\gamma) \circ t$ goes from an object of $D^{\leq 0}(Z)$ to $\mathbf{R}j_\ast(p^\prime)^\ast M$.
	By \Cref{not:ascent}, the latter is isomorphic to $j_\ast(p^\prime)^\ast M$, a module placed in degree $0$.
	Hence, by \cite[\href{https://stacks.math.columbia.edu/tag/06XS}{Tag 06XS}]{StacksProject}, this morphism factors as
	\begin{equation}
		\label{eq:ascent-surjection}
		\mathbf{R}j_\ast(\gamma) \circ t = \pi \circ \tau_M,
	\end{equation}
	where
	\begin{displaymath}
		\pi := \mathcal{H}^0(\mathbf{R}j_\ast(\gamma) \circ t)\colon p^\ast M \to j_\ast(p^\prime)^\ast M.
	\end{displaymath}
	Denote by $t^\flat\colon \mathbf{L}j^\ast\mathbf{L}p^\ast M \to G$ the adjoint of $t$ under the adjunction between $\mathbf{L}j^\ast$ and $\mathbf{R}j_\ast$.
	Consider the counit $\epsilon_M\colon \mathbf{L}i^\ast\mathbf{R}i_\ast M \to M$ of the adjunction between $\mathbf{L}i^\ast$ and $\mathbf{R}i_\ast$.
	By \eqref{eq:ascent-composition}, $t^\flat$ is also the adjoint of $\mathbf{R}i_\ast(\lambda)$ under the composite adjunction.
	That is, $t^\flat = \lambda^\flat \circ \mathbf{L}(p^\prime)^\ast(\epsilon_M)$.
	It follows from \eqref{eq:ascent-lift} that $\gamma \circ t^\flat = \tau^\prime_M \circ \mathbf{L}(p^\prime)^\ast(\epsilon_M)$.
	By \eqref{eq:ascent-adjoint} and \Cref{not:ascent}, $\mathcal{H}^0(\epsilon_M)$ is the counit $i^\ast i_\ast M \to M$ of the adjunction on modules.
	This counit is an isomorphism \cite[\href{https://stacks.math.columbia.edu/tag/04CJ}{Tag 04CJ}]{StacksProject}.
	Hence, by \eqref{eq:ascent-top} applied to $p^\prime$, the morphism $\mathcal{H}^0(\gamma \circ t^\flat)$ is an isomorphism.
	On the other hand, $\gamma \circ t^\flat$ is the adjoint of $\mathbf{R}j_\ast(\gamma) \circ t = \pi \circ \tau_M$.
	Denote by $\pi^\flat\colon j^\ast p^\ast M \to (p^\prime)^\ast M$ the adjoint of $\pi$ on modules.
	By \eqref{eq:ascent-adjoint}, $\gamma \circ t^\flat$ is the composite
	\begin{displaymath}
		\mathbf{L}j^\ast\mathbf{L}p^\ast M \xrightarrow{\mathbf{L}j^\ast(\tau_M)} \mathbf{L}j^\ast p^\ast M \to j^\ast p^\ast M \xrightarrow{\pi^\flat} (p^\prime)^\ast M,
	\end{displaymath}
	where the middle arrow is the truncation.
	Applying \eqref{eq:ascent-top} to $j$, we see that the first two arrows induce isomorphisms on $\mathcal{H}^0$.
	Hence, $\pi^\flat$ is an isomorphism.
	Moreover, $\pi$ is the unit $p^\ast M \to j_\ast j^\ast p^\ast M$ of the adjunction on modules, followed by the isomorphism $j_\ast(\pi^\flat)$.
	By \cite[\href{https://stacks.math.columbia.edu/tag/04CJ}{Tag 04CJ}]{StacksProject}, the unit is surjective with kernel $\mathcal{I} \cdot p^\ast M$.
	Hence, $\pi$ is surjective with kernel $\mathcal{I} \cdot p^\ast M$.

	Denote by $c^0\colon M \to F$ the inclusion.
	As $M \subseteq \mathfrak{n}F$, the image of $p^\ast c^0\colon p^\ast M \to p^\ast F$ lies in $\mathfrak{n} \cdot p^\ast F$.
	Since $p^\ast F$ is free and $\mathcal{I} \cdot \mathfrak{n}\mathcal{O}_Z = 0$, the module $\mathfrak{n} \cdot p^\ast F$ is annihilated by $\mathcal{I}$.
	Hence, $p^\ast c^0$ vanishes on the kernel $\mathcal{I} \cdot p^\ast M$ of $\pi$.
	Thus, $p^\ast c^0 = \mu \circ \pi$ for a unique morphism $\mu\colon j_\ast(p^\prime)^\ast M \to p^\ast F$.
	The composite of $c^0$ with the differential $F \to P^{-n+1}$ of $A$ is zero.
	As $\pi$ is surjective, it follows that the composite of $\mu$ with the differential of $p^\ast A$ is zero.
	That is, $\mu$ is a chain map $j_\ast(p^\prime)^\ast M[n] \to p^\ast A$.
	By \Cref{remind:ascent-truncation}, $p^\ast A$ represents $\mathbf{L}p^\ast A$.
	Moreover, we have
	\begin{equation}
		\label{eq:ascent-mu}
		\mu \circ \pi[n] \circ \tau_M[n] = \mathbf{L}p^\ast(c).
	\end{equation}
	Indeed, choose a resolution $L \to M$ by free $S$-modules.
	Then $\mathbf{L}p^\ast(c)$ is represented by $p^\ast$ of the composite $L[n] \to M[n] \to A$.
	The morphism $p^\ast(L \to M)$ represents $\tau_M$.

	Set $G_Z := \mathbf{R}j_\ast G[n]$, $t_Z := t[n]\colon \mathbf{L}p^\ast M[n] \to G_Z$, and $c_Z := \mu \circ \mathbf{R}j_\ast(\gamma)[n]\colon G_Z \to \mathbf{L}p^\ast A$.
	Then $G_Z \in D^b_{\operatorname{coh}}(Z)$.
	By \eqref{eq:ascent-surjection} and \eqref{eq:ascent-mu}, the condition in \Cref{lem:ascent-criterion}\eqref{lem:ascent-criterion-factor} holds.
	For the condition in \Cref{lem:ascent-criterion}\eqref{lem:ascent-criterion-iso}, denote by $\eta$ the unit of the adjunction between $\mathbf{L}p^\ast$ and $\mathbf{R}p_\ast$.
	Then $\mathbf{R}p_\ast(t) \circ \eta_M = \lambda_Z$.
	The morphisms $\lambda_Z$ and $\eta_M$ are isomorphisms (see \Cref{lem:basic}\eqref{lem:basic-unit}).
	Hence, so is $\mathbf{R}p_\ast(t_Z) = \mathbf{R}p_\ast(t)[n]$.
	For the condition in \Cref{lem:ascent-criterion}\eqref{lem:ascent-criterion-zero}, denote by $\tau\colon \mathbf{L}p^\ast N \to \tau_{\geq -n}\mathbf{L}p^\ast N$ the truncation.
	Set $\varphi := \tau \circ \mathbf{L}p^\ast(a) \circ \mu$.
	By \eqref{eq:ascent-mu}, we have
	\begin{displaymath}
		\varphi \circ \pi[n] \circ \tau_M[n] = \tau \circ \mathbf{L}p^\ast(a \circ c) = 0.
	\end{displaymath}
	As $\mathcal{H}^{-n}(\tau_M[n])$ is the identity and $\pi$ is surjective, it follows that $\mathcal{H}^{-n}(\varphi) = 0$.
	Since $\varphi$ goes from a module placed in degree $-n$ to an object of $D^{\geq -n}(Z)$, we get $\varphi = 0$ \cite[\href{https://stacks.math.columbia.edu/tag/06XS}{Tag 06XS}]{StacksProject}.
	Consequently, we have
	\begin{displaymath}
		\tau \circ \mathbf{L}p^\ast(a) \circ c_Z = \varphi \circ \mathbf{R}j_\ast(\gamma)[n] = 0.
	\end{displaymath}
	By \Cref{lem:ascent-criterion}, $\Phi_p$ is an equivalence.
\end{proof}

\begin{remark}
	\label{rem:ascent-strategy}
	The proof of \Cref{thm:ascent} follows the strategy of \cite[\S 8, in particular Lemma 8.19]{Efimov:2020}, which builds on \cite{Kuznetsov/Lunts:2015}.
\end{remark}

\begin{lemma}
	\label{lem:unit-forced}
	Let $(A,\mathfrak{a},\kappa)$ be a Noetherian local ring and $q\colon W \to \operatorname{Spec}(A)$ be a proper morphism of algebraic spaces with $W$ nonempty.
	Denote also by $\mathfrak{a}$ the closed point of $\operatorname{Spec}(A)$.
	If $\Phi_q$ or $\Phi^{\{\mathfrak{a}\}}_q$ is fully faithful, then $q$ satisfies $\mathcal{O}_{\operatorname{Spec}(A)} \cong \mathbf{R}q_\ast\mathcal{O}_W$.
\end{lemma}

\begin{proof}
	Denote by $\eta$ the unit of the adjunction between $\mathbf{L}q^\ast$ and $\mathbf{R}q_\ast$.
	If $\Phi_q$ is fully faithful, set $\mathcal{C} := D^b_{\operatorname{coh}}(W)$, $\Phi := \Phi_q$, $\mathfrak{b} := 0$, and $K := A$.
	Otherwise, set $\mathcal{C} := D^b_{\operatorname{coh},|q|^{-1}(\{\mathfrak{a}\})}(W)$, $\Phi := \Phi^{\{\mathfrak{a}\}}_q$, and $\mathfrak{b} := \mathfrak{a}$.
	In this case, let $K$ be the Koszul complex of a system of generators of $\mathfrak{a}$ \cite[\href{https://stacks.math.columbia.edu/tag/0621}{Tag 0621}]{StacksProject}.
	Then, in both cases, $K$ is a bounded complex of finitely generated free $A$-modules in degrees $\leq 0$ with $H^0(K) = A/\mathfrak{b}$.
	Moreover, $\mathbf{L}q^\ast K$ is represented by the bounded complex $q^\ast K$ of finite free $\mathcal{O}_W$-modules.
	It lies in $\mathcal{C}$.
	In the second case, the cohomology modules of $K$ are annihilated by $\mathfrak{a}$ \cite[\href{https://stacks.math.columbia.edu/tag/0663}{Tag 0663}]{StacksProject}.
	Hence, by \Cref{lem:sites-affine}\eqref{lem:sites-affine-support} and \Cref{lem:basic}\eqref{lem:basic-pullback}, $K$ is supported in $\{\mathfrak{a}\}$, and $\mathbf{L}q^\ast K$ in $|q|^{-1}(\{\mathfrak{a}\})$.
	Choose a distinguished triangle
	\begin{displaymath}
		K \xrightarrow{\eta_K} \mathbf{R}q_\ast\mathbf{L}q^\ast K \to C \to K[1]
	\end{displaymath}
	in $D(A)$.
	By \Cref{lem:basic}\eqref{lem:basic-coh}, $C \in D^b_{\operatorname{coh}}(A)$.

	We claim that $\operatorname{Hom}(C, \mathbf{R}q_\ast B) = 0$ for every $B \in \mathcal{C}$.
	By adjunction, every morphism $K \to \mathbf{R}q_\ast B$ factors through $\eta_K$.
	As $\Phi$ is full, this factorization is unique.
	Indeed, let $\varphi\colon \mathbf{R}q_\ast\mathbf{L}q^\ast K \to \mathbf{R}q_\ast B$ be a morphism with $\varphi \circ \eta_K = 0$.
	Since $\Phi$ is full, $\varphi$ is the image under $\Phi$ of a fraction $g \circ s^{-1}$ (see \Cref{subsubsec:conventions-triangulated-categories}).
	Here $s\colon E \to \mathbf{L}q^\ast K$ and $g\colon E \to B$ are morphisms of $\mathcal{C}$, and the cone $D$ of $s$ satisfies $\mathbf{R}q_\ast D = 0$.
	That is, $\varphi = \mathbf{R}q_\ast(g) \circ \mathbf{R}q_\ast(s)^{-1}$.
	Then
	\begin{displaymath}
		\operatorname{Hom}(\mathbf{L}q^\ast K, D) \cong \operatorname{Hom}(K, \mathbf{R}q_\ast D) = 0.
	\end{displaymath}
	Hence, there exists $s^\prime\colon \mathbf{L}q^\ast K \to E$ with $s \circ s^\prime = \operatorname{id}$.
	It follows that $\varphi = \mathbf{R}q_\ast(g \circ s^\prime)$.
	Consequently, $\varphi \circ \eta_K$ is the adjoint of $g \circ s^\prime$.
	Thus, $g \circ s^\prime = 0$.
	Hence, $\varphi = 0$.
	Consequently, the map $\operatorname{Hom}(\eta_K, \mathbf{R}q_\ast B)$ is bijective for every $B \in \mathcal{C}$.
	The long exact sequence of $\operatorname{Hom}(-, \mathbf{R}q_\ast B)$ for the triangle above now gives $\operatorname{Hom}(C, \mathbf{R}q_\ast B) = 0$.

	As $|q|(|W|)$ is closed and nonempty, it contains the closed point.
	Hence, the closed fiber $W \times_{\operatorname{Spec}(A)} \operatorname{Spec}(\kappa)$ is nonempty and proper over $\kappa$.
	By \Cref{lem:triangulated-index-point}\eqref{lem:triangulated-index-point-nonempty}, it has a closed point $z$ such that $\kappa(z)$ is finite over $\kappa$.
	Moreover, the morphism $\operatorname{Spec}(\kappa(z)) \to W \times_{\operatorname{Spec}(A)} \operatorname{Spec}(\kappa)$ is a closed immersion.
	Denote by $e\colon \operatorname{Spec}(\kappa(z)) \to W$ the composite closed immersion.
	The coherent $\mathcal{O}_W$-module $e_\ast\kappa(z)$ is supported in $|q|^{-1}(\{\mathfrak{a}\})$.
	Hence, it lies in $\mathcal{C}$.
	It follows from \Cref{not:ascent} and \Cref{subsubsec:conventions-derived-categories} that
	\begin{displaymath}
		\mathbf{R}q_\ast e_\ast\kappa(z) \cong \mathbf{R}q_\ast\mathbf{R}e_\ast\kappa(z) \cong \mathbf{R}(q \circ e)_\ast\kappa(z).
	\end{displaymath}
	By \Cref{lem:sites-affine}\eqref{lem:sites-affine-morphism}, this is the $A$-module $\kappa(z)$.
	It is a nonzero finite direct sum of copies of $\kappa$.
	Applying the claim to the shifts of $e_\ast\kappa(z)$, we get $\operatorname{Hom}(C, \kappa[i]) = 0$ for all $i$.
	Suppose that $C \neq 0$.
	Let $l$ be the largest integer with $H^l(C) \neq 0$.
	Then, by \cite[\href{https://stacks.math.columbia.edu/tag/06XS}{Tag 06XS}]{StacksProject}, we have
	\begin{displaymath}
		\operatorname{Hom}(C, \kappa[-l]) \cong \operatorname{Hom}_A(H^l(C), \kappa).
	\end{displaymath}
	By Nakayama's lemma, this is nonzero.
	Thus, we obtain a contradiction.
	Hence, $C \cong 0$.

	Denote by $C_0$ a cone of $\eta_A\colon A \to \mathbf{R}q_\ast\mathcal{O}_W$.
	By \Cref{lem:basic}\eqref{lem:basic-coh}, $C_0 \in D^b_{\operatorname{coh}}(A)$.
	Moreover, by applying \Cref{lem:completion-unit-tensor} to $q$ and $K$ and using \Cref{lem:sites-affine}\eqref{lem:sites-affine-equivalence}, we see that $C_0 \otimes^{\mathbf{L}}_A K$ is a cone of $\eta_K$.
	Hence, $C_0 \otimes^{\mathbf{L}}_A K \cong C \cong 0$.
	Suppose that $C_0 \neq 0$.
	Let $l$ be the largest integer with $H^l(C_0) \neq 0$.
	As $K$ is a complex of free modules in degrees $\leq 0$, the right exactness of the tensor product gives
	\begin{displaymath}
		H^l(C_0 \otimes^{\mathbf{L}}_A K) \cong H^l(C_0)/\mathfrak{b}H^l(C_0).
	\end{displaymath}
	By Nakayama's lemma, this is nonzero.
	Thus, we obtain a contradiction.
	Hence, $C_0 \cong 0$.
	Therefore, $\eta_A$ is an isomorphism.
\end{proof}

%%%%%%%%%%%%%%%%%%%%%%%%%%%%%%%%%%%%%
\section{Chains of ideals}
\label{sec:chains-of-ideals}
%%%%%%%%%%%%%%%%%%%%%%%%%%%%%%%%%%%%%

\begin{lemma}
	\label{lem:towers-representatives}
	Let $V$ be a Noetherian algebraic space, $\mathcal{I} \subseteq \mathcal{O}_V$ an ideal, and $W \subseteq |V|$ the support of $\mathcal{O}_V/\mathcal{I}$.
	Denote by $\operatorname{Coh}_W(V)$ the category of coherent $\mathcal{O}_V$-modules with support in $W$.
	For $c \geq 1$, consider the closed immersion $i_c\colon V_c \to V$ defined by $\mathcal{I}^c$.
	Given $c \leq c^\prime$, define $i_{cc^\prime}\colon V_c \to V_{c^\prime}$ to be the closed immersion with $i_{c^\prime} \circ i_{cc^\prime} = i_c$.
	Then the following hold:
	\begin{enumerate}[label=(\arabic*), ref=\arabic*]
		\item\label{lem:towers-representatives-equivalence}
		The canonical functor $D^b(\operatorname{Coh}_W(V)) \to D^b_{\operatorname{coh},W}(V)$ is an equivalence.
		\item\label{lem:towers-representatives-morphisms}
		Let $\varphi$ be a morphism of $D^b_{\operatorname{coh},W}(V)$.
		Then $\varphi$ is isomorphic to $\mathbf{R}(i_c)_\ast(\varphi_c)$ for some $c \geq 1$ and morphism $\varphi_c$ of $D^b_{\operatorname{coh}}(V_c)$.
		\item\label{lem:towers-representatives-zero}
		Let $c \geq 1$ be an integer and $\varphi_c$ a morphism of $D^b_{\operatorname{coh}}(V_c)$ with $\mathbf{R}(i_c)_\ast(\varphi_c) = 0$.
		Then there exists $c^\prime \geq c$ with $\mathbf{R}(i_{cc^\prime})_\ast(\varphi_c) = 0$.
	\end{enumerate}
\end{lemma}

\begin{proof}
	\hfill
	\begin{enumerate}[label=(\arabic*), ref=\arabic*]
		\item Denote by $\operatorname{Coh}(V)$ and $\operatorname{QCoh}(V)$ the categories of coherent and of quasi-coherent $\mathcal{O}_V$-modules.
		The functor in question is the composite
		\begin{displaymath}
			D^b(\operatorname{Coh}_W(V)) \to D^b_{\operatorname{Coh}_W(V)}(\operatorname{Coh}(V)) \to D^b_{\operatorname{Coh}_W(V)}(\operatorname{QCoh}(V)) \to D^b_{\operatorname{coh},W}(V).
		\end{displaymath}
		Here a subscript denotes the full subcategory of complexes with cohomology in the given Serre subcategory \cite[\href{https://stacks.math.columbia.edu/tag/06UP}{Tag 06UP}]{StacksProject}.
		The third functor is an equivalence because it is a restriction of the equivalence $D(\operatorname{QCoh}(V)) \to D_{\operatorname{qc}}(V)$ of \cite[\href{https://stacks.math.columbia.edu/tag/09TN}{Tag 09TN}]{StacksProject}.

		Next, the second functor is a restriction of $D^-(\operatorname{Coh}(V)) \to D^-_{\operatorname{Coh}(V)}(\operatorname{QCoh}(V))$.
		We check the hypotheses of \cite[\href{https://stacks.math.columbia.edu/tag/0FCL}{Tag 0FCL}]{StacksProject} for the latter.
		By \cite[\href{https://stacks.math.columbia.edu/tag/07UC}{Tags 07UC} and \href{https://stacks.math.columbia.edu/tag/07UD}{07UD}]{StacksProject}, $\operatorname{Coh}(V)$ is a Serre subcategory of $\operatorname{QCoh}(V)$.
		Let $\mathcal{F} \to \mathcal{G}$ be a surjection from a quasi-coherent module onto a coherent module.
		By \cite[\href{https://stacks.math.columbia.edu/tag/07UV}{Tag 07UV}]{StacksProject}, $\mathcal{F}$ is the filtered union of its coherent submodules.
		Hence, $\mathcal{G}$ is the filtered union of the images of these submodules.
		As $\mathcal{G}$ is of finite type and $V$ is quasi-compact, one of these images is $\mathcal{G}$.
		Hence, by loc.\ cit., the second functor is an equivalence.

		The first functor is a restriction of $D^+(\operatorname{Coh}_W(V)) \to D^+_{\operatorname{Coh}_W(V)}(\operatorname{Coh}(V))$.
		Moreover, the subcategory $\operatorname{Coh}_W(V) \subseteq \operatorname{Coh}(V)$ is a Serre subcategory.
		Let $\mathcal{G} \subseteq \mathcal{F}$ be coherent modules with $\mathcal{G} \in \operatorname{Coh}_W(V)$.
		By \cite[\href{https://stacks.math.columbia.edu/tag/07UK}{Tags 07UK} and \href{https://stacks.math.columbia.edu/tag/07UL}{07UL}]{StacksProject}, there exist $h, e \geq 0$ with $\mathcal{I}^h\mathcal{G} = 0$ and $\mathcal{I}^n\mathcal{F} \cap \mathcal{G} \subseteq \mathcal{I}^{n-e}\mathcal{G}$ for all $n \geq e$.
		Hence, $\mathcal{G}$ maps injectively to $\mathcal{F}/\mathcal{I}^{h+e}\mathcal{F}$.
		The latter lies in $\operatorname{Coh}_W(V)$.
		We apply \cite[\href{https://stacks.math.columbia.edu/tag/0FCL}{Tag 0FCL}]{StacksProject} to the opposite categories of $\operatorname{Coh}_W(V) \subseteq \operatorname{Coh}(V)$.
		The bounded above derived categories of these opposite categories are the opposites of the bounded below derived categories of $\operatorname{Coh}_W(V)$ and $\operatorname{Coh}(V)$.
		Hence, the first functor is an equivalence.

		\item By \eqref{lem:towers-representatives-equivalence} and \cite[\href{https://stacks.math.columbia.edu/tag/05RW}{Tag 05RW}]{StacksProject}, $D^b_{\operatorname{coh},W}(V)$ is equivalent to the localization of the homotopy category of bounded complexes in $\operatorname{Coh}_W(V)$ at the quasi-isomorphisms.
		A bounded complex in $\operatorname{Coh}_W(V)$ is annihilated by $\mathcal{I}^c$ for some $c \geq 1$ \cite[\href{https://stacks.math.columbia.edu/tag/07UK}{Tag 07UK}]{StacksProject}.
		By \cite[\href{https://stacks.math.columbia.edu/tag/04CJ}{Tag 04CJ}]{StacksProject}, $(i_c)_\ast$ is exact and fully faithful on quasi-coherent modules.
		Its essential image consists of the modules annihilated by $\mathcal{I}^c$.
		Moreover, a quasi-coherent $\mathcal{O}_{V_c}$-module $\mathcal{G}$ is coherent if, and only if, $(i_c)_\ast\mathcal{G}$ is.
		Indeed, $(i_c)_\ast$ preserves coherence (see \Cref{not:ascent}), and $\mathcal{G} \cong (i_c)^\ast(i_c)_\ast\mathcal{G}$ \cite[\href{https://stacks.math.columbia.edu/tag/04CJ}{Tags 04CJ} and \href{https://stacks.math.columbia.edu/tag/07UB}{07UB}]{StacksProject}.
		Hence, $(i_c)_\ast$ is an equivalence from the category of bounded complexes in $\operatorname{Coh}(V_c)$ to the category of bounded complexes in $\operatorname{Coh}_W(V)$ annihilated by $\mathcal{I}^c$.
		It preserves and detects quasi-isomorphisms and null-homotopic chain maps.

		Let $\varphi$ be a morphism of $D^b_{\operatorname{coh},W}(V)$.
		Then $\varphi$ is isomorphic to $g \circ s^{-1}$ for a quasi-isomorphism $s\colon C \to B$ and a chain map $g\colon C \to D$ of bounded complexes in $\operatorname{Coh}_W(V)$.
		Choose $c \geq 1$ such that $\mathcal{I}^c$ annihilates $B$, $C$, and $D$.
		Then $s = (i_c)_\ast(s_c)$ and $g = (i_c)_\ast(g_c)$ for a quasi-isomorphism $s_c$ and a chain map $g_c$ of bounded complexes in $\operatorname{Coh}(V_c)$.
		As $\mathbf{R}(i_c)_\ast$ is computed termwise (see \Cref{not:ascent}), $\varphi$ is isomorphic to $\mathbf{R}(i_c)_\ast(g_c \circ s_c^{-1})$.

		\item By \eqref{lem:towers-representatives-equivalence} for $V_c$ and the zero ideal, we may assume that $\varphi_c = g \circ s^{-1}$.
		Here $s\colon C \to B$ is a quasi-isomorphism and $g\colon C \to D$ a chain map of bounded complexes in $\operatorname{Coh}(V_c)$.
		Then $\mathbf{R}(i_c)_\ast(g) = 0$ in $D^b_{\operatorname{coh},W}(V)$.
		This morphism is represented by the chain map $(i_c)_\ast(g)$ (see \Cref{not:ascent}).
		By \eqref{lem:towers-representatives-equivalence} and \cite[\href{https://stacks.math.columbia.edu/tag/05RW}{Tags 05RW}, \href{https://stacks.math.columbia.edu/tag/05RG}{05RG}, and \href{https://stacks.math.columbia.edu/tag/04VJ}{04VJ}]{StacksProject}, there exists a quasi-isomorphism $t\colon C^\prime \to (i_c)_\ast C$ of bounded complexes in $\operatorname{Coh}_W(V)$ such that $(i_c)_\ast(g) \circ t$ is null-homotopic.
		Choose $c^\prime \geq c$ such that $\mathcal{I}^{c^\prime}$ annihilates $C^\prime$.
		As $(i_c)_\ast = (i_{c^\prime})_\ast \circ (i_{cc^\prime})_\ast$, we have $t = (i_{c^\prime})_\ast(t^\prime)$ for a quasi-isomorphism $t^\prime$ with target $(i_{cc^\prime})_\ast C$.
		Moreover, $(i_{cc^\prime})_\ast(g) \circ t^\prime$ is null-homotopic.
		Hence, $\mathbf{R}(i_{cc^\prime})_\ast(g) = 0$ in $D(V_{c^\prime})$ (see \Cref{not:ascent}).
		It follows that $\mathbf{R}(i_{cc^\prime})_\ast(\varphi_c) = 0$.
	\end{enumerate}
\end{proof}

\begin{proposition}
	\label{prop:cofinal}
	Let $(R,\mathfrak{m},k)$ be a Noetherian local ring with closed point $x$.
	Suppose $f\colon Y \to \operatorname{Spec}(R)$ is a proper morphism of algebraic spaces satisfying $\mathcal{O}_{\operatorname{Spec}(R)} \cong \mathbf{R}f_\ast\mathcal{O}_Y$.
	Define $\Lambda$ to be a set of pairs $(Z,J)$, where $Z \subseteq Y$ is a closed subspace and $J \subsetneq R$ is an ideal with $J\mathcal{O}_Z = 0$ (see \Cref{subsubsec:conventions-ideals-of-base}).
	For $(Z,J) \in \Lambda$, denote by $\mathcal{I}_Z \subseteq \mathcal{O}_Y$ the ideal of $Z$ and by $i_Z\colon Z \to Y$ the closed immersion.
	Given such a pair, let $p_{Z,J}\colon Z \to \operatorname{Spec}(R/J)$ be the morphism induced by $f \circ i_Z$ (see \Cref{lem:ascent-factor}).
	Denote also by $x$ the closed point of $\operatorname{Spec}(R/J)$.
	Assume the following:
	\begin{enumerate}[label=(\roman*), ref=\roman*]
		\item\label{prop:cofinal-i}
		for every $b \geq 1$, there exists $(Z,J) \in \Lambda$ with $\mathcal{I}_Z \subseteq \mathfrak{m}^b\mathcal{O}_Y$ and $J \subseteq \mathfrak{m}^b$;
		\item\label{prop:cofinal-ii}
		for every $(Z,J) \in \Lambda$, $\Phi^{\{x\}}_{p_{Z,J}}$ is faithful.
	\end{enumerate}
	Then $\Phi^{\{x\}}_f$ is fully faithful.
\end{proposition}

\begin{proof}
	Set $W := |f|^{-1}(\{x\})$.
	For $c \geq 1$, consider $Y_c := Y \times_{\operatorname{Spec}(R)} \operatorname{Spec}(R/\mathfrak{m}^c)$.
	Denote its projections by $i_c\colon Y_c \to Y$ and $p_c\colon Y_c \to \operatorname{Spec}(R/\mathfrak{m}^c)$.
	Let $j_c\colon \operatorname{Spec}(R/\mathfrak{m}^c) \to \operatorname{Spec}(R)$ be the closed immersion.
	By \Cref{lem:ascent-factor}\eqref{lem:ascent-factor-fibre}, $i_c$ is the closed immersion defined by the ideal $\mathfrak{m}^c\mathcal{O}_Y = (\mathfrak{m}\mathcal{O}_Y)^c$ and $|Y_c| = W$.
	For $c \leq c^\prime$, denote by $i_{cc^\prime}\colon Y_c \to Y_{c^\prime}$ and $j_{cc^\prime}\colon \operatorname{Spec}(R/\mathfrak{m}^c) \to \operatorname{Spec}(R/\mathfrak{m}^{c^\prime})$ the closed immersions.
	Then $f \circ i_c = j_c \circ p_c$.
	Moreover, $p_{c^\prime} \circ i_{cc^\prime} = j_{cc^\prime} \circ p_c$ because both become $f \circ i_c$ after composition with the monomorphism $j_{c^\prime}$.
	By \cite[\href{https://stacks.math.columbia.edu/tag/0D6E}{Tag 0D6E}]{StacksProject}, there exist isomorphisms of functors
	\begin{equation}
		\label{eq:towers-compatible}
		\mathbf{R}f_\ast \circ \mathbf{R}(i_c)_\ast \cong \mathbf{R}(j_c)_\ast \circ \mathbf{R}(p_c)_\ast
		\textrm{ and } \mathbf{R}(p_{c^\prime})_\ast \circ \mathbf{R}(i_{cc^\prime})_\ast \cong \mathbf{R}(j_{cc^\prime})_\ast \circ \mathbf{R}(p_c)_\ast.
	\end{equation}
	We apply \Cref{lem:towers-representatives} to $Y$ and $\mathfrak{m}\mathcal{O}_Y$ with the morphisms $i_c$ and $i_{cc^\prime}$, and to $\operatorname{Spec}(R)$ and the ideal of its closed point with the morphisms $j_c$ and $j_{cc^\prime}$.

	Let $\varphi$ be a morphism of $D^b_{\operatorname{coh},W}(Y)$ with $\mathbf{R}f_\ast(\varphi) = 0$.
	By \Cref{lem:phantom-criterion}, it suffices to show that $\varphi$ factors through an object of $\ker(\mathbf{R}f_\ast) \cap D^b_{\operatorname{coh},W}(Y)$.
	Applying \Cref{lem:towers-representatives}\eqref{lem:towers-representatives-morphisms}, we may assume that $\varphi = \mathbf{R}(i_c)_\ast(\varphi_c)$ for some $c \geq 1$ and morphism $\varphi_c$ of $D^b_{\operatorname{coh}}(Y_c)$.
	Since $p_c$ is a base change of $f$, it is proper.
	Hence, by \Cref{lem:basic}\eqref{lem:basic-coh}, $\mathbf{R}(p_c)_\ast(\varphi_c)$ is a morphism of $D^b_{\operatorname{coh}}(\operatorname{Spec}(R/\mathfrak{m}^c))$.
	Moreover, by \eqref{eq:towers-compatible}, $\mathbf{R}(j_c)_\ast\mathbf{R}(p_c)_\ast(\varphi_c) = 0$.
	By \Cref{lem:towers-representatives}\eqref{lem:towers-representatives-zero} and \eqref{eq:towers-compatible}, there exists $c^\prime \geq c$ with
	\begin{displaymath}
		\mathbf{R}(p_{c^\prime})_\ast\mathbf{R}(i_{cc^\prime})_\ast(\varphi_c) \cong \mathbf{R}(j_{cc^\prime})_\ast\mathbf{R}(p_c)_\ast(\varphi_c) = 0.
	\end{displaymath}
	As $\varphi = \mathbf{R}(i_{c^\prime})_\ast(\mathbf{R}(i_{cc^\prime})_\ast(\varphi_c))$, we may replace $c$ by $c^\prime$ and assume that $\mathbf{R}(p_c)_\ast(\varphi_c) = 0$.

	By \eqref{prop:cofinal-i}, there exists $(Z,J) \in \Lambda$ with $\mathcal{I}_Z \subseteq \mathfrak{m}^c\mathcal{O}_Y$ and $J \subseteq \mathfrak{m}^c$.
	Denote by $\iota\colon \operatorname{Spec}(R/J) \to \operatorname{Spec}(R)$ and $e\colon \operatorname{Spec}(R/\mathfrak{m}^c) \to \operatorname{Spec}(R/J)$ the closed immersions.
	Let $h\colon Y_c \to Z$ be the closed immersion with $i_Z \circ h = i_c$ \cite[\href{https://stacks.math.columbia.edu/tag/03MB}{Tag 03MB}]{StacksProject}.
	Then $p_{Z,J} \circ h = e \circ p_c$ because both become $f \circ i_c$ after composition with the monomorphism $\iota$.
	Since $f \circ i_Z$ is proper, \Cref{lem:ascent-factor}\eqref{lem:ascent-factor-exists} shows that $p_{Z,J}$ is proper and that $|p_{Z,J}|^{-1}(\{x\}) = |i_Z|^{-1}(W)$.
	The latter set contains the image of $|h|$.
	Hence, $\mathbf{R}h_\ast(\varphi_c)$ is a morphism of $D^b_{\operatorname{coh},|p_{Z,J}|^{-1}(\{x\})}(Z)$ with
	\begin{displaymath}
		\mathbf{R}(p_{Z,J})_\ast(\mathbf{R}h_\ast(\varphi_c)) \cong \mathbf{R}e_\ast\mathbf{R}(p_c)_\ast(\varphi_c) = 0.
	\end{displaymath}
	By \eqref{prop:cofinal-ii}, its image in the Verdier quotient $D^b_{\operatorname{coh},|p_{Z,J}|^{-1}(\{x\})}(Z)/\ker(\mathbf{R}(p_{Z,J})_\ast)$ is zero.
	Applying \Cref{lem:preliminaries-verdier}\eqref{lem:preliminaries-verdier-morphism}, we see that $\mathbf{R}h_\ast(\varphi_c)$ factors through an object $K$ of $D^b_{\operatorname{coh},|p_{Z,J}|^{-1}(\{x\})}(Z)$ with $\mathbf{R}(p_{Z,J})_\ast K \cong 0$.
	Hence, $\varphi = \mathbf{R}(i_Z)_\ast(\mathbf{R}h_\ast(\varphi_c))$ factors through $\mathbf{R}(i_Z)_\ast K$.
	By \Cref{lem:basic}\eqref{lem:basic-coh}, this object lies in $D^b_{\operatorname{coh},W}(Y)$.
	Since $f \circ i_Z = \iota \circ p_{Z,J}$, we have
	\begin{displaymath}
		\mathbf{R}f_\ast(\mathbf{R}(i_Z)_\ast K) \cong \mathbf{R}\iota_\ast\mathbf{R}(p_{Z,J})_\ast K \cong 0.
	\end{displaymath}
	This completes the proof.
\end{proof}

\begin{definition}
	\label{def:acyclic-chain}
	Let $(R,\mathfrak{m},k)$ be a Noetherian local ring.
	Suppose $f\colon Y \to \operatorname{Spec}(R)$ is a proper morphism of algebraic spaces satisfying $\mathcal{O}_{\operatorname{Spec}(R)} \cong \mathbf{R}f_\ast\mathcal{O}_Y$.
	Consider a chain $\mathcal{O}_Y = \mathcal{I}_0 \supsetneq \mathcal{I}_1 \supseteq \mathcal{I}_2 \supseteq \cdots$ of ideals of $\mathcal{O}_Y$.
	We use the following conditions on such a chain:
	\begin{enumerate}[label=(\alph*), ref=\alph*]
		\item\label{def:acyclic-chain-a}
		the inclusion $\mathfrak{m}\mathcal{I}_{j-1} \subseteq \mathcal{I}_j$ holds for all $j \geq 1$;
		\item\label{def:acyclic-chain-b}
		the groups $H^i(Y,\mathcal{I}_j)$ vanish for all $i > 0$ and $j \geq 1$;
		\item\label{def:acyclic-chain-c}
		for every $b \geq 1$, there exists $j$ with $\mathcal{I}_j \subseteq \mathfrak{m}^b\mathcal{O}_Y$.
	\end{enumerate}
\end{definition}

\begin{theorem}
	\label{thm:tower}
	Let $(R,\mathfrak{m},k)$ be a Noetherian local ring with closed point $x$.
	Suppose $f\colon Y \to \operatorname{Spec}(R)$ is a proper morphism of algebraic spaces satisfying $\mathcal{O}_{\operatorname{Spec}(R)} \cong \mathbf{R}f_\ast\mathcal{O}_Y$.
	Assume that there exists a chain of ideals of $\mathcal{O}_Y$ satisfying \Cref{def:acyclic-chain}\eqref{def:acyclic-chain-a}, \eqref{def:acyclic-chain-b}, and \eqref{def:acyclic-chain-c}.
	Then $\Phi^{\{x\}}_f$ is an equivalence.
\end{theorem}

\begin{proof}
	Let $\mathcal{O}_Y = \mathcal{I}_0 \supsetneq \mathcal{I}_1 \supseteq \mathcal{I}_2 \supseteq \cdots$ be such a chain.
	By \Cref{lem:ascent-global}, the ring map $R \to \Gamma(Y,\mathcal{O}_Y)$ is bijective and $H^i(Y,\mathcal{O}_Y) = 0$ for $i > 0$.
	For $j \geq 1$, denote by $h_j\colon Z_j \to Y$ the closed immersion defined by $\mathcal{I}_j$.
	Let $J_j \subseteq R$ be the ideal corresponding to $\Gamma(Y,\mathcal{I}_j) \subseteq \Gamma(Y,\mathcal{O}_Y)$.
	Set $S_j := R/J_j$.
	By \Cref{def:acyclic-chain}\eqref{def:acyclic-chain-a}, we have $\mathfrak{m}^j\mathcal{O}_Y \subseteq \mathcal{I}_j \subseteq \mathcal{I}_1 \neq \mathcal{O}_Y$.
	Hence, $\mathfrak{m}^j \subseteq J_j \subseteq \mathfrak{m}$.
	It follows that $S_j$ is an Artinian local ring with residue field $k$ and that $S_1 = k$.
	As $J_j$ maps into $\Gamma(Y,\mathcal{I}_j)$, it maps to zero in $\Gamma(Z_j,\mathcal{O}_{Z_j})$.
	In other words, $J_j\mathcal{O}_{Z_j} = 0$.
	By \Cref{lem:ascent-factor}\eqref{lem:ascent-factor-exists}, the proper morphism $f \circ h_j$ induces a proper morphism $p_j\colon Z_j \to \operatorname{Spec}(S_j)$.
	Moreover, we have
	\begin{displaymath}
		H^i(Y,(h_j)_\ast\mathcal{O}_{Z_j}) \cong H^i(Z_j,\mathcal{O}_{Z_j})
	\end{displaymath}
	for all $i$ \cite[\href{https://stacks.math.columbia.edu/tag/081Y}{Tags 081Y}, \href{https://stacks.math.columbia.edu/tag/0A4K}{0A4K}, and \href{https://stacks.math.columbia.edu/tag/0733}{0733}]{StacksProject}.
	Consider the long exact cohomology sequence of
	\begin{displaymath}
		0 \to \mathcal{I}_j \to \mathcal{O}_Y \to (h_j)_\ast\mathcal{O}_{Z_j} \to 0.
	\end{displaymath}
	By \Cref{def:acyclic-chain}\eqref{def:acyclic-chain-b} and the vanishing of $H^i(Y,\mathcal{O}_Y)$ for $i > 0$, it gives an exact sequence
	\begin{displaymath}
		0 \to J_j \to R \to \Gamma(Z_j,\mathcal{O}_{Z_j}) \to 0
	\end{displaymath}
	and $H^i(Z_j,\mathcal{O}_{Z_j}) = 0$ for $i > 0$.
	Hence, the ring map $S_j \to \Gamma(Z_j,\mathcal{O}_{Z_j})$ of $p_j$ is bijective.
	By \Cref{lem:ascent-global}, $p_j$ satisfies $\mathcal{O}_{\operatorname{Spec}(S_j)} \cong \mathbf{R}(p_j)_\ast\mathcal{O}_{Z_j}$.

	We show by induction on $j \geq 1$ that $\Phi_{p_j}$ is an equivalence.
	As $S_1$ is a field, \Cref{lem:ascent-criterion} shows that $\Phi_{p_1}$ is an equivalence.
	Let $j \geq 2$.
	We apply \Cref{thm:ascent} to the local ring $S_j$ with maximal ideal $\mathfrak{m}S_j$, the morphism $p_j$, the closed subspace $Z_{j-1}$ of $Z_j$, and the ideal $J_{j-1}/J_j$ of $S_j$.
	Denote by $\mathcal{I}$ the ideal of $Z_{j-1}$ in $\mathcal{O}_{Z_j}$.
	Then $(h_j)_\ast\mathcal{I} = \mathcal{I}_{j-1}/\mathcal{I}_j$.
	The functor $(h_j)_\ast$ is exact and commutes with multiplication by elements of $R$.
	Hence, it maps $\mathcal{I} \cdot (\mathfrak{m}S_j)\mathcal{O}_{Z_j}$ to the image of $\mathfrak{m}\mathcal{I}_{j-1}$ in $\mathcal{O}_Y/\mathcal{I}_j$.
	By \Cref{def:acyclic-chain}\eqref{def:acyclic-chain-a}, this image is zero.
	As $(h_j)_\ast$ is faithful on quasi-coherent modules, it follows that $\mathcal{I} \cdot (\mathfrak{m}S_j)\mathcal{O}_{Z_j} = 0$.
	Moreover, $(J_{j-1}/J_j)\mathcal{O}_{Z_{j-1}} = 0$ and $S_j/(J_{j-1}/J_j) = S_{j-1}$.
	By the uniqueness in \Cref{lem:ascent-factor}\eqref{lem:ascent-factor-exists}, the morphism $Z_{j-1} \to \operatorname{Spec}(S_{j-1})$ induced by $p_j$ is $p_{j-1}$.
	Hence, by induction and \Cref{thm:ascent}, $\Phi_{p_j}$ is an equivalence.

	Next, we apply \Cref{prop:cofinal} to the set $\Lambda$ of the pairs $(Z_j,J_j)$ with $j \geq 1$.
	For these pairs, $p_{Z_j,J_j} = p_j$.
	As $\operatorname{Spec}(S_j)$ has only one point, $\Phi^{\{x\}}_{p_j} = \Phi_{p_j}$ is an equivalence.
	This gives \Cref{prop:cofinal}\eqref{prop:cofinal-ii}.
	We apply \cite[\href{https://stacks.math.columbia.edu/tag/08AX}{Tag 08AX}, part (2)]{StacksProject} to the ideal $\mathfrak{m}$, the module $\mathcal{O}_Y$, cohomological degree $0$, and $n = 0$.
	It gives an integer $b_1 \geq 0$ such that $\Gamma(Y,\mathfrak{m}^{b+b_1}\mathcal{O}_Y) \subseteq \mathfrak{m}^b\Gamma(Y,\mathcal{O}_Y)$ for all $b \geq 0$.
	Let $b \geq 1$.
	By \Cref{def:acyclic-chain}\eqref{def:acyclic-chain-c}, there exists $j$ with $\mathcal{I}_j \subseteq \mathfrak{m}^{b+b_1}\mathcal{O}_Y$.
	Note that $j \geq 1$.
	Indeed, $\mathcal{I}_0 = \mathcal{O}_Y$ is not contained in $\mathfrak{m}^{b+b_1}\mathcal{O}_Y$ because $\mathfrak{m}^{b+b_1}\mathcal{O}_Y \subseteq \mathfrak{m}\mathcal{O}_Y \subseteq \mathcal{I}_1 \neq \mathcal{O}_Y$.
	Then $\mathcal{I}_j \subseteq \mathfrak{m}^b\mathcal{O}_Y$ and $J_j \subseteq \mathfrak{m}^b$.
	This gives \Cref{prop:cofinal}\eqref{prop:cofinal-i}.
	Hence, by \Cref{prop:cofinal}, $\Phi^{\{x\}}_f$ is fully faithful.

	Finally, since $\mathfrak{m}\mathcal{O}_Y \subseteq \mathcal{I}_1$, the coherent module $(h_1)_\ast\mathcal{O}_{Z_1}$ is supported in $|f|^{-1}(\{x\})$ (see \Cref{lem:ascent-factor}\eqref{lem:ascent-factor-fibre}).
	The only nonzero cohomology module of $\mathbf{R}\Gamma(Y,(h_1)_\ast\mathcal{O}_{Z_1})$ is $S_1 = k$ in degree $0$.
	Hence, $\mathbf{R}\Gamma(Y,(h_1)_\ast\mathcal{O}_{Z_1}) \cong k$ in $D(R)$.
	By \Cref{lem:length}, $d(Y \times_{\operatorname{Spec}(R)} \operatorname{Spec}(k)) = 1$.
	Then, by \Cref{cor:image}, $\Phi^{\{x\}}_f$ is an equivalence.
\end{proof}

%%%%%%%%%%%%%%%%%%%%%%%%%%%%%%%%%%%%%
\section{Birational comparison}
\label{sec:birational-comparison}
%%%%%%%%%%%%%%%%%%%%%%%%%%%%%%%%%%%%%

\begin{notation}
	\label{not:birational-conventions}
	A Noetherian algebraic space $X$ is \textbf{reduced} (resp.\ \textbf{normal}) if the scheme $X_0$ is reduced (resp.\ normal) for one, equivalently every, surjective \'{e}tale morphism $X_0 \to X$ from a scheme.
	See \cite[\href{https://stacks.math.columbia.edu/tag/03E6}{Tags 03E6}, \href{https://stacks.math.columbia.edu/tag/03E7}{03E7}, and \href{https://stacks.math.columbia.edu/tag/03E8}{03E8}]{StacksProject}.
	Throughout this section, local rings $\mathcal{O}_{X,x}$, generic points of irreducible components, strict normal crossings divisors, and dualizing complexes are considered on schemes with the Zariski topology.
\end{notation}

\begin{definition}
	\label{def:birational-morphism}
	A proper morphism $h\colon \widetilde{X} \to X$ of Noetherian algebraic spaces is \textbf{birational} if there exists a dense open subspace $U \subseteq X$ such that $|h|^{-1}(|U|)$ is dense in $|\widetilde{X}|$ and the restriction $\widetilde{X} \times_X U \to U$ of $h$ is an isomorphism.
\end{definition}

\begin{remark}
	\label{rem:birational-schemes}
	Let $h\colon \widetilde{X} \to X$ be a proper morphism of Noetherian schemes.
	Then $h$ is birational in the sense of \Cref{def:birational-morphism} if, and only if, it is birational in the sense of \cite[\href{https://stacks.math.columbia.edu/tag/01RO}{Tag 01RO}]{StacksProject}.
	One implication holds because a dense open subset of a Noetherian scheme contains the generic points of all irreducible components.
	Conversely, suppose that $h$ is birational in the sense of loc.\ cit.
	By \cite[\href{https://stacks.math.columbia.edu/tag/0BAJ}{Tag 0BAJ}]{StacksProject}, $h$ is an isomorphism over a dense open subset $V \subseteq X$.
	Moreover, $|h|^{-1}(V)$ contains the generic points of all irreducible components of $\widetilde{X}$.
	Hence, it is dense in $|\widetilde{X}|$.
\end{remark}

\begin{lemma}
	\label{lem:birational-basic}
	Let $h\colon \widetilde{X} \to X$ be a proper birational morphism of Noetherian algebraic spaces.
	Then the following hold:
	\begin{enumerate}[label=(\arabic*), ref=\arabic*]
		\item\label{lem:birational-basic-restrict}
		The morphism $h$ is surjective.
		For every open subspace $X^\prime \subseteq X$, the restriction $\widetilde{X} \times_X X^\prime \to X^\prime$ of $h$ is proper and birational.
		If $X$ is a scheme and $x \in X$, then the projection $\widetilde{X} \times_X \operatorname{Spec}(\mathcal{O}_{X,x}) \to \operatorname{Spec}(\mathcal{O}_{X,x})$ is proper and birational.
		In this case, if $\widetilde{X}$ is reduced (resp.\ normal, regular), then so is $\widetilde{X} \times_X \operatorname{Spec}(\mathcal{O}_{X,x})$.
		Moreover, if $\widetilde{X}$ is a scheme, then every local ring of $\widetilde{X} \times_X \operatorname{Spec}(\mathcal{O}_{X,x})$ is isomorphic to a local ring of $\widetilde{X}$.
		The last two claims hold for every morphism $h$ from a Noetherian algebraic space to a Noetherian scheme.
		\item\label{lem:birational-basic-integral}
		Suppose that $X$ is integral and $\widetilde{X}$ is reduced.
		Then $\widetilde{X}$ is integral and $|h|$ maps the generic point of $|\widetilde{X}|$ to the generic point of $|X|$.
		Moreover, no other point of $|\widetilde{X}|$ maps to the generic point of $|X|$.
		\item\label{lem:birational-basic-composite}
		If $a\colon V \to \widetilde{X}$ is a proper birational morphism of Noetherian algebraic spaces, then $h \circ a$ is birational.
		Moreover, if $a_2\colon V \to X_2$ and $h_2\colon X_2 \to X$ are proper morphisms of Noetherian algebraic spaces such that $h_2$ and $h_2 \circ a_2$ are birational, then $a_2$ is birational.
		\item\label{lem:birational-basic-flat}
		Let $c\colon X^\prime \to X$ be a flat morphism of Noetherian algebraic spaces.
		Then the projection $\widetilde{X} \times_X X^\prime \to X^\prime$ is proper and birational.
	\end{enumerate}
\end{lemma}

\begin{proof}
	Let $U \subseteq X$ be as in \Cref{def:birational-morphism}.
	Then $|h|$ restricts to a homeomorphism from $|h|^{-1}(|U|)$ onto $|U|$.

	We prove \eqref{lem:birational-basic-flat} first.
	To begin with, $|c|^{-1}(\Omega)$ is dense in $|X^\prime|$ for every dense open subset $\Omega \subseteq |X|$.
	Indeed, let $N \subseteq |X^\prime|$ be a nonempty open subset.
	Pick $x^\prime \in N$.
	By \cite[\href{https://stacks.math.columbia.edu/tag/04ZG}{Tag 04ZG}]{StacksProject}, $|X|$ is Noetherian and sober.
	Hence, $|c|(x^\prime)$ lies on an irreducible component of $|X|$ whose generic point $\eta$ lies in $\Omega$.
	Since $c$ is flat, there exists a generalization $x^{\prime\prime}$ of $x^\prime$ with $|c|(x^{\prime\prime}) = \eta$ \cite[\href{https://stacks.math.columbia.edu/tag/0B7W}{Tag 0B7W}]{StacksProject}.
	Then $x^{\prime\prime} \in N \cap |c|^{-1}(\Omega)$.

	Denote by $h^\prime\colon \widetilde{X} \times_X X^\prime \to X^\prime$ the base change of $h$ along $c$.
	Let $c^\prime\colon \widetilde{X} \times_X X^\prime \to \widetilde{X}$ be the base change of $c$ along $h$.
	The morphism $c^\prime$ is flat.
	By \Cref{lem:preliminaries-flat-base-change}\eqref{lem:preliminaries-flat-base-change-proper}, $h^\prime$ is a proper morphism of Noetherian algebraic spaces.
	Moreover, $h^\prime$ is an isomorphism over $|c|^{-1}(|U|)$.
	By the previous paragraph applied to $c$, the open subset $|c|^{-1}(|U|)$ of $|X^\prime|$ is dense.
	Applying the previous paragraph to $c^\prime$, we see that the open subset
	\begin{displaymath}
		|h^\prime|^{-1}(|c|^{-1}(|U|)) = |c^\prime|^{-1}(|h|^{-1}(|U|))
	\end{displaymath}
	of $|\widetilde{X} \times_X X^\prime|$ is dense.

	For \eqref{lem:birational-basic-restrict}, note that the image of $|h|$ is closed and contains the dense subset $|U|$.
	Hence, $h$ is surjective.
	Applying \eqref{lem:birational-basic-flat} to the open immersion $X^\prime \to X$ and to the flat morphism $\operatorname{Spec}(\mathcal{O}_{X,x}) \to X$ (see \Cref{lem:preliminaries-etale-local-ring}\eqref{lem:preliminaries-etale-local-ring-flat}), we obtain the claims on birationality.
	For the last two claims, let $h\colon \widetilde{X} \to X$ be any morphism from a Noetherian algebraic space to a Noetherian scheme.
	Pick $x \in X$.
	Suppose first that $\widetilde{X}$ is a scheme.
	Then $\widetilde{X} \times_X \operatorname{Spec}(\mathcal{O}_{X,x})$ is covered by the spectra of localizations of the rings of the affine open subschemes of $\widetilde{X}$ lying over affine open neighborhoods of $x$.
	Hence, it is a Noetherian scheme and its local rings are local rings of $\widetilde{X}$.
	In general, pick a surjective \'{e}tale morphism $\widetilde{X}_0 \to \widetilde{X}$ from a Noetherian scheme.
	Its base change $\widetilde{X}_0 \times_X \operatorname{Spec}(\mathcal{O}_{X,x}) \to \widetilde{X} \times_X \operatorname{Spec}(\mathcal{O}_{X,x})$ is surjective and \'{e}tale.
	By the case of schemes, its source is a Noetherian scheme whose local rings are local rings of $\widetilde{X}_0$.
	Hence, if $\widetilde{X}_0$ is reduced (resp.\ normal, regular), then so is $\widetilde{X} \times_X \operatorname{Spec}(\mathcal{O}_{X,x})$.
	If $\widetilde{X}$ is reduced (resp.\ normal, regular), then so is $\widetilde{X}_0$.

	We turn to \eqref{lem:birational-basic-integral}.
	The dense subset $|h|^{-1}(|U|)$ of $|\widetilde{X}|$ is homeomorphic to the nonempty open subset $|U|$ of the irreducible space $|X|$.
	Hence, $|\widetilde{X}|$ is irreducible and the reduced algebraic space $\widetilde{X}$ is integral.
	Its generic point lies in $|h|^{-1}(|U|)$ and maps to the generic point $\xi$ of $|X|$.
	Finally, every point of $|\widetilde{X}|$ over $\xi$ lies in $|h|^{-1}(|U|)$, and the map $|h|^{-1}(|U|) \to |U|$ is bijective.

	It remains to prove \eqref{lem:birational-basic-composite}.
	Let $U_a \subseteq \widetilde{X}$ be a dense open subspace as in \Cref{def:birational-morphism} for $a$.
	The set $U^\prime := |h|^{-1}(|U|) \cap |U_a|$ is a dense open subset of $|\widetilde{X}|$.
	Its image $\Omega := |h|(U^\prime)$ is a dense open subset of $|U|$, and hence of $|X|$.
	Moreover, $|h|^{-1}(\Omega) = U^\prime$.
	Since $h$ is an isomorphism over $\Omega$ and $a$ is an isomorphism over $U^\prime$, $h \circ a$ is an isomorphism over $\Omega$.
	The set $|h \circ a|^{-1}(\Omega) = |a|^{-1}(U^\prime)$ is dense in $|a|^{-1}(|U_a|)$ because $U^\prime$ is dense in $|U_a|$.
	Since $|a|^{-1}(|U_a|)$ is dense in $|V|$, so is $|h \circ a|^{-1}(\Omega)$.

	For the second claim, let $U_2$ and $U_3$ be dense open subspaces of $X$ as in \Cref{def:birational-morphism} for $h_2$ and for $h_2 \circ a_2$, respectively.
	Set $\Omega^\prime := |U_2| \cap |U_3|$.
	Then $h_2$ and $h_2 \circ a_2$ are isomorphisms over $\Omega^\prime$.
	Hence, $a_2$ is an isomorphism over $|h_2|^{-1}(\Omega^\prime)$.
	As in the first part, $|h_2|^{-1}(\Omega^\prime)$ is dense in $|X_2|$.
	Similarly, the set
	\begin{displaymath}
		|a_2|^{-1}(|h_2|^{-1}(\Omega^\prime)) = |h_2 \circ a_2|^{-1}(\Omega^\prime)
	\end{displaymath}
	is dense in $|V|$.
\end{proof}

\begin{definition}
	\label{def:snc}
	Let $S$ be a locally Noetherian scheme.
	A \textbf{strict normal crossings divisor} on $S$ is an effective Cartier divisor $D \subseteq S$ with the following property.
	For every $p \in D$, the local ring $\mathcal{O}_{S,p}$ is regular and $D$ is cut out in $\mathcal{O}_{S,p}$ by $x_1 \cdots x_r$ for a regular system of parameters $x_1,\ldots,x_d$ and some $1 \leq r \leq d$ \cite[\href{https://stacks.math.columbia.edu/tag/0BI9}{Tag 0BI9}]{StacksProject}.
\end{definition}

\begin{reminder}
	\label{remind:blow-up}
	Let $b\colon X^\prime \to X$ be the blow-up of a Noetherian scheme $X$ along a closed subscheme $C$.
	Then $b$ is projective and an isomorphism over $X \setminus C$ \cite[Propositions 13.96 and 13.91]{Gortz/Wedhorn:2010}.
	Moreover, $C \times_X X^\prime$ is an effective Cartier divisor on $X^\prime$.
	Its complement is scheme theoretically dense, and hence dense \cite[\href{https://stacks.math.columbia.edu/tag/02OS}{Tags 02OS} and \href{https://stacks.math.columbia.edu/tag/07ZU}{07ZU}]{StacksProject}.
	Hence, if $C$ is nowhere dense, then $b$ is projective and birational.
	In this case, $X \setminus C$ serves as the dense open subset $U$ of \Cref{def:birational-morphism}.
\end{reminder}

\begin{theorem}[Temkin]
	\label{thm:resolution}
	Let $X$ be a quasi-excellent Noetherian scheme over $\mathbb{Q}$.
	Then the following hold:
	\begin{enumerate}[label=(\arabic*), ref=\arabic*]
		\item\label{thm:resolution-resolve}
		If $X$ is integral, then there exists a closed subscheme $C \subseteq X$, containing no point at which $X$ is regular, such that the blow-up $h\colon \widetilde{X} \to X$ of $X$ along $C$ has a regular source.
		In this case, $h$ is projective and birational, $\widetilde{X}$ is integral, and $h$ is an isomorphism over the set of points at which $X$ is regular.
		More generally, if each connected component of $X$ is integral (e.g.\ if $X$ is normal), then there exists a projective birational morphism $h\colon \widetilde{X} \to X$ such that $\widetilde{X}$ is regular and $h$ is an isomorphism over the set of points at which $X$ is regular.
		\item\label{thm:resolution-principal}
		Suppose that $X$ is regular.
		Let $Z \subseteq X$ be a nowhere dense closed subscheme with ideal $\mathcal{I}_Z$.
		Then there exists a closed subscheme $C \subseteq X$ with support contained in $|Z|$ such that the blow-up $h\colon X^\prime \to X$ of $X$ along $C$ has the following properties:
		The scheme $X^\prime$ is regular and $h$ is projective, birational, and an isomorphism over $X \setminus Z$.
		Moreover, the ideal $\mathcal{I}_Z\mathcal{O}_{X^\prime}$ is invertible.
		The reduced closed subscheme of $X^\prime$ with support $|h|^{-1}(|Z|)$ is a strict normal crossings divisor.
		\item\label{thm:resolution-log}
		Suppose that $X$ is normal.
		Let $\Sigma \subseteq X$ be a nowhere dense closed subset containing every point at which $X$ is not regular.
		Then there exists a projective birational morphism $h\colon X^\prime \to X$ such that $X^\prime$ is regular and $h$ is an isomorphism over $X \setminus \Sigma$.
		Moreover, the reduced closed subscheme of $X^\prime$ with support $|h|^{-1}(\Sigma)$ is a strict normal crossings divisor.
		If $X$ is integral, then $h$ can be chosen to be the blow-up of $X$ along a closed subscheme with support contained in $\Sigma$.
	\end{enumerate}
\end{theorem}

\begin{proof}
	Denote by $\operatorname{Sing}(X)$ the set of points at which $X$ is not regular.
	It is closed \cite[\href{https://stacks.math.columbia.edu/tag/07P7}{Tags 07P7} and \href{https://stacks.math.columbia.edu/tag/07QT}{07QT}]{StacksProject}.
	Let $Z \subseteq X$ be a closed subscheme with ideal $\mathcal{I}_Z$ such that $\Sigma := |Z| \cup \operatorname{Sing}(X)$ is nowhere dense in $X$.
	By \cite[Theorem 1.1.11]{Temkin:2018}, there exists a finite sequence of blow-ups $X^\prime = X_n \to \cdots \to X_0 = X$ with the following properties:
	The centers lie over $\Sigma$, $X^\prime$ is regular, and $Z \times_X X^\prime$ is strictly monomial.
	For $Z = \emptyset$, see also \cite[Theorem 1.1]{Temkin:2008}.
	By \cite[\href{https://stacks.math.columbia.edu/tag/080B}{Tag 080B}]{StacksProject}, the composite $h\colon X^\prime \to X$ is the blow-up of $X$ along a closed subscheme $C$ with support contained in $\Sigma$.
	Then, by \Cref{remind:blow-up}, $h$ is projective and an isomorphism over $X \setminus C$, and hence, over $X \setminus \Sigma$.
	Moreover, $|h|$ maps the dense open subset $|h|^{-1}(|X| \setminus |C|)$ of $|X^\prime|$ homeomorphically onto $|X| \setminus |C|$.
	The subset $|X| \setminus \Sigma$ is dense in $|X| \setminus |C|$.
	Hence, $|h|^{-1}(|X| \setminus \Sigma)$ is dense in $|X^\prime|$ and $h$ is birational.

	The sequence constructed in the proof of \cite[Theorem 1.1.11]{Temkin:2018} begins with the blow-up $X_1 \to X$ along $Z$.
	Hence, $\mathcal{I}_Z\mathcal{O}_{X_1}$ is invertible \cite[\href{https://stacks.math.columbia.edu/tag/02OS}{Tag 02OS}]{StacksProject}.
	It follows that $\mathcal{I}_Z\mathcal{O}_{X^\prime}$ is locally generated by one element $s$.
	The local rings of the regular scheme $X^\prime$ are domains \cite[\href{https://stacks.math.columbia.edu/tag/00NP}{Tag 00NP}]{StacksProject}.
	Moreover, the generic points of $X^\prime$ lie in the dense open subset $|h|^{-1}(|X| \setminus \Sigma)$, on which $s$ is a unit.
	Hence, $s$ is a nonzerodivisor in every local ring of $X^\prime$.
	Thus, $\mathcal{I}_Z\mathcal{O}_{X^\prime}$ is invertible.

	Let $D$ be the reduced closed subscheme of $X^\prime$ with support $|h|^{-1}(|Z|)$.
	By \cite[2.1.9]{Temkin:2018}, the support $|h|^{-1}(|Z|)$ of the strictly monomial subscheme $Z \times_X X^\prime$ is an snc divisor in the usual sense (see also \cite[2.3.1]{Temkin:2018}).
	That is, the irreducible components of $D$, with their reduced structures, form a boundary on $X^\prime$ which is snc in the sense of \cite[2.1.9]{Temkin:2018} (see also \cite[Lemma 2.1.11]{Temkin:2018}).
	By \cite[Lemma 2.1.10]{Temkin:2018}, these components are divisors.
	Moreover, these components and all their scheme-theoretic intersections are regular of the expected codimension.
	Since $X^\prime$ is regular and $D$ is reduced with irreducible components of codimension $1$, $D$ and its irreducible components are effective Cartier divisors \cite[\href{https://stacks.math.columbia.edu/tag/0BXH}{Tag 0BXH}]{StacksProject}.
	By \cite[\href{https://stacks.math.columbia.edu/tag/0BIA}{Tag 0BIA}]{StacksProject}, $D$ is a strict normal crossings divisor.

	A reduced Noetherian scheme is regular at the generic points of its irreducible components.
	Hence, if $X$ is reduced, then $\operatorname{Sing}(X)$ is nowhere dense.
	In particular, if every connected component of $X$ is integral (e.g.\ if $X$ is normal \cite[\href{https://stacks.math.columbia.edu/tag/033N}{Tag 033N}]{StacksProject}), then $\operatorname{Sing}(X)$ is nowhere dense.
	For \eqref{thm:resolution-resolve}, we take $Z = \emptyset$.
	Then $\Sigma = \operatorname{Sing}(X)$.
	By \Cref{lem:birational-basic}\eqref{lem:birational-basic-integral}, if $X$ is integral, then $\widetilde{X} = X^\prime$ is integral.
	For \eqref{thm:resolution-principal}, note that if $X$ is regular, then $\Sigma = |Z|$.
	Finally, for \eqref{thm:resolution-log}, let $Z$ be the reduced closed subscheme with support $\Sigma$.
\end{proof}

\begin{lemma}
	\label{lem:birational-dominate}
	Let $X$ be a quasi-excellent Noetherian scheme over $\mathbb{Q}$ and $U \subseteq X$ an open subscheme.
	Suppose that $f\colon Y \to X$ is a proper morphism of schemes such that $Y$ is integral and $|f|^{-1}(|U|) \neq \emptyset$.
	Consider a proper morphism $\pi\colon W \to X$ of schemes such that the restriction $W \times_X U \to U$ of $\pi$ is an isomorphism.
	Then there exist an integral regular Noetherian scheme $V$ and proper morphisms $h\colon V \to Y$ and $g\colon V \to W$ such that $f \circ h = \pi \circ g$ and $h$ is birational.
	If $\pi$ is projective, then $h$ is projective.
\end{lemma}

\begin{proof}
	Denote by $\varphi\colon Y \times_X U \to W$ the composite of the restriction $Y \times_X U \to U$ of $f$ with the inverse of the restriction $W \times_X U \to U$ of $\pi$.
	The morphism $(\operatorname{id},\varphi)\colon Y \times_X U \to (Y \times_X U) \times_X W$ is a section of a base change of the separated morphism $\pi$.
	Hence, it is a closed immersion \cite[\href{https://stacks.math.columbia.edu/tag/01KT}{Tag 01KT}]{StacksProject}.
	Consider its image $\Gamma$ with the reduced induced structure.
	Since $Y \times_X U$ is reduced, $(\operatorname{id},\varphi)$ factors through a closed immersion $Y \times_X U \to \Gamma$ \cite[\href{https://stacks.math.columbia.edu/tag/0356}{Tag 0356}]{StacksProject}.
	This closed immersion is surjective onto a reduced scheme, and hence an isomorphism.
	Let $G$ be the reduced closed subscheme of $Y \times_X W$ whose underlying set is the closure of $\Gamma$.
	Since $\Gamma$ is irreducible, $G$ is an integral scheme.
	The restrictions $p\colon G \to Y$ and $q\colon G \to W$ of the projections are proper and satisfy $f \circ p = \pi \circ q$.
	The open subscheme $G \times_Y (Y \times_X U)$ of $G$ has underlying set $\Gamma$.
	Since $\Gamma$ is closed in $(Y \times_X U) \times_X W$ and $G$ is reduced, this open subscheme is $\Gamma$.
	Hence, the restriction of $p$ to it is the inverse of $(\operatorname{id},\varphi)$.
	Thus, $p$ is an isomorphism over the nonempty open subset $|f|^{-1}(|U|)$ of the irreducible scheme $Y$.
	Since $G$ is irreducible, $p$ is birational.
	If $\pi$ is projective, then so are its base change $Y \times_X W \to Y$, the closed immersion $G \to Y \times_X W$, and the composite $p$.
	See \cite[\href{https://stacks.math.columbia.edu/tag/02V6}{Tags 02V6}, \href{https://stacks.math.columbia.edu/tag/0B3I}{0B3I}, and \href{https://stacks.math.columbia.edu/tag/0C4P}{0C4P}]{StacksProject}.

	The scheme $G$ is of finite type over $X$, and hence, is quasi-excellent \cite[\href{https://stacks.math.columbia.edu/tag/0HAC}{Tag 0HAC}]{StacksProject}.
	By \Cref{thm:resolution}\eqref{thm:resolution-resolve}, there exists a projective birational morphism $r\colon V \to G$ with $V$ integral and regular.
	Set $h := p \circ r$ and $g := q \circ r$.
	Then $h$ and $g$ are proper and satisfy $f \circ h = \pi \circ g$.
	By \Cref{lem:birational-basic}\eqref{lem:birational-basic-composite}, $h$ is birational.
	If $\pi$ is projective, then $h$ is projective \cite[\href{https://stacks.math.columbia.edu/tag/0C4P}{Tag 0C4P}]{StacksProject}.
\end{proof}

\begin{lemma}
	\label{lem:unit-permanence}
	Let $f\colon Y \to X$ be a proper morphism of Noetherian algebraic spaces.
	Then the following hold:
	\begin{enumerate}[label=(\arabic*), ref=\arabic*]
		\item\label{lem:unit-permanence-composite}
		Let $b\colon Z \to Y$ be a proper morphism of Noetherian algebraic spaces such that $\mathcal{O}_Y \cong \mathbf{R}b_\ast\mathcal{O}_Z$.
		Then $f$ satisfies $\mathcal{O}_X \cong \mathbf{R}f_\ast\mathcal{O}_Y$ if, and only if, $f \circ b$ satisfies $\mathcal{O}_X \cong \mathbf{R}(f \circ b)_\ast\mathcal{O}_Z$.
		\item\label{lem:unit-permanence-flat}
		Let $c\colon X^\prime \to X$ be a flat morphism of Noetherian algebraic spaces.
		Denote by $f^\prime\colon Y \times_X X^\prime \to X^\prime$ the base change of $f$ along $c$.
		If $f$ satisfies $\mathcal{O}_X \cong \mathbf{R}f_\ast\mathcal{O}_Y$, then $f^\prime$ satisfies $\mathcal{O}_{X^\prime} \cong \mathbf{R}(f^\prime)_\ast\mathcal{O}_{Y \times_X X^\prime}$.
		If $c$ is surjective and \'{e}tale, then the converse holds.
		If $c$ is the morphism $\operatorname{Spec}(B^\prime) \to \operatorname{Spec}(B)$ induced by a faithfully flat ring homomorphism $B \to B^\prime$, then the converse also holds.
		\item\label{lem:unit-permanence-points}
		Suppose that $X$ is a scheme.
		Then $f$ satisfies $\mathcal{O}_X \cong \mathbf{R}f_\ast\mathcal{O}_Y$ if, and only if, for every $x \in X$, the unit of the projection $Y \times_X \operatorname{Spec}(\mathcal{O}_{X,x}) \to \operatorname{Spec}(\mathcal{O}_{X,x})$ is an isomorphism.
		\item\label{lem:unit-permanence-normal}
		Suppose that $X = \operatorname{Spec}(R)$ for a local ring $R$.
		Moreover, suppose that $Y$ is a normal scheme and that $f$ satisfies $\mathcal{O}_X \cong \mathbf{R}f_\ast\mathcal{O}_Y$.
		Then $Y$ is integral and $R$ is a normal domain.
	\end{enumerate}
\end{lemma}

\begin{proof}
	We begin with \eqref{lem:unit-permanence-composite}.
	By \eqref{eq:preliminaries-unit-composite} for $M = \mathcal{O}_X$, the unit of $f \circ b$ is the composite
	\begin{displaymath}
		\mathcal{O}_X \to \mathbf{R}f_\ast\mathcal{O}_Y \to \mathbf{R}f_\ast\mathbf{R}b_\ast\mathcal{O}_Z \cong \mathbf{R}(f \circ b)_\ast\mathcal{O}_Z
	\end{displaymath}
	of the unit of $f$ and $\mathbf{R}f_\ast$ of the unit of $b$.
	By hypothesis, the unit of $b$ is an isomorphism.
	Hence, the unit of $f \circ b$ is an isomorphism if, and only if, the unit of $f$ is an isomorphism.

	We prove \eqref{lem:unit-permanence-flat} and \eqref{lem:unit-permanence-points} together.
	Let $C \in D_{\operatorname{qc}}(X)$ be a cone of the unit of $f$.
	By \Cref{lem:preliminaries-flat-base-change}\eqref{lem:preliminaries-flat-base-change-iso} and \eqref{lem:preliminaries-flat-base-change-unit}, $\mathbf{L}c^\ast C$ is a cone of the unit of $f^\prime$.
	Hence, it remains to show that if the pullbacks of $C$ along the morphisms in question vanish, then $C = 0$.
	For a surjective \'{e}tale morphism, \Cref{lem:sites-local}\eqref{lem:sites-local-zero} gives the claim.
	In the case of $\operatorname{Spec}(B^\prime) \to \operatorname{Spec}(B)$, \Cref{lem:sites-affine}\eqref{lem:sites-affine-morphism} and the faithful flatness of $B \to B^\prime$ give the claim.
	Finally, suppose that $X$ is a scheme.
	By \Cref{lem:preliminaries-etale-local-ring}\eqref{lem:preliminaries-etale-local-ring-support} with $T = \emptyset$, if the pullbacks of $C$ along the morphisms $\operatorname{Spec}(\mathcal{O}_{X,\overline{x}}) \to X$ of \Cref{lem:preliminaries-etale-local-ring}\eqref{lem:preliminaries-etale-local-ring-flat} vanish, then $C$ vanishes.
	These morphisms factor through the morphisms $\operatorname{Spec}(\mathcal{O}_{X,x}) \to X$.

	In the situation of \eqref{lem:unit-permanence-normal}, applying $H^0(X,-)$ to the unit gives $R \cong \Gamma(Y,\mathcal{O}_Y)$.
	By \cite[\href{https://stacks.math.columbia.edu/tag/033N}{Tag 033N}]{StacksProject}, $Y$ is a finite disjoint union of integral normal schemes.
	Moreover, $Y$ is nonempty and connected because $R$ is nonzero and has no nontrivial idempotents.
	Hence, $Y$ is integral and $\Gamma(Y,\mathcal{O}_Y)$ is a normal domain \cite[\href{https://stacks.math.columbia.edu/tag/0358}{Tag 0358}]{StacksProject}.
\end{proof}

\begin{lemma}
	\label{lem:unit-generic-dualizing}
	Let $S$ be a Noetherian scheme with a dualizing complex $\omega^\bullet_S$.
	Consider a proper morphism $g\colon Z \to S$ of schemes with $Z$ regular.
	Then $g^!\omega^\bullet_S$ is a dualizing complex on $Z$.
	Moreover, for every connected component $Z_0$ of $Z$, there exist an invertible $\mathcal{O}_{Z_0}$-module $\omega$ and an integer $m$ such that the restriction of $g^!\omega^\bullet_S$ to $Z_0$ is isomorphic to $\omega[m]$.
\end{lemma}

\begin{proof}
	By \cite[\href{https://stacks.math.columbia.edu/tag/0AA3}{Tag 0AA3}]{StacksProject} and \cite[Proposition 25.87]{Gortz/Wedhorn:2023}, $g^!\omega^\bullet_S$ is a dualizing complex on $Z$.
	Let $\operatorname{Spec}(D) \subseteq Z$ be an affine open subscheme.
	The ring $D$ is regular, and hence Gorenstein, and has a dualizing complex.
	Hence, $D[0]$ is a dualizing complex \cite[\href{https://stacks.math.columbia.edu/tag/0AWX}{Tags 0AWX} and \href{https://stacks.math.columbia.edu/tag/0DW9}{0DW9}]{StacksProject}.
	Thus, $\mathcal{O}_Z$ is a dualizing complex on $Z$.
	By \cite[\href{https://stacks.math.columbia.edu/tag/0ATP}{Tag 0ATP}]{StacksProject} and \cite[Proposition 25.84]{Gortz/Wedhorn:2023}, $g^!\omega^\bullet_S$ is an invertible object of $D(\mathcal{O}_Z)$.
	Since $Z$ is Noetherian, every connected component $Z_0$ of $Z$ is open.
	Hence, the restriction of $g^!\omega^\bullet_S$ to $Z_0$ is an invertible object of $D(\mathcal{O}_{Z_0})$.
	On the connected scheme $Z_0$, such an object is a shifted invertible module \cite[\href{https://stacks.math.columbia.edu/tag/0FPG}{Tag 0FPG}]{StacksProject}.
\end{proof}

\begin{lemma}
	\label{lem:unit-generic}
	Let $g\colon V \to W$ be a proper dominant morphism of integral regular Noetherian schemes over $\mathbb{Q}$.
	Suppose that $W$ is quasi-excellent.
	Moreover, suppose that every point of $W$ has an affine open neighborhood $\operatorname{Spec}(A)$ such that $A$ has a dualizing complex (e.g.\ if $W$ is of finite type over a complete Noetherian local ring).
	Denote by $\xi$ the generic point of $W$.
	Consider the canonical map
	\begin{displaymath}
		\kappa(\xi) \to \mathbf{R}\Gamma(V \times_W \operatorname{Spec}(\kappa(\xi)),\mathcal{O}_{V \times_W \operatorname{Spec}(\kappa(\xi))})
	\end{displaymath}
	of $D(\kappa(\xi))$ which corresponds to the unit of the projection $V \times_W \operatorname{Spec}(\kappa(\xi)) \to \operatorname{Spec}(\kappa(\xi))$ under \Cref{lem:sites-affine}\eqref{lem:sites-affine-equivalence} and \eqref{lem:sites-affine-global}.
	If it is an isomorphism, then $\mathcal{O}_W \cong \mathbf{R}g_\ast\mathcal{O}_V$.
\end{lemma}

\begin{proof}
	Since the image of $g$ is closed and dense, $g$ is surjective.
	The claim is local on $W$.
	Moreover, the hypotheses pass to the restriction of $g$ over an affine open subscheme of $W$ \cite[\href{https://stacks.math.columbia.edu/tag/0HAB}{Tag 0HAB}]{StacksProject}.
	Hence, we may assume that $W = \operatorname{Spec}(A)$ and that $A$ has a dualizing complex $\omega^\bullet_A$.
	The unit is a morphism $u\colon A \to \mathbf{R}g_\ast\mathcal{O}_V$ of $D(A)$ (see \Cref{lem:sites-affine}\eqref{lem:sites-affine-equivalence}).
	Under the isomorphisms $\theta$ and $\rho$ of \Cref{lem:sites-comparison}\eqref{lem:sites-comparison-morphisms}, $u$ corresponds to the unit formed on the Zariski sites.
	Hence, the results quoted below for the Zariski site apply to $u$.

	By \Cref{thm:murayama}\eqref{thm:murayama-splinter} applied to the proper surjective morphism $g$, $u$ has a left inverse $\sigma$.
	Consider a distinguished triangle
	\begin{displaymath}
		A \xrightarrow{u} \mathbf{R}g_\ast\mathcal{O}_V \to C \xrightarrow{w} A[1].
	\end{displaymath}
	Then $w = \sigma[1] \circ u[1] \circ w = 0$.
	Hence, $\mathbf{R}g_\ast\mathcal{O}_V \cong A \oplus C$ \cite[\href{https://stacks.math.columbia.edu/tag/05QT}{Tag 05QT}]{StacksProject}.
	By \Cref{lem:basic}\eqref{lem:basic-coh}, $C \in D^b_{\operatorname{coh}}(A)$.
	Applying \Cref{lem:preliminaries-flat-base-change}\eqref{lem:preliminaries-flat-base-change-iso} and \eqref{lem:preliminaries-flat-base-change-unit} to the flat morphism $\operatorname{Spec}(\kappa(\xi)) \to \operatorname{Spec}(A)$, we see that the localization of $u$ at the prime ideal $(0)$ is the canonical map of the hypothesis.
	Hence, $C \otimes^{\mathbf{L}}_A \kappa(\xi) = 0$.

	Since $V$ is connected, \Cref{lem:unit-generic-dualizing} gives $g^!\omega^\bullet_A \cong \omega_V[m]$ for an invertible $\mathcal{O}_V$-module $\omega_V$ and an integer $m$.
	Hence, $\omega_V$ is the unique nonzero cohomology sheaf of $g^!\omega^\bullet_A$.
	In \cite[Theorem A]{Murayama:2025}, this sheaf is denoted $\omega_X$.
	Since $V$ is integral, $\omega_V \cong \mathcal{O}_V(K_V)$ for a Cartier divisor $K_V$ \cite[Proposition II.6.15]{Hartshorne:1977}.
	We claim that each $A$-module $H^i(V,\omega_V)$ is torsion-free.
	Let $0 \neq a \in A$.
	Denote by $b \in \Gamma(V,\mathcal{O}_V)$ its image.
	Since $g$ is dominant and $V$ and $W$ are integral, $b \neq 0$.
	Hence, $G := \operatorname{div}(b)$ is an effective Cartier divisor with $\mathcal{O}_V(G) = b^{-1}\mathcal{O}_V$.
	As $g$ maps the generic point of $V$ to that of $W$, it is maximally dominating in the sense of \cite{Murayama:2025}.
	We apply \cite[Theorem A, case (a), conclusion (ii)]{Murayama:2025} with $\Delta = 0$, $M = 0$, $N = K_V$, $D = G$, $D^\prime = 0$, and $n = 1$.
	Its hypotheses hold: $M$ is $g$-semi-ample, $N \sim_{\mathbb{Q}} K_V + M + \Delta$, and $\mathcal{O}_V(D + D^\prime) \cong \mathcal{O}_V = \mathcal{O}_V(nM)$.
	By loc.\ cit., the maps $\mathbf{R}^ig_\ast\mathcal{O}_V(K_V) \to \mathbf{R}^ig_\ast\mathcal{O}_V(K_V + G)$ induced by $\mathcal{O}_V \subseteq \mathcal{O}_V(G)$ are injective.
	Since $W$ is affine, the maps $H^i(V,\mathcal{O}_V(K_V)) \to H^i(V,\mathcal{O}_V(K_V + G))$ are injective \cite[\href{https://stacks.math.columbia.edu/tag/01XK}{Tag 01XK}]{StacksProject}.
	Multiplication by $b$ induces an isomorphism $\mathcal{O}_V(K_V + G) \to \mathcal{O}_V(K_V)$.
	Composed with the induced isomorphism on $H^i$, the injective map above is multiplication by $a$ on $H^i(V,\omega_V)$.

	Grothendieck duality for $g$ applied to $\mathcal{O}_V$ and $\omega^\bullet_A$, together with the splitting of $\mathbf{R}g_\ast\mathcal{O}_V$, gives isomorphisms
	\begin{displaymath}
		\begin{aligned}
			\mathbf{R}g_\ast(\omega_V[m])
			&\cong \mathbf{R}g_\ast g^!\omega^\bullet_A
			\\&\cong \operatorname{\mathbf{R}\mathcal{H}\! \mathit{om}}_A(\mathbf{R}g_\ast\mathcal{O}_V,\omega^\bullet_A)
			\\&\cong \omega^\bullet_A \oplus \operatorname{\mathbf{R}\mathcal{H}\! \mathit{om}}_A(C,\omega^\bullet_A).
		\end{aligned}
	\end{displaymath}
	For duality, see \cite[\href{https://stacks.math.columbia.edu/tag/0AU3}{Tag 0AU3}, item (2)]{StacksProject}.
	By \cite[\href{https://stacks.math.columbia.edu/tag/0A6H}{Tag 0A6H}, item (3)]{StacksProject}, the derived sheaf Hom of loc.\ cit.\ corresponds to $\operatorname{\mathbf{R}\mathcal{H}\! \mathit{om}}_A(-,\omega^\bullet_A)$ computed in $D(A)$.
	Indeed, $\mathbf{R}g_\ast\mathcal{O}_V$ and $C$ are pseudocoherent \cite[\href{https://stacks.math.columbia.edu/tag/08E8}{Tag 08E8}]{StacksProject}, and $\omega^\bullet_A$ is bounded below.
	Hence, each module $H^j(\operatorname{\mathbf{R}\mathcal{H}\! \mathit{om}}_A(C,\omega^\bullet_A))$ is a direct summand of $H^{j+m}(V,\omega_V)$.
	In particular, it is torsion-free.
	It is finitely generated because $C \in D^b_{\operatorname{coh}}(A)$ and $\omega^\bullet_A$ is dualizing \cite[\href{https://stacks.math.columbia.edu/tag/0A89}{Tag 0A89}]{StacksProject}.
	By \cite[\href{https://stacks.math.columbia.edu/tag/0A6A}{Tag 0A6A}, item (3)]{StacksProject} applied to the flat homomorphism $A \to \kappa(\xi)$, there exists an isomorphism
	\begin{displaymath}
		\operatorname{\mathbf{R}\mathcal{H}\! \mathit{om}}_A(C,\omega^\bullet_A) \otimes^{\mathbf{L}}_A \kappa(\xi) \cong \operatorname{\mathbf{R}\mathcal{H}\! \mathit{om}}_{\kappa(\xi)}(C \otimes^{\mathbf{L}}_A \kappa(\xi),\omega^\bullet_A \otimes^{\mathbf{L}}_A \kappa(\xi)) = 0.
	\end{displaymath}
	Hence, the finitely generated torsion-free modules $H^j(\operatorname{\mathbf{R}\mathcal{H}\! \mathit{om}}_A(C,\omega^\bullet_A))$ vanish.
	Indeed, these vanish after tensoring with the fraction field $\kappa(\xi)$ of $A$.
	By biduality \cite[\href{https://stacks.math.columbia.edu/tag/0A89}{Tag 0A89}]{StacksProject}, $C = 0$.
\end{proof}

\begin{lemma}
	\label{lem:birational-unit}
	Let $g\colon V \to W$ be a proper birational morphism of regular Noetherian schemes over $\mathbb{Q}$.
	Then $\mathcal{O}_W \cong \mathbf{R}g_\ast\mathcal{O}_V$.
\end{lemma}

\begin{proof}
	Pick $w \in W$.
	Set $B := \mathcal{O}_{W,w}$.
	Denote by $g^\prime\colon V \times_W \operatorname{Spec}(\widehat{B}) \to \operatorname{Spec}(\widehat{B})$ the base change of $g$.
	By \Cref{lem:unit-permanence}\eqref{lem:unit-permanence-points} and \eqref{lem:unit-permanence-flat} applied to the faithfully flat homomorphism $B \to \widehat{B}$, it suffices to show that the unit of $g^\prime$ is an isomorphism.
	By \Cref{lem:birational-basic}\eqref{lem:birational-basic-flat}, $g^\prime$ is proper and birational.
	By \Cref{lem:birational-basic}\eqref{lem:birational-basic-restrict} and \Cref{lem:regular-completion}, its source is a regular Noetherian scheme.
	Moreover, the completion $\widehat{B}$ of the regular local ring $B$ is a regular local ring, and hence a domain \cite[\href{https://stacks.math.columbia.edu/tag/07NY}{Tags 07NY} and \href{https://stacks.math.columbia.edu/tag/00NP}{00NP}]{StacksProject}.
	By \Cref{lem:birational-basic}\eqref{lem:birational-basic-integral}, $V \times_W \operatorname{Spec}(\widehat{B})$ is integral and $g^\prime$ is dominant.
	Furthermore, $\widehat{B}$ is excellent and has a dualizing complex \cite[\href{https://stacks.math.columbia.edu/tag/07QW}{Tags 07QW} and \href{https://stacks.math.columbia.edu/tag/0BFR}{0BFR}]{StacksProject}.
	The generic point $\xi$ of $\operatorname{Spec}(\widehat{B})$ lies in a dense open subset over which $g^\prime$ is an isomorphism.
	Hence, the fiber of $g^\prime$ over $\xi$ is $\operatorname{Spec}(\kappa(\xi))$.
	Thus, \Cref{lem:unit-generic} applies to $g^\prime$.
\end{proof}

\begin{lemma}
	\label{lem:spaces-pullback-regular}
	Let $a\colon V \to W$ be a proper morphism of Noetherian algebraic spaces with $W$ regular.
	Suppose that $T \subseteq |W|$ is a closed subset.
	Then $\mathbf{L}a^\ast$ maps $D^b_{\operatorname{coh},T}(W)$ into $D^b_{\operatorname{coh},|a|^{-1}(T)}(V)$.
\end{lemma}

\begin{proof}
	Pick $B \in D^b_{\operatorname{coh},T}(W)$.
	By \Cref{lem:basic}\eqref{lem:basic-pullback}, $\mathbf{L}a^\ast B$ lies in $D^-_{\operatorname{coh}}(V)$ and is supported in $|a|^{-1}(T)$.
	It remains to show that it is bounded below.
	By \Cref{lem:sites-local}\eqref{lem:sites-local-affine}, there exist surjective \'{e}tale morphisms $q\colon \operatorname{Spec}(A) \to W$ and $\operatorname{Spec}(D) \to V \times_W \operatorname{Spec}(A)$.
	Denote by $p\colon \operatorname{Spec}(D) \to V$ and $a_0\colon \operatorname{Spec}(D) \to \operatorname{Spec}(A)$ the composites of $\operatorname{Spec}(D) \to V \times_W \operatorname{Spec}(A)$ with the projections.
	Then $p$ is surjective and \'{e}tale, $a \circ p = q \circ a_0$, and $\mathbf{L}p^\ast\mathbf{L}a^\ast B \cong \mathbf{L}(a_0)^\ast\mathbf{L}q^\ast B$.
	By \Cref{lem:preliminaries-flat-pullback}\eqref{lem:preliminaries-flat-pullback-coh} and \Cref{lem:sites-affine}\eqref{lem:sites-affine-coherent}, $\mathbf{L}q^\ast B$ corresponds to an object of $D^b_{\operatorname{coh}}(A)$.
	The ring $A$ is Noetherian and regular.
	By \cite[\href{https://stacks.math.columbia.edu/tag/066Z}{Tag 066Z}]{StacksProject} and \cite[Proposition 23.55]{Gortz/Wedhorn:2023}, this object is perfect.
	That is, it is isomorphic to a bounded complex $P$ of finitely generated projective $A$-modules.
	Then, by \Cref{lem:sites-affine}\eqref{lem:sites-affine-morphism}, $\mathbf{L}(a_0)^\ast\mathbf{L}q^\ast B$ corresponds to $P \otimes^{\mathbf{L}}_A D$.
	Since $P$ is K-flat, the latter is represented by the bounded complex $P \otimes_A D$ \cite[\href{https://stacks.math.columbia.edu/tag/064K}{Tags 064K} and \href{https://stacks.math.columbia.edu/tag/06XY}{06XY}]{StacksProject}.
	Hence, $\mathbf{L}p^\ast\mathbf{L}a^\ast B$ is bounded below.
	By \Cref{lem:sites-local}\eqref{lem:sites-local-zero}, so is $\mathbf{L}a^\ast B$.
\end{proof}

\begin{proposition}
	\label{prop:spaces-affine-reduction}
	Let $W$ be an affine quasi-excellent Noetherian scheme over $\mathbb{Q}$ and $g\colon Y^\prime \to W$ a proper morphism with $Y^\prime$ a regular Noetherian algebraic space.
	Then there exists a proper morphism $h\colon Y^{\prime\prime} \to Y^\prime$ with the following properties:
	\begin{enumerate}[label=(\arabic*), ref=\arabic*]
		\item\label{prop:spaces-affine-reduction-scheme}
		The algebraic space $Y^{\prime\prime}$ is a regular Noetherian scheme and $h$ is birational.
		\item\label{prop:spaces-affine-reduction-unit}
		The morphism $h$ satisfies $\mathcal{O}_{Y^\prime} \cong \mathbf{R}h_\ast\mathcal{O}_{Y^{\prime\prime}}$.
		In addition, $\mathbf{L}h^\ast$ maps $D^b_{\operatorname{coh}}(Y^\prime)$ into $D^b_{\operatorname{coh}}(Y^{\prime\prime})$.
		Moreover, $g$ satisfies $\mathcal{O}_W \cong \mathbf{R}g_\ast\mathcal{O}_{Y^\prime}$ if, and only if, $g \circ h$ satisfies $\mathcal{O}_W \cong \mathbf{R}(g \circ h)_\ast\mathcal{O}_{Y^{\prime\prime}}$.
		\item\label{prop:spaces-affine-reduction-equivalent}
		For every closed subset $Z \subseteq |W|$, $\mathbf{R}h_\ast$ induces an equivalence
		\begin{displaymath}
			D^b_{\operatorname{coh},|g \circ h|^{-1}(Z)}(Y^{\prime\prime})/\ker(\mathbf{R}(g \circ h)_\ast) \to D^b_{\operatorname{coh},|g|^{-1}(Z)}(Y^\prime)/\ker(\mathbf{R}g_\ast).
		\end{displaymath}
		Its composite with $\Phi^Z_g$ is isomorphic to $\Phi^Z_{g \circ h}$.
		In particular, $\Phi^Z_g$ is fully faithful (resp.\ an equivalence) if, and only if, $\Phi^Z_{g \circ h}$ is.
	\end{enumerate}
\end{proposition}

\begin{proof}
	\hfill
	\begin{enumerate}[label=(\arabic*), ref=\arabic*]
		\item We apply Chow's lemma \cite[\href{https://stacks.math.columbia.edu/tag/088U}{Tag 088U}]{StacksProject} to $g$.
		See also \cite[Chapter IV, Theorem 3.1]{Knutson:1971}.
		It gives a dense open subspace $U \subseteq Y^\prime$, a blow-up $b\colon Y_1 \to Y^\prime$ along a closed subspace $C$ disjoint from $U$, and an immersion $Y_1 \to \mathbf{P}^n_{\mathbb{Z}} \times_{\operatorname{Spec}(\mathbb{Z})} W$ over $W$ for some $n$.
		Since immersions are representable, $Y_1$ is a scheme \cite[\href{https://stacks.math.columbia.edu/tag/02YU}{Tag 02YU}]{StacksProject}.
		The morphism $b$ is proper \cite[\href{https://stacks.math.columbia.edu/tag/085Z}{Tag 085Z}]{StacksProject}.
		Hence, so is $g \circ b$ \cite[\href{https://stacks.math.columbia.edu/tag/04XY}{Tag 04XY}]{StacksProject}.
		Consequently, $Y_1$ is a quasi-excellent Noetherian scheme of finite type over $W$ \cite[\href{https://stacks.math.columbia.edu/tag/0HAC}{Tag 0HAC}]{StacksProject}.
		By \cite[\href{https://stacks.math.columbia.edu/tag/085T}{Tag 085T}]{StacksProject}, $b$ is an isomorphism over $Y^\prime \setminus |C|$ and $C \times_{Y^\prime} Y_1$ is an effective Cartier divisor on $Y_1$.
		Its complement is dense in $Y_1$ \cite[\href{https://stacks.math.columbia.edu/tag/07ZU}{Tag 07ZU}]{StacksProject}.
		This complement maps homeomorphically onto $|Y^\prime| \setminus |C|$.
		The subset $|U|$ is dense in $|Y^\prime| \setminus |C|$.
		Hence, the open subscheme $Y_1 \times_{Y^\prime} U \cong U$ of $Y_1$ is dense and regular.

		Denote by $Y_{1,1},\dots,Y_{1,m}$ the irreducible components of $Y_1$ with the reduced induced structures.
		These components are integral quasi-excellent Noetherian schemes over $\mathbb{Q}$.
		By \Cref{thm:resolution}\eqref{thm:resolution-resolve}, there exist projective birational morphisms $h_j\colon \widetilde{Y}_j \to Y_{1,j}$ with $\widetilde{Y}_j$ regular and integral.
		Moreover, $h_j$ is an isomorphism over the set of regular points of $Y_{1,j}$ for every $j$.
		The scheme $Y^{\prime\prime} := \coprod_{j=1}^m \widetilde{Y}_j$ is regular and Noetherian.
		Denote by $h\colon Y^{\prime\prime} \to Y^\prime$ the proper morphism which, on $\widetilde{Y}_j$, is the composite of $h_j$, the closed immersion $Y_{1,j} \to Y_1$, and $b$.
		The local rings of $Y_1$ at the points of $|b|^{-1}(|U|)$ are regular, and hence domains.
		Thus, each such point lies on exactly one irreducible component of $Y_1$.
		It follows that the closed subsets $V_j := |b|^{-1}(|U|) \cap Y_{1,j}$ of $|b|^{-1}(|U|)$ are pairwise disjoint and cover it.
		Hence, the subsets $V_j$ are open.
		These subsets are nonempty because $|b|^{-1}(|U|)$ is dense in $Y_1$.
		Since $Y_1 \times_{Y^\prime} U$ is reduced, the open subscheme of $Y_{1,j}$ with underlying set $V_j$ coincides with the open subscheme $V_j$ of $Y_1 \times_{Y^\prime} U$.
		In particular, it is regular and $h_j$ is an isomorphism over $V_j$.
		Thus, the restriction of $h$ over $U$ is the composite of the isomorphisms
		\begin{displaymath}
			Y^{\prime\prime} \times_{Y^\prime} U = \coprod_{j=1}^m \widetilde{Y}_j \times_{Y_{1,j}} V_j \to \coprod_{j=1}^m V_j = Y_1 \times_{Y^\prime} U \to U.
		\end{displaymath}
		For every $j$, the set $|h_j|^{-1}(V_j)$ is a nonempty open subset of the integral scheme $\widetilde{Y}_j$.
		Hence, $|h|^{-1}(|U|)$ is dense and $h$ is birational.

		\item By \Cref{lem:sites-local}\eqref{lem:sites-local-affine}, there exists a surjective \'{e}tale morphism $e\colon Y^\prime_0 \to Y^\prime$ from an affine scheme.
		Denote by $h^\prime\colon Y^{\prime\prime} \times_{Y^\prime} Y^\prime_0 \to Y^\prime_0$ the base change of $h$ along $e$.
		By \Cref{lem:birational-basic}\eqref{lem:birational-basic-flat}, $h^\prime$ is proper and birational.
		Its source is a scheme \cite[\href{https://stacks.math.columbia.edu/tag/025Y}{Tags 025Y} and \href{https://stacks.math.columbia.edu/tag/025W}{025W}]{StacksProject}.
		Since the source and the target of $h^\prime$ are \'{e}tale over $Y^{\prime\prime}$ and over $Y^\prime$, respectively, both are regular.
		By \Cref{lem:birational-unit}, the unit of $h^\prime$ is an isomorphism.
		Then, by \Cref{lem:unit-permanence}\eqref{lem:unit-permanence-flat}, so is the unit of $h$.
		By \Cref{lem:spaces-pullback-regular} with $T = |Y^\prime|$, $\mathbf{L}h^\ast$ maps $D^b_{\operatorname{coh}}(Y^\prime)$ into $D^b_{\operatorname{coh}}(Y^{\prime\prime})$.
		By \Cref{lem:unit-permanence}\eqref{lem:unit-permanence-composite}, the last claim holds.

		\item Applying \Cref{lem:composition-tor} to $a = h$, $b = g$, and $T = Z$, we obtain the claim.
	\end{enumerate}
\end{proof}

\begin{theorem}
	\label{thm:graph}
	Let $R$ be a complete Noetherian local $\mathbb{Q}$-algebra.
	Set $X := \operatorname{Spec}(R)$.
	Consider a proper morphism $f\colon Y \to X$ such that $Y$ is a regular Noetherian algebraic space and $\mathcal{O}_X \cong \mathbf{R}f_\ast\mathcal{O}_Y$.
	Then the following hold:
	\begin{enumerate}[label=(\arabic*), ref=\arabic*]
		\item\label{thm:graph-base}
		The ring $R$ is a normal domain and $Y$ is integral.
		Moreover, there exists a projective birational morphism $W \to X$ with $W$ a regular scheme.
		\item\label{thm:graph-dominate}
		Let $\pi\colon W \to X$ be a proper birational morphism with $W$ a regular Noetherian algebraic space.
		Then $\mathcal{O}_X \cong \mathbf{R}\pi_\ast\mathcal{O}_W$.
		Moreover, there exist an integral regular Noetherian scheme $V$, a proper birational morphism $h\colon V \to Y$, and a proper morphism $g\colon V \to W$ such that $f \circ h = \pi \circ g$, $\mathcal{O}_Y \cong \mathbf{R}h_\ast\mathcal{O}_V$, and $\mathcal{O}_W \cong \mathbf{R}g_\ast\mathcal{O}_V$.
		If $Y$ and $W$ are schemes and $\pi$ is projective, then $h$ can be chosen projective.
		\item\label{thm:graph-equivalence}
		Let $\pi$ be as in \eqref{thm:graph-dominate} and $T \subseteq |X|$ a closed subset.
		Then there exists an exact equivalence
		\begin{displaymath}
			D^b_{\operatorname{coh},|f|^{-1}(T)}(Y)/\ker(\mathbf{R}f_\ast) \to D^b_{\operatorname{coh},|\pi|^{-1}(T)}(W)/\ker(\mathbf{R}\pi_\ast).
		\end{displaymath}
		Its composite with $\Phi^T_\pi$ is isomorphic to $\Phi^T_f$.
		In particular, $\Phi^T_f$ is fully faithful (resp.\ an equivalence) if, and only if, $\Phi^T_\pi$ is.
	\end{enumerate}
\end{theorem}

\begin{proof}
	By \cite[\href{https://stacks.math.columbia.edu/tag/07QW}{Tags 07QW} and \href{https://stacks.math.columbia.edu/tag/0HAC}{0HAC}]{StacksProject}, $R$ and all schemes of finite type over $X$ are excellent.

	\begin{enumerate}[label=(\arabic*), ref=\arabic*]
		\item By \Cref{prop:spaces-affine-reduction}, there exists a proper birational morphism $a\colon Y_1 \to Y$ such that $Y_1$ is a regular Noetherian scheme and $\mathcal{O}_Y \cong \mathbf{R}a_\ast\mathcal{O}_{Y_1}$.
		If $Y$ is a scheme, we take $a = \operatorname{id}_Y$.
		By \Cref{lem:unit-permanence}\eqref{lem:unit-permanence-composite}, the unit of $f \circ a$ is an isomorphism.
		It follows from \Cref{lem:basic}\eqref{lem:basic-unit} that $f \circ a$ is surjective.
		Since $Y_1$ is regular, it is normal \cite[\href{https://stacks.math.columbia.edu/tag/0569}{Tag 0569}]{StacksProject}.
		Hence, by \Cref{lem:unit-permanence}\eqref{lem:unit-permanence-normal}, $Y_1$ is integral and $R$ is a normal domain.
		Since $a$ is surjective (see \Cref{lem:birational-basic}\eqref{lem:birational-basic-restrict}), $|Y|$ is irreducible.
		As $Y$ is regular, and hence reduced, it is integral.
		By \Cref{thm:resolution}\eqref{thm:resolution-resolve}, there exists a projective birational morphism $W \to X$ with $W$ a regular scheme.

		\item By \Cref{prop:spaces-affine-reduction} applied to $\pi$, there exists a proper birational morphism $b\colon W_1 \to W$ such that $W_1$ is a regular Noetherian scheme and $\mathcal{O}_W \cong \mathbf{R}b_\ast\mathcal{O}_{W_1}$.
		If $W$ is a scheme, we take $b = \operatorname{id}_W$.
		By \Cref{lem:birational-basic}\eqref{lem:birational-basic-composite}, $\pi \circ b$ is proper and birational.
		Let $U \subseteq X$ be a dense open subscheme as in \Cref{def:birational-morphism} for $\pi \circ b$.
		By \Cref{lem:birational-basic}\eqref{lem:birational-basic-integral}, $W_1$ is integral.
		Moreover, its generic point $\omega$ is the only point of $W_1$ over the generic point $\xi$ of $X$.
		Since $f \circ a$ is surjective, $|f \circ a|^{-1}(|U|) \neq \emptyset$.
		By \Cref{lem:birational-dominate} applied to $f \circ a$, $\pi \circ b$, and $U$, there exist an integral regular Noetherian scheme $V$, a proper birational morphism $h_1\colon V \to Y_1$, and a proper morphism $g_1\colon V \to W_1$ such that $f \circ a \circ h_1 = \pi \circ b \circ g_1$.
		Set $h := a \circ h_1$ and $g := b \circ g_1$.
		Then $h$ and $g$ are proper and satisfy $f \circ h = \pi \circ g$.
		By \Cref{lem:birational-basic}\eqref{lem:birational-basic-composite}, $h$ is birational.
		By \Cref{lem:birational-dominate}, if $Y$ and $W$ are schemes and $\pi$ is projective, then $h = h_1$ is projective.

		By \Cref{lem:birational-unit}, the unit of $h_1$ is an isomorphism.
		Then, by \Cref{lem:unit-permanence}\eqref{lem:unit-permanence-composite}, so are the units of $h = a \circ h_1$ and of $f \circ h = (f \circ a) \circ h_1$.
		The surjective morphism $f \circ a$ of integral schemes maps the generic point of $Y_1$ to $\xi$.
		By \Cref{lem:birational-basic}\eqref{lem:birational-basic-integral}, $h_1$ maps the generic point $\nu$ of $V$ to that of $Y_1$.
		Hence, $\pi \circ b$ maps $g_1(\nu)$ to $\xi$.
		Thus, $g_1(\nu) = \omega$ and $g_1$ is dominant.
		Since $W_1$ is of finite type over $R$, it is excellent.
		Moreover, the rings of its affine open subschemes have dualizing complexes \cite[\href{https://stacks.math.columbia.edu/tag/0BFR}{Tag 0BFR}]{StacksProject}.
		As $\xi \in U$, we have
		\begin{displaymath}
			W_1 \times_X \operatorname{Spec}(\kappa(\xi)) = \operatorname{Spec}(\kappa(\omega)).
		\end{displaymath}
		We regard $V$ as an $X$-scheme through $f \circ h$.
		Then
		\begin{displaymath}
			V \times_{W_1} \operatorname{Spec}(\kappa(\omega)) \cong V \times_X \operatorname{Spec}(\kappa(\xi)).
		\end{displaymath}
		By \Cref{lem:unit-permanence}\eqref{lem:unit-permanence-flat} applied to $f \circ h$ and the flat morphism $\operatorname{Spec}(\kappa(\xi)) \to X$, the canonical map from $\kappa(\xi)$ to the derived global sections of the structure sheaf of this scheme is an isomorphism.
		Under the isomorphism $\kappa(\xi) \cong \kappa(\omega)$, it is the canonical map of \Cref{lem:unit-generic} for $g_1$.
		It follows from \Cref{lem:unit-generic} that $\mathcal{O}_{W_1} \cong \mathbf{R}(g_1)_\ast\mathcal{O}_V$.
		By \Cref{lem:unit-permanence}\eqref{lem:unit-permanence-composite} applied to $b \circ g_1$ and then to $\pi \circ g = f \circ h$, the units of $g$ and of $\pi$ are isomorphisms.

		\item By \eqref{thm:graph-dominate}, the units of $h$ and $g$ are isomorphisms.
		Since $Y$ and $W$ are regular, \Cref{lem:spaces-pullback-regular} shows that $\mathbf{L}h^\ast$ and $\mathbf{L}g^\ast$ map $D^b_{\operatorname{coh}}(Y)$ and $D^b_{\operatorname{coh}}(W)$ respectively into $D^b_{\operatorname{coh}}(V)$.
		Hence, \Cref{lem:composition-tor} applies to $(h,f)$ and to $(g,\pi)$ in place of $(a,b)$.
		Since $f \circ h = \pi \circ g$, it follows that $\mathbf{R}h_\ast$ and $\mathbf{R}g_\ast$ induce exact equivalences from
		\begin{displaymath}
			D^b_{\operatorname{coh},|f \circ h|^{-1}(T)}(V)/\ker(\mathbf{R}(f \circ h)_\ast)
		\end{displaymath}
		to the source and to the target of the desired equivalence.
		The composites of these equivalences with $\Phi^T_f$ and $\Phi^T_\pi$, respectively, are isomorphic to $\Phi^T_{f \circ h} = \Phi^T_{\pi \circ g}$.
		The composite of the second equivalence with a quasi-inverse of the first is the desired equivalence.
	\end{enumerate}
\end{proof}

\begin{definition}
	\label{def:rational}
	Let $X$ be a quasi-excellent Noetherian scheme over $\mathbb{Q}$.
	We say that $X$ has \textbf{rational singularities} if $X$ is normal and there exists a proper birational morphism $h\colon \widetilde{X} \to X$ with $\widetilde{X}$ a regular scheme and $\mathcal{O}_X \cong \mathbf{R}h_\ast\mathcal{O}_{\widetilde{X}}$.
	A quasi-excellent Noetherian local $\mathbb{Q}$-algebra $A$ has rational singularities if $\operatorname{Spec}(A)$ has rational singularities.
	Let $X$ be a quasi-excellent Noetherian algebraic space over $\mathbb{Q}$.
	We say that $X$ has \textbf{rational singularities} if there exists a surjective \'{e}tale morphism $X_0 \to X$ from a Noetherian scheme $X_0$ which has rational singularities.
\end{definition}

\begin{remark}
	\label{rem:rational-definition}
	By \Cref{lem:spaces-qe}\eqref{lem:spaces-qe-etale}, the scheme $X_0$ in the last part of \Cref{def:rational} is quasi-excellent.
	By \Cref{lem:spaces-qe}\eqref{lem:spaces-qe-scheme} and \Cref{prop:rational-well-defined}\eqref{prop:rational-well-defined-etale}, the two definitions of \Cref{def:rational} agree for quasi-excellent Noetherian schemes over $\mathbb{Q}$.
\end{remark}

\begin{proposition}
	\label{prop:rational-well-defined}
	Let $X$ be a normal quasi-excellent Noetherian scheme over $\mathbb{Q}$.
	Then the following hold:
	\begin{enumerate}[label=(\arabic*), ref=\arabic*]
		\item\label{prop:rational-well-defined-indep}
		Suppose that one proper birational morphism $h_1\colon X_1 \to X$ from a regular Noetherian algebraic space $X_1$ satisfies $\mathcal{O}_X \cong \mathbf{R}(h_1)_\ast\mathcal{O}_{X_1}$.
		Then every proper birational morphism $h_2\colon X_2 \to X$ from a regular Noetherian algebraic space $X_2$ satisfies $\mathcal{O}_X \cong \mathbf{R}(h_2)_\ast\mathcal{O}_{X_2}$.
		\item\label{prop:rational-well-defined-local}
		Let $(B,\mathfrak{n},k) \to (B^\prime,\mathfrak{n}^\prime,k^\prime)$ be a flat local homomorphism of quasi-excellent Noetherian local $\mathbb{Q}$-algebras such that $\mathfrak{n}B^\prime = \mathfrak{n}^\prime$ and $k^\prime$ is a separable algebraic extension of $k$.
		Moreover, let $A$ be a quasi-excellent Noetherian local $\mathbb{Q}$-algebra and $\widehat{(\widehat{A})^{\textrm{sh}}}$ the completion of the strict Henselization of $\widehat{A}$ with respect to a separable closure of the residue field.
		Then $B$ has rational singularities if, and only if, $B^\prime$ does.
		In particular, $A$ has rational singularities if, and only if, $\widehat{A}$ does, if, and only if, $\widehat{(\widehat{A})^{\textrm{sh}}}$ does.
		\item\label{prop:rational-well-defined-points}
		A quasi-excellent Noetherian scheme $S$ over $\mathbb{Q}$ has rational singularities if, and only if, all its local rings have rational singularities.
		\item\label{prop:rational-well-defined-etale}
		Let $S$ be a quasi-excellent Noetherian scheme over $\mathbb{Q}$, $a\colon S^\prime \to S$ an \'{e}tale morphism from a Noetherian scheme, and $X^\prime$ a quasi-excellent Noetherian algebraic space over $\mathbb{Q}$ with rational singularities.
		If $S$ has rational singularities, then so does $S^\prime$.
		Moreover, if $a$ is surjective and $S^\prime$ has rational singularities, then so does $S$.
		Consequently, $X^\prime$ is normal and every Noetherian scheme \'{e}tale over $X^\prime$ has rational singularities.
	\end{enumerate}
\end{proposition}

\begin{proof}
	\hfill
	\begin{enumerate}[label=(\arabic*), ref=\arabic*]
		\item By \Cref{lem:unit-permanence}\eqref{lem:unit-permanence-flat} and \Cref{lem:birational-basic}\eqref{lem:birational-basic-restrict}, the claim is local on $X$.
		Hence, we may assume that $X$ is affine and integral \cite[\href{https://stacks.math.columbia.edu/tag/033N}{Tag 033N}]{StacksProject}.
		For $i = 1, 2$, denote by $b_i\colon X^{\prime\prime}_i \to X_i$ the morphism $h$ of \Cref{prop:spaces-affine-reduction} for $h_i$.
		By \Cref{prop:spaces-affine-reduction}\eqref{prop:spaces-affine-reduction-scheme} and \Cref{lem:birational-basic}\eqref{lem:birational-basic-composite}, $h_i \circ b_i$ is a proper birational morphism from a regular Noetherian scheme.
		Moreover, by \Cref{prop:spaces-affine-reduction}\eqref{prop:spaces-affine-reduction-unit}, its unit is an isomorphism if, and only if, the unit of $h_i$ is.
		Hence, we may assume that $X_1$ and $X_2$ are schemes.
		By \Cref{lem:birational-basic}\eqref{lem:birational-basic-integral}, these schemes are integral.
		Let $U_2 \subseteq X$ be a dense open subscheme as in \Cref{def:birational-morphism} for $h_2$.
		Since $h_1$ is surjective, $|h_1|^{-1}(|U_2|) \neq \emptyset$.
		By \Cref{lem:birational-dominate} applied to $f = h_1$, $\pi = h_2$, and $U = U_2$, there exist an integral regular Noetherian scheme $V$, a proper birational morphism $a_1\colon V \to X_1$, and a proper morphism $a_2\colon V \to X_2$ such that $h_1 \circ a_1 = h_2 \circ a_2$.
		Then, by \Cref{lem:birational-basic}\eqref{lem:birational-basic-composite}, $h_1 \circ a_1$ is birational.
		Since $h_1 \circ a_1 = h_2 \circ a_2$, loc.\ cit.\ also shows that $a_2$ is birational.
		By \Cref{lem:birational-unit}, the units of $a_1$ and $a_2$ are isomorphisms.
		Applying \Cref{lem:unit-permanence}\eqref{lem:unit-permanence-composite} first to $a_1$ and then to $a_2$, we see that the units of $h_1 \circ a_1 = h_2 \circ a_2$ and of $h_2$ are isomorphisms.

		\item Let $h\colon Z \to \operatorname{Spec}(B)$ be a proper birational morphism with $Z$ a regular scheme.
		Denote by $h^\prime\colon Z \times_{\operatorname{Spec}(B)} \operatorname{Spec}(B^\prime) \to \operatorname{Spec}(B^\prime)$ its base change.
		By \Cref{lem:birational-basic}\eqref{lem:birational-basic-flat} and \Cref{lem:regular-completion}, $h^\prime$ is proper and birational, and its source is a regular scheme.
		Applying \Cref{lem:unit-permanence}\eqref{lem:unit-permanence-flat} to the faithfully flat homomorphism $B \to B^\prime$, we see that the unit of $h$ is an isomorphism if, and only if, the unit of $h^\prime$ is.
		Suppose that $B$ has rational singularities.
		Choose $h$ whose unit is an isomorphism.
		The source of $h^\prime$ is regular, and hence, is normal \cite[\href{https://stacks.math.columbia.edu/tag/0569}{Tag 0569}]{StacksProject}.
		Hence, by \Cref{lem:unit-permanence}\eqref{lem:unit-permanence-normal} applied to $h^\prime$, $B^\prime$ is normal.
		Thus, $B^\prime$ has rational singularities.
		Conversely, suppose that $B^\prime$ has rational singularities.
		By \cite[\href{https://stacks.math.columbia.edu/tag/033G}{Tag 033G}]{StacksProject}, $B$ is normal.
		Hence, by \Cref{thm:resolution}\eqref{thm:resolution-resolve}, $h$ exists.
		By \eqref{prop:rational-well-defined-indep}, the unit of $h^\prime$ is an isomorphism.
		Hence, so is the unit of $h$.
		Thus, $B$ has rational singularities.
		For the second claim, note that the complete local rings $\widehat{A}$ and $\widehat{(\widehat{A})^{\textrm{sh}}}$ are excellent \cite[\href{https://stacks.math.columbia.edu/tag/07QW}{Tag 07QW}]{StacksProject}.
		By \Cref{lem:regular-completion} and \Cref{lem:sh-completion}\eqref{lem:sh-completion-iso}, the homomorphisms $A \to \widehat{A}$ and $\widehat{A} \to \widehat{(\widehat{A})^{\textrm{sh}}}$ satisfy the hypotheses of the first claim.

		\item The local rings of $S$ are quasi-excellent \cite[\href{https://stacks.math.columbia.edu/tag/07QU}{Tag 07QU}]{StacksProject}.
		Let $h\colon \widetilde{S} \to S$ be a proper birational morphism with $\widetilde{S}$ a regular scheme.
		For $s \in S$, denote by $h^\prime\colon \widetilde{S} \times_S \operatorname{Spec}(\mathcal{O}_{S,s}) \to \operatorname{Spec}(\mathcal{O}_{S,s})$ the base change of $h$.
		By \Cref{lem:birational-basic}\eqref{lem:birational-basic-restrict}, $h^\prime$ is proper and birational with regular source.
		It follows from \Cref{lem:unit-permanence}\eqref{lem:unit-permanence-points} that the unit of $h$ is an isomorphism if, and only if, the unit of $h^\prime$ is an isomorphism for every $s \in S$.
		If $S$ has rational singularities, then choosing $h$ with unit an isomorphism shows that every $\mathcal{O}_{S,s}$ has rational singularities.
		Conversely, suppose that all local rings of $S$ have rational singularities.
		Then $S$ is normal.
		Hence, by \Cref{thm:resolution}\eqref{thm:resolution-resolve}, $h$ exists.
		For every $s \in S$, by \eqref{prop:rational-well-defined-indep} applied to $\operatorname{Spec}(\mathcal{O}_{S,s})$, the unit of $h^\prime$ is an isomorphism.
		Hence, $S$ has rational singularities.

		\item The scheme $S^\prime$ is quasi-excellent \cite[\href{https://stacks.math.columbia.edu/tag/0HAC}{Tag 0HAC}]{StacksProject}.
		Pick $s^\prime \in S^\prime$.
		Set $s := a(s^\prime)$.
		The local homomorphism $\mathcal{O}_{S,s} \to \mathcal{O}_{S^\prime,s^\prime}$ of quasi-excellent local rings is flat.
		Its closed fiber is a local ring of an \'{e}tale $\kappa(s)$-algebra, and hence a finite separable field extension of $\kappa(s)$ \cite[\href{https://stacks.math.columbia.edu/tag/00U3}{Tag 00U3}]{StacksProject}.
		By \eqref{prop:rational-well-defined-local}, $\mathcal{O}_{S,s}$ has rational singularities if, and only if, $\mathcal{O}_{S^\prime,s^\prime}$ does.
		By \eqref{prop:rational-well-defined-points}, the first two claims hold.

		Let $X_0 \to X^\prime$ be a surjective \'{e}tale morphism from a Noetherian scheme with rational singularities.
		Consider an \'{e}tale morphism $X_1 \to X^\prime$ from a Noetherian scheme.
		Then $X_0$ is normal.
		Hence, so is $X^\prime$.
		Moreover, $X_0$ and $X_1$ are quasi-excellent (see \Cref{lem:spaces-qe}\eqref{lem:spaces-qe-etale}).
		The fiber product $X_0 \times_{X^\prime} X_1$ is a scheme \cite[\href{https://stacks.math.columbia.edu/tag/025Y}{Tags 025Y} and \href{https://stacks.math.columbia.edu/tag/025W}{025W}]{StacksProject}.
		This scheme is quasi-compact because $X^\prime$ is quasi-separated.
		It is \'{e}tale over $X_0$, and \'{e}tale and surjective over $X_1$.
		Hence, it is Noetherian and, by the first claim, it has rational singularities.
		By the second claim, $X_1$ has rational singularities.
	\end{enumerate}
\end{proof}

\begin{remark}
	\label{rem:birational-definitions}
	Let $h\colon \widetilde{X} \to X$ be a proper birational morphism of Noetherian schemes.
	Suppose that $X$ is normal and $\widetilde{X}$ is reduced.
	Then $\mathcal{O}_X \to h_\ast\mathcal{O}_{\widetilde{X}}$ is an isomorphism.
	Indeed, by \cite[\href{https://stacks.math.columbia.edu/tag/033N}{Tag 033N}]{StacksProject} and \Cref{lem:birational-basic}\eqref{lem:birational-basic-restrict}, we may assume that $X = \operatorname{Spec}(B)$ with $B$ a normal domain.
	By \Cref{lem:birational-basic}\eqref{lem:birational-basic-integral}, $\widetilde{X}$ is integral and its function field is the fraction field of $B$.
	Hence, $\Gamma(\widetilde{X},\mathcal{O}_{\widetilde{X}})$ is a subring of this field containing $B$.
	By \Cref{lem:basic}\eqref{lem:basic-coh}, it is finite over $B$, and hence equal to $B$.
	Moreover, $\mathbf{R}^0h_\ast\mathcal{O}_{\widetilde{X}} = h_\ast\mathcal{O}_{\widetilde{X}}$.
	Thus, for regular $\widetilde{X}$, the condition $\mathcal{O}_X \cong \mathbf{R}h_\ast\mathcal{O}_{\widetilde{X}}$ means that $\mathbf{R}^ih_\ast\mathcal{O}_{\widetilde{X}} = 0$ for $i > 0$.
	By \Cref{prop:rational-well-defined} and \Cref{thm:resolution}\eqref{thm:resolution-resolve}, it follows that \Cref{def:rational} agrees with \cite[Definition 2.7]{Murayama:2025}.
	For varieties in characteristic zero, it agrees with \cite[Definition 5.8]{Kollar/Mori:1998}.
\end{remark}

\begin{corollary}
	\label{cor:rational-forced}
	Let $X$ be a Noetherian algebraic space over $\mathbb{Q}$.
	Suppose that $f\colon Y \to X$ is a proper morphism such that $Y$ is a regular Noetherian algebraic space and $\mathcal{O}_X \cong \mathbf{R}f_\ast\mathcal{O}_Y$.
	Then $X$ is normal.
	If $X$ is quasi-excellent, then $X$ has rational singularities.
	Finally, if $X = \operatorname{Spec}(R)$ for a complete Noetherian local $\mathbb{Q}$-algebra $R$ with closed point $x$, then $R$ is a normal domain with rational singularities and the following conditions are equivalent:
	\begin{enumerate}[label=(\arabic*), ref=\arabic*]
		\item\label{cor:rational-forced-property}
		the ring $R$ has property $(\textrm{EQ})$ (resp.\ $(\textrm{FF})$);
		\item\label{cor:rational-forced-one}
		there exists a proper birational morphism $\pi\colon W \to \operatorname{Spec}(R)$ with $W$ a regular Noetherian algebraic space such that $\Phi^{\{x\}}_\pi$ is an equivalence (resp.\ fully faithful);
		\item\label{cor:rational-forced-all}
		for every proper morphism $g\colon Y^\prime \to \operatorname{Spec}(R)$ with $Y^\prime$ a regular Noetherian algebraic space and $\mathcal{O}_{\operatorname{Spec}(R)} \cong \mathbf{R}g_\ast\mathcal{O}_{Y^\prime}$, $\Phi^{\{x\}}_g$ is an equivalence (resp.\ fully faithful).
	\end{enumerate}
	In \eqref{cor:rational-forced-one}, $\pi$ can be taken projective with $W$ a scheme.
\end{corollary}

\begin{proof}
	Suppose first that $X = \operatorname{Spec}(R)$ for a complete Noetherian local $\mathbb{Q}$-algebra $R$.
	By \Cref{thm:graph}\eqref{thm:graph-base}, $R$ is a normal domain and there exists a projective birational morphism $\pi_0\colon W_0 \to \operatorname{Spec}(R)$ with $W_0$ a regular scheme.
	Then, by \Cref{thm:graph}\eqref{thm:graph-dominate}, $\pi_0$ satisfies $\mathcal{O}_{\operatorname{Spec}(R)} \cong \mathbf{R}(\pi_0)_\ast\mathcal{O}_{W_0}$.
	Since $R$ is excellent \cite[\href{https://stacks.math.columbia.edu/tag/07QW}{Tag 07QW}]{StacksProject}, it follows that $R$ has rational singularities.
	By \Cref{def:ff-supported}, conditions \eqref{cor:rational-forced-property} and \eqref{cor:rational-forced-all} are the same.
	These conditions imply \eqref{cor:rational-forced-one} with $\pi = \pi_0$.
	Moreover, $\pi_0$ is projective and $W_0$ is a scheme.
	Conversely, suppose that \eqref{cor:rational-forced-one} holds for $\pi$.
	Let $g$ be as in \eqref{cor:rational-forced-all}.
	By \Cref{thm:graph}\eqref{thm:graph-equivalence} applied to $g$ and $\pi$ with $T = \{x\}$, $\Phi^{\{x\}}_g$ is an equivalence (resp.\ fully faithful).

	Next, let $X$ and $f$ be arbitrary.
	Choose a surjective \'{e}tale morphism $X_0 \to X$ from an affine scheme (see \Cref{lem:sites-local}\eqref{lem:sites-local-affine}).
	Pick $x_0 \in X_0$.
	Set $B := \mathcal{O}_{X_0,x_0}$.
	The algebraic space $Y \times_X X_0$ is \'{e}tale over $Y$, and hence regular.
	By \Cref{lem:preliminaries-flat-base-change}\eqref{lem:preliminaries-flat-base-change-proper} and \Cref{lem:birational-basic}\eqref{lem:birational-basic-restrict}, the projection $Y \times_X \operatorname{Spec}(B) \to \operatorname{Spec}(B)$ is a proper morphism with regular source.
	Then, by \Cref{lem:regular-completion}, so is the projection $Y \times_X \operatorname{Spec}(\widehat{B}) \to \operatorname{Spec}(\widehat{B})$.
	By \Cref{lem:unit-permanence}\eqref{lem:unit-permanence-flat}, the unit of the latter projection is an isomorphism.
	The complete local case shows that $\widehat{B}$ is a normal domain with rational singularities.
	Hence, $B$ is normal \cite[\href{https://stacks.math.columbia.edu/tag/033G}{Tag 033G}]{StacksProject}.
	It follows that $X_0$ is normal.
	Thus, so is $X$.
	Suppose that $X$ is quasi-excellent.
	Then $X_0$ and $B$ are quasi-excellent (see \Cref{lem:spaces-qe}\eqref{lem:spaces-qe-etale}).
	By \Cref{prop:rational-well-defined}\eqref{prop:rational-well-defined-local}, $B$ has rational singularities.
	Then, by \Cref{prop:rational-well-defined}\eqref{prop:rational-well-defined-points}, $X_0$ has rational singularities.
	Hence, so does $X$ (see \Cref{def:rational} and \Cref{rem:rational-definition}).
\end{proof}

%%%%%%%%%%%%%%%%%%%%%%%%%%%%%%%%%%%
\part{Minimal model program}
\label{sec:part3}
%%%%%%%%%%%%%%%%%%%%%%%%%%%%%%%%%%%

%%%%%%%%%%%%%%%%%%%%%%%%%%%%%%%%%%%%%
\section{Vanishing and rounding}
\label{sec:vanishing-rounding}
%%%%%%%%%%%%%%%%%%%%%%%%%%%%%%%%%%%%%

\begin{notation}
	\label{not:vanishing-conventions}
	In this section, all schemes are schemes over $\mathbb{Q}$.
	Sheaves, sheaf cohomology, and direct images are taken on the Zariski site.
	In particular, prime divisors and strict normal crossings divisors are defined through the local rings of the Zariski topology.
	Dualizing complexes, the functors $g^!$, and trace maps are those of \cite{StacksProject}.
	A conclusion of this section that is used on the small \'{e}tale site is of one of two kinds.
	Either a complex $\mathbf{R}h_\ast\mathcal{F}$ with $\mathcal{F}$ quasi-coherent has no cohomology in positive degrees, or a unit $\mathcal{O}_W \to \mathbf{R}h_\ast\mathcal{O}_Y$ is an isomorphism.
	By \Cref{lem:sites-comparison}\eqref{lem:sites-comparison-morphisms}, both conditions are the same on the two sites.
	Birational morphisms are as in \Cref{def:birational-morphism}.
	Rational singularities are as in \Cref{def:rational}.
\end{notation}

\begin{definition}
	\label{def:vanishing-divisors}
	Let $W$ be a normal Noetherian scheme.
	\begin{enumerate}[label=(\arabic*), ref=\arabic*]
		\item\label{def:vanishing-divisors-weil}
		By \cite[\href{https://stacks.math.columbia.edu/tag/033N}{Tag 033N}]{StacksProject}, $W$ is the disjoint union of finitely many connected components, each of which is a normal integral scheme.
		A \textbf{prime divisor} of $W$ is an integral closed subscheme $P$ of codimension one.
		The local ring of $W$ at the generic point of $P$ is a discrete valuation ring \cite[\href{https://stacks.math.columbia.edu/tag/00PD}{Tag 00PD}]{StacksProject}.
		Denote by $\operatorname{ord}_P$ its normalized valuation on the function field of the connected component containing $P$.
		A \textbf{$\mathbb{Q}$-divisor} on $W$ is a finite formal sum $D = \sum_P d_P P$ of prime divisors with rational coefficients $d_P = \operatorname{coeff}_P(D)$.
		It is a \textbf{Weil divisor} if all its coefficients are integers \cite[(11.13)]{Gortz/Wedhorn:2010}.
		We say that $D$ is \textbf{effective}, written $D \geq 0$, if all its coefficients are non-negative.
		Its support $\operatorname{Supp}(D)$ is the union of the prime divisors with nonzero coefficient.
		The round-up $\lceil D \rceil$ and the round-down $\lfloor D \rfloor$ are taken coefficientwise.
		For a rational function $f$ which is nonzero on every connected component, set $\operatorname{div}(f) := \sum_P \operatorname{ord}_P(f) P$.
		The sheaf $\mathcal{O}_W(D)$ of a Weil divisor $D$ is the following subsheaf of the constant sheaf of rational functions.
		Its sections over an open subscheme $U \subseteq W$ are the rational functions $f$ such that $\operatorname{div}(f)|_V + D|_V \geq 0$ for every connected component $V$ of $U$ on which $f \neq 0$.
		\item\label{def:vanishing-divisors-cartier}
		A $\mathbb{Q}$-divisor $D$ on $W$ is \textbf{$\mathbb{Q}$-Cartier} if there exists an integer $n > 0$ such that $nD$ is a locally principal Weil divisor.
		That is, every point of $W$ has an open neighborhood $U$ with $nD|_U = \operatorname{div}(\psi)$ for a rational function $\psi$ on $U$.
		Let $h\colon Y \to W$ be a morphism from a normal Noetherian scheme which maps every generic point of $Y$ to a generic point of $W$.
		The \textbf{pullback} $h^\ast D$ is the $\mathbb{Q}$-divisor on $Y$ which is given on $|h|^{-1}(U)$ by $\frac{1}{n}\operatorname{div}(h^\ast\psi)$.
		It does not depend on $n$ and $\psi$.
		Moreover, if $D$ is effective, then so is $h^\ast D$.
		Its support is contained in $|h|^{-1}(\operatorname{Supp}(D))$.
	\end{enumerate}
\end{definition}

\begin{definition}
	\label{def:vanishing-snc}
	Let $Y$ be a regular Noetherian scheme.
	A $\mathbb{Q}$-divisor on $Y$, or a closed subset of $Y$ of pure codimension one, has \textbf{strict normal crossings support} if the reduced divisor with the same support is a strict normal crossings divisor.
\end{definition}

\begin{definition}
	\label{def:vanishing-morphisms}
	\hfill
	\begin{enumerate}[label=(\arabic*), ref=\arabic*]
		\item\label{def:vanishing-morphisms-exceptional}
		Let $h\colon Y \to W$ be a proper birational morphism.
		Denote by $U_h$ the largest open subset of $W$ over which $h$ is an isomorphism.
		The \textbf{exceptional locus} of $h$ is $\operatorname{Exc}(h) := Y \setminus |h|^{-1}(U_h)$.
		\item\label{def:vanishing-morphisms-nef}
		Let $h\colon Y \to W$ be a proper morphism.
		For a $\mathbb{Q}$-Cartier divisor on $Y$, the notions $h$-nef and $h$-big are those of \cite[Definition 2.5]{Murayama:2025}.
	\end{enumerate}
\end{definition}

\begin{remark}
	\label{rem:vanishing-divisors}
	\hfill
	\begin{enumerate}[label=(\arabic*), ref=\arabic*]
		\item\label{rem:vanishing-divisors-regular}
		Let $W$ be a normal Noetherian scheme and $U \subseteq W$ be an open subscheme.
		A rational function $f$ on $U$ is regular on $U$ if, and only if, $\operatorname{ord}_P(f) \geq 0$ for every prime divisor $P$ meeting $U$ \cite[Theorem 11.5(ii)]{Matsumura:1986}.
		If $D$ is a Weil divisor on $W$ with $D \leq 0$, then $\mathcal{O}_W(D) \subseteq \mathcal{O}_W$.
		\item\label{rem:vanishing-divisors-snc}
		Let $Y$ be a regular Noetherian scheme.
		A reduced divisor $D$ on $Y$ is a strict normal crossings divisor if, and only if, it satisfies the following condition.
		For every $y \in Y$, the components of $D$ through $y$ have local equations at $y$ which form part of a regular system of parameters of $\mathcal{O}_{Y,y}$.
		Indeed, suppose that this condition holds.
		Since $\mathcal{O}_{Y,y}$ is factorial \cite[\href{https://stacks.math.columbia.edu/tag/0AG0}{Tag 0AG0}]{StacksProject}, the ideal of $D$ at $y$ is generated by the product of these local equations.
		Conversely, suppose that $D$ is a strict normal crossings divisor which is cut out at $y$ by a product $x_1 \cdots x_r$ of elements which form part of a regular system of parameters.
		Then the $x_i$ are pairwise non-associate prime elements \cite[\href{https://stacks.math.columbia.edu/tag/00NQ}{Tag 00NQ}]{StacksProject}.
		Hence, these elements are local equations of the components of $D$ through $y$.
		In particular, a reduced divisor whose support is contained in a strict normal crossings divisor is a strict normal crossings divisor.
		\item\label{rem:vanishing-divisors-nef}
		Let $h\colon Y \to W$ be a proper morphism.
		If $h$ is birational, then every $\mathbb{Q}$-Cartier divisor on $Y$ is $h$-big.
		Indeed, the fiber of $h$ over a generic point of $W$ is a single point.
		Next, let $h\colon Y \to W$ and $\pi\colon W \to X$ be proper morphisms of Noetherian schemes.
		Suppose that $Y$ and $W$ are normal, $h$ is birational, and $M$ is a $\pi$-nef $\mathbb{Q}$-Cartier divisor on $W$.
		Then $h^\ast M$ is $(\pi \circ h)$-nef and $h$-nef.
		Indeed, let $C$ be an integral proper curve in the fiber of $\pi \circ h$ over a point $x \in X$.
		We apply \cite[\href{https://stacks.math.columbia.edu/tag/0BET}{Tag 0BET}]{StacksProject} to the morphism $Y \times_X \operatorname{Spec}(\kappa(x)) \to W \times_X \operatorname{Spec}(\kappa(x))$ of proper $\kappa(x)$-schemes.
		If $h(C)$ is a point, then the degree of $h^\ast M$ on $C$ is zero.
		Otherwise, it is the degree of $C \to h(C)$ times the degree of $M$ on $h(C)$, and hence, non-negative.
		Finally, let $C$ be an integral proper curve in the fiber $Y \times_W \operatorname{Spec}(\kappa(w))$ of $h$ over a point $w \in W$.
		Pick an integer $n > 0$ such that $nM$ is Cartier.
		Then, by \Cref{def:vanishing-divisors}\eqref{def:vanishing-divisors-cartier}, $\mathcal{O}_Y(nh^\ast M) \cong h^\ast\mathcal{O}_W(nM)$.
		Its restriction to $Y \times_W \operatorname{Spec}(\kappa(w))$ is the pullback of an invertible module on $\operatorname{Spec}(\kappa(w))$.
		This invertible module is trivial.
		Hence, the degree of $h^\ast M$ on $C$ is zero.
		Thus, $h^\ast M$ is also $h$-nef.
	\end{enumerate}
\end{remark}

\begin{lemma}
	\label{lem:vanishing-strict}
	Let $h\colon Y \to W$ be a proper birational morphism of Noetherian schemes.
	Suppose that $W$ is normal and $Y$ is reduced.
	Then $U_h$ contains every point of $W$ of codimension at most one.
	Consequently, for every prime divisor $P$ of $W$, there exists a unique prime divisor $h^{-1}_\ast P$ of $Y$ whose generic point lies in $|h|^{-1}(U_h)$ and maps to the generic point of $P$.
	It is the \textbf{strict transform} of $P$.
	Moreover, $h$ induces an isomorphism of the local rings at the two generic points.
	A prime divisor of $Y$ which is not a strict transform is called \textbf{$h$-exceptional}.
	An $h$-exceptional prime divisor is contained in $\operatorname{Exc}(h)$.
	If $Y$ is normal, then $\operatorname{coeff}_{h^{-1}_\ast P}(h^\ast D) = \operatorname{coeff}_P(D)$ for every prime divisor $P$ of $W$ and every $\mathbb{Q}$-Cartier divisor $D$ on $W$.
\end{lemma}

\begin{proof}
	By \Cref{rem:birational-schemes}, $h$ is birational in the sense of \cite[\href{https://stacks.math.columbia.edu/tag/01RO}{Tag 01RO}]{StacksProject}.
	The local rings of $W$ at points of codimension one are discrete valuation rings.
	Hence, by \cite[\href{https://stacks.math.columbia.edu/tag/0BFP}{Tag 0BFP}, parts (1) and (2)]{StacksProject}, $U_h$ contains every point of codimension at most one.
	Let $P$ be a prime divisor of $W$ with generic point $\xi$.
	As $\xi \in U_h$, exactly one point $y \in Y$ lies over $\xi$ and $\mathcal{O}_{W,\xi} \to \mathcal{O}_{Y,y}$ is an isomorphism.
	Thus, $\dim \mathcal{O}_{Y,y} = 1$.
	The closure of $y$ is the unique prime divisor $h^{-1}_\ast P$ with the stated properties.
	Similarly, let $F$ be a prime divisor of $Y$ whose generic point $y^\prime$ lies in $|h|^{-1}(U_h)$.
	Then $F$ is the strict transform of the closure of $h(y^\prime)$.
	It follows that the generic point of an $h$-exceptional prime divisor lies in $\operatorname{Exc}(h)$.
	Since $\operatorname{Exc}(h)$ is closed, the divisor lies in $\operatorname{Exc}(h)$ as well.
	Finally, suppose that $Y$ is normal and that $nD = \operatorname{div}(\psi)$ near $\xi$.
	Since $h$ identifies the two valuation rings, $\operatorname{ord}_{h^{-1}_\ast P}(h^\ast\psi) = \operatorname{ord}_P(\psi)$.
\end{proof}

\begin{reminder}
	\label{remind:vanishing-dualizing}
	\hfill
	\begin{enumerate}[label=(\arabic*), ref=\arabic*]
		\item\label{remind:vanishing-dualizing-complexes}
		For dualizing complexes, see \cite[Chapter V]{Hartshorne:1966}, \cite{Conrad:2000}, and \cite[\href{https://stacks.math.columbia.edu/tag/0A7B}{Tag 0A7B}]{StacksProject}.
		On a connected Noetherian scheme, a dualizing complex is unique up to tensoring with an invertible sheaf and shifting \cite[\href{https://stacks.math.columbia.edu/tag/0ATP}{Tags 0ATP} and \href{https://stacks.math.columbia.edu/tag/0FPG}{0FPG}]{StacksProject}.
		The stalk of a dualizing complex at a point is a dualizing complex of the local ring.
		See \cite[\href{https://stacks.math.columbia.edu/tag/0A87}{Tags 0A87} and \href{https://stacks.math.columbia.edu/tag/0A7G}{0A7G}]{StacksProject}.
		A dualizing complex of a regular local ring $A$ is isomorphic to $A[n]$ for an integer $n$.
		See \cite[\href{https://stacks.math.columbia.edu/tag/0AWX}{Tags 0AWX}, \href{https://stacks.math.columbia.edu/tag/0HB2}{0HB2}, \href{https://stacks.math.columbia.edu/tag/0A7F}{0A7F}, and \href{https://stacks.math.columbia.edu/tag/0FNT}{0FNT}]{StacksProject}.
		Let $W$ be a Noetherian scheme with a dualizing complex $\omega^\bullet_W$ and $g\colon Y \to W$ be a separated morphism of finite type.
		Then $g^!\omega^\bullet_W$ is a dualizing complex on $Y$ \cite[\href{https://stacks.math.columbia.edu/tag/0AA3}{Tag 0AA3}]{StacksProject}.
		If $g$ is \'{e}tale, then $g^! \cong \mathbf{L}g^\ast$ \cite[\href{https://stacks.math.columbia.edu/tag/0FWI}{Tags 0FWI} and \href{https://stacks.math.columbia.edu/tag/0AU0}{0AU0}]{StacksProject}.
		For a separated morphism of finite type $f\colon Y^\prime \to Y$, we have $(g \circ f)^! \cong f^! \circ g^!$ \cite[\href{https://stacks.math.columbia.edu/tag/0ATX}{Tags 0ATX} and \href{https://stacks.math.columbia.edu/tag/0ATY}{0ATY}]{StacksProject}.
		\item\label{remind:vanishing-dualizing-trace}
		Let $g\colon Y \to W$ be a proper morphism of Noetherian schemes.
		The derived direct image $\mathbf{R}g_\ast\colon D_{\operatorname{qc}}(Y) \to D_{\operatorname{qc}}(W)$ has a right adjoint \cite[\href{https://stacks.math.columbia.edu/tag/0A9E}{Tag 0A9E}]{StacksProject}.
		Whenever $g^!$ is defined as in \eqref{remind:vanishing-dualizing-complexes}, it is the restriction of this right adjoint to $D^+_{\operatorname{qc}}(W)$ \cite[\href{https://stacks.math.columbia.edu/tag/0AU3}{Tag 0AU3}, item (2)]{StacksProject}.
		For proper $g$, we write $g^!$ for this restriction in all cases.
		Given $M \in D^+_{\operatorname{qc}}(W)$, the counit $\operatorname{Tr}_{g,M}\colon \mathbf{R}g_\ast g^!M \to M$ is the \textbf{trace map} \cite[\href{https://stacks.math.columbia.edu/tag/0AWG}{Tag 0AWG}]{StacksProject}.
		The adjunction bijection $\operatorname{Hom}(L, g^!M) \to \operatorname{Hom}(\mathbf{R}g_\ast L, M)$ is $\varphi \mapsto \operatorname{Tr}_{g,M} \circ \mathbf{R}g_\ast\varphi$.
		Suppose that $g$ is finite.
		Then
		\begin{displaymath}
			\mathbf{R}g_\ast g^!M \cong \operatorname{\mathbf{R}\mathcal{H}\! \mathit{om}}_{\mathcal{O}_W}(g_\ast\mathcal{O}_Y, M)
		\end{displaymath}
		as complexes of $g_\ast\mathcal{O}_Y$-modules.
		Moreover, $\operatorname{Tr}_{g,M}$ is induced by $\mathcal{O}_W \to g_\ast\mathcal{O}_Y$.
		See \cite[\href{https://stacks.math.columbia.edu/tag/0AX2}{Tags 0AX2} and \href{https://stacks.math.columbia.edu/tag/0AX3}{0AX3}]{StacksProject}.
	\end{enumerate}
\end{reminder}

\begin{lemma}
	\label{lem:vanishing-trace}
	Let $h\colon Y \to W$ be a proper morphism of Noetherian schemes and $M \in D^+_{\operatorname{qc}}(W)$.
	Then the following hold:
	\begin{enumerate}[label=(\arabic*), ref=\arabic*]
		\item\label{lem:vanishing-trace-composition}
		Let $g\colon Y^\prime \to Y$ be a proper morphism.
		Then there exists a unique isomorphism $\psi\colon (h \circ g)^!M \to g^!h^!M$ such that
		\begin{displaymath}
			\operatorname{Tr}_{h \circ g,M} = \operatorname{Tr}_{h,M} \circ \mathbf{R}h_\ast(\operatorname{Tr}_{g,h^!M}) \circ \mathbf{R}(h \circ g)_\ast\psi.
		\end{displaymath}
		\item\label{lem:vanishing-trace-flat}
		Let $p\colon W^\prime \to W$ be a flat morphism of Noetherian schemes.
		Denote by $p^\prime\colon Y \times_W W^\prime \to Y$ and $h^\prime\colon Y \times_W W^\prime \to W^\prime$ the projections.
		Write $\beta\colon \mathbf{L}p^\ast \circ \mathbf{R}h_\ast \to \mathbf{R}(h^\prime)_\ast \circ \mathbf{L}(p^\prime)^\ast$ for the flat base change isomorphism.
		Suppose that $p$ is an open immersion, or that $W$ and $W^\prime$ are affine.
		Then there exists an isomorphism $\alpha\colon \mathbf{L}(p^\prime)^\ast h^!M \to (h^\prime)^!\mathbf{L}p^\ast M$ such that
		\begin{displaymath}
			\mathbf{L}p^\ast\operatorname{Tr}_{h,M} = \operatorname{Tr}_{h^\prime,\mathbf{L}p^\ast M} \circ \mathbf{R}(h^\prime)_\ast\alpha \circ \beta.
		\end{displaymath}
		\item\label{lem:vanishing-trace-iso}
		Suppose that $h$ is an isomorphism over an open subscheme $W_1 \subseteq W$.
		Then $\operatorname{Tr}_{h,M}|_{W_1}$ is an isomorphism.
	\end{enumerate}
\end{lemma}

\begin{proof}
	\hfill
	\begin{enumerate}[label=(\arabic*), ref=\arabic*]
		\item
		By \cite[\href{https://stacks.math.columbia.edu/tag/0D5T}{Tags 0D5T} and \href{https://stacks.math.columbia.edu/tag/0A9I}{0A9I}]{StacksProject}, $\mathbf{R}(h \circ g)_\ast \cong \mathbf{R}h_\ast \circ \mathbf{R}g_\ast$ and $h^!M \in D^+_{\operatorname{qc}}(Y)$.
		Consider the functor $L \mapsto \operatorname{Hom}(\mathbf{R}(h \circ g)_\ast L, M)$ on $D_{\operatorname{qc}}(Y^\prime)$.
		By the adjunction bijections for $g$ and $h$, $g^!h^!M$ with $\operatorname{Tr}_{h,M} \circ \mathbf{R}h_\ast(\operatorname{Tr}_{g,h^!M})$ represents it.
		Likewise, $(h \circ g)^!M$ with $\operatorname{Tr}_{h \circ g,M}$ represents this functor.
		By \cite[\href{https://stacks.math.columbia.edu/tag/001P}{Tag 001P}]{StacksProject}, the claim holds.
		\item
		By \cite[\href{https://stacks.math.columbia.edu/tag/08IB}{Tag 08IB}]{StacksProject}, $\beta$ is an isomorphism.
		Let $\alpha$ be the base change map of \cite[\href{https://stacks.math.columbia.edu/tag/0AA5}{Tag 0AA5}]{StacksProject}.
		By \cite[\href{https://stacks.math.columbia.edu/tag/0A9N}{Tags 0A9N} and \href{https://stacks.math.columbia.edu/tag/0A9P}{0A9P}]{StacksProject}, if $p$ is an open immersion, then $\alpha$ is an isomorphism.
		By \cite[\href{https://stacks.math.columbia.edu/tag/0AA8}{Tag 0AA8}, case (3)]{StacksProject}, if $W$ and $W^\prime$ are affine, then $\alpha$ is an isomorphism.
		The displayed identity is \cite[\href{https://stacks.math.columbia.edu/tag/0B6J}{Tag 0B6J}]{StacksProject}.
		\item
		By \eqref{lem:vanishing-trace-flat} applied to the open immersion $W_1 \to W$, we may assume that $h$ is an isomorphism.
		Then $\mathbf{R}h_\ast$ is an equivalence.
		Hence, the counit $\operatorname{Tr}_{h,M}$ of the adjunction is an isomorphism \cite[\href{https://stacks.math.columbia.edu/tag/07RB}{Tag 07RB}]{StacksProject}.
	\end{enumerate}
\end{proof}

\begin{definition}
	\label{def:pairs}
	Let $W$ be a normal excellent Noetherian scheme over $\mathbb{Q}$.
	Suppose that $W$ has a dualizing complex $\omega^\bullet_W$.
	\begin{enumerate}[label=(\arabic*), ref=\arabic*]
		\item\label{def:pairs-canonical}
		Let $W_1$ be a connected component of $W$ with generic point $\eta$ and $P$ be a prime divisor of $W_1$ with generic point $\xi$.
		The stalks of $\omega^\bullet_W$ at $\eta$ and at $\xi$ are dualizing complexes of the field $\kappa(\eta)$ and of the discrete valuation ring $\mathcal{O}_{W,\xi}$.
		Hence, these stalks are isomorphic to $\kappa(\eta)[-m]$ and to $\mathcal{O}_{W,\xi}[-m^\prime]$ for integers $m$ and $m^\prime$.
		Since $\eta$ is a generalization of $\xi$, we have $m^\prime = m$.
		In particular, $m$ depends only on $W_1$.
		Thus, the coherent sheaf $\omega_{W_1} := \mathcal{H}^m(\omega^\bullet_W|_{W_1})$ is free of rank one at all points of codimension at most one.
		A \textbf{rational section} is a nonzero element $s$ of its stalk at $\eta$.
		Write $s = \pi^{n_P}g$, where $g$ generates the stalk of $\omega_{W_1}$ at $\xi$, $\pi$ is a uniformizer of $\mathcal{O}_{W,\xi}$, and $n_P \in \mathbb{Z}$.
		Since $s$ generates $\omega_{W_1}$ over a dense open subset, $n_P = 0$ for all but finitely many $P$.
		The Weil divisor $K_{W_1} := \sum_P n_P P$ is the \textbf{canonical divisor associated with $\omega^\bullet_W$ and $s$}.
		Let $K_W$ be the sum of these divisors over all connected components.
		For a nonzero rational function $f$ on $W_1$, replacing $s$ by $fs$ changes $K_{W_1}$ by $\operatorname{div}(f)$.
		An isomorphism $\varphi\colon \omega^\bullet_W \to \omega^{\prime\bullet}_W$ of dualizing complexes \textbf{transports} $(\omega^\bullet_W, s)$ to $(\omega^{\prime\bullet}_W, \mathcal{H}^m(\varphi)(s))$.
		The two pairs define the same canonical divisor.

		Let $h\colon Y \to W$ be a proper birational morphism with $Y$ normal.
		Then $Y$ is excellent \cite[\href{https://stacks.math.columbia.edu/tag/0HAC}{Tag 0HAC}]{StacksProject}.
		Moreover, $h^!\omega^\bullet_W$ is a dualizing complex on $Y$.
		Let $w \in W$ be a point of codimension at most one and $y$ be the unique point of $Y$ over $w$.
		Then, by \Cref{lem:vanishing-strict}, $\mathcal{O}_{Y,y} = \mathcal{O}_{W,w}$.
		Since $w \in U_h$, the restriction of $\operatorname{Tr}_{h,\omega^\bullet_W}$ to a neighborhood of $w$ is an isomorphism (see \Cref{lem:vanishing-trace}\eqref{lem:vanishing-trace-iso}).
		Taking $\mathcal{H}^m$ and stalks at $w$ gives an isomorphism of $\mathcal{O}_{W,w}$-modules $\tau_w\colon \mathcal{H}^m(h^!\omega^\bullet_W)_y \to \mathcal{H}^m(\omega^\bullet_W)_w$.
		Moreover, the stalk of $h^!\omega^\bullet_W$ at $y$ is concentrated in degree $m$.
		If $w \in W_1$, then the localization of $\tau_w$ is $\tau_\eta$.
		Set $s_Y := \tau_\eta^{-1}(s)$ at the generic point of $Y$ over $\eta$.
		Throughout, $K_Y$ denotes the canonical divisor associated with $h^!\omega^\bullet_W$ and $s_Y$.
		We say that $K_Y$ is defined by \textbf{the same rational section} as $K_W$.
		Since $\tau_\xi$ maps generators to generators, $K_Y$ has the same coefficient at $h^{-1}_\ast P$ as $K_W$ at $P$.
		Two right adjoints of $\mathbf{R}h_\ast$ differ by a unique isomorphism compatible with the counits.
		It transports one choice of $(h^!\omega^\bullet_W, s_Y)$ to the other.
		Thus, $K_Y$ does not depend on the choice of the right adjoint.
		In particular, if $h$ is the identity, then $K_Y = K_W$.
		\item\label{def:pairs-pair}
		A \textbf{pair} $(W,\Delta)$ is $W$ with an effective $\mathbb{Q}$-divisor $\Delta$ such that $K_W + \Delta$ is $\mathbb{Q}$-Cartier.
		\item\label{def:pairs-log-resolution}
		Let $B$ be a $\mathbb{Q}$-divisor on $W$.
		A \textbf{log resolution} of $(W,B)$ is a projective birational morphism $h\colon Y \to W$ such that $Y$ is regular, $\operatorname{Exc}(h)$ has pure codimension one, and $\operatorname{Exc}(h) \cup h^{-1}_\ast(\operatorname{Supp}(B))$ is the support of a strict normal crossings divisor.
		Here $h^{-1}_\ast(\operatorname{Supp}(B))$ is the union of the strict transforms of the components of $B$.
		\item\label{def:pairs-discrepancy}
		Let $\Delta$ be a $\mathbb{Q}$-divisor on $W$, not necessarily effective, such that $K_W + \Delta$ is $\mathbb{Q}$-Cartier.
		Consider a proper birational morphism $h\colon Y \to W$ with $Y$ normal.
		Write $h^{-1}_\ast\Delta := \sum_P \operatorname{coeff}_P(\Delta) h^{-1}_\ast P$.
		By \eqref{def:pairs-canonical} and \Cref{lem:vanishing-strict}, the $\mathbb{Q}$-divisor $K_Y + h^{-1}_\ast\Delta - h^\ast(K_W + \Delta)$ has coefficient zero at every strict transform.
		Hence, it is a sum $\sum_F a(F, W,\Delta)F$ in which every $F$ is an $h$-exceptional prime divisor.
		The number $a(F, W,\Delta)$ is the \textbf{discrepancy} of $F$ with respect to $(W,\Delta)$.
		For a strict transform, set $a(h^{-1}_\ast P, W,\Delta) := -\operatorname{coeff}_P(\Delta)$.
		Then
		\begin{displaymath}
			K_Y - h^\ast(K_W+\Delta) = \sum_F a(F, W,\Delta)F,
		\end{displaymath}
		where the sum runs over all prime divisors of $Y$.
		\item\label{def:pairs-singularities}
		A pair $(W,\Delta)$ is \textbf{klt} (Kawamata log terminal) if $a(F, W,\Delta) > -1$ for every prime divisor $F$ of every normal scheme $Y$ with a proper birational morphism $h\colon Y \to W$.
		It is \textbf{canonical} if $\operatorname{coeff}_P(\Delta) \leq 1$ for all $P$ and $a(F, W,\Delta) \geq 0$ for every such $h$ and every $h$-exceptional $F$.
		\item\label{def:pairs-klt-type}
		The scheme $W$ is \textbf{of klt type} if there exists an effective $\mathbb{Q}$-divisor $\Delta$ on $W$ such that $(W,\Delta)$ is a klt pair.
		An excellent normal local $\mathbb{Q}$-algebra $A$ with a dualizing complex is of klt type if $\operatorname{Spec}(A)$ is.
	\end{enumerate}
\end{definition}

\begin{lemma}
	\label{lem:vanishing-same-section}
	Let $W$ and $\omega^\bullet_W$ be as in \Cref{def:pairs} and $s$ be a rational section.
	Consider a proper birational morphism $h\colon Y \to W$ with $Y$ normal.
	Then the following hold:
	\begin{enumerate}[label=(\arabic*), ref=\arabic*]
		\item\label{lem:vanishing-same-section-composition}
		Let $g\colon Y^\prime \to Y$ be a proper birational morphism with $Y^\prime$ normal.
		Denote by $K_{Y^\prime}$ the canonical divisor associated with $h \circ g$, $\omega^\bullet_W$, and $s$.
		Then $K_{Y^\prime}$ is the canonical divisor associated with $g$, the dualizing complex $h^!\omega^\bullet_W$ of $Y$, and its rational section $s_Y$.
		\item\label{lem:vanishing-same-section-open}
		Let $W_1 \subseteq W$ be an open subscheme.
		Denote by $h_1\colon Y \times_W W_1 \to W_1$ the restriction of $h$.
		The restriction of $s$ consists of its components at the generic points in $W_1$.
		Then $K_Y|_{Y \times_W W_1}$ is the canonical divisor associated with $h_1$, the dualizing complex $\omega^\bullet_W|_{W_1}$, and the restriction of $s$.
		\item\label{lem:vanishing-same-section-choices}
		Let $\Delta$ be a $\mathbb{Q}$-divisor on $W$, not necessarily effective, such that $K_W+\Delta$ is $\mathbb{Q}$-Cartier.
		Then $K_W + \Delta$ is $\mathbb{Q}$-Cartier for every choice of $\omega^\bullet_W$ and $s$.
		Moreover, $K_Y - h^\ast(K_W+\Delta)$ does not depend on this choice.
		Hence, neither do the discrepancies $a(F,W,\Delta)$.
	\end{enumerate}
\end{lemma}

\begin{proof}
	Write $\tau^h_w$ for the isomorphism $\tau_w$ of \Cref{def:pairs}\eqref{def:pairs-canonical}.

	\begin{enumerate}[label=(\arabic*), ref=\arabic*]
		\item
		Let $\psi\colon (h \circ g)^!\omega^\bullet_W \to g^!h^!\omega^\bullet_W$ be the isomorphism of \Cref{lem:vanishing-trace}\eqref{lem:vanishing-trace-composition}.
		Pick a generic point $\eta$ of $W$.
		Denote by $y$ and $y^\prime$ the points of $Y$ and of $Y^\prime$ over $\eta$.
		The morphisms $h$ and $h \circ g$ are isomorphisms over an open neighborhood of $\eta$.
		Moreover, $g$ is an isomorphism over its inverse image in $Y$.
		Taking $\mathcal{H}^m$ and stalks at $\eta$ in the identity of \Cref{lem:vanishing-trace}\eqref{lem:vanishing-trace-composition} gives
		\begin{displaymath}
			\tau^{h \circ g}_\eta = \tau^h_\eta \circ \tau^g_y \circ \mathcal{H}^m(\psi)_{y^\prime}.
		\end{displaymath}
		Hence, $\mathcal{H}^m(\psi)(s_{Y^\prime}) = (\tau^g_y)^{-1}(s_Y)$.
		Thus, $\psi$ transports $((h \circ g)^!\omega^\bullet_W, s_{Y^\prime})$ to the data which define the second divisor.
		\item
		The divisor $K_Y|_{Y \times_W W_1}$ is the canonical divisor associated with $(h^!\omega^\bullet_W)|_{Y \times_W W_1}$ and $s_Y$.
		Denote by $\alpha\colon (h^!\omega^\bullet_W)|_{Y \times_W W_1} \to h_1^!(\omega^\bullet_W|_{W_1})$ the isomorphism of \Cref{lem:vanishing-trace}\eqref{lem:vanishing-trace-flat}.
		Let $\eta \in W_1$ be a generic point of $W$ and $y$ be the point over $\eta$.
		Since $\alpha$ is compatible with the traces, $\tau^{h_1}_\eta \circ \mathcal{H}^m(\alpha)_y = \tau^h_\eta$.
		Hence, $\alpha$ transports $((h^!\omega^\bullet_W)|_{Y \times_W W_1}, s_Y)$ to $h_1^!(\omega^\bullet_W|_{W_1})$ with the rational section defined through $h_1$.
		\item
		Let $\omega^{\prime\bullet}_W$ be another dualizing complex with a rational section $s^\prime$.
		For every point of $W$, there exist an affine open neighborhood $W_2$ and an isomorphism $\omega^{\prime\bullet}_W|_{W_2} \cong \omega^\bullet_W|_{W_2}[n]$ for an integer $n$.
		See \cite[\href{https://stacks.math.columbia.edu/tag/0A87}{Tags 0A87}, \href{https://stacks.math.columbia.edu/tag/0A7F}{0A7F}, and \href{https://stacks.math.columbia.edu/tag/0FNT}{0FNT}]{StacksProject}.
		By \eqref{lem:vanishing-same-section-open}, the claims are local on $W$.
		Hence, we may assume that $W = W_2$.
		Fix an isomorphism $\varphi\colon \omega^{\prime\bullet}_W \to \omega^\bullet_W[n]$.
		Denote by $s^{\prime\prime}$ the image of $s^\prime$.
		The naturality of the trace gives
		\begin{displaymath}
			\operatorname{Tr}_{h,\omega^\bullet_W[n]} \circ \mathbf{R}h_\ast h^!\varphi = \varphi \circ \operatorname{Tr}_{h,\omega^{\prime\bullet}_W}.
		\end{displaymath}
		Hence, $\varphi$ and $h^!\varphi$ transport the data defining $K_W$ and $K_Y$ for $(\omega^{\prime\bullet}_W, s^\prime)$ to those for $(\omega^\bullet_W[n], s^{\prime\prime})$.
		Therefore, neither divisor changes.
		Moreover, both $h^!(\omega^\bullet_W[n])$ with $\operatorname{Tr}_{h,\omega^\bullet_W[n]}$ and $(h^!\omega^\bullet_W)[n]$ with $\operatorname{Tr}_{h,\omega^\bullet_W}[n]$ represent the functor
		\begin{displaymath}
			L \mapsto \operatorname{Hom}(\mathbf{R}h_\ast L, \omega^\bullet_W[n]).
		\end{displaymath}
		The resulting isomorphism $h^!(\omega^\bullet_W[n]) \to (h^!\omega^\bullet_W)[n]$ is compatible with these traces.
		Hence, $K_W$ and $K_Y$ are the same for $\omega^\bullet_W[n]$ and for $\omega^\bullet_W$ with the rational section $s^{\prime\prime}$ of
		\begin{displaymath}
			\mathcal{H}^{m-n}(\omega^\bullet_W[n]) = \mathcal{H}^m(\omega^\bullet_W).
		\end{displaymath}
		It remains to compare the rational sections $s^{\prime\prime}$ and $s$ of $\omega^\bullet_W$.
		Write $s^{\prime\prime} = fs$ with a rational function $f$ which is nonzero on every connected component of $W$.
		Since $\tau^h_\eta$ is $\kappa(\eta)$-linear, the section $fs$ gives the section $(h^\ast f)s_Y$ on $Y$.
		Thus, $K_W$ changes by $\operatorname{div}(f)$, and $K_Y$ changes by $\operatorname{div}(h^\ast f) = h^\ast\operatorname{div}(f)$.
		Consequently, $K_W + \Delta$ remains $\mathbb{Q}$-Cartier, and $K_Y - h^\ast(K_W+\Delta)$ does not change.
	\end{enumerate}
\end{proof}

\begin{remark}
	\label{rem:vanishing-pairs-choices}
	By \Cref{lem:vanishing-same-section}\eqref{lem:vanishing-same-section-choices}, \Cref{def:pairs}\eqref{def:pairs-pair} and \eqref{def:pairs-discrepancy}--\eqref{def:pairs-klt-type} do not depend on the choice of $\omega^\bullet_W$ and $s$.
\end{remark}

\begin{remark}
	\label{rem:vanishing-comparison}
	The definitions of \Cref{def:pairs} are those of \cite[Definitions 6.1, 6.2, 6.4, and 6.6]{Lyu/Murayama:2022}, written for schemes.
	These refer to \cite[Definitions 1.5, 2.4, and 2.8]{Kollar:2013}.
	In \cite[Definition 1.5]{Kollar:2013}, schemes are considered over a regular base scheme.
	As noted before \cite[Definition 6.6]{Lyu/Murayama:2022}, this base is not needed for \cite[Definition 6.6]{Lyu/Murayama:2022} to make sense because a dualizing complex is assumed there.
	Moreover, if $W$ is regular, then $W$ itself is a regular base scheme.
	In this case, schemes proper over $W$ are of finite type over this base.
	The canonical sheaf of a connected component of $W$ in the sense of \cite[Definition 1.6]{Kollar:2013} is the lowest cohomology sheaf of a dualizing complex.
	Near the points of codimension at most one, such a complex differs from $\omega^\bullet_W$ by an invertible sheaf and a shift.
	Hence, the canonical divisor classes agree.
	Since \cite[Definition 2.4]{Kollar:2013} compares the canonical divisors through the trace isomorphism $\tau$, it follows from \Cref{lem:vanishing-same-section}\eqref{lem:vanishing-same-section-choices} that the discrepancies agree.

	In \cite[Definition 2.8]{Kollar:2013}, the definitions are formulated under three conventions.
	First, $\dim W \geq 2$.
	Second, $\Delta$ is a subboundary, i.e.\ a $\mathbb{Q}$-divisor with coefficients $\leq 1$ which need not be effective.
	Third, divisors over $W$ live on birational models which need be neither proper nor of finite type over $W$ \cite[Definition 1.11]{Kollar:2013}.
	Let $G$ be a prime divisor on a normal integral scheme $Y$ which is separated, birational, and of finite type over $W$.
	Then $G$ is the birational transform of a prime divisor with the same discrepancy on a normal integral scheme proper and birational over $W$.
	Indeed, by Nagata's theorem, $Y$ is an open subscheme of a scheme proper over $W$ \cite[\href{https://stacks.math.columbia.edu/tag/0F41}{Tag 0F41}]{StacksProject}.
	Endow the closure of $Y$ in this scheme with its reduced structure.
	Consider its normalization.
	It is finite over this closure and an isomorphism over $Y$.
	See \cite[\href{https://stacks.math.columbia.edu/tag/0HAC}{Tags 0HAC}, \href{https://stacks.math.columbia.edu/tag/07QV}{07QV}, and \href{https://stacks.math.columbia.edu/tag/035S}{035S}]{StacksProject}.
	Hence, it is a normal integral scheme $\overline{Y}$ which is proper and birational over $W$ and contains $Y$ as a dense open subscheme.
	The closure of $G$ in $\overline{Y}$ has the same local ring as $G$.
	Moreover, the discrepancy of a prime divisor depends only on its local ring in the function field \cite[Definition 2.4]{Kollar:2013}.
	Hence, for models of finite type over $W$, the two definitions agree.
	Finally, suppose that $\dim W = 1$.
	Then $W$ is regular.
	By \Cref{lem:vanishing-strict}, every proper birational morphism from a normal scheme to $W$ is an isomorphism.
	Hence, $(W,\Delta)$ is klt if, and only if, all coefficients of $\Delta$ are $< 1$.
	This is the convention of \cite[Definition 2.8]{Kollar:2013} in dimension one.
\end{remark}

\begin{lemma}
	\label{lem:vanishing-discrepancies}
	Let $W$ be as in \Cref{def:pairs} and $\Delta$ be a $\mathbb{Q}$-divisor on $W$ such that $K_W + \Delta$ is $\mathbb{Q}$-Cartier.
	Consider a proper birational morphism $h\colon Y \to W$ with $Y$ normal.
	Then the following hold:
	\begin{enumerate}[label=(\arabic*), ref=\arabic*]
		\item\label{lem:vanishing-discrepancies-model}
		Let $g\colon Y^\prime \to Y$ be a proper birational morphism with $Y^\prime$ normal and $F$ be a prime divisor of $Y$.
		For $k = 1, 2$, let $h_k\colon Y_k \to W$ be a proper birational morphism with $Y_k$ normal and $F_k \subseteq Y_k$ be a prime divisor.
		Then $a(g^{-1}_\ast F, W,\Delta) = a(F, W,\Delta)$.
		More generally, if the generic points of $F_1$ and $F_2$ have the same image $w$ in $W$ and the same local ring inside the function field of the component of $W$ containing $w$, then $a(F_1, W,\Delta) = a(F_2, W,\Delta)$.
		If $W$ is separated, then the condition on the image is automatic.
		\item\label{lem:vanishing-discrepancies-snc}
		Suppose that $W$ is regular and that $\Delta$ has strict normal crossings support and all coefficients $< 1$.
		Then $a(G, W,\Delta) > -1$ for every prime divisor $G$ of $Y$.
		\item\label{lem:vanishing-discrepancies-one}
		Assume that $\Delta$ is effective.
		Set $B := h^\ast(K_W+\Delta) - K_Y$.
		Suppose that $a(G, Y,B) > -1$ for every prime divisor $G$ of every normal scheme proper and birational over $Y$ (e.g.\ if $Y$ is regular and $B$ has strict normal crossings support and all coefficients $< 1$).
		Then $(W,\Delta)$ is klt.
		In particular, $(W,\Delta)$ is klt if, and only if, the following holds for one log resolution $h$ of $(W,\Delta)$: all coefficients of $\Delta$ are $< 1$, and $a(F, W,\Delta) > -1$ for every $h$-exceptional $F$.
		If $(W,\Delta)$ is klt and $U \subseteq W$ is open, then $(U,\Delta|_U)$ is klt.
		\item\label{lem:vanishing-discrepancies-model-regular}
		There exists a proper birational morphism $r\colon Y^\prime \to Y$ with $Y^\prime$ regular.
		Moreover, $a(r^{-1}_\ast F, W,\Delta) = a(F, W,\Delta)$ for every prime divisor $F$ of $Y$.
		Hence, in the definitions of klt and canonical, it suffices to consider regular $Y$.
		\item\label{lem:vanishing-discrepancies-local}
		Let $W_1 \subseteq W$ be open and $F$ be a prime divisor of $Y$ meeting $|h|^{-1}(|W_1|)$.
		Consider the restriction $Y \times_W W_1 \to W_1$ of $h$.
		Then the discrepancy of $F \cap |h|^{-1}(|W_1|)$ with respect to $(W_1,\Delta|_{W_1})$ and this restriction equals $a(F, W,\Delta)$.
	\end{enumerate}
\end{lemma}

\begin{proof}
	We first show that any two normal schemes proper and birational over $W$ are dominated by a third.
	For $k = 1, 2$, let $h_k\colon Y_k \to W$ be a proper birational morphism with $Y_k$ normal.
	By \Cref{lem:vanishing-strict}, the open subset $W^\circ := U_{h_1} \cap U_{h_2}$ of $W$ contains the generic points.
	The inverse image of $W^\circ$ in $Y_1 \times_W Y_2$ maps isomorphically onto $W^\circ$.
	Denote by $Y_3$ the normalization of the scheme-theoretic closure of this inverse image.
	Let $g_k\colon Y_3 \to Y_k$ be the composite of the normalization morphism with the projection $Y_1 \times_W Y_2 \to Y_k$.
	The schemes involved are of finite type over $W$, and hence, excellent.
	Thus, the normalization is finite \cite[\href{https://stacks.math.columbia.edu/tag/0HAC}{Tags 0HAC}, \href{https://stacks.math.columbia.edu/tag/07QV}{07QV}, and \href{https://stacks.math.columbia.edu/tag/035S}{035S}]{StacksProject}, and $g_k$ is proper.
	As $W^\circ$ is normal, $g_k$ is an isomorphism over the inverse image of $W^\circ$ in $Y_k$.
	Since $h_k$ is birational, this inverse image contains the generic points of $Y_k$.
	Its inverse image in $Y_3$ contains the generic points of $Y_3$.
	Therefore, $g_k$ is birational, and $h_1 \circ g_1 = h_2 \circ g_2$.

	Since pullbacks of $\mathbb{Q}$-Cartier divisors are defined locally, \Cref{lem:vanishing-same-section}\eqref{lem:vanishing-same-section-open} gives \eqref{lem:vanishing-discrepancies-local}.

	We turn to \eqref{lem:vanishing-discrepancies-model}.
	By \Cref{lem:vanishing-same-section}\eqref{lem:vanishing-same-section-composition} and by \Cref{def:pairs}\eqref{def:pairs-canonical} applied to $g$, $K_{Y^\prime}$ and $K_Y$ have the same coefficients at $g^{-1}_\ast F$ and at $F$.
	By \Cref{lem:vanishing-strict}, the same holds for
	\begin{displaymath}
		(h \circ g)^\ast(K_W+\Delta) = g^\ast h^\ast(K_W+\Delta)
	\end{displaymath}
	and $h^\ast(K_W+\Delta)$.
	For the second claim, let $Y_3$ and $g_k$ be as in the first paragraph.
	By the first claim, $a(F_k, W,\Delta)$ is the discrepancy of the strict transform of $F_k$ under $g_k$.
	It follows from \Cref{lem:vanishing-strict} that the generic points $\xi_1$ and $\xi_2$ of the two strict transforms lie over $w$ and have the same local ring $\mathcal{O}_{Y_3,\xi_1} = \mathcal{O}_{Y_3,\xi_2}$.
	These points define two morphisms $\operatorname{Spec}(\mathcal{O}_{Y_3,\xi_1}) \to Y_3$ over $W$ which agree at the generic point.
	Since $Y_3$ is separated over $W$ and $\mathcal{O}_{Y_3,\xi_1}$ is a discrete valuation ring, the two morphisms are equal \cite[\href{https://stacks.math.columbia.edu/tag/01KZ}{Tag 01KZ}]{StacksProject}.
	Hence, $\xi_1 = \xi_2$.
	Suppose that $W$ is separated.
	Then the generic points of $F_1$ and $F_2$ define two morphisms $\operatorname{Spec}(\mathcal{O}_{Y_3,\xi_1}) \to W$.
	By loc.\ cit., the two morphisms are equal.
	Hence, these points have the same image.

	Next, we prove \eqref{lem:vanishing-discrepancies-snc}.
	By \eqref{lem:vanishing-discrepancies-local}, we may assume that $W$ is connected.
	If $G$ is not $h$-exceptional, then $-a(G, W,\Delta)$ is a coefficient of $\Delta$, and hence, smaller than $1$.
	When $\dim W \leq 1$, $h$ is an isomorphism (see \Cref{lem:vanishing-strict}), and every $G$ is of this kind.
	Suppose that $\dim W \geq 2$ and that $G$ is $h$-exceptional.
	By \Cref{rem:vanishing-comparison}, $G$ is an exceptional divisor over $W$ in the sense of \cite[Definition 2.9]{Kollar:2013}, and its discrepancy there is $a(G, W,\Delta)$.
	Write $\Delta = \sum_i d_iD_i$ with distinct prime divisors $D_i$.
	By \cite[Corollary 2.11]{Kollar:2013}, $a(G, W,\Delta)$ is at least the minimum of $1$, the numbers $1 - d_i$, and the numbers $1 - d_i - d_j$ with $D_i \cap D_j \neq \emptyset$.
	These numbers are all $> -1$.
	Hence, $a(G, W,\Delta) > -1$.
	For varieties, this is \cite[Corollary 2.31(3)]{Kollar/Mori:1998}.

	For \eqref{lem:vanishing-discrepancies-model-regular}, note that $Y$ is normal and excellent.
	Hence, \Cref{thm:resolution}\eqref{thm:resolution-resolve} gives a projective birational morphism $r\colon Y^\prime \to Y$ with $Y^\prime$ regular.
	By \eqref{lem:vanishing-discrepancies-model}, the equality of discrepancies holds.

	Finally, we prove \eqref{lem:vanishing-discrepancies-one}.
	Let $h^\prime\colon Y^\prime \to W$ be a proper birational morphism with $Y^\prime$ normal and $G$ be a prime divisor of $Y^\prime$.
	By the first paragraph, there exist a normal scheme $Y^{\prime\prime}$ and proper birational morphisms $g\colon Y^{\prime\prime} \to Y$ and $g^\prime\colon Y^{\prime\prime} \to Y^\prime$ such that $h \circ g = h^\prime \circ g^\prime$.
	Set $G^{\prime\prime} := (g^\prime)^{-1}_\ast G$.
	By \Cref{lem:vanishing-same-section}\eqref{lem:vanishing-same-section-composition}, $K_{Y^{\prime\prime}}$ is also the canonical divisor of $Y^{\prime\prime}$ defined by the same rational section as $K_Y$.
	Since $K_Y + B = h^\ast(K_W+\Delta)$, we get
	\begin{displaymath}
		K_{Y^{\prime\prime}} - (h \circ g)^\ast(K_W+\Delta) = K_{Y^{\prime\prime}} - g^\ast(K_Y + B).
	\end{displaymath}
	By \eqref{lem:vanishing-discrepancies-model} applied to $g^\prime$, it follows that
	\begin{displaymath}
		a(G, W,\Delta) = a(G^{\prime\prime}, W,\Delta) = a(G^{\prime\prime}, Y,B) > -1.
	\end{displaymath}
	Suppose that $Y$ is regular and $B$ has strict normal crossings support and all coefficients $< 1$.
	Then, by \eqref{lem:vanishing-discrepancies-snc} applied to $(Y,B)$, the hypothesis on $B$ holds.
	This proves the claim in parentheses.
	For the next claim, let $h$ be a log resolution of $(W,\Delta)$ (see \Cref{lem:vanishing-log-resolution}).
	By \Cref{lem:vanishing-strict}, the support of $B = -\sum_F a(F, W,\Delta)F$ is contained in $\operatorname{Exc}(h) \cup h^{-1}_\ast(\operatorname{Supp}(\Delta))$.
	Hence, $B$ has strict normal crossings support (see \Cref{rem:vanishing-divisors}\eqref{rem:vanishing-divisors-snc}).
	Its coefficients are the numbers $-a(F, W,\Delta)$ for the $h$-exceptional $F$ and the coefficients of $\Delta$.
	By the claim in parentheses and the first claim, if these coefficients are all $< 1$, then $(W,\Delta)$ is klt.
	Conversely, by definition, if $(W,\Delta)$ is klt, then these coefficients are all $< 1$.
	For the last claim, let $(W,\Delta)$ be klt.
	Then $B$ has strict normal crossings support and all coefficients $< 1$.
	The same holds for $B|_{Y \times_W U}$.
	By \Cref{lem:vanishing-same-section}\eqref{lem:vanishing-same-section-open}, this restriction is the divisor $B$ for $(U,\Delta|_U)$ and the restriction $Y \times_W U \to U$ of $h$.
	Hence, the claim in parentheses and the first claim apply.
\end{proof}

\begin{lemma}
	\label{lem:vanishing-log-resolution}
	Let $W$ be a normal excellent Noetherian scheme over $\mathbb{Q}$ and $B$ be a $\mathbb{Q}$-divisor on $W$.
	Then there exists a log resolution $h\colon Y \to W$ of $(W,B)$.
\end{lemma}

\begin{proof}
	Denote by $\operatorname{Sing}(W)$ the set of points at which $W$ is not regular.
	It is closed \cite[\href{https://stacks.math.columbia.edu/tag/0HAB}{Tags 0HAB}, \href{https://stacks.math.columbia.edu/tag/07QT}{07QT}, and \href{https://stacks.math.columbia.edu/tag/07P7}{07P7}]{StacksProject}, and it contains no generic point.
	Hence, it is nowhere dense.
	By \Cref{thm:resolution}\eqref{thm:resolution-log}, there exists a projective birational morphism $h_1\colon Y_1 \to W$ with $Y_1$ regular which is an isomorphism over $W \setminus \operatorname{Sing}(W)$.
	Moreover, the reduced closed subscheme $D_1$ of $Y_1$ with support $|h_1|^{-1}(\operatorname{Sing}(W))$ is a strict normal crossings divisor.
	The open subset $W^\circ := W \setminus (\operatorname{Sing}(W) \cup \operatorname{Supp}(B))$ of $W$ is dense, and every generic point of $Y_1$ lies over it.
	Thus, $\Sigma_1 := |h_1|^{-1}(W \setminus W^\circ)$ is a nowhere dense closed subset of $Y_1$.
	By \Cref{thm:resolution}\eqref{thm:resolution-log} for $Y_1$ and $\Sigma_1$, there exists a projective birational morphism $h_2\colon Y \to Y_1$ with $Y$ regular which is an isomorphism over $Y_1 \setminus \Sigma_1$.
	Moreover, the reduced closed subscheme $D$ of $Y$ with support $|h_2|^{-1}(\Sigma_1)$ is a strict normal crossings divisor.
	The morphism $h := h_1 \circ h_2$ is projective \cite[\href{https://stacks.math.columbia.edu/tag/0C4P}{Tag 0C4P}]{StacksProject} and birational (see \Cref{lem:birational-basic}\eqref{lem:birational-basic-composite}).
	Moreover, it is an isomorphism over $W^\circ$.
	Hence, $\operatorname{Exc}(h)$ and the strict transforms of the components of $B$ are contained in $|h|^{-1}(W \setminus W^\circ) = \operatorname{Supp}(D)$.
	It remains to show that $\operatorname{Exc}(h)$ has pure codimension one.
	Indeed, then $\operatorname{Exc}(h) \cup h^{-1}_\ast(\operatorname{Supp}(B))$ is a union of components of $D$.
	Hence, it is the support of a strict normal crossings divisor (see \Cref{rem:vanishing-divisors}\eqref{rem:vanishing-divisors-snc}).

	Let $G$ be an irreducible component of $\operatorname{Exc}(h)$ with generic point $y$.
	The open subscheme $U_h$ of $W$ is isomorphic to an open subscheme of $Y$, and hence, regular.
	Thus, the closed subset
	\begin{displaymath}
		|h|^{-1}(\operatorname{Sing}(W)) = |h_2|^{-1}(\operatorname{Supp}(D_1))
	\end{displaymath}
	of $Y$ is contained in $\operatorname{Exc}(h)$.
	Locally on $Y$, this subset is the zero locus of the pullback of a local equation of $D_1$.
	This function is nonzero at every generic point of $Y$.
	Hence, each irreducible component of this subset has codimension one \cite[\href{https://stacks.math.columbia.edu/tag/00KV}{Tag 00KV}]{StacksProject}.
	Suppose first that $h(y) \in \operatorname{Sing}(W)$.
	Then $G$ is contained in this subset.
	Since $G$ is maximal among the irreducible closed subsets of $\operatorname{Exc}(h)$, it is one of these components.
	Suppose next that $h(y) \not\in \operatorname{Sing}(W)$, that is, $\mathcal{O}_{W,h(y)}$ is regular.
	The generic points of $Y$ lie over generic points of $W$, which lie in $U_h$.
	Hence, $y$ is not a generic point of $Y$.
	Suppose, for a contradiction, that $\dim\mathcal{O}_{Y,y} \geq 2$.
	Let $y^\prime \neq y$ be a generalization of $y$.
	Then $y^\prime \not\in \operatorname{Exc}(h)$ because otherwise the closure of $y^\prime$ would be an irreducible closed subset of $\operatorname{Exc}(h)$ strictly containing $G$.
	As $h$ is an isomorphism over $U_h$, it is \'{e}tale at $y^\prime$.
	Moreover, $h$ is of finite type, $\mathcal{O}_{Y,y}$ is normal, and $\mathcal{O}_{W,h(y)}$ is regular.
	By purity of the ramification locus \cite[\href{https://stacks.math.columbia.edu/tag/0EA4}{Tag 0EA4}]{StacksProject}, $h$ is \'{e}tale at $y$.
	Hence, $h$ is quasi-finite at $y$ \cite[\href{https://stacks.math.columbia.edu/tag/03WS}{Tag 03WS}]{StacksProject}.
	As $\mathcal{O}_{W,h(y)}$ is normal, \cite[\href{https://stacks.math.columbia.edu/tag/0BFP}{Tag 0BFP}, part (4)]{StacksProject} shows that $h(y) \in U_h$.
	This contradicts $y \in \operatorname{Exc}(h)$.
	Therefore, $\dim\mathcal{O}_{Y,y} = 1$.
\end{proof}

\begin{setup}
	\label{setup:vanishing-finite}
	Let $W$ be a normal integral excellent Noetherian scheme over $\mathbb{Q}$ with function field $K$.
	Suppose that $W$ has a dualizing complex $\omega^\bullet_W$.
	Fix a finite product $L$ of finite field extensions $L_1, \ldots, L_e$ of $K$.
	Denote by $g\colon V \to W$ the \textbf{normalization of $W$ in $L$}, i.e.\ the disjoint union of the normalizations $V_i \to W$ of $W$ in the fields $L_i$ \cite[Definition 12.42]{Gortz/Wedhorn:2010}.
	Over an affine open $\operatorname{Spec}(B_0) \subseteq W$, it is the spectrum of the integral closure of $B_0$ in $L$.
	By \Cref{lem:vanishing-hurwitz}\eqref{lem:vanishing-hurwitz-finite}, every finite surjective morphism from a normal integral scheme to $W$ is the normalization of $W$ in the function field of its source.
\end{setup}

\begin{lemma}
	\label{lem:vanishing-hurwitz}
	In \Cref{setup:vanishing-finite}, the following hold:
	\begin{enumerate}[label=(\arabic*), ref=\arabic*]
		\item\label{lem:vanishing-hurwitz-finite}
		The morphism $g$ is finite and surjective.
		Its source $V$ is normal, excellent, and Noetherian.
		Moreover, $g^!\omega^\bullet_W$ is a dualizing complex on $V$.
		The connected components of $V$ are the schemes $V_1, \ldots, V_e$.
		For every $i$, the scheme $V_i$ is integral with function field $L_i$, and it maps onto $W$.
		Moreover, every finite surjective morphism from a normal integral scheme to $W$ is the normalization of $W$ in the function field of its source.
		\item\label{lem:vanishing-hurwitz-divisors}
		The image of every prime divisor $P^\prime$ of $V$ is a prime divisor $g(P^\prime)$ of $W$.
		For every prime divisor $P$ of $W$, the set of prime divisors $P^\prime$ of $V$ with $g(P^\prime) = P$ is finite, and it contains a prime divisor of every $V_i$.
		Given a prime divisor $P^\prime$ of $V$, let $\pi$ be a uniformizer of the local ring of $W$ at the generic point of $g(P^\prime)$.
		The \textbf{ramification index} of $g$ at $P^\prime$ is $r_{P^\prime} := \operatorname{ord}_{P^\prime}(g^\ast\pi)$.
		Then $r_{P^\prime} \geq 1$, and $\operatorname{ord}_{P^\prime}(g^\ast f) = r_{P^\prime}\operatorname{ord}_{g(P^\prime)}(f)$ for every nonzero rational function $f$ on $W$.
		For a $\mathbb{Q}$-divisor $D$ on $W$, define $g^\ast D$ to be the $\mathbb{Q}$-divisor on $V$ with coefficient $r_{P^\prime}\operatorname{coeff}_{g(P^\prime)}(D)$ at $P^\prime$.
		If $D$ is $\mathbb{Q}$-Cartier, then $g^\ast D$ is the pullback of \Cref{def:vanishing-divisors}\eqref{def:vanishing-divisors-cartier}, and it is $\mathbb{Q}$-Cartier.
		\item\label{lem:vanishing-hurwitz-formula}
		Denote by $m$ the integer of \Cref{def:pairs}\eqref{def:pairs-canonical} for $W$ and by $\eta$ the generic point of $W$.
		Let $s$ be a nonzero element of the stalk $(\omega_W)_\eta$ and $K_W$ be the canonical divisor associated with $\omega^\bullet_W$ and $s$.
		Then the cohomology sheaf $\omega_V := \mathcal{H}^m(g^!\omega^\bullet_W)$ is the canonical sheaf of every $V_i$ in the sense of \Cref{def:pairs}\eqref{def:pairs-canonical}.
		Moreover, the product of its stalks at the generic points of $V$ is $\operatorname{Hom}_K(L,K) \otimes_K (\omega_W)_\eta$.
		This is a free $L$-module of rank one with generator $\operatorname{Tr}_{L/K} \otimes s$.
		Finally, the canonical divisor $K_V$ associated with $g^!\omega^\bullet_W$ and the components of $\operatorname{Tr}_{L/K} \otimes s$ satisfies
		\begin{displaymath}
			K_V = g^\ast K_W + \sum_{P^\prime}(r_{P^\prime} - 1)P^\prime,
		\end{displaymath}
		where the sum runs over all prime divisors of $V$.
		In particular, $r_{P^\prime} = 1$ for all but finitely many $P^\prime$.
	\end{enumerate}
	Items \eqref{lem:vanishing-hurwitz-finite} and \eqref{lem:vanishing-hurwitz-divisors}, except the claim on $g^!\omega^\bullet_W$, hold without the dualizing complex.
\end{lemma}

\begin{proof}
	\hfill
	\begin{enumerate}[label=(\arabic*), ref=\arabic*]
		\item
		The scheme $V_i$ is integral and normal with function field $L_i$, and $V_i \to W$ is surjective \cite[Proposition 12.43]{Gortz/Wedhorn:2010}.
		Moreover, $V_i \to W$ is finite \cite[Proposition 12.53]{Gortz/Wedhorn:2010}.
		Hence, $V$ is of finite type over $W$.
		By \cite[\href{https://stacks.math.columbia.edu/tag/0HAC}{Tag 0HAC}]{StacksProject}, $V$ is excellent.
		Consequently, $g^!\omega^\bullet_W$ is a dualizing complex (see \Cref{remind:vanishing-dualizing}\eqref{remind:vanishing-dualizing-complexes}).
		For the last claim, consider a finite surjective morphism to $W$ from a normal integral scheme.
		Over an affine open subscheme $\operatorname{Spec}(B_0)$ of $W$, the coordinate ring of the inverse image of $\operatorname{Spec}(B_0)$ is integral over $B_0$ and integrally closed in the function field of the source.
		Thus, it is the integral closure of $B_0$ in this field.
		\item
		Let $\operatorname{Spec}(B_0) \subseteq W$ be an affine open subscheme and $C_{0,i}$ be the integral closure of $B_0$ in $L_i$.
		Consider a prime $\mathfrak{q}$ of $C_{0,i}$ with contraction $\mathfrak{p} := \mathfrak{q} \cap B_0$.
		As the domain $C_{0,i}$ is integral over the normal domain $B_0$, incomparability and going down hold.
		See \cite[\href{https://stacks.math.columbia.edu/tag/00GT}{Tags 00GT} and \href{https://stacks.math.columbia.edu/tag/00H8}{00H8}]{StacksProject}.
		It follows that $\mathfrak{q}$ and $\mathfrak{p}$ have the same height.
		The morphism $\operatorname{Spec}(C_{0,i}) \to \operatorname{Spec}(B_0)$ is finite and surjective.
		Hence, every prime of height one of $B_0$ is the contraction of at least one and of only finitely many primes of height one of $C_{0,i}$.
		As $g$ is closed, this proves the first two claims.
		Let $P^\prime$ be a prime divisor of $V$ over a prime divisor $P$ of $W$.
		Denote by $A$ the local ring of $W$ at the generic point $\xi$ of $P$.
		The ring $(g_\ast\mathcal{O}_V)_\xi$ is the integral closure of $A$ in $L$ \cite[\href{https://stacks.math.columbia.edu/tag/0307}{Tag 0307}]{StacksProject}.
		Moreover, the local rings of $V$ at the generic points of the prime divisors over $P$ are its localizations at its maximal ideals.
		These local rings dominate $A$.
		Hence, $r_{P^\prime} \geq 1$.
		Write a nonzero rational function $f$ as a unit of $A$ times $\pi^{\operatorname{ord}_P(f)}$.
		This gives $\operatorname{ord}_{P^\prime}(g^\ast f) = r_{P^\prime}\operatorname{ord}_P(f)$.
		Next, suppose that $nD = \operatorname{div}(\psi)$ on an open subset of $W$.
		Then $\frac{1}{n}\operatorname{div}(g^\ast\psi)$ has coefficient $r_{P^\prime}\operatorname{coeff}_{g(P^\prime)}(D)$ at every prime divisor $P^\prime$ of the inverse image.
		Hence, the two definitions of $g^\ast D$ agree, and $ng^\ast D$ is locally principal.
		\item
		Let $\xi \in W$ be a point of codimension at most one.
		Set $A := \mathcal{O}_{W,\xi}$ and $C_A := (g_\ast\mathcal{O}_V)_\xi$.
		As $g$ is finite, $C_A$ is a finite $A$-algebra, and the points of $V$ over $\xi$ correspond to the maximal ideals of $C_A$.
		By \cite[\href{https://stacks.math.columbia.edu/tag/0307}{Tag 0307}]{StacksProject}, $C_A$ is the integral closure of $A$ in $L$.
		Thus, $C_A$ is a finite torsion-free module over the field or discrete valuation ring $A$, and hence, free \cite[\href{https://stacks.math.columbia.edu/tag/0ASV}{Tag 0ASV}]{StacksProject}.
		Moreover, $C_A \otimes_A K = (g_\ast\mathcal{O}_V)_\eta = L$.
		Recall from \Cref{remind:vanishing-dualizing}\eqref{remind:vanishing-dualizing-trace} that
		\begin{displaymath}
			\mathbf{R}g_\ast g^!\omega^\bullet_W \cong \operatorname{\mathbf{R}\mathcal{H}\! \mathit{om}}_{\mathcal{O}_W}(g_\ast\mathcal{O}_V,\omega^\bullet_W),
		\end{displaymath}
		and that the right-hand side commutes with localization \cite[\href{https://stacks.math.columbia.edu/tag/0A6A}{Tag 0A6A}]{StacksProject}.
		The $A$-module $(\omega_W)_\xi$ is free of rank one, and $(\omega^\bullet_W)_\xi \cong (\omega_W)_\xi[-m]$.
		Hence, the stalk of $\mathbf{R}g_\ast g^!\omega^\bullet_W$ at $\xi$ is the $C_A$-module $\operatorname{Hom}_A(C_A,A) \otimes_A (\omega_W)_\xi$ placed in degree $m$.
		For $\xi = \eta$, we have $C_A = L$.
		Thus, $g^!\omega^\bullet_W$ is concentrated in degree $m$ at the generic points of $V$.
		In particular, $\omega_V$ is the canonical sheaf of every $V_i$, and the product of its generic stalks is $\operatorname{Hom}_K(L,K) \otimes_K (\omega_W)_\eta$.
		By \cite[\href{https://stacks.math.columbia.edu/tag/0BIL}{Tag 0BIL}]{StacksProject}, the trace form of each $L_i/K$ is nondegenerate.
		For $\ell \in L$ and $\varphi \in \operatorname{Hom}_K(L,K)$, set $(\ell\varphi)(x) := \varphi(x\ell)$.
		Then $\ell \mapsto \ell\operatorname{Tr}_{L/K}$ is an injective $K$-linear map $L \to \operatorname{Hom}_K(L,K)$, and hence, bijective.
		Thus, $\operatorname{Hom}_K(L,K) \otimes_K (\omega_W)_\eta$ is free of rank one over $L$ with generator $\operatorname{Tr}_{L/K} \otimes s$.

		Next, let $\xi$ be the generic point of a prime divisor $P$.
		Denote by $\pi \in A$ a uniformizer and by $k$ the residue field of $A$.
		Write $s = \pi^{n_P}g_0$ with a generator $g_0$ of $(\omega_W)_\xi$.
		Then $n_P = \operatorname{coeff}_P(K_W)$.
		Consider a prime divisor $P^\prime$ over $P$ with ramification index $r := r_{P^\prime}$.
		Its generic point corresponds to a maximal ideal $\mathfrak{n}$ of $C_A$.
		Let $\varpi$ be a uniformizer of $(C_A)_{\mathfrak{n}}$.
		The restriction of $\operatorname{Tr}_{L/K}$ to $C_A$ is the trace of the free $A$-algebra $C_A$.
		Hence, $\operatorname{Tr}_{L/K}$ lies in the $C_A$-submodule $\operatorname{Hom}_A(C_A,A)$ of $\operatorname{Hom}_K(L,K)$.
		The $(C_A)_{\mathfrak{n}}$-module $\operatorname{Hom}_A(C_A,A)_{\mathfrak{n}}$ is a nonzero finitely generated submodule of the fraction field of $(C_A)_{\mathfrak{n}}$, and hence, free of rank one.
		Pick a generator $\lambda$.
		Write $\operatorname{Tr}_{L/K} = \epsilon\lambda$ with $\epsilon \in (C_A)_{\mathfrak{n}}$.
		Then $\lambda \otimes g_0$ generates the stalk of $\omega_V$ at the generic point of $P^\prime$, and $\operatorname{Tr}_{L/K} \otimes s = \epsilon\pi^{n_P}(\lambda \otimes g_0)$.
		Thus, $\operatorname{coeff}_{P^\prime}(K_V) = \operatorname{ord}_{P^\prime}(\epsilon) + rn_P$.
		Since $\operatorname{coeff}_{P^\prime}(g^\ast K_W) = rn_P$, it remains to show that $\operatorname{ord}_{P^\prime}(\epsilon) = r - 1$.
		As $C_A$ is free over $A$, the reduction modulo $\pi$ of $\operatorname{Hom}_A(C_A,A)$ is $\operatorname{Hom}_k(C_A/\pi C_A,k)$.
		Moreover, the reduction of $\operatorname{Tr}_{L/K}$ is the trace of $C_A/\pi C_A$ over $k$.
		The finite $k$-algebra $C_A/\pi C_A$ is the product of its localizations.
		Its localization at $\mathfrak{n}$ is $\overline{C} := (C_A)_{\mathfrak{n}}/(\varpi^r)$.
		Localizing at $\mathfrak{n}$, we find that $\operatorname{Hom}_k(\overline{C},k)$ is a free $\overline{C}$-module generated by the image of $\lambda$.
		Moreover, $\operatorname{Tr}_{\overline{C}/k}$ is the image of $\epsilon$ times this generator.
		As $k$ has characteristic zero, $\operatorname{Tr}_{\overline{C}/k}(1) = \dim_k \overline{C} \neq 0$.
		Thus, $\epsilon \not\in (\varpi^r)$.
		On the other hand, since $\varpi c$ is nilpotent for every $c \in \overline{C}$, we have $\operatorname{Tr}_{\overline{C}/k}(\varpi c) = 0$.
		Hence, $\varpi\epsilon \in (\varpi^r)$.
		Consequently, $\operatorname{ord}_{P^\prime}(\epsilon) = r - 1$.
		Finally, since $K_V$ and $g^\ast K_W$ have finitely many components, $r_{P^\prime} = 1$ for all but finitely many $P^\prime$.
	\end{enumerate}
\end{proof}

\begin{lemma}
	\label{lem:vanishing-finite-models}
	In \Cref{setup:vanishing-finite}, let $h\colon Y \to W$ be a proper birational morphism with $Y$ normal.
	Then $Y$ is integral and excellent, and $h$ identifies its function field with $K$.
	Moreover, $h^!\omega^\bullet_W$ is a dualizing complex on $Y$.
	For the normalization $g_Y\colon Y_L \to Y$ of $Y$ in $L$, there exists a unique morphism $h_L\colon Y_L \to V$ with $g \circ h_L = h \circ g_Y$ which induces the identity of $L$ at the generic points.
	The morphism $h_L$ is proper and birational, and it is an isomorphism over $|g|^{-1}(U_h)$.
	Moreover, everything except the claim on $h^!\omega^\bullet_W$ holds without the dualizing complex.
\end{lemma}

\begin{proof}
	By \Cref{lem:birational-basic}\eqref{lem:birational-basic-integral}, $Y$ is integral, and its generic point is the only point over the generic point of $W$.
	As the latter lies in $U_h$, $h$ identifies the function fields.
	Since $Y$ is of finite type over $W$, it is excellent \cite[\href{https://stacks.math.columbia.edu/tag/0HAC}{Tag 0HAC}]{StacksProject}.
	Moreover, $h^!\omega^\bullet_W$ is a dualizing complex on $Y$ (see \Cref{remind:vanishing-dualizing}\eqref{remind:vanishing-dualizing-complexes}).

	Let $W_1 \subseteq W$ and $Y_1 \subseteq Y \times_W W_1$ be affine open subschemes.
	Then $\Gamma(W_1,\mathcal{O}_W) \subseteq \Gamma(Y_1,\mathcal{O}_Y)$ inside $K$.
	Hence, the integral closure of the first ring in $L$ is contained in that of the second.
	These inclusions define morphisms $Y_L \times_Y Y_1 \to V \times_W W_1$ which are compatible with restrictions.
	Gluing these morphisms gives a morphism $h_L$ with $g \circ h_L = h \circ g_Y$.
	Conversely, any morphism with the two properties induces these inclusions.
	This proves uniqueness.
	As $h \circ g_Y$ is proper and $g$ is separated, $h_L$ is proper \cite[\href{https://stacks.math.columbia.edu/tag/01W6}{Tag 01W6}]{StacksProject}.
	The schemes $Y_L \times_W U_h$ and $V \times_W U_h$ are both the normalization of $U_h$ in $L$, and $h_L$ restricts to an isomorphism from the first to the second.
	By \Cref{lem:vanishing-hurwitz}\eqref{lem:vanishing-hurwitz-finite}, the generic points of $V$ and of $Y_L$ lie over the generic points of $W$ and of $Y$.
	Thus, $|g|^{-1}(U_h)$ and its inverse image in $Y_L$ are dense.
	Consequently, $h_L$ is birational.
\end{proof}

\begin{proposition}
	\label{prop:vanishing-finite-discrepancy}
	In \Cref{setup:vanishing-finite}, let $K_W$ and $K_V$ be as in \Cref{lem:vanishing-hurwitz}\eqref{lem:vanishing-hurwitz-formula} and $\Delta_W$ be a $\mathbb{Q}$-divisor on $W$ such that $K_W + \Delta_W$ is $\mathbb{Q}$-Cartier.
	Set
	\begin{displaymath}
		\Delta_V := g^\ast\Delta_W - \sum_{P^\prime}(r_{P^\prime} - 1)P^\prime.
	\end{displaymath}
	Then the following hold:
	\begin{enumerate}[label=(\arabic*), ref=\arabic*]
		\item\label{prop:vanishing-finite-discrepancy-pullback}
		The $\mathbb{Q}$-divisor $K_V + \Delta_V$ equals $g^\ast(K_W + \Delta_W)$, and it is $\mathbb{Q}$-Cartier.
		\item\label{prop:vanishing-finite-discrepancy-formula}
		Let $h\colon Y \to W$ be a proper birational morphism with $Y$ normal.
		Consider the morphisms $g_Y\colon Y_L \to Y$ and $h_L\colon Y_L \to V$ of \Cref{lem:vanishing-finite-models}.
		Let $G^\prime$ be a prime divisor of $Y_L$ with image $G := g_Y(G^\prime)$ and ramification index $r$ under $g_Y$.
		Then
		\begin{displaymath}
			a(G^\prime,V,\Delta_V) + 1 = r(a(G,W,\Delta_W) + 1).
		\end{displaymath}
	\end{enumerate}
\end{proposition}

\begin{proof}
	\hfill
	\begin{enumerate}[label=(\arabic*), ref=\arabic*]
		\item
		Since $g^\ast$ is additive, \Cref{lem:vanishing-hurwitz}\eqref{lem:vanishing-hurwitz-divisors} and \eqref{lem:vanishing-hurwitz-formula} give the claim.
		\item
		By \Cref{lem:vanishing-finite-models}, $Y$, its dualizing complex $h^!\omega^\bullet_W$, $L$, and $g_Y$ are as in \Cref{setup:vanishing-finite}.
		Let $K^\prime$ be the canonical divisor of $Y_L$ associated with $g_Y^!h^!\omega^\bullet_W$ and the components of $\operatorname{Tr}_{L/K} \otimes s_Y$.
		By \Cref{lem:vanishing-hurwitz}\eqref{lem:vanishing-hurwitz-formula} for $g_Y$,
		\begin{equation}
			\label{eq:vanishing-finite-discrepancy-hurwitz}
			\operatorname{coeff}_{G^\prime}(K^\prime) = r\operatorname{coeff}_G(K_Y) + r - 1.
		\end{equation}
		Consider $Y_L$ as a scheme proper and birational over $V$.
		Its canonical divisor $K_{Y_L}$ is associated with $h_L^!g^!\omega^\bullet_W$ and with the rational section $\sigma$ obtained from $\operatorname{Tr}_{L/K} \otimes s$ as in \Cref{def:pairs}\eqref{def:pairs-canonical}.
		By \Cref{lem:vanishing-trace}\eqref{lem:vanishing-trace-composition}, both $g_Y^!h^!\omega^\bullet_W$ and $h_L^!g^!\omega^\bullet_W$ are isomorphic to $(h \circ g_Y)^!\omega^\bullet_W = (g \circ h_L)^!\omega^\bullet_W$.
		Pick an isomorphism $\chi\colon g_Y^!h^!\omega^\bullet_W \to h_L^!g^!\omega^\bullet_W$.
		The product of the stalks of $\mathcal{H}^m(h_L^!g^!\omega^\bullet_W)$ at the generic points of $Y_L$ is a free $L$-module of rank one.
		Since the components of $\sigma$ are nonzero, it is generated by $\sigma$.
		Hence, $\mathcal{H}^m(\chi)$ maps $\operatorname{Tr}_{L/K} \otimes s_Y$ to $e\sigma$ for a unit $e$ of $L$.
		By \Cref{def:pairs}\eqref{def:pairs-canonical}, it follows that $K^\prime = K_{Y_L} + \operatorname{div}(e)$.

		Let $P^\prime$ be a prime divisor of $V$ with image $P := g(P^\prime)$.
		The morphisms $h$ and $h_L$ are isomorphisms over $U_h$ and over $|g|^{-1}(U_h)$, respectively.
		These open subsets contain the generic points of $P$ and of $P^\prime$.
		Hence, the prime divisor $(h_L)^{-1}_\ast P^\prime$ lies over $h^{-1}_\ast P$, and the ramification index of $g_Y$ at $(h_L)^{-1}_\ast P^\prime$ is $r_{P^\prime}$.
		We obtain
		\begin{displaymath}
			\begin{aligned}
				\operatorname{coeff}_{(h_L)^{-1}_\ast P^\prime}(K^\prime)
				&= r_{P^\prime}\operatorname{coeff}_P(K_W) + r_{P^\prime} - 1
				\\&= \operatorname{coeff}_{P^\prime}(K_V)
				\\&= \operatorname{coeff}_{(h_L)^{-1}_\ast P^\prime}(K_{Y_L}).
			\end{aligned}
		\end{displaymath}
		By \eqref{eq:vanishing-finite-discrepancy-hurwitz} and \Cref{def:pairs}\eqref{def:pairs-canonical} for $h$, the first equality holds.
		By \Cref{lem:vanishing-hurwitz}\eqref{lem:vanishing-hurwitz-formula} for $g$, the second equality holds.
		By \Cref{def:pairs}\eqref{def:pairs-canonical} for $h_L$, the third equality holds.
		Thus, $\operatorname{ord}_{P^\prime}(e) = \operatorname{ord}_{(h_L)^{-1}_\ast P^\prime}(e) = 0$ for every prime divisor $P^\prime$ of $V$.
		It follows that $e$ and $e^{-1}$ are regular functions on the normal scheme $V$ (see \Cref{rem:vanishing-divisors}\eqref{rem:vanishing-divisors-regular}).
		Hence, $e$ and $e^{-1}$ are also regular functions on $Y_L$.
		Consequently, $K^\prime = K_{Y_L}$.

		Write $n(K_W + \Delta_W) = \operatorname{div}(\psi)$ near the image in $W$ of the generic point of $G$.
		By \eqref{prop:vanishing-finite-discrepancy-pullback} and $g \circ h_L = h \circ g_Y$, $h_L^\ast(K_V + \Delta_V)$ and $g_Y^\ast h^\ast(K_W + \Delta_W)$ agree near the generic point of $G^\prime$.
		Indeed, both are $\frac{1}{n}$ times the divisor of the pullback of $\psi$ to $Y_L$.
		By \Cref{lem:vanishing-hurwitz}\eqref{lem:vanishing-hurwitz-divisors} for $g_Y$, it follows that
		\begin{displaymath}
			\operatorname{coeff}_{G^\prime}(h_L^\ast(K_V + \Delta_V)) = r\operatorname{coeff}_G(h^\ast(K_W + \Delta_W)).
		\end{displaymath}
		Subtracting this from \eqref{eq:vanishing-finite-discrepancy-hurwitz} and using $K^\prime = K_{Y_L}$, we obtain
		\begin{displaymath}
			a(G^\prime,V,\Delta_V) = r\,a(G,W,\Delta_W) + r - 1.
		\end{displaymath}
		This completes the proof.
	\end{enumerate}
\end{proof}

\begin{remark}
	\label{rem:vanishing-finite-literature}
	For varieties, \Cref{prop:vanishing-finite-discrepancy} is \cite[Proposition 5.20]{Kollar/Mori:1998}.
	Likewise, for varieties, \Cref{lem:vanishing-hurwitz}\eqref{lem:vanishing-hurwitz-formula} is the Hurwitz formula for tame ramification \cite[2.41]{Kollar:2013}.
\end{remark}

\begin{lemma}
	\label{lem:vanishing-kummer}
	Let $Y_1 = \operatorname{Spec}(B_1)$ be a regular integral affine Noetherian scheme over $\mathbb{Q}$ with function field $K$.
	Pick a unit $u$ of $B_1$, an integer $w \geq 1$, and elements $z_1, \ldots, z_c \in B_1$ with $c \geq 0$.
	Suppose that, for every point $y^\prime \in Y_1$, those $z_j$ which vanish at $y^\prime$ form part of a regular system of parameters of $\mathcal{O}_{Y_1,y^\prime}$.
	Set
	\begin{displaymath}
		B_3 := B_1[T,s_1,\dots,s_c]/(T^w - u, s_1^w - z_1,\dots,s_c^w - z_c)
	\end{displaymath}
	and $U := \operatorname{Spec}(B_3)$.
	Then the following hold:
	\begin{enumerate}[label=(\arabic*), ref=\arabic*]
		\item\label{lem:vanishing-kummer-regular}
		The ring $B_3$ is finite and free over $B_1$, and $U$ is regular.
		Moreover, for every point $u^\prime \in U$ with image $y^\prime \in Y_1$, the following hold:
		\begin{enumerate}[label=(\alph*)]
			\item
			the element $s_j$ vanishes at $u^\prime$ if, and only if, $z_j$ vanishes at $y^\prime$;
			\item
			those $s_j$ which vanish at $u^\prime$ form part of a regular system of parameters of $\mathcal{O}_{U,u^\prime}$;
			\item
			if no $z_j$ vanishes at $y^\prime$, then a regular system of parameters of $\mathcal{O}_{Y_1,y^\prime}$ is a regular system of parameters of $\mathcal{O}_{U,u^\prime}$.
		\end{enumerate}
		Finally, the reduced closed subscheme of $U$ with support the zero locus of $s_1 \cdots s_c$ is empty or a strict normal crossings divisor.
		\item\label{lem:vanishing-kummer-normalization}
		The ring $L^\prime := B_3 \otimes_{B_1} K$ is a finite product of finite field extensions of $K$.
		Moreover, $U$ is the normalization of $Y_1$ in $L^\prime$.
		\item\label{lem:vanishing-kummer-ramification}
		Let $P^\prime$ be a prime divisor of $U$.
		Then its image $P$ is a prime divisor of $Y_1$.
		If $P$ is contained in the zero locus of some $z_j$, then the ramification index of $U \to Y_1$ at $P^\prime$ is $w$.
		Otherwise, it is $1$.
	\end{enumerate}
\end{lemma}

\begin{proof}
	\hfill
	\begin{enumerate}[label=(\arabic*), ref=\arabic*]
		\item
		The monomials $T^{a_0}s_1^{a_1}\cdots s_c^{a_c}$ with $0 \leq a_i < w$ form a basis of $B_3$ over $B_1$.
		Pick a point $u^\prime \in U$ with image $y^\prime \in Y_1$.
		Denote by $\mathfrak{m}_A$, $\kappa$, and $n$ the maximal ideal, the residue field, and the dimension of the local ring $A := \mathcal{O}_{Y_1,y^\prime}$.
		Consider the set $J$ of indices $j$ such that $z_j$ vanishes at $y^\prime$.
		As $s_j^w = z_j$, the function $s_j$ vanishes at $u^\prime$ if, and only if, $j \in J$.
		Choose $x_1, \ldots, x_{n-|J|} \in \mathfrak{m}_A$ which, together with the $z_j$ for $j \in J$, form a regular system of parameters of $A$.
		The ring
		\begin{displaymath}
			A_J := A[s_j : j \in J]/(s_j^w - z_j : j \in J)
		\end{displaymath}
		is finite and free over $A$.
		Hence, $\dim A_J = n$ \cite[\href{https://stacks.math.columbia.edu/tag/00OK}{Tag 00OK}]{StacksProject}.
		Its reduction
		\begin{displaymath}
			A_J/\mathfrak{m}_AA_J = \kappa[s_j : j \in J]/(s_j^w : j \in J)
		\end{displaymath}
		is local with nilpotent maximal ideal.
		Therefore, $A_J$ is local, and its maximal ideal is generated by $\mathfrak{m}_A$ and the $s_j$.
		As $z_j = s_j^w$, it is generated by the $n$ elements $x_i$ and $s_j$ with $j \in J$.
		Thus, $A_J$ is a regular local ring with this regular system of parameters.

		Next, the ring
		\begin{displaymath}
			B_3 \otimes_{B_1} A = A_J[T, s_j : j \not\in J]/(T^w - u, s_j^w - z_j : j \not\in J)
		\end{displaymath}
		is finite and free over $A_J$.
		Since $u$ and the $z_j$ for $j \not\in J$ are units of $A$, its reduction modulo the maximal ideal of $A_J$ is a finite product of fields.
		Indeed, it is obtained from $\kappa$ by successively adjoining roots of polynomials $T^w - a$ with $a \neq 0$, which are separable in characteristic zero.
		The local ring $\mathcal{O}_{U,u^\prime}$ is a localization of $B_3 \otimes_{B_1} A$ at a prime over the maximal ideal of $A_J$.
		Thus, it is flat over $A_J$ with closed fiber a field.
		By \cite[\href{https://stacks.math.columbia.edu/tag/00ON}{Tags 00ON} and \href{https://stacks.math.columbia.edu/tag/00HS}{00HS}]{StacksProject}, $\mathcal{O}_{U,u^\prime}$ is regular of dimension $n$ with the same regular system of parameters.
		If $J$ is empty, this is a regular system of parameters of $A$.
		Let $j \in J$.
		Then $\mathcal{O}_{U,u^\prime}/(s_j)$ is regular, and hence, a domain \cite[\href{https://stacks.math.columbia.edu/tag/00NQ}{Tag 00NQ}]{StacksProject}.
		Therefore, exactly one component of the zero locus of $s_j$ passes through $u^\prime$, and $s_j$ is a local equation of it.
		These components are distinct for distinct $j$.
		Consequently, the components through $u^\prime$ of the zero locus of $s_1 \cdots s_c$ have local equations which form part of a regular system of parameters.
		By \Cref{rem:vanishing-divisors}\eqref{rem:vanishing-divisors-snc}, this proves the last claim.
		\item
		The regular ring $B_3$ is a finite product of normal domains $B_{3,i}$ \cite[\href{https://stacks.math.columbia.edu/tag/0567}{Tags 0567} and \href{https://stacks.math.columbia.edu/tag/030C}{030C}]{StacksProject}.
		For every $i$, the ring $B_{3,i}$ is a nonzero direct summand of the free $B_1$-module $B_3$, and hence, torsion-free.
		Thus, $B_{3,i} \otimes_{B_1} K$ is a nonzero domain finite over $K$, i.e.\ a field.
		It is the fraction field of $B_{3,i}$.
		Consequently, $L^\prime$ is the product of these fields, and $B_3 \subseteq L^\prime$ is integral over $B_1$ and integrally closed in $L^\prime$.
		\item
		Let $u^\prime$ be the generic point of $P^\prime$ and $y^\prime$ be its image.
		As $B_3$ is free over $B_1$ and the fiber of $U \to Y_1$ over $y^\prime$ is finite, $\dim\mathcal{O}_{Y_1,y^\prime} = \dim\mathcal{O}_{U,u^\prime} = 1$ \cite[\href{https://stacks.math.columbia.edu/tag/00HS}{Tags 00HS} and \href{https://stacks.math.columbia.edu/tag/00ON}{00ON}]{StacksProject}.
		Since $U \to Y_1$ is finite, it is closed.
		Hence, $P$ is the closure of $y^\prime$, and it is a prime divisor.
		Suppose that no $z_j$ vanishes at $y^\prime$.
		Then, by \eqref{lem:vanishing-kummer-regular}, a uniformizer of the discrete valuation ring $\mathcal{O}_{Y_1,y^\prime}$ is a uniformizer of $\mathcal{O}_{U,u^\prime}$.
		In this case, the ramification index is $1$.
		Otherwise, those $z_j$ which vanish at $y^\prime$ form part of a regular system of parameters of $\mathcal{O}_{Y_1,y^\prime}$.
		Hence, exactly one $z_j$ vanishes at $y^\prime$, and it is a uniformizer.
		By \eqref{lem:vanishing-kummer-regular}, $s_j$ is a uniformizer of $\mathcal{O}_{U,u^\prime}$.
		Since $s_j^w = z_j$, the ramification index is $w$.
		Finally, $z_j$ vanishes at $y^\prime$ if, and only if, $P$ is contained in the zero locus of $z_j$.
	\end{enumerate}
\end{proof}

\begin{definition}
	\label{def:maximally-dominating}
	A morphism of Noetherian schemes is \textbf{maximally dominating} if it maps every generic point of the source to a generic point of the target.
\end{definition}

\begin{theorem}[Murayama]
	\label{thm:murayama}
	\hfill
	\begin{enumerate}[label=(\arabic*), ref=\arabic*]
		\item\label{thm:murayama-kv}
		Let $g\colon Z \to S$ be a proper maximally dominating morphism of Noetherian schemes over $\mathbb{Q}$.
		Suppose that $S$ has a dualizing complex $\omega^\bullet_S$ and that $Z$ is regular.
		Let $K_Z$ be a canonical divisor associated with $g^!\omega^\bullet_S$.
		Pick an effective $\mathbb{Q}$-divisor $\Delta$ on $Z$ with strict normal crossings support such that $\lfloor \Delta \rfloor = 0$.
		Consider a Cartier divisor $N$ on $Z$ such that the $\mathbb{Q}$-Cartier divisor $N - K_Z - \Delta$ is $g$-nef and $g$-big.
		Then $\mathbf{R}^ig_\ast\mathcal{O}_Z(N) = 0$ for all $i > 0$.
		\item\label{thm:murayama-rational}
		Let $W$ be an excellent normal Noetherian scheme over $\mathbb{Q}$ with a dualizing complex.
		Consider an effective $\mathbb{Q}$-divisor $\Delta$ on $W$ such that $(W,\Delta)$ is klt.
		Then $W$ has rational singularities.
		\item\label{thm:murayama-splinter}
		Let $S$ be a regular quasi-excellent Noetherian scheme over $\mathbb{Q}$ and $g\colon Z \to S$ a proper surjective morphism.
		Then the unit $\mathcal{O}_S \to \mathbf{R}g_\ast\mathcal{O}_Z$ has a left inverse in $D(\mathcal{O}_S)$.
	\end{enumerate}
\end{theorem}

\begin{proof}
	\hfill
	\begin{enumerate}[label=(\arabic*)]
		\item With $Z$ and $S$ in the roles of $X$ and $Y$, this is \cite[Theorem A, case (a), conclusion (i)]{Murayama:2025}.
		The construction of \Cref{def:pairs}\eqref{def:pairs-canonical} needs only that $Z$ is normal with a dualizing complex.
		Here the dualizing complex is $g^!\omega^\bullet_S$ (see \Cref{remind:vanishing-dualizing}\eqref{remind:vanishing-dualizing-complexes}).
		By \Cref{lem:unit-generic-dualizing}, the restriction of $g^!\omega^\bullet_S$ to each connected component of $Z$ is a shifted invertible sheaf.
		The divisor $K_Z$ is a divisor of this sheaf, and hence, a canonical divisor in the sense of loc.\ cit.
		By \Cref{rem:vanishing-divisors}\eqref{rem:vanishing-divisors-snc} and \cite[\href{https://stacks.math.columbia.edu/tag/00NQ}{Tag 00NQ}]{StacksProject}, the components of $\Delta$ are regular, and the local equations of these components at each point form part of a regular system of parameters.
		That is, $\Delta$ has simple normal crossings support in the sense of \cite{Murayama:2025}.

		\item We may assume that $W$ is connected.
		By \Cref{rem:vanishing-comparison}, $(W,\Delta)$ is klt in the sense of \cite[Definition 6.6]{Lyu/Murayama:2022}.
		The models of \cite[Definition 2.8]{Kollar:2013} need not be of finite type over $W$.
		Nevertheless, $(W,\Delta)$ is also klt in the sense of loc.\ cit.
		Indeed, if $\dim W \leq 1$, both definitions say that the coefficients of $\Delta$ are $< 1$.
		Suppose that $\dim W \geq 2$.
		Let $h\colon Y \to W$ be a log resolution of $(W,\Delta)$ (see \Cref{lem:vanishing-log-resolution}).
		By \Cref{lem:vanishing-strict}, a point of $|h|^{-1}(\operatorname{Supp}(\Delta))$ outside $\operatorname{Exc}(h)$ lies on the strict transform of a component of $\Delta$.
		Hence, $h$ is a log resolution in the sense of \cite[Definition 1.12]{Kollar:2013}.
		By \Cref{rem:vanishing-comparison}, the discrepancies of \cite[Definition 2.4]{Kollar:2013} of the prime divisors of $Y$ are $> -1$.
		Hence, \cite[Corollary 2.13(2)]{Kollar:2013} applies.
		Murayama uses \cite[Corollary 2.13]{Kollar:2013} in the same way in the proof of the dual form of \cite[Theorem A]{Murayama:2025}.
		In both senses, a klt pair is dlt because all its discrepancies are $> -1$.
		By \cite[Theorem 9.6(iii)]{Murayama:2025}, $W$ has rational singularities in the sense of \cite[Definition 2.7]{Murayama:2025}.
		By \Cref{rem:birational-definitions}, this notion agrees with that of \Cref{def:rational}.

		\item By \cite[\S 4]{Lipman/Teissier:1981}, regular local rings are pseudo-rational.
		Hence, $S$ has rational singularities in the sense of \cite[Definition 2.7]{Murayama:2025}.
		See \cite[Theorem 6.2, (iii) implies (iv)]{Murayama:2025}.
		By \cite[Theorem 9.5]{Murayama:2025}, $S$ is a derived splinter.
		That is, the unit $\mathcal{O}_S \to \mathbf{R}g_\ast\mathcal{O}_Z$ has a left inverse in the derived category of coherent sheaves on $S$, and hence, in $D(\mathcal{O}_S)$.
		See \cite[\S 9.4]{Murayama:2025}.
	\end{enumerate}
\end{proof}

\begin{lemma}
	\label{lem:vanishing-round-up}
	Let $h\colon Y \to W$ be a proper birational morphism of normal Noetherian schemes.
	Pick a $\mathbb{Q}$-Cartier Weil divisor $N$ on $W$ and a $\mathbb{Q}$-divisor $A$ on $Y$ whose coefficients are all $> -1$.
	Suppose that the coefficients of $A$ at the strict transforms of the prime divisors of $W$ are $\leq 0$.
	Then $h_\ast\mathcal{O}_Y(\lceil h^\ast N + A \rceil) = \mathcal{O}_W(N)$ as subsheaves of the constant sheaf of rational functions.
\end{lemma}

\begin{proof}
	We may assume that $W$ is integral.
	Then $Y$ is integral, and $h$ identifies the function fields (see \Cref{lem:birational-basic}\eqref{lem:birational-basic-integral}).
	Set $N_Y := \lceil h^\ast N + A \rceil$.
	Let $U \subseteq W$ be open and $f$ a nonzero rational function.

	Suppose that $\operatorname{div}(f) + N_Y \geq 0$ on $|h|^{-1}(U)$.
	Let $P$ be a prime divisor of $W$ meeting $U$.
	By \Cref{lem:vanishing-strict}, the coefficient of $h^\ast N + A$ at $h^{-1}_\ast P$ is $\operatorname{coeff}_P(N) + \operatorname{coeff}_{h^{-1}_\ast P}(A)$.
	Here $\operatorname{coeff}_P(N) \in \mathbb{Z}$ and $-1 < \operatorname{coeff}_{h^{-1}_\ast P}(A) \leq 0$.
	Hence, $\operatorname{coeff}_{h^{-1}_\ast P}(N_Y) = \operatorname{coeff}_P(N)$.
	As $\operatorname{ord}_P(f) = \operatorname{ord}_{h^{-1}_\ast P}(f)$, it follows that $\operatorname{ord}_P(f) + \operatorname{coeff}_P(N) \geq 0$.
	Hence, $f \in \Gamma(U,\mathcal{O}_W(N))$.

	Conversely, suppose that $\operatorname{div}(f) + N \geq 0$ on $U$.
	Pick an integer $n > 0$ such that $nN$ is Cartier.
	We can cover $U$ by open subschemes $U^\prime$ on which $nN = \operatorname{div}(\psi)$ for a rational function $\psi$.
	Then $f^n\psi$ is regular on $U^\prime$.
	Consequently, $h^\ast(f^n\psi)$ is regular on $|h|^{-1}(U^\prime)$.
	Hence, $\operatorname{ord}_F(f) + \operatorname{coeff}_F(h^\ast N) \geq 0$ for every prime divisor $F$ of $Y$ meeting $|h|^{-1}(U)$.
	As $\operatorname{coeff}_F(A) > -1$, it follows that
	\begin{displaymath}
		\operatorname{coeff}_F(h^\ast N + A) > -\operatorname{ord}_F(f) - 1.
	\end{displaymath}
	Rounding up gives $\operatorname{coeff}_F(N_Y) \geq -\operatorname{ord}_F(f)$.
	Thus, $f \in \Gamma(|h|^{-1}(U),\mathcal{O}_Y(N_Y))$.
\end{proof}

\begin{lemma}
	\label{lem:weil-vanishing}
	Let $X$ be an excellent Noetherian scheme over $\mathbb{Q}$ with a dualizing complex $\omega^\bullet_X$.
	Consider a projective birational morphism $\pi\colon W \to X$ with $W$ normal.
	Suppose that $K_W$ is a canonical divisor associated with $\pi^!\omega^\bullet_X$.
	Let $\Delta_W$ be an effective $\mathbb{Q}$-divisor such that $(W,\Delta_W)$ is klt.
	Pick a $\mathbb{Q}$-Cartier Weil divisor $N$ on $W$ such that $N - (K_W + \Delta_W)$ is $\pi$-nef and $\pi$-big.
	Then $\mathbf{R}^i\pi_\ast\mathcal{O}_W(N) = 0$ for all $i > 0$.
\end{lemma}

\begin{proof}
	By \cite[\href{https://stacks.math.columbia.edu/tag/0HAC}{Tag 0HAC}]{StacksProject} and \Cref{remind:vanishing-dualizing}\eqref{remind:vanishing-dualizing-complexes}, $W$ is excellent, and $\pi^!\omega^\bullet_X$ is a dualizing complex on it.
	Denote by $\Theta$ the reduced divisor with support $\operatorname{Supp}(N) \cup \operatorname{Supp}(\Delta_W)$.
	Pick a log resolution $h\colon Y \to W$ of $(W,\Theta)$ (see \Cref{lem:vanishing-log-resolution}).
	Define $K_Y$ to be the canonical divisor associated with $h^!\pi^!\omega^\bullet_X \cong (\pi \circ h)^!\omega^\bullet_X$ as in \Cref{def:pairs}\eqref{def:pairs-canonical}.
	Set
	\begin{displaymath}
		A := K_Y - h^\ast(K_W + \Delta_W) = \sum_F a(F, W,\Delta_W)F \textrm{ and } N_Y := \lceil h^\ast N + A \rceil.
	\end{displaymath}
	As $(W,\Delta_W)$ is klt, the coefficients of $A$ are $> -1$.
	The coefficient of $A$ at the strict transform of a prime divisor $P$ of $W$ is $-\operatorname{coeff}_P(\Delta_W) \in (-1,0]$.
	Hence, by \Cref{lem:vanishing-round-up}, $h_\ast\mathcal{O}_Y(N_Y) = \mathcal{O}_W(N)$.

	By \Cref{lem:vanishing-strict}, the components of $A$ other than strict transforms of components of $\Delta_W$ lie in $\operatorname{Exc}(h)$.
	Moreover, a point of $|h|^{-1}(\operatorname{Supp}(N))$ outside $\operatorname{Exc}(h)$ lies on the strict transform of a component of $N$.
	Hence, the supports of $A$ and of $h^\ast N$ lie in $\operatorname{Exc}(h) \cup h^{-1}_\ast(\operatorname{Supp}(\Theta))$.
	This set is the support of a strict normal crossings divisor.
	It follows that the $\mathbb{Q}$-divisor $B := N_Y - (h^\ast N + A)$ has strict normal crossings support and coefficients in $[0,1)$.
	Set $M := N - (K_W + \Delta_W)$.
	Then $N_Y = K_Y + B + h^\ast M$.
	Since $Y$ is regular, $N_Y$ is Cartier \cite[\href{https://stacks.math.columbia.edu/tag/0AG0}{Tags 0AG0} and \href{https://stacks.math.columbia.edu/tag/0AGA}{0AGA}]{StacksProject}.
	By \Cref{lem:birational-basic}\eqref{lem:birational-basic-composite}, $h$ and $\pi \circ h$ are proper and birational, and hence, maximally dominating.
	It follows from \Cref{rem:vanishing-divisors}\eqref{rem:vanishing-divisors-nef} that $h^\ast M$ is nef and big for both.
	By \Cref{thm:murayama}\eqref{thm:murayama-kv} applied to $h$ and to $\pi \circ h$, the sheaves $\mathbf{R}^ih_\ast\mathcal{O}_Y(N_Y)$ and $\mathbf{R}^i(\pi \circ h)_\ast\mathcal{O}_Y(N_Y)$ vanish for $i > 0$.
	Hence, $\mathbf{R}h_\ast\mathcal{O}_Y(N_Y) \cong \mathcal{O}_W(N)$.
	Since $N_Y$ is Cartier and $h$ is proper, $\mathcal{O}_W(N)$ is coherent \cite[\href{https://stacks.math.columbia.edu/tag/02O5}{Tag 02O5}]{StacksProject}.
	Consequently, the complex
	\begin{displaymath}
		\mathbf{R}\pi_\ast\mathcal{O}_W(N) \cong \mathbf{R}(\pi \circ h)_\ast\mathcal{O}_Y(N_Y)
	\end{displaymath}
	has no cohomology in positive degrees.
\end{proof}

\begin{definition}
	\label{def:vanishing-regular}
	A morphism $p\colon Y^\prime \to Y$ of Noetherian schemes is \textbf{regular} if it is flat with geometrically regular fibers.
	Similarly, a homomorphism of Noetherian rings is \textbf{regular} if the corresponding morphism of spectra is regular.
\end{definition}

\begin{reminder}
	\label{remind:vanishing-regular}
	Let $p\colon Y^\prime \to Y$ be a regular morphism of Noetherian schemes and $y^\prime$ a point of $Y^\prime$.
	Set $y := p(y^\prime)$.
	By \cite[\href{https://stacks.math.columbia.edu/tag/00ON}{Tags 00ON} and \href{https://stacks.math.columbia.edu/tag/00HS}{00HS}]{StacksProject}, we have
	\begin{equation}
		\label{eq:vanishing-dimension-formula}
		\dim\mathcal{O}_{Y^\prime,y^\prime} = \dim\mathcal{O}_{Y,y} + \dim(\mathcal{O}_{Y^\prime,y^\prime}/\mathfrak{m}_y\mathcal{O}_{Y^\prime,y^\prime}).
	\end{equation}
	The ring $\mathcal{O}_{Y^\prime,y^\prime}/\mathfrak{m}_y\mathcal{O}_{Y^\prime,y^\prime}$ is regular because it is a local ring of the fiber of $p$ over $y$.
	If $Y$ is regular, then so is $Y^\prime$ \cite[\href{https://stacks.math.columbia.edu/tag/031E}{Tag 031E}]{StacksProject}.
	The base change of $p$ by a morphism locally of finite type is regular \cite[\href{https://stacks.math.columbia.edu/tag/07C1}{Tag 07C1}]{StacksProject}.
\end{reminder}

\begin{lemma}
	\label{lem:vanishing-snc-base-change}
	Let $p\colon Y^\prime \to Y$ be a regular morphism of Noetherian schemes with $Y$ regular.
	Consider a strict normal crossings divisor $D = \sum_i D_i$ on $Y$ with components $D_i$ (see \Cref{rem:vanishing-divisors}\eqref{rem:vanishing-divisors-snc}) and a $\mathbb{Q}$-divisor $B = \sum_i b_iD_i$.
	Then every $D_i \times_Y Y^\prime$ is a disjoint union of prime divisors of $Y^\prime$, and no prime divisor occurs for two indices.
	The sum $D \times_Y Y^\prime$ of all these prime divisors is a strict normal crossings divisor.
	Moreover, $p^\ast B = \sum_i b_i(D_i \times_Y Y^\prime)$.
	In particular, $\lceil p^\ast B \rceil = p^\ast\lceil B \rceil$.
\end{lemma}

\begin{proof}
	Fix a point $y^\prime \in Y^\prime$ with image $y := p(y^\prime)$.
	Denote by $I$ the set of indices $i$ with $y \in D_i$.
	For $i \in I$, pick a local equation $z_i \in \mathcal{O}_{Y,y}$ of $D_i$.
	These $z_i$ form part of a regular system of parameters of $\mathcal{O}_{Y,y}$.
	Consider a subset $J \subseteq I$.
	By \cite[\href{https://stacks.math.columbia.edu/tag/00NQ}{Tag 00NQ}]{StacksProject}, the ring $\mathcal{O}_{Y,y}/(z_i : i \in J)$ is regular of dimension $\dim\mathcal{O}_{Y,y} - |J|$.
	The ring $\mathcal{O}_{Y^\prime,y^\prime}/(z_i : i \in J)$ is flat over it.
	Its closed fiber is the regular ring $\mathcal{O}_{Y^\prime,y^\prime}/\mathfrak{m}_y\mathcal{O}_{Y^\prime,y^\prime}$.
	Hence, $\mathcal{O}_{Y^\prime,y^\prime}/(z_i : i \in J)$ is regular \cite[\href{https://stacks.math.columbia.edu/tag/031E}{Tag 031E}]{StacksProject}.
	By \eqref{eq:vanishing-dimension-formula} and \cite[\href{https://stacks.math.columbia.edu/tag/00ON}{Tags 00ON} and \href{https://stacks.math.columbia.edu/tag/00HS}{00HS}]{StacksProject}, its dimension is $\dim\mathcal{O}_{Y^\prime,y^\prime} - |J|$.
	Consequently, the $z_i$, $i \in J$, form part of a regular system of parameters of $\mathcal{O}_{Y^\prime,y^\prime}$.

	For $J = \{i\}$, this shows that $D_i \times_Y Y^\prime$ is regular of pure codimension one and that $z_i$ is a local equation of it at $y^\prime$.
	Hence, its connected components are prime divisors.
	For $J = \{i,j\}$ with $i \neq j$, it shows that $y^\prime$ is not the generic point of a prime divisor contained in both $D_i \times_Y Y^\prime$ and $D_j \times_Y Y^\prime$.
	Taking $J = I$ shows that the components of $D \times_Y Y^\prime$ through $y^\prime$ have local equations forming part of a regular system of parameters.
	Hence, $D \times_Y Y^\prime$ is a strict normal crossings divisor.
	Finally, near $y^\prime$, the divisor $p^\ast D_i = \operatorname{div}(p^\ast z_i)$ is the reduced divisor $D_i \times_Y Y^\prime$.
\end{proof}

\begin{definition}
	\label{def:vanishing-regular-pullback}
	Let $p\colon W^\prime \to W$ be a regular morphism of normal Noetherian schemes.
	For a $\mathbb{Q}$-divisor $D$ on $W$, define $p^\ast D$ to be the $\mathbb{Q}$-divisor on $W^\prime$ whose coefficient at a prime divisor $P^\prime$ is as follows:
	\begin{itemize}
		\item if $p$ maps the generic point of $P^\prime$ to the generic point of a prime divisor $P$ of $W$, the coefficient is $\operatorname{coeff}_P(D)$;
		\item otherwise, it is $0$.
	\end{itemize}
\end{definition}

\begin{remark}
	\label{rem:vanishing-regular-pullback}
	Let $p\colon W^\prime \to W$ be a regular morphism of normal Noetherian schemes.
	Consider a prime divisor $P^\prime$ of $W^\prime$ with generic point $\xi^\prime$.
	Set $\xi := p(\xi^\prime)$.
	By \eqref{eq:vanishing-dimension-formula}, one of the following two cases occurs:
	\begin{itemize}
		\item The point $\xi$ is the generic point of a prime divisor $P$, and $\mathcal{O}_{W^\prime,\xi^\prime}/\mathfrak{m}_\xi\mathcal{O}_{W^\prime,\xi^\prime}$ is a field.
		Then a uniformizer of $\mathcal{O}_{W,\xi}$ is a uniformizer of $\mathcal{O}_{W^\prime,\xi^\prime}$.
		\item The point $\xi$ is a generic point of $W$.
		Then every nonzero element of the field $\mathcal{O}_{W,\xi}$ pulls back to a unit of $\mathcal{O}_{W^\prime,\xi^\prime}$.
	\end{itemize}
	Since $p$ is flat, it maps generic points of $W^\prime$ to generic points of $W$ \cite[\href{https://stacks.math.columbia.edu/tag/00HS}{Tag 00HS}]{StacksProject}.
	Hence, for a $\mathbb{Q}$-Cartier divisor $D$ on $W$, the divisor $p^\ast D$ of \Cref{def:vanishing-regular-pullback} is the pullback of \Cref{def:vanishing-divisors}\eqref{def:vanishing-divisors-cartier}.
	Next, let $D$ be a $\mathbb{Q}$-divisor on $W$.
	Then the closed subset $|p|^{-1}(\operatorname{Supp}(D))$ of $W^\prime$ contains no generic point of $W^\prime$.
	Since $\dim\mathcal{O}_{W^\prime,\xi^\prime} = 1$, an irreducible closed subset of $W^\prime$ which strictly contains $P^\prime$ is an irreducible component of $W^\prime$.
	If the coefficient of $p^\ast D$ at $P^\prime$ is nonzero, then $P^\prime$ is contained in $|p|^{-1}(\operatorname{Supp}(D))$.
	In this case, $P^\prime$ is an irreducible component of this closed subset.
	Thus, only finitely many coefficients of $p^\ast D$ are nonzero.

	Conversely, let $P$ be a prime divisor of $W$ with generic point $\xi$ such that the fiber of $p$ over $\xi$ is nonempty.
	Pick a generic point $\xi^\prime$ of an irreducible component of this fiber.
	Then $\mathcal{O}_{W^\prime,\xi^\prime}/\mathfrak{m}_\xi\mathcal{O}_{W^\prime,\xi^\prime}$ has dimension zero.
	By \eqref{eq:vanishing-dimension-formula}, $\dim\mathcal{O}_{W^\prime,\xi^\prime} = 1$.
	Hence, the closure of $\xi^\prime$ is a prime divisor of $W^\prime$, and the first case occurs for it.
\end{remark}

\begin{lemma}
	\label{lem:vanishing-divisorial-base-change}
	Let $S$ be a normal Noetherian domain with fraction field $L$ and $D$ a Weil divisor on $\operatorname{Spec}(S)$.
	Then the following hold:
	\begin{enumerate}[label=(\arabic*), ref=\arabic*]
		\item\label{lem:vanishing-divisorial-base-change-finite}
		The $S$-module $\Gamma(\operatorname{Spec}(S),\mathcal{O}_{\operatorname{Spec}(S)}(D))$ is nonzero and finite.
		\item\label{lem:vanishing-divisorial-base-change-stalk}
		Let $P$ be a prime divisor of $\operatorname{Spec}(S)$ with generic point $\xi$.
		Then the $\mathcal{O}_{\operatorname{Spec}(S),\xi}$-submodule of $L$ generated by $\Gamma(\operatorname{Spec}(S),\mathcal{O}_{\operatorname{Spec}(S)}(D))$ consists of zero and the nonzero $f \in L$ with $\operatorname{ord}_P(f) \geq -\operatorname{coeff}_P(D)$.
		\item\label{lem:vanishing-divisorial-base-change-regular}
		Let $S \to S^\prime$ be a regular homomorphism to a normal Noetherian domain with fraction field $L^\prime$.
		Denote by $p\colon \operatorname{Spec}(S^\prime) \to \operatorname{Spec}(S)$ the corresponding morphism.
		Then the $S^\prime$-submodule of $L^\prime$ generated by $\Gamma(\operatorname{Spec}(S),\mathcal{O}_{\operatorname{Spec}(S)}(D))$ is $\Gamma(\operatorname{Spec}(S^\prime),\mathcal{O}_{\operatorname{Spec}(S^\prime)}(p^\ast D))$.
	\end{enumerate}
\end{lemma}

\begin{proof}
	Set
	\begin{displaymath}
		I := \Gamma(\operatorname{Spec}(S),\mathcal{O}_{\operatorname{Spec}(S)}(D)) \textrm{ and } J := \Gamma(\operatorname{Spec}(S),\mathcal{O}_{\operatorname{Spec}(S)}(-D)).
	\end{displaymath}
	By \Cref{def:vanishing-divisors}\eqref{def:vanishing-divisors-weil}, the nonzero elements of $I$ are the nonzero $f \in L$ with $\operatorname{ord}_P(f) \geq -\operatorname{coeff}_P(D)$ for every prime divisor $P$.

	\begin{enumerate}[label=(\arabic*)]
		\item
		Choose a nonzero element in the prime ideal of each component of $D$.
		A product $c \in S$ of suitable powers of these elements satisfies $\operatorname{ord}_P(c) \geq |\operatorname{coeff}_P(D)|$ for every prime divisor $P$.
		Then $c \in I$.
		Moreover, by \Cref{rem:vanishing-divisors}\eqref{rem:vanishing-divisors-regular}, $cI \subseteq S$.
		Hence, $I$ is nonzero and isomorphic to an ideal of the Noetherian ring $S$.
		In particular, $I$ is finite.

		\item
		Let $P$ be a prime divisor with generic point $\xi$.
		The nonzero elements $f$ of the $\mathcal{O}_{\operatorname{Spec}(S),\xi}$-module generated by $I$ satisfy $\operatorname{ord}_P(f) \geq -\operatorname{coeff}_P(D)$.
		Conversely, let $f \in L$ be a nonzero element with $\operatorname{ord}_P(f) \geq -\operatorname{coeff}_P(D)$.
		The inequality $\operatorname{ord}_Q(f) < -\operatorname{coeff}_Q(D)$ holds for only finitely many prime divisors $Q$.
		Since $Q \neq P$, the prime ideal of such a $Q$ is not contained in the prime ideal of $P$.
		Choose an element of the prime ideal of each such $Q$ which does not lie in the prime ideal of $P$.
		A product $t \in S$ of suitable powers of these elements satisfies $\operatorname{ord}_Q(tf) \geq -\operatorname{coeff}_Q(D)$ for each such $Q$.
		Hence, $tf \in I$.
		Since $t$ is a unit of $\mathcal{O}_{\operatorname{Spec}(S),\xi}$, $f$ lies in the module generated by $I$.

		\item
		We first show that $I$ consists of the $f \in L$ with $fJ \subseteq S$.
		For $f \in I$ and $g \in J$, \Cref{rem:vanishing-divisors}\eqref{rem:vanishing-divisors-regular} implies that the product $fg$ lies in $S$.
		Conversely, let $f \in L$ be nonzero with $fJ \subseteq S$.
		Let $P$ be a prime divisor with generic point $\xi$ and $\pi$ a uniformizer of $\mathcal{O}_{\operatorname{Spec}(S),\xi}$.
		By \eqref{lem:vanishing-divisorial-base-change-stalk} for $-D$, $\pi^{\operatorname{coeff}_P(D)}$ lies in the $\mathcal{O}_{\operatorname{Spec}(S),\xi}$-module generated by $J$.
		Hence, $f\pi^{\operatorname{coeff}_P(D)} \in \mathcal{O}_{\operatorname{Spec}(S),\xi}$.
		It follows that $\operatorname{ord}_P(f) \geq -\operatorname{coeff}_P(D)$.
		Thus, $f \in I$.

		By \eqref{lem:vanishing-divisorial-base-change-finite} for $-D$, $J$ is a nonzero finite $S$-module.
		We claim that the map $I \to \operatorname{Hom}_S(J,S)$ which sends $f$ to the multiplication by $f$ is an isomorphism.
		It is injective because $J \neq 0$.
		An $S$-linear map $J \to S$ extends to an $L$-linear map $J \otimes_S L \to L$.
		Since $J \otimes_S L = L$, this map is the multiplication by an element $f \in L$.
		Then $fJ \subseteq S$.
		Hence, $f \in I$.
		This proves the claim.

		Since $S \to S^\prime$ is flat, the nonzero elements of $S$ are nonzerodivisors on $S^\prime$.
		Hence, $L \otimes_S S^\prime$ is a subring of $L^\prime$.
		By flatness, for an $S$-submodule $N \subseteq L$, the map $N \otimes_S S^\prime \to L^\prime$ is injective.
		Its image is the $S^\prime$-submodule $NS^\prime$ generated by $N$.
		Since $J$ is a finite module over the Noetherian ring $S$, \cite[\href{https://stacks.math.columbia.edu/tag/087R}{Tag 087R}]{StacksProject} gives
		\begin{displaymath}
			\operatorname{Hom}_S(J,S) \otimes_S S^\prime \cong \operatorname{Hom}_{S^\prime}(JS^\prime, S^\prime).
		\end{displaymath}
		This isomorphism maps the multiplication by $f \in I$ to the multiplication by $f$.
		As in the previous paragraph, $\operatorname{Hom}_{S^\prime}(JS^\prime, S^\prime)$ consists of the multiplications by the $f \in L^\prime$ with $fJS^\prime \subseteq S^\prime$.
		Hence, $IS^\prime$ consists of the $f \in L^\prime$ with $fJS^\prime \subseteq S^\prime$.

		Let $P^\prime$ be a prime divisor of $\operatorname{Spec}(S^\prime)$ with generic point $\xi^\prime$.
		Set $\xi := p(\xi^\prime)$.
		We claim that the $\mathcal{O}_{\operatorname{Spec}(S^\prime),\xi^\prime}$-module generated by $J$ is generated by an element of order $\operatorname{coeff}_{P^\prime}(p^\ast D)$ at $P^\prime$.
		We use the two cases of \Cref{rem:vanishing-regular-pullback}.
		In the first case, $\xi$ is the generic point of a prime divisor $P$, and a uniformizer $\pi$ at $\xi$ is a uniformizer at $\xi^\prime$.
		By \eqref{lem:vanishing-divisorial-base-change-stalk} for $-D$, the module in question is generated by $\pi^{\operatorname{coeff}_P(D)}$.
		In the second case, $L \subseteq \mathcal{O}_{\operatorname{Spec}(S^\prime),\xi^\prime}$.
		Since $J \neq 0$, the module in question is $\mathcal{O}_{\operatorname{Spec}(S^\prime),\xi^\prime}$.
		Moreover, $\operatorname{coeff}_{P^\prime}(p^\ast D) = 0$.
		This proves the claim.

		By \Cref{rem:vanishing-divisors}\eqref{rem:vanishing-divisors-regular}, an element of $L^\prime$ lies in $S^\prime$ if, and only if, it lies in the local rings at the generic points of all prime divisors of $\operatorname{Spec}(S^\prime)$.
		Therefore, a nonzero $f \in L^\prime$ satisfies $fJS^\prime \subseteq S^\prime$ if, and only if, $\operatorname{ord}_{P^\prime}(f) + \operatorname{coeff}_{P^\prime}(p^\ast D) \geq 0$ for every prime divisor $P^\prime$ of $\operatorname{Spec}(S^\prime)$.
		By \Cref{def:vanishing-divisors}\eqref{def:vanishing-divisors-weil}, it follows that
		\begin{displaymath}
			IS^\prime = \Gamma(\operatorname{Spec}(S^\prime),\mathcal{O}_{\operatorname{Spec}(S^\prime)}(p^\ast D)).
		\end{displaymath}
		This completes the proof.
	\end{enumerate}
\end{proof}

\begin{lemma}
	\label{lem:vanishing-canonical-base-change}
	Let $W$ be a normal excellent Noetherian scheme over $\mathbb{Q}$ with a dualizing complex $\omega^\bullet_W$.
	Consider a regular morphism $p\colon W^\prime \to W$ with $W^\prime$ Noetherian and excellent.
	Suppose that $\mathbf{L}p^\ast\omega^\bullet_W$ is a dualizing complex on $W^\prime$.
	Then the following hold:
	\begin{enumerate}[label=(\arabic*), ref=\arabic*]
		\item\label{lem:vanishing-canonical-base-change-base}
		The scheme $W^\prime$ is normal.
		Moreover, the canonical divisor $K_{W^\prime}$ associated with $\mathbf{L}p^\ast\omega^\bullet_W$ and the pullback of the rational sections defining $K_W$ is $p^\ast K_W$.
		\item\label{lem:vanishing-canonical-base-change-model}
		Let $h\colon Y \to W$ be a proper birational morphism with $Y$ regular.
		Denote by $p^\prime\colon Y \times_W W^\prime \to Y$ and $h^\prime\colon Y \times_W W^\prime \to W^\prime$ the projections.
		Then $Y \times_W W^\prime$ is regular, and $h^\prime$ is proper and birational.
		Moreover, the canonical divisor $K_{Y \times_W W^\prime}$ defined through $h^\prime$ by $\mathbf{L}p^\ast\omega^\bullet_W$ and the rational sections defining $K_{W^\prime}$ is $(p^\prime)^\ast K_Y$.
	\end{enumerate}
\end{lemma}

\begin{proof}
	\hfill
	\begin{enumerate}[label=(\arabic*)]
		\item
		The scheme $W^\prime$ is normal \cite[\href{https://stacks.math.columbia.edu/tag/0BFK}{Tag 0BFK}]{StacksProject}.
		Let $P^\prime$ be a prime divisor of $W^\prime$ with generic point $\xi^\prime$.
		Set $\xi := p(\xi^\prime)$.
		Let $m$ be the integer of \Cref{def:pairs}\eqref{def:pairs-canonical}.
		By flatness, $\mathcal{H}^m(\mathbf{L}p^\ast\omega^\bullet_W) = p^\ast\mathcal{H}^m(\omega^\bullet_W)$.
		Hence, a generator of the stalk of $\mathcal{H}^m(\omega^\bullet_W)$ at $\xi$ pulls back to a generator of the stalk at $\xi^\prime$.
		Therefore, by the two cases of \Cref{rem:vanishing-regular-pullback}, $K_{W^\prime} = p^\ast K_W$.

		\item
		Recall that $K_Y$ is defined by the rational section $s_Y$ (see \Cref{def:pairs}\eqref{def:pairs-canonical}).
		The morphism $p^\prime$ is regular (see \Cref{remind:vanishing-regular}).
		Hence, $Y \times_W W^\prime$ is regular.
		Moreover, $h^\prime$ is proper (see \Cref{lem:preliminaries-flat-base-change}\eqref{lem:preliminaries-flat-base-change-proper}) and birational (see \Cref{lem:birational-basic}\eqref{lem:birational-basic-flat}).
		In particular, $Y \times_W W^\prime$ is excellent \cite[\href{https://stacks.math.columbia.edu/tag/0HAC}{Tag 0HAC}]{StacksProject}.
		By \Cref{lem:vanishing-same-section}\eqref{lem:vanishing-same-section-open}, we may assume that $W$ and $W^\prime$ are affine.
		Then, by \Cref{lem:vanishing-trace}\eqref{lem:vanishing-trace-flat},
		\begin{displaymath}
			\mathbf{L}(p^\prime)^\ast h^!\omega^\bullet_W \cong (h^\prime)^!\mathbf{L}p^\ast\omega^\bullet_W.
		\end{displaymath}
		This complex is a dualizing complex on $Y \times_W W^\prime$.
		By \eqref{lem:vanishing-canonical-base-change-base} applied to $p^\prime$, $(p^\prime)^\ast K_Y$ is the canonical divisor associated with $\mathbf{L}(p^\prime)^\ast h^!\omega^\bullet_W$ and $(p^\prime)^\ast s_Y$.
		Note that two canonical divisors associated with isomorphic dualizing complexes differ by the divisor of a rational function (see \Cref{def:pairs}\eqref{def:pairs-canonical}).
		Moreover, $h^\prime$ identifies the function fields.
		Hence,
		\begin{displaymath}
			(p^\prime)^\ast K_Y = K_{Y \times_W W^\prime} + \operatorname{div}((h^\prime)^\ast f)
		\end{displaymath}
		for a rational function $f$ on $W^\prime$ which is nonzero on every connected component.
		Let $P^\prime$ be a prime divisor of $W^\prime$ with generic point $\xi^\prime$.
		Denote by $y^\prime$ the generic point of $(h^\prime)^{-1}_\ast P^\prime$.
		By \Cref{rem:vanishing-regular-pullback}, $\xi := p(\xi^\prime)$ has codimension at most one.
		Hence, $\xi$ lies in $U_h$ (see \Cref{lem:vanishing-strict}), and $p^\prime(y^\prime)$ is the unique point of $Y$ over $\xi$.
		If $\xi$ is the generic point of a prime divisor $P$, then $p^\prime(y^\prime)$ is the generic point of $h^{-1}_\ast P$.
		In this case, the coefficient of $(p^\prime)^\ast K_Y$ at $(h^\prime)^{-1}_\ast P^\prime$ is $\operatorname{coeff}_{h^{-1}_\ast P}(K_Y) = \operatorname{coeff}_P(K_W)$.
		Otherwise, this coefficient is zero.
		In both cases, it equals
		\begin{displaymath}
			\operatorname{coeff}_{P^\prime}(p^\ast K_W) = \operatorname{coeff}_{P^\prime}(K_{W^\prime}).
		\end{displaymath}
		By \Cref{def:pairs}\eqref{def:pairs-canonical}, this is also the coefficient of $K_{Y \times_W W^\prime}$ at $(h^\prime)^{-1}_\ast P^\prime$.
		Hence, $\operatorname{ord}_{P^\prime}(f) = 0$ for every prime divisor $P^\prime$ of $W^\prime$ (see \Cref{lem:vanishing-strict}).
		Thus, $f$ is a unit on the normal scheme $W^\prime$ (see \Cref{rem:vanishing-divisors}\eqref{rem:vanishing-divisors-regular}), and $K_{Y \times_W W^\prime} = (p^\prime)^\ast K_Y$.
	\end{enumerate}
\end{proof}

\begin{lemma}
	\label{lem:vanishing-klt-base-change}
	Let $W$ be a normal excellent Noetherian scheme over $\mathbb{Q}$ with a dualizing complex $\omega^\bullet_W$ and $(W,\Delta)$ a klt pair.
	Consider a regular morphism $p\colon W^\prime \to W$ with $W^\prime$ Noetherian and excellent.
	Suppose that $\mathbf{L}p^\ast\omega^\bullet_W$ is a dualizing complex on $W^\prime$.
	Then $W^\prime$ is normal.
	The canonical divisor $K_{W^\prime}$ associated with $\mathbf{L}p^\ast\omega^\bullet_W$ and the pullback of the rational sections defining $K_W$ satisfies $K_{W^\prime} + p^\ast\Delta = p^\ast(K_W + \Delta)$.
	Moreover, $(W^\prime, p^\ast\Delta)$ is a klt pair.
\end{lemma}

\begin{proof}
	By \Cref{lem:vanishing-canonical-base-change}\eqref{lem:vanishing-canonical-base-change-base}, $W^\prime$ is normal and $K_{W^\prime} + p^\ast\Delta = p^\ast(K_W+\Delta)$.
	This $\mathbb{Q}$-divisor is $\mathbb{Q}$-Cartier (see \Cref{rem:vanishing-regular-pullback}).

	Let $h\colon Y \to W$ be a log resolution of $(W,\Delta)$ (see \Cref{lem:vanishing-log-resolution}).
	Since $(W,\Delta)$ is klt, the $\mathbb{Q}$-divisor $B := h^\ast(K_W + \Delta) - K_Y$ has coefficients $< 1$.
	Its support lies in the strict normal crossings divisor with support $\operatorname{Exc}(h) \cup h^{-1}_\ast(\operatorname{Supp}(\Delta))$.
	Denote by $p^\prime\colon Y \times_W W^\prime \to Y$ and $h^\prime\colon Y \times_W W^\prime \to W^\prime$ the projections.
	By \Cref{lem:vanishing-canonical-base-change}\eqref{lem:vanishing-canonical-base-change-model}, $Y \times_W W^\prime$ is regular, $h^\prime$ is proper and birational, and $K_{Y \times_W W^\prime} = (p^\prime)^\ast K_Y$.
	Since $(h^\prime)^\ast \circ p^\ast = (p^\prime)^\ast \circ h^\ast$ on $\mathbb{Q}$-Cartier divisors, it follows that
	\begin{displaymath}
		(h^\prime)^\ast(K_{W^\prime} + p^\ast\Delta) - K_{Y \times_W W^\prime} = (p^\prime)^\ast B.
	\end{displaymath}
	By \Cref{lem:vanishing-snc-base-change}, this $\mathbb{Q}$-divisor has strict normal crossings support.
	Its nonzero coefficients are among those of $B$, and hence, are $< 1$.
	Thus, by \Cref{lem:vanishing-discrepancies}\eqref{lem:vanishing-discrepancies-one}, $(W^\prime, p^\ast\Delta)$ is klt.
\end{proof}

\begin{lemma}
	\label{lem:regular-klt}
	Let $(S,\mathfrak{m},k)$ be an excellent local $\mathbb{Q}$-algebra with a dualizing complex $\omega^\bullet_S$.
	Then the following hold:
	\begin{enumerate}[label=(\arabic*), ref=\arabic*]
		\item\label{lem:regular-klt-base-change}
		Let $S \to S^\prime$ be a regular local homomorphism to an excellent Noetherian local ring.
		Then $\omega^\bullet_S \otimes^{\mathbf{L}}_S S^\prime$ is a dualizing complex for $S^\prime$.
		\item\label{lem:regular-klt-pair}
		Suppose that $S$ is normal and that $(\operatorname{Spec}(S), \Delta_S)$ is klt for an effective $\mathbb{Q}$-divisor $\Delta_S$ on $\operatorname{Spec}(S)$.
		Let $S \to S^\prime$ be as in \eqref{lem:regular-klt-base-change}.
		Denote by $p\colon \operatorname{Spec}(S^\prime) \to \operatorname{Spec}(S)$ the corresponding morphism.
		Then $S^\prime$ is normal and $(\operatorname{Spec}(S^\prime), p^\ast\Delta_S)$ is klt.
		\item\label{lem:regular-klt-cases}
		The homomorphisms $S \to \widehat{S}$ and $S \to \widehat{(\widehat{S})^{\textrm{sh}}}$ are regular local homomorphisms to excellent Noetherian local rings (see \Cref{lem:sh-completion}).
	\end{enumerate}
\end{lemma}

\begin{proof}
	\hfill
	\begin{enumerate}[label=(\arabic*)]
		\item Set $\omega^\prime := \omega^\bullet_S \otimes^{\mathbf{L}}_S S^\prime$.
		The ring $F := S^\prime/\mathfrak{m}S^\prime$ is regular (see \Cref{remind:vanishing-regular}).
		Denote by $k^\prime$ its residue field.
		By flatness, $\omega^\prime$ is bounded with finitely generated cohomology modules.
		As $S \to S^\prime$ is flat,
		\begin{displaymath}
			\mathbf{R}\operatorname{Hom}_S(K,\omega^\bullet_S) \otimes^{\mathbf{L}}_S S^\prime \cong \mathbf{R}\operatorname{Hom}_{S^\prime}(K \otimes^{\mathbf{L}}_S S^\prime,\omega^\prime)
		\end{displaymath}
		for every pseudocoherent $K \in D(S)$.
		See \cite[\href{https://stacks.math.columbia.edu/tag/0A6A}{Tag 0A6A}, case (3)]{StacksProject}.
		For $K = \omega^\bullet_S$, we compose it with the base change of the isomorphism $S \to \mathbf{R}\operatorname{Hom}_S(\omega^\bullet_S,\omega^\bullet_S)$.
		By construction, on $H^0$ the isomorphism above maps $\operatorname{id}_{\omega^\bullet_S} \otimes 1$ to $\operatorname{id}_{\omega^\prime}$.
		Hence, the canonical map $S^\prime \to \mathbf{R}\operatorname{Hom}_{S^\prime}(\omega^\prime,\omega^\prime)$ is an isomorphism.
		For $K = k$, the complex $\mathbf{R}\operatorname{Hom}_S(k,\omega^\bullet_S)$ is a dualizing complex of the field $k$ \cite[\href{https://stacks.math.columbia.edu/tag/0A7I}{Tag 0A7I}]{StacksProject}.
		Hence, it is isomorphic to $k[-d]$ for an integer $d$ (see \Cref{remind:vanishing-dualizing}\eqref{remind:vanishing-dualizing-complexes}).
		It follows that $\mathbf{R}\operatorname{Hom}_{S^\prime}(F,\omega^\prime) \cong F[-d]$ in $D(S^\prime)$.
		Denote by $E \in D(F)$ the object $\mathbf{R}\operatorname{Hom}(F,\omega^\prime)$ of \cite[\href{https://stacks.math.columbia.edu/tag/0A70}{Tag 0A70}]{StacksProject}.
		Its image in $D(S^\prime)$ is $\mathbf{R}\operatorname{Hom}_{S^\prime}(F,\omega^\prime)$.
		Hence, the only nonzero cohomology module of $E$ is isomorphic to $F$.
		Thus, $E \cong F[-d]$ in $D(F)$.
		By loc.\ cit., $\mathbf{R}\operatorname{Hom}(F,-)$ is right adjoint to the restriction functor $D(F) \to D(S^\prime)$.
		Hence,
		\begin{displaymath}
			\operatorname{Ext}^i_{S^\prime}(k^\prime,\omega^\prime) \cong \operatorname{Hom}_{D(F)}(k^\prime,E[i]) \cong \operatorname{Ext}^{i-d}_F(k^\prime,F).
		\end{displaymath}
		The regular local ring $F$ is Gorenstein.
		Consequently, $\operatorname{Ext}^{i-d}_F(k^\prime,F)$ vanishes for $i \gg 0$.
		See \cite[\href{https://stacks.math.columbia.edu/tag/0AWX}{Tags 0AWX} and \href{https://stacks.math.columbia.edu/tag/0BJI}{0BJI}]{StacksProject}.
		By \cite[\href{https://stacks.math.columbia.edu/tag/0AVJ}{Tag 0AVJ}]{StacksProject}, $\omega^\prime$ has finite injective dimension.
		Hence, it is a dualizing complex \cite[\href{https://stacks.math.columbia.edu/tag/0A7B}{Tag 0A7B}]{StacksProject}.

		\item By \eqref{lem:regular-klt-base-change}, $\mathbf{L}p^\ast\omega^\bullet_S$ is a dualizing complex on $\operatorname{Spec}(S^\prime)$.
		Hence, by \Cref{lem:vanishing-klt-base-change}, the claims hold.

		\item The rings $\widehat{S}$ and $\widehat{(\widehat{S})^{\textrm{sh}}}$ are complete, and hence, excellent \cite[\href{https://stacks.math.columbia.edu/tag/07QW}{Tag 07QW}]{StacksProject}.
		An excellent ring is a G-ring \cite[\href{https://stacks.math.columbia.edu/tag/07QT}{Tag 07QT}]{StacksProject}.
		Hence, $S \to \widehat{S}$ is regular \cite[\href{https://stacks.math.columbia.edu/tag/07GH}{Tag 07GH}]{StacksProject}.
		The complete local ring $\widehat{S}$ is henselian \cite[\href{https://stacks.math.columbia.edu/tag/04GM}{Tag 04GM}]{StacksProject}.
		Hence, $(\widehat{S})^{\textrm{sh}}$ is the colimit of a directed system of \'{e}tale $\widehat{S}$-algebras (see \Cref{lem:sh-completion}\eqref{lem:sh-completion-basic}).
		Its fiber rings over $\widehat{S}$ are localizations of quotients of the Noetherian ring $(\widehat{S})^{\textrm{sh}}$, and hence, Noetherian.
		By \cite[\href{https://stacks.math.columbia.edu/tag/07EP}{Tag 07EP}]{StacksProject}, it follows that $\widehat{S} \to (\widehat{S})^{\textrm{sh}}$ is regular.
		As $\widehat{S}$ is a G-ring, so is $(\widehat{S})^{\textrm{sh}}$ \cite[\href{https://stacks.math.columbia.edu/tag/07QR}{Tag 07QR}]{StacksProject}.
		Hence, its completion is regular over it.
		The fiber rings of composites of these homomorphisms are localizations of quotients of Noetherian rings.
		Hence, these composites are regular \cite[\href{https://stacks.math.columbia.edu/tag/07QI}{Tag 07QI}]{StacksProject}.
	\end{enumerate}
\end{proof}

\begin{lemma}
	\label{lem:rational-gorenstein}
	Let $R$ be an excellent normal local Gorenstein $\mathbb{Q}$-algebra with rational singularities.
	Then $R$ has a dualizing complex.
	Moreover, the pair $(\operatorname{Spec}(R), 0)$ is canonical, and in particular, klt.
\end{lemma}

\begin{proof}
	The local ring $R$ is a normal domain.
	By \cite[\href{https://stacks.math.columbia.edu/tag/0HB2}{Tag 0HB2}]{StacksProject}, $R$ is a dualizing complex for itself.
	The rational section $1$ gives $K_{\operatorname{Spec}(R)} = 0$.
	Hence, $(\operatorname{Spec}(R), 0)$ is a pair.
	By \Cref{lem:vanishing-discrepancies}\eqref{lem:vanishing-discrepancies-model-regular}, it suffices to consider a proper birational morphism $h\colon Y \to \operatorname{Spec}(R)$ with $Y$ regular.
	Let $K_Y = \sum_F a(F, \operatorname{Spec}(R),0)F$ be the canonical divisor associated with $h^!R$ and the rational section $1$ of $R$.

	The scheme $Y$ is integral (see \Cref{lem:birational-basic}\eqref{lem:birational-basic-integral}), and hence, connected.
	By \Cref{lem:unit-generic-dualizing}, $h^!R$ is an invertible sheaf placed in one degree.
	This degree is zero because the stalk of $h^!R$ at the generic point is concentrated in degree zero (see \Cref{def:pairs}\eqref{def:pairs-canonical}).
	Set $\omega_Y := \mathcal{H}^0(h^!R)$.

	By adjunction, $\varphi \mapsto \operatorname{Tr}_{h,R} \circ \mathbf{R}h_\ast\varphi$ is a bijection from $\Gamma(Y,\omega_Y) = \operatorname{Hom}(\mathcal{O}_Y, h^!R)$ to $\operatorname{Hom}_{D(R)}(\mathbf{R}h_\ast\mathcal{O}_Y, R)$.
	Since $\operatorname{Spec}(R)$ has rational singularities, the unit $R \to \mathbf{R}h_\ast\mathcal{O}_Y$ is an isomorphism (see \Cref{prop:rational-well-defined}\eqref{prop:rational-well-defined-indep}).
	Composing with it gives a bijection
	\begin{displaymath}
		\Gamma(Y,\omega_Y) \to \operatorname{Hom}_{D(R)}(R,R) = R.
	\end{displaymath}
	It is induced by the trace on $H^0$.
	Let $\sigma \in \Gamma(Y,\omega_Y)$ be the element mapped to $1$.
	At the generic point, the trace induces the isomorphism $\tau_\eta$ of \Cref{def:pairs}\eqref{def:pairs-canonical}.
	Hence, the rational section $s_Y = \tau_\eta^{-1}(1)$ defining $K_Y$ is the germ of $\sigma$.
	In particular, $s_Y$ lies in the stalk of $\omega_Y$ at the generic point of every prime divisor.
	Thus, $K_Y$ is effective, and all discrepancies are $\geq 0$.
\end{proof}

\begin{setup}
	\label{setup:cyclic}
	Let $W$ be a normal excellent Noetherian scheme over $\mathbb{Q}$ and $E$ an effective $\mathbb{Q}$-Cartier Weil divisor on $W$.
	A \textbf{cyclic chart} of $E$ is a tuple $(W_0,w,x,\zeta)$ with the following properties:
	\begin{itemize}
		\item the scheme $W_0 = \operatorname{Spec}(B_0)$ is an affine open subscheme of $W$, and $B_0$ is a normal domain;
		\item the integer $w$ is $\geq 1$;
		\item the element $x \in B_0$ is nonzero, and $wE|_{W_0} = \operatorname{div}(x)$;
		\item the element $\zeta \in B_0$ is a primitive $w$-th root of unity.
	\end{itemize}
	Let $K$ be the fraction field of $B_0$.
	Set $L := K[t]/(t^w - x)$.
	As $t^w - x$ is prime to its derivative, $L$ is a finite product of finite field extensions of $K$.
	The \textbf{normalized cyclic cover} of the chart is the normalization $q\colon V \to W_0$ of $W_0$ in $L$.
	By \Cref{lem:vanishing-hurwitz}\eqref{lem:vanishing-hurwitz-finite}, $q$ is finite and surjective, and $V$ is normal and excellent.
	Set $\mu_w := \{1,\zeta,\dots,\zeta^{w-1}\}$.
	For $\theta \in \mu_w$, denote by $\sigma_\theta$ the $K$-algebra automorphism of $L$ with $\sigma_\theta(t) = \theta t$.
	This action of $\mu_w$ on $L$ preserves the integral closure in $L$ of every subring of $K$.
	Hence, $\mu_w$ acts on $V$ over $W_0$.
	For $0 \leq j < w$, the subspace $Kt^j$ is the $\zeta^j$-eigenspace of $\sigma_\zeta$.
	Hence, the ring of invariants is $L^{\mu_w} = K$.
\end{setup}

\begin{lemma}
	\label{lem:vanishing-invariants}
	Let $B$ be a normal Noetherian domain containing $\mathbb{Q}$ and $K$ its fraction field.
	Pick an integer $w \geq 1$ and a nonzero element $x \in B$.
	Suppose that $\zeta \in B$ is a primitive $w$-th root of unity.
	Let $\mu_w$ act on the integral closure $C$ of $B$ in $L := K[t]/(t^w-x)$ as in \Cref{setup:cyclic}.
	Set $D := \frac{1}{w}\operatorname{div}(x)$.
	Then, for every integer $a$, the $B$-submodule $t^aC$ of $L$ is stable under $\mu_w$, and
	\begin{displaymath}
		(t^aC)^{\mu_w} = t^aC \cap K = \Gamma(\operatorname{Spec}(B),\mathcal{O}_{\operatorname{Spec}(B)}(-\lceil aD \rceil)).
	\end{displaymath}
\end{lemma}

\begin{proof}
	As $\sigma_\theta(t^ac) = \theta^at^a\sigma_\theta(c)$, $t^aC$ is stable under $\mu_w$.
	Its invariants are $t^aC \cap L^{\mu_w} = t^aC \cap K$.
	Let $f \in K$ be nonzero.
	As $t$ is a unit of $L$, we have $f \in t^aC$ if, and only if, $y := ft^{-a}$ is integral over $B$.
	We claim that this holds if, and only if, $y^w = f^wx^{-a}$ lies in $B$.
	Indeed, if $y$ is integral, then $y^w \in K$ is integral over $B$, and hence, by normality, lies in $B$.
	Conversely, if $y^w \in B$, then $y$ is a root of $T^w - y^w$.
	By \Cref{rem:vanishing-divisors}\eqref{rem:vanishing-divisors-regular}, $f^wx^{-a} \in B$ if, and only if, $w\operatorname{ord}_P(f) - a\operatorname{ord}_P(x) \geq 0$ for every prime divisor $P$ of $\operatorname{Spec}(B)$.
	As $\operatorname{coeff}_P(D) = \frac{1}{w}\operatorname{ord}_P(x)$ and $\operatorname{ord}_P(f)$ is an integer, this means that $\operatorname{ord}_P(f) \geq \lceil a\operatorname{coeff}_P(D) \rceil$ for every $P$.
	In other words,
	\begin{displaymath}
		f \in \Gamma(\operatorname{Spec}(B),\mathcal{O}_{\operatorname{Spec}(B)}(-\lceil aD \rceil)).
	\end{displaymath}
	This completes the proof.
\end{proof}

\begin{lemma}
	\label{lem:vanishing-quotient-rational}
	Let $Y$ be a regular integral excellent Noetherian scheme over $\mathbb{Q}$ with function field $K$.
	Pick an integer $w \geq 1$.
	Suppose that $\zeta \in \Gamma(Y,\mathcal{O}_Y)$ is a primitive $w$-th root of unity.
	Consider a strict normal crossings divisor $D$ on $Y$ and a nonzero element $z \in \Gamma(Y,\mathcal{O}_Y)$ with $\operatorname{Supp}(\operatorname{div}(z)) \subseteq \operatorname{Supp}(D)$.
	Denote by $\nu\colon \overline{V} \to Y$ the normalization of $Y$ in $L := K[t]/(t^w - z)$.
	Then the following hold:
	\begin{enumerate}[label=(\arabic*), ref=\arabic*]
		\item\label{lem:vanishing-quotient-rational-chart}
		For every $y \in Y$, there exist an integral affine open neighborhood $Y_1 = \operatorname{Spec}(B_1)$ of $y$, elements $z_1,\dots,z_c \in B_1$, and a unit $u$ of $B_1$ with the following properties:
		\begin{itemize}
			\item the elements $z_1,\dots,z_c$ are as in \Cref{lem:vanishing-kummer}, and the zero loci of these elements are the intersections with $Y_1$ of the components of $D$ meeting $Y_1$;
			\item the morphism $g\colon U \to Y_1$ of \Cref{lem:vanishing-kummer} defined by $z_1,\dots,z_c$, $u$, and $w$ is the composite of a finite surjective morphism $\upsilon\colon U \to \overline{V} \times_Y Y_1$ with the projection $\overline{V} \times_Y Y_1 \to Y_1$.
		\end{itemize}
		\item\label{lem:vanishing-quotient-rational-rational}
		The scheme $\overline{V}$ has rational singularities.
	\end{enumerate}
\end{lemma}

\begin{proof}
	\hfill
	\begin{enumerate}[label=(\arabic*)]
		\item Fix $y \in Y$.
		Denote by $D_1,\dots,D_c$ the components of $D$ through $y$ and by $z_1,\dots,z_c \in \mathcal{O}_{Y,y}$ local equations of $D_1,\dots,D_c$.
		These local equations form part of a regular system of parameters.
		By \cite[\href{https://stacks.math.columbia.edu/tag/0AG0}{Tag 0AG0}]{StacksProject}, $\mathcal{O}_{Y,y}$ is factorial.
		As the $z_j$ are prime elements, there exist integers $m_j \geq 0$ and a unit $u$ of $\mathcal{O}_{Y,y}$ such that $z = u\prod_j z_j^{m_j}$.
		Choose an integral affine open neighborhood $Y_1 = \operatorname{Spec}(B_1)$ of $y$ with the following properties:
		\begin{itemize}
			\item it meets no other component of $D$;
			\item for every $j$, the element $z_j$ lies in $B_1$ and generates the ideal of $D_j \cap Y_1$;
			\item the element $u$ is a unit of $B_1$, and $z = u\prod_j z_j^{m_j}$ in $B_1$.
		\end{itemize}
		At every point of $Y_1$, the $z_j$ which vanish there are local equations of the components of $D$ through it.
		Hence, $z_1,\dots,z_c$ satisfy the hypothesis of \Cref{lem:vanishing-kummer} (see \Cref{rem:vanishing-divisors}\eqref{rem:vanishing-divisors-snc}).
		Let $g\colon U = \operatorname{Spec}(B_3) \to Y_1$ be the morphism of \Cref{lem:vanishing-kummer}.
		By \Cref{lem:vanishing-kummer}, $U$ is regular, and it is the normalization of $Y_1$ in $L^\prime := B_3 \otimes_{B_1} K$.
		The element $\tau := T\prod_j s_j^{m_j}$ of $B_3$ satisfies $\tau^w = z$.
		Hence, there exists a $K$-algebra homomorphism $\varphi\colon L \to L^\prime$ with $\varphi(t) = \tau$.
		The group $\mu_w$ acts on $L^\prime$ by $T \mapsto \theta T$ and $s_j \mapsto s_j$, and $\varphi$ is equivariant.
		Hence, the kernel of $\varphi$ is a $\mu_w$-stable ideal of the product of fields $L$.
		It is generated by a $\mu_w$-invariant idempotent.
		This idempotent lies in $L^{\mu_w} = K$, and it is not $1$.
		Hence, $\varphi$ is injective.
		Let $C_1$ be the integral closure of $B_1$ in $L$.
		Then $\overline{V} \times_Y Y_1 = \operatorname{Spec}(C_1)$.
		As $B_3$ is integrally closed in $L^\prime$, $\varphi$ maps $C_1$ into $B_3$.
		The composite of the resulting morphism $\upsilon\colon U \to \operatorname{Spec}(C_1)$ with the projection $\operatorname{Spec}(C_1) \to Y_1$ is $g$.
		The morphism $\upsilon$ is finite because $g$ is finite.
		Moreover, it is surjective because $C_1 \to B_3$ is injective and integral \cite[\href{https://stacks.math.columbia.edu/tag/00GQ}{Tag 00GQ}]{StacksProject}.

		\item The scheme $\overline{V}$ is normal and finite over $Y$ (see \Cref{lem:vanishing-hurwitz}\eqref{lem:vanishing-hurwitz-finite}), and hence, excellent.
		By \Cref{prop:rational-well-defined}\eqref{prop:rational-well-defined-points}, it suffices to show that, for $Y_1$ as in \eqref{lem:vanishing-quotient-rational-chart}, every connected component $V_1$ of $\overline{V} \times_Y Y_1$ has rational singularities.
		The scheme $V_1$ is normal and integral.
		As $\upsilon$ is finite and surjective, some connected component $U^\prime$ of $U$ maps onto $V_1$.
		Denote by $\upsilon^\prime\colon U^\prime \to V_1$ the restriction of $\upsilon$.
		It is a finite surjective morphism from a regular integral scheme.
		Let $\rho\colon \widetilde{V} \to V_1$ be a proper birational morphism with $\widetilde{V}$ regular (see \Cref{thm:resolution}).
		Pick a dense open subscheme $\Omega \subseteq V_1$ over which $\rho$ is an isomorphism.
		Define $Z_0$ to be the scheme-theoretic closure of
		\begin{displaymath}
			U^\prime \times_{V_1} (\widetilde{V} \times_{V_1} \Omega) \cong U^\prime \times_{V_1} \Omega
		\end{displaymath}
		in $U^\prime \times_{V_1} \widetilde{V}$.
		It is an integral scheme.
		Choose a proper birational morphism $Z \to Z_0$ with $Z$ regular (see \Cref{thm:resolution}).
		Denote by $\alpha\colon Z \to U^\prime$ and $\beta\colon Z \to \widetilde{V}$ the composites with the projections.
		Then $\alpha$ and $\beta$ are proper, and $\upsilon^\prime \circ \alpha = \rho \circ \beta$.
		The morphism $Z_0 \to U^\prime$ is an isomorphism over $|\upsilon^\prime|^{-1}(\Omega)$.
		Hence, $\alpha$ is birational (see \Cref{lem:birational-basic}\eqref{lem:birational-basic-composite}).
		The morphism $\beta$ is surjective because its image is closed and contains $|\rho|^{-1}(\Omega)$.
		By \Cref{lem:birational-unit}, $\mathbf{R}\alpha_\ast\mathcal{O}_Z \cong \mathcal{O}_{U^\prime}$.
		Moreover, by \Cref{thm:murayama}\eqref{thm:murayama-splinter}, the unit $\mathcal{O}_{\widetilde{V}} \to \mathbf{R}\beta_\ast\mathcal{O}_Z$ has a left inverse.
		Hence, $\mathbf{R}\rho_\ast\mathcal{O}_{\widetilde{V}}$ is a direct summand of
		\begin{displaymath}
			\mathbf{R}\rho_\ast\mathbf{R}\beta_\ast\mathcal{O}_Z \cong \mathbf{R}(\upsilon^\prime)_\ast\mathbf{R}\alpha_\ast\mathcal{O}_Z \cong \mathbf{R}(\upsilon^\prime)_\ast\mathcal{O}_{U^\prime}.
		\end{displaymath}
		The last object is a sheaf because $\upsilon^\prime$ is finite.
		Hence, $\mathbf{R}^i\rho_\ast\mathcal{O}_{\widetilde{V}} = 0$ for $i > 0$.
		By \Cref{rem:birational-definitions}, it follows that $V_1$ has rational singularities.
	\end{enumerate}
\end{proof}

\begin{lemma}
	\label{lem:vanishing-cyclic-klt}
	In \Cref{setup:cyclic}, suppose that $W$ has a dualizing complex $\omega^\bullet_W$.
	Let $q\colon V \to W_0$ be the normalized cyclic cover of a cyclic chart $(W_0,w,x,\zeta)$.
	Suppose that $K_{W_0}$ is associated with $\omega^\bullet_W$ and a rational section $s$.
	Define $K_V$ to be the canonical divisor associated with $q^!\omega^\bullet_W$ and $\operatorname{Tr}_{L/K} \otimes s$ as in \Cref{lem:vanishing-hurwitz}\eqref{lem:vanishing-hurwitz-formula}.
	Then all ramification indices of $q$ are $1$.
	Moreover, if $\Delta$ is an effective $\mathbb{Q}$-divisor on $W_0$ such that $(W_0,\Delta)$ is klt, then $(V,q^\ast\Delta)$ is klt.
	Here $q^\ast\Delta$ is the pullback of \Cref{lem:vanishing-hurwitz}\eqref{lem:vanishing-hurwitz-divisors}.
\end{lemma}

\begin{proof}
	Fix a prime divisor $P$ of $W_0$.
	Denote by $A$ the local ring of $W_0$ at the generic point of $P$ and by $\pi$ a uniformizer of $A$.
	Consider the integral closure $C_A$ of $A$ in $L$.
	Integral closure commutes with localization \cite[Proposition B.53]{Gortz/Wedhorn:2010}.
	Hence, the local rings of $V$ at the generic points of the prime divisors over $P$ are the localizations of $C_A$ at its maximal ideals.
	As $E$ is a Weil divisor, $e := \operatorname{coeff}_P(E)$ is an integer.
	Hence, $x = u\pi^{we}$ for a unit $u$ of $A$.
	It follows that the $K$-algebra homomorphism $K[T]/(T^w - u) \to L$ with $T \mapsto t\pi^{-e}$ is an isomorphism.
	By \Cref{lem:vanishing-kummer}\eqref{lem:vanishing-kummer-normalization} applied to $\operatorname{Spec}(A)$ with $c = 0$, the ring $A[T]/(T^w - u)$ is the integral closure of $A$ in $K[T]/(T^w - u)$.
	The isomorphism maps it onto $C_A$.
	Hence, by \Cref{lem:vanishing-kummer}\eqref{lem:vanishing-kummer-ramification}, the ramification indices of $q$ over $P$ are $1$.
	It follows from \Cref{lem:vanishing-hurwitz}\eqref{lem:vanishing-hurwitz-formula} that $K_V = q^\ast K_{W_0}$.
	Let $\Delta$ be an effective $\mathbb{Q}$-divisor on $W_0$ such that $(W_0,\Delta)$ is klt.
	By \Cref{prop:vanishing-finite-discrepancy}\eqref{prop:vanishing-finite-discrepancy-pullback}, $K_V + q^\ast\Delta = q^\ast(K_{W_0} + \Delta)$.
	Hence, $(V,q^\ast\Delta)$ is a pair.

	Let $h\colon Y \to W_0$ be a log resolution of $(W_0,\Delta + E|_{W_0})$ (see \Cref{lem:vanishing-log-resolution}).
	Denote by $D$ the strict normal crossings divisor with support $\operatorname{Exc}(h) \cup h^{-1}_\ast(\operatorname{Supp}(\Delta + E|_{W_0}))$.
	The scheme $Y$ is regular and integral (see \Cref{lem:vanishing-finite-models}).
	As $(W_0,\Delta)$ is klt, the $\mathbb{Q}$-divisor $B_Y := h^\ast(K_{W_0} + \Delta) - K_Y$ has coefficients $< 1$.
	Its components are $h$-exceptional or strict transforms of components of $\Delta$.
	By \Cref{lem:vanishing-strict}, its support lies in $\operatorname{Supp}(D)$.
	The function $z := h^\ast x$ has divisor $wh^\ast E$.
	By \Cref{lem:vanishing-strict}, a point of $|h|^{-1}(\operatorname{Supp}(E))$ outside $\operatorname{Exc}(h)$ lies on the strict transform of a component of $E$.
	Hence, the support of $\operatorname{div}(z)$ lies in $|h|^{-1}(\operatorname{Supp}(E)) \subseteq \operatorname{Supp}(D)$.
	Consider the normalization $\nu\colon \overline{V} \to Y$ of $Y$ in $L$.
	Denote by $\rho\colon \overline{V} \to V$ the proper birational morphism of \Cref{lem:vanishing-finite-models}.
	It satisfies $q \circ \rho = h \circ \nu$.
	Set $B_{\overline{V}} := \rho^\ast(K_V + q^\ast\Delta) - K_{\overline{V}}$ for the canonical divisor $K_{\overline{V}}$ defined through $\rho$.
	Let $P^\prime$ be a prime divisor of $\overline{V}$ with image $P := \nu(P^\prime)$ and $r^\prime$ the ramification index of $\nu$ at $P^\prime$.
	By \Cref{prop:vanishing-finite-discrepancy}\eqref{prop:vanishing-finite-discrepancy-formula},
	\begin{displaymath}
		a(P^\prime,V,q^\ast\Delta) + 1 = r^\prime(a(P,W_0,\Delta) + 1).
	\end{displaymath}
	That is,
	\begin{equation}
		\label{eq:vanishing-cyclic-klt-coefficient}
		\operatorname{coeff}_{P^\prime}(B_{\overline{V}}) = 1 - r^\prime(1 - \operatorname{coeff}_P(B_Y)).
	\end{equation}
	By \Cref{lem:vanishing-discrepancies}\eqref{lem:vanishing-discrepancies-one} applied to $(V,q^\ast\Delta)$ and $\rho$, it suffices to show that $a(G,\overline{V},B_{\overline{V}}) > -1$ for every prime divisor $G$ of every normal scheme $Z$ proper and birational over $\overline{V}$.
	Fix such $Z$ and $G$.
	Let $v \in \overline{V}$ be the image of the generic point of $G$.

	We apply \Cref{lem:vanishing-quotient-rational}\eqref{lem:vanishing-quotient-rational-chart} to $Y$, $h^\ast\zeta$, $D$, $z$, and the point $\nu(v)$.
	Denote by $Y_1 = \operatorname{Spec}(B_1)$, $z_1,\dots,z_c$, $g\colon U = \operatorname{Spec}(B_3) \to Y_1$, and $\upsilon$ the resulting data.
	Write $V_1$ for the connected component of $\overline{V} \times_Y Y_1$ containing $v$.
	It is a normal integral excellent scheme, and $(\rho^!q^!\omega^\bullet_W)|_{V_1}$ is a dualizing complex on it.
	Denote by $U_1$ the open and closed subscheme of $U$ with underlying set $|\upsilon|^{-1}(|V_1|)$.
	It is a nonempty union of connected components of the regular scheme $U$, and it is finite over $V_1$.
	These components dominate $Y_1$ because $g$ is flat.
	The generic point of $V_1$ is its only point over the generic point of $Y_1$.
	Hence, each of these components dominates $V_1$.
	It follows that the restriction $\upsilon_1\colon U_1 \to V_1$ of $\upsilon$ is the normalization of $V_1$ in the product $L_1^\prime$ of the function fields of the connected components of $U_1$ (see \Cref{setup:vanishing-finite}).

	As $K_{\overline{V}} + B_{\overline{V}}$ is $\mathbb{Q}$-Cartier, \Cref{prop:vanishing-finite-discrepancy} applies to $\upsilon_1$ and $B_{\overline{V}}|_{V_1}$.
	It gives the $\mathbb{Q}$-divisor
	\begin{displaymath}
		\Delta_1 := \upsilon_1^\ast(B_{\overline{V}}|_{V_1}) - \sum_{P^{\prime\prime}}(r_{P^{\prime\prime}} - 1)P^{\prime\prime}
	\end{displaymath}
	on $U_1$.
	Let $P^{\prime\prime}$ be a prime divisor of $U_1$.
	Set $P^\prime := \upsilon(P^{\prime\prime})$ and $P := \nu(P^\prime)$.
	We identify the prime divisors $P^\prime$ of $V_1$ and $P$ of $Y_1$ with the closures of $P^\prime$ in $\overline{V}$ and of $P$ in $Y$.
	Denote by $r^{\prime\prime}$ and $r^\prime$ the ramification indices of $\upsilon_1$ at $P^{\prime\prime}$ and of $\nu$ at $P^\prime$.
	By \eqref{eq:vanishing-cyclic-klt-coefficient},
	\begin{displaymath}
		\begin{aligned}
			\operatorname{coeff}_{P^{\prime\prime}}(\Delta_1) &= r^{\prime\prime}(1 - r^\prime(1 - \operatorname{coeff}_P(B_Y))) - (r^{\prime\prime} - 1)
			\\&= 1 - r^\prime r^{\prime\prime}(1 - \operatorname{coeff}_P(B_Y)).
		\end{aligned}
	\end{displaymath}
	Moreover, by \Cref{lem:vanishing-hurwitz}\eqref{lem:vanishing-hurwitz-divisors}, $r^\prime r^{\prime\prime}$ is the ramification index of $g$ at $P^{\prime\prime}$.
	By \Cref{lem:vanishing-kummer}\eqref{lem:vanishing-kummer-ramification}, if $P$ is contained in the zero locus of some $z_j$, then this index is $w$.
	Otherwise, it is $1$.
	In the second case, $P$ is not a component of $D$.
	Hence, $\operatorname{coeff}_P(B_Y) = 0$ and $\operatorname{coeff}_{P^{\prime\prime}}(\Delta_1) = 0$.
	In the first case, $P^{\prime\prime}$ lies in the zero locus of $s_j$, and
	\begin{displaymath}
		\operatorname{coeff}_{P^{\prime\prime}}(\Delta_1) = 1 - w(1 - \operatorname{coeff}_P(B_Y)) < 1.
	\end{displaymath}
	Hence, $\Delta_1$ has coefficients $< 1$ and strict normal crossings support (see \Cref{lem:vanishing-kummer}\eqref{lem:vanishing-kummer-regular}).

	Finally, denote by $Z_1$ the open subscheme of $Z$ whose underlying set is the inverse image of $|V_1|$.
	It is normal, proper, and birational over $V_1$.
	Moreover, $G_1 := G \cap Z_1$ is a prime divisor of $Z_1$.
	By \Cref{lem:vanishing-discrepancies}\eqref{lem:vanishing-discrepancies-local},
	\begin{displaymath}
		a(G,\overline{V},B_{\overline{V}}) = a(G_1,V_1,B_{\overline{V}}|_{V_1}).
	\end{displaymath}
	It follows from \Cref{lem:vanishing-finite-models} that the normalization of $Z_1$ in $L_1^\prime$ is normal, proper, and birational over $U_1$.
	Let $G^\prime$ be a prime divisor of it over $G_1$ (see \Cref{lem:vanishing-hurwitz}\eqref{lem:vanishing-hurwitz-divisors}) and $r$ its ramification index.
	By \Cref{prop:vanishing-finite-discrepancy}\eqref{prop:vanishing-finite-discrepancy-formula} and \Cref{lem:vanishing-discrepancies}\eqref{lem:vanishing-discrepancies-snc}, we have
	\begin{displaymath}
		r(a(G_1,V_1,B_{\overline{V}}|_{V_1}) + 1) = a(G^\prime,U_1,\Delta_1) + 1 > 0.
	\end{displaymath}
	Hence, $a(G,\overline{V},B_{\overline{V}}) > -1$.
\end{proof}

\begin{proposition}
	\label{prop:cyclic-klt}
	Let $W$ be a normal excellent Noetherian scheme over $\mathbb{Q}$ with a dualizing complex $\omega^\bullet_W$ and $\Delta_W$ an effective $\mathbb{Q}$-divisor on $W$ such that $(W,\Delta_W)$ is klt.
	Consider an effective $\mathbb{Q}$-Cartier Weil divisor $E$ on $W$.
	Then the following hold:
	\begin{enumerate}[label=(\arabic*), ref=\arabic*]
		\item\label{prop:cyclic-klt-cover}
		The normalized cyclic cover of every cyclic chart of $E$ has rational singularities.
		\item\label{prop:cyclic-klt-rounding}
		Let $h\colon Y \to W$ be a projective birational morphism with $Y$ regular.
		Suppose that the support of $h^\ast E$ is contained in the support of a strict normal crossings divisor.
		Then
		\begin{displaymath}
			\mathbf{R}h_\ast\mathcal{O}_Y(-\lceil ah^\ast E \rceil) \cong \mathcal{O}_W(-aE)
		\end{displaymath}
		for every integer $a \geq 0$.
	\end{enumerate}
\end{proposition}

\begin{proof}
	\hfill
	\begin{enumerate}[label=(\arabic*)]
		\item Let $q\colon V \to W_0$ be the normalized cyclic cover of a cyclic chart.
		The pair $(W_0,\Delta_W|_{W_0})$ is klt (see \Cref{lem:vanishing-discrepancies}\eqref{lem:vanishing-discrepancies-one}).
		By \Cref{lem:vanishing-cyclic-klt}, $(V,q^\ast(\Delta_W|_{W_0}))$ is klt with respect to the dualizing complex $q^!\omega^\bullet_W$ on $V$.
		Hence, by \Cref{thm:murayama}\eqref{thm:murayama-rational}, $V$ has rational singularities.

		\item The $\mathbb{Q}$-divisor $A := \lfloor -ah^\ast E \rfloor + ah^\ast E$ has coefficients in $(-1,0]$.
		Moreover, $\lceil h^\ast(-aE) + A \rceil = -\lceil ah^\ast E \rceil$.
		Hence, by \Cref{lem:vanishing-round-up}, $h_\ast\mathcal{O}_Y(-\lceil ah^\ast E \rceil) = \mathcal{O}_W(-aE)$.

		Suppose first that $W = W_0$ for a cyclic chart $(W_0,w,x,\zeta)$ of $E$.
		Denote by $q\colon V \to W$ its normalized cyclic cover.
		By \Cref{lem:vanishing-finite-models}, $Y$ is integral with function field $K$.
		The function $z := h^\ast x$ has divisor $wh^\ast E$.
		Its support lies in a strict normal crossings divisor $D$.
		Consider the normalization $\nu\colon \overline{V} \to Y$ of $Y$ in $L$.
		Denote by $\rho\colon \overline{V} \to V$ the proper birational morphism of \Cref{lem:vanishing-finite-models}.
		It satisfies $q \circ \rho = h \circ \nu$.
		By \eqref{prop:cyclic-klt-cover}, $V$ has rational singularities.
		Applying \Cref{lem:vanishing-quotient-rational}\eqref{lem:vanishing-quotient-rational-rational} to $Y$, $h^\ast\zeta$, $D$, and $z$, we see that $\overline{V}$ also has rational singularities.
		Let $r\colon \widetilde{V} \to \overline{V}$ be a proper birational morphism with $\widetilde{V}$ regular (see \Cref{thm:resolution}\eqref{thm:resolution-resolve}).
		By \Cref{prop:rational-well-defined}\eqref{prop:rational-well-defined-indep}, the units $\mathcal{O}_V \to \mathbf{R}(\rho \circ r)_\ast\mathcal{O}_{\widetilde{V}}$ and $\mathcal{O}_{\overline{V}} \to \mathbf{R}r_\ast\mathcal{O}_{\widetilde{V}}$ are isomorphisms.
		Hence, so is $\mathcal{O}_V \to \mathbf{R}\rho_\ast\mathcal{O}_{\overline{V}}$ (see \Cref{lem:unit-permanence}\eqref{lem:unit-permanence-composite}).
		Denote by $\mathcal{M}$ the $\mathcal{O}_Y$-submodule $t^a\nu_\ast\mathcal{O}_{\overline{V}}$ of the constant sheaf $L$ on $Y$.
		Multiplication by the unit $t^a$ of $L$ is an isomorphism $\nu_\ast\mathcal{O}_{\overline{V}} \cong \mathcal{M}$.
		As $\nu$ and $q$ are finite,
		\begin{displaymath}
			\mathbf{R}h_\ast\mathcal{M} \cong \mathbf{R}h_\ast\nu_\ast\mathcal{O}_{\overline{V}} \cong \mathbf{R}q_\ast\mathbf{R}\rho_\ast\mathcal{O}_{\overline{V}} \cong q_\ast\mathcal{O}_V.
		\end{displaymath}
		Hence, $\mathbf{R}^ih_\ast\mathcal{M} = 0$ for $i > 0$.
		The group $\mu_w$ acts on $\mathcal{M}$ by $\mathcal{O}_Y$-linear automorphisms.
		Note that $\frac{1}{w}\operatorname{div}(z) = h^\ast E$.
		By \Cref{lem:vanishing-invariants} applied to $z$ on the affine open subschemes of $Y$, we have $\mathcal{M}^{\mu_w} = \mathcal{O}_Y(-\lceil ah^\ast E \rceil)$.
		It is the image of the idempotent endomorphism $\frac{1}{w}\sum_{\theta \in \mu_w}\theta$ of $\mathcal{M}$, and hence, a direct summand of $\mathcal{M}$.
		Thus, $\mathbf{R}^ih_\ast\mathcal{O}_Y(-\lceil ah^\ast E \rceil) = 0$ for $i > 0$.

		In general, pick an integer $w > 0$ such that $wE$ is Cartier.
		Choose a primitive $w$-th root of unity $\zeta_w$.
		Denote by
		\begin{displaymath}
			p\colon W \times_{\operatorname{Spec}(\mathbb{Q})} \operatorname{Spec}(\mathbb{Q}(\zeta_w)) \to W \textrm{ and } p^\prime\colon Y \times_{\operatorname{Spec}(\mathbb{Q})} \operatorname{Spec}(\mathbb{Q}(\zeta_w)) \to Y
		\end{displaymath}
		the projections and by
		\begin{displaymath}
			h^\prime\colon Y \times_{\operatorname{Spec}(\mathbb{Q})} \operatorname{Spec}(\mathbb{Q}(\zeta_w)) \to W \times_{\operatorname{Spec}(\mathbb{Q})} \operatorname{Spec}(\mathbb{Q}(\zeta_w))
		\end{displaymath}
		the base change of $h$.
		The morphism $p$ is finite, \'{e}tale, and surjective, and hence, regular.
		Its source is excellent.
		Moreover, $\mathbf{L}p^\ast\omega^\bullet_W \cong p^!\omega^\bullet_W$ is a dualizing complex on it (see \Cref{remind:vanishing-dualizing}\eqref{remind:vanishing-dualizing-complexes}).
		By \Cref{lem:vanishing-klt-base-change}, the source of $p$ is normal, and the pair
		\begin{displaymath}
			(W \times_{\operatorname{Spec}(\mathbb{Q})} \operatorname{Spec}(\mathbb{Q}(\zeta_w)), p^\ast\Delta_W)
		\end{displaymath}
		is klt.
		By \Cref{lem:vanishing-discrepancies}\eqref{lem:vanishing-discrepancies-one}, the restriction of this pair to an open subscheme is klt.
		Since the fibers of $p$ are \'{e}tale, \eqref{eq:vanishing-dimension-formula} shows that the generic point of every prime divisor of the source of $p$ maps to the generic point of a prime divisor of $W$.
		A uniformizer at the latter is also a uniformizer at the former.
		Hence, $p^\ast E$ is an effective Weil divisor.
		Moreover, $wp^\ast E$ is Cartier, and the pullbacks of local equations of $wE$ are local equations of it.
		Hence, the source of $p$ is covered by affine open subschemes $\operatorname{Spec}(B_0^\prime)$ with the following properties:
		\begin{itemize}
			\item the ring $B_0^\prime$ is a normal domain, and $wp^\ast E = \operatorname{div}(x)$ for some $x \in B_0^\prime$;
			\item the image of $\zeta_w$ in $B_0^\prime$ is a primitive $w$-th root of unity.
		\end{itemize}
		Thus, these are the open subschemes of cyclic charts of $p^\ast E$.
		The morphism $p^\prime$ is \'{e}tale, and hence, regular.
		Consequently, the source of $p^\prime$ is regular.
		Moreover, $h^\prime$ is projective \cite[\href{https://stacks.math.columbia.edu/tag/02V6}{Tag 02V6}]{StacksProject} and birational (see \Cref{lem:birational-basic}\eqref{lem:birational-basic-flat}).
		By \Cref{lem:vanishing-snc-base-change}, the support of $(h^\prime)^\ast p^\ast E = (p^\prime)^\ast h^\ast E$ is contained in the support of a strict normal crossings divisor.
		\Cref{lem:vanishing-snc-base-change} also gives $\lceil a(p^\prime)^\ast h^\ast E \rceil = (p^\prime)^\ast\lceil ah^\ast E \rceil$.
		Here $\lceil ah^\ast E \rceil$ is Cartier because $Y$ is regular \cite[\href{https://stacks.math.columbia.edu/tag/0AG0}{Tags 0AG0} and \href{https://stacks.math.columbia.edu/tag/0AGA}{0AGA}]{StacksProject}.
		Hence,
		\begin{displaymath}
			\mathcal{O}_{Y \times_{\operatorname{Spec}(\mathbb{Q})} \operatorname{Spec}(\mathbb{Q}(\zeta_w))}(-\lceil a(h^\prime)^\ast p^\ast E \rceil) = (p^\prime)^\ast\mathcal{O}_Y(-\lceil ah^\ast E \rceil).
		\end{displaymath}
		We apply the case already treated to the restrictions of $h^\prime$ over the open subschemes of cyclic charts of $p^\ast E$.
		Together with flat base change \cite[\href{https://stacks.math.columbia.edu/tag/08IB}{Tag 08IB}]{StacksProject}, this gives
		\begin{displaymath}
			p^\ast\mathbf{R}^ih_\ast\mathcal{O}_Y(-\lceil ah^\ast E \rceil) \cong \mathbf{R}^i(h^\prime)_\ast(p^\prime)^\ast\mathcal{O}_Y(-\lceil ah^\ast E \rceil) = 0
		\end{displaymath}
		for $i > 0$.
		As $p$ is faithfully flat, $\mathbf{R}^ih_\ast\mathcal{O}_Y(-\lceil ah^\ast E \rceil) = 0$ for $i > 0$.
	\end{enumerate}
\end{proof}

%%%%%%%%%%%%%%%%%%%%%%%%%%%%%%%%%%%%%
\section{Klt models and extraction}
\label{sec:klt-models-extraction}
%%%%%%%%%%%%%%%%%%%%%%%%%%%%%%%%%%%%%

\begin{setup}
	\label{setup:standing}
	Let $(R,\mathfrak{m},k)$ be a complete normal Noetherian local ring containing $\mathbb{Q}$.
	Suppose that $R$ has rational singularities and that $\dim R \geq 2$.
	Set $X := \operatorname{Spec}(R)$.
	Denote by $x$ the closed point of $X$ and by $K$ the fraction field of $R$.
\end{setup}

\begin{notation}
	\label{not:klt-models-standing}
	In \Cref{setup:standing}, $R$ is excellent \cite[\href{https://stacks.math.columbia.edu/tag/07QW}{Tag 07QW}]{StacksProject}.
	It has a dualizing complex \cite[\href{https://stacks.math.columbia.edu/tag/0BFR}{Tag 0BFR}]{StacksProject}.
	Fix a dualizing complex $\omega^\bullet_X$ on $X$ and a nonzero element $s$ of the generic stalk of its canonical sheaf.
	As in \Cref{not:vanishing-conventions}, every scheme of this section is treated on its Zariski site.
	By \Cref{lem:sites-comparison}, this does not affect the conditions of \Cref{def:acyclic-chain} and \Cref{def:unit-condition}.
	By \Cref{lem:spaces-unit-sites}, it does not affect whether a functor $\Phi^T_f$ is fully faithful or an equivalence.
	For products of an ideal of the base with a module on the source, such as $\mathfrak{m}\mathcal{O}_Y$, see \Cref{subsubsec:conventions-ideals-of-base}.
\end{notation}

\begin{definition}
	\label{def:klt-models-model}
	Assume \Cref{setup:standing}.
	A \textbf{model} is a normal integral scheme $V$ together with a proper birational morphism $\rho\colon V \to X$.
	By a \textbf{morphism of models} we mean a morphism over $X$.
	Let $V$ be a model.
	The symbol $K_V$ always denotes the canonical divisor associated with $\rho^!\omega^\bullet_X$ and $s$.
\end{definition}

\begin{remark}
	\label{rem:klt-models-model}
	Assume \Cref{setup:standing}.
	Let $V$ be a model.
	Then $V$ is separated, and it is excellent \cite[\href{https://stacks.math.columbia.edu/tag/0HAC}{Tag 0HAC}]{StacksProject}.
	By \Cref{lem:birational-basic}\eqref{lem:birational-basic-integral}, its function field is $K$.
	Moreover, $\rho^!\omega^\bullet_X$ is a dualizing complex on $V$ (see \Cref{remind:vanishing-dualizing}\eqref{remind:vanishing-dualizing-complexes}).
	Hence, \Cref{def:pairs} and the results of \Cref{sec:vanishing-rounding} apply to $V$.
	By \Cref{lem:birational-basic}\eqref{lem:birational-basic-integral} and \eqref{lem:birational-basic-composite}, a normal scheme with a proper birational morphism to a model is a model.
	Moreover, the following hold:
	\begin{enumerate}[label=(M\arabic*), ref=M\arabic*]
		\item\label{subsec:klt-models-conventions-unique}
		There exists at most one morphism between two models.
		Indeed, two morphisms $V^\prime \to V$ of models agree at the generic point of $V^\prime$.
		Since $V$ is separated over $X$ and $V^\prime$ is integral, the two morphisms agree on $V^\prime$ \cite[\href{https://stacks.math.columbia.edu/tag/01KM}{Tag 01KM}]{StacksProject}.
		Such a morphism is proper because $V^\prime$ is proper and $V$ is separated over $X$.
		By \Cref{lem:birational-basic}\eqref{lem:birational-basic-composite}, it is birational.
		\item\label{subsec:klt-models-conventions-dominate}
		For two models $V$ and $V^\prime$, there exist a regular model $V^{\prime\prime}$ and morphisms of models $V^{\prime\prime} \to V$ and $V^{\prime\prime} \to V^\prime$.
		By \Cref{lem:birational-dominate} and \Cref{lem:birational-basic}\eqref{lem:birational-basic-composite}, this holds.
		We apply the former to $V \to X$, to $V^\prime \to X$, and to a dense open subset of $X$ over which $V^\prime \to X$ is an isomorphism.
		\item\label{subsec:klt-models-conventions-canonical}
		Let $\psi\colon V^\prime \to V$ be a morphism of models.
		By \Cref{lem:vanishing-same-section}\eqref{lem:vanishing-same-section-composition}, $K_{V^\prime}$ is the canonical divisor associated with $\psi$, the dualizing complex $\rho^!\omega^\bullet_X$ of $V$, and the rational section which defines $K_V$.
		Hence, \Cref{def:pairs} applies to $\psi$ with the divisors $K_V$ and $K_{V^\prime}$.
		In particular, $\operatorname{coeff}_{\psi^{-1}_\ast P}(K_{V^\prime}) = \operatorname{coeff}_P(K_V)$ for every prime divisor $P$ of $V$.
		Moreover, let $B$ be a $\mathbb{Q}$-divisor on $V$ such that $K_V + B$ is $\mathbb{Q}$-Cartier.
		Then
		\begin{displaymath}
			K_{V^\prime} - \psi^\ast(K_V + B) = \sum_F a(F,V,B)F,
		\end{displaymath}
		where the sum runs over all prime divisors $F$ of $V^\prime$.
	\end{enumerate}
\end{remark}

\begin{definition}
	\label{def:klt-models-divisors}
	Assume \Cref{setup:standing}.
	Let $V$ be a model.
	Two $\mathbb{Q}$-divisors $D$ and $D^\prime$ on $V$ are \textbf{$\mathbb{Q}$-linearly equivalent}, written $D \sim_{\mathbb{Q}} D^\prime$, if $r(D - D^\prime)$ is a principal divisor for some integer $r \geq 1$.
	Suppose that $\rho$ is projective.
	Let $D$ be a $\mathbb{Q}$-Cartier $\mathbb{Q}$-divisor on $V$.
	We say that $D$ is \textbf{$\rho$-ample} if $\mathcal{O}_V(rD)$ is ample for some integer $r \geq 1$ such that $rD$ is Cartier.
	A \textbf{curve in a fiber} of $\rho$ is an integral closed subscheme $C$ of dimension one of $V \times_X \operatorname{Spec}(\kappa(y))$ for some $y \in X$.
	The \textbf{degree} of $D$ on $C$ is $\frac{1}{r}\deg(\mathcal{O}_V(rD)|_C)$.
	Here, the degree of an invertible module on the proper curve $C$ is that of \cite[\href{https://stacks.math.columbia.edu/tag/0AYR}{Tag 0AYR}]{StacksProject}.
	We say that $D$ is \textbf{$\rho$-nef} if its degree on every curve in a fiber of $\rho$ is non-negative.
\end{definition}

\begin{remark}
	\label{rem:klt-models-divisors}
	Assume \Cref{setup:standing}.
	Let $V$ be a model.
	Pullbacks of $\mathbb{Q}$-Cartier $\mathbb{Q}$-divisors along morphisms of models preserve $\mathbb{Q}$-linear equivalence.
	Since $X$ is local, every $\mathbb{Q}$-Cartier $\mathbb{Q}$-divisor on $X$ is $\mathbb{Q}$-linearly equivalent to zero.
	Hence, so is its pullback to $V$.
	Suppose that $\rho$ is projective.
	Let $D$ be a $\mathbb{Q}$-Cartier $\mathbb{Q}$-divisor on $V$.
	Whether $D$ is $\rho$-ample does not depend on the integer $r$ of \Cref{def:klt-models-divisors} \cite[\href{https://stacks.math.columbia.edu/tag/01PT}{Tag 01PT}]{StacksProject}.
	Moreover, an invertible $\mathcal{O}_V$-module is ample if, and only if, it is relatively ample for $\rho$ \cite[\href{https://stacks.math.columbia.edu/tag/01VK}{Tag 01VK}]{StacksProject}.
	By \cite[\href{https://stacks.math.columbia.edu/tag/0BEY}{Tag 0BEY}]{StacksProject}, the degree of an invertible module on a curve $C$ in a fiber of $\rho$ equals its intersection number with $C$.
	The notion of $\rho$-nefness in \Cref{def:klt-models-divisors} is that of \cite[Definition 4.2]{Lyu/Murayama:2022} and of \cite[Definition 2.5]{Murayama:2025}.
	In \Cref{sec:vanishing-rounding}, we use the latter.
	Sums of $\rho$-nef divisors are $\rho$-nef.
	Moreover, $\rho$-ample divisors are $\rho$-nef.
	Indeed, the restriction of an ample invertible module to a curve in a fiber is ample.
	See \cite[\href{https://stacks.math.columbia.edu/tag/0893}{Tags 0893}, \href{https://stacks.math.columbia.edu/tag/01VK}{01VK}, and \href{https://stacks.math.columbia.edu/tag/01PU}{01PU}]{StacksProject}.
	Hence, its degree is positive \cite[\href{https://stacks.math.columbia.edu/tag/0BEV}{Tag 0BEV}]{StacksProject}.
\end{remark}

\begin{definition}
	\label{def:klt-models-transforms}
	Assume \Cref{setup:standing}.
	Let $V$ be a model and $P$ a prime divisor of $V$ with generic point $\eta$.
	Its local ring $\mathcal{O}_{V,\eta}$ is a discrete valuation ring with fraction field $K$.
	The \textbf{center} of $P$ is the closure of $\rho(\eta)$ in $X$.
	We say that $P$ is \textbf{exceptional over $X$} if $\rho(\eta)$ has codimension at least two in $X$.
	Consider a prime divisor $P^\prime$ of a model $V^\prime$.
	Then $P^\prime$ is the \textbf{birational transform} of $P$ if the local rings of $V^\prime$ and $V$ at the generic points of $P^\prime$ and $P$ are the same subring of $K$.
	Let $B$ be a $\mathbb{Q}$-divisor on $V$.
	Its \textbf{birational transform} on $V^\prime$ is the $\mathbb{Q}$-divisor whose coefficient along a prime divisor $P^\prime$ is $\operatorname{coeff}_P(B)$ if $P^\prime$ is the birational transform of a prime divisor $P$ of $V$, and zero otherwise.
	By \Cref{lem:klt-models-transforms}\eqref{lem:klt-models-transforms-unique}, this is well defined.
\end{definition}

\begin{remark}
	\label{rem:klt-models-center}
	Assume \Cref{setup:standing}.
	Let $V$ be a model.
	By \Cref{lem:vanishing-strict}, the prime divisors of $V$ which are not exceptional over $X$ are the strict transforms $\rho^{-1}_\ast\Gamma$ of the prime divisors $\Gamma$ of $X$.
	If a prime divisor of a model is the birational transform of a prime divisor $P$ of $V$, then the two prime divisors have the same center.
\end{remark}

\begin{lemma}
	\label{lem:klt-models-transforms}
	Assume \Cref{setup:standing}.
	Let $V$ and $V^\prime$ be models.
	Then the following hold:
	\begin{enumerate}[label=(\arabic*), ref=\arabic*]
		\item\label{lem:klt-models-transforms-unique}
		Two prime divisors of $V$ with the same local ring in $K$ are equal.
		If $\psi\colon V^\prime \to V$ is a morphism of models, then the prime divisors of $V^\prime$ which are birational transforms of prime divisors of $V$ are the strict transforms $\psi^{-1}_\ast P$.
		In this case, $\psi^{-1}_\ast P$ is the birational transform of $P$ for every prime divisor $P$ of $V$.
		\item\label{lem:klt-models-transforms-canonical}
		If a prime divisor $P^\prime$ of $V^\prime$ is the birational transform of a prime divisor $P$ of $V$, then $\operatorname{coeff}_{P^\prime}(K_{V^\prime}) = \operatorname{coeff}_P(K_V)$.
		If each prime divisor of $V^\prime$ is the birational transform of a prime divisor of $V$, then the birational transform of $K_V$ is $K_{V^\prime}$.
		In this case, the birational transform of $\operatorname{div}_V(f)$ is $\operatorname{div}_{V^\prime}(f)$ for every nonzero $f \in K$.
		Moreover, birational transforms from $V$ to $V^\prime$ then preserve $\mathbb{Q}$-linear equivalence.
		\item\label{lem:klt-models-transforms-discrepancy}
		Let $F$ be a prime divisor of $V^\prime$ and $B$ an effective $\mathbb{Q}$-divisor on $V$ such that $K_V + B$ is $\mathbb{Q}$-Cartier.
		For morphisms $p\colon V^{\prime\prime} \to V$ and $p^\prime\colon V^{\prime\prime} \to V^\prime$ from a model $V^{\prime\prime}$, the coefficient of $K_{V^{\prime\prime}} - p^\ast(K_V + B)$ at $(p^\prime)^{-1}_\ast F$ depends only on the local ring of $V^\prime$ at the generic point of $F$.
		Denote it by $a(F,V,B)$.
		If $F$ is the birational transform of a prime divisor $P$ of $V$, then $a(F,V,B) = -\operatorname{coeff}_P(B)$.
		Moreover, the pair $(V,B)$ is klt if, and only if, $a(F,V,B) > -1$ for every prime divisor $F$ of every model.
	\end{enumerate}
\end{lemma}

\begin{proof}
	\hfill
	\begin{enumerate}[label=(\arabic*)]
		\item Let $A \subseteq K$ be the common local ring.
		The two generic points define morphisms $\operatorname{Spec}(A) \to V$ which agree at the generic point of $\operatorname{Spec}(A)$.
		These morphisms lie over $X$ \cite[\href{https://stacks.math.columbia.edu/tag/01I1}{Tag 01I1}]{StacksProject}.
		Since $V$ is separated over $X$, the two morphisms are equal \cite[\href{https://stacks.math.columbia.edu/tag/01KZ}{Tag 01KZ}]{StacksProject}.
		Let $\psi$ be a morphism of models and $P$ a prime divisor of $V$.
		By \Cref{lem:vanishing-strict}, $\psi^{-1}_\ast P$ is the birational transform of $P$.
		If a prime divisor $P^\prime$ of $V^\prime$ is the birational transform of $P$, then $P^\prime$ and $\psi^{-1}_\ast P$ have the same local ring.
		Hence, the two prime divisors are equal.

		\item Choose $V^{\prime\prime}$, $p\colon V^{\prime\prime} \to V$, and $p^\prime\colon V^{\prime\prime} \to V^\prime$ as in \eqref{subsec:klt-models-conventions-dominate}.
		Then, by \eqref{lem:klt-models-transforms-unique}, $p^{-1}_\ast P = (p^\prime)^{-1}_\ast P^\prime$.
		Applying \eqref{subsec:klt-models-conventions-canonical} to $p$ and to $p^\prime$, we see that the coefficient of $K_{V^{\prime\prime}}$ at this divisor equals both $\operatorname{coeff}_P(K_V)$ and $\operatorname{coeff}_{P^\prime}(K_{V^\prime})$.
		This proves the first claim.

		Suppose now that each prime divisor $P^\prime$ of $V^\prime$ is the birational transform of a prime divisor $P$ of $V$.
		By \eqref{lem:klt-models-transforms-unique}, this $P$ is unique.
		By definition, the coefficient of the birational transform of $K_V$ along $P^\prime$ is $\operatorname{coeff}_P(K_V)$.
		By the first claim, it equals $\operatorname{coeff}_{P^\prime}(K_{V^\prime})$.
		Hence, the birational transform of $K_V$ is $K_{V^\prime}$.
		Let $f \in K$ be nonzero.
		The coefficient of $\operatorname{div}(f)$ along a prime divisor is the valuation of $f$ in its local ring.
		Since $P$ and $P^\prime$ have the same local ring, the coefficients of $\operatorname{div}_V(f)$ along $P$ and of $\operatorname{div}_{V^\prime}(f)$ along $P^\prime$ agree.
		Hence, the birational transform of $\operatorname{div}_V(f)$ is $\operatorname{div}_{V^\prime}(f)$.
		Finally, by definition, the birational transform is $\mathbb{Q}$-linear in the divisor.
		Let $D_1$ and $D_2$ be $\mathbb{Q}$-divisors on $V$ with $r(D_1 - D_2) = \operatorname{div}_V(f)$ for an integer $r \geq 1$.
		Then $r$ times the difference of the birational transforms of $D_1$ and $D_2$ is $\operatorname{div}_{V^\prime}(f)$.
		Thus, birational transforms preserve $\mathbb{Q}$-linear equivalence.

		\item By \eqref{subsec:klt-models-conventions-canonical}, the coefficient in question is the discrepancy of $(p^\prime)^{-1}_\ast F$ with respect to $(V,B)$ and $p$.
		It follows from \Cref{lem:vanishing-discrepancies}\eqref{lem:vanishing-discrepancies-model} that it depends only on the local ring of $(p^\prime)^{-1}_\ast F$.
		This local ring is that of $F$.
		Since $V$ is separated, the condition on the image in \Cref{lem:vanishing-discrepancies}\eqref{lem:vanishing-discrepancies-model} holds.
		By \eqref{lem:klt-models-transforms-unique}, if $F$ is the birational transform of $P$, then $(p^\prime)^{-1}_\ast F = p^{-1}_\ast P$.
		The discrepancy of $p^{-1}_\ast P$ is $-\operatorname{coeff}_P(B)$.
		Moreover, the normal schemes with a proper birational morphism to $V$ are the models with a morphism to $V$.
		By \eqref{subsec:klt-models-conventions-dominate}, every model is dominated by such a model.
		Hence, by \Cref{def:pairs}\eqref{def:pairs-singularities}, the last claim holds.
	\end{enumerate}
\end{proof}

\begin{notation}
	\label{not:klt-models-push}
	Assume \Cref{setup:standing}.
	For a $\mathbb{Q}$-divisor $\Delta$ on $X$ and a model $V$, we write $\Delta_V := \rho^{-1}_\ast\Delta$ for its strict transform.
	By \Cref{lem:klt-models-transforms}\eqref{lem:klt-models-transforms-unique}, it is the birational transform of $\Delta$.
	Let $\psi\colon V^\prime \to V$ be a morphism of models.
	For a $\mathbb{Q}$-divisor $D$ on $V^\prime$, denote by $\psi_\ast D$ the $\mathbb{Q}$-divisor on $V$ with $\operatorname{coeff}_P(\psi_\ast D) = \operatorname{coeff}_{\psi^{-1}_\ast P}(D)$ for every prime divisor $P$ of $V$.
	By \Cref{lem:klt-models-transforms}\eqref{lem:klt-models-transforms-unique}, it is the birational transform of $D$.
\end{notation}

\begin{lemma}
	\label{lem:klt-models-push}
	Assume \Cref{setup:standing}.
	Let $\psi\colon V^\prime \to V$ be a morphism of models.
	Then the following hold:
	\begin{enumerate}[label=(\arabic*), ref=\arabic*]
		\item\label{lem:klt-models-push-push}
		We have $\psi_\ast K_{V^\prime} = K_V$.
		Moreover, $\psi_\ast\operatorname{div}_{V^\prime}(f) = \operatorname{div}_V(f)$ for every nonzero $f \in K$.
		\item\label{lem:klt-models-push-zero}
		Let $\Xi$ be a $\mathbb{Q}$-divisor on $V^\prime$ such that $\Xi \sim_{\mathbb{Q}} 0$ and $\psi_\ast\Xi = 0$.
		Then $\Xi = 0$.
	\end{enumerate}
\end{lemma}

\begin{proof}
	\hfill
	\begin{enumerate}[label=(\arabic*)]
		\item By \eqref{subsec:klt-models-conventions-canonical}, the first equality holds.
		Moreover, the second holds because $P$ and $\psi^{-1}_\ast P$ have the same local ring for every prime divisor $P$ of $V$.

		\item We can write $r\Xi = \operatorname{div}_{V^\prime}(f)$ with $r \geq 1$ and $f \in K$ nonzero.
		By \eqref{lem:klt-models-push-push}, $\operatorname{div}_V(f) = r\psi_\ast\Xi = 0$.
		Hence, $f$ and $f^{-1}$ are regular on the normal scheme $V$ (see \Cref{rem:vanishing-divisors}\eqref{rem:vanishing-divisors-regular}).
		Thus, $f$ is a unit on $V^\prime$, and $r\Xi = 0$.
	\end{enumerate}
\end{proof}

\begin{lemma}
	\label{lem:klt-models-birational}
	Let $\psi\colon V \to T$ be a proper morphism of integral Noetherian schemes.
	Suppose that $\psi$ maps the generic point of $V$ to the generic point of $T$ and induces an isomorphism of function fields.
	Then $\psi$ is birational (see \Cref{def:birational-morphism}).
\end{lemma}

\begin{proof}
	The local rings of $V$ and $T$ at the generic points are the function fields.
	Hence, $\psi$ is birational in the sense of \cite[\href{https://stacks.math.columbia.edu/tag/01RO}{Tag 01RO}]{StacksProject}.
	By \Cref{rem:birational-schemes}, $\psi$ is birational.
\end{proof}

\begin{lemma}
	\label{lem:klt-models-support}
	Let $W$ be a normal Noetherian scheme and $E$ an effective $\mathbb{Q}$-Cartier $\mathbb{Q}$-divisor on $W$.
	Suppose that $n \geq 1$ is an integer such that $nE$ is a Cartier divisor.
	Define $g$ to be a rational function on an open subset $\Omega \subseteq W$ with $nE|_\Omega = \operatorname{div}(g)$.
	Then $g$ is regular on $\Omega$.
	Moreover, for a point $w \in \Omega$, the function $g$ is a unit in $\mathcal{O}_{W,w}$ if, and only if, $w \not\in \operatorname{Supp}(E)$.
	Furthermore, $\operatorname{Supp}(h^\ast E) = |h|^{-1}(\operatorname{Supp}(E))$ for every morphism $h\colon Y \to W$ from a normal Noetherian scheme which maps every generic point of $Y$ to a generic point of $W$.
\end{lemma}

\begin{proof}
	Since $\operatorname{div}(g) = nE|_\Omega$ is effective, $g$ is regular on $\Omega$ (see \Cref{rem:vanishing-divisors}\eqref{rem:vanishing-divisors-regular}).
	Suppose that $w$ lies on a prime divisor $P$ with $\operatorname{ord}_P(g) > 0$.
	Then $g$ is not a unit in the local ring at the generic point of $P$.
	This local ring is a localization of $\mathcal{O}_{W,w}$.
	Hence, $g$ is not a unit in $\mathcal{O}_{W,w}$.
	Suppose now that $w$ lies on no such prime divisor.
	Removing from $\Omega$ the finitely many prime divisors $P$ with $\operatorname{ord}_P(g) > 0$ leaves an open neighborhood of $w$.
	Again by \Cref{rem:vanishing-divisors}\eqref{rem:vanishing-divisors-regular}, $g^{-1}$ is regular on it.
	Note that $\operatorname{Supp}(E) \cap \Omega$ is the union of the sets $P \cap \Omega$ over the prime divisors $P$ with $\operatorname{ord}_P(g) > 0$.

	The open subsets $\Omega$ on which $nE$ has an equation cover $W$.
	On $|h|^{-1}(\Omega)$, we have $nh^\ast E = \operatorname{div}(h^\ast g)$ (see \Cref{def:vanishing-divisors}\eqref{def:vanishing-divisors-cartier}).
	Pick $y \in |h|^{-1}(\Omega)$.
	By the second claim on $Y$, we have $y \in \operatorname{Supp}(h^\ast E)$ if, and only if, $h^\ast g$ is not a unit in $\mathcal{O}_{Y,y}$.
	Since $\mathcal{O}_{W,h(y)} \to \mathcal{O}_{Y,y}$ is a local homomorphism, this holds if, and only if, $g$ is not a unit in $\mathcal{O}_{W,h(y)}$.
	By the second claim on $W$, this holds if, and only if, $h(y) \in \operatorname{Supp}(E)$.
\end{proof}

\begin{lemma}
	\label{lem:klt-models-fiber}
	Assume \Cref{setup:standing}.
	Let $\pi\colon W \to X$ be a projective birational morphism with $W$ normal.
	Consider a nonzero effective $\mathbb{Q}$-Cartier $\mathbb{Q}$-divisor $E$ on $W$ with $\operatorname{Supp}(E) \subseteq |\pi|^{-1}(x)$.
	If $-E$ is $\pi$-nef, then $\operatorname{Supp}(E) = |\pi|^{-1}(x)$.
\end{lemma}

\begin{proof}
	By \Cref{lem:birational-basic}\eqref{lem:birational-basic-integral}, $W$ is integral, and the generic fiber of $\pi$ is $\operatorname{Spec}(K)$.
	Since $\pi$ is proper and $X$ is integral and normal, the fibers of $\pi$ are connected \cite[\href{https://stacks.math.columbia.edu/tag/0AY8}{Tag 0AY8}]{StacksProject}.
	In particular, $|\pi|^{-1}(x)$ is connected.

	Suppose that $\operatorname{Supp}(E) \neq |\pi|^{-1}(x)$.
	The union of the irreducible components of $|\pi|^{-1}(x)$ which are not contained in $\operatorname{Supp}(E)$ is closed and nonempty.
	Thus, together with the nonempty closed subset $\operatorname{Supp}(E)$, it covers $|\pi|^{-1}(x)$.
	Hence, by connectedness, there exists an irreducible component $Z$ of $|\pi|^{-1}(x)$ which meets $\operatorname{Supp}(E)$ and is not contained in it.
	We endow $Z$ with its reduced structure.
	Then $Z$ is an integral closed subscheme of $W \times_X \operatorname{Spec}(\kappa(x))$.
	Pick a closed point $z$ of $Z$ which lies in $\operatorname{Supp}(E)$.

	Let $r \geq 1$ be an integer such that $rE$ is Cartier.
	Note that locally near $z$, we can write $rE = \operatorname{div}(g)$ with a rational function $g$.
	By \Cref{lem:klt-models-support}, $g$ is regular near $z$.
	Moreover, $g$ is not a unit in $\mathcal{O}_{W,z}$, but it is a unit in the local ring of $W$ at the generic point of $Z$.
	Hence, the image $\overline{g}$ of $g$ in the Noetherian local domain $A := \mathcal{O}_{Z,z}$ is nonzero and lies in the maximal ideal.
	Denote by $S$ the complement of the closed point in $\operatorname{Spec}(A)$.
	The prime ideals of $A$ which do not contain $\overline{g}$ form a nonempty open subset of $S$.
	Since the closed points of $S$ are dense in $S$, this open subset contains a closed point $\mathfrak{p}$ of $S$.
	See \cite[\href{https://stacks.math.columbia.edu/tag/02IM}{Tags 02IM} and \href{https://stacks.math.columbia.edu/tag/005U}{005U}]{StacksProject}.
	Then $\dim A/\mathfrak{p} = 1$ and $\overline{g} \not\in \mathfrak{p}$.
	Let $C \subseteq Z$ be the closure of the point of $Z$ corresponding to $\mathfrak{p}$ with its reduced structure.
	It is an integral closed subscheme of $W \times_X \operatorname{Spec}(\kappa(x))$ which contains the closed point $z$.
	Since $\mathcal{O}_{C,z} = A/\mathfrak{p}$ has dimension one, $\dim C = 1$ \cite[\href{https://stacks.math.columbia.edu/tag/0A21}{Tag 0A21}]{StacksProject}.
	Thus, $C$ is a curve in a fiber of $\pi$ (see \Cref{def:klt-models-divisors}).
	Since $\overline{g} \not\in \mathfrak{p}$, $g$ is a unit in the local ring of $W$ at the generic point of $C$.
	By \Cref{lem:klt-models-support}, this point does not lie in $\operatorname{Supp}(E)$.

	Since $rE$ is effective, the function $1$ is a global section of $\mathcal{O}_W(rE)$.
	On an open subset on which $rE = \operatorname{div}(t)$, $\mathcal{O}_W(rE)$ is generated by $t^{-1}$, and $1 = t \cdot t^{-1}$.
	Hence, by \Cref{lem:klt-models-support}, this section vanishes exactly at the points of $\operatorname{Supp}(E)$.
	Its restriction to $C$ is a nonzero global section of $\mathcal{O}_W(rE)|_C$ which vanishes at $z$.
	Therefore, the degree of $\mathcal{O}_W(rE)|_C$ is positive \cite[\href{https://stacks.math.columbia.edu/tag/0B40}{Tag 0B40}]{StacksProject}.
	The degree of its inverse $\mathcal{O}_W(-rE)|_C$ is then negative \cite[\href{https://stacks.math.columbia.edu/tag/0AYX}{Tag 0AYX}]{StacksProject}.
	Thus, the degree of $-E$ on $C$ is negative.
	This contradicts the hypothesis that $-E$ is $\pi$-nef.
\end{proof}

\begin{remark}
	\label{rem:klt-models-round}
	Let $G$ be an effective $\mathbb{Q}$-divisor on a regular integral Noetherian scheme $Y$.
	The Weil divisors on $Y$ are Cartier \cite[\href{https://stacks.math.columbia.edu/tag/0AG0}{Tags 0AG0} and \href{https://stacks.math.columbia.edu/tag/0AGA}{0AGA}]{StacksProject}.
	Hence, $\mathcal{O}_Y(-\lceil G \rceil)$ is an invertible ideal of $\mathcal{O}_Y$.
	Its local sections are the functions $t$ with $\operatorname{ord}_F(t) \geq \lceil \operatorname{coeff}_F(G) \rceil$ for every prime divisor $F$ (see \Cref{def:vanishing-divisors}\eqref{def:vanishing-divisors-weil}).
\end{remark}

\begin{lemma}
	\label{lem:klt-models-resolution}
	Assume \Cref{setup:standing}.
	Let $V$ be a normal integral scheme of finite type over $R$.
	Suppose that $\Sigma \subseteq V$ is a nowhere dense closed subset containing every point at which $V$ is not regular.
	Consider an ideal $\mathfrak{a} \subseteq \mathcal{O}_V$ whose zero locus is contained in $\Sigma$.
	Then there exists a closed subscheme $C \subseteq V$ with support contained in $\Sigma$ such that the blow-up $h\colon Y \to V$ of $V$ along $C$ has the following properties:
	\begin{enumerate}[label=(\arabic*), ref=\arabic*]
		\item\label{lem:klt-models-resolution-regular}
		The scheme $Y$ is regular and integral.
		Moreover, $h$ is projective and birational, and it is an isomorphism over $V \setminus \Sigma$.
		\item\label{lem:klt-models-resolution-snc}
		The reduced closed subscheme of $Y$ with support $|h|^{-1}(\Sigma)$ is a strict normal crossings divisor.
		\item\label{lem:klt-models-resolution-principal}
		The ideal $\mathfrak{a}\mathcal{O}_Y$ is invertible.
	\end{enumerate}
\end{lemma}

\begin{proof}
	The scheme $V$ is excellent \cite[\href{https://stacks.math.columbia.edu/tag/0HAC}{Tag 0HAC}]{StacksProject}.
	By \Cref{thm:resolution}\eqref{thm:resolution-log}, there exists a blow-up $h_1\colon Y_1 \to V$ along a closed subscheme with support in $\Sigma$ such that $Y_1$ is regular and $h_1$ is an isomorphism over $V \setminus \Sigma$.
	Moreover, the reduced closed subscheme $\Sigma_1$ of $Y_1$ with support $|h_1|^{-1}(\Sigma)$ is a strict normal crossings divisor.
	Let $Z \subseteq Y_1$ be the closed subscheme defined by the product of the ideals $\mathfrak{a}\mathcal{O}_{Y_1}$ and $\mathcal{I}_{\Sigma_1}$.
	Its support $|h_1|^{-1}(\Sigma)$ is nowhere dense.
	By \Cref{thm:resolution}\eqref{thm:resolution-principal}, there exists a blow-up $h_2\colon Y \to Y_1$ along a closed subscheme with support in $Z$ such that $Y$ is regular, $h_2$ is an isomorphism over $Y_1 \setminus Z$, and $\mathcal{I}_Z\mathcal{O}_Y$ is invertible.
	Moreover, the reduced closed subscheme with support $|h_2|^{-1}(Z) = |h_1 \circ h_2|^{-1}(\Sigma)$ is a strict normal crossings divisor.
	By \cite[\href{https://stacks.math.columbia.edu/tag/080B}{Tag 080B}]{StacksProject}, the composite $h := h_1 \circ h_2$ is the blow-up of $V$ along a closed subscheme with support in $\Sigma$.
	Hence, $h$ is projective and birational (see \Cref{remind:blow-up}).
	By \Cref{lem:birational-basic}\eqref{lem:birational-basic-integral}, $Y$ is integral.
	Pick a point $y \in Y$.
	The product of the ideals $\mathfrak{a}\mathcal{O}_{Y,y}$ and $\mathcal{I}_{\Sigma_1}\mathcal{O}_{Y,y}$ of the domain $\mathcal{O}_{Y,y}$ is generated by a nonzero element.
	Hence, $\mathfrak{a}\mathcal{O}_{Y,y}$ is free of rank one \cite[\href{https://stacks.math.columbia.edu/tag/09ME}{Tag 09ME}]{StacksProject}.
\end{proof}

\begin{theorem}
	\label{thm:klt-weighted-chain}
	Assume \Cref{setup:standing}.
	Let $\pi\colon W \to X$ be a projective birational morphism with $W$ normal and $\Theta$ an effective $\mathbb{Q}$-divisor on $W$ such that $(W,\Theta)$ is a klt pair.
	Consider a nonzero effective Weil divisor $E$ on $W$ which is $\mathbb{Q}$-Cartier and whose support is contained in $|\pi|^{-1}(x)$.
	Let $h\colon Y \to W$ be a projective birational morphism with $Y$ regular.
	Suppose that $\operatorname{Supp}(h^\ast E)$ is contained in the support of a strict normal crossings divisor.
	For an integer $a \geq 0$, set $\mathcal{I}_a := \mathcal{O}_Y(-\lceil a h^\ast E \rceil)$.
	Assume that the following conditions hold:
	\begin{enumerate}[label=(\alph*), ref=\alph*]
		\item\label{thm:klt-weighted-chain-a}
		the divisor $-E$ is $\pi$-nef;
		\item\label{thm:klt-weighted-chain-b}
		the divisor $-(K_W + \Theta + E)$ is $\pi$-nef;
		\item\label{thm:klt-weighted-chain-c}
		the inequality $\operatorname{ord}_F(u) \geq \operatorname{coeff}_F(h^\ast E)$ holds for every nonzero $u \in \mathfrak{m}$ and every prime divisor $F$ of $Y$ (e.g.\ if $E$ is reduced).
	\end{enumerate}
	Then $\mathcal{O}_X \cong \mathbf{R}(\pi \circ h)_\ast\mathcal{O}_Y$.
	Moreover, the chain
	\begin{displaymath}
		\mathcal{O}_Y = \mathcal{I}_0 \supsetneq \mathcal{I}_1 \supseteq \mathcal{I}_2 \supseteq \cdots
	\end{displaymath}
	satisfies the conditions of \Cref{def:acyclic-chain} for $\pi \circ h$.
	Furthermore, $\Phi^{\{x\}}_{\pi \circ h}$ is an equivalence, and $R$ has property $(\textrm{EQ})$.
\end{theorem}

\begin{proof}
	The schemes $W$ and $Y$ are models.
	Moreover, $\pi \circ h$ is projective \cite[\href{https://stacks.math.columbia.edu/tag/0C4P}{Tag 0C4P}]{StacksProject}.
	By \Cref{lem:birational-basic}\eqref{lem:birational-basic-composite}, it is birational.
	Since $R$ has rational singularities, it follows from \Cref{prop:rational-well-defined}\eqref{prop:rational-well-defined-indep} that $\mathcal{O}_X \cong \mathbf{R}(\pi \circ h)_\ast\mathcal{O}_Y$.
	By \eqref{thm:klt-weighted-chain-a} and \Cref{lem:klt-models-fiber}, $\operatorname{Supp}(E) = |\pi|^{-1}(x)$.
	Hence, by \Cref{lem:klt-models-support}, the support of $h^\ast E$ is $|h|^{-1}(|\pi|^{-1}(x)) = |\pi \circ h|^{-1}(x)$.
	This set is nonempty because $\pi \circ h$ is surjective (see \Cref{lem:birational-basic}\eqref{lem:birational-basic-restrict}).
	Hence, $\lceil h^\ast E \rceil$ is a nonzero effective Weil divisor, and
	\begin{displaymath}
		\mathcal{O}_Y = \mathcal{I}_0 \supsetneq \mathcal{I}_1 \supseteq \mathcal{I}_2 \supseteq \cdots
	\end{displaymath}
	is a chain of invertible ideals (see \Cref{rem:klt-models-round}).
	We write $h^\ast E = \sum_F e_F F$ with rational $e_F \geq 0$, where the sum runs over the prime divisors $F$ of $Y$.

	Let $a \geq 0$.
	The ideal $\mathfrak{m}\mathcal{I}_a$ is generated by the local sections $ut$, where $u \in \mathfrak{m}$ is nonzero and $t$ is a local section of $\mathcal{I}_a$.
	By \eqref{thm:klt-weighted-chain-c}, the integer $\operatorname{ord}_F(u)$ is at least $\lceil e_F \rceil$.
	Hence, for every prime divisor $F$ of $Y$,
	\begin{displaymath}
		\operatorname{ord}_F(ut) = \operatorname{ord}_F(u) + \operatorname{ord}_F(t) \geq \lceil e_F \rceil + \lceil a e_F \rceil \geq \lceil (a+1)e_F \rceil.
	\end{displaymath}
	Thus, $\mathfrak{m}\mathcal{I}_a \subseteq \mathcal{I}_{a+1}$.
	This is \Cref{def:acyclic-chain}\eqref{def:acyclic-chain-a}.

	Choose an integer $r \geq 1$ such that $rE$ is Cartier.
	Then $rh^\ast E$ is an effective Cartier divisor.
	Set $\mathcal{J} := \mathcal{O}_Y(-rh^\ast E)$.
	Since $\mathcal{J}$ is locally generated by an equation of $rh^\ast E$, $\mathcal{J}^q = \mathcal{O}_Y(-qrh^\ast E) = \mathcal{I}_{qr}$ for every $q \geq 0$.
	By \Cref{lem:klt-models-support} applied to $h^\ast E$, the zero locus of $\mathcal{J}$ is $\operatorname{Supp}(h^\ast E) = |\pi \circ h|^{-1}(x)$.
	This is also the zero locus of $\mathfrak{m}\mathcal{O}_Y$.
	Applying \cite[\href{https://stacks.math.columbia.edu/tag/01Y9}{Tag 01Y9}]{StacksProject} to the coherent module $\mathcal{O}_Y/\mathfrak{m}\mathcal{O}_Y$, we obtain an integer $N \geq 1$ with $\mathcal{J}^N \subseteq \mathfrak{m}\mathcal{O}_Y$.
	For $b \geq 1$, it follows that $\mathcal{I}_{bNr} = \mathcal{J}^{bN} \subseteq (\mathfrak{m}\mathcal{O}_Y)^b = \mathfrak{m}^b\mathcal{O}_Y$.
	This is \Cref{def:acyclic-chain}\eqref{def:acyclic-chain-c}.

	Next, let $a \geq 1$.
	The Weil divisor $-aE$ is $\mathbb{Q}$-Cartier.
	Consider the $\mathbb{Q}$-Cartier $\mathbb{Q}$-divisor
	\begin{displaymath}
		-aE - (K_W + \Theta) = -(K_W + \Theta + E) + (a-1)(-E).
	\end{displaymath}
	By \eqref{thm:klt-weighted-chain-a} and \eqref{thm:klt-weighted-chain-b}, it is $\pi$-nef.
	Since $\pi$ is birational, this divisor is $\pi$-big (see \Cref{rem:vanishing-divisors}\eqref{rem:vanishing-divisors-nef}).
	By \Cref{lem:weil-vanishing}, $\mathbf{R}^i\pi_\ast\mathcal{O}_W(-aE) = 0$ for all $i > 0$.
	Applying \Cref{prop:cyclic-klt}\eqref{prop:cyclic-klt-rounding} to $(W,\Theta)$, $E$, and $h$, we obtain $\mathbf{R}h_\ast\mathcal{I}_a \cong \mathcal{O}_W(-aE)$.
	Hence,
	\begin{displaymath}
		\begin{aligned}
			\mathbf{R}(\pi \circ h)_\ast\mathcal{I}_a
			&\cong \mathbf{R}\pi_\ast\mathbf{R}h_\ast\mathcal{I}_a
			\\&\cong \mathbf{R}\pi_\ast\mathcal{O}_W(-aE)
			\\&\cong \pi_\ast\mathcal{O}_W(-aE).
		\end{aligned}
	\end{displaymath}
	The first isomorphism is \cite[\href{https://stacks.math.columbia.edu/tag/0D5T}{Tag 0D5T}]{StacksProject}.
	Since $X$ is affine, it follows that
	\begin{displaymath}
		H^i(Y,\mathcal{I}_a) = \Gamma(X, \mathbf{R}^i(\pi \circ h)_\ast\mathcal{I}_a) = 0 \textrm{ for } i > 0.
	\end{displaymath}
	See \cite[\href{https://stacks.math.columbia.edu/tag/01XK}{Tag 01XK}]{StacksProject}.
	This is \Cref{def:acyclic-chain}\eqref{def:acyclic-chain-b}.

	By \Cref{thm:tower}, $\Phi^{\{x\}}_{\pi \circ h}$ is an equivalence.
	Hence, applying the implication \Cref{cor:rational-forced}\eqref{cor:rational-forced-one} $\Rightarrow$ \eqref{cor:rational-forced-property} to $\pi \circ h$, we see that $R$ has property $(\textrm{EQ})$.

	Finally, let $E$ be reduced.
	Pick a nonzero $u \in \mathfrak{m}$ and a prime component $P$ of $E$.
	Then $P$ lies in $|\pi|^{-1}(x)$.
	Hence, $u$ lies in the maximal ideal of the local ring of $W$ at the generic point of $P$, and $\operatorname{ord}_P(u) \geq 1 = \operatorname{coeff}_P(E)$.
	Thus, $\operatorname{div}_W(u) - E$ is an effective $\mathbb{Q}$-Cartier $\mathbb{Q}$-divisor.
	By \Cref{def:vanishing-divisors}\eqref{def:vanishing-divisors-cartier}, so is its pullback $\operatorname{div}_Y(u) - h^\ast E$.
	This is \eqref{thm:klt-weighted-chain-c}.
\end{proof}

\begin{theorem}[Lyu--Murayama]
	\label{thm:klt-models-lm}
	Assume \Cref{setup:standing}.
	Let $V$ be a model such that $\rho\colon V \to X$ is projective.
	Suppose that $B$ is an effective $\mathbb{Q}$-divisor on $V$ such that $(V,B)$ is a klt pair.
	Then the following hold:
	\begin{enumerate}[label=(\arabic*), ref=\arabic*]
		\item\label{thm:klt-models-lm-bertini}
		(Bertini)
		Let $A$ be a $\rho$-ample $\mathbb{Q}$-Cartier $\mathbb{Q}$-divisor on $V$.
		Then there exists an effective $\mathbb{Q}$-divisor $A^\prime \sim_{\mathbb{Q}} A$ on $V$ such that $(V,B + A^\prime)$ is klt.
		\item\label{thm:klt-models-lm-mmp}
		(Minimal model program)
		Suppose that every Weil divisor on $V$ is $\mathbb{Q}$-Cartier.
		Then there exists a model $V_n$ with the following properties:
		The morphism $\rho_n\colon V_n \to X$ is projective, and every Weil divisor on $V_n$ is $\mathbb{Q}$-Cartier.
		Furthermore, every prime divisor of $V_n$ is the birational transform of a prime divisor of $V$.
		For the birational transform $B_n$ of $B$ on $V_n$, the pair $(V_n,B_n)$ is klt, and $K_{V_n} + B_n$ is $\rho_n$-nef.
		Moreover, $a(F,V,B) \leq a(F,V_n,B_n)$ for every prime divisor $F$ of every model.
		\item\label{thm:klt-models-lm-bpf}
		(Basepoint-free theorem)
		Suppose that $K_V + B$ is $\rho$-nef.
		Let $n \geq 1$ be an integer such that $n(K_V + B)$ is Cartier.
		Then $\mathcal{O}_V(mn(K_V + B))$ is generated by global sections for all sufficiently large integers $m$.
	\end{enumerate}
\end{theorem}

\begin{proof}
	The scheme $X$ is integral, excellent, and Noetherian of equal characteristic zero.
	It has the dualizing complex $\omega^\bullet_X$.
	Moreover, $\rho$ is projective and surjective.
	These are the hypotheses of \cite{Lyu/Murayama:2022}.
	Let $V_1$ be a model such that $\rho_1\colon V_1 \to X$ is projective.

	By \cite[Definitions 6.1 and 6.2 and Convention 6.3]{Lyu/Murayama:2022}, a canonical divisor associated with $\rho_1^!\omega^\bullet_X$ is a Weil divisor with the following property.
	Its class restricts to the class of the lowest cohomology sheaf of $\rho_1^!\omega^\bullet_X$ on the open subset where this sheaf is invertible.
	This open subset contains all points of codimension one.
	Hence, $K_{V_1}$ is such a divisor, and the others are the divisors $K_{V_1} + \operatorname{div}(g)$ with $g \in K$ nonzero.
	The notion of nefness is that of \cite[Definition 4.2]{Lyu/Murayama:2022}.
	Let $D$ be a $\rho_1$-ample $\mathbb{Q}$-Cartier $\mathbb{Q}$-divisor.
	Then $D$ is $\rho_1$-ample in the sense of \cite[Definition 4.1]{Lyu/Murayama:2022} because it is $\frac{1}{r}$ times the class of the ample invertible module $\mathcal{O}_{V_1}(rD)$.
	Over any Noetherian base, a divisor which is ample in that sense is a combination of relatively ample invertible modules with positive rational coefficients.
	Hence, as in \Cref{rem:klt-models-divisors}, such a divisor is nef.
	The $\mathbb{Q}$-Cartier $\mathbb{Q}$-divisors on $V_1$ are $\rho_1$-big and $\rho_1$-pseudoeffective in the sense of \cite[Definitions 5.8 and 5.10]{Lyu/Murayama:2022}.
	Indeed, the generic fiber of $\rho_1$ is $\operatorname{Spec}(K)$ (see \Cref{lem:birational-basic}\eqref{lem:birational-basic-integral}).
	The restriction to $\operatorname{Spec}(K)$ of an invertible module on $V_1$ is the trivial module.
	This module has a space of global sections of dimension one.
	Hence, it has positive volume.
	Moreover, it is the class of the effective divisor $0$.
	In loc.\ cit., a normal Noetherian scheme is $\mathbb{Q}$-factorial if every Weil divisor on it is $\mathbb{Q}$-Cartier.
	For algebraic spaces, loc.\ cit.\ asks that the map from the Picard group to the divisor class group be bijective after tensoring with $\mathbb{Q}$.
	The two conventions agree for normal integral schemes because this map is then injective.

	Let $B_1$ be an effective $\mathbb{Q}$-divisor on $V_1$ such that $K_{V_1} + B_1$ is $\mathbb{Q}$-Cartier.
	In \cite[Definition 6.6]{Lyu/Murayama:2022}, discrepancies are attached to the prime divisors of integral normal schemes $Y$ with a separated birational morphism $f\colon Y \to V_1$ of finite type.
	For the $f$-exceptional prime divisors $G$, the discrepancies are the numbers $a_G$ with
	\begin{equation}
		\label{eq:klt-models-lm-discrepancy}
		K_Y + f^{-1}_\ast B_1 \sim_{\mathbb{Q}} f^\ast(K_{V_1} + B_1) + \sum_G a_G G.
	\end{equation}
	The discrepancy of the strict transform of a prime divisor $P$ of $V_1$ is $-\operatorname{coeff}_P(B_1)$.
	Here, as in \cite[Definition 2.4]{Kollar:2013}, $K_Y$ is a canonical divisor which agrees with $K_{V_1}$ over the open subset of $V_1$ over which $f$ is an isomorphism.
	Moreover, the discrepancy of a prime divisor depends only on its local ring in $K$.

	Suppose first that $f$ is proper.
	Then $Y$ is a model (see \Cref{lem:klt-models-birational}).
	A canonical divisor $K_Y + \operatorname{div}_Y(g)$ agrees with $K_{V_1}$ over that open subset if, and only if, $f_\ast\operatorname{div}_Y(g) = 0$.
	By \Cref{lem:klt-models-push}\eqref{lem:klt-models-push-zero}, this implies $\operatorname{div}_Y(g) = 0$.
	Moreover, by \eqref{subsec:klt-models-conventions-canonical}, the numbers $a(G,V_1,B_1)$ satisfy \eqref{eq:klt-models-lm-discrepancy} with equality.
	Suppose that the numbers $a_G$ satisfy \eqref{eq:klt-models-lm-discrepancy} as well.
	Then
	\begin{displaymath}
		\Xi := \sum_G (a_G - a(G,V_1,B_1))G
	\end{displaymath}
	satisfies $\Xi \sim_{\mathbb{Q}} 0$ and $f_\ast\Xi = 0$.
	By \Cref{lem:klt-models-push}\eqref{lem:klt-models-push-zero}, $\Xi = 0$.
	Hence, the discrepancies of \cite[Definition 6.6]{Lyu/Murayama:2022} on $Y$ are the numbers $a(G,V_1,B_1)$.

	In general, $Y$ is an open subscheme of a scheme proper over $V_1$ \cite[\href{https://stacks.math.columbia.edu/tag/0F41}{Tag 0F41}]{StacksProject}.
	Denote by $\overline{Y}$ the normalization of the reduced closure of $Y$ in this scheme.
	The normalization morphism is finite, and it is an isomorphism over $Y$.
	See \cite[\href{https://stacks.math.columbia.edu/tag/0HAC}{Tags 0HAC}, \href{https://stacks.math.columbia.edu/tag/07QV}{07QV}, and \href{https://stacks.math.columbia.edu/tag/035S}{035S}]{StacksProject}.
	Hence, $\overline{Y}$ is a normal integral scheme, proper over $V_1$, which contains $Y$ as a dense open subscheme.
	By \Cref{lem:klt-models-birational}, $\overline{Y}$ is a model.
	The closure $\overline{G}$ in $\overline{Y}$ of a prime divisor $G$ of $Y$ has the same local ring as $G$.
	Hence, the discrepancy of $G$ in the sense of \cite[Definition 6.6]{Lyu/Murayama:2022} is $a(\overline{G},V_1,B_1)$.
	Thus, the discrepancies of loc.\ cit.\ are the numbers $a(F,V_1,B_1)$.
	By \Cref{lem:klt-models-transforms}\eqref{lem:klt-models-transforms-discrepancy}, the pair $(V_1,B_1)$ is klt in the sense of loc.\ cit.\ if, and only if, it is klt in the sense of \Cref{def:pairs}.

	\begin{enumerate}[label=(\arabic*)]
		\item The divisor $A$ is $\rho$-semi-ample in the sense of \cite[Definition 4.1]{Lyu/Murayama:2022}.
		Indeed, a positive power of an ample invertible module is generated by global sections \cite[\href{https://stacks.math.columbia.edu/tag/01Q3}{Tag 01Q3}]{StacksProject}.
		We apply \cite[Corollary 10.4]{Lyu/Murayama:2022} to $\rho$, $(V,B)$, and $A$.
		This gives an open covering of $X$.
		On the inverse image $V_a$ of each of its members, it gives an effective $\mathbb{Q}$-divisor $A_a \sim_{\mathbb{Q}} A|_{V_a}$ such that $(V_a, B|_{V_a} + A_a)$ is klt in the sense of loc.\ cit.
		Hence, this pair is klt.
		Since $X$ is local, the member of the covering which contains $x$ is $X$.

		\item If $K_V + B$ is $\rho$-nef, we take $V_n := V$.
		Suppose from now on that $K_V + B$ is not $\rho$-nef.
		Let $\mathcal{L}$ be an ample invertible $\mathcal{O}_V$-module and $r \geq 1$ an integer such that $r(K_V + B)$ is Cartier.
		There exists an integer $l \geq 1$ such that $\mathcal{L}^{\otimes l} \otimes \mathcal{O}_V(r(K_V + B))$ is ample \cite[\href{https://stacks.math.columbia.edu/tag/01Q3}{Tags 01Q3} and \href{https://stacks.math.columbia.edu/tag/0890}{0890}]{StacksProject}.
		Define $A$ to be $\frac{l}{r}$ times the class of $\mathcal{L}$ in $\operatorname{Pic}(V) \otimes_{\mathbb{Z}} \mathbb{Q}$.
		Then $A$ and $K_V + B + A$ are $\rho$-ample in the sense of \cite[Definition 4.1]{Lyu/Murayama:2022}, and $K_V + B + A$ is $\rho$-nef.
		Hence, $A$ is a good scaling divisor for $(V,B)$ \cite[Lemma 21.3]{Lyu/Murayama:2022}.
		By \cite[Theorem 21.7]{Lyu/Murayama:2022}, the minimal model program of $(V,B)$ with scaling of $A$ over $X$ exists.
		Since $K_V + B$ is $\rho$-big and $\rho$-pseudoeffective, every process of this program terminates with a minimal model \cite[Corollary 21.9(i)]{Lyu/Murayama:2022}.

		By the proof of \cite[Theorem 21.7]{Lyu/Murayama:2022}, the program is a finite sequence of triples $(V_j,B_j,\rho_j)$, $0 \leq j \leq n$, starting with $(V,B,\rho)$.
		Moreover, by \cite[Lemmas 19.1, 19.2, 20.3, and 21.6, Theorem 20.2, Corollary 20.5, and Definitions 11.6 and 20.1]{Lyu/Murayama:2022}, quoted in that proof, it has the following properties:
		For every $j$, the scheme $V_j$ is integral, normal, and $\mathbb{Q}$-factorial, and $\rho_j\colon V_j \to X$ is projective.
		The pairs $(V_j,B_j)$ are klt, and $K_{V_n} + B_n$ is $\rho_n$-nef.
		For $j < n$, there exist an extremal ray $R_j$ with $(K_{V_j} + B_j) \cdot R_j < 0$ and a good contraction $h_j\colon V_j \to Y_j$ of $R_j$ over $X$.
		The morphism $h_j$ is birational, and its target is integral, normal, and projective over $X$.
		See \cite[Theorem 11.3 and Definition 11.5]{Lyu/Murayama:2022}.
		Either $V_{j+1} = Y_j$ (a divisorial contraction), or $V_{j+1}$ comes with a proper birational morphism $h_j^+\colon V_{j+1} \to Y_j$ (a flip).
		In the latter case, the exceptional loci of $h_j$ and $h_j^+$ have codimension at least two.
		Moreover, $K_{V_{j+1}} + B_{j+1}$ is then $\mathbb{Q}$-Cartier and ample over $Y_j$.
		In both cases, $K_{V_{j+1}}$ and $B_{j+1}$ are the birational transforms of $K_{V_j}$ and $B_j$.

		For every $j$, the schemes $V_j$ and $Y_j$ are integral and proper over $X$.
		The morphisms $\rho_j$, $h_j$, $h_j^+$, and $Y_j \to X$ induce isomorphisms of function fields.
		Hence, these morphisms are birational (see \Cref{lem:klt-models-birational}).
		Thus, the schemes $V_j$ and $Y_j$ are models.
		Let $P^+$ be a prime divisor of $V_{j+1}$.
		Then $P^+$ is the birational transform of a prime divisor of $V_j$.
		For a divisorial contraction, \Cref{lem:klt-models-transforms}\eqref{lem:klt-models-transforms-unique} applied to $h_j$ gives this.
		In the case of a flip, $h_j^+$ is a local isomorphism at the generic point $\xi^+$ of $P^+$ because its exceptional locus has codimension at least two.
		Hence, the local ring of $Y_j$ at $h_j^+(\xi^+)$ is the discrete valuation ring $\mathcal{O}_{V_{j+1},\xi^+}$.
		Moreover, the closure of $h_j^+(\xi^+)$ is a prime divisor $Q$ of $Y_j$.
		Thus, $P^+$ is the birational transform of $Q$.
		Hence, it is also the birational transform of $(h_j)^{-1}_\ast Q$ (see \Cref{lem:klt-models-transforms}\eqref{lem:klt-models-transforms-unique}).
		By \Cref{lem:klt-models-transforms}\eqref{lem:klt-models-transforms-canonical}, the canonical divisor $K_{V_{j+1}}$ of our convention is the birational transform of $K_{V_j}$.
		That is, it is the canonical divisor used in loc.\ cit.
		By induction on $j$, every prime divisor of $V_n$ is the birational transform of a prime divisor of $V$.
		Likewise, $B_n$ is the birational transform of $B$.

		The hypotheses of \cite[Lemma 20.4]{Lyu/Murayama:2022} hold for $V_j$ and $V_{j+1}$ over $Y_j$.
		Indeed, $Y_j$ is integral, excellent, and Noetherian.
		Its dualizing complex is obtained from $\omega^\bullet_X$ by the upper shriek functor of $Y_j \to X$.
		The schemes $V_j$ and $V_{j+1}$ are integral, normal, birational to $Y_j$, and projective over $Y_j$ \cite[\href{https://stacks.math.columbia.edu/tag/0C4Q}{Tag 0C4Q}]{StacksProject}.
		Moreover, the canonical divisors of $V_j$ and $V_{j+1}$ are associated with the upper shriek pullbacks of the dualizing complex of $Y_j$.
		The divisor $-(K_{V_j} + B_j)$ is $h_j$-ample because $h_j$ is a good contraction of $R_j$ and $-(K_{V_j} + B_j) \cdot R_j > 0$.
		See \cite[Definition 11.6]{Lyu/Murayama:2022}.
		Hence, $-(K_{V_j} + B_j)$ is nef over $Y_j$.
		The divisor $K_{V_{j+1}} + B_{j+1}$ is nef over $Y_j$.
		Indeed, for a flip it is ample over $Y_j$, and for a divisorial contraction the morphism $V_{j+1} \to Y_j$ is the identity.
		Hence, by \cite[Lemma 20.4]{Lyu/Murayama:2022}, the discrepancies with respect to $(V_j,B_j)$ are at most those with respect to $(V_{j+1},B_{j+1})$.
		Here, discrepancies are in the sense of loc.\ cit.
		The inequality holds for all prime divisors of normal schemes proper and birational over $Y_j$.
		Let $F$ be a prime divisor of a model.
		Applying \eqref{subsec:klt-models-conventions-dominate} twice, we find a model with morphisms to $V_j$, to $V_{j+1}$, and to the model of $F$.
		By \eqref{subsec:klt-models-conventions-unique}, these morphisms are compatible with the morphisms to $Y_j$.
		Applying the comparison to the strict transform of $F$ on this model gives $a(F,V_j,B_j) \leq a(F,V_{j+1},B_{j+1})$.
		By induction, $a(F,V,B) \leq a(F,V_n,B_n)$.

		\item We apply \cite[Theorem 11.1(ii)]{Lyu/Murayama:2022} to $\rho$, the klt pair $(V,B)$, the $\rho$-nef invertible module $\mathcal{O}_V(n(K_V + B))$, and $a = 2$.
		Its hypothesis holds because $(2n-1)(K_V + B)$ is $\rho$-nef and $\rho$-big.
		Hence, for all sufficiently large $m$, the homomorphism
		\begin{displaymath}
			\rho^\ast\rho_\ast\mathcal{O}_V(mn(K_V+B)) \to \mathcal{O}_V(mn(K_V+B))
		\end{displaymath}
		is surjective.
		Since $X$ is affine, $\rho_\ast\mathcal{O}_V(mn(K_V+B))$ is generated by its global sections.
		These are the global sections of $\mathcal{O}_V(mn(K_V+B))$.
	\end{enumerate}
\end{proof}

\begin{theorem}
	\label{thm:klt-extraction}
	Assume \Cref{setup:standing}.
	Let $\Delta$ be an effective $\mathbb{Q}$-divisor on $X$ such that $(X,\Delta)$ is a klt pair.
	Then there exist a projective birational morphism $\pi\colon W \to X$ with $W$ normal, an effective $\mathbb{Q}$-divisor $\Theta$ on $W$, and a nonzero reduced Weil divisor $E$ on $W$ with the following properties:
	\begin{enumerate}[label=(\arabic*), ref=\arabic*]
		\item\label{thm:klt-extraction-klt}
		the pair $(W,\Theta)$ is klt, and every Weil divisor on $W$ is $\mathbb{Q}$-Cartier;
		\item\label{thm:klt-extraction-nef}
		the divisor $-E$ is $\pi$-nef, and $K_W + \Theta \sim_{\mathbb{Q}} -E$;
		\item\label{thm:klt-extraction-support}
		the support of $E$ is $|\pi|^{-1}(x)$.
	\end{enumerate}
	In particular, \Cref{thm:klt-weighted-chain}\eqref{thm:klt-weighted-chain-a}--\eqref{thm:klt-weighted-chain-c} hold for $\pi$, $\Theta$, $E$, and every morphism $h$ as in \Cref{thm:klt-weighted-chain}.
\end{theorem}

\begin{proof}
	Let $\Sigma \subseteq X$ be the union of the non-regular locus of $X$, of $\operatorname{Supp}(\Delta)$, and of $\{x\}$.
	It is a nowhere dense closed subset.
	We apply \Cref{lem:klt-models-resolution} with $\mathfrak{a} = \mathfrak{m}$.
	This gives a closed subscheme $C \subseteq X$ with support in $\Sigma$ such that the blow-up $v\colon U \to X$ along $C$ has the following properties:
	The scheme $U$ is a regular model, and $v$ is projective and an isomorphism over $X \setminus \Sigma$.
	Moreover, the reduced closed subscheme $B_\Sigma$ with support $|v|^{-1}(\Sigma)$ is a strict normal crossings divisor.
	Furthermore, $\mathfrak{m}\mathcal{O}_U = \mathcal{O}_U(-D)$ for an effective Cartier divisor $D$.
	The Weil divisors on $U$ are Cartier.
	Let $E_1,\ldots,E_n$ be the prime divisors of $U$ which are exceptional over $X$.
	By \Cref{lem:vanishing-strict}, these prime divisors lie in $\operatorname{Exc}(v) \subseteq |v|^{-1}(\Sigma)$.
	We write $\Delta = \sum_j \delta_j \Gamma_j$ with distinct prime divisors $\Gamma_j$ and $\delta_j > 0$.
	Then $\Delta_U = \sum_j \delta_j\Gamma_{j,U}$.
	The components of $B_\Sigma$ are among the $E_i$ and the $\Gamma_{j,U}$.
	Indeed, a component which is not exceptional over $X$ is the strict transform of a prime divisor $\Gamma$ of $X$ whose generic point lies in $\Sigma$.
	This point is a regular point of $X$ other than $x$.
	Hence, $\Gamma$ is a component of $\operatorname{Supp}(\Delta)$.

	Set $a_i := a(E_i,X,\Delta)$.
	Since $(X,\Delta)$ is klt, $a_i > -1$ for all $i$ and $\delta_j < 1$ for all $j$.
	By \Cref{def:pairs}\eqref{def:pairs-discrepancy},
	\begin{equation}
		\label{eq:klt-models-discrepancy}
		K_U + \Delta_U = v^\ast(K_X + \Delta) + \sum_i a_i E_i \sim_{\mathbb{Q}} \sum_i a_i E_i.
	\end{equation}
	It follows from \Cref{lem:klt-models-support} that the support of $D$ is the zero locus $|v|^{-1}(x)$ of $\mathfrak{m}\mathcal{O}_U$.
	This set is nonempty.
	The components of $D$ have center $\{x\}$.
	Since $\dim R \geq 2$, these components are exceptional over $X$.
	Set $d_i := \operatorname{coeff}_{E_i}(D)$.
	If the center of $E_i$ is $\{x\}$, then $d_i$ is a positive integer.
	Otherwise, $d_i = 0$.
	In particular, the set $P_x$ of indices $i$ with $d_i > 0$ is nonempty.

	The inverse image $C_U := U \times_X C$ is an effective Cartier divisor on $U$, and $\mathcal{O}_U(-C_U)$ is ample.
	See \cite[\href{https://stacks.math.columbia.edu/tag/02OS}{Tags 02OS}, \href{https://stacks.math.columbia.edu/tag/02NS}{02NS}, and \href{https://stacks.math.columbia.edu/tag/01VK}{01VK}]{StacksProject}.
	The support of $C_U$ lies in $|v|^{-1}(\Sigma)$.
	Hence,
	\begin{displaymath}
		C_U = \sum_i \alpha_i E_i + \sum_j n_j \Gamma_{j,U}
	\end{displaymath}
	with non-negative integers $\alpha_i$ and $n_j$.
	Set $\rho_0 := \max_{i \in P_x}(a_i + 1) > 0$.
	Choose an integer $N_0 \geq 1$ with
	\begin{displaymath}
		N_0 > \frac{(\rho_0 + 1)\alpha_i}{a_i + 1} \textrm{ for all } i \not\in P_x \quad\textrm{and}\quad N_0 > \frac{(\rho_0 + 1)n_j}{1 - \delta_j} \textrm{ for all } j.
	\end{displaymath}
	The invertible module $\mathcal{O}_U(-D) = \mathfrak{m}\mathcal{O}_U$ is generated by the images of generators of $\mathfrak{m}$.
	Hence, $\mathcal{O}_U(-N_0D - C_U)$ is ample \cite[\href{https://stacks.math.columbia.edu/tag/0890}{Tag 0890}]{StacksProject}.
	Consider the $\mathbb{Q}$-divisor
	\begin{displaymath}
		Q := D + \tfrac{1}{N_0}C_U = \sum_i f_iE_i + \sum_j \tfrac{n_j}{N_0}\Gamma_{j,U} \textrm{, where } f_i := d_i + \tfrac{\alpha_i}{N_0} \geq 0.
	\end{displaymath}
	Since $-N_0Q = -N_0D - C_U$, the divisor $-Q$ is $v$-ample.

	For $i \in P_x$, we have $f_i \geq d_i \geq 1$.
	Set $r_0 := \min_{i \in P_x}(a_i + 1)/f_i$.
	Then $0 < r_0 \leq \rho_0$.
	Choose a rational number $t > r_0$ such that $t < r_0 + 1/f_i$ and $tf_i \neq a_i + 1$ for all $i \in P_x$.
	In particular, $t < \rho_0 + 1$.
	Denote by $I$ the set of indices $i \in P_x$ with $tf_i > a_i + 1$.
	It is nonempty because it contains the indices at which the minimum $r_0$ is attained.
	For $i \in I$, set $b_i := tf_i - a_i - 1$.
	Then $b_i > 0$.
	Moreover, $b_i < 1$ because $t < r_0 + 1/f_i \leq (a_i + 2)/f_i$.
	For $i \not\in I$, we have $tf_i < a_i + 1$.
	Indeed, by the choice of $t$ and $I$, this holds for $i \in P_x$.
	If $i \not\in P_x$, then $d_i = 0$ and
	\begin{displaymath}
		tf_i = \frac{t\alpha_i}{N_0} \leq \frac{(\rho_0 + 1)\alpha_i}{N_0} < a_i + 1.
	\end{displaymath}
	Hence, we can choose rational numbers $b_i$ with $\max(0, tf_i - a_i) < b_i < 1$ for $i \not\in I$.
	Set $c_i := a_i + b_i - tf_i$.
	Then $c_i = -1$ for $i \in I$, and $c_i > 0$ for $i \not\in I$.
	The $\mathbb{Q}$-divisor
	\begin{displaymath}
		B^\prime := \Delta_U + \sum_j \frac{tn_j}{N_0}\Gamma_{j,U} + \sum_i b_iE_i
	\end{displaymath}
	is effective with support in $B_\Sigma$.
	Its coefficient along $\Gamma_{j,U}$ is
	\begin{displaymath}
		\delta_j + tn_j/N_0 \leq \delta_j + (\rho_0 + 1)n_j/N_0 < 1.
	\end{displaymath}
	Moreover, its coefficient along $E_i$ is $b_i < 1$.
	Hence, by \Cref{lem:vanishing-discrepancies}\eqref{lem:vanishing-discrepancies-snc}, $(U,B^\prime)$ is klt.
	Since $-tQ$ is $v$-ample, \Cref{thm:klt-models-lm}\eqref{thm:klt-models-lm-bertini} gives an effective $\mathbb{Q}$-divisor $A^\prime \sim_{\mathbb{Q}} -tQ$ such that $(U,B^\prime + A^\prime)$ is klt.
	Set $B := B^\prime + A^\prime$.
	By \eqref{eq:klt-models-discrepancy},
	\begin{equation}
		\label{eq:klt-models-boundary}
		K_U + B \sim_{\mathbb{Q}} \sum_i a_iE_i + \sum_j \frac{tn_j}{N_0}\Gamma_{j,U} + \sum_i b_iE_i - tQ = \sum_i c_iE_i.
	\end{equation}

	We apply \Cref{thm:klt-models-lm}\eqref{thm:klt-models-lm-mmp} to $(U,B)$.
	Denote by $W$, $\pi\colon W \to X$, and $\Theta$ the model $V_n$, the morphism $\rho_n$, and the divisor $B_n$ so obtained.
	Then $\pi$ is projective, $(W,\Theta)$ is klt, and $K_W + \Theta$ is $\pi$-nef.
	Moreover, every Weil divisor on $W$ is $\mathbb{Q}$-Cartier.
	Since $B$ is effective, its birational transform $\Theta$ is effective.
	This proves \eqref{thm:klt-extraction-klt}.
	Since birational transforms have the same center (see \Cref{rem:klt-models-center}), the prime divisors of $W$ exceptional over $X$ are the birational transforms of those $E_i$ which have one.
	Let $G$ be the birational transform of $\sum_i c_iE_i$ on $W$.
	By \eqref{eq:klt-models-boundary} and \Cref{lem:klt-models-transforms}\eqref{lem:klt-models-transforms-canonical}, $K_W + \Theta \sim_{\mathbb{Q}} G$.
	If two $\mathbb{Q}$-Cartier $\mathbb{Q}$-divisors are $\mathbb{Q}$-linearly equivalent, then the invertible modules of suitable common multiples are isomorphic.
	Hence, the two $\mathbb{Q}$-divisors have the same degree on every curve in a fiber of $\pi$.
	Thus, $G$ is $\pi$-nef.

	We claim that $-G$ is effective.
	By \Cref{thm:klt-models-lm}\eqref{thm:klt-models-lm-bpf}, there exists an integer $r \geq 1$ such that $r(K_W + \Theta)$ is Cartier and $\mathcal{L} := \mathcal{O}_W(r(K_W + \Theta))$ is generated by global sections.
	Replacing $r$ by a multiple, we may assume that
	\begin{displaymath}
		r(K_W + \Theta) - rG = \operatorname{div}_W(\varphi)
	\end{displaymath}
	for a nonzero $\varphi \in K$.
	Then multiplication by $\varphi$ is an isomorphism $\mathcal{L} \to \mathcal{O}_W(rG)$.
	Hence, $\mathcal{O}_W(rG)$ is generated by global sections.
	A nonzero global section of $\mathcal{O}_W(rG)$ is a nonzero $g \in K$ with $\operatorname{div}_W(g) + rG \geq 0$.
	For a prime divisor $\Gamma$ of $X$, the strict transform of $\Gamma$ is not a component of $G$.
	Hence, $\operatorname{ord}_\Gamma(g) \geq 0$.
	Thus, $g \in R$ (see \Cref{rem:vanishing-divisors}\eqref{rem:vanishing-divisors-regular}), and $\operatorname{ord}_F(g) \geq 0$ for every prime divisor $F$ of $W$.
	Since $\mathcal{O}_W(rG)$ is generated by global sections, every $F$ admits such a $g$ with $\operatorname{ord}_F(g) = -r\operatorname{coeff}_F(G)$.
	Hence, $-G$ is effective.

	Since $c_i > 0$ for $i \not\in I$, no $E_i$ with $i \not\in I$ has a birational transform on $W$.
	Let $E$ be the sum of the birational transforms on $W$ of those $E_i$ with $i \in I$ which have one.
	It is a reduced Weil divisor.
	Since $c_i = -1$ for $i \in I$, we have $G = -E$.
	Hence, $-E$ is $\pi$-nef and $K_W + \Theta \sim_{\mathbb{Q}} -E$.
	This proves \eqref{thm:klt-extraction-nef}.

	Next, we show that $E$ is nonzero.
	Suppose that $E = 0$.
	Then $K_W + \Theta \sim_{\mathbb{Q}} 0$.
	By \eqref{subsec:klt-models-conventions-dominate}, there exist a model $V$ and morphisms $p\colon V \to U$ and $q\colon V \to W$.
	Then, by \eqref{subsec:klt-models-conventions-canonical},
	\begin{displaymath}
		K_V = p^\ast(K_U + B) + \sum_F a(F,U,B)F = q^\ast(K_W + \Theta) + \sum_F a(F,W,\Theta)F,
	\end{displaymath}
	where the sums run over all prime divisors of $V$.
	Hence,
	\begin{displaymath}
		p^\ast(K_U + B) - q^\ast(K_W + \Theta) = \Lambda \textrm{, where } \Lambda := \sum_F (a(F,W,\Theta) - a(F,U,B))F.
	\end{displaymath}
	By \Cref{thm:klt-models-lm}\eqref{thm:klt-models-lm-mmp}, $a(F,U,B) \leq a(F,W,\Theta)$ for every $F$.
	Hence, $\Lambda \geq 0$.
	Set $\Xi := p^\ast(\sum_i c_iE_i) - \Lambda$.
	By \eqref{eq:klt-models-boundary}, $\Xi \sim_{\mathbb{Q}} q^\ast(K_W + \Theta) \sim_{\mathbb{Q}} 0$.
	Let $F$ be a prime divisor of $V$ which is not exceptional over $X$.
	Then $F$ is the strict transform of prime divisors $P_U$ of $U$ and $P_W$ of $W$ which are not exceptional over $X$.
	Moreover, $P_W$ is the birational transform of $P_U$.
	Hence, by \Cref{lem:vanishing-strict},
	\begin{displaymath}
		\operatorname{coeff}_F(p^\ast(\sum_i c_iE_i)) = \operatorname{coeff}_{P_U}(\sum_i c_iE_i) = 0.
	\end{displaymath}
	Furthermore,
	\begin{displaymath}
		a(F,U,B) = -\operatorname{coeff}_{P_U}(B) = -\operatorname{coeff}_{P_W}(\Theta) = a(F,W,\Theta).
	\end{displaymath}
	Thus, $\operatorname{coeff}_F(\Xi) = 0$.
	Hence, the pushforward of $\Xi$ to $X$ vanishes.
	By \Cref{lem:klt-models-push}\eqref{lem:klt-models-push-zero} applied to $V \to X$, we get $\Xi = 0$.
	Thus, $p^\ast(\sum_i c_iE_i) = \Lambda \geq 0$.
	However, for $l \in I$, the coefficient of $p^\ast(\sum_i c_iE_i)$ at $p^{-1}_\ast E_l$ is $c_l = -1$ (see \Cref{lem:vanishing-strict}).
	This is a contradiction.

	Since $I \subseteq P_x$, the components of $E$ have center $\{x\}$.
	Hence, $\operatorname{Supp}(E) \subseteq |\pi|^{-1}(x)$.
	Since $E$ is nonzero and $\mathbb{Q}$-Cartier and $-E$ is $\pi$-nef, \Cref{lem:klt-models-fiber} gives $\operatorname{Supp}(E) = |\pi|^{-1}(x)$.
	This proves \eqref{thm:klt-extraction-support}.

	It remains to prove the last claim.
	By \eqref{thm:klt-extraction-nef}, \Cref{thm:klt-weighted-chain}\eqref{thm:klt-weighted-chain-a} holds.
	Moreover, $-(K_W + \Theta + E) \sim_{\mathbb{Q}} 0$ has degree zero on every curve in a fiber of $\pi$.
	Hence, \Cref{thm:klt-weighted-chain}\eqref{thm:klt-weighted-chain-b} holds.
	Finally, \Cref{thm:klt-weighted-chain}\eqref{thm:klt-weighted-chain-c} holds for every $h$ because $E$ is reduced.
\end{proof}

\begin{remark}
	\label{rem:klt-models-xu}
	The construction in the proof of \Cref{thm:klt-extraction} is modeled on the first part of the proof of \cite[Lemma 1]{Xu:2014}.
	In loc.\ cit., a perturbation singles out one prime divisor with center $\{x\}$, and a minimal model program is run for a dlt pair.
	In \Cref{thm:klt-extraction}, the divisor $E$ may have several components, and the program is run for a klt pair.
	The second part of the proof in loc.\ cit.\ passes to a log canonical model on which the negative of the remaining prime divisor is ample over the base.
	This step is not needed here because it suffices for \Cref{thm:klt-weighted-chain} that $-E$ is $\pi$-nef.
\end{remark}

\begin{corollary}
	\label{cor:klt-local}
	Assume \Cref{setup:standing}.
	If $R$ is of klt type, then $R$ has property $(\textrm{EQ})$.
\end{corollary}

\begin{proof}
	Let $\Delta$ be an effective $\mathbb{Q}$-divisor on $X$ such that $(X,\Delta)$ is a klt pair.
	Choose $\pi\colon W \to X$, $\Theta$, and $E$ as in \Cref{thm:klt-extraction}.
	The scheme $W$ is excellent (see \Cref{rem:klt-models-model}).
	Define $\Sigma \subseteq W$ to be the union of the non-regular locus of $W$ and of $|\pi|^{-1}(x)$.
	It is a nowhere dense closed subset.
	By \Cref{thm:resolution}\eqref{thm:resolution-log}, there exists a projective birational morphism $h\colon Y \to W$ with $Y$ regular such that $|h|^{-1}(\Sigma)$ is the support of a strict normal crossings divisor.
	It follows from \Cref{lem:klt-models-support} that $\operatorname{Supp}(h^\ast E) = |h|^{-1}(|\pi|^{-1}(x)) \subseteq |h|^{-1}(\Sigma)$.
	Hence, the hypotheses of \Cref{thm:klt-weighted-chain} hold for $\pi$, $\Theta$, $E$, and $h$.
	Thus, $R$ has property $(\textrm{EQ})$.
\end{proof}

%%%%%%%%%%%%%%%%%%%%%%%%%%%%%%%%%%%%%
\section{Algebraic spaces}
\label{sec:algebraic-spaces}
%%%%%%%%%%%%%%%%%%%%%%%%%%%%%%%%%%%%%

\begin{reminder}
	\label{remind:spaces-local}
	Let $X$ be a Noetherian algebraic space.
	Pick $x \in |X|$ and a geometric point $\overline{x}$ of $X$ lying over $x$.
	Consider an \'{e}tale morphism $U \to X$ from a scheme and a point $u \in U$ over $x$.
	By \Cref{lem:preliminaries-etale-local-ring}\eqref{lem:preliminaries-etale-local-ring-completion}, the completion $\widehat{\mathcal{O}_{X,\overline{x}}}$ of the \'{e}tale local ring is a complete Noetherian local ring.
	Up to isomorphism, it depends only on $x$.
	Moreover, $\mathcal{O}_{U,u} \to \widehat{\mathcal{O}_{X,\overline{x}}}$ is a flat local homomorphism whose closed fiber is the residue field of $\widehat{\mathcal{O}_{X,\overline{x}}}$.
	Hence, $X$ is regular at $x$ if, and only if, $\widehat{\mathcal{O}_{X,\overline{x}}}$ is.
	See \cite[\href{https://stacks.math.columbia.edu/tag/00OF}{Tags 00OF} and \href{https://stacks.math.columbia.edu/tag/031E}{031E}]{StacksProject}.
	If $X$ is over $\mathbb{Q}$, then $\widehat{\mathcal{O}_{X,\overline{x}}}$ is an excellent $\mathbb{Q}$-algebra with a dualizing complex \cite[\href{https://stacks.math.columbia.edu/tag/07QW}{Tags 07QW} and \href{https://stacks.math.columbia.edu/tag/0BFR}{0BFR}]{StacksProject}.
	Thus, if $\widehat{\mathcal{O}_{X,\overline{x}}}$ is normal, then \Cref{def:pairs} applies to its spectrum.
\end{reminder}

\begin{definition}
	\label{def:spaces-classes}
	Let $X$ be a Noetherian algebraic space over $\mathbb{Q}$.
	Pick $x \in |X|$ and a geometric point $\overline{x}$ of $X$ lying over $x$.
	We say that $X$ is \textbf{of klt type at $x$} if $\widehat{\mathcal{O}_{X,\overline{x}}}$ is normal and of klt type.
\end{definition}

\begin{proposition}
	\label{prop:klt-type-local}
	Let $R$ be a complete Noetherian local $\mathbb{Q}$-algebra with closed point $x$.
	Suppose that $R$ is normal and of klt type.
	Then $R$ has property $(\textrm{EQ})$, i.e.\ $\Phi^{\{x\}}_g$ is an equivalence for every proper morphism $g\colon Y \to \operatorname{Spec}(R)$ from a regular Noetherian algebraic space $Y$ with $\mathcal{O}_{\operatorname{Spec}(R)} \cong \mathbf{R}g_\ast\mathcal{O}_Y$.
\end{proposition}

\begin{proof}
	By \Cref{def:ff-supported}, we may assume that there exists a proper morphism $g\colon Y \to \operatorname{Spec}(R)$ with $Y$ a regular Noetherian algebraic space and $\mathcal{O}_{\operatorname{Spec}(R)} \cong \mathbf{R}g_\ast\mathcal{O}_Y$.
	It follows from \Cref{cor:rational-forced} that $R$ is a normal domain with rational singularities.
	If $\dim R \leq 1$, then $R$ is a field or a discrete valuation ring \cite[\href{https://stacks.math.columbia.edu/tag/00PD}{Tag 00PD}]{StacksProject}.
	Hence, $R$ is regular.
	Thus, by \Cref{prop:local-reduction}\eqref{prop:local-reduction-regular}, it has property $(\textrm{EQ})$.
	If $\dim R \geq 2$, then $R$ satisfies \Cref{setup:standing}.
	Consequently, by \Cref{cor:klt-local}, $R$ has property $(\textrm{EQ})$.
\end{proof}

\begin{lemma}
	\label{lem:index-eq}
	Let $(A,\mathfrak{m},k)$ be a Noetherian local ring such that $\widehat{A}$ has property $(\textrm{EQ})$.
	Consider a proper morphism $g\colon Y \to \operatorname{Spec}(A)$ such that $Y$ is a regular Noetherian algebraic space and $g$ satisfies $\mathcal{O}_{\operatorname{Spec}(A)} \cong \mathbf{R}g_\ast\mathcal{O}_Y$.
	Then $d(Y \times_{\operatorname{Spec}(A)} \operatorname{Spec}(k)) = 1$.
\end{lemma}

\begin{proof}
	By \Cref{remind:completion-completion}, $\widehat{A}$ is a Noetherian local ring with maximal ideal $\mathfrak{m}\widehat{A}$ and residue field $k$, and $A \to \widehat{A}$ is flat.
	Denote by $\widehat{s}$ the closed point of $\operatorname{Spec}(\widehat{A})$ and by
	\begin{displaymath}
		p\colon Y \times_{\operatorname{Spec}(A)} \operatorname{Spec}(\widehat{A}) \to \operatorname{Spec}(\widehat{A})
	\end{displaymath}
	the projection.
	By \Cref{lem:completion-flat-local}\eqref{lem:completion-flat-local-proper}, $p$ is a proper morphism of Noetherian algebraic spaces which satisfies the condition of \Cref{def:unit-condition}.
	By \Cref{lem:regular-completion}, its source is regular.
	Since $\widehat{A}$ has property $(\textrm{EQ})$, $\Phi^{\{\widehat{s}\}}_p$ is an equivalence (see \Cref{def:ff-supported}), and in particular, essentially surjective.
	The residue field $k = \widehat{A}/\mathfrak{m}\widehat{A}$ is an object of $D^b_{\operatorname{coh},\{\widehat{s}\}}(\operatorname{Spec}(\widehat{A}))$ (see \Cref{lem:sites-affine}\eqref{lem:sites-affine-coherent} and \eqref{lem:sites-affine-support}).
	Hence, there exists an object $B$ of $D^b_{\operatorname{coh},|p|^{-1}(\{\widehat{s}\})}(Y \times_{\operatorname{Spec}(A)} \operatorname{Spec}(\widehat{A}))$ with $\mathbf{R}p_\ast B \cong k$.
	By \Cref{lem:sites-affine}\eqref{lem:sites-affine-global}, $\mathbf{R}\Gamma(Y \times_{\operatorname{Spec}(A)} \operatorname{Spec}(\widehat{A}), B) \cong k$ in $D(\widehat{A})$.
	Thus, by \Cref{lem:length},
	\begin{displaymath}
		d((Y \times_{\operatorname{Spec}(A)} \operatorname{Spec}(\widehat{A})) \times_{\operatorname{Spec}(\widehat{A})} \operatorname{Spec}(k)) = 1.
	\end{displaymath}
	The composite $\operatorname{Spec}(k) \to \operatorname{Spec}(\widehat{A}) \to \operatorname{Spec}(A)$ is the inclusion of the closed point of $\operatorname{Spec}(A)$.
	Hence, by the transitivity of fiber products, the fiber of $p$ over $\widehat{s}$ is isomorphic to $Y \times_{\operatorname{Spec}(A)} \operatorname{Spec}(k)$ over $k$.
	Consequently, $d(Y \times_{\operatorname{Spec}(A)} \operatorname{Spec}(k)) = 1$.
\end{proof}

\begin{lemma}
	\label{lem:klt-localize}
	Let $A$ be a Noetherian local $\mathbb{Q}$-algebra.
	Denote by $\widehat{(\widehat{A})^{\textrm{sh}}}$ the completion of the strict Henselization of $\widehat{A}$ with respect to a separable closure of the residue field (see \Cref{lem:sh-completion}).
	Then the following hold:
	\begin{enumerate}[label=(\arabic*), ref=\arabic*]
		\item\label{lem:klt-localize-klt}
		Suppose that $A$ is excellent and normal, has a dualizing complex, and is of klt type.
		Then $\widehat{(\widehat{A})^{\textrm{sh}}}$ is normal and of klt type.
		\item\label{lem:klt-localize-pair}
		Let $U$ be a normal excellent Noetherian scheme over $\mathbb{Q}$ with a dualizing complex.
		Suppose that there exists an effective $\mathbb{Q}$-divisor $\Delta_U$ on $U$ such that $(U,\Delta_U)$ is a klt pair.
		If $A = \mathcal{O}_{U,u}$ for a point $u \in U$, then $A$ is excellent and normal, has a dualizing complex, and is of klt type.
	\end{enumerate}
	In the situation of \eqref{lem:klt-localize-klt}, $\widehat{(\widehat{A})^{\textrm{sh}}}$ has property $(\textrm{EQ})$ and $A$ has property $(\textrm{FF})$.
\end{lemma}

\begin{proof}
	\hfill
	\begin{enumerate}[label=(\arabic*), ref=\arabic*]
		\item
		Since $A$ is of klt type, there exists an effective $\mathbb{Q}$-divisor $\Delta$ on $\operatorname{Spec}(A)$ such that $(\operatorname{Spec}(A),\Delta)$ is a klt pair.
		By \Cref{lem:regular-klt}\eqref{lem:regular-klt-cases}, the homomorphism $A \to \widehat{(\widehat{A})^{\textrm{sh}}}$ is a regular local homomorphism to an excellent Noetherian local ring.
		Hence, by \Cref{lem:regular-klt}\eqref{lem:regular-klt-base-change}, $\widehat{(\widehat{A})^{\textrm{sh}}}$ has a dualizing complex.
		By \Cref{lem:regular-klt}\eqref{lem:regular-klt-pair}, it is normal, and its spectrum with the pullback of $\Delta$ is a klt pair.
		\item
		Let $\operatorname{Spec}(B) \subseteq U$ be an affine open neighborhood of $u$.
		The ring $B$ is excellent \cite[\href{https://stacks.math.columbia.edu/tag/0HAB}{Tag 0HAB}]{StacksProject}.
		Hence, its localization $\mathcal{O}_{U,u}$ is excellent \cite[\href{https://stacks.math.columbia.edu/tag/07QU}{Tag 07QU}]{StacksProject}.
		Since $U$ is normal, $\mathcal{O}_{U,u}$ is normal.
		Denote by $c\colon \operatorname{Spec}(\mathcal{O}_{U,u}) \to U$ the canonical morphism.
		Pick a dualizing complex $\omega^\bullet_U$ on $U$.
		By \cite[\href{https://stacks.math.columbia.edu/tag/0A86}{Tags 0A86} and \href{https://stacks.math.columbia.edu/tag/0A87}{0A87}]{StacksProject}, the restriction of $\omega^\bullet_U$ to $\operatorname{Spec}(B)$ is associated with a dualizing complex of $B$.
		Thus, $\mathbf{L}c^\ast\omega^\bullet_U$ is a dualizing complex \cite[\href{https://stacks.math.columbia.edu/tag/0A7G}{Tag 0A7G}]{StacksProject}.
		The morphism $c$ is flat.
		The nonempty fibers of $c$ are spectra of residue fields of $U$.
		Hence, $c$ is a regular morphism.
		By \Cref{lem:vanishing-klt-base-change}, the pair $(\operatorname{Spec}(\mathcal{O}_{U,u}),c^\ast\Delta_U)$ is klt.
	\end{enumerate}
	By \Cref{lem:sh-completion}\eqref{lem:sh-completion-iso}, $\widehat{(\widehat{A})^{\textrm{sh}}}$ is a complete Noetherian local $\mathbb{Q}$-algebra.
	In the situation of \eqref{lem:klt-localize-klt}, \Cref{prop:klt-type-local} shows that it has property $(\textrm{EQ})$.
	Hence, it has property $(\textrm{FF})$.
	Consequently, by \Cref{prop:local-reduction}\eqref{prop:local-reduction-complete}, $A$ has property $(\textrm{FF})$.
\end{proof}

\begin{proposition}
	\label{prop:klt-descent}
	Let $R$ be a complete Noetherian local $\mathbb{Q}$-algebra.
	Consider a regular local homomorphism $R \to R^\prime$ to an excellent Noetherian local ring (e.g.\ the completion of the strict Henselization of $R$ with respect to a separable closure of the residue field).
	Suppose that $R^\prime$ is normal, has a dualizing complex, and is of klt type.
	Then $R$ is normal and of klt type.
\end{proposition}

\begin{proof}
	The ring $R$ is excellent and has a dualizing complex \cite[\href{https://stacks.math.columbia.edu/tag/07QW}{Tags 07QW} and \href{https://stacks.math.columbia.edu/tag/0BFR}{0BFR}]{StacksProject}.
	Since $R$ is complete, $R \to \widehat{R}$ is an isomorphism.
	Hence, by \Cref{lem:regular-klt}\eqref{lem:regular-klt-cases}, the homomorphism of the example is regular.
	The flat local homomorphism $R \to R^\prime$ is faithfully flat \cite[\href{https://stacks.math.columbia.edu/tag/00HR}{Tag 00HR}]{StacksProject}.
	Hence, $R$ is normal \cite[\href{https://stacks.math.columbia.edu/tag/033G}{Tag 033G}]{StacksProject}.
	If $\dim R \leq 1$, then $R$ is a field or a discrete valuation ring \cite[\href{https://stacks.math.columbia.edu/tag/00PD}{Tag 00PD}]{StacksProject}.
	In this case, $R$ is regular, and the Weil divisors on $\operatorname{Spec}(R)$ are Cartier.
	Thus, by \Cref{lem:vanishing-discrepancies}\eqref{lem:vanishing-discrepancies-snc}, $(\operatorname{Spec}(R),0)$ is a klt pair.
	Suppose from now on that $\dim R \geq 2$.

	Denote by $p\colon \operatorname{Spec}(R^\prime) \to \operatorname{Spec}(R)$ the morphism induced by $R \to R^\prime$.
	It is regular and surjective \cite[\href{https://stacks.math.columbia.edu/tag/00HQ}{Tag 00HQ}]{StacksProject}.
	Pick an effective $\mathbb{Q}$-divisor $\Delta^\prime$ on $\operatorname{Spec}(R^\prime)$ such that $(\operatorname{Spec}(R^\prime),\Delta^\prime)$ is a klt pair.
	By \Cref{thm:murayama}\eqref{thm:murayama-rational}, $R^\prime$ has rational singularities.
	Let $h_0\colon Y_0 \to \operatorname{Spec}(R)$ be a proper birational morphism with $Y_0$ a regular scheme (see \Cref{thm:resolution}\eqref{thm:resolution-resolve}).
	The projection $Y_0 \times_{\operatorname{Spec}(R)} \operatorname{Spec}(R^\prime) \to \operatorname{Spec}(R^\prime)$ is proper and birational (see \Cref{lem:birational-basic}\eqref{lem:birational-basic-flat}).
	Its source is regular (see \Cref{remind:vanishing-regular}).
	By \Cref{prop:rational-well-defined}\eqref{prop:rational-well-defined-indep}, the unit of this projection is an isomorphism.
	Hence, so is the unit of $h_0$ (see \Cref{lem:unit-permanence}\eqref{lem:unit-permanence-flat}).
	Thus, $R$ has rational singularities and satisfies \Cref{setup:standing}.
	We use the notation of \Cref{setup:standing} and \Cref{not:klt-models-standing}.

	We first describe an equation of a multiple of $K_{\operatorname{Spec}(R^\prime)} + \Delta^\prime$.
	By \Cref{lem:regular-klt}\eqref{lem:regular-klt-base-change}, $\mathbf{L}p^\ast\omega^\bullet_X$ is a dualizing complex on $\operatorname{Spec}(R^\prime)$.
	Let $K_{\operatorname{Spec}(R^\prime)}$ be the canonical divisor associated with it and the pullback of $s$.
	By \Cref{rem:vanishing-pairs-choices}, $(\operatorname{Spec}(R^\prime),\Delta^\prime)$ is a klt pair for this choice.
	Moreover, by \Cref{lem:vanishing-canonical-base-change}\eqref{lem:vanishing-canonical-base-change-base}, we have $K_{\operatorname{Spec}(R^\prime)} = p^\ast K_X$.
	The only open neighborhood of the closed point of $\operatorname{Spec}(R^\prime)$ is $\operatorname{Spec}(R^\prime)$.
	Hence, there exist an integer $m \geq 1$ and a nonzero element $\varphi$ of the fraction field of $R^\prime$ with
	\begin{displaymath}
		m(K_{\operatorname{Spec}(R^\prime)} + \Delta^\prime) = \operatorname{div}(\varphi).
	\end{displaymath}
	Set $M := \Gamma(X,\mathcal{O}_X(-mK_X))$.
	Since $\Delta^\prime$ is effective, we have
	\begin{displaymath}
		\operatorname{div}(\varphi) + p^\ast(-mK_X) = m\Delta^\prime \geq 0.
	\end{displaymath}
	Hence, $\varphi$ is a global section of $\mathcal{O}_{\operatorname{Spec}(R^\prime)}(p^\ast(-mK_X))$.
	By \Cref{lem:vanishing-divisorial-base-change}\eqref{lem:vanishing-divisorial-base-change-regular}, we can write $\varphi = \sum_j a_jg_j$ as a finite sum with $a_j \in R^\prime$ and nonzero $g_j \in M$.

	Next, we choose a model of $X$.
	By \Cref{lem:vanishing-divisorial-base-change}\eqref{lem:vanishing-divisorial-base-change-finite}, $M$ is a nonzero finite $R$-submodule of $K$.
	Hence, there exists a nonzero $c \in R$ such that $\mathfrak{a} := cM$ is a nonzero ideal of $R$.
	Let $\Sigma \subseteq X$ be the union of the non-regular locus of $X$, of $\operatorname{Supp}(K_X)$, and of the zero loci of $\mathfrak{a}$ and $c$.
	Since $R$ is excellent, the non-regular locus of $X$ is closed \cite[\href{https://stacks.math.columbia.edu/tag/07QT}{Tags 07QT} and \href{https://stacks.math.columbia.edu/tag/07P7}{07P7}]{StacksProject}.
	Moreover, $\mathfrak{a}$ and $c$ are nonzero.
	Hence, $\Sigma$ is a nowhere dense closed subset of the integral scheme $X$.
	We apply \Cref{lem:klt-models-resolution} to $X$, $\Sigma$, and $\mathfrak{a}$.
	This gives a closed subscheme $C \subseteq X$ with support in $\Sigma$ such that the blow-up $h\colon Y \to X$ along $C$ has the following properties:
	The scheme $Y$ is a regular model, and $h$ is projective and an isomorphism over $X \setminus \Sigma$.
	Moreover, the reduced closed subscheme $D_\Sigma$ of $Y$ with support $|h|^{-1}(\Sigma)$ is a strict normal crossings divisor.
	Furthermore, $\mathfrak{a}\mathcal{O}_Y = \mathcal{O}_Y(-G)$ for an effective Cartier divisor $G$ (see \Cref{subsubsec:conventions-ideals-of-base}).
	Set $M_Y := G - \operatorname{div}_Y(c)$.
	Then $\mathcal{O}_Y(-M_Y) = c^{-1}\mathfrak{a}\mathcal{O}_Y$ is the submodule of the constant sheaf $K$ generated by $M$.
	In particular, it is generated by global sections, and
	\begin{equation}
		\label{eq:klt-descent-order}
		\operatorname{ord}_F(g) \geq \operatorname{coeff}_F(M_Y)
	\end{equation}
	for every nonzero $g \in M$ and every prime divisor $F$ of $Y$.

	We claim that the supports of $M_Y$ and $K_Y$ lie in $|h|^{-1}(\Sigma)$.
	A local equation of $G$ generates $\mathfrak{a}\mathcal{O}_Y$.
	Hence, by \Cref{lem:klt-models-support}, the support of $G$ is the inverse image of the zero locus of $\mathfrak{a}$.
	Similarly, the support of $\operatorname{div}_Y(c) = h^\ast\operatorname{div}_X(c)$ is the inverse image of the zero locus of $c$.
	This proves the claim for $M_Y$.
	Since $h$ is an isomorphism over $X \setminus \Sigma$, the $h$-exceptional prime divisors lie in $|h|^{-1}(\Sigma)$ (see \Cref{lem:vanishing-strict}).
	A strict transform in the support of $K_Y$ is the strict transform of a component of $K_X$ (see \Cref{def:pairs}\eqref{def:pairs-canonical}).
	This proves the claim for $K_Y$.

	Set $B_Y := \frac{1}{m}M_Y - K_Y$.
	Let $P$ be a prime divisor of $X$.
	By \Cref{lem:vanishing-strict}, $h$ induces an isomorphism of the local rings at the generic points of $P$ and $h^{-1}_\ast P$.
	Hence, by \Cref{lem:vanishing-divisorial-base-change}\eqref{lem:vanishing-divisorial-base-change-stalk} for $-mK_X$,
	\begin{displaymath}
		\operatorname{coeff}_{h^{-1}_\ast P}(M_Y) = m\operatorname{coeff}_P(K_X).
	\end{displaymath}
	Moreover, $\operatorname{coeff}_{h^{-1}_\ast P}(K_Y) = \operatorname{coeff}_P(K_X)$ (see \Cref{def:pairs}\eqref{def:pairs-canonical}).
	Consequently, $B_Y$ has support in $|h|^{-1}(\Sigma)$ and coefficient zero at every strict transform.

	We claim that the coefficients of $B_Y$ are $< 1$.
	Denote by
	\begin{displaymath}
		p^\prime\colon Y \times_X \operatorname{Spec}(R^\prime) \to Y \textrm{ and } h^\prime\colon Y \times_X \operatorname{Spec}(R^\prime) \to \operatorname{Spec}(R^\prime)
	\end{displaymath}
	the projections.
	By \Cref{lem:vanishing-canonical-base-change}\eqref{lem:vanishing-canonical-base-change-model}, $Y \times_X \operatorname{Spec}(R^\prime)$ is regular, and $h^\prime$ is proper and birational.
	Moreover, the canonical divisor of $Y \times_X \operatorname{Spec}(R^\prime)$ defined through $h^\prime$ is $(p^\prime)^\ast K_Y$.
	Since $(\operatorname{Spec}(R^\prime),\Delta^\prime)$ is klt, the coefficients of the $\mathbb{Q}$-divisor
	\begin{displaymath}
		(p^\prime)^\ast K_Y - (h^\prime)^\ast(K_{\operatorname{Spec}(R^\prime)} + \Delta^\prime) = (p^\prime)^\ast K_Y - \frac{1}{m}\operatorname{div}((h^\prime)^\ast\varphi)
	\end{displaymath}
	are $> -1$ (see \Cref{def:pairs}\eqref{def:pairs-discrepancy} and \eqref{def:pairs-singularities}).
	Let $F$ be a prime divisor of $Y$ with generic point $\xi$.
	Since $h$ is of finite type, $p^\prime$ is regular (see \Cref{remind:vanishing-regular}).
	It is surjective because $p$ is.
	By \Cref{rem:vanishing-regular-pullback}, there exists a prime divisor $F^\prime$ of $Y \times_X \operatorname{Spec}(R^\prime)$ whose generic point $\xi^\prime$ lies over $\xi$.
	Moreover, a uniformizer $t$ of $\mathcal{O}_{Y,\xi}$ is a uniformizer of the local ring at $\xi^\prime$.
	Hence,
	\begin{displaymath}
		\operatorname{coeff}_{F^\prime}((p^\prime)^\ast K_Y) = \operatorname{coeff}_F(K_Y).
	\end{displaymath}
	By \eqref{eq:klt-descent-order}, the $g_j$ lie in $t^{\operatorname{coeff}_F(M_Y)}\mathcal{O}_{Y,\xi}$.
	Since $h \circ p^\prime = p \circ h^\prime$, we have
	\begin{displaymath}
		(h^\prime)^\ast\varphi = \sum_j (h^\prime)^\ast(a_j) \cdot (p^\prime)^\ast(g_j).
	\end{displaymath}
	The functions $(h^\prime)^\ast(a_j)$ are regular.
	Thus, $\operatorname{ord}_{F^\prime}((h^\prime)^\ast\varphi) \geq \operatorname{coeff}_F(M_Y)$.
	It follows that
	\begin{displaymath}
		-1 < \operatorname{coeff}_F(K_Y) - \frac{1}{m}\operatorname{ord}_{F^\prime}((h^\prime)^\ast\varphi) \leq \operatorname{coeff}_F(K_Y) - \frac{1}{m}\operatorname{coeff}_F(M_Y) = -\operatorname{coeff}_F(B_Y).
	\end{displaymath}
	This proves the claim.

	We now perturb $B_Y$.
	The inverse image $C_Y := Y \times_X C$ is an effective Cartier divisor on $Y$ with support in $|h|^{-1}(\Sigma)$, and $\mathcal{O}_Y(-C_Y)$ is ample.
	See \cite[\href{https://stacks.math.columbia.edu/tag/02OS}{Tags 02OS}, \href{https://stacks.math.columbia.edu/tag/02NS}{02NS}, and \href{https://stacks.math.columbia.edu/tag/01VK}{01VK}]{StacksProject}.
	Choose an integer $N \geq 1$ such that the coefficients of $B := B_Y + \frac{1}{N}C_Y$ are $< 1$.
	Write $B = B^+ - B^-$ with effective $\mathbb{Q}$-divisors $B^+$ and $B^-$ without common components.
	Then $B^+$ has support in $D_\Sigma$ and coefficients $< 1$.
	By \Cref{rem:vanishing-divisors}\eqref{rem:vanishing-divisors-snc}, it has strict normal crossings support.
	Since $Y$ is regular, the Weil divisors on $Y$ are Cartier \cite[\href{https://stacks.math.columbia.edu/tag/0AG0}{Tags 0AG0} and \href{https://stacks.math.columbia.edu/tag/0AGA}{0AGA}]{StacksProject}.
	Hence, by \Cref{lem:vanishing-discrepancies}\eqref{lem:vanishing-discrepancies-snc}, $(Y,B^+)$ is a klt pair.
	Set $A := -\frac{1}{m}M_Y - \frac{1}{N}C_Y$.
	The invertible module
	\begin{displaymath}
		\mathcal{O}_Y(mNA) \cong \mathcal{O}_Y(-M_Y)^{\otimes N} \otimes \mathcal{O}_Y(-C_Y)^{\otimes m}
	\end{displaymath}
	is ample because $\mathcal{O}_Y(-M_Y)$ is generated by global sections \cite[\href{https://stacks.math.columbia.edu/tag/01PT}{Tags 01PT} and \href{https://stacks.math.columbia.edu/tag/0890}{0890}]{StacksProject}.
	Hence, $A$ is $h$-ample (see \Cref{def:klt-models-divisors}).
	By \Cref{thm:klt-models-lm}\eqref{thm:klt-models-lm-bertini}, there exists an effective $\mathbb{Q}$-divisor $A^\prime \sim_{\mathbb{Q}} A$ on $Y$ such that $(Y,B^+ + A^\prime)$ is klt.

	Finally, we construct a boundary on $X$.
	By definition, $K_Y + B + A = 0$.
	Hence, there exist an integer $r \geq 1$ and a nonzero $\theta \in K$ with
	\begin{displaymath}
		r(K_Y + B + A^\prime) = r(A^\prime - A) = \operatorname{div}_Y(\theta).
	\end{displaymath}
	Set $\Delta := h_\ast(B + A^\prime)$ (see \Cref{not:klt-models-push}).
	Since $B_Y$ has coefficient zero at every strict transform, $\Delta = \frac{1}{N}h_\ast C_Y + h_\ast A^\prime$ is effective.
	By \Cref{lem:klt-models-push}\eqref{lem:klt-models-push-push}, $r(K_X + \Delta) = \operatorname{div}_X(\theta)$.
	Hence, $(X,\Delta)$ is a pair.
	Moreover, by \Cref{def:vanishing-divisors}\eqref{def:vanishing-divisors-cartier}, $h^\ast(K_X + \Delta) = K_Y + B + A^\prime$.
	Let $\psi\colon Y_1 \to Y$ be a proper birational morphism with $Y_1$ normal.
	By \Cref{rem:klt-models-model}\eqref{subsec:klt-models-conventions-canonical},
	\begin{displaymath}
		\sum_F (a(F,Y,B + A^\prime) - a(F,Y,B^+ + A^\prime))F = \psi^\ast B^- \geq 0,
	\end{displaymath}
	where the sum runs over all prime divisors $F$ of $Y_1$.
	Since $(Y,B^+ + A^\prime)$ is klt, it follows that
	\begin{displaymath}
		a(F,Y,B + A^\prime) \geq a(F,Y,B^+ + A^\prime) > -1
	\end{displaymath}
	for every such $F$.
	Consequently, by \Cref{lem:vanishing-discrepancies}\eqref{lem:vanishing-discrepancies-one}, $(X,\Delta)$ is klt.
\end{proof}

\begin{remark}
	\label{rem:klt-descent-literature}
	The proof of \Cref{prop:klt-descent} adapts the construction of compatible boundaries for varieties over an algebraically closed field of characteristic zero in \cite[Theorem 5.4 and Proposition 7.2]{deFernex/Hacon:2009}.
	By \cite[Proposition 4.1]{Braun/Greb/Langlois/Moraga:2024}, a normal quasi-projective variety over an algebraically closed field of characteristic zero which is \'{e}tale locally of klt type is of klt type.
	Since faithfully flat ring homomorphisms are pure \cite[\href{https://stacks.math.columbia.edu/tag/05CK}{Tag 05CK}]{StacksProject}, a theorem of Lyu \cite[Appendix A, Theorem A.1(1)]{Zhuang:2024} also gives \Cref{prop:klt-descent}.
	For completions of local rings, see also \cite[Appendix A, Theorem A.3(1)]{Zhuang:2024}.
	The numbering in these citations is that of the versions \href{https://arxiv.org/abs/0805.1767v2}{arXiv:0805.1767v2}, \href{https://arxiv.org/abs/2111.02812v3}{arXiv:2111.02812v3}, and \href{https://arxiv.org/abs/2208.12418v3}{arXiv:2208.12418v3}.
\end{remark}

\begin{theorem}
	\label{thm:spaces-main}
	Let $X$ be a Noetherian algebraic space.
	Consider a proper morphism $f\colon Y \to X$ with $Y$ a regular Noetherian algebraic space and $\mathcal{O}_X \cong \mathbf{R}f_\ast\mathcal{O}_Y$.
	Suppose that $Z \subseteq |X|$ is a closed subset.
	Assume further that, for every point $x \in Z$ at which $X$ is not regular, $\widehat{\mathcal{O}_{X,\overline{x}}}$ has property $(\textrm{FF})$ for some, equivalently every, geometric point $\overline{x}$ lying over $x$.
	Then $\Phi^Z_f$ is fully faithful with dense image.
	Moreover, if $d(Y \times_X \operatorname{Spec}(\kappa(x))) = 1$ for every $x \in Z$ (e.g.\ if every $x \in Z$ satisfies one of the conditions of \Cref{prop:index-tests}), then $\Phi^Z_f$ is an equivalence.
\end{theorem}

\begin{proof}
	Let $x \in Z$ be a point at which $X$ is not regular and $\overline{x}$ be a geometric point lying over $x$.
	Pick a surjective \'{e}tale morphism $U \to X$ from a scheme and a point $u \in U$ over $x$.
	By \Cref{lem:preliminaries-etale-local-ring}\eqref{lem:preliminaries-etale-local-ring-completion}, $\widehat{(\widehat{\mathcal{O}_{U,u}})^{\textrm{sh}}}$ is isomorphic to $\widehat{\mathcal{O}_{X,\overline{x}}}$.
	Hence, it has property $(\textrm{FF})$.
	Thus, \Cref{thm:global-from-complete} applies.
\end{proof}

\begin{theorem}
	\label{thm:spaces-classes}
	Let $X$ be a Noetherian algebraic space over $\mathbb{Q}$.
	Consider a proper morphism $f\colon Y \to X$ with $Y$ a regular Noetherian algebraic space and $\mathcal{O}_X \cong \mathbf{R}f_\ast\mathcal{O}_Y$.
	Suppose that $Z \subseteq |X|$ is a closed subset.
	Assume further that $X$ is of klt type at every point $x \in Z$ at which $X$ is not regular.
	Then $d(Y \times_X \operatorname{Spec}(\kappa(x))) = 1$ for every $x \in Z$.
	Moreover, $\Phi^Z_f$ is an equivalence.
\end{theorem}

\begin{proof}
	By \Cref{remind:spaces-local}, \Cref{def:spaces-classes}, and \Cref{prop:klt-type-local}, $\widehat{\mathcal{O}_{X,\overline{x}}}$ has property $(\textrm{EQ})$ for every point $x \in Z$ at which $X$ is not regular and every geometric point $\overline{x}$ lying over $x$.
	In particular, it has property $(\textrm{FF})$.
	Hence, by \Cref{thm:spaces-main}, it suffices to show that $d(Y \times_X \operatorname{Spec}(\kappa(x))) = 1$ for every $x \in Z$.

	Let $x \in Z$.
	Choose an affine scheme $U$, an \'{e}tale morphism $U \to X$, and a point $u \in U$ over $x$ such that $\kappa(x) \to \kappa(u)$ is an isomorphism \cite[\href{https://stacks.math.columbia.edu/tag/0BBP}{Tag 0BBP}]{StacksProject}.
	By \Cref{lem:sites-local}\eqref{lem:sites-local-affine}, $U$ is Noetherian.
	Denote by
	\begin{displaymath}
		p\colon Y \times_X \operatorname{Spec}(\mathcal{O}_{U,u}) \to \operatorname{Spec}(\mathcal{O}_{U,u})
	\end{displaymath}
	the projection.
	The composite $\operatorname{Spec}(\mathcal{O}_{U,u}) \to U \to X$ is flat.
	Hence, by \Cref{lem:preliminaries-flat-base-change}\eqref{lem:preliminaries-flat-base-change-proper}, $p$ is a proper morphism of Noetherian algebraic spaces which satisfies the condition of \Cref{def:unit-condition}.
	By \Cref{lem:preliminaries-flat-base-change}\eqref{lem:preliminaries-flat-base-change-proper}, $Y \times_X U$ is Noetherian.
	It is \'{e}tale over $Y$, and hence, regular.
	The regularity claim of \Cref{lem:birational-basic}\eqref{lem:birational-basic-restrict} holds for every morphism from a Noetherian algebraic space to a Noetherian scheme.
	Applied to the projection $Y \times_X U \to U$, it shows that $Y \times_X \operatorname{Spec}(\mathcal{O}_{U,u})$ is regular.
	By \cite[\href{https://stacks.math.columbia.edu/tag/0EMX}{Tag 0EMX}]{StacksProject}, the composite $\operatorname{Spec}(\kappa(u)) \to \operatorname{Spec}(\mathcal{O}_{U,u}) \to X$ is a monomorphism representing $x$.
	Hence, the fiber of $p$ over the closed point $u$ is isomorphic to $Y \times_X \operatorname{Spec}(\kappa(x))$ over $\kappa(u) = \kappa(x)$.
	By \Cref{lem:index-eq} applied to $p$, it therefore suffices to show that $\widehat{\mathcal{O}_{U,u}}$ has property $(\textrm{EQ})$.

	If $X$ is regular at $x$, then $\mathcal{O}_{U,u}$ is regular (see \Cref{subsec:preliminaries-local-rings-regularity}).
	In this case, $\widehat{\mathcal{O}_{U,u}}$ is regular \cite[\href{https://stacks.math.columbia.edu/tag/07NY}{Tag 07NY}]{StacksProject}.
	Hence, by \Cref{prop:local-reduction}\eqref{prop:local-reduction-regular}, it has property $(\textrm{EQ})$.
	Suppose that $X$ is not regular at $x$.
	Let $\overline{x}$ be a geometric point lying over $x$.
	By \Cref{remind:completion-completion} and \cite[\href{https://stacks.math.columbia.edu/tag/031C}{Tag 031C}]{StacksProject}, $\widehat{\mathcal{O}_{U,u}}$ is a complete Noetherian local $\mathbb{Q}$-algebra.
	The completion of its strict Henselization is isomorphic to $\widehat{\mathcal{O}_{X,\overline{x}}}$ (see \Cref{lem:preliminaries-etale-local-ring}\eqref{lem:preliminaries-etale-local-ring-completion}).
	Since $X$ is of klt type at $x$, this completion is normal and of klt type (see \Cref{def:spaces-classes}).
	Moreover, it has a dualizing complex (see \Cref{remind:spaces-local}).
	Hence, by \Cref{prop:klt-descent}, $\widehat{\mathcal{O}_{U,u}}$ is normal and of klt type.
	Consequently, by \Cref{prop:klt-type-local}, it has property $(\textrm{EQ})$.
\end{proof}

\begin{corollary}
	\label{cor:spaces-resolutions}
	Let $X$ be a Noetherian algebraic space over $\mathbb{Q}$.
	Suppose that $X$ is of klt type at every point at which $X$ is not regular (e.g.\ at every point).
	Consider a proper birational morphism $f\colon Y \to X$ (see \Cref{def:birational-morphism}) with $Y$ a regular Noetherian algebraic space.
	Then $\mathcal{O}_X \cong \mathbf{R}f_\ast\mathcal{O}_Y$.
	Moreover, $\Phi^Z_f$ is an equivalence for every closed subset $Z \subseteq |X|$.
	In particular, $\Phi_f$ is an equivalence.
\end{corollary}

\begin{proof}
	Choose a surjective \'{e}tale morphism $X_0 \to X$ from an affine Noetherian scheme (see \Cref{lem:sites-local}\eqref{lem:sites-local-affine}).
	Pick $x_0 \in X_0$ and a geometric point $\overline{x}$ of $X$ lying over the image $x$ of $x_0$ in $|X|$.
	Set $B := \mathcal{O}_{X_0,x_0}$.
	Let $A := \widehat{(\widehat{B})^{\textrm{sh}}}$ be the completion of the strict Henselization of $\widehat{B}$ with respect to a separable closure of the residue field.
	Denote by
	\begin{displaymath}
		p\colon Y \times_X \operatorname{Spec}(B) \to \operatorname{Spec}(B) \textrm{ and } q\colon Y \times_X \operatorname{Spec}(A) \to \operatorname{Spec}(A)
	\end{displaymath}
	the projections.
	The morphisms $X_0 \to X$ and $\operatorname{Spec}(B) \to X_0 \to X$ are flat.
	Hence, by \Cref{lem:preliminaries-flat-base-change}\eqref{lem:preliminaries-flat-base-change-proper}, the projection $Y \times_X X_0 \to X_0$ and $p$ are proper morphisms of Noetherian algebraic spaces.
	By \Cref{lem:unit-permanence}\eqref{lem:unit-permanence-flat} applied to $X_0 \to X$ and \Cref{lem:unit-permanence}\eqref{lem:unit-permanence-points} applied to the projection $Y \times_X X_0 \to X_0$, it suffices to show that the unit of $p$ is an isomorphism.
	It follows from \Cref{lem:sh-completion}\eqref{lem:sh-completion-iso} that $B \to A$ is a flat local homomorphism of Noetherian local rings.
	In particular, it is faithfully flat.
	Hence, by \Cref{lem:unit-permanence}\eqref{lem:unit-permanence-flat} applied to $B \to A$, it suffices to show that the unit of $q$ is an isomorphism.

	The composite $\operatorname{Spec}(A) \to \operatorname{Spec}(B) \to X_0 \to X$ is flat.
	Hence, by \Cref{lem:birational-basic}\eqref{lem:birational-basic-flat}, $q$ is proper and birational.
	We show that its source is regular.
	The algebraic space $Y \times_X X_0$ is \'{e}tale over $Y$, and hence, regular.
	By \Cref{lem:birational-basic}\eqref{lem:birational-basic-restrict} applied to the projection $Y \times_X X_0 \to X_0$, $Y \times_X \operatorname{Spec}(B)$ is regular.
	The maximal ideal of $B$ generates the maximal ideal of $A$, and the residue field of $A$ is a separable closure of the residue field of $B$ (see \Cref{lem:sh-completion}\eqref{lem:sh-completion-iso}).
	Thus, \Cref{lem:regular-completion} applies to $p$ and $B \to A$.
	Consequently, $Y \times_X \operatorname{Spec}(A)$ is a regular Noetherian algebraic space.

	Next, we show that $A$ has rational singularities.
	By \Cref{lem:preliminaries-etale-local-ring}\eqref{lem:preliminaries-etale-local-ring-completion}, $A$ is isomorphic to $\widehat{\mathcal{O}_{X,\overline{x}}}$.
	In particular, it is excellent and has a dualizing complex (see \Cref{remind:spaces-local}).
	If $X$ is regular at $x$, then $A$ is regular (see \Cref{remind:spaces-local}), and hence, normal \cite[\href{https://stacks.math.columbia.edu/tag/0569}{Tag 0569}]{StacksProject}.
	In this case, the identity of $\operatorname{Spec}(A)$ is as required in \Cref{def:rational}.
	If $X$ is not regular at $x$, then $A$ is normal and of klt type (see \Cref{def:spaces-classes}).
	In this case, by \Cref{thm:murayama}\eqref{thm:murayama-rational}, $A$ has rational singularities.

	By \Cref{def:rational}, there exists a proper birational morphism $h\colon W \to \operatorname{Spec}(A)$ with $W$ a regular scheme and $\mathcal{O}_{\operatorname{Spec}(A)} \cong \mathbf{R}h_\ast\mathcal{O}_W$.
	Applying \Cref{prop:rational-well-defined}\eqref{prop:rational-well-defined-indep} to $h$ and $q$, we see that the unit of $q$ is an isomorphism.
	Thus, $\mathcal{O}_X \cong \mathbf{R}f_\ast\mathcal{O}_Y$.
	By \Cref{thm:spaces-classes}, the remaining claims hold.
\end{proof}

\begin{corollary}
	\label{cor:spaces-klt-atlas}
	Let $X$ be a Noetherian algebraic space over $\mathbb{Q}$.
	Consider an \'{e}tale morphism $a\colon U \to X$ from a normal excellent Noetherian scheme $U$ with a dualizing complex.
	Suppose that there exists an effective $\mathbb{Q}$-divisor $\Delta_U$ on $U$ such that $(U,\Delta_U)$ is a klt pair.
	Then $X$ is of klt type at every point of $|a|(|U|)$.
	In particular, if $a$ is surjective, then $\Phi^Z_f$ is an equivalence for every $f$ and $Z$ that satisfy the hypotheses of \Cref{thm:spaces-classes} on $f$ and $Z$.
\end{corollary}

\begin{proof}
	Pick $u \in U$ and a geometric point $\overline{x}$ of $X$ lying over $x := |a|(u)$.
	Since $U$ is \'{e}tale over $X$, it is a scheme over $\mathbb{Q}$.
	By \Cref{lem:klt-localize}\eqref{lem:klt-localize-pair} and \eqref{lem:klt-localize-klt}, $\widehat{(\widehat{\mathcal{O}_{U,u}})^{\textrm{sh}}}$ is normal and of klt type.
	Moreover, by \Cref{lem:preliminaries-etale-local-ring}\eqref{lem:preliminaries-etale-local-ring-completion}, it is isomorphic to $\widehat{\mathcal{O}_{X,\overline{x}}}$.
	Hence, $X$ is of klt type at $x$.
	By \Cref{thm:spaces-classes}, the last claim holds.
\end{proof}

\begin{theorem}
	\label{thm:klt-global}
	Let $X$ be a Noetherian scheme over $\mathbb{Q}$.
	Consider a proper morphism $f\colon Y \to X$ with $Y$ a regular Noetherian algebraic space (e.g.\ a regular scheme) and $\mathcal{O}_X \cong \mathbf{R}f_\ast\mathcal{O}_Y$.
	Suppose that $T \subseteq X$ is a closed subset.
	Assume further that, for every point $x \in T$ at which $\mathcal{O}_{X,x}$ is not regular, $\widehat{\mathcal{O}_{X,x}}$ is normal and of klt type (equivalently, $\widehat{(\widehat{\mathcal{O}_{X,x}})^{\textrm{sh}}}$ is normal and of klt type).
	Then $d(Y \times_X \operatorname{Spec}(\kappa(x))) = 1$ for every $x \in T$.
	Moreover, $\Phi^T_f$ is an equivalence.
\end{theorem}

\begin{proof}
	Let $x \in T$ be a point at which $\mathcal{O}_{X,x}$ is not regular and $\overline{x}$ be a geometric point lying over $x$.
	We first show that the two conditions on $x$ are equivalent.
	By \Cref{remind:completion-completion} and \cite[\href{https://stacks.math.columbia.edu/tag/031C}{Tag 031C}]{StacksProject}, $\widehat{\mathcal{O}_{X,x}}$ is a complete Noetherian local $\mathbb{Q}$-algebra.
	In particular, the canonical map from it to its completion is an isomorphism.
	By \Cref{lem:sh-completion}\eqref{lem:sh-completion-iso}, $\widehat{(\widehat{\mathcal{O}_{X,x}})^{\textrm{sh}}}$ is also a complete Noetherian local $\mathbb{Q}$-algebra.
	Hence, the two rings are excellent and have dualizing complexes \cite[\href{https://stacks.math.columbia.edu/tag/07QW}{Tags 07QW} and \href{https://stacks.math.columbia.edu/tag/0BFR}{0BFR}]{StacksProject}.
	By \Cref{lem:klt-localize}\eqref{lem:klt-localize-klt}, if $\widehat{\mathcal{O}_{X,x}}$ is normal and of klt type, then so is $\widehat{(\widehat{\mathcal{O}_{X,x}})^{\textrm{sh}}}$.
	By \Cref{prop:klt-descent}, the converse holds.

	Applying \Cref{lem:preliminaries-etale-local-ring}\eqref{lem:preliminaries-etale-local-ring-completion} to the identity of $X$, we see that $\widehat{\mathcal{O}_{X,\overline{x}}}$ is isomorphic to $\widehat{(\widehat{\mathcal{O}_{X,x}})^{\textrm{sh}}}$.
	Hence, $X$ is of klt type at $x$.
	Thus, \Cref{thm:spaces-classes} gives the claims.
\end{proof}

\begin{corollary}
	\label{cor:klt-global-equivalence}
	Let $X$ be a Noetherian scheme over $\mathbb{Q}$.
	Consider a proper morphism $f\colon Y \to X$ with $Y$ a regular Noetherian algebraic space and $\mathcal{O}_X \cong \mathbf{R}f_\ast\mathcal{O}_Y$.
	Suppose that $T \subseteq X$ is a closed subset.
	Assume further that every point $x \in T$ at which $\mathcal{O}_{X,x}$ is not regular has an open neighborhood $U$ in $X$ which is normal and excellent with a dualizing complex and an effective $\mathbb{Q}$-divisor $\Delta_U$ such that $(U,\Delta_U)$ is a klt pair.
	Then $d(Y \times_X \operatorname{Spec}(\kappa(x))) = 1$ for every $x \in T$.
	Moreover, $\Phi^T_f$ is an equivalence.
\end{corollary}

\begin{proof}
	Let $x \in T$ be a point at which $\mathcal{O}_{X,x}$ is not regular and $U$ be a neighborhood of $x$ as in the hypothesis.
	Then $\mathcal{O}_{X,x} = \mathcal{O}_{U,x}$.
	By \Cref{lem:klt-localize}\eqref{lem:klt-localize-pair} and \eqref{lem:klt-localize-klt}, $\widehat{(\widehat{\mathcal{O}_{X,x}})^{\textrm{sh}}}$ is normal and of klt type.
	Hence, \Cref{thm:klt-global} applies.
\end{proof}

\begin{theorem}
	\label{thm:spaces-singular}
	Let $f\colon Y \to X$ be a proper morphism of Noetherian algebraic spaces with $\mathcal{O}_X \cong \mathbf{R}f_\ast\mathcal{O}_Y$.
	Suppose that there exist a regular Noetherian algebraic space $Y^\prime$ and a proper morphism $h\colon Y^\prime \to Y$ with $\mathcal{O}_Y \cong \mathbf{R}h_\ast\mathcal{O}_{Y^\prime}$ (e.g.\ if $Y$ is regular or a scheme covered by open subschemes of klt type in the sense of \Cref{def:pairs}\eqref{def:pairs-klt-type}).
	Consider a closed subset $Z \subseteq |X|$.
	Then the following hold:
	\begin{enumerate}[label=(\arabic*), ref=\arabic*]
		\item\label{thm:spaces-singular-ff}
		Suppose that, for every point $x \in Z$ at which $X$ is not regular, $\widehat{\mathcal{O}_{X,\overline{x}}}$ has property $(\textrm{FF})$ for some, equivalently every, geometric point $\overline{x}$ lying over $x$.
		Then $\Phi^Z_f$ is fully faithful with dense image.
		Moreover, if $d(Y \times_X \operatorname{Spec}(\kappa(x))) = 1$ for every $x \in Z$, then $\Phi^Z_f$ is an equivalence.
		\item\label{thm:spaces-singular-klt}
		Suppose that $X$ is over $\mathbb{Q}$ and of klt type at every point $x \in Z$ at which $X$ is not regular (e.g.\ if $X$ is a scheme over $\mathbb{Q}$ and $\widehat{\mathcal{O}_{X,x}}$ is normal and of klt type for every such $x$).
		Then $d(Y \times_X \operatorname{Spec}(\kappa(x))) = 1$ for every $x \in Z$.
		Moreover, $\Phi^Z_f$ is an equivalence.
	\end{enumerate}
\end{theorem}

\begin{proof}
	We first treat the examples for $Y$.
	If $Y$ is regular, then $h = \operatorname{id}_Y$ is as required.
	Suppose that $Y$ is a scheme covered by open subschemes of klt type.
	By \Cref{def:pairs}, these open subschemes are excellent schemes over $\mathbb{Q}$.
	Hence, $Y$ is a quasi-excellent scheme over $\mathbb{Q}$ \cite[\href{https://stacks.math.columbia.edu/tag/0HAB}{Tag 0HAB}]{StacksProject}.
	Moreover, by \Cref{thm:murayama}\eqref{thm:murayama-rational}, these open subschemes have rational singularities.
	Applying \Cref{prop:rational-well-defined}\eqref{prop:rational-well-defined-points} to these open subschemes and to $Y$, we see that $Y$ has rational singularities.
	Thus, by \Cref{def:rational}, $h$ exists.

	The morphism $f \circ h$ is proper with regular source.
	By \Cref{lem:unit-permanence}\eqref{lem:unit-permanence-composite}, it satisfies $\mathcal{O}_X \cong \mathbf{R}(f \circ h)_\ast\mathcal{O}_{Y^\prime}$.

	\begin{enumerate}[label=(\arabic*)]
		\item
		By \Cref{thm:spaces-main}, $\Phi^Z_{f \circ h}$ is fully faithful with dense image.
		Applying \Cref{lem:composition-full} to $a = h$ and $b = f$, we see that $\Phi^Z_f$ is fully faithful with dense image.
		By \Cref{cor:image}, the last claim holds.

		\item
		By the proof of \Cref{thm:klt-global}, the condition of the example implies that $X$ is of klt type at every point $x \in Z$ at which $X$ is not regular.
		By \Cref{thm:spaces-classes}, $\Phi^Z_{f \circ h}$ is an equivalence.
		Hence, by \Cref{lem:composition-full} applied to $a = h$ and $b = f$, so is $\Phi^Z_f$.

		Let $x \in Z$.
		By \Cref{thm:spaces-classes}, we have $d(Y^\prime \times_X \operatorname{Spec}(\kappa(x))) = 1$.
		Denote by
		\begin{displaymath}
			h^\prime\colon Y^\prime \times_X \operatorname{Spec}(\kappa(x)) \to Y \times_X \operatorname{Spec}(\kappa(x))
		\end{displaymath}
		the base change of $h$.
		It is a proper morphism between proper algebraic spaces over $\kappa(x)$.
		Pick a coherent module $\mathcal{F}$ on $Y^\prime \times_X \operatorname{Spec}(\kappa(x))$.
		By \Cref{lem:basic}\eqref{lem:basic-coh}, $\mathbf{R}(h^\prime)_\ast\mathcal{F}$ is bounded with coherent cohomology sheaves.
		Moreover, by \eqref{eq:preliminaries-leray}, the cohomology groups of $\mathcal{F}$ and of $\mathbf{R}(h^\prime)_\ast\mathcal{F}$ are isomorphic as $\kappa(x)$-vector spaces.
		Since the alternating sums of the dimensions of the cohomology groups are additive on distinguished triangles, the truncation triangles of $\mathbf{R}(h^\prime)_\ast\mathcal{F}$ give
		\begin{displaymath}
			\chi(Y^\prime \times_X \operatorname{Spec}(\kappa(x)), \mathcal{F}) = \sum_i (-1)^i \chi(Y \times_X \operatorname{Spec}(\kappa(x)), \mathbf{R}^i(h^\prime)_\ast\mathcal{F}).
		\end{displaymath}
		Hence, by \Cref{def:euler-index}, $d(Y \times_X \operatorname{Spec}(\kappa(x)))$ divides $d(Y^\prime \times_X \operatorname{Spec}(\kappa(x)))$.
		Thus, $d(Y \times_X \operatorname{Spec}(\kappa(x))) = 1$.
	\end{enumerate}
\end{proof}

\begin{remark}
	\label{rem:spaces-unit}
	Let $f\colon Y \to X$ be a proper morphism of algebraic spaces such that $Y$ is nonempty and $X$ is the spectrum of a Noetherian local ring with closed point $x$.
	By \Cref{lem:unit-forced}, if $\Phi_f$ or $\Phi^{\{x\}}_f$ is fully faithful, then $f$ satisfies $\mathcal{O}_X \cong \mathbf{R}f_\ast\mathcal{O}_Y$.
	Hence, for such $X$ and $Y$ and for $Z = |X|$ or $Z = \{x\}$, this condition on $f$ cannot be omitted in \Cref{thm:spaces-singular}.
\end{remark}

\begin{corollary}
	\label{cor:varieties}
	Let $X$ be a variety over a field $k$ of characteristic zero, i.e.\ an integral separated scheme of finite type over $k$.
	Suppose that every point of $X$ has a normal open neighborhood $U$ with an effective $\mathbb{Q}$-divisor $\Delta_U$ on $U$ such that $(U,\Delta_U)$ is klt (e.g.\ if $X$ is normal and $(X,\Delta)$ is klt for an effective $\mathbb{Q}$-divisor $\Delta$ on $X$).
	Consider a proper morphism $f\colon Y \to X$ of Noetherian algebraic spaces with $\mathcal{O}_X \cong \mathbf{R}f_\ast\mathcal{O}_Y$.
	Assume that there exist a regular Noetherian algebraic space $Y^\prime$ and a proper morphism $h\colon Y^\prime \to Y$ with $\mathcal{O}_Y \cong \mathbf{R}h_\ast\mathcal{O}_{Y^\prime}$ (e.g.\ if $Y$ is regular or a scheme covered by open subschemes of klt type).
	Then $\Phi^Z_f$ is an equivalence for every closed subset $Z \subseteq X$.
	In particular, $\Phi_g$ is an equivalence for every resolution of singularities $g\colon \widetilde{X} \to X$, i.e.\ for every proper birational morphism (see \Cref{def:birational-morphism}) with $\widetilde{X}$ a regular scheme.
\end{corollary}

\begin{proof}
	Let $U$ be an open subscheme of $X$ as in the hypothesis.
	It is normal, separated, and of finite type over $k$.
	Hence, it is excellent \cite[\href{https://stacks.math.columbia.edu/tag/07QW}{Tags 07QW} and \href{https://stacks.math.columbia.edu/tag/07QU}{07QU}]{StacksProject}.
	Denote by $p\colon U \to \operatorname{Spec}(k)$ the structure morphism.
	Then $p^!k$ is a dualizing complex on $U$ \cite[\href{https://stacks.math.columbia.edu/tag/0BFR}{Tags 0BFR} and \href{https://stacks.math.columbia.edu/tag/0AA3}{0AA3}]{StacksProject}.
	Applying \Cref{cor:spaces-klt-atlas} to the inclusion of $U$, we see that $X$ is of klt type at every point of $U$.
	Thus, $X$ is of klt type at every point.
	Consequently, by \Cref{thm:spaces-singular}\eqref{thm:spaces-singular-klt}, $\Phi^Z_f$ is an equivalence.

	For the last claim, it follows from \Cref{thm:murayama}\eqref{thm:murayama-rational} that $U$ has rational singularities.
	Moreover, $X$ is quasi-excellent \cite[\href{https://stacks.math.columbia.edu/tag/0HAB}{Tag 0HAB}]{StacksProject}.
	Hence, by \Cref{prop:rational-well-defined}\eqref{prop:rational-well-defined-points}, it has rational singularities.
	By \Cref{def:rational} and \Cref{prop:rational-well-defined}\eqref{prop:rational-well-defined-indep}, $g$ satisfies $\mathcal{O}_X \cong \mathbf{R}g_\ast\mathcal{O}_{\widetilde{X}}$.
	Hence, the first claim applies to $g$ and $Z = X$.
\end{proof}

\begin{remark}
	\label{rem:varieties-gorenstein}
	Let $X$ be a variety over a field of characteristic zero with rational singularities.
	Suppose that $X$ is Gorenstein.
	Then the conclusions of \Cref{cor:varieties} hold for $X$ without the hypothesis on the divisors $\Delta_U$.
	Indeed, by \Cref{def:rational} and \Cref{prop:rational-well-defined}\eqref{prop:rational-well-defined-indep}, every resolution of singularities $g\colon \widetilde{X} \to X$ satisfies $\mathcal{O}_X \cong \mathbf{R}g_\ast\mathcal{O}_{\widetilde{X}}$.
	Let $x \in X$.
	Since $X$ is normal and Gorenstein, so is $\mathcal{O}_{X,x}$.
	It is excellent \cite[\href{https://stacks.math.columbia.edu/tag/07QW}{Tags 07QW} and \href{https://stacks.math.columbia.edu/tag/07QU}{07QU}]{StacksProject}.
	By \Cref{prop:rational-well-defined}\eqref{prop:rational-well-defined-points}, it has rational singularities.
	Hence, by \Cref{lem:rational-gorenstein}, it has a dualizing complex and $(\operatorname{Spec}(\mathcal{O}_{X,x}),0)$ is a klt pair.
	By \Cref{lem:regular-klt}\eqref{lem:regular-klt-cases} and \eqref{lem:regular-klt-base-change}, $\widehat{\mathcal{O}_{X,x}}$ has a dualizing complex.
	Moreover, by \Cref{lem:regular-klt}\eqref{lem:regular-klt-pair}, it is normal, and its spectrum with the zero divisor is a klt pair.
	Thus, $\widehat{\mathcal{O}_{X,x}}$ is normal and of klt type.
	Consequently, \Cref{thm:spaces-singular}\eqref{thm:spaces-singular-klt} applies to every $f$ and $Z$ as in \Cref{cor:varieties}.
\end{remark}

%%%%%%%%%%%%%%%%%%%%%%%%%%%%%%%%%%%
\part{Appendix}
\label{sec:part4}
%%%%%%%%%%%%%%%%%%%%%%%%%%%%%%%%%%%

\appendix

%%%%%%%%%%%%%%%%%%%%%%%%%%%%%%%%%%%%%
\section{Fibers of small dimension}
\label{sec:fibers-of-small-dimension}
%%%%%%%%%%%%%%%%%%%%%%%%%%%%%%%%%%%%%

\begin{setup}
	\label{setup:appendix}
	Let $f\colon Y \to X$ be a proper morphism of Noetherian algebraic spaces such that $\mathcal{O}_X \cong \mathbf{R}f_\ast\mathcal{O}_Y$.
\end{setup}

\begin{lemma}
	\label{lem:appendix-generation-amplitude}
	Let $f\colon Y \to X$ be a proper morphism of Noetherian algebraic spaces.
	Suppose that $e \geq 0$ is an integer such that the fiber $Y \times_X \operatorname{Spec}(\kappa(x))$ is empty or of dimension at most $e$ for every $x \in |X|$.
	Then $\mathbf{R}^jf_\ast\mathcal{G} = 0$ for every coherent $\mathcal{O}_Y$-module $\mathcal{G}$ and $j > e$.
	Moreover, $\mathbf{R}f_\ast E \in D^{\leq m+e}(X)$ for every integer $m$ and $E \in D^-_{\operatorname{coh}}(Y) \cap D^{\leq m}(Y)$.
\end{lemma}

\begin{proof}
	Pick a coherent $\mathcal{O}_Y$-module $\mathcal{G}$, a point $x \in |X|$, and a geometric point $\overline{x}$ of $X$ lying over $x$.
	Suppose first that the fiber of $f$ over $x$ is empty.
	Since $f$ is proper, $x$ lies in the open subset $|X| \setminus |f|(|Y|)$.
	The functor $\mathbf{R}f_\ast$ commutes with the restriction to this open subspace (see \Cref{lem:sites-local}\eqref{lem:sites-local-functors}).
	Hence, the stalk of $\mathbf{R}^jf_\ast\mathcal{G}$ at $\overline{x}$ vanishes for all $j$.
	Suppose next that the fiber is nonempty.
	The fiber of $f$ over $\overline{x}$ has the same dimension as the fiber over $x$ \cite[\href{https://stacks.math.columbia.edu/tag/0D4M}{Tag 0D4M}]{StacksProject}.
	Hence, by \cite[\href{https://stacks.math.columbia.edu/tag/0A4T}{Tag 0A4T}]{StacksProject}, the stalk of $\mathbf{R}^jf_\ast\mathcal{G}$ at $\overline{x}$ vanishes for $j > e$.
	Thus, $\mathbf{R}^jf_\ast\mathcal{G} = 0$ \cite[\href{https://stacks.math.columbia.edu/tag/04K5}{Tag 04K5}]{StacksProject}.

	Pick an integer $m$, an object $E \in D^-_{\operatorname{coh}}(Y) \cap D^{\leq m}(Y)$, and an integer $q > m + e$.
	Let $r$ be as in \Cref{lem:basic}\eqref{lem:basic-r}.
	Then $\mathbf{R}f_\ast\tau_{\leq q-r-1}E \in D^{\leq q-1}(X)$.
	Hence, the truncation triangle of $E$ gives
	\begin{displaymath}
		\mathcal{H}^q(\mathbf{R}f_\ast E) \cong \mathcal{H}^q(\mathbf{R}f_\ast\tau_{\geq q-r}E).
	\end{displaymath}
	The object $\tau_{\geq q-r}E$ is a finite iterated extension of the objects $\mathcal{H}^i(E)[-i]$ with $q - r \leq i \leq m$.
	By the first claim, $\mathbf{R}f_\ast(\mathcal{H}^i(E)[-i]) \in D^{\leq i+e}(X)$ for each such $i$.
	Hence, $\mathbf{R}f_\ast\tau_{\geq q-r}E \in D^{\leq m+e}(X)$.
	Consequently, $\mathcal{H}^q(\mathbf{R}f_\ast E) = 0$.
\end{proof}

\begin{lemma}
	\label{lem:appendix-generation-acyclic}
	Assume \Cref{setup:appendix}.
	Suppose that $\dim (Y \times_X \operatorname{Spec}(\kappa(x))) \leq 2$ for every $x \in |X|$.
	Then the following hold:
	\begin{enumerate}[label=(\arabic*), ref=\arabic*]
		\item\label{lem:appendix-generation-acyclic-pullback}
		For every coherent $\mathcal{O}_X$-module $\mathcal{N}$, we have $\mathbf{R}^jf_\ast(f^\ast\mathcal{N}) = 0$ for all $j > 0$.
		\item\label{lem:appendix-generation-acyclic-cover}
		Let $\mathcal{F}$ be a coherent $\mathcal{O}_Y$-module.
		Then there exist a coherent $\mathcal{O}_Y$-module $\mathcal{G}$ and a morphism $c\colon \mathcal{G} \to \mathcal{F}$ such that $\mathbf{R}^jf_\ast\mathcal{G} = 0$ for all $j > 0$ and $f_\ast(c)\colon f_\ast\mathcal{G} \to f_\ast\mathcal{F}$ is an isomorphism.
		If $\mathcal{F}$ is supported in $|f|^{-1}(Z)$ for a closed subset $Z \subseteq |X|$, then so is $\mathcal{G}$.
	\end{enumerate}
\end{lemma}

\begin{proof}
	\hfill
	\begin{enumerate}[label=(\arabic*), ref=\arabic*]
		\item
		By \Cref{lem:basic}\eqref{lem:basic-pullback}, $\mathbf{L}f^\ast\mathcal{N}$ lies in $D^-_{\operatorname{coh}}(Y)$.
		By \Cref{remind:ascent-truncation}, $\mathbf{L}f^\ast\mathcal{N}$ lies in $D^{\leq 0}(Y)$ and $\mathcal{H}^0(\mathbf{L}f^\ast\mathcal{N}) = f^\ast\mathcal{N}$.
		We apply $\mathbf{R}f_\ast$ to the truncation triangle
		\begin{displaymath}
			\tau_{\leq -1}\mathbf{L}f^\ast\mathcal{N} \to \mathbf{L}f^\ast\mathcal{N} \to f^\ast\mathcal{N} \to (\tau_{\leq -1}\mathbf{L}f^\ast\mathcal{N})[1].
		\end{displaymath}
		By \Cref{lem:basic}\eqref{lem:basic-unit}, $\mathbf{R}f_\ast\mathbf{L}f^\ast\mathcal{N} \cong \mathcal{N}$.
		Moreover, by \Cref{lem:appendix-generation-amplitude}, $\mathbf{R}f_\ast\tau_{\leq -1}\mathbf{L}f^\ast\mathcal{N} \in D^{\leq 1}(X)$.
		Hence, for $j > 0$, the long exact sequence places $\mathbf{R}^jf_\ast(f^\ast\mathcal{N})$ between $\mathcal{H}^j(\mathcal{N}) = 0$ and
		\begin{displaymath}
			\mathcal{H}^{j+1}(\mathbf{R}f_\ast\tau_{\leq -1}\mathbf{L}f^\ast\mathcal{N}) = 0.
		\end{displaymath}
		\item
		Denote by $\mathcal{C}$ the class of coherent $\mathcal{O}_Y$-modules $\mathcal{L}$ with $\mathbf{R}^2f_\ast\mathcal{L} = 0$.
		By \Cref{lem:appendix-generation-amplitude}, $\mathbf{R}^3f_\ast$ vanishes on coherent modules.
		Hence, $\mathcal{C}$ is closed under quotients and extensions.
		Moreover, by \eqref{lem:appendix-generation-acyclic-pullback}, it contains $f^\ast\mathcal{N}$ for every coherent $\mathcal{O}_X$-module $\mathcal{N}$.
		By \Cref{lem:basic}\eqref{lem:basic-coh} and \eqref{lem:basic-pullback}, the sheaves
		\begin{displaymath}
			f_\ast\mathcal{F} = \mathcal{H}^0(\mathbf{R}f_\ast\mathcal{F}) \quad\textrm{and}\quad f^\ast f_\ast\mathcal{F} = \mathcal{H}^0(\mathbf{L}f^\ast f_\ast\mathcal{F})
		\end{displaymath}
		are coherent.
		Let $\mathcal{A}$ be the kernel of the counit $\epsilon\colon f^\ast f_\ast\mathcal{F} \to \mathcal{F}$.
		Coherent submodules of $\mathcal{A}$ satisfy the ascending chain condition \cite[\href{https://stacks.math.columbia.edu/tag/07UJ}{Tag 07UJ}]{StacksProject}.
		Hence, there exists a coherent submodule $\mathcal{A}^\prime \subseteq \mathcal{A}$ which is maximal among those in $\mathcal{C}$.
		It contains every coherent submodule $\mathcal{A}^{\prime\prime} \subseteq \mathcal{A}$ in $\mathcal{C}$.
		Indeed, $\mathcal{A}^\prime + \mathcal{A}^{\prime\prime}$ lies in $\mathcal{C}$ because it is a quotient of $\mathcal{A}^\prime \oplus \mathcal{A}^{\prime\prime}$.
		Let $\mathcal{B} \subseteq \mathcal{A}/\mathcal{A}^\prime$ be a coherent submodule in $\mathcal{C}$.
		Its preimage in $\mathcal{A}$ lies in $\mathcal{C}$ because it is an extension of $\mathcal{B}$ by $\mathcal{A}^\prime$.
		Hence, this preimage equals $\mathcal{A}^\prime$, and $\mathcal{B} = 0$.
		By \Cref{lem:basic}\eqref{lem:basic-coh}, $f_\ast(\mathcal{A}/\mathcal{A}^\prime) = \mathcal{H}^0(\mathbf{R}f_\ast(\mathcal{A}/\mathcal{A}^\prime))$ is coherent.
		Thus, the image of the counit $f^\ast f_\ast(\mathcal{A}/\mathcal{A}^\prime) \to \mathcal{A}/\mathcal{A}^\prime$ is a quotient of a module in $\mathcal{C}$.
		It is therefore a coherent submodule of $\mathcal{A}/\mathcal{A}^\prime$ in $\mathcal{C}$.
		Consequently, this counit is zero.
		By the triangle identities, the identity of $f_\ast(\mathcal{A}/\mathcal{A}^\prime)$ factors through $f_\ast$ of this counit.
		Hence, $f_\ast(\mathcal{A}/\mathcal{A}^\prime) = 0$.

		Set $\mathcal{G} := f^\ast f_\ast\mathcal{F}/\mathcal{A}^\prime$.
		The counit $\epsilon$ induces a morphism $c\colon \mathcal{G} \to \mathcal{F}$ with kernel $\mathcal{A}/\mathcal{A}^\prime$.
		The left exactness of $f_\ast$ and $f_\ast(\mathcal{A}/\mathcal{A}^\prime) = 0$ imply that $f_\ast(c)$ is injective.
		By the triangle identities, $f_\ast(\epsilon)$ has a right inverse.
		Since $f_\ast(\epsilon)$ factors through $f_\ast(c)$, the latter is also surjective.
		By \eqref{lem:appendix-generation-acyclic-pullback} for $\mathcal{N} = f_\ast\mathcal{F}$, the exact sequence
		\begin{displaymath}
			0 \to \mathcal{A}^\prime \to f^\ast f_\ast\mathcal{F} \to \mathcal{G} \to 0
		\end{displaymath}
		gives $\mathbf{R}^jf_\ast\mathcal{G} \cong \mathbf{R}^{j+1}f_\ast\mathcal{A}^\prime$ for $j > 0$.
		This vanishes because $\mathcal{A}^\prime \in \mathcal{C}$ and $\mathbf{R}^if_\ast$ vanishes on coherent modules for $i > 2$.
		By \Cref{lem:basic}\eqref{lem:basic-coh} and \eqref{lem:basic-pullback}, if $\mathcal{F}$ is supported in $|f|^{-1}(Z)$, then so are $f^\ast f_\ast\mathcal{F}$ and its quotient $\mathcal{G}$.
	\end{enumerate}
\end{proof}

\begin{lemma}
	\label{lem:cd2-surjective}
	Assume \Cref{setup:appendix}.
	Suppose that $\dim (Y \times_X \operatorname{Spec}(\kappa(x))) \leq 2$ for every $x \in |X|$.
	Let $Z \subseteq |X|$ be a closed subset.
	Pick $M \in D^b_{\operatorname{coh},Z}(X)$ and an integer $n$.
	Then there exist an object $Q \in D^b_{\operatorname{coh},|f|^{-1}(Z)}(Y)$ and a morphism $q\colon \mathbf{L}f^\ast M \to Q$ such that $\mathbf{R}f_\ast(q)$ is an isomorphism and $\operatorname{cone}(q) \in D^{\leq n}(Y)$.
	In particular, $M \cong \mathbf{R}f_\ast Q$.
\end{lemma}

\begin{proof}
	Set $P := \mathbf{L}f^\ast M$.
	By \Cref{lem:basic}\eqref{lem:basic-pullback}, $P$ is an object of $D^-_{\operatorname{coh}}(Y)$ supported in $|f|^{-1}(Z)$.
	Moreover, by \Cref{lem:basic}\eqref{lem:basic-unit}, the unit $\eta_M\colon M \to \mathbf{R}f_\ast P$ is an isomorphism.
	Choose an integer $m \leq n$ with $M \in D^{\geq m+2}(X)$.
	Denote by $a\colon P \to \tau_{\geq m}P$ the truncation morphism.
	Its cone is $(\tau_{\leq m-1}P)[1]$.
	By \Cref{lem:appendix-generation-amplitude}, $\mathbf{R}f_\ast\tau_{\leq m-1}P \in D^{\leq m+1}(X)$.
	Moreover, $\mathcal{H}^{m+1}(\mathbf{R}f_\ast P) \cong \mathcal{H}^{m+1}(M) = 0$.
	Hence, by the long exact sequence, $\mathcal{H}^i(\mathbf{R}f_\ast(a))$ is an isomorphism for $i \geq m + 2$, and $\mathcal{H}^{m+1}(\mathbf{R}f_\ast\tau_{\geq m}P) = 0$.
	Since $f_\ast$ is left exact, $\mathbf{R}f_\ast\tau_{\geq m}P$ lies in $D^{\geq m}(X)$, and $\mathcal{H}^m(\mathbf{R}f_\ast\tau_{\geq m}P) = f_\ast\mathcal{H}^m(P)$.
	See \cite[\href{https://stacks.math.columbia.edu/tag/05TC}{Tags 05TC} and \href{https://stacks.math.columbia.edu/tag/05TD}{05TD}]{StacksProject}.

	By \Cref{lem:appendix-generation-acyclic}\eqref{lem:appendix-generation-acyclic-cover}, there exist a coherent $\mathcal{O}_Y$-module $\mathcal{G}$ and a morphism $c\colon \mathcal{G} \to \mathcal{H}^m(P)$ such that $\mathcal{G}$ is supported in $|f|^{-1}(Z)$, $\mathbf{R}f_\ast\mathcal{G} = f_\ast\mathcal{G}$, and $f_\ast(c)$ is an isomorphism.
	Denote by $\gamma$ the composite of $c[-m]$ with the canonical morphism $\mathcal{H}^m(P)[-m] \to \tau_{\geq m}P$.
	We complete it to a distinguished triangle
	\begin{displaymath}
		\mathcal{G}[-m] \xrightarrow{\gamma} \tau_{\geq m}P \xrightarrow{b} Q \to \mathcal{G}[-m+1].
	\end{displaymath}
	As $\tau_{\geq m}P$ and $\mathcal{G}$ lie in the thick subcategory $D^b_{\operatorname{coh},|f|^{-1}(Z)}(Y)$, so does $Q$.
	The object $\mathbf{R}f_\ast(\mathcal{G}[-m])$ is concentrated in degree $m$.
	Moreover, $\mathcal{H}^m(\mathbf{R}f_\ast(\gamma)) = f_\ast(c)$ is an isomorphism.
	Hence, by the long exact sequence, $\mathcal{H}^i(\mathbf{R}f_\ast Q) = 0$ for $i \leq m$, and $\mathcal{H}^i(\mathbf{R}f_\ast(b))$ is an isomorphism for $i \geq m + 1$.
	In particular,
	\begin{displaymath}
		\mathcal{H}^{m+1}(\mathbf{R}f_\ast Q) \cong \mathcal{H}^{m+1}(\mathbf{R}f_\ast\tau_{\geq m}P) = 0.
	\end{displaymath}

	Set $q := b \circ a$.
	Then $\mathcal{H}^i(\mathbf{R}f_\ast(q) \circ \eta_M)$ is an isomorphism for $i \geq m + 2$.
	Moreover, $\mathcal{H}^i(M)$ and $\mathcal{H}^i(\mathbf{R}f_\ast Q)$ vanish for $i \leq m + 1$.
	Hence, $\mathbf{R}f_\ast(q) \circ \eta_M$ is an isomorphism.
	Since $\eta_M$ is an isomorphism, so is $\mathbf{R}f_\ast(q)$.
	By the octahedral axiom, there exists a distinguished triangle
	\begin{displaymath}
		\operatorname{cone}(a) \to \operatorname{cone}(q) \to \operatorname{cone}(b) \to \operatorname{cone}(a)[1].
	\end{displaymath}
	Here $\operatorname{cone}(a)$ and $\operatorname{cone}(b) \cong \mathcal{G}[-m+1]$ lie in $D^{\leq m-1}(Y)$.
	Hence,
	\begin{displaymath}
		\operatorname{cone}(q) \in D^{\leq m-1}(Y) \subseteq D^{\leq n}(Y).
	\end{displaymath}
	This completes the proof.
\end{proof}

\begin{theorem}
	\label{thm:cd2-localization}
	Assume \Cref{setup:appendix}.
	Suppose that $\dim (Y \times_X \operatorname{Spec}(\kappa(x))) \leq 2$ for every $x \in |X|$.
	Then $\Phi^Z_f$ is an equivalence for every closed subset $Z \subseteq |X|$.
\end{theorem}

\begin{proof}
	Let $Z \subseteq |X|$ be a closed subset.
	By \Cref{lem:cd2-surjective}, $\Phi^Z_f$ is essentially surjective.
	Then, by \Cref{lem:preliminaries-phi-conservative}, it remains to show that it is full.
	Pick $A, B \in D^b_{\operatorname{coh},|f|^{-1}(Z)}(Y)$ and a morphism $\varphi\colon \mathbf{R}f_\ast A \to \mathbf{R}f_\ast B$.
	Set $M := \mathbf{R}f_\ast A$.
	By \Cref{lem:basic}\eqref{lem:basic-coh}, $M$ lies in $D^b_{\operatorname{coh},Z}(X)$.
	Choose an integer $a$ with $A, B \in D^{\geq a}(Y)$.
	Let $q\colon \mathbf{L}f^\ast M \to Q$ be as in \Cref{lem:cd2-surjective} for the integer $a - 2$.
	Then $\operatorname{cone}(q)[-1] \in D^{\leq a-1}(Y)$ has no nonzero morphisms to $A$ or to $B$.
	Hence, every morphism from $\mathbf{L}f^\ast M$ to $A$ or to $B$ factors through $q$.
	In particular, the counit $\epsilon_A\colon \mathbf{L}f^\ast M \to A$ factors as $\epsilon_A = \sigma \circ q$ for some $\sigma\colon Q \to A$.
	Similarly, the morphism $\psi := \epsilon_B \circ \mathbf{L}f^\ast(\varphi)$ factors as $\psi = \rho \circ q$ for some $\rho\colon Q \to B$.

	By the triangle identities and \Cref{lem:basic}\eqref{lem:basic-unit}, $\mathbf{R}f_\ast(\epsilon_A) = \eta_M^{-1}$ is an isomorphism.
	Since $\mathbf{R}f_\ast(q)$ is an isomorphism, so is $\mathbf{R}f_\ast(\sigma)$.
	Hence, the cone of $\sigma$ lies in $\ker(\mathbf{R}f_\ast)$.
	Thus, $\rho \circ \sigma^{-1}$ is a morphism from $A$ to $B$ in the Verdier quotient.
	Its image under $\Phi^Z_f$ is $\varphi$.
	Indeed,
	\begin{displaymath}
		\begin{aligned}
			\mathbf{R}f_\ast(\rho) \circ \mathbf{R}f_\ast(\sigma)^{-1}
			&= \mathbf{R}f_\ast(\psi) \circ \mathbf{R}f_\ast(\epsilon_A)^{-1}
			\\&= \mathbf{R}f_\ast(\epsilon_B) \circ \mathbf{R}f_\ast\mathbf{L}f^\ast(\varphi) \circ \eta_{\mathbf{R}f_\ast A}
			\\&= \mathbf{R}f_\ast(\epsilon_B) \circ \eta_{\mathbf{R}f_\ast B} \circ \varphi
			\\&= \varphi.
		\end{aligned}
	\end{displaymath}
	The first equality holds because $\sigma \circ q = \epsilon_A$, $\rho \circ q = \psi$, and $\mathbf{R}f_\ast(q)$ is invertible.
	Moreover, the second is the definition of $\psi$ together with $\mathbf{R}f_\ast(\epsilon_A)^{-1} = \eta_M$.
	Finally, the third is the naturality of $\eta$, and the fourth is a triangle identity.
\end{proof}

\begin{lemma}
	\label{lem:appendix-generation-dimension}
	Let $f\colon Y \to X$ be a proper morphism of Noetherian algebraic spaces.
	Pick $x \in |f|(|Y|)$.
	Then there exists a point $y \in |Y|$ with $|f|(y) = x$ and
	\begin{displaymath}
		\dim \overline{\{y\}} = \dim (Y \times_X \operatorname{Spec}(\kappa(x))) + \dim \overline{\{x\}}.
	\end{displaymath}
\end{lemma}

\begin{proof}
	We use transcendence degrees of points in the sense of \cite[\href{https://stacks.math.columbia.edu/tag/04NM}{Tag 04NM}]{StacksProject}.
	Noetherian algebraic spaces are decent (see \Cref{subsubsec:conventions-algebraic-spaces}).
	Let $X^\prime \subseteq X$ be the reduced closed subspace with $|X^\prime| = \overline{\{x\}}$ \cite[\href{https://stacks.math.columbia.edu/tag/03IQ}{Tag 03IQ}]{StacksProject}.
	The projection $Y \times_X X^\prime \to Y$ is a closed immersion with image $|f|^{-1}(\overline{\{x\}})$ \cite[\href{https://stacks.math.columbia.edu/tag/02YW}{Tags 02YW} and \href{https://stacks.math.columbia.edu/tag/03H4}{03H4}]{StacksProject}.
	Hence, the closure of a point of $|Y \times_X X^\prime|$ has the same dimension as the closure of its image in $|Y|$.
	A monomorphism $\operatorname{Spec}(\kappa(x)) \to X^\prime$ representing $x$ composes with $X^\prime \to X$ to a monomorphism representing $x$.
	Hence, the fibers over $x$ of $f$ and of the projection $Y \times_X X^\prime \to X^\prime$ are isomorphic.
	Replacing $f$ by this projection, we may assume that $X$ is integral with generic point $x$ \cite[\href{https://stacks.math.columbia.edu/tag/0AD4}{Tag 0AD4}]{StacksProject}.
	In particular, $\dim \overline{\{x\}} = \dim X$.

	Set $e := \dim (Y \times_X \operatorname{Spec}(\kappa(x)))$.
	By \cite[\href{https://stacks.math.columbia.edu/tag/0D4M}{Tag 0D4M}]{StacksProject}, $f$ has relative dimension $e$ at some point of $|f|^{-1}(\{x\})$.
	Then, by \cite[\href{https://stacks.math.columbia.edu/tag/04NM}{Tag 04NM}]{StacksProject}, there exist \'{e}tale morphisms $U \to Y$ and $V \to X$ from affine schemes, a morphism $h\colon U \to V$ over $f$, and a point $u \in U$ with the following property.
	The image $v := h(u)$ lies over $x$, and $U \times_V \operatorname{Spec}(\kappa(v))$ has dimension $e$ at $u$.
	As this fiber is of finite type over $\kappa(v)$, it has an irreducible component of dimension $e$ passing through $u$ \cite[\href{https://stacks.math.columbia.edu/tag/00OT}{Tag 00OT}]{StacksProject}.
	The generic point $u^\prime$ of this component satisfies $\operatorname{trdeg}_{\kappa(v)}\kappa(u^\prime) = e$ \cite[Theorem 5.22(1)]{Gortz/Wedhorn:2010}.
	Let $y \in |Y|$ be the image of $u^\prime$.
	Then $y$ lies over $x$, and the transcendence degree of $y$ over $x$ is $e$.

	Consider the reduced closed subspace $i\colon Y^\prime \to Y$ with $|Y^\prime| = \overline{\{y\}}$.
	Then $Y^\prime$ is integral.
	Moreover, $f \circ i\colon Y^\prime \to X$ is proper and maps the generic point $y$ of $Y^\prime$ to the generic point $x$ of $X$.
	As $i$ is locally quasi-finite, the transcendence degree of $y$ over $x$ with respect to $f \circ i$ is still $e$ \cite[\href{https://stacks.math.columbia.edu/tag/06RX}{Tag 06RX}]{StacksProject}.
	Hence, $\dim \overline{\{y\}} = \dim Y^\prime = \dim X + e$ \cite[\href{https://stacks.math.columbia.edu/tag/0EDC}{Tag 0EDC}]{StacksProject}.
\end{proof}

\begin{corollary}
	\label{cor:appendix-generation-threefold}
	Let $f\colon Y \to X$ be a proper birational morphism of integral Noetherian algebraic spaces.
	Suppose that $\dim Y \leq 3$.
	Then $\dim (Y \times_X \operatorname{Spec}(\kappa(x))) \leq 2$ for every $x \in |X|$.
\end{corollary}

\begin{proof}
	Denote by $\xi_X$ and $\xi_Y$ the generic points of $|X|$ and $|Y|$.
	By \Cref{lem:birational-basic}\eqref{lem:birational-basic-restrict} and \eqref{lem:birational-basic-integral}, $f$ is surjective and $\xi_Y$ is the only point of $|Y|$ mapping to $\xi_X$.
	Pick $x \in |X|$.
	Set $e := \dim (Y \times_X \operatorname{Spec}(\kappa(x)))$.
	By \Cref{lem:appendix-generation-dimension}, there exists a point $y \in |Y|$ with $|f|(y) = x$ and $\dim\overline{\{y\}} = e + \dim\overline{\{x\}}$.

	First, suppose that $x = \xi_X$.
	Then $y = \xi_Y$, and hence, $\dim Y = e + \dim X$.
	If $\dim X \geq 1$, then $e \leq 2$.
	If $\dim X = 0$, then $|X| = \{x\}$.
	Let $U \subseteq X$ be as in \Cref{def:birational-morphism}.
	Since $|U|$ is dense in $|X|$, it is nonempty.
	Thus, $|U| = |X|$, and so $U = X$ \cite[\href{https://stacks.math.columbia.edu/tag/03BZ}{Tag 03BZ}]{StacksProject}.
	Consequently, $f$ is an isomorphism.
	Its fiber over $x$ is then isomorphic to $\operatorname{Spec}(\kappa(x))$.
	Hence, $e = 0$.

	Next, suppose that $x \neq \xi_X$.
	Then $y \neq \xi_Y$.
	By \cite[\href{https://stacks.math.columbia.edu/tag/04ZG}{Tag 04ZG}]{StacksProject}, $|Y|$ is sober.
	Hence, $\overline{\{y\}} \neq |Y|$.
	Since $|Y|$ is irreducible, $\dim\overline{\{y\}} \leq \dim Y - 1 \leq 2$.
	It follows that $e \leq 2 - \dim\overline{\{x\}} \leq 2$.
\end{proof}

\begin{remark}
	\label{rem:cd2-shen-sun}
	For a projective morphism of Noetherian schemes whose target has the resolution property, and for $Z = |X|$, \Cref{thm:cd2-localization} is contained in \cite[Theorem 1.0.2]{Shen/Sun:2026} (see \Cref{lem:appendix-generation-amplitude}, \Cref{lem:sites-comparison}\eqref{lem:sites-comparison-morphisms}, \Cref{lem:spaces-unit-sites}, and \Cref{lem:towers-representatives}\eqref{lem:towers-representatives-equivalence} for $\mathcal{I} = 0$).
	Conversely, let $g\colon V \to S$ be a proper morphism of Noetherian schemes such that $\mathbf{R}^ig_\ast\mathcal{G} = 0$ for every coherent $\mathcal{O}_V$-module $\mathcal{G}$ and every $i > 2$.
	Then $\dim (V \times_S \operatorname{Spec}(\kappa(s))) \leq 2$ for every $s \in S$.
	Indeed, the set of points of $S$ over which the fiber of $g$ has dimension at least three is closed \cite[\href{https://stacks.math.columbia.edu/tag/0D4I}{Tag 0D4I}]{StacksProject}.
	Suppose that this set is nonempty.
	Then it contains a closed point $s$ of $S$ \cite[\href{https://stacks.math.columbia.edu/tag/02IL}{Tag 02IL}]{StacksProject}.
	Denote by $p\colon V \times_S \operatorname{Spec}(\kappa(s)) \to \operatorname{Spec}(\kappa(s))$ and $q\colon V \times_S \operatorname{Spec}(\kappa(s)) \to V$ the projections.
	The fiber $V \times_S \operatorname{Spec}(\kappa(s))$ has some dimension $e \geq 3$.
	Since $g$ is proper, the irreducible components of $V \times_S \operatorname{Spec}(\kappa(s))$, with the reduced induced structures, are proper over $\kappa(s)$ \cite[\href{https://stacks.math.columbia.edu/tag/01W3}{Tags 01W3}, \href{https://stacks.math.columbia.edu/tag/01W4}{01W4}, and \href{https://stacks.math.columbia.edu/tag/01W5}{01W5}]{StacksProject}.
	The dimension $e$ is the largest dimension of these components.
	By \cite[\href{https://stacks.math.columbia.edu/tag/0G5F}{Tag 0G5F}]{StacksProject} and \Cref{lem:sites-comparison}, there exists a coherent module $\mathcal{G}$ on $V \times_S \operatorname{Spec}(\kappa(s))$ with $H^e(V \times_S \operatorname{Spec}(\kappa(s)), \mathcal{G}) \neq 0$.
	Let $j\colon \operatorname{Spec}(\kappa(s)) \to S$ be the closed immersion.
	Then $q$ is a closed immersion and $g \circ q = j \circ p$.
	By \Cref{not:ascent} and \Cref{subsubsec:conventions-derived-categories}, $q_\ast\mathcal{G}$ is coherent and $\mathbf{R}^eg_\ast(q_\ast\mathcal{G}) \cong j_\ast\mathbf{R}^ep_\ast\mathcal{G}$.
	This module is nonzero because its global sections are $H^e(V \times_S \operatorname{Spec}(\kappa(s)), \mathcal{G})$ (see \Cref{lem:sites-affine}\eqref{lem:sites-affine-global}).
	Since $e > 2$, this contradicts the hypothesis on $g$.
	Hence, \cite[Theorem 1.0.2]{Shen/Sun:2026} is the case of \Cref{thm:cd2-localization} in which $f$ is a projective morphism of Noetherian schemes, $X$ has the resolution property, and $Z = |X|$.
	The converse is written for schemes because \cite[\href{https://stacks.math.columbia.edu/tag/0G5F}{Tag 0G5F}]{StacksProject} is stated for schemes.

	Let $f\colon Y \to X$ be a proper birational morphism of integral Noetherian algebraic spaces with $\dim Y \leq 3$ and $\mathcal{O}_X \cong \mathbf{R}f_\ast\mathcal{O}_Y$.
	By \Cref{cor:appendix-generation-threefold} and \Cref{thm:cd2-localization}, $\Phi^Z_f$ is an equivalence for every closed subset $Z \subseteq |X|$.
	This applies to a resolution of singularities $f\colon Y \to X$ (see \Cref{cor:varieties}) of a variety $X$ of dimension three over a field $k$ with $\mathcal{O}_X \cong \mathbf{R}f_\ast\mathcal{O}_Y$.
	Indeed, $Y$ is regular, and hence, reduced.
	By \Cref{lem:birational-basic}\eqref{lem:birational-basic-integral}, it is integral and its generic point maps to the generic point of $X$.
	Since $f$ is an isomorphism over a dense open subscheme of $X$, the function fields of $X$ and $Y$ are isomorphic over $k$.
	Moreover, $Y$ is of finite type over $k$.
	Hence, $\dim Y = \dim X = 3$ \cite[Theorem 5.22(1)]{Gortz/Wedhorn:2010}.
\end{remark}

\begin{lemma}
	\label{lem:appendix-generation-nilpotent}
	Let $V$ be a Noetherian algebraic space and $\iota\colon W \to V$ be a closed immersion with ideal $\mathcal{I}$.
	Suppose that $\mathcal{F}$ is a coherent $\mathcal{O}_V$-module supported in $|\iota|(|W|)$.
	Then $\mathcal{I}^n\mathcal{F} = 0$ for some $n \geq 1$.
	Moreover, $\mathcal{F}$ has a filtration $\mathcal{F} = \mathcal{F}_0 \supseteq \mathcal{F}_1 \supseteq \cdots \supseteq \mathcal{F}_n = 0$ by coherent submodules such that $\mathcal{F}_j/\mathcal{F}_{j+1} \cong \iota_\ast\mathcal{G}_j$ for coherent $\mathcal{O}_W$-modules $\mathcal{G}_j$.
\end{lemma}

\begin{proof}
	By \cite[\href{https://stacks.math.columbia.edu/tag/07UK}{Tag 07UK}]{StacksProject}, $\mathcal{I}^n\mathcal{F} = 0$ for some $n \geq 1$.
	Set $\mathcal{F}_j := \mathcal{I}^j\mathcal{F}$ and $\mathcal{G}_j := \iota^\ast(\mathcal{F}_j/\mathcal{F}_{j+1})$.
	By \cite[\href{https://stacks.math.columbia.edu/tag/07UD}{Tag 07UD}]{StacksProject}, $\mathcal{F}_j$ and $\mathcal{F}_j/\mathcal{F}_{j+1}$ are coherent.
	Since $\mathcal{I}$ annihilates $\mathcal{F}_j/\mathcal{F}_{j+1}$, the $\mathcal{O}_W$-module $\mathcal{G}_j$ is quasi-coherent and $\mathcal{F}_j/\mathcal{F}_{j+1} \cong \iota_\ast\mathcal{G}_j$ \cite[\href{https://stacks.math.columbia.edu/tag/04CJ}{Tag 04CJ}]{StacksProject}.
	Hence, $\mathcal{G}_j$ is of finite type \cite[\href{https://stacks.math.columbia.edu/tag/03DO}{Tag 03DO}]{StacksProject}.
	Thus, it is coherent \cite[\href{https://stacks.math.columbia.edu/tag/07UB}{Tag 07UB}]{StacksProject}.
\end{proof}

\begin{lemma}
	\label{lem:length}
	Let $(R,\mathfrak{m},k)$ be a Noetherian local ring with closed point $s$.
	Consider a proper morphism $g\colon V \to \operatorname{Spec}(R)$ of algebraic spaces.
	Suppose that there exists an object $B \in D^b_{\operatorname{coh},|g|^{-1}(\{s\})}(V)$ such that $\mathbf{R}\Gamma(V, B) \cong k$ in $D(R)$.
	Then $d(V \times_{\operatorname{Spec}(R)} \operatorname{Spec}(k)) = 1$.
\end{lemma}

\begin{proof}
	For an object $E$ of $D^b_{\operatorname{coh}}(R)$ whose cohomology modules have finite length, set
	\begin{displaymath}
		\lambda(E) := \sum_i (-1)^i \operatorname{length}_R H^i(E).
	\end{displaymath}
	The function $\lambda$ is additive on distinguished triangles of such objects.
	By \Cref{subsubsec:conventions-algebraic-spaces}, $V$ is Noetherian.
	Set $d := d(V \times_{\operatorname{Spec}(R)} \operatorname{Spec}(k))$.
	Denote by $q\colon V \times_{\operatorname{Spec}(R)} \operatorname{Spec}(k) \to V$ the projection.
	It is a closed immersion with image $|g|^{-1}(\{s\})$ \cite[\href{https://stacks.math.columbia.edu/tag/02YW}{Tags 02YW} and \href{https://stacks.math.columbia.edu/tag/03H4}{03H4}]{StacksProject}.
	For $C \in D^b_{\operatorname{coh},|g|^{-1}(\{s\})}(V)$, it follows from \Cref{lem:basic}\eqref{lem:basic-coh} that $\mathbf{R}g_\ast C \in D^b_{\operatorname{coh},\{s\}}(\operatorname{Spec}(R))$.
	Hence, by \Cref{lem:sites-affine}\eqref{lem:sites-affine-coherent}, \eqref{lem:sites-affine-support}, and \eqref{lem:sites-affine-global}, the cohomology modules of $\mathbf{R}\Gamma(V, C) \in D^b_{\operatorname{coh}}(R)$ have finite length.
	Consequently, $C \mapsto \lambda(\mathbf{R}\Gamma(V, C))$ is defined and additive on distinguished triangles of $D^b_{\operatorname{coh},|g|^{-1}(\{s\})}(V)$.

	Let $\mathcal{G}$ be a coherent module on $V \times_{\operatorname{Spec}(R)} \operatorname{Spec}(k)$.
	As $q$ is affine, $\mathbf{R}q_\ast\mathcal{G} = q_\ast\mathcal{G}$ \cite[\href{https://stacks.math.columbia.edu/tag/073H}{Tag 073H}]{StacksProject}.
	Hence, \eqref{eq:preliminaries-leray} gives
	\begin{displaymath}
		H^i(V, q_\ast\mathcal{G}) \cong H^i(V \times_{\operatorname{Spec}(R)} \operatorname{Spec}(k), \mathcal{G})
	\end{displaymath}
	as $R$-modules for all $i$.
	On the right-hand side, $R$ acts through $k$.
	Hence, lengths over $R$ are dimensions over $k$, and
	\begin{displaymath}
		\lambda(\mathbf{R}\Gamma(V, q_\ast\mathcal{G})) = \chi(V \times_{\operatorname{Spec}(R)} \operatorname{Spec}(k), \mathcal{G}) \in d\mathbb{Z}.
	\end{displaymath}
	By \Cref{lem:appendix-generation-nilpotent}, every coherent $\mathcal{O}_V$-module supported in $|g|^{-1}(\{s\})$ has a finite filtration with subquotients of the form $q_\ast\mathcal{G}$.
	The cohomology sheaves of $B$ are such modules.
	Therefore, additivity along the truncation triangles of $B$ gives
	\begin{displaymath}
		1 = \lambda(k) = \lambda(\mathbf{R}\Gamma(V, B)) = \sum_i (-1)^i \lambda(\mathbf{R}\Gamma(V, \mathcal{H}^i(B))) \in d\mathbb{Z}.
	\end{displaymath}
	Thus, $d = 1$.
\end{proof}

\begin{proposition}
	\label{prop:index-tests}
	Assume \Cref{setup:appendix}.
	Pick $x \in |X|$.
	Suppose that one of the following conditions holds:
	\begin{enumerate}[label=(\alph*), ref=\alph*]
		\item\label{prop:index-tests-closed}
		the residue field $\kappa(x)$ is algebraically closed (e.g.\ if $X$ is of finite type over an algebraically closed field and $x$ is a closed point);
		\item\label{prop:index-tests-dim}
		the fiber $Y \times_X \operatorname{Spec}(\kappa(x))$ has dimension at most two;
		\item\label{prop:index-tests-regular}
		the algebraic space $X$ is regular at $x$.
	\end{enumerate}
	Then $d(Y \times_X \operatorname{Spec}(\kappa(x))) = 1$.
\end{proposition}

\begin{proof}
	By \Cref{lem:basic}\eqref{lem:basic-unit}, $f$ is surjective.
	Hence, the fiber $Y \times_X \operatorname{Spec}(\kappa(x))$ is nonempty.

	In case \eqref{prop:index-tests-closed}, \Cref{lem:triangulated-index-point}\eqref{lem:triangulated-index-point-nonempty} gives a closed point $y$ of the fiber with $\kappa(y)$ finite over $\kappa(x)$.
	Since $\kappa(x)$ is algebraically closed, $\kappa(y) = \kappa(x)$.
	Hence, by \Cref{lem:triangulated-index-point}\eqref{lem:triangulated-index-point-rational}, $d(Y \times_X \operatorname{Spec}(\kappa(x))) = 1$.
	For the example in \eqref{prop:index-tests-closed}, let $X$ be of finite type over an algebraically closed field $k$ and $x$ be a closed point.
	Then $\operatorname{Spec}(\kappa(x)) \to X$ is a closed immersion \cite[\href{https://stacks.math.columbia.edu/tag/0AHB}{Tag 0AHB}]{StacksProject}.
	Hence, $\kappa(x)$ is a finitely generated $k$-algebra.
	By \cite[\href{https://stacks.math.columbia.edu/tag/00FV}{Tag 00FV}]{StacksProject}, it is finite over $k$.
	Since $k$ is algebraically closed, $\kappa(x) = k$.

	In cases \eqref{prop:index-tests-dim} and \eqref{prop:index-tests-regular}, we choose an affine scheme $U$, an \'{e}tale morphism $U \to X$, and a point $u \in U$ over $x$ such that $\kappa(x) \to \kappa(u)$ is an isomorphism \cite[\href{https://stacks.math.columbia.edu/tag/0BBP}{Tag 0BBP}]{StacksProject}.
	By \Cref{lem:sites-local}\eqref{lem:sites-local-affine}, $U$ is Noetherian.
	Hence, $\mathcal{O}_{U,u}$ is a Noetherian local ring.
	Denote by
	\begin{displaymath}
		p\colon Y \times_X \operatorname{Spec}(\mathcal{O}_{U,u}) \to \operatorname{Spec}(\mathcal{O}_{U,u})
	\end{displaymath}
	the projection.
	The composite $\operatorname{Spec}(\mathcal{O}_{U,u}) \to U \to X$ is flat.
	Hence, by \Cref{lem:preliminaries-flat-base-change}\eqref{lem:preliminaries-flat-base-change-proper}, $p$ is a proper morphism of Noetherian algebraic spaces which satisfies the condition of \Cref{def:unit-condition}.
	By \cite[\href{https://stacks.math.columbia.edu/tag/0EMX}{Tag 0EMX}]{StacksProject}, the composite
	\begin{displaymath}
		\operatorname{Spec}(\kappa(u)) \to \operatorname{Spec}(\mathcal{O}_{U,u}) \to X
	\end{displaymath}
	is a monomorphism representing $x$.
	Hence, the fiber of $p$ over the closed point $u$ is isomorphic to $Y \times_X \operatorname{Spec}(\kappa(x))$ over $\kappa(u) = \kappa(x)$.
	By \Cref{lem:length} and \Cref{lem:sites-affine}\eqref{lem:sites-affine-global}, it therefore suffices to find an object $B$ of $D^b_{\operatorname{coh}}(Y \times_X \operatorname{Spec}(\mathcal{O}_{U,u}))$ supported in $|p|^{-1}(\{u\})$ with $\mathbf{R}p_\ast B \cong \kappa(u)$.

	In case \eqref{prop:index-tests-dim}, the dimension of the fiber of $p$ over a point equals that of the fiber of $f$ over its image in $|X|$.
	See \cite[\href{https://stacks.math.columbia.edu/tag/0D4M}{Tags 0D4M} and \href{https://stacks.math.columbia.edu/tag/0D4N}{0D4N}]{StacksProject}.
	By \cite[\href{https://stacks.math.columbia.edu/tag/0D4Q}{Tag 0D4Q}]{StacksProject}, the set of points of $\operatorname{Spec}(\mathcal{O}_{U,u})$ over which this dimension exceeds two is closed.
	It does not contain the closed point $u$.
	Hence, it is empty.
	Applying \Cref{lem:cd2-surjective} to $p$, the closed subset $\{u\}$, and the object $\kappa(u)$, we obtain an object $B$ as required.

	In case \eqref{prop:index-tests-regular}, $\mathcal{O}_{U,u}$ is regular; see \Cref{subsec:preliminaries-local-rings-regularity}.
	Hence, $\kappa(u)$ has a finite resolution by finite free $\mathcal{O}_{U,u}$-modules \cite[\href{https://stacks.math.columbia.edu/tag/00O7}{Tag 00O7}]{StacksProject}.
	Thus, $B := \mathbf{L}p^\ast\kappa(u)$ is bounded.
	By \Cref{lem:basic}\eqref{lem:basic-pullback}, it has coherent cohomology sheaves and is supported in $|p|^{-1}(\{u\})$.
	Moreover, by \Cref{lem:basic}\eqref{lem:basic-unit}, $\mathbf{R}p_\ast B \cong \kappa(u)$.
\end{proof}

%%%%%%%%%%%%%%%%%%%%%%%%%%%%%%%%%%%%%
\section{Toric schemes}
\label{sec:toric_schemes}
%%%%%%%%%%%%%%%%%%%%%%%%%%%%%%%%%%%%%

\begin{reminder}
	\label{remind:cd2-toric}
	Let $N$ be a free abelian group of finite rank.
	Set $M := \operatorname{Hom}(N,\mathbb{Z})$ and $N_{\mathbb{R}} := N \otimes_{\mathbb{Z}} \mathbb{R}$.
	We regard the elements of $M$ as linear forms on $N_{\mathbb{R}}$.
	For $u \in M$, denote by $H_u^+$, $H_u^-$, and $H_u^0$ the sets of those $v \in N_{\mathbb{R}}$ with $u(v) \geq 0$, $u(v) \leq 0$, and $u(v) = 0$.
	We follow \cite[(1.2), (1.6), (3.1), (3.2), and Theorem 3.4]{Rohrer:2013} in the numbering of \href{https://arxiv.org/abs/1207.0605v2}{arXiv:1207.0605v2}.
	A \textbf{cone} is a subset $\sigma \subseteq N_{\mathbb{R}}$ which contains no line and consists of the linear combinations with nonnegative real coefficients of finitely many elements of $N$.
	Equivalently, $\sigma$ contains no line and is the intersection of finitely many sets $H_u^+$ with $u \in M$.
	The elements $m \in M$ with $\sigma \subseteq H_m^+$ form a finitely generated monoid $S_\sigma$.
	A \textbf{face} of $\sigma$ is a subset $\sigma \cap H_m^0$ with $m \in S_\sigma$.
	Faces of cones are cones.
	A \textbf{fan} is a finite set $\Delta$ of cones such that, for all $\sigma, \sigma^\prime \in \Delta$, the intersection $\sigma \cap \sigma^\prime$ is a face of $\sigma$ and every face of $\sigma$ lies in $\Delta$.
	A \textbf{refinement} of a fan $\Delta$ is a fan $\Delta^\prime$ such that every cone of $\Delta^\prime$ is contained in a cone of $\Delta$ and the union of the cones of $\Delta^\prime$ equals the union of the cones of $\Delta$.

	For a ring $\Lambda$ and a cone $\sigma$, the monoid algebra $\Lambda[S_\sigma]$ is the free $\Lambda$-module on the symbols $\chi^m$ with $m \in S_\sigma$.
	Its multiplication is given by $\chi^m\chi^{m^\prime} = \chi^{m+m^\prime}$.
	Set $U_\sigma := \operatorname{Spec}(\mathbb{Z}[S_\sigma])$.
	Then
	\begin{displaymath}
		U_\sigma \times_{\operatorname{Spec}(\mathbb{Z})} \operatorname{Spec}(\Lambda) = \operatorname{Spec}(\Lambda[S_\sigma]).
	\end{displaymath}
	For a face $\tau$ of $\sigma$, the inclusion $S_\sigma \subseteq S_\tau$ induces an open immersion $U_\tau \to U_\sigma$.
	Let $\Delta$ be a fan.
	The \textbf{toric scheme} $X_\Delta$ is the scheme obtained by gluing $U_\sigma$ for $\sigma \in \Delta$ along these open immersions.
	It is separated and of finite type over $\mathbb{Z}$.
	Moreover, every $U_\sigma$ is an open subscheme of $X_\Delta$, and $U_\sigma \cap U_{\sigma^\prime} = U_{\sigma \cap \sigma^\prime}$ for all $\sigma, \sigma^\prime \in \Delta$.
	Hence, $X_\Delta \times_{\operatorname{Spec}(\mathbb{Z})} B$ is a Noetherian algebraic space for every Noetherian algebraic space $B$ (see \Cref{subsubsec:conventions-algebraic-spaces}).
\end{reminder}

\begin{lemma}
	\label{lem:cd2-toric-cones}
	Assume the notation of \Cref{remind:cd2-toric}.
	Let $\sigma$ be a cone and $u \in M$.
	Then the following hold:
	\begin{enumerate}[label=(\arabic*), ref=\arabic*]
		\item\label{lem:cd2-toric-cones-face}
		If $u \in S_\sigma$, then $S_{\sigma \cap H_u^0}$ consists of the elements $m - pu$ with $m \in S_\sigma$ and $p \geq 0$ an integer.
		In this case, $U_{\sigma \cap H_u^0}$ is the open subscheme of $U_\sigma$ on which $\chi^u$ is invertible.
		\item\label{lem:cd2-toric-cones-integral}
		For every $m \in S_{\sigma \cap H_u^+}$, there exist integers $q \geq 1$ and $p \geq 0$ with $qm - pu \in S_\sigma$.
		\item\label{lem:cd2-toric-cones-cover}
		We have $S_{\sigma \cap H_u^0} = S_{\sigma \cap H_u^+} \cup S_{\sigma \cap H_u^-}$ and $S_\sigma = S_{\sigma \cap H_u^+} \cap S_{\sigma \cap H_u^-}$.
	\end{enumerate}
\end{lemma}

\begin{proof}
	By the second description of cones in \Cref{remind:cd2-toric}, the sets $\sigma \cap H_u^+$, $\sigma \cap H_u^- = \sigma \cap H_{-u}^+$, and $\sigma \cap H_u^0 = \sigma \cap H_u^+ \cap H_{-u}^+$ are cones.
	Choose elements $v_1,\ldots,v_k \in N$ whose linear combinations with nonnegative real coefficients form $\sigma$.
	An element of $M$ lies in $S_\sigma$ if, and only if, it is nonnegative at $v_1,\ldots,v_k$.
	\begin{enumerate}[label=(\arabic*), ref=\arabic*]
		\item
		Suppose that $u \in S_\sigma$.
		Since $S_\sigma \subseteq S_{\sigma \cap H_u^0}$ and $-u \in S_{\sigma \cap H_u^0}$, the elements $m - pu$ lie in $S_{\sigma \cap H_u^0}$.
		Conversely, let $w \in S_{\sigma \cap H_u^0}$.
		Choose an integer $p \geq 0$ with $p \geq -w(v_j)$ for all $j$.
		If $u(v_j) = 0$, then $v_j \in \sigma \cap H_u^0$ and $(w + pu)(v_j) = w(v_j) \geq 0$.
		Otherwise, $u(v_j) \geq 1$ because $u(v_j)$ is a nonnegative integer, and $(w + pu)(v_j) \geq w(v_j) + p \geq 0$.
		Hence, $w + pu \in S_\sigma$ and $w = (w + pu) - pu$.
		It follows that $\mathbb{Z}[S_{\sigma \cap H_u^0}]$ is the localization of $\mathbb{Z}[S_\sigma]$ at $\chi^u$.
		\item
		Let $m \in S_{\sigma \cap H_u^+}$.
		Denote by $J_+$ and $J_-$ the sets of indices $j$ with $u(v_j) > 0$ and $u(v_j) < 0$.
		For $i \in J_+$ and $j \in J_-$, the elements $v_i$ and $u(v_i)v_j - u(v_j)v_i$ lie in $\sigma \cap H_u^+$.
		Hence, $m(v_i) \geq 0$ and $u(v_i)m(v_j) - u(v_j)m(v_i) \geq 0$.
		Dividing the second inequality by $-u(v_i)u(v_j) > 0$ gives
		\begin{displaymath}
			\frac{m(v_j)}{u(v_j)} \leq \frac{m(v_i)}{u(v_i)}.
		\end{displaymath}
		Let $t$ be the largest of the rational numbers $0$ and $m(v_j)/u(v_j)$ with $j \in J_-$.
		Then $t \leq m(v_i)/u(v_i)$ for all $i \in J_+$.
		Thus, for all $j \in J_+ \cup J_-$, we have
		\begin{displaymath}
			(m - tu)(v_j) = u(v_j)(m(v_j)/u(v_j) - t) \geq 0.
		\end{displaymath}
		Moreover, if $u(v_j) = 0$, then $v_j \in \sigma \cap H_u^+$ and $(m - tu)(v_j) = m(v_j) \geq 0$.
		Write $t = p/q$ with integers $q \geq 1$ and $p \geq 0$.
		Then $qm - pu$ is nonnegative at $v_1,\ldots,v_k$.
		\item
		Let $m \in S_{\sigma \cap H_u^0}$.
		Suppose that there exist $v \in \sigma \cap H_u^+$ and $w \in \sigma \cap H_u^-$ with $m(v) < 0$ and $m(w) < 0$.
		Then $v$ and $w$ do not lie in $H_u^0$.
		Hence, $u(v) > 0 > u(w)$.
		Thus, $u(v)w - u(w)v$ lies in $\sigma \cap H_u^0$, and $m$ is negative at this element.
		This is a contradiction.
		Consequently, $m$ lies in $S_{\sigma \cap H_u^+}$ or in $S_{\sigma \cap H_u^-}$.
		The reverse inclusion holds because $\sigma \cap H_u^0$ is contained in $\sigma \cap H_u^+$ and in $\sigma \cap H_u^-$.
		The second equality holds because $\sigma = (\sigma \cap H_u^+) \cup (\sigma \cap H_u^-)$.
	\end{enumerate}
\end{proof}

\begin{lemma}
	\label{lem:cd2-toric-cut}
	Assume the notation of \Cref{remind:cd2-toric}.
	Let $\Delta$ be a fan and $u \in M$.
	Denote by $\Delta_u$ the set of the subsets $\sigma \cap H_u^s$ of $N_{\mathbb{R}}$ with $\sigma \in \Delta$ and $s \in \{+,-,0\}$.
	Then $\Delta_u$ is a refinement of $\Delta$.
\end{lemma}

\begin{proof}
	As in the proof of \Cref{lem:cd2-toric-cones}, the elements of $\Delta_u$ are cones.
	By construction, every element of $\Delta_u$ is contained in a cone of $\Delta$, and $\sigma = (\sigma \cap H_u^+) \cup (\sigma \cap H_u^-)$ for $\sigma \in \Delta$.
	Hence, it remains to show that $\Delta_u$ is a fan.

	Let $\sigma, \sigma^\prime \in \Delta$ and $s, s^\prime \in \{+,-,0\}$.
	Then $\rho := \sigma \cap \sigma^\prime$ lies in $\Delta$, and $\rho = \sigma \cap H_m^0$ for some $m \in S_\sigma$.
	If $s = s^\prime$, then
	\begin{displaymath}
		(\sigma \cap H_u^s) \cap (\sigma^\prime \cap H_u^{s^\prime}) = \rho \cap H_u^s = (\sigma \cap H_u^s) \cap H_m^0.
	\end{displaymath}
	This is an element of $\Delta_u$ and a face of $\sigma \cap H_u^s$.
	If $s \neq s^\prime$, then $H_u^s \cap H_u^{s^\prime} = H_u^0$, and the intersection above is the element $\rho \cap H_u^0$ of $\Delta_u$.
	Set $m^\prime := m$ if $s = 0$, $m^\prime := m + u$ if $s = +$, and $m^\prime := m - u$ if $s = -$.
	Then $m^\prime$ lies in $S_{\sigma \cap H_u^s}$, and it vanishes at an element $v$ of $\sigma \cap H_u^s$ if, and only if, $m(v) = 0$ and $u(v) = 0$.
	Hence, $\rho \cap H_u^0 = (\sigma \cap H_u^s) \cap H_{m^\prime}^0$ is a face of $\sigma \cap H_u^s$.
	By symmetry, the intersection of two elements of $\Delta_u$ is an element of $\Delta_u$ and a face of both.

	Let $\sigma \in \Delta$ and $m \in S_{\sigma \cap H_u^+}$.
	By \Cref{lem:cd2-toric-cones}\eqref{lem:cd2-toric-cones-integral}, there exist integers $q \geq 1$ and $p \geq 0$ such that $m^\prime := qm - pu$ lies in $S_\sigma$.
	For $v \in \sigma \cap H_u^+$, both summands of $qm(v) = m^\prime(v) + pu(v)$ are nonnegative.
	Hence, if $p = 0$, then the face $\sigma \cap H_u^+ \cap H_m^0$ of $\sigma \cap H_u^+$ equals $(\sigma \cap H_{m^\prime}^0) \cap H_u^+$.
	If $p > 0$, then this face equals $(\sigma \cap H_{m^\prime}^0) \cap H_u^0$.
	Since $\sigma \cap H_{m^\prime}^0$ is a face of $\sigma$, it lies in $\Delta$.
	Thus, every face of $\sigma \cap H_u^+$ lies in $\Delta_u$.
	Since $H_u^- = H_{-u}^+$ and $\Delta_u = \Delta_{-u}$, every face of $\sigma \cap H_u^-$ lies in $\Delta_u$ as well.
	Finally, let $m \in S_{\sigma \cap H_u^0}$.
	By \Cref{lem:cd2-toric-cones}\eqref{lem:cd2-toric-cones-cover}, $m$ lies in $S_{\sigma \cap H_u^s}$ for $s = +$ or $s = -$.
	We have seen that the face $\sigma \cap H_u^s \cap H_m^0$ of $\sigma \cap H_u^s$ is of the form $\rho \cap H_u^{s^\prime}$ with $\rho \in \Delta$.
	Hence,
	\begin{displaymath}
		\sigma \cap H_u^0 \cap H_m^0 = \rho \cap H_u^{s^\prime} \cap H_u^0 = \rho \cap H_u^0
	\end{displaymath}
	lies in $\Delta_u$.
\end{proof}

\begin{lemma}
	\label{lem:cd2-toric-refinement}
	Assume the notation of \Cref{remind:cd2-toric} and \Cref{lem:cd2-toric-cut}.
	Let $\Delta^\prime$ be a refinement of a fan $\Delta$.
	For $u_1,\ldots,u_r \in M$, define $\Delta_{u_1,\ldots,u_r} := (\Delta_{u_1,\ldots,u_{r-1}})_{u_r}$ and $\Delta^\prime_{u_1,\ldots,u_r} := (\Delta^\prime_{u_1,\ldots,u_{r-1}})_{u_r}$ inductively.
	Then there exist an integer $r \geq 1$ and elements $u_1,\ldots,u_r \in M$ with $\Delta_{u_1,\ldots,u_r} = \Delta^\prime_{u_1,\ldots,u_r}$.
\end{lemma}

\begin{proof}
	By induction on $r$, the elements of $\Delta_{u_1,\ldots,u_r}$ are the sets $\sigma \cap H_{u_1}^{s_1} \cap \cdots \cap H_{u_r}^{s_r}$ with $\sigma \in \Delta$ and $s_1,\ldots,s_r \in \{+,-,0\}$.
	The same holds for $\Delta^\prime$.
	For every $\tau \in \Delta^\prime$, choose a finite subset $A_\tau \subseteq M$ such that $\tau$ is the intersection of the sets $H_u^+$ with $u \in A_\tau$.
	Let $u_1,\ldots,u_r$ be the elements of the union of $\{0\}$ and the sets $A_\tau$ with $\tau \in \Delta^\prime$.

	Pick $\tau \in \Delta^\prime$, a cone $\sigma \in \Delta$ containing $\tau$, and $s_1,\ldots,s_r \in \{+,-,0\}$.
	Set $s^\prime_i := 0$ if $u_i \in A_\tau$ and $s_i \neq +$, and $s^\prime_i := s_i$ otherwise.
	Then $H_{u_i}^{s_i} \cap H_{u_i}^+ = H_{u_i}^{s^\prime_i}$ for $u_i \in A_\tau$.
	Hence,
	\begin{displaymath}
		\tau \cap H_{u_1}^{s_1} \cap \cdots \cap H_{u_r}^{s_r} = \sigma \cap \tau \cap H_{u_1}^{s_1} \cap \cdots \cap H_{u_r}^{s_r} = \sigma \cap H_{u_1}^{s^\prime_1} \cap \cdots \cap H_{u_r}^{s^\prime_r}.
	\end{displaymath}
	Thus, $\Delta^\prime_{u_1,\ldots,u_r} \subseteq \Delta_{u_1,\ldots,u_r}$.

	Conversely, pick $\sigma \in \Delta$ and $s_1,\ldots,s_r \in \{+,-,0\}$.
	Set $C := \sigma \cap H_{u_1}^{s_1} \cap \cdots \cap H_{u_r}^{s_r}$.
	It suffices to find a cone $\tau \in \Delta^\prime$ with $C \subseteq \tau \subseteq \sigma$.
	Indeed, then
	\begin{displaymath}
		C = \tau \cap C = \tau \cap H_{u_1}^{s_1} \cap \cdots \cap H_{u_r}^{s_r}
	\end{displaymath}
	lies in $\Delta^\prime_{u_1,\ldots,u_r}$.
	We first show that every $v \in \sigma$ lies in a cone of $\Delta^\prime$ contained in $\sigma$.
	Choose $\tau \in \Delta^\prime$ containing $v$ and $\sigma^\prime \in \Delta$ containing $\tau$.
	Write $\sigma \cap \sigma^\prime = \sigma^\prime \cap H_m^0$ with $m \in S_{\sigma^\prime}$.
	Then $m \in S_\tau$, and the face $\tau \cap H_m^0 = \tau \cap \sigma$ of $\tau$ lies in $\Delta^\prime$, contains $v$, and is contained in $\sigma$.
	Next, let $\tau \in \Delta^\prime$ be a cone with $\tau \subseteq \sigma$ and $C \not\subseteq \tau$.
	Then $C \not\subseteq H_{u_i}^+$ for some $u_i \in A_\tau$.
	Hence, $s_i = -$, and $C \cap \tau$ is contained in $H_{u_i}^0$.
	Moreover, this linear subspace does not contain $C$.

	Suppose that no cone $\tau \in \Delta^\prime$ with $\tau \subseteq \sigma$ contains $C$.
	Then $C$ is contained in a union $L_1 \cup \cdots \cup L_k$ of linear subspaces of $N_{\mathbb{R}}$ none of which contains $C$.
	Choose such subspaces with $k$ minimal.
	Then $k \geq 2$, and there exist elements $v \in C$ outside $L_2 \cup \cdots \cup L_k$ and $w \in C$ outside $L_1$.
	In particular, $v \in L_1$.
	The elements $v + nw$ with $n \geq 1$ an integer lie in $C$ and not in $L_1$.
	Hence, two of these elements lie in the same subspace $L_j$ with $j \geq 2$.
	Then $w \in L_j$.
	Consequently, $v \in L_j$.
	This contradicts the choice of $v$.
\end{proof}

\begin{lemma}
	\label{lem:cd2-toric-morphism}
	Assume the notation of \Cref{remind:cd2-toric}.
	Let $\Delta^\prime$ be a refinement of a fan $\Delta$.
	Then the following hold:
	\begin{enumerate}[label=(\arabic*), ref=\arabic*]
		\item\label{lem:cd2-toric-morphism-glue}
		There exists a unique morphism $f\colon X_{\Delta^\prime} \to X_\Delta$ with the following property.
		For all $\tau \in \Delta^\prime$ and $\sigma \in \Delta$ with $\tau \subseteq \sigma$, the restriction of $f$ to $U_\tau$ is the composite of the morphism $U_\tau \to U_\sigma$ induced by $S_\sigma \subseteq S_\tau$ with the inclusion of $U_\sigma$ into $X_\Delta$.
		\item\label{lem:cd2-toric-morphism-preimage}
		For every $\sigma \in \Delta$, the open subscheme $X_{\Delta^\prime} \times_{X_\Delta} U_\sigma$ of $X_{\Delta^\prime}$ is the union of the open subschemes $U_\tau$ with $\tau \in \Delta^\prime$ and $\tau \subseteq \sigma$.
		\item\label{lem:cd2-toric-morphism-composite}
		Let $\Delta^{\prime\prime}$ be a refinement of $\Delta^\prime$ and $f^\prime\colon X_{\Delta^{\prime\prime}} \to X_{\Delta^\prime}$ be the morphism of \eqref{lem:cd2-toric-morphism-glue}.
		Then $\Delta^{\prime\prime}$ is a refinement of $\Delta$, and $f \circ f^\prime$ is the morphism of \eqref{lem:cd2-toric-morphism-glue} for $\Delta^{\prime\prime}$ and $\Delta$.
	\end{enumerate}
\end{lemma}

\begin{proof}
	\hfill
	\begin{enumerate}[label=(\arabic*), ref=\arabic*]
		\item
		Let $\tau \in \Delta^\prime$ and $\sigma, \sigma^\prime \in \Delta$ with $\tau \subseteq \sigma \cap \sigma^\prime$.
		Then $S_\sigma \subseteq S_{\sigma \cap \sigma^\prime} \subseteq S_\tau$.
		Hence, the composite $U_\tau \to U_\sigma \to X_\Delta$ factors through the open subscheme $U_{\sigma \cap \sigma^\prime}$ of $X_\Delta$, and it agrees with the composite $U_\tau \to U_{\sigma^\prime} \to X_\Delta$.
		Denote this morphism by $f_\tau\colon U_\tau \to X_\Delta$.
		For a face $\tau^\prime$ of $\tau$, the inclusions $S_\sigma \subseteq S_\tau \subseteq S_{\tau^\prime}$ show that $f_\tau$ restricts to $f_{\tau^\prime}$ on $U_{\tau^\prime}$.
		Since $U_\tau \cap U_{\tau^{\prime\prime}} = U_{\tau \cap \tau^{\prime\prime}}$ for all $\tau, \tau^{\prime\prime} \in \Delta^\prime$, these morphisms glue to a unique morphism $f$.
		\item
		Let $\tau \in \Delta^\prime$.
		If $\tau \subseteq \sigma$, then $f$ maps $U_\tau$ into $U_\sigma$.
		In general, choose $\sigma^\prime \in \Delta$ containing $\tau$.
		Write $\sigma \cap \sigma^\prime = \sigma^\prime \cap H_m^0$ with $m \in S_{\sigma^\prime}$.
		Then $f$ maps $U_\tau$ into $U_{\sigma^\prime}$, and $U_\sigma \cap U_{\sigma^\prime} = U_{\sigma \cap \sigma^\prime}$ is the open subscheme of $U_{\sigma^\prime}$ on which $\chi^m$ is invertible (see \Cref{lem:cd2-toric-cones}\eqref{lem:cd2-toric-cones-face}).
		Hence, $U_\tau \times_{X_\Delta} U_\sigma$ is the open subscheme of $U_\tau$ on which $\chi^m$ is invertible.
		Since $m \in S_\tau$, it follows from \Cref{lem:cd2-toric-cones}\eqref{lem:cd2-toric-cones-face} that this open subscheme is $U_{\tau \cap H_m^0}$.
		The face $\tau \cap H_m^0 = \tau \cap \sigma$ of $\tau$ is a cone of $\Delta^\prime$ contained in $\sigma$.
		Since $X_{\Delta^\prime}$ is covered by $U_\tau$ with $\tau \in \Delta^\prime$, the claim follows.
		\item
		The cones of $\Delta^{\prime\prime}$ are contained in cones of $\Delta^\prime$, which are contained in cones of $\Delta$.
		Moreover, the three fans have the same union of cones.
		Let $\rho \in \Delta^{\prime\prime}$, $\tau \in \Delta^\prime$, and $\sigma \in \Delta$ with $\rho \subseteq \tau \subseteq \sigma$.
		On $U_\rho$, $f \circ f^\prime$ is induced by the inclusions $S_\sigma \subseteq S_\tau \subseteq S_\rho$.
		By the proof of \eqref{lem:cd2-toric-morphism-glue}, the composite of $U_\rho \to U_\sigma$ with the inclusion of $U_\sigma$ into $X_\Delta$ is the same for all cones $\sigma \in \Delta$ containing $\rho$.
		Hence, the uniqueness in \eqref{lem:cd2-toric-morphism-glue} gives the claim.
	\end{enumerate}
\end{proof}

\begin{lemma}
	\label{lem:cd2-toric-step}
	Assume the notation of \Cref{remind:cd2-toric}.
	Let $\Delta$ be a fan, $u \in M$, and $B$ be a Noetherian algebraic space.
	Denote by $g\colon X_{\Delta_u} \to X_\Delta$ the morphism of \Cref{lem:cd2-toric-morphism}\eqref{lem:cd2-toric-morphism-glue} for the refinement $\Delta_u$ of \Cref{lem:cd2-toric-cut}.
	Then
	\begin{displaymath}
		g \times \operatorname{id}_B\colon X_{\Delta_u} \times_{\operatorname{Spec}(\mathbb{Z})} B \to X_\Delta \times_{\operatorname{Spec}(\mathbb{Z})} B
	\end{displaymath}
	is a proper morphism of Noetherian algebraic spaces which satisfies the condition of \Cref{def:unit-condition}.
	Moreover, the fibers of $g \times \operatorname{id}_B$ have dimension at most one.
\end{lemma}

\begin{proof}
	Fix $\sigma \in \Delta$.
	Let $\tau \in \Delta_u$ be a cone contained in $\sigma$.
	Then $\tau \subseteq \sigma \cap H_u^s$ for some $s \in \{+,-,0\}$.
	Since $\Delta_u$ is a fan, $\tau = \tau \cap (\sigma \cap H_u^s)$ is a face of $\sigma \cap H_u^s$.
	Moreover, $\sigma \cap H_u^0$ is a face of $\sigma \cap H_u^+$.
	Hence, by \Cref{lem:cd2-toric-morphism}\eqref{lem:cd2-toric-morphism-preimage}, $X_{\Delta_u} \times_{X_\Delta} U_\sigma$ is the union of the open subschemes $U_{\sigma \cap H_u^+}$ and $U_{\sigma \cap H_u^-}$.
	The intersection of these two open subschemes is $U_{\sigma \cap H_u^0}$.

	We write $\mathbb{P}^1_{\mathbb{Z}}$ as the union of the open subschemes $\operatorname{Spec}(\mathbb{Z}[t])$ and $\operatorname{Spec}(\mathbb{Z}[t^{-1}])$ with intersection $\operatorname{Spec}(\mathbb{Z}[t,t^{-1}])$.
	See \cite[\href{https://stacks.math.columbia.edu/tag/01NG}{Tag 01NG}]{StacksProject}.
	Consider the homomorphisms of $\mathbb{Z}[S_\sigma]$-algebras
	\begin{displaymath}
		\mathbb{Z}[S_\sigma][t] \to \mathbb{Z}[S_{\sigma \cap H_u^+}], \quad \mathbb{Z}[S_\sigma][t^{-1}] \to \mathbb{Z}[S_{\sigma \cap H_u^-}], \quad \mathbb{Z}[S_\sigma][t,t^{-1}] \to \mathbb{Z}[S_{\sigma \cap H_u^0}]
	\end{displaymath}
	which map $t$ to $\chi^u$ and $t^{-1}$ to $\chi^{-u}$.
	By \Cref{lem:cd2-toric-cones}\eqref{lem:cd2-toric-cones-face}, the third is a localization of the first and of the second.
	Hence, the induced morphisms of spectra glue to a morphism
	\begin{displaymath}
		h\colon X_{\Delta_u} \times_{X_\Delta} U_\sigma \to U_\sigma \times_{\operatorname{Spec}(\mathbb{Z})} \mathbb{P}^1_{\mathbb{Z}}
	\end{displaymath}
	over $U_\sigma$.
	By \Cref{lem:cd2-toric-cones}\eqref{lem:cd2-toric-cones-face} for the cone $\sigma \cap H_u^-$ and $-u$, the open subscheme of $U_{\sigma \cap H_u^-}$ on which $\chi^{-u}$ is invertible is $U_{\sigma \cap H_u^0}$.
	Thus, the open subscheme of the source of $h$ lying over $U_\sigma \times_{\operatorname{Spec}(\mathbb{Z})} \operatorname{Spec}(\mathbb{Z}[t])$ is $U_{\sigma \cap H_u^+}$.
	Similarly, the open subscheme lying over $U_\sigma \times_{\operatorname{Spec}(\mathbb{Z})} \operatorname{Spec}(\mathbb{Z}[t^{-1}])$ is $U_{\sigma \cap H_u^-}$.
	By \Cref{lem:cd2-toric-cones}\eqref{lem:cd2-toric-cones-integral}, every $\chi^m$ with $m \in S_{\sigma \cap H_u^+}$ satisfies an equation $(\chi^m)^k = \chi^{km-lu}(\chi^u)^l$ with $k \geq 1$, $l \geq 0$, and $km - lu \in S_\sigma$.
	Since $S_{\sigma \cap H_u^+}$ is finitely generated, the first homomorphism above is finite \cite[\href{https://stacks.math.columbia.edu/tag/02JJ}{Tag 02JJ}]{StacksProject}.
	Replacing $u$ by $-u$, the second homomorphism is finite as well.
	Consequently, $h$ is finite \cite[\href{https://stacks.math.columbia.edu/tag/01WI}{Tag 01WI}]{StacksProject}.

	By \cite[\href{https://stacks.math.columbia.edu/tag/01WN}{Tags 01WN}, \href{https://stacks.math.columbia.edu/tag/01WC}{01WC}, and \href{https://stacks.math.columbia.edu/tag/01W3}{01W3}]{StacksProject}, the composite of $h$ with the projection $U_\sigma \times_{\operatorname{Spec}(\mathbb{Z})} \mathbb{P}^1_{\mathbb{Z}} \to U_\sigma$ is proper.
	Hence, $g$ is proper \cite[\href{https://stacks.math.columbia.edu/tag/01W2}{Tag 01W2}]{StacksProject}.
	Thus, its base change $g \times \operatorname{id}_B$ is a proper morphism of Noetherian algebraic spaces \cite[\href{https://stacks.math.columbia.edu/tag/04WP}{Tag 04WP}]{StacksProject}.
	Pick a point $x$ of $X_\Delta \times_{\operatorname{Spec}(\mathbb{Z})} B$.
	The composite
	\begin{displaymath}
		\operatorname{Spec}(\kappa(x)) \to X_\Delta \times_{\operatorname{Spec}(\mathbb{Z})} B \to X_\Delta
	\end{displaymath}
	factors through $U_\sigma$ for some $\sigma \in \Delta$.
	Then the fiber of $g \times \operatorname{id}_B$ over $x$ is isomorphic to $(X_{\Delta_u} \times_{X_\Delta} U_\sigma) \times_{U_\sigma} \operatorname{Spec}(\kappa(x))$.
	By the above and \cite[\href{https://stacks.math.columbia.edu/tag/01WL}{Tag 01WL}]{StacksProject}, this scheme is the union of two open subschemes which are finite over $\operatorname{Spec}(\kappa(x)[t])$ and over $\operatorname{Spec}(\kappa(x)[t^{-1}])$.
	Hence, its dimension is at most one \cite[\href{https://stacks.math.columbia.edu/tag/00OJ}{Tags 00OJ} and \href{https://stacks.math.columbia.edu/tag/00OP}{00OP}]{StacksProject}.

	It remains to prove the claim on the unit.
	Choose a surjective \'{e}tale morphism $\operatorname{Spec}(\Lambda) \to B$ with $\Lambda$ a Noetherian ring (see \Cref{lem:sites-local}\eqref{lem:sites-local-affine}).
	The induced morphisms $\operatorname{Spec}(\Lambda[S_\sigma]) \to X_\Delta \times_{\operatorname{Spec}(\mathbb{Z})} B$ with $\sigma \in \Delta$ are \'{e}tale and jointly surjective.
	The base change of $g \times \operatorname{id}_B$ along such a morphism is the projection
	\begin{displaymath}
		p\colon (X_{\Delta_u} \times_{X_\Delta} U_\sigma) \times_{\operatorname{Spec}(\mathbb{Z})} \operatorname{Spec}(\Lambda) \to \operatorname{Spec}(\Lambda[S_\sigma]).
	\end{displaymath}
	Complete the unit of $g \times \operatorname{id}_B$ to a distinguished triangle with third object $C$.
	By \Cref{lem:preliminaries-flat-base-change}\eqref{lem:preliminaries-flat-base-change-iso} and \eqref{lem:preliminaries-flat-base-change-unit}, $C|_{\operatorname{Spec}(\Lambda[S_\sigma])}$ is the third object of such a triangle for the unit of $p$.
	Hence, by \Cref{lem:sites-local}\eqref{lem:sites-local-zero}, it suffices to show that $p$ satisfies the condition of \Cref{def:unit-condition} for every $\sigma \in \Delta$.

	Denote by $W$ the source of $p$.
	It is the union of two affine open subschemes with rings $\Lambda[S_{\sigma \cap H_u^+}]$ and $\Lambda[S_{\sigma \cap H_u^-}]$ whose intersection is affine with ring $\Lambda[S_{\sigma \cap H_u^0}]$.
	By \Cref{lem:sites-affine}\eqref{lem:sites-affine-equivalence} and \eqref{lem:sites-affine-global}, it suffices to show that $\Lambda[S_\sigma] \to \Gamma(W,\mathcal{O}_W)$ is an isomorphism and that $H^i(W,\mathcal{O}_W) = 0$ for all $i > 0$.
	By \Cref{lem:sites-comparison}\eqref{lem:sites-comparison-equivalence}, these modules may be computed on the Zariski site.
	The higher cohomology of quasi-coherent modules on affine schemes vanishes \cite[\href{https://stacks.math.columbia.edu/tag/01XB}{Tag 01XB}]{StacksProject}.
	Hence, by the Mayer--Vietoris sequence \cite[\href{https://stacks.math.columbia.edu/tag/01EB}{Tag 01EB}]{StacksProject}, the modules $H^i(W_{\textrm{Zar}},\mathcal{O}_{W_{\textrm{Zar}}})$ are the cohomology modules of the complex
	\begin{displaymath}
		\Lambda[S_{\sigma \cap H_u^+}] \oplus \Lambda[S_{\sigma \cap H_u^-}] \to \Lambda[S_{\sigma \cap H_u^0}]
	\end{displaymath}
	in degrees $0$ and $1$ whose differential is the difference of the two inclusions.
	The three modules are free on subsets of the basis $\chi^m$ with $m \in S_{\sigma \cap H_u^0}$ of the third.
	By \Cref{lem:cd2-toric-cones}\eqref{lem:cd2-toric-cones-cover}, the differential is therefore surjective, and its kernel is the image of the diagonal map from $\Lambda[S_\sigma]$.
\end{proof}

\begin{lemma}
	\label{lem:cd2-composition}
	Let $a\colon V \to W$ and $b\colon W \to X$ be proper morphisms of Noetherian algebraic spaces and $T \subseteq |X|$ be a closed subset.
	Suppose that $\Phi^{|b|^{-1}(T)}_a$ is an equivalence.
	Then $\Phi^T_{b \circ a}$ is an equivalence if, and only if, $\Phi^T_b$ is an equivalence.
\end{lemma}

\begin{proof}
	Set $\mathcal{A} := D^b_{\operatorname{coh},|b \circ a|^{-1}(T)}(V)$ and $\mathcal{B} := D^b_{\operatorname{coh},|b|^{-1}(T)}(W)$.
	Denote by $Q_a$, $Q_{\mathcal{A}}$, and $Q_{\mathcal{B}}$ the quotient functors of $\mathcal{A}$ by $\ker(\mathbf{R}a_\ast)$, of $\mathcal{A}$ by $\ker(\mathbf{R}(b \circ a)_\ast)$, and of $\mathcal{B}$ by $\ker(\mathbf{R}b_\ast)$.
	Write $\Phi := \Phi^{|b|^{-1}(T)}_a$.
	It is a functor from $\mathcal{A}/\ker(\mathbf{R}a_\ast)$ to $\mathcal{B}$ with $\Phi \circ Q_a = \mathbf{R}a_\ast$ (see \Cref{def:supported-functor}).
	Since $\mathbf{R}(b \circ a)_\ast \cong \mathbf{R}b_\ast \circ \mathbf{R}a_\ast$, an object $A$ of $\mathcal{A}$ lies in $\ker(\mathbf{R}(b \circ a)_\ast)$ if, and only if, $\mathbf{R}a_\ast A$ lies in $\ker(\mathbf{R}b_\ast)$.
	In particular, $\ker(\mathbf{R}a_\ast) \cap \mathcal{A}$ is contained in $\ker(\mathbf{R}(b \circ a)_\ast)$.
	Hence, by \Cref{lem:preliminaries-verdier}\eqref{lem:preliminaries-verdier-universal}, there exist exact functors
	\begin{displaymath}
		\begin{aligned}
			\Psi\colon \mathcal{A}/\ker(\mathbf{R}(b \circ a)_\ast) &\to \mathcal{B}/\ker(\mathbf{R}b_\ast),
			\\ P\colon \mathcal{A}/\ker(\mathbf{R}a_\ast) &\to \mathcal{A}/\ker(\mathbf{R}(b \circ a)_\ast)
		\end{aligned}
	\end{displaymath}
	with $\Psi \circ Q_{\mathcal{A}} = Q_{\mathcal{B}} \circ \mathbf{R}a_\ast$ and $P \circ Q_a = Q_{\mathcal{A}}$.
	By \Cref{lem:preliminaries-verdier}\eqref{lem:preliminaries-verdier-natural}, the isomorphism
	\begin{displaymath}
		\Phi^T_b \circ \Psi \circ Q_{\mathcal{A}} = \mathbf{R}b_\ast \circ \mathbf{R}a_\ast \cong \mathbf{R}(b \circ a)_\ast = \Phi^T_{b \circ a} \circ Q_{\mathcal{A}}
	\end{displaymath}
	is an isomorphism $\Phi^T_b \circ \Psi \cong \Phi^T_{b \circ a}$.
	Therefore, it suffices to show that $\Psi$ is an equivalence.

	We have
	\begin{displaymath}
		\Psi \circ P \circ Q_a = Q_{\mathcal{B}} \circ \mathbf{R}a_\ast = Q_{\mathcal{B}} \circ \Phi \circ Q_a.
	\end{displaymath}
	By the uniqueness in \Cref{lem:preliminaries-verdier}\eqref{lem:preliminaries-verdier-universal}, $\Psi \circ P = Q_{\mathcal{B}} \circ \Phi$.
	Let $\Theta\colon \mathcal{B} \to \mathcal{A}/\ker(\mathbf{R}a_\ast)$ be a quasi-inverse of $\Phi$.
	Since $\Theta$ is right adjoint to $\Phi$, it is exact \cite[\href{https://stacks.math.columbia.edu/tag/0A8D}{Tag 0A8D}]{StacksProject}.
	Pick $L \in \ker(\mathbf{R}b_\ast) \cap \mathcal{B}$.
	Then $\Theta(L)$ is an object $A$ of $\mathcal{A}$ with $\mathbf{R}a_\ast A = \Phi(\Theta(L)) \cong L$.
	Hence, $A$ lies in $\ker(\mathbf{R}(b \circ a)_\ast)$, and $P(\Theta(L)) = Q_{\mathcal{A}}(A) \cong 0$.
	By \Cref{lem:preliminaries-verdier}\eqref{lem:preliminaries-verdier-universal}, there exists an exact functor
	\begin{displaymath}
		\Xi\colon \mathcal{B}/\ker(\mathbf{R}b_\ast) \to \mathcal{A}/\ker(\mathbf{R}(b \circ a)_\ast)
	\end{displaymath}
	with $\Xi \circ Q_{\mathcal{B}} = P \circ \Theta$.
	We obtain isomorphisms
	\begin{displaymath}
		\begin{aligned}
			\Psi \circ \Xi \circ Q_{\mathcal{B}} &= \Psi \circ P \circ \Theta = Q_{\mathcal{B}} \circ \Phi \circ \Theta \cong Q_{\mathcal{B}},
			\\ \Xi \circ \Psi \circ Q_{\mathcal{A}} &= \Xi \circ Q_{\mathcal{B}} \circ \Phi \circ Q_a = P \circ \Theta \circ \Phi \circ Q_a \cong P \circ Q_a = Q_{\mathcal{A}}.
		\end{aligned}
	\end{displaymath}
	By \Cref{lem:preliminaries-verdier}\eqref{lem:preliminaries-verdier-natural}, these are isomorphisms $\Psi \circ \Xi \cong \operatorname{id}$ and $\Xi \circ \Psi \cong \operatorname{id}$.
	Thus, $\Psi$ is an equivalence.
\end{proof}

\begin{theorem}
	\label{thm:cd2-toric}
	Assume the notation of \Cref{remind:cd2-toric}.
	Let $B$ be a Noetherian algebraic space, $\Delta$ be a fan, and $\Delta^\prime$ be a refinement of $\Delta$.
	Denote by $f\colon X_{\Delta^\prime} \to X_\Delta$ the morphism of \Cref{lem:cd2-toric-morphism}\eqref{lem:cd2-toric-morphism-glue}.
	Then
	\begin{displaymath}
		f \times \operatorname{id}_B\colon X_{\Delta^\prime} \times_{\operatorname{Spec}(\mathbb{Z})} B \to X_\Delta \times_{\operatorname{Spec}(\mathbb{Z})} B
	\end{displaymath}
	is a proper morphism of Noetherian algebraic spaces which satisfies the condition of \Cref{def:unit-condition}.
	Moreover, $\Phi^Z_{f \times \operatorname{id}_B}$ is an equivalence for every closed subset $Z \subseteq |X_\Delta \times_{\operatorname{Spec}(\mathbb{Z})} B|$.
\end{theorem}

\begin{proof}
	By \Cref{lem:cd2-toric-refinement}, there exist an integer $r \geq 1$ and elements $u_1,\ldots,u_r \in M$ with $\Delta_{u_1,\ldots,u_r} = \Delta^\prime_{u_1,\ldots,u_r}$.
	Set $\Delta_0 := \Delta$, $\Delta^\prime_0 := \Delta^\prime$, $\Delta_i := \Delta_{u_1,\ldots,u_i}$, and $\Delta^\prime_i := \Delta^\prime_{u_1,\ldots,u_i}$ for $1 \leq i \leq r$.
	Denote by $g_i\colon X_{\Delta_i} \to X_{\Delta_{i-1}}$ and $g^\prime_i\colon X_{\Delta^\prime_i} \to X_{\Delta^\prime_{i-1}}$ the morphisms of \Cref{lem:cd2-toric-step} for $\Delta_{i-1}$, $\Delta^\prime_{i-1}$, and $u_i$.
	Set $c := g_1 \circ \cdots \circ g_r$ and $a := g^\prime_1 \circ \cdots \circ g^\prime_r$.
	By \Cref{lem:cd2-toric-morphism}\eqref{lem:cd2-toric-morphism-composite} and $\Delta_r = \Delta^\prime_r$, we have $c = f \circ a$.

	Let $B^\prime$ be $B$ or $\operatorname{Spec}(\mathbb{Z})$.
	By \Cref{lem:cd2-toric-step}, $g_i \times \operatorname{id}_{B^\prime}$ and $g^\prime_i \times \operatorname{id}_{B^\prime}$ are proper morphisms of Noetherian algebraic spaces which satisfy the condition of \Cref{def:unit-condition} and whose fibers have dimension at most one.
	Hence, by \Cref{thm:cd2-localization}, $\Phi^T_{g_i \times \operatorname{id}_{B^\prime}}$ and $\Phi^T_{g^\prime_i \times \operatorname{id}_{B^\prime}}$ are equivalences for all closed subsets $T$ of the targets.
	Composites of proper morphisms are proper \cite[\href{https://stacks.math.columbia.edu/tag/04XY}{Tag 04XY}]{StacksProject}.
	Moreover, by \Cref{lem:unit-permanence}\eqref{lem:unit-permanence-composite}, composites of proper morphisms which satisfy the condition of \Cref{def:unit-condition} satisfy this condition.
	Hence, by induction on $i$ and \Cref{lem:cd2-composition}, $\Phi^T_{(g_1 \circ \cdots \circ g_i) \times \operatorname{id}_{B^\prime}}$ and $\Phi^T_{(g^\prime_1 \circ \cdots \circ g^\prime_i) \times \operatorname{id}_{B^\prime}}$ are equivalences for all closed subsets $T$ of the targets.
	In particular, $c \times \operatorname{id}_{B^\prime}$ and $a \times \operatorname{id}_{B^\prime}$ are proper morphisms of Noetherian algebraic spaces which satisfy the condition of \Cref{def:unit-condition}.
	Moreover, $\Phi^T_{c \times \operatorname{id}_{B^\prime}}$ and $\Phi^T_{a \times \operatorname{id}_{B^\prime}}$ are equivalences for all closed subsets $T$ of the targets.

	We first take $B^\prime = \operatorname{Spec}(\mathbb{Z})$.
	Then $c$ is proper.
	Moreover, by \Cref{lem:basic}\eqref{lem:basic-unit}, $a$ is surjective.
	Since $X_{\Delta^\prime}$ is separated and of finite type over $\mathbb{Z}$, $f$ is separated and locally of finite type \cite[\href{https://stacks.math.columbia.edu/tag/01KV}{Tags 01KV} and \href{https://stacks.math.columbia.edu/tag/01T8}{01T8}]{StacksProject}.
	Hence, $f$ is proper \cite[\href{https://stacks.math.columbia.edu/tag/03GN}{Tag 03GN}]{StacksProject}.
	Thus, its base change $f \times \operatorname{id}_B$ is a proper morphism of Noetherian algebraic spaces \cite[\href{https://stacks.math.columbia.edu/tag/04WP}{Tag 04WP}]{StacksProject}.

	We now take $B^\prime = B$.
	Then
	\begin{displaymath}
		c \times \operatorname{id}_B = (f \times \operatorname{id}_B) \circ (a \times \operatorname{id}_B).
	\end{displaymath}
	By the above, $c \times \operatorname{id}_B$ and $a \times \operatorname{id}_B$ satisfy the condition of \Cref{def:unit-condition}.
	Hence, by \Cref{lem:unit-permanence}\eqref{lem:unit-permanence-composite}, so does $f \times \operatorname{id}_B$.
	Let $Z \subseteq |X_\Delta \times_{\operatorname{Spec}(\mathbb{Z})} B|$ be a closed subset.
	By the above, $\Phi^Z_{c \times \operatorname{id}_B}$ and $\Phi^{|f \times \operatorname{id}_B|^{-1}(Z)}_{a \times \operatorname{id}_B}$ are equivalences.
	Consequently, by \Cref{lem:cd2-composition}, $\Phi^Z_{f \times \operatorname{id}_B}$ is an equivalence.
\end{proof}
\bibliographystyle{alpha}
\bibliography{mainbib}

@incollection{Bondal/Orlov:2002,
	author = {Bondal, A. and Orlov, D.},
	title = {Derived categories of coherent sheaves},
	booktitle = {Proceedings of the International Congress of Mathematicians, ICM 2002, Beijing, China, August 20--28, 2002. Vol. II: Invited lectures},
	isbn = {7-04-008690-5},
	pages = {47--56},
	year = {2002},
	publisher = {Beijing: Higher Education Press; Singapore: World Scientific/distributor},
	language = {English},
	zbMATH = {1789952},
	Zbl = {0996.18007}
}

@article{Efimov:2020,
	author = {Efimov, Alexander I.},
	title = {Homotopy finiteness of some {DG} categories from algebraic geometry},
	fjournal = {Journal of the European Mathematical Society (JEMS)},
	journal = {J. Eur. Math. Soc. (JEMS)},
	issn = {1435-9855},
	volume = {22},
	number = {9},
	pages = {2879--2942},
	year = {2020},
	language = {English},
	doi = {10.4171/JEMS/979},
	zbMATH = {7286825},
	Zbl = {1478.14010}
}

@article{Kuznetsov/Shinder:2023,
	author = {Kuznetsov, Alexander and Shinder, Evgeny},
	title = {Categorical absorptions of singularities and degenerations},
	fjournal = {{\'E}pijournal de G{\'e}om{\'e}trie Alg{\'e}brique. EPIGA},
	journal = {{\'E}pijournal de G{\'e}om. Alg{\'e}br., EPIGA},
	issn = {2491-6765},
	volume = {Spec. Vol.},
	pages = {42},
	note = {Id/No 12},
	year = {2023},
	language = {English},
	doi = {10.46298/epiga.2024.10836},
	zbMATH = {7852555},
	Zbl = {1545.14026}
}

@article{Pavic/Shinder:2021,
	author = {Pavic, Nebojsa and Shinder, Evgeny},
	title = {{{\(K\)}}-theory and the singularity category of quotient singularities},
	fjournal = {Annals of \(K\)-Theory},
	journal = {Ann. \(K\)-Theory},
	issn = {2379-1683},
	volume = {6},
	number = {3},
	pages = {381--424},
	year = {2021},
	language = {English},
	doi = {10.2140/akt.2021.6.381},
	zbMATH = {7395123},
	Zbl = {1490.14020}
}

@article{Mauri/Shinder:2023,
	author = {Mauri, Mirko and Shinder, Evgeny},
	title = {Homological {Bondal}--{Orlov} localization conjecture for rational singularities},
	fjournal = {Forum of Mathematics, Sigma},
	journal = {Forum Math. Sigma},
	issn = {2050-5094},
	volume = {11},
	pages = {8},
	note = {Id/No e66},
	year = {2023},
	language = {English},
	doi = {10.1017/fms.2023.65},
	zbMATH = {7731503},
	Zbl = {1520.14007}
}

@article{Thomason:1997,
	author = {Thomason, R. W.},
	title = {The classification of triangulated subcategories},
	fjournal = {Compositio Mathematica},
	journal = {Compos. Math.},
	issn = {0010-437X},
	volume = {105},
	number = {1},
	pages = {1--27},
	year = {1997},
	language = {English},
	doi = {10.1023/A:1017932514274},
	zbMATH = {1000069},
	Zbl = {0873.18003}
}

@article{Murayama:2025,
	author = {Murayama, Takumi},
	title = {Relative vanishing theorems for {{\(\mathbb{Q}\)}}-schemes},
	fjournal = {Algebraic Geometry},
	journal = {Algebr. Geom.},
	issn = {2313-1691},
	volume = {12},
	number = {1},
	pages = {84--144},
	year = {2025},
	language = {English},
	doi = {10.14231/AG-2025-003},
	zbMATH = {7959541},
	Zbl = {1565.14040}
}

@article{Temkin:2008,
	author = {Temkin, Michael},
	title = {Desingularization of quasi-excellent schemes in characteristic zero},
	fjournal = {Advances in Mathematics},
	journal = {Adv. Math.},
	issn = {0001-8708},
	volume = {219},
	number = {2},
	pages = {488--522},
	year = {2008},
	language = {English},
	doi = {10.1016/j.aim.2008.05.006},
	zbMATH = {5344307},
	Zbl = {1146.14009}
}

@article{Temkin:2018,
	author = {Temkin, Michael},
	title = {Functorial desingularization over {{\(\mathbb Q\)}}: boundaries and the embedded case},
	fjournal = {Israel Journal of Mathematics},
	journal = {Isr. J. Math.},
	issn = {0021-2172},
	volume = {224},
	pages = {455--504},
	year = {2018},
	language = {English},
	doi = {10.1007/s11856-018-1656-6},
	zbMATH = {6897840},
	Zbl = {1423.14105}
}

@book{Cox/Little/Schenck:2011,
	author = {Cox, David A. and Little, John B. and Schenck, Henry K.},
	title = {Toric varieties},
	fseries = {Graduate Studies in Mathematics},
	series = {Grad. Stud. Math.},
	issn = {1065-7339},
	volume = {124},
	isbn = {978-0-8218-4819-7},
	year = {2011},
	publisher = {Providence, RI: American Mathematical Society (AMS)},
	language = {English},
	zbMATH = {5934474},
	Zbl = {1223.14001}
}

@article{Zhuang:2024,
	author = {Zhuang, Ziquan},
	title = {Direct summands of klt singularities},
	fjournal = {Inventiones Mathematicae},
	journal = {Invent. Math.},
	issn = {0020-9910},
	volume = {237},
	number = {3},
	pages = {1683--1695},
	year = {2024},
	language = {English},
	doi = {10.1007/s00222-024-01281-1},
	zbMATH = {7895070},
	Zbl = {1561.14006}
}

@book{Kollar/Mori:1998,
	author = {Koll{\'a}r, J{\'a}nos and Mori, Shigefumi},
	title = {Birational geometry of algebraic varieties. {With} the collaboration of {C}. {H}. {Clemens} and {A}. {Corti}},
	fseries = {Cambridge Tracts in Mathematics},
	series = {Camb. Tracts Math.},
	issn = {0950-6284},
	volume = {134},
	isbn = {0-521-63277-3},
	year = {1998},
	publisher = {Cambridge: Cambridge University Press},
	language = {English},
	zbMATH = {1206984},
	Zbl = {0926.14003}
}

@book{Kollar:2013,
	author = {Koll{\'a}r, J{\'a}nos},
	title = {Singularities of the minimal model program. {With} the collaboration of {S{\'a}ndor} {Kov{\'a}cs}},
	fseries = {Cambridge Tracts in Mathematics},
	series = {Camb. Tracts Math.},
	issn = {0950-6284},
	volume = {200},
	isbn = {978-1-107-03534-8; 978-1-139-54789-5},
	year = {2013},
	publisher = {Cambridge: Cambridge University Press},
	language = {English},
	doi = {10.1017/CBO9781139547895.002},
	zbMATH = {6148846},
	Zbl = {1282.14028}
}

@article{Lipman/Teissier:1981,
	author = {Lipman, Joseph and Teissier, Bernard},
	title = {Pseudo-rational local rings and a theorem of {Brian{\c{c}}on}--{Skoda} about integral closures of ideals},
	fjournal = {Michigan Mathematical Journal},
	journal = {Mich. Math. J.},
	issn = {0026-2285},
	volume = {28},
	pages = {97--116},
	year = {1981},
	language = {English},
	doi = {10.1307/mmj/1029002461},
	zbMATH = {3726494},
	Zbl = {0464.13005}
}

@article{Xu:2014,
	author = {Xu, Chenyang},
	title = {Finiteness of algebraic fundamental groups},
	fjournal = {Compositio Mathematica},
	journal = {Compos. Math.},
	issn = {0010-437X},
	volume = {150},
	number = {3},
	pages = {409--414},
	year = {2014},
	language = {English},
	doi = {10.1112/S0010437X13007562},
	zbMATH = {6293658},
	Zbl = {1291.14057}
}

@article{deFernex/Hacon:2009,
	author = {de Fernex, Tommaso and Hacon, Christopher D.},
	title = {Singularities on normal varieties},
	fjournal = {Compositio Mathematica},
	journal = {Compos. Math.},
	issn = {0010-437X},
	volume = {145},
	number = {2},
	pages = {393--414},
	year = {2009},
	language = {English},
	doi = {10.1112/S0010437X09003996},
	zbMATH = {5555130},
	Zbl = {1179.14003}
}

@book{Neeman:2001,
	author = {Neeman, Amnon},
	title = {Triangulated categories},
	fseries = {Annals of Mathematics Studies},
	series = {Ann. Math. Stud.},
	volume = {148},
	isbn = {0-691-08685-0; 0-691-08686-9},
	year = {2001},
	publisher = {Princeton, NJ: Princeton University Press},
	language = {English},
	doi = {10.1515/9781400837212},
	zbMATH = {1573275},
	Zbl = {0974.18008}
}

@book{Hartshorne:1966,
	author = {Hartshorne, Robin},
	title = {Residues and duality. {Lecture} notes of a seminar on the work of {A}. {Grothendieck}, given at {Harvard} 1963/64. {Appendix}: {Cohomology} with supports and the construction of the {{\(f^!\)}} functor by {P}. {Deligne}},
	fseries = {Lecture Notes in Mathematics},
	series = {Lect. Notes Math.},
	issn = {0075-8434},
	volume = {20},
	year = {1966},
	publisher = {Springer, Cham},
	language = {English},
	doi = {10.1007/BFb0080482},
	url = {https://eudml.org/doc/203789},
	zbMATH = {3336606},
	Zbl = {0212.26101}
}

@book{Hartshorne:1977,
	author = {Hartshorne, Robin},
	title = {Algebraic geometry},
	fseries = {Graduate Texts in Mathematics},
	series = {Grad. Texts Math.},
	issn = {0072-5285},
	volume = {52},
	year = {1977},
	publisher = {Springer, Cham},
	language = {English},
	zbMATH = {3572315},
	Zbl = {0367.14001}
}

@book{Conrad:2000,
	author = {Conrad, Brian},
	title = {Grothendieck duality and base change},
	fseries = {Lecture Notes in Mathematics},
	series = {Lect. Notes Math.},
	issn = {0075-8434},
	volume = {1750},
	isbn = {3-540-41134-8},
	year = {2000},
	publisher = {Berlin: Springer},
	language = {English},
	doi = {10.1007/b75857},
	zbMATH = {1544752},
	Zbl = {0992.14001}
}

@book{Verdier:1996,
	author = {Verdier, Jean-Louis},
	title = {Des cat{\'e}gories d{\'e}riv{\'e}es des cat{\'e}gories ab{\'e}liennes},
	fseries = {Ast{\'e}risque},
	series = {Ast{\'e}risque},
	issn = {0303-1179},
	volume = {239},
	year = {1996},
	publisher = {Paris: Soci{\'e}t{\'e} Math{\'e}matique de France},
	language = {French},
	zbMATH = {1024391},
	Zbl = {0882.18010}
}

@book{Knutson:1971,
	author = {Knutson, Donald},
	title = {Algebraic spaces},
	fseries = {Lecture Notes in Mathematics},
	series = {Lect. Notes Math.},
	issn = {0075-8434},
	volume = {203},
	year = {1971},
	publisher = {Springer, Cham},
	language = {English},
	doi = {10.1007/BFb0059750},
	zbMATH = {3350017},
	Zbl = {0221.14001}
}

@book{Matsumura:1986,
	author = {Matsumura, Hideyuki},
	title = {Commutative ring theory. {Transl}. from the {Japanese} by {M}. {Reid}},
	edition = {Paperback},
	fseries = {Cambridge Studies in Advanced Mathematics},
	series = {Camb. Stud. Adv. Math.},
	volume = {8},
	isbn = {0-521-36764-6},
	year = {1989},
	publisher = {Cambridge etc.: Cambridge University Press},
	language = {English},
	zbMATH = {43569},
	Zbl = {0666.13002}
}

@article{Orlov:1992,
	author = {Orlov, D. O.},
	title = {Projective bundles, monoidal transformations, and derived categories of coherent sheaves},
	fjournal = {Russian Academy of Sciences. Izvestiya. Mathematics},
	journal = {Russ. Acad. Sci., Izv., Math.},
	issn = {1064-5632},
	volume = {41},
	number = {1},
	pages = {133--141},
	year = {1992},
	language = {English},
	doi = {10.1070/IM1993v041n01ABEH002181},
	zbMATH = {536609},
	Zbl = {0798.14007}
}

@misc{StacksProject,
	author = {{Stacks Project Authors}},
	title = {{Stacks} {Project}},
	year = {2026},
	url = {https://stacks.math.columbia.edu},
	howpublished = {\url{https://stacks.math.columbia.edu}},
}

@misc{Lyu/Murayama:2022,
	title = {The relative minimal model program for excellent algebraic spaces and analytic spaces in equal characteristic zero},
	author = {Shiji Lyu and Takumi Murayama},
	year = {2022},
	url = {https://arxiv.org/abs/2209.08732v4},
	eprint = {2209.08732v4},
	archivePrefix = {arXiv},
	howpublished = {\href{https://arxiv.org/abs/2209.08732v4}{arXiv:2209.08732v4}},
	publisher = {arXiv},
}

@article{Birkar/Cascini/Hacon/McKernan:2010,
	author = {Birkar, Caucher and Cascini, Paolo and Hacon, Christopher D. and McKernan, James},
	title = {Existence of minimal models for varieties of log general type},
	fjournal = {Journal of the American Mathematical Society},
	journal = {J. Am. Math. Soc.},
	issn = {0894-0347},
	volume = {23},
	number = {2},
	pages = {405--468},
	year = {2010},
	language = {English},
	doi = {10.1090/S0894-0347-09-00649-3},
	zbMATH = {5775673},
	Zbl = {1210.14019}
}

@article{Hacon/McKernan:2010,
	author = {Hacon, Christopher D. and McKernan, James},
	title = {Existence of minimal models for varieties of log general type. {II}},
	fjournal = {Journal of the American Mathematical Society},
	journal = {J. Am. Math. Soc.},
	issn = {0894-0347},
	volume = {23},
	number = {2},
	pages = {469--490},
	year = {2010},
	language = {English},
	doi = {10.1090/S0894-0347-09-00651-1},
	zbMATH = {5775674},
	Zbl = {1210.14021}
}

@misc{Bondal/Orlov:1995,
	title = {Semiorthogonal decomposition for algebraic varieties},
	author = {Bondal, A. and Orlov, D.},
	year = {1995},
	url = {https://arxiv.org/abs/alg-geom/9506012},
	eprint = {alg-geom/9506012},
	archivePrefix = {arXiv},
	howpublished = {\href{https://arxiv.org/abs/alg-geom/9506012}{arXiv:alg-geom/9506012}},
	publisher = {arXiv},
}

@misc{Villalobos-Paz:2021,
	title = {Moishezon Spaces and Projectivity Criteria},
	author = {David Villalobos-Paz},
	year = {2021},
	url = {https://arxiv.org/abs/2105.14630},
	eprint = {2105.14630},
	archivePrefix = {arXiv},
	howpublished = {\href{https://arxiv.org/abs/2105.14630}{arXiv:2105.14630}},
	publisher = {arXiv},
}

@article{Krah/Vial:2025,
	author = {Krah, Johannes and Vial, Charles},
	title = {On proper splinters in positive characteristic},
	fjournal = {Compositio Mathematica},
	journal = {Compos. Math.},
	issn = {0010-437X},
	volume = {161},
	number = {10},
	pages = {2493--2544},
	year = {2025},
	language = {English},
	doi = {10.1112/S0010437X25102418},
	zbMATH = {8139726},
	Zbl = {1587.14031}
}

@misc{Shen/Sun:2026,
	title = {The {Bondal--Orlov} localization conjecture holds for threefolds},
	author = {Yu Shen and Tianyang Sun},
	year = {2026},
	url = {https://arxiv.org/abs/2608.22539},
	eprint = {2608.22539},
	archivePrefix = {arXiv},
	howpublished = {\href{https://arxiv.org/abs/2608.22539}{arXiv:2608.22539}},
	publisher = {arXiv},
}

@misc{Lank:2026a,
	title = {Dualizing complexes and {$t$}-structures for algebraic spaces},
	author = {Pat Lank},
	year = {2026},
	url = {https://arxiv.org/abs/2602.20742},
	eprint = {2602.20742},
	archivePrefix = {arXiv},
	howpublished = {\href{https://arxiv.org/abs/2602.20742}{arXiv:2602.20742}},
	publisher = {arXiv},
}

@book{Gortz/Wedhorn:2010,
	author = {G{\"o}rtz, Ulrich and Wedhorn, Torsten},
	title = {Algebraic geometry {I}. {Schemes}. {With} examples and exercises},
	edition = {2nd},
	fseries = {Springer Studium Mathematik -- Master},
	series = {Springer Stud. Math. -- Master},
	issn = {2509-9310},
	isbn = {978-3-658-30732-5; 978-3-658-30733-2},
	year = {2020},
	publisher = {Wiesbaden: Springer Spektrum},
	language = {English},
	doi = {10.1007/978-3-658-30733-2},
	zbMATH = {7261253},
	Zbl = {1444.14001}
}

@book{Gortz/Wedhorn:2023,
	author = {G{\"o}rtz, Ulrich and Wedhorn, Torsten},
	title = {Algebraic geometry {II}: cohomology of schemes. {With} examples and exercises},
	fseries = {Springer Studium Mathematik -- Master},
	series = {Springer Stud. Math. -- Master},
	issn = {2509-9310},
	isbn = {978-3-658-43030-6; 978-3-658-43031-3},
	year = {2023},
	publisher = {Wiesbaden: Springer Spektrum},
	language = {English},
	doi = {10.1007/978-3-658-43031-3},
	zbMATH = {7802900},
	Zbl = {1577.14001}
}

@misc{GuisadoVillalgordo/Lank:2026,
	title = {Relative {Fourier--Mukai} theory for algebraic spaces},
	author = {El\'{i}as {Guisado Villalgordo} and Pat Lank},
	year = {2026},
	url = {https://arxiv.org/abs/2609.01298},
	eprint = {2609.01298},
	archivePrefix = {arXiv},
	howpublished = {\href{https://arxiv.org/abs/2609.01298}{arXiv:2609.01298}},
	publisher = {arXiv},
}

@misc{Lank:2026g,
	title = {Germwise singular {Fourier--Mukai} partnerships},
	author = {Pat Lank},
	year = {2026},
	url = {https://arxiv.org/abs/2610.29944},
	eprint = {2610.29944},
	archivePrefix = {arXiv},
	howpublished = {\href{https://arxiv.org/abs/2610.29944}{arXiv:2610.29944}},
	publisher = {arXiv},
}

@article{Kuznetsov/Lunts:2015,
	author = {Kuznetsov, Alexander and Lunts, Valery A.},
	title = {Categorical resolutions of irrational singularities},
	fjournal = {IMRN. International Mathematics Research Notices},
	journal = {Int. Math. Res. Not.},
	issn = {1073-7928},
	volume = {2015},
	number = {13},
	pages = {4536--4625},
	year = {2015},
	language = {English},
	doi = {10.1093/imrn/rnu072},
	zbMATH = {6465114},
	Zbl = {1338.14020}
}

@article{Bondal/Kapranov/Schechtman:2018,
	author = {Bondal, Alexey and Kapranov, Mikhail and Schechtman, Vadim},
	title = {Perverse schobers and birational geometry},
	fjournal = {Selecta Mathematica. New Series},
	journal = {Sel. Math., New Ser.},
	issn = {1022-1824},
	volume = {24},
	number = {1},
	pages = {85--143},
	year = {2018},
	language = {English},
	doi = {10.1007/s00029-018-0395-1},
	zbMATH = {6857486},
	Zbl = {1436.14037}
}

@article{Braun/Greb/Langlois/Moraga:2024,
	author = {Braun, Lukas and Greb, Daniel and Langlois, Kevin and Moraga, Joaqu{\'{\i}}n},
	title = {Reductive quotients of klt singularities},
	fjournal = {Inventiones Mathematicae},
	journal = {Invent. Math.},
	issn = {0020-9910},
	volume = {237},
	number = {3},
	pages = {1643--1682},
	year = {2024},
	language = {English},
	doi = {10.1007/s00222-024-01280-2},
	zbMATH = {7895069},
	Zbl = {1550.14004}
}

@article{Rohrer:2013,
	author = {Rohrer, Fred},
	title = {The geometry of toric schemes},
	fjournal = {Journal of Pure and Applied Algebra},
	journal = {J. Pure Appl. Algebra},
	issn = {0022-4049},
	volume = {217},
	number = {4},
	pages = {700--708},
	year = {2013},
	language = {English},
	doi = {10.1016/j.jpaa.2012.08.001},
	zbMATH = {6179827},
	Zbl = {1312.14125}
}

\end{document}